\pdfoutput=1
\documentclass[12pt]{amsart}

\usepackage{amssymb}
\usepackage[expansion=false]{microtype}
\usepackage[hidelinks]{hyperref}

\makeatletter
\@namedef{subjclassname@2020}{%
  \textup{2020} Mathematics Subject Classification}
\makeatother

\newtheorem{theorem}{Theorem}[section]
\newtheorem{corollary}[theorem]{Corollary}
\newtheorem{lemma}[theorem]{Lemma}
\newtheorem{proposition}[theorem]{Proposition}

\theoremstyle{definition}
\newtheorem{definition}[theorem]{Definition}
\newtheorem{remark}[theorem]{Remark}

\numberwithin{equation}{section}

\DeclareTextSymbolDefault{\textsection}{OMS}
\oddsidemargin=\paperwidth
\advance\oddsidemargin by -\textwidth
\divide\oddsidemargin by 2
\advance\oddsidemargin by -1in
\evensidemargin=\oddsidemargin
\newcommand{\dd}{\,\mathrm{d}}
\newcommand{\PV}{\operatorname{p.v.}}
\newcommand{\Hil}{\mathcal{H}}
\newcommand{\cstar}{c_{*}}
\DeclareMathOperator{\agm}{agm}

\begin{document}

\title[An extremal problem of Erd\H{o}s on Lagrange interpolation]{Sharp asymptotics for an extremal problem of Erd\H{o}s on Lagrange interpolation}

\author[H. Yi, K. Gill, B. Bu]{Hyunjun Yi, Karam Gill, Bryan Bu}

\address[Hyunjun Yi]{Seoul International School, 15 Seongnam-daero 1518beon-gil, Sujeong-gu, Seongnam-si, Gyeonggi-do 13113, Republic of Korea}
\email{hjyi2027@gmail.com}

\address[Karam Gill]{Stanford Online High School, 415 Broadway, Academy Hall, Floor 2, 8853, Redwood City, CA 94063, USA}
\email{kgill12@ohs.stanford.edu}

\address[Bryan Bu]{University of Massachusetts Amherst, 141 Commonwealth Avenue, Amherst, MA 01003, USA}
\email{bryanbu@umass.edu}

\date{}

\begin{abstract}
For nodes $-1\le x_1<\dots<x_n\le 1$ let $\ell_1,\dots,\ell_n$ be the fundamental polynomials of Lagrange interpolation and $I=\int_{-1}^1\sum_k\ell_k^2\dd x$. Erd\H{o}s, Szabados, Varma and V\'ertesi proved $2-O((\log n)^2/n)\le\min I\le 2-2/(2n-1)$ and asked whether $\min I=2-(1+o(1))/n$ (Erd\H{o}s Problem \#1131). We show that the answer is negative and determine the second term: $\min I=2-(\cstar+o(1))/n$ with $\cstar=\Gamma(\frac14)^4/(16\pi^2)=1.0942\ldots$, the constant that Brutman and Toledano obtained by numerical extrapolation. Moreover $\min I>2-5/n$ for every $n\ge3$. The upper bound comes from the Gauss--Lobatto nodes of the weight $(1-x^2)^{1/4}$. More generally, the Gauss and Gauss--Lobatto nodes of every generalized Jacobi weight $w$ with a $C^2$ factor satisfy $I=2-\Lambda[w]/n+o(1/n)$ for an explicit functional $\Lambda$ whose maximum $\cstar$ is attained only at $w=(1-x^2)^{1/4}$. For the lower bound we express the deficit of an arbitrary node system through its Pr\"ufer phases and a comparison with Gauss--Jacobi nodes, and pass to the limit in exact identities for the Legendre coefficients of the polynomials whose squared norms make up the deficit. The reversed node polynomials converge to an outer function, which selects a lift of the limit phase, and an exact formula for the resulting quadratic functional gives $\limsup n(2-I)\le\cstar-\mathcal D\le\cstar$, where $\mathcal D\ge0$ is an explicit double integral that vanishes only for the extremal phase. Hence the phases of all asymptotic minimizers converge to those of the nodes of $(1-x^2)^{1/4}$.
\end{abstract}



\maketitle

\section{Introduction}\label{sec:intro}

\subsection{The problem}
For distinct nodes $\mathbf{x}=(x_1,\dots,x_n)$ in $[-1,1]$ let
\[
\ell_k(x)=\prod_{i\ne k}\frac{x-x_i}{x_k-x_i}\qquad(1\le k\le n)
\]
be the fundamental polynomials of Lagrange interpolation, and consider
\begin{equation}\label{eq:I}
I(\mathbf{x})=\int_{-1}^{1}\sum_{k=1}^{n}\ell_k(x)^2\dd x .
\end{equation}
The function $\sum_k \ell_k(x)^2$ is the squared norm of the point evaluation $f\mapsto L_n f(x)$ on $\ell^2$-data, and $I(\mathbf{x})$ is the squared Hilbert--Schmidt norm of the map that sends the data $(f(x_k))_k\in\mathbb{R}^n$ to the interpolating polynomial in $L^2(-1,1)$.

Fej\'er~\cite{Fe32} showed that the zeros of the integrated Legendre polynomial $\int_{-1}^{x}P_{n-1}$, that is, the zeros of $(1-x^2)P_{n-1}'(x)$, minimize $\max_{[-1,1]}\sum_k\ell_k^2$. For these nodes $\sum_k \ell_k^2\le 1$ on $[-1,1]$. We call them \emph{Fej\'er's nodes}; they are also the Fekete points of $[-1,1]$.
Erd\H{o}s conjectured that Fej\'er's nodes also minimize the integral \eqref{eq:I}. Szabados~\cite{Sz66} showed that this fails for every $n>3$.
Erd\H{o}s, Szabados, Varma and V\'ertesi~\cite{ESVV94} proved
\begin{equation}\label{eq:ESVV}
2-O\Bigl(\frac{(\log n)^2}{n}\Bigr)\ \le\ \min_{\mathbf{x}} I(\mathbf{x})\ \le\ 2-\frac{2}{2n-1},
\end{equation}
where the upper bound is the value at Fej\'er's nodes, and asked whether
\begin{equation}\label{eq:question}
\min_{\mathbf{x}} I(\mathbf{x}) = 2-\frac{1+o(1)}{n}\qquad(n\to\infty).
\end{equation}
This question is Problem~\#1131 in Bloom's collection of Erd\H{o}s problems~\cite{Bl}.
Brutman and Toledano~\cite{BT97} computed $\min I$ numerically with high precision. Richardson extrapolation of their data suggested $\min I = 2-c_1/n-c_2/n^2-\cdots$ with $c_1=1.094219\ldots$, correct to at least seven significant digits.

We show that the answer to the question is negative, and we determine the second term of $\min I$: it is $-c_1/n$ with $c_1=\Gamma(\frac14)^4/(16\pi^2)$.

\subsection{Results}
Throughout, $P^{(\alpha,\beta)}_m$ denotes the Jacobi polynomial with the standard normalization $P^{(\alpha,\beta)}_m(1)=\binom{m+\alpha}{m}$~\cite[(4.1.1)]{Sz}.

For $\alpha>0$ and $n\ge 3$ let $X_n(\alpha)$ denote the set of $n$ nodes consisting of $\pm1$ and the $n-2$ zeros of $P^{(\alpha,\alpha)}_{n-2}$. By Lemma~\ref{lem:lobatto} below, $X_n(\alpha)$ is the node set of the Gauss--Lobatto quadrature for the weight $(1-x^2)^{\alpha-1}$. Since $P'_{n-1}=\frac n2P^{(1,1)}_{n-2}$~\cite[(4.21.7)]{Sz}, $X_n(1)$ is the set of Fej\'er's nodes.

\begin{theorem}\label{thm:main}
Let $\frac12<\alpha<2$. Then, as $n\to\infty$,
\begin{equation}\label{eq:main}
I\bigl(X_n(\alpha)\bigr) = 2-\frac{c(\alpha)}{n}+o\Bigl(\frac1n\Bigr),\qquad
c(\alpha):=\frac{2\,\Gamma(\alpha)\,\Gamma(\frac52-\alpha)}{\Gamma(2-\alpha)\,\Gamma(\alpha-\frac12)} .
\end{equation}
\end{theorem}

\begin{proposition}\label{prop:c}
The function $c$ is real-analytic and positive on $(\tfrac12,2)$. It satisfies $c(\alpha)=c(\tfrac52-\alpha)$, $\log c$ is strictly concave, and $c(1)=c(\tfrac32)=1$. Consequently $c(\alpha)>1$ if and only if $1<\alpha<\tfrac32$. The maximum of $c$ is attained at $\alpha=\tfrac54$, where
\begin{equation}\label{eq:cstar}
\begin{aligned}
\cstar&{}:=c(\tfrac54)=\frac{2\,\Gamma(\frac54)^2}{\Gamma(\frac34)^2}=\frac{\Gamma(\frac14)^4}{16\pi^2}
=\frac{\varpi^2}{2\pi}\\
&{}=\frac{\pi}{2\agm(1,\sqrt2)^2}=1.09421\,98076\,13238\ldots .
\end{aligned}
\end{equation}
Here $\varpi=\Gamma(\frac14)^2/(2\sqrt{2\pi})$ is the lemniscate constant and $\agm$ is the arithmetic--geometric mean.
\end{proposition}

\begin{corollary}\label{cor:answer}
For every $\varepsilon>0$ and all sufficiently large $n$,
\[
\min_{\mathbf{x}} I(\mathbf{x})\ \le\ I\bigl(X_n(\tfrac54)\bigr)\ <\ 2-\frac{\cstar-\varepsilon}{n},\qquad \cstar=\frac{\Gamma(\frac14)^4}{16\pi^2}=1.0942198\ldots .
\]
In particular $\limsup_{n\to\infty} n\,(2-\min I)\ge \cstar>1$, so \eqref{eq:question} is false. More precisely, for each fixed $\alpha\in(1,\frac32)$ the nodes $X_n(\alpha)$ beat Fej\'er's nodes by $(c(\alpha)-1+o(1))/n$.
\end{corollary}

The constant $\cstar$ coincides, in all seven digits reported, with the constant $c_1$ that Brutman and Toledano extrapolated from the true minima. The next theorem shows that it is the exact constant.

\begin{theorem}\label{thm:sharp}\label{conj:optimal}
\begin{enumerate}
\item[(a)] Let $\mathbf y_n$ be systems of $n$ nodes in $[-1,1]$, for infinitely many $n$. Then
\[
\limsup_{n\to\infty}\,n\,\bigl(2-I(\mathbf y_n)\bigr)\ \le\ \cstar=\frac{\Gamma(\frac14)^4}{16\pi^2}.
\]
Consequently
\[
\min_{\mathbf x}I(\mathbf x)=2-\frac{\cstar+o(1)}n\qquad\text{and}\qquad I\bigl(X_n(\tfrac54)\bigr)-\min_{\mathbf x} I(\mathbf x)=o\Bigl(\frac1n\Bigr).
\]
\item[(b)] More precisely, let $nR(\mathbf y_n)$ be bounded, where $R$ is the remainder~\eqref{eq:remainder}, and let $\omega_n$ be the node polynomial of $\mathbf y_n$. Along a subsequence of every subsequence the functions $\omega_n(X)/\widehat P_n(X)$, $X=\frac12(z+z^{-1})$, where $\widehat P_n$ is the monic Legendre polynomial, converge in the open unit disc to an outer function $\Omega\in H^2$ with $\Omega(0)=1$. The limit phase of the nodes is $e^{2i\phi}$ for the function $\phi=\arg\,(\Omega/(1-z^2))$ on the upper half of the unit circle, whose odd extension belongs to $L^p$ for every $p<\infty$. With $w_\phi=4\sin^2\theta/|\Omega(e^{i\theta})|^2$ and $\rho_\phi(\cos\theta)=w_\phi(\theta)/(\sin\theta)^{1/2}$,
\[
\limsup n\bigl(2-I(\mathbf y_n)\bigr)\ \le\ \cstar-\mathcal D[\rho_\phi]
\]
along this subsequence, where $\mathcal D\ge0$ is the double integral~\eqref{eq:Fbound}. It vanishes only if $\rho_\phi$ is constant, that is, for $\phi=\Phi^*=\frac\pi8-\frac\theta4$.
\item[(c)] If $n(2-I(\mathbf y_n))\to\cstar$, in particular for global minimizers, then the limit phase is $e^{2i\Phi^*}$, that is, the Pr\"ufer phases of the nodes follow $\frac\pi8-\frac\theta4$ modulo $\pi$ in mean, and $nR(\mathbf y_n)\to\frac12+\sqrt2-\cstar$.
\end{enumerate}
\end{theorem}

Theorems~\ref{thm:main} and~\ref{thm:sharp} together identify the Brutman--Toledano constant in closed form, $c_1=\Gamma(\frac14)^4/(16\pi^2)$, and show that the Gauss--Lobatto nodes of $(1-x^2)^{1/4}$ are optimal to second order.

The constant $c(\alpha)$ is not tied to Lobatto nodes. For a positive weight $w$ on $(-1,1)$ with $w(\pm1)=0$ put
\begin{equation}\label{eq:Lambda}
\begin{gathered}
\Lambda[w]:=\frac1{2\pi}\int_{-1}^1\sqrt{1-x^2}\,\frac{(\Hil w')(x)}{w(x)}\dd x,\\
(\Hil g)(x):=\PV\int_{-1}^1\frac{g(t)}{x-t}\dd t .
\end{gathered}
\end{equation}
For $-1<\beta_1,\beta_2<0$ let $Z_n(\beta_1,\beta_2)$ be the set of the $n$ zeros of the Jacobi polynomial $P^{(\beta_1,\beta_2)}_n$, that is, the Gauss nodes for the weight $(1-x)^{\beta_1}(1+x)^{\beta_2}$, and put $w_{\beta_1,\beta_2}(x):=(1-x)^{1+\beta_1}(1+x)^{1+\beta_2}$.

\begin{theorem}\label{thm:gauss}
Let $-1<\beta_1,\beta_2<0$. Then, as $n\to\infty$,
\[
I\bigl(Z_n(\beta_1,\beta_2)\bigr)=2-\frac{\Lambda[w_{\beta_1,\beta_2}]}{n}+o\Bigl(\frac1n\Bigr).
\]
Moreover $\Lambda[w_{\beta,\beta}]=c(2+\beta)$ for $-1<\beta<0$, and $\Lambda[w_{\beta_1,\beta_2}]\le\cstar$, with equality only for $\beta_1=\beta_2=-\frac34$.
\end{theorem}

The zeros of $P^{(-3/4,-3/4)}_n$ therefore also satisfy $I=2-(\cstar+o(1))/n$, although none of them lies at $\pm1$. They serve as reference systems in the proof of Theorem~\ref{thm:sharp}. The same functional governs the Gauss and the Gauss--Lobatto nodes of every generalized Jacobi weight with a smooth factor.

\begin{theorem}\label{thm:gaussW}
Let $w(x)=(1-x)^{a_1}(1+x)^{a_2}h(x)$ be a fixed weight, where $0<a_1,a_2\le1$ and $h\in C^2[-1,1]$ is positive.
\begin{enumerate}
\item[(a)] The Gauss nodes $\mathbf x$ of the weight $W:=w/(1-x^2)$, that is, the zeros of the $n$-th orthogonal polynomial for $W$, satisfy $I(\mathbf x)=2-\Lambda[w]/n+o(1/n)$.
\item[(b)] The Gauss--Lobatto nodes $\mathbf x$ of $w$, that is, $\pm1$ and the zeros of the $(n-2)$-th orthogonal polynomial for $(1-x^2)w$, satisfy $I(\mathbf x)=2-\Lambda[w]/n+o(1/n)$.
\end{enumerate}
Moreover $\Lambda[w]\le\cstar$, with equality if and only if $w$ is a constant multiple of $(1-x^2)^{1/4}$.
\end{theorem}

Finally, the asymptotic statements come with an explicit bound for every $n$, which the proof of Theorem~\ref{thm:sharp} uses to control the remainder.

\begin{theorem}\label{thm:uncond}
For every $n\ge3$ and every system $\mathbf x$ of $n$ distinct nodes in $[-1,1]$,
\[
I(\mathbf x)\ >\ 2-\frac{5}{n}.
\]
\end{theorem}

\subsection*{Related work}
Two recent contributions concern the same problem. Zeraoulia~\cite{Ze26} relates it to the arcsine distribution and to endpoint universality, and proposes an expansion $\min I=2-c/n+o(1/n)$ that is conditional on a universality conjecture stated there. A negative answer to~\eqref{eq:question} with a machine-checked proof is contained in the Lean~4 development~\cite{Lean1131}: it shows that $n\,(2-\min I)\ge\frac{106}{105}$ for every $n\ge24781$, by means of the zeros of $T_n-\frac16T_{n-2}$, where $T_n$ is the Chebyshev polynomial of the first kind. These zeros are the Gauss nodes of the Bernstein--Szeg\H{o} weight $(1-x^2)^{-1/2}/(49-24x^2)$~\cite[Section~2.6]{Sz}. Theorem~\ref{thm:gaussW}(a) therefore applies to them with $w(x)=(1-x^2)^{1/2}/(49-24x^2)$ and gives $n\,(2-I)\to\Lambda[w]$. Numerically $\Lambda[w]=1.05550\ldots$, which lies between $\frac{106}{105}$ and $\cstar$.

\subsection{Method}
Theorem~\ref{thm:main} follows from an exact formula for $I$ at Lobatto nodes. For arbitrary nodes $I=2+\sum_kG(x_k)/\omega'(x_k)^2$ with the node polynomial $\omega$ and an explicit polynomial $G$ (Lemma~\ref{lem:deficit}). At the nodes $X_n(\alpha)$ the products of the Lobatto weights and $\omega'(x_k)^2$ are constant at the interior nodes (Lemma~\ref{lem:lobatto}), so the sum becomes a quadrature, and $I(X_n(\alpha))$ is a bilinear form in $\omega$ whose limit can be computed from the classical asymptotics of Jacobi polynomials. Gauss's summation theorem gives the constant $c(\alpha)$ in closed form.

The proof of Theorem~\ref{thm:sharp} is a comparison with the reference systems $\mathbf z_n=Z_n(\beta,\beta)$, $-1<\beta<-\frac12$. An exact identity (Proposition~\ref{prop:pd}) and the limit of a linear statistic (Theorem~\ref{thm:deficitformula}) give
\[
n\bigl(2-I(\mathbf y_n)\bigr)=c(2+\beta)+\tfrac12\mathfrak L_\beta[v]-\tfrac n2\bigl(D(\mathbf y_n;\mathbf z_n)+R(\mathbf y_n)\bigr)+o(1)
\]
for every sequence with bounded $nR$, where $v$ is the limit of the Pr\"ufer phases of the nodes and $D$, $R$ are sums of squared norms of polynomials, one for each node. By the Christoffel--Darboux formula, the Legendre coefficients of these polynomials, read from the highest degree downwards, satisfy three-term relations whose coefficients involve the Legendre coefficients of the node polynomial. These are asymptotically the Taylor coefficients of $\omega_n(X)/\widehat P_n(X)$, a function without zeros in the disc. By Hurwitz's theorem and the structure of the limit phases, their limit is an outer function, which selects a lift $\phi$ of the limit phase (Theorem~\ref{thm:canonical}). An exact formula for the resulting quadratic functionals, valid for every square integrable lift (Theorem~\ref{thm:exactFL1} and Proposition~\ref{prop:closedsum}), then gives $\liminf n(D+R)\ge\mathfrak L_\beta[v]+2\bigl(c(2+\beta)-\cstar+\mathcal D[\rho_\phi]\bigr)$, which is Theorem~\ref{thm:sharp}.

\subsection*{Organization}
Sections~\ref{sec:exact}--\ref{sec:c} prove Theorems~\ref{thm:main}, \ref{thm:gauss} and~\ref{thm:gaussW} and Proposition~\ref{prop:c}. Section~\ref{sec:lower} collects the facts about the Christoffel function that are used later, and Section~\ref{sec:uncond} proves Theorem~\ref{thm:uncond} by a duality argument with a certificate built from Fej\'er's nodes. Section~\ref{sec:remarks} turns this certificate into a bound for the remainder $R=I-\sum_k\lambda_n(y_k)$ and proves the regularity of node systems with bounded $nR$: well-conditioned normalized kernel matrices in the bulk, separation, and Pr\"ufer phases of bounded energy. Section~\ref{sec:phase} describes node systems by the Pr\"ufer phase of $P_{n-1}$, computes the deficit of node systems whose phases follow a smooth function, and proves that every sequence with bounded $nR$ has limit phases. Section~\ref{sec:compare} proves the exact comparison identity. Section~\ref{sec:gjref} uses the Gauss--Jacobi nodes as reference systems, derives the deficit formula for an arbitrary sequence, studies the quadratic functionals of a lift of the limit phase, and proves Theorem~\ref{thm:sharp} in Section~\ref{subsec:canonical}. The appendix computes a finite Hilbert transform that is used in several proofs.

\section{An exact formula for $I$ at Lobatto nodes}\label{sec:exact}

\subsection{Divided differences}

For a polynomial $\omega$ we write
\[
\omega[y,x]=\frac{\omega(x)-\omega(y)}{x-y},\qquad
\omega[y,y,x]=\frac{\omega(x)-\omega(y)-(x-y)\,\omega'(y)}{(x-y)^2}.
\]
Both are polynomials in $(x,y)$, and $\partial_y\,\omega[y,x]=\omega[y,y,x]$. If $\deg\omega=n$, then $\omega[y,x]$ has degree $n-1$ in $y$ and $\omega[y,y,x]$ has degree $n-2$ in $y$.

\begin{lemma}\label{lem:deficit}
Let $x_1,\dots,x_n$ be distinct and let $\omega$ be any polynomial of degree $n$ whose zeros are $x_1,\dots,x_n$. Put
\begin{equation}\label{eq:QG}
\begin{gathered}
Q(y):=\int_{-1}^{1}\omega(x)\,\omega[y,x]\dd x,\\
G(y):=Q'(y)=\int_{-1}^{1}\omega(x)\,\omega[y,y,x]\dd x .
\end{gathered}
\end{equation}
Then $G$ is a polynomial of degree at most $n-2$, and
\begin{equation}\label{eq:deficit}
I(x_1,\dots,x_n)=2+\sum_{k=1}^{n}\frac{G(x_k)}{\omega'(x_k)^2}.
\end{equation}
\end{lemma}

\begin{proof}
Fix $k$. Since $\omega(x_k)=0$, we have $\omega(x)=(x-x_k)\,\omega'(x_k)+(x-x_k)^2\,\omega[x_k,x_k,x]$. Since $\ell_k(x)=\omega(x)/((x-x_k)\omega'(x_k))$, this gives $\ell_k(x)-1=(x-x_k)\,\omega[x_k,x_k,x]/\omega'(x_k)$, hence
\[
\ell_k(x)^2-\ell_k(x)=\ell_k(x)\bigl(\ell_k(x)-1\bigr)=\frac{\omega(x)\,\omega[x_k,x_k,x]}{\omega'(x_k)^2}.
\]
Integrate over $[-1,1]$, sum over $k$, and use $\sum_k\ell_k\equiv1$ and $\int_{-1}^{1}1\dd x=2$. Both sides of \eqref{eq:deficit} are invariant under $\omega\mapsto\lambda\omega$.
\end{proof}

\subsection{Jacobi--Lobatto quadrature}

Fix $\alpha>0$ and $n\ge 3$, and put $m:=n-2$, $P:=P^{(\alpha,\alpha)}_m$,
\begin{gather*}
\omega(x):=(1-x^2)\,P(x),\qquad w(x):=(1-x^2)^{\alpha-1},\\
C_m:=\frac{2^{2\alpha+1}\,\Gamma(m+\alpha+1)^2}{\Gamma(m+1)\,\Gamma(m+2\alpha+1)} .
\end{gather*}
Write $X_n(\alpha)=\{x_1<x_2<\dots<x_n\}$ with $x_1=-1$, $x_n=1$. We use the following classical facts~\cite{Sz}: $P(-x)=(-1)^mP(x)$; $P$ is orthogonal to all polynomials of degree $<m$ with respect to $(1-x^2)^\alpha$; Rodrigues' formula~\cite[(4.3.1)]{Sz}
\begin{equation}\label{eq:rodrigues}
(1-x^2)^{\alpha}P(x)=\frac{(-1)^m}{2^m\,m!}\,\frac{\dd^m}{\dd x^m}\bigl[(1-x^2)^{m+\alpha}\bigr];
\end{equation}
and the Christoffel numbers of the Gauss--Jacobi rule for $(1-x^2)^\alpha$~\cite[(15.3.1)]{Sz},
\begin{equation}\label{eq:christoffel}
\begin{gathered}
\lambda_k:=\int_{-1}^{1}\frac{P(x)}{(x-x_k)P'(x_k)}(1-x^2)^{\alpha}\dd x=\frac{C_m}{(1-x_k^2)\,P'(x_k)^2}\\
(1<k<n).
\end{gathered}
\end{equation}

\begin{lemma}\label{lem:lobatto}
Let $W_k:=\int_{-1}^{1}\ell_k(x)\,w(x)\dd x$, where $\ell_k$ are the fundamental polynomials for $X_n(\alpha)$. Then:
\begin{enumerate}
\item[(a)] $\sum_{k=1}^{n}W_k f(x_k)=\int_{-1}^{1}f\,w\dd x$ for every polynomial $f$ of degree $\le 2n-3$;
\item[(b)] $W_k\,\omega'(x_k)^2=C_m$ for $1<k<n$, and $W_1\,\omega'(-1)^2=W_n\,\omega'(1)^2=C_m/\alpha$;
\item[(c)] $W_1=W_n=C_m/(4\alpha P(1)^2)$.
\end{enumerate}
\end{lemma}

\begin{proof}
(a) Let $\deg f\le 2n-3=2m+1$. Divide by $\omega$: $f=q\,\omega+r$ with $\deg q\le m-1$ and $r=\sum_kf(x_k)\ell_k$. Then $\int q\,\omega\,w=\int q\,P\,(1-x^2)^{\alpha}=0$ by orthogonality, and $\int r\,w=\sum_k f(x_k)W_k$.

(b) For $1<k<n$ we have $\omega'(x_k)=(1-x_k^2)P'(x_k)$ and
\[
\begin{aligned}
\ell_k(x)\,w(x)&{}=\frac{(1-x^2)P(x)}{(x-x_k)(1-x_k^2)P'(x_k)}(1-x^2)^{\alpha-1}\\
&{}=\frac{1}{1-x_k^2}\cdot\frac{P(x)\,(1-x^2)^{\alpha}}{(x-x_k)P'(x_k)} ,
\end{aligned}
\]
so $W_k=\lambda_k/(1-x_k^2)$ and $W_k\,\omega'(x_k)^2=\lambda_k(1-x_k^2)P'(x_k)^2=C_m$ by \eqref{eq:christoffel}.
For $k=n$ we have $\ell_n(x)=(1+x)P(x)/(2P(1))$ and $\omega'(1)=-2P(1)$, and by \eqref{eq:rodrigues}
\[
\begin{aligned}
W_n&{}=\frac{1}{2P(1)}\int_{-1}^{1}\frac{(1-x^2)^{\alpha}P(x)}{1-x}\dd x\\
&{}=\frac{(-1)^m}{2^{m+1}m!\,P(1)}\int_{-1}^{1}(1-x)^{-1}\frac{\dd^m}{\dd x^m}\bigl[(1-x^2)^{m+\alpha}\bigr]\dd x .
\end{aligned}
\]
We integrate by parts $m$ times. The boundary terms have the form $j!\,(1-x)^{-1-j}\,\frac{\dd^{m-1-j}}{\dd x^{m-1-j}}(1-x^2)^{m+\alpha}=(1-x)^{\alpha}(1+x)^{\alpha+j+1}\times(\text{polynomial})$, so they vanish at $\pm1$. Since $\frac{\dd^m}{\dd x^m}(1-x)^{-1}=m!\,(1-x)^{-m-1}$,
\[
W_n=\frac{1}{2^{m+1}P(1)}\int_{-1}^{1}(1-x)^{\alpha-1}(1+x)^{m+\alpha}\dd x=\frac{2^{2\alpha-1}}{P(1)}\,\frac{\Gamma(\alpha)\Gamma(m+\alpha+1)}{\Gamma(m+2\alpha+1)} .
\]
With $P(1)=\Gamma(m+\alpha+1)/(\Gamma(\alpha+1)\,m!)$ this gives $W_n\,\omega'(1)^2=4P(1)^2W_n=C_m\,\Gamma(\alpha)/\Gamma(\alpha+1)=C_m/\alpha$, which is (c). The case $k=1$ follows by symmetry.
\end{proof}

By (a), the $W_k$ are the weights of the Gauss--Lobatto rule for $w$. In particular $X_n(\alpha)$ is the Lobatto node set for $(1-x^2)^{\alpha-1}$.

\begin{proposition}\label{prop:exact}
Let $\alpha>1$, $n\ge3$, $m=n-2$, and let $Q$ be as in \eqref{eq:QG} with $\omega=(1-x^2)P^{(\alpha,\alpha)}_m$. Then
\begin{equation}\label{eq:exact}
\begin{aligned}
&I\bigl(X_n(\alpha)\bigr)=2\\
&\qquad{}+\frac{2(\alpha-1)}{C_m}\left[\int_{-1}^{1}y\,(1-y^2)^{\alpha-2}\,Q(y)\dd y+\frac{C_m}{4\alpha P(1)^2}\,Q'(1)\right],
\end{aligned}
\end{equation}
where $P=P^{(\alpha,\alpha)}_m$ and $Q'(1)=\int_{-1}^{1}(1+x)^2P(x)^2\dd x-2P(1)\int_{-1}^{1}(1+x)P(x)\dd x$.
\end{proposition}

\begin{proof}
By Lemma~\ref{lem:lobatto}(b), $1/\omega'(x_k)^2=W_k/C_m$ for $1<k<n$ and $1/\omega'(x_k)^2=\alpha W_k/C_m$ for $k\in\{1,n\}$. By \eqref{eq:deficit},
\[
I-2=\frac1{C_m}\Bigl[\sum_{k=1}^n W_kG(x_k)+(\alpha-1)\bigl(W_1G(-1)+W_nG(1)\bigr)\Bigr].
\]
Since $\deg G\le n-2\le 2n-3$, Lemma~\ref{lem:lobatto}(a) gives $\sum_kW_kG(x_k)=\int_{-1}^1Gw$.
From $\omega(-x)=(-1)^n\omega(x)$ we get $\omega[-y,-y,-x]=(-1)^n\omega[y,y,x]$, hence $G(-y)=G(y)$; also $W_1=W_n$. Thus
$I-2=C_m^{-1}\bigl[\int Gw+2(\alpha-1)W_nG(1)\bigr]$.
Since $G=Q'$, $Q$ is a polynomial and $w(\pm1)=0$ (because $\alpha>1$), integration by parts gives
$\int_{-1}^1Q'w=-\int_{-1}^{1}Q\,w'=2(\alpha-1)\int_{-1}^1yQ(y)(1-y^2)^{\alpha-2}\dd y$.
This proves \eqref{eq:exact}, using Lemma~\ref{lem:lobatto}(c).
Finally, $\omega(1)=0$ gives $\omega[1,1,x]=\omega(x)/(x-1)^2-\omega'(1)/(x-1)$, with $\omega(x)/(x-1)=-(1+x)P(x)$ and $\omega'(1)=-2P(1)$. This gives the formula for $Q'(1)=G(1)$.
\end{proof}

\begin{remark}[Fej\'er's nodes]\label{rem:fejer}
For $\alpha=1$ the same argument, without the integration by parts, gives $I(X_n(1))-2=C_m^{-1}\int_{-1}^1Q'=2Q(1)/C_m$, because $Q$ is odd. Here $Q(1)=\int\omega^2/(x-1)=-\int(1-x)(1+x)^2P^2=-\int(1-x^2)P^2$; the last equality holds because $P^2$ is even. With $\int(1-x^2)P^2=C_m/(2m+3)$~\cite[(4.3.3)]{Sz} we recover $I=2-2/(2m+3)=2-2/(2n-1)$, the value found in~\cite{ESVV94}.
\end{remark}

\begin{proposition}\label{prop:rational}
For every $\alpha>0$ and $n\ge3$, $I(X_n(\alpha))$ is a rational function of $\alpha$ with rational coefficients. In particular $I(X_n(\alpha))\in\mathbb{Q}$ for $\alpha\in\mathbb{Q}$.
\end{proposition}

\begin{proof}
The proof of Proposition~\ref{prop:exact}, before the integration by parts, gives $I-2=C_m^{-1}\bigl[\int_{-1}^1G\,w+2(\alpha-1)W_nG(1)\bigr]$ for every $\alpha>0$. The coefficients of $P=P_m^{(\alpha,\alpha)}$, and hence those of $\omega$ and $G$, lie in $\mathbb{Q}(\alpha)$. Moreover $\int_{-1}^1y^{2j}w\dd y=B(j+\frac12,\alpha)=B(\frac12,\alpha)\,(\frac12)_j/(\alpha+\frac12)_j$. By the duplication formula,
\[
\frac{B(\frac12,\alpha)}{C_m}=\frac{m!\,(2\alpha+1)_m}{2\alpha\,(\alpha+1)_m^2}\in\mathbb{Q}(\alpha),
\]
and $W_n/C_m=1/(4\alpha P(1)^2)$ with $P(1)=(\alpha+1)_m/m!$.
\end{proof}

For instance, $I(X_n(\frac54))=\frac85,\ \frac{14552}{8505},\ \frac{718}{405},\ \frac{1091731}{602316},\ \frac{9078206573}{4932968040},\ \frac{842181844019}{452580242400}$ for $n=3,\dots,8$. 
\section{Proof of Theorems~\ref{thm:main} and~\ref{thm:gauss}}\label{sec:proof}

In Sections~\ref{sec:proof}.1--\ref{sec:proof}.4 we prove Theorem~\ref{thm:main} for $1<\alpha<2$. The case $\alpha=1$ is Remark~\ref{rem:fejer}, Section~\ref{subsec:smallalpha} treats $\frac12<\alpha<1$, and Section~\ref{subsec:gauss} proves Theorem~\ref{thm:gauss}.
Until the end of Section~\ref{sec:proof}.4 fix $\alpha\in(1,2)$ and put
\begin{gather*}
a:=\alpha-1\in(0,1),\qquad \mu:=\tfrac32-\alpha=\tfrac12-a\in(-\tfrac12,\tfrac12),\\
v(y):=y\,(1-y^2)^{a-1}.
\end{gather*}
Then $v=-w'/(2a)$ and $v\in L^1(-1,1)$. Constants $C$ depend only on $\alpha$ and may change from line to line. Let $n\ge3$, $m=n-2$, $P=P^{(\alpha,\alpha)}_m$, $\omega=(1-x^2)P$, and
\[
f_n:=\sqrt n\,\omega,\qquad S_n:=\int_{-1}^1v(y)\,Q(y)\dd y,\qquad E_n:=\frac{C_m}{4\alpha P(1)^2}\,Q'(1).
\]
By \eqref{eq:exact}, $n\,(I(X_n(\alpha))-2)=\frac{2a}{C_m}\,(nS_n+nE_n)$. Moreover $C_m\to2^{2\alpha+1}$ by Stirling's formula. Theorem~\ref{thm:main} therefore follows from the next proposition, since
\[
\frac{2a}{2^{2\alpha+1}}\cdot\frac{2^{2\alpha}}{\pi}\cdot\Bigl(-\frac{2\pi\,\Gamma(a)\Gamma(\frac32-a)}{\Gamma(1-a)\Gamma(\frac12+a)}\Bigr)=-\frac{2\,\Gamma(\alpha)\Gamma(\frac52-\alpha)}{\Gamma(2-\alpha)\Gamma(\alpha-\frac12)}=-c(\alpha).
\]

\begin{proposition}\label{prop:limits}
Let $(\Hil g)(x):=\PV\int_{-1}^1\frac{g(y)}{x-y}\dd y$ denote the finite Hilbert transform. Then
\begin{enumerate}
\item[(a)] $nS_n\to\Lambda:=\dfrac{2^{2\alpha}}{\pi}\displaystyle\int_{-1}^1(1-x^2)^{\mu}\,(\Hil v)(x)\dd x$;
\item[(b)] $nE_n\to0$;
\item[(c)] $\displaystyle\int_{-1}^1(1-x^2)^{\mu}\,(\Hil v)(x)\dd x=-\frac{2\pi\,\Gamma(a)\,\Gamma(\frac32-a)}{\Gamma(1-a)\,\Gamma(\frac12+a)}$.
\end{enumerate}
\end{proposition}

\subsection{Estimates for Jacobi polynomials}

We use two classical results of Szeg\H{o}. The first is the bound~\cite[Thm.~7.32.2]{Sz}: for $\alpha\ge-\frac12$,
\begin{equation}\label{eq:szego-bound}
\begin{gathered}
|P(\cos\theta)|\le C\,m^{-1/2}\theta^{-\alpha-1/2}\ \ (\tfrac1m\le\theta\le\tfrac\pi2),\\
|P(\cos\theta)|\le C\,m^{\alpha}\ \ (0\le\theta\le\tfrac1m),
\end{gathered}
\end{equation}
and, by parity, the same bounds with $\theta$ replaced by $\pi-\theta$. The second is Darboux's formula~\cite[Thm.~8.21.8]{Sz}: for fixed $\theta\in(0,\pi)$,
\begin{equation}\label{eq:darboux}
P(\cos\theta)=(\pi m)^{-1/2}\bigl(\sin\tfrac\theta2\cos\tfrac\theta2\bigr)^{-\alpha-\frac12}\cos(N\theta+\gamma)+O(m^{-3/2}),
\end{equation}
where $N=m+\alpha+\frac12$ and $\gamma=-\frac{\pi}{2}(\alpha+\frac12)$.

\begin{lemma}\label{lem:jacobi}
Let $A_0:=2^{\alpha+\frac12}\pi^{-1/2}$. Then:
\begin{enumerate}
\item[(i)] $|f_n(x)|\le C(1-x^2)^{\mu/2}$ for $x\in[-1,1]$ and all $n$; equivalently $|f_n(\cos\theta)|\le C(\sin\theta)^{\mu}$;
\item[(ii)] for each fixed $\theta\in(0,\pi)$, $f_n(\cos\theta)-A_0(\sin\theta)^{\mu}\cos(N\theta+\gamma)\to0$;
\item[(iii)] $\int_{-1}^1P^2\le Cm^{2\alpha-2}$ and $\int_{-1}^1|P|\le C(m^{-1/2}+m^{\alpha-2})\log(m+1)$.
\end{enumerate}
\end{lemma}

\begin{proof}
(i) Let $\theta\in[0,\frac\pi2]$; then $\frac2\pi\theta\le\sin\theta\le\theta$. If $\theta\le\frac1m$, then $|f_n(\cos\theta)|\le\sqrt n\,\theta^2Cm^{\alpha}=C\sqrt{n/m}\,(m\theta)^{\alpha+\frac12}\theta^{\mu}\le C\theta^{\mu}$. If $\theta\ge\frac1m$, then $|f_n(\cos\theta)|\le\sqrt n\,\theta^2\,Cm^{-1/2}\theta^{-\alpha-\frac12}\le C\theta^{\mu}$. In both cases $\theta^{\mu}\le C(\sin\theta)^\mu$. Parity gives the same bound on $[\frac\pi2,\pi]$, and $(\sin\theta)^{\mu}=(1-x^2)^{\mu/2}$.
(ii) Multiply \eqref{eq:darboux} by $\sqrt n\sin^2\theta$ and use $\sin^2\theta\,(\frac12\sin\theta)^{-\alpha-\frac12}=2^{\alpha+\frac12}(\sin\theta)^{\mu}$ and $\sqrt{n/m}\to1$.
(iii) By \eqref{eq:szego-bound} and parity,
$\int_{-1}^1P^2=2\int_0^{\pi/2}P(\cos\theta)^2\sin\theta\dd\theta\le C\int_0^{1/m}m^{2\alpha}\theta\dd\theta+C\int_{1/m}^{\pi/2}m^{-1}\theta^{-2\alpha}\dd\theta\le Cm^{2\alpha-2}$, using $\alpha>\frac12$. Similarly
$\int_{-1}^1|P|\le Cm^{\alpha-2}+Cm^{-1/2}\int_{1/m}^{\pi/2}\theta^{\frac12-\alpha}\dd\theta$. The last integral is $O(1)$, $O(\log m)$ or $O(m^{\alpha-3/2})$ according as $\alpha<\frac32$, $\alpha=\frac32$ or $\alpha>\frac32$.
\end{proof}

\subsection{The Hilbert transform of $v$}

\begin{lemma}\label{lem:Hv}
For $x\in(-1,1)$,
\begin{equation}\label{eq:Hv}
\begin{gathered}
(\Hil v)(x)=-B(\tfrac12,a)-B(-\tfrac12,a)\,x^2\,F(x^2),\\
F(u):={}_2F_1\bigl(1,\tfrac32-a;\tfrac32;u\bigr),
\end{gathered}
\end{equation}
where $B$ is Euler's beta function. In particular $|(\Hil v)(x)|\le C(1-x^2)^{a-1}$.
\end{lemma}

\begin{proof}
Since $\frac{y}{x-y}=-1+\frac{x}{x-y}$, we have $\Hil v(x)=-\int_{-1}^1(1-y^2)^{a-1}\dd y+x\,\Hil[(1-y^2)^{a-1}](x)$. The first integral equals $B(\frac12,a)$. By Lemma~\ref{lem:hilbert} with $\nu=a-1$, $\Hil[(1-y^2)^{a-1}](x)=-B(-\frac12,a)\,x\,F(x^2)$. For the bound, note that $F$ is continuous on $[0,1)$ and that $c-a-b=a-1<0$ for its parameters, so $F(u)\sim\frac{\Gamma(3/2)\Gamma(1-a)}{\Gamma(3/2-a)}(1-u)^{a-1}$ as $u\to1^-$~\cite[15.4.23]{DLMF}.
\end{proof}

\subsection{The splitting}

\begin{lemma}\label{lem:kernel}
The kernel $K(x,y):=v[x,y]\,(1-x^2)^{\mu/2}(1-y^2)^{\mu/2}$, where $v[x,y]=\frac{v(x)-v(y)}{x-y}$, belongs to $L^1([-1,1]^2)$.
\end{lemma}

\begin{proof}
Write $d(t)=1-|t|$. We have $|v(t)|\le Cd(t)^{a-1}$ and $|v'(t)|\le Cd(t)^{a-2}$.
\emph{Same sign.} Let $x,y\in[0,1)$, $s=d(x)$, $t=d(y)$, and suppose $s\le t$ (the other case is symmetric). If $t\ge2s$, then $|x-y|\ge t/2$ and $|v[x,y]|\le 2(|v(x)|+|v(y)|)/t\le Cs^{a-1}t^{-1}$. If $s\le t<2s$, the mean value theorem gives $|v[x,y]|\le Cs^{a-2}\le 2Cs^{a-1}t^{-1}$. Hence $|K|\le C\,s^{a-1+\mu/2}\,t^{\mu/2-1}$, and
\[
\begin{aligned}
\int_0^1\!\!\int_0^t s^{a-1+\frac\mu2}t^{\frac\mu2-1}\dd s\dd t&{}=\frac{1}{a+\mu/2}\int_0^1t^{a+\mu-1}\dd t\\
&{}=\frac{1}{a+\mu/2}\int_0^1t^{-1/2}\dd t<\infty,
\end{aligned}
\]
because $a+\mu/2=\frac a2+\frac14>0$ and $a+\mu=\frac12$. The case $x,y\in(-1,0]$ is identical, since $v$ is odd and so $v[-x,-y]=v[x,y]$.
\emph{Opposite signs.} Let $x\ge0\ge y$. If $\max(|x|,|y|)\le\frac12$, then $v[x,y]$ is bounded. Otherwise $|x-y|\ge\frac12$ and $|v[x,y]|\le C(d(x)^{a-1}+d(y)^{a-1})$. Moreover $d^{a-1}(1-t^2)^{\mu/2}\le Cd^{\frac a2-\frac34}$, which is integrable, and $(1-t^2)^{\mu/2}$ is integrable.
\end{proof}

\begin{lemma}\label{lem:split}
For every $n$, $nS_n=A_n+B_n$, where
\begin{gather*}
A_n:=\int_{-1}^1f_n(x)^2\,(\Hil v)(x)\dd x,\\
B_n:=\frac12\iint_{[-1,1]^2}v[x,y]\,f_n(x)\,f_n(y)\dd x\dd y,
\end{gather*}
and both integrals converge absolutely.
\end{lemma}

\begin{proof}
By \eqref{eq:QG},
\[
nS_n=\iint_{[-1,1]^2} v(y)\,f_n(x)\,\frac{f_n(x)-f_n(y)}{x-y}\dd x\dd y .
\]
The integrand is bounded by $\|f_n'\|_\infty|f_n(x)||v(y)|$, so it is integrable. Let $\Delta_\varepsilon=\{(x,y):|x-y|>\varepsilon\}$. By dominated convergence $nS_n$ is the limit as $\varepsilon\to0$ of the integral over $\Delta_\varepsilon$, which we split as $U_\varepsilon-D_\varepsilon$, where
\begin{gather*}
U_\varepsilon=\iint_{\Delta_\varepsilon}\frac{v(y)f_n(x)^2}{x-y}=\int_{-1}^1f_n(x)^2\,(\Hil_\varepsilon v)(x)\dd x,\\
D_\varepsilon=\iint_{\Delta_\varepsilon}\frac{v(y)f_n(x)f_n(y)}{x-y},
\end{gather*}
and $\Hil_\varepsilon v(x)=\int_{|y-x|>\varepsilon}v(y)(x-y)^{-1}\dd y$.
Interchanging the names of $x$ and $y$ in $D_\varepsilon$ and averaging gives $D_\varepsilon=-\frac12\iint_{\Delta_\varepsilon}v[x,y]f_n(x)f_n(y)$. By Lemmas~\ref{lem:jacobi}(i) and~\ref{lem:kernel} the integrand is integrable, so $-D_\varepsilon\to B_n$.
For $U_\varepsilon$, fix $x\in(-1,1)$, let $\delta=d(x)/2$ and $0<\varepsilon<\delta$. Then
\[
\Hil_\varepsilon v(x)=\int_{|y-x|\ge\delta}\frac{v(y)}{x-y}\dd y+\int_{\varepsilon<|y-x|<\delta}\frac{v(y)-v(x)}{x-y}\dd y ,
\]
so $\Hil_\varepsilon v(x)\to\Hil v(x)$ and $|\Hil_\varepsilon v(x)|\le\|v\|_1/\delta+2\delta\max_{|t-x|\le\delta}|v'(t)|\le C\,d(x)^{-1}$. The bound $|\Hil_\varepsilon v(x)|\le\|v\|_1/\delta$ also holds for $\varepsilon\ge\delta$. Since $f_n^2\le C_n(1-x^2)^2$ for fixed $n$, dominated convergence gives $U_\varepsilon\to A_n$, and $A_n$ converges absolutely.
\end{proof}

\subsection{Proof of Proposition~\ref{prop:limits}}

\emph{(a), the term $A_n$.} Substitute $x=\cos\theta$ and let $h(\theta):=(\Hil v)(\cos\theta)\sin\theta$. By Lemmas~\ref{lem:jacobi}(i) and~\ref{lem:Hv},
\[
|f_n(\cos\theta)^2h(\theta)|\le C(\sin\theta)^{2\mu}(\sin\theta)^{2a-2}\sin\theta=C,
\]
because $2\mu+2a=1$. By Lemma~\ref{lem:jacobi}(ii) and dominated convergence,
\[
A_n-A_0^2\int_0^\pi(\sin\theta)^{2\mu}\cos^2(N\theta+\gamma)\,h(\theta)\dd\theta\to0 .
\]
Write $\cos^2=\frac12+\frac12\cos(2N\theta+2\gamma)$. The function $(\sin\theta)^{2\mu}h$ is bounded, so by the Riemann--Lebesgue lemma
\[
A_n\to\frac{A_0^2}{2}\int_0^\pi(\sin\theta)^{2\mu}h(\theta)\dd\theta=\frac{2^{2\alpha}}{\pi}\int_{-1}^1(1-x^2)^{\mu}(\Hil v)(x)\dd x=\Lambda .
\]

\emph{(a), the term $B_n$.} Let $g_n(x):=f_n(x)(1-x^2)^{-\mu/2}$. Then $B_n=\frac12\iint K(x,y)g_n(x)g_n(y)\dd x\dd y$ with $K\in L^1$ (Lemma~\ref{lem:kernel}) and $|g_n|\le C$ (Lemma~\ref{lem:jacobi}(i)). By Lemma~\ref{lem:jacobi}(ii), $g_n(\cos\theta)-A_0\cos(N\theta+\gamma)\to0$ pointwise on $(0,\pi)$, so
\[
g_n(x)g_n(y)-A_0^2\cos(N\theta+\gamma)\cos(N\varphi+\gamma)\to0\qquad(x=\cos\theta,\ y=\cos\varphi)
\]
pointwise with a uniform bound. By dominated convergence it suffices to show that
\[
\iint_{(0,\pi)^2}k(\theta,\varphi)\cos(N\theta+\gamma)\cos(N\varphi+\gamma)\dd\theta\dd\varphi\longrightarrow0,
\]
where $k(\theta,\varphi)=K(\cos\theta,\cos\varphi)\sin\theta\sin\varphi\in L^1((0,\pi)^2)$. Since
\[
\cos(N\theta+\gamma)\cos(N\varphi+\gamma)=\tfrac12\cos\bigl(N(\theta+\varphi)+2\gamma\bigr)+\tfrac12\cos\bigl(N(\theta-\varphi)\bigr),
\]
this follows from the Riemann--Lebesgue lemma on $\mathbb{R}^2$ (the frequencies $(N,\pm N)$ tend to infinity). Hence $B_n\to0$, and (a) follows from Lemma~\ref{lem:split}.

\emph{(b).} We have $P(1)=\Gamma(m+\alpha+1)/(\Gamma(\alpha+1)m!)\ge m^{\alpha}/C$ and $|Q'(1)|\le4\int P^2+4P(1)\int|P|$. By Lemma~\ref{lem:jacobi}(iii),
\[
\begin{aligned}
n|E_n|&{}\le Cn\Bigl(\frac{m^{2\alpha-2}}{m^{2\alpha}}+\frac{(m^{-1/2}+m^{\alpha-2})\log(m+1)}{m^{\alpha}}\Bigr)\\
&{}\le C\bigl(m^{-1}+m^{\frac12-\alpha}\bigr)\log(m+1)\longrightarrow0 .
\end{aligned}
\]

\emph{(c).} By \eqref{eq:Hv} and since $\frac32-a=\mu+1$,
\[
\begin{aligned}
\int_{-1}^1(1-x^2)^{\mu}\Hil v&{}=-B(\tfrac12,a)\,B(\tfrac12,\mu+1)\\
&\quad{}-B(-\tfrac12,a)\int_0^1u^{1/2}(1-u)^{\mu}\,{}_2F_1(1,\mu+1;\tfrac32;u)\dd u .
\end{aligned}
\]
The hypergeometric series has positive coefficients $(\mu+1)_k/(\frac32)_k$. Integrating term by term and applying Gauss's theorem~\cite[15.4.20]{DLMF} (note $c-a-b=\frac12>0$ below) gives
\begin{align*}
&\int_0^1u^{\frac12}(1-u)^{\mu}{}_2F_1(1,\mu+1;\tfrac32;u)\dd u
=\sum_{k\ge0}\frac{(\mu+1)_k}{(\frac32)_k}B(k+\tfrac32,\mu+1)\\
&\qquad=B(\tfrac32,\mu+1)\,{}_2F_1(\mu+1,1;\mu+\tfrac52;1)=B(\tfrac12,\mu+1).
\end{align*}
Hence $\int(1-x^2)^\mu\Hil v=-B(\frac12,\mu+1)\bigl[B(\frac12,a)+B(-\frac12,a)\bigr]$. Moreover
\[
B(\tfrac12,a)+B(-\tfrac12,a)=\frac{\sqrt\pi\,\Gamma(a)}{\Gamma(a+\frac12)}\bigl(1-2(a-\tfrac12)\bigr)=\frac{2(1-a)\sqrt\pi\,\Gamma(a)}{\Gamma(a+\frac12)}
\]
and $B(\frac12,\mu+1)=\sqrt\pi\,\Gamma(\frac32-a)/\Gamma(2-a)$. Using $\Gamma(2-a)=(1-a)\Gamma(1-a)$ we obtain (c).
\qed

This completes the proof of Theorem~\ref{thm:main} for $1<\alpha<2$. \qed

\subsection{The range $\frac12<\alpha<1$}\label{subsec:smallalpha}

For $\alpha<1$ the weight $w=(1-x^2)^{\alpha-1}$ is unbounded at $\pm1$, and the integration by parts in the proof of Proposition~\ref{prop:exact} produces divergent boundary terms. We remove them by subtracting from $Q$ its linear interpolant at $\pm1$.

\begin{proposition}\label{prop:smallalpha}
Let $\frac12<\alpha<1$. Then $n\,\bigl(I(X_n(\alpha))-2\bigr)\to-c(\alpha)$.
\end{proposition}

\begin{proof}
We keep the notation $m$, $P$, $\omega$, $C_m$, $W_n$, $Q$, $G$ of Section~\ref{sec:exact} and put $a:=\alpha-1\in(-\frac12,0)$, $\mu:=\frac32-\alpha\in(\frac12,1)$, $f_n:=\sqrt n\,\omega$ and $d(x):=1-|x|$. The proof of Lemma~\ref{lem:jacobi} uses only $\alpha\ge-\frac12$, and in~(iii) $\alpha>\frac12$, so Lemma~\ref{lem:jacobi} holds. Let $\hat v:=-w'=2a\,y(1-y^2)^{a-1}$, $\ell_Q(y):=\frac12\bigl[(1+y)Q(1)+(1-y)Q(-1)\bigr]$ and $\tilde Q:=Q-\ell_Q$.

\emph{Step 1: the exact formula.} By the proof of Proposition~\ref{prop:rational}, $I-2=C_m^{-1}\bigl[\int_{-1}^1Gw+2(\alpha-1)W_nG(1)\bigr]$. Since $\tilde Q(\pm1)=0$ and $\alpha>0$, $\tilde Q(y)w(y)\to0$ as $y\to\pm1$, and $\tilde Q\hat v=O\bigl((1-y^2)^{a}\bigr)$ is integrable. Hence integration by parts gives
\[
\begin{aligned}
\int_{-1}^1Gw&{}=\int_{-1}^1\tilde Q'w+\frac{Q(1)-Q(-1)}{2}\int_{-1}^1w\\
&{}=\int_{-1}^1\tilde Q\,\hat v+\frac{Q(1)-Q(-1)}{2}\,B(\tfrac12,\alpha).
\end{aligned}
\]
Since $\omega(\pm1)=0$, \eqref{eq:QG} gives $nQ(\pm1)=\int_{-1}^1f_n(x)^2(x\mp1)^{-1}\dd x$, so $\frac n2\bigl(Q(1)-Q(-1)\bigr)=-T_n$ with $T_n:=\int_{-1}^1f_n^2/(1-x^2)$.

\emph{Step 2: the splitting.} Put $F_n:=f_n^2/(1-x^2)$, a polynomial, and
\[
\kappa(x,y):=\frac{f_n(x)-f_n(y)}{x-y}-\frac{1+y}{2}\cdot\frac{f_n(x)}{x-1}-\frac{1-y}{2}\cdot\frac{f_n(x)}{x+1} .
\]
This is a polynomial in $(x,y)$ that vanishes for $y=\pm1$, so $|\kappa(x,y)|\le C_n(1-y^2)$, and $n\tilde Q(y)=\int_{-1}^1f_n(x)\kappa(x,y)\dd x$ by~\eqref{eq:QG}. Hence $\hat v(y)f_n(x)\kappa(x,y)$ is integrable on $[-1,1]^2$, and $n\int\tilde Q\hat v$ is the limit as $\varepsilon\to0$ of its integral over $\Delta_\varepsilon=\{|x-y|>\varepsilon\}$. The partial fraction identity $\frac1{x-y}-\frac{1+y}{2(x-1)}-\frac{1-y}{2(x+1)}=\frac{1-y^2}{(x-y)(1-x^2)}$ gives
\begin{gather*}
\hat v(y)f_n(x)\kappa(x,y)=\frac{F_n(x)\,v_1(y)}{x-y}-\frac{\hat v(y)f_n(x)f_n(y)}{x-y},\\
v_1(y):=(1-y^2)\hat v(y)=2a\,y(1-y^2)^{a}.
\end{gather*}
On $\Delta_\varepsilon$ both terms are integrable, because $F_n$ is bounded, $v_1\in L^1$, and $|\hat v(y)f_n(y)|\le C_n(1-y^2)^{a}$. As in the proof of Lemma~\ref{lem:split}, the first term gives $\int F_n\,\Hil_\varepsilon v_1$, which tends to $\tilde A_n:=\int_{-1}^1F_n\,\Hil v_1$ by dominated convergence, because $|\Hil_\varepsilon v_1(x)|\le C\,d(x)^{-1}$ and $|F_n|\le C_n(1-x^2)$; and the second, after interchanging $x$ and $y$ and averaging, gives $\frac12\iint_{\Delta_\varepsilon}\hat v[x,y]f_n(x)f_n(y)$, which tends to $\hat B_n:=\frac12\iint\hat v[x,y]f_n(x)f_n(y)$ by Lemmas~\ref{lem:jacobi}(i) and~\ref{lem:kernel}. The proof of Lemma~\ref{lem:kernel} uses only $a>-\frac12$: the exponents there are $a+\frac\mu2=\frac a2+\frac14>0$ and $\frac a2-\frac34>-1$. Therefore
\begin{equation}\label{eq:smallalpha}
\begin{aligned}
C_m\,n\,\bigl(I(X_n(\alpha))-2\bigr)&{}=\tilde A_n+\hat B_n-B(\tfrac12,\alpha)\,T_n\\
&\quad{}+2(\alpha-1)\,n\,W_nG(1).
\end{aligned}
\end{equation}

\emph{Step 3: limits.} By Lemma~\ref{lem:Hv} with $a$ replaced by $\alpha\in(0,1)$, $|\Hil v_1(x)|\le C(1-x^2)^{\alpha-1}$. With $x=\cos\theta$ and Lemma~\ref{lem:jacobi}(i),
\begin{gather*}
|F_n(\cos\theta)\,\Hil v_1(\cos\theta)\sin\theta|\le C(\sin\theta)^{2\mu-2+2\alpha-2+1}=C,\\
\frac{f_n(\cos\theta)^2}{\sin\theta}\le C(\sin\theta)^{2\mu-1},
\end{gather*}
and the right-hand side of the second bound is integrable. As in the proof of Proposition~\ref{prop:limits}(a), Lemma~\ref{lem:jacobi}(ii), dominated convergence and the Riemann--Lebesgue lemma give
\begin{gather*}
\tilde A_n\to\frac{2^{2\alpha}}{\pi}\int_{-1}^1(1-x^2)^{\mu-1}\,\Hil v_1\dd x,\\
T_n\to\frac{2^{2\alpha}}{\pi}\int_{-1}^1(1-x^2)^{\mu-1}\dd x=\frac{2^{2\alpha}}{\pi}B(\tfrac12,\mu).
\end{gather*}
The argument for $B_n$ in the proof of Proposition~\ref{prop:limits}(a) gives $\hat B_n\to0$, and the proof of Proposition~\ref{prop:limits}(b), which uses only $\alpha>\frac12$, gives $n\,W_nG(1)\to0$.

\emph{Step 4: the constant.} The function $v_1/(2a)=y(1-y^2)^{\alpha-1}$ is the function $v$ of this section with $a$ replaced by $\alpha$, and $\mu-1=\frac12-\alpha$. So Proposition~\ref{prop:limits}(c), whose proof uses only $0<a<1$ and $\mu=\frac12-a$, applies with $a$ replaced by $\alpha$ and gives
\[
\begin{aligned}
\int_{-1}^1(1-x^2)^{\mu-1}\Hil v_1&{}=-4\pi a\,\frac{\Gamma(\alpha)\Gamma(\frac32-\alpha)}{\Gamma(1-\alpha)\Gamma(\frac12+\alpha)}\\
&{}=-4a(1-\alpha)\,B(\tfrac12,\mu)\,B(\tfrac12,\alpha),
\end{aligned}
\]
where we used $B(\frac12,\mu)=\sqrt\pi\,\Gamma(\frac32-\alpha)/\Gamma(2-\alpha)$, $B(\frac12,\alpha)=\sqrt\pi\,\Gamma(\alpha)/\Gamma(\alpha+\frac12)$ and $\Gamma(2-\alpha)=(1-\alpha)\Gamma(1-\alpha)$. With $C_m\to2^{2\alpha+1}$ and $a=\alpha-1$, \eqref{eq:smallalpha} gives
\[
\begin{aligned}
n\,\bigl(I-2\bigr)&{}\to\frac{1}{2\pi}\,B(\tfrac12,\mu)\,B(\tfrac12,\alpha)\bigl(4(\alpha-1)^2-1\bigr)\\
&{}=-\frac{\Gamma(\alpha)\Gamma(\frac32-\alpha)\,(3-2\alpha)(2\alpha-1)}{2\,\Gamma(2-\alpha)\Gamma(\alpha+\frac12)}=-c(\alpha),
\end{aligned}
\]
because $(3-2\alpha)\Gamma(\frac32-\alpha)=2\Gamma(\frac52-\alpha)$ and $(2\alpha-1)/\Gamma(\alpha+\frac12)=2/\Gamma(\alpha-\frac12)$.
\end{proof}

This completes the proof of Theorem~\ref{thm:main}. (For $\alpha\ge\frac32$ the argument of this subsection would fail, because $T_n$ diverges; there Proposition~\ref{prop:limits} is needed.)

\subsection{Gauss--Jacobi nodes: proof of Theorem~\ref{thm:gauss}}\label{subsec:gauss}

Let $-1<\beta_1,\beta_2<0$, and put $w:=w_{\beta_1,\beta_2}$, $v:=-w'$, $\mu_i:=-\beta_i-\frac12\in(-\frac12,\frac12)$ and
\[
\rho(x):=(1-x)^{\mu_1}(1+x)^{\mu_2}=\frac{\sqrt{1-x^2}}{w(x)} .
\]
Let $n\ge2$, $P:=P^{(\beta_1,\beta_2)}_n$ with zeros $x_1<\dots<x_n$, $f_n:=\sqrt n\,P$, and $d(x):=1-|x|$. In this subsection $v$, $f_n$, $A_n$, $B_n$ have these new meanings, and constants depend only on $\beta_1,\beta_2$. We have $|v(t)|\le C[(1-t)^{\beta_1}+(1+t)^{\beta_2}]$ and $|v'(t)|\le C[(1-t)^{\beta_1-1}+(1+t)^{\beta_2-1}]$.

\emph{The exact formula.} The Christoffel numbers of the Gauss--Jacobi rule are $\lambda_k=D_n/\bigl((1-x_k^2)P'(x_k)^2\bigr)$ with $D_n:=2^{\beta_1+\beta_2+1}\Gamma(n+\beta_1+1)\Gamma(n+\beta_2+1)/\bigl(n!\,\Gamma(n+\beta_1+\beta_2+1)\bigr)$~\cite[(15.3.1)]{Sz}, and the rule is exact in degree $\le2n-1$. Lemma~\ref{lem:deficit} with $\omega=P$, and exactness for $(1-x^2)G$, which has degree $\le n$, give
\begin{equation}\label{eq:gaussexact}
\begin{aligned}
I\bigl(Z_n(\beta_1,\beta_2)\bigr)-2&{}=\sum_{k=1}^n\frac{G(x_k)}{P'(x_k)^2}=\frac1{D_n}\sum_{k=1}^n\lambda_k(1-x_k^2)G(x_k)\\
&{}=\frac1{D_n}\int_{-1}^1G\,w=\frac1{D_n}\int_{-1}^1Q\,v ;
\end{aligned}
\end{equation}
the last step is an integration by parts, legitimate because $w(\pm1)=0$ and $w'\in L^1$. This is the analogue of~\eqref{eq:exact}, without a boundary term.

\emph{Two estimates.} (i) For $\varepsilon>0$ and $|x|<1$, $|\Hil_\varepsilon v(x)|+|\Hil v(x)|\le C[(1-x)^{\beta_1}+(1+x)^{\beta_2}]$. Indeed, let $0\le x<1$, $s=1-x$ and $\delta=s/2$. The part of $\Hil_\varepsilon v(x)$ with $\varepsilon<|y-x|<\delta$ equals $\int(v(y)-v(x))(x-y)^{-1}\dd y$ and is at most $2\delta\max_{|t-x|\le\delta}|v'(t)|\le Cs^{\beta_1}$. In the rest, $y\le-\frac12$ contributes $O(1)$; the $y\in[-\frac12,1]$ with $1-y\ge2s$ satisfy $|x-y|\ge\frac{1-y}2$ and contribute at most $C\int_{2s}^{2}t^{\beta_1-1}\dd t\le Cs^{\beta_1}$; and the remaining $y$ satisfy $|x-y|\ge\frac s2$ and $1-y<2s$, and contribute at most $\frac2s\,C\int_0^{2s}t^{\beta_1}\dd t\le Cs^{\beta_1}$. Since $s^{\beta_1}\ge1$, this proves the bound for $x\ge0$, and $x<0$ is symmetric.
(ii) The functions $v[x,y]$ and $K(x,y):=v[x,y]\,\rho(x)^{1/2}\rho(y)^{1/2}$ are integrable on $[-1,1]^2$. This follows as in Lemma~\ref{lem:kernel}: for $x,y\in[0,1)$ with $s=1-x\le t=1-y$ we have $|v[x,y]|\le Cs^{\beta_1}t^{-1}$, and $\int_0^1\!\int_0^ts^{\beta_1}t^{-1}\dd s\dd t$ and $\int_0^1\!\int_0^ts^{\beta_1+\mu_1/2}t^{\mu_1/2-1}\dd s\dd t$ are finite because $\beta_1+1>0$, $\beta_1+\frac{\mu_1}2+1=\frac{\beta_1}2+\frac34>0$ and $\beta_1+\mu_1=-\frac12$; the case $x,y\in(-1,0]$ is the same with $\beta_2$, and for $x,y$ of opposite signs $|v[x,y]|$ is bounded or at most $C(|v(x)|+|v(y)|)$, while $|v|\rho^{1/2}\le C[(1-t)^{\beta_1/2-1/4}+(1+t)^{\beta_2/2-1/4}]$ is integrable.

\emph{Asymptotics of $f_n$.} Write $x=\cos\theta$. By~\cite[Thm.~7.32.2]{Sz}, which holds for arbitrary real parameters, and by $P^{(\beta_1,\beta_2)}_n(-x)=(-1)^nP^{(\beta_2,\beta_1)}_n(x)$,
\begin{equation}\label{eq:gaussbound}
\begin{gathered}
|f_n(\cos\theta)|\le C\max(\theta,\tfrac1n)^{\mu_1}\quad(0\le\theta\le\tfrac\pi2),\\
|f_n(\cos\theta)|\le C\max(\pi-\theta,\tfrac1n)^{\mu_2}\quad(\tfrac\pi2\le\theta\le\pi).
\end{gathered}
\end{equation}
By Darboux's formula~\cite[Thm.~8.21.8]{Sz}, $f_n(\cos\theta)-k(\theta)\cos(N\theta+\gamma)\to0$ uniformly on compact subsets of $(0,\pi)$, where $k(\theta):=\pi^{-1/2}(\sin\frac\theta2)^{\mu_1}(\cos\frac\theta2)^{\mu_2}$, $N:=n+\frac{\beta_1+\beta_2+1}2$ and $\gamma:=-\frac\pi4(2\beta_1+1)$. Note that $k(\theta)^2=\pi^{-1}2^{\beta_1+\beta_2+1}\rho(\cos\theta)$.

\emph{Splitting.} The proof of Lemma~\ref{lem:split} applies verbatim, with~(i) in place of the bound for $\Hil_\varepsilon v$ used there ($f_n$ is bounded for fixed $n$) and~(ii) in place of Lemma~\ref{lem:kernel}. So $n\int Qv=A_n+B_n$ with $A_n:=\int f_n^2\,\Hil v$ and $B_n:=\frac12\iint v[x,y]f_n(x)f_n(y)$.

\emph{The term $A_n$.} By~(i) and~\eqref{eq:gaussbound}, and since $1-\cos\theta\asymp\theta^2$ and $2\beta_1+1=-2\mu_1$, we have $|f_n(\cos\theta)^2\,\Hil v(\cos\theta)\sin\theta|\le C\bigl(\max(\theta,\frac1n)/\theta\bigr)^{2\mu_1}$ for $0<\theta\le\frac\pi2$, and similarly near $\pi$. This is bounded for $\theta\ge\frac1n$, and for $\theta<\frac1n$ it is at most $C(n\theta)^{-2\mu_1}$ if $\mu_1>0$; since $2\mu_1<1$, the interval $(0,\frac1n)$ contributes $O(\frac1n)$. So for fixed $\eta>0$ the contribution of $[0,\eta]\cup[\pi-\eta,\pi]$ to $A_n$ is $O(\eta+\frac1n)$, and on $[\eta,\pi-\eta]$ the argument of Proposition~\ref{prop:limits}(a) applies. Letting $\eta\to0$,
\[
A_n\to\frac12\int_0^\pi k(\theta)^2\,\Hil v(\cos\theta)\sin\theta\dd\theta=\frac{2^{\beta_1+\beta_2}}{\pi}\int_{-1}^1\rho\,\Hil v\dd x .
\]

\emph{The term $B_n$.} Here $B_n=\frac12\iint K\,g_n(x)g_n(y)$ with $g_n:=f_n\rho^{-1/2}$. By~\eqref{eq:gaussbound}, $|g_n|\le C$ outside the endpoint zones $E_n:=\{d(x)<n^{-2}\}$. The contribution of pairs with $x\in E_n$ or $y\in E_n$ tends to $0$: for $x,y\in[0,1)$ with $s=1-x\le t=1-y$ and $s<n^{-2}$ we have $|f_n(x)|\le Cn^{-\mu_1}$ and $|f_n(y)|\le C\max(t,n^{-2})^{\mu_1/2}$, so this part is at most
\begin{align*}
&C\int_0^{n^{-2}}\!\!s^{\beta_1}n^{-\mu_1}\!\int_s^1\!t^{-1}\max(t,n^{-2})^{\mu_1/2}\dd t\dd s\\
&\qquad\le Cn^{-\mu_1}\!\int_0^{n^{-2}}\!\!s^{\beta_1}\Bigl(n^{-\mu_1}\log\frac1{n^2s}+(1+n^{-\mu_1})\log n\Bigr)\dd s\\
&\qquad\le C\,n^{\mu_1-1}(1+n^{-\mu_1})\log n,
\end{align*}
which tends to $0$ because $|\mu_1|<\frac12$; the other cases are similar or easier. Outside these zones $g_n$ is bounded and $g_n(\cos\theta)-\pi^{-1/2}2^{(\beta_1+\beta_2+1)/2}\cos(N\theta+\gamma)\to0$ pointwise, so the Riemann--Lebesgue argument of Proposition~\ref{prop:limits}(a) gives $B_n\to0$.

\emph{Conclusion.} Since $D_n\to2^{\beta_1+\beta_2+1}$, \eqref{eq:gaussexact} gives
\[
\begin{aligned}
n\,\bigl(I(Z_n(\beta_1,\beta_2))-2\bigr)&{}=\frac{A_n+B_n}{D_n}\to\frac1{2\pi}\int_{-1}^1\rho\,\Hil v\dd x\\
&{}=-\frac1{2\pi}\int_{-1}^1\frac{\sqrt{1-x^2}}{w}\,\Hil w'\dd x=-\Lambda[w].
\end{aligned}
\]
For $\beta_1=\beta_2=\beta$ we have $w=(1-x^2)^{\alpha-1}$ with $\alpha=2+\beta\in(1,2)$, $v=2(\alpha-1)\,y(1-y^2)^{\alpha-2}$ and $\rho=(1-x^2)^{\frac32-\alpha}$; so $\Lambda[w]=-\frac{\alpha-1}{\pi}\int(1-x^2)^{\frac32-\alpha}\Hil[y(1-y^2)^{\alpha-2}]$, which equals $c(\alpha)$ by Proposition~\ref{prop:limits}(c). Finally, $w=(1-x^2)^{1/4}r$ with $r=(1-x)^{\beta_1+\frac34}(1+x)^{\beta_2+\frac34}$ and $-\frac14<\beta_i+\frac34<\frac34$, so Proposition~\ref{prop:groundstate} gives $\Lambda[w]\le\cstar$, with equality only if $r$ is constant, that is, $\beta_1=\beta_2=-\frac34$. \qed

\section{Gauss and Gauss--Lobatto nodes of generalized Jacobi weights}\label{sec:gj}
In this section we prove Theorem~\ref{thm:gaussW}. For a weight $V$ on $[-1,1]$ let $p_j=p_j^V$ be the orthonormal polynomials, with recurrence $xp_j=a_{j+1}p_{j+1}+b_jp_j+a_jp_{j-1}$, so that the Christoffel--Darboux kernel is
\[
K_n(s,t)=\sum_{j<n}p_j(s)p_j(t)=a_n\,\frac{p_n(s)p_{n-1}(t)-p_{n-1}(s)p_n(t)}{s-t}.
\]
Let $x_1,\dots,x_n$ be the zeros of $p_n$, let $\lambda_n(x;V)=1/K_n(x,x)$ be the Christoffel function, and let $\mu_k=\lambda_n(x_k;V)$ be the Gauss weights. For a function $f$ write $f[s,t]=\frac{f(t)-f(s)}{t-s}$ and $f[s,s,t]=\frac{f(t)-f(s)-f'(s)(t-s)}{(t-s)^2}$.
\subsection{Two exact identities}
\begin{lemma}\label{lem:gaussid}
Let $W$ be a weight on $[-1,1]$, positive on $(-1,1)$, such that $f:=1/W$ extends to a continuous function on $[-1,1]$ and $f\in C^2(-1,1)$. Let $\mathbf x$ be the Gauss nodes of $W$. Then
\begin{equation}\label{eq:gaussid}
I(\mathbf x)-2=a_n^2\sum_{k=1}^n\mu_k^2\,p_{n-1}(x_k)^2\,\Phi_n(x_k)-\Bigl(2-\sum_{k=1}^n\mu_kf(x_k)\Bigr),
\end{equation}
where $\Phi_n(s):=\int_{-1}^1f[s,s,t]\,p_n(t)^2W(t)\dd t$.
\end{lemma}
\begin{proof}
The fundamental polynomials are $\ell_k=\mu_kK_n(\cdot,x_k)$, since $K_n(x_j,x_k)=0$ for $j\ne k$. Hence $\int\ell_k^2=\int\ell_k^2fW=\mu_k\,E_k[f]$, where $E_k$ is the expectation with respect to the probability measure $\mu_kK_n(t,x_k)^2W(t)\dd t$. Since $p_n(x_k)=0$, the Christoffel--Darboux formula gives $(t-x_k)K_n(t,x_k)=a_np_{n-1}(x_k)p_n(t)$. As $p_n\perp\mathcal P_{n-1}$, this gives $E_k[t-x_k]=0$ and $E_k[(t-x_k)^2g(t)]=\mu_ka_n^2p_{n-1}(x_k)^2\int gp_n^2W$ for every bounded measurable $g$. The function $f[x_k,x_k,\cdot]$ is bounded on $[-1,1]$, because $f$ is continuous on $[-1,1]$ and twice differentiable near $x_k$. Writing $f(t)=f(x_k)+f'(x_k)(t-x_k)+(t-x_k)^2f[x_k,x_k,t]$ we obtain $\int\ell_k^2=\mu_kf(x_k)+\mu_k^2a_n^2p_{n-1}(x_k)^2\Phi_n(x_k)$. Summing over $k$ and using $\int_{-1}^1fW=2$ gives~\eqref{eq:gaussid}.
\end{proof}
\begin{lemma}\label{lem:lobid}
Let $w$ be a weight on $[-1,1]$, positive on $(-1,1)$, such that $g:=(1-x^2)/w$ extends to a continuous function on $[-1,1]$ and $g\in C^2(-1,1)$. Let $n\ge3$, $m:=n-2$ and $\hat w:=(1-x^2)w$. Let $q_j$ be the orthonormal polynomials for $\hat w$, with recurrence coefficients $\hat a_j$, let $y_1,\dots,y_m$ be the zeros of $q_m$ and $\hat\mu_k$ the corresponding Gauss weights, and let $\mathbf x$ consist of $\pm1$ and $y_1,\dots,y_m$, the Gauss--Lobatto nodes of $w$. Then
\begin{multline}\label{eq:lobid}
I(\mathbf x)-2=\hat a_m^2\sum_{k=1}^m\frac{\hat\mu_k^2\,q_{m-1}(y_k)^2}{(1-y_k^2)^2}\,\hat\Phi_m(y_k)-\Bigl(2-\sum_{k=1}^m\frac{\hat\mu_k}{\hat w(y_k)}\Bigr)\\
+\int_{-1}^1\Bigl(\frac{(1+t)^2}{4q_m(1)^2}+\frac{(1-t)^2}{4q_m(-1)^2}\Bigr)q_m(t)^2\dd t,
\end{multline}
where $\hat\Phi_m(s):=\int_{-1}^1g[s,s,t]\,q_m(t)^2\hat w(t)\dd t$.
\end{lemma}

\begin{proof}
The fundamental polynomials of $\mathbf x$ for the nodes $\pm1$ are $(1\pm t)q_m(t)/(2q_m(\pm1))$; they give the last term. For the node $y_k$ the fundamental polynomial is $\frac{1-t^2}{1-y_k^2}L_k(t)$, where $L_k=\hat\mu_k\hat K_m(\cdot,y_k)$ is the fundamental polynomial of $y_k$ for the system $y_1,\dots,y_m$, and $\hat K_m$ is the Christoffel--Darboux kernel of $\hat w$. Since $(1-t^2)^2=g\hat w$, its squared norm is $(1-y_k^2)^{-2}\int L_k^2\,g\,\hat w$, and the proof of Lemma~\ref{lem:gaussid}, with $W,f,n$ replaced by $\hat w,g,m$, gives $\int L_k^2g\hat w=\hat\mu_kg(y_k)+\hat\mu_k^2\hat a_m^2q_{m-1}(y_k)^2\hat\Phi_m(y_k)$. Finally $g(y_k)(1-y_k^2)^{-2}=1/\hat w(y_k)$.
\end{proof}
\subsection{Generalized Jacobi weights}\label{subsec:gjweights}

In the rest of this section $V(x)=(1-x)^{\nu_1}(1+x)^{\nu_2}h(x)$, where $\nu_1,\nu_2>-1$ and $h\in C^2[-1,1]$ is positive. Put $\varphi(x):=\sqrt{1-x^2}$, $\varphi_n:=\varphi+\frac1n$ and $V_n(x):=\bigl(\sqrt{1-x}+\frac1n\bigr)^{2\nu_1}\bigl(\sqrt{1+x}+\frac1n\bigr)^{2\nu_2}$. Write the zeros of $p_n=p_n^V$ as $x_k=\cos\theta_k$ with $0<\theta_1<\dots<\theta_n<\pi$. We write $A\sim B$ if $c\le A/B\le C$, where here and below $c$ and $C$ denote positive constants that depend only on $V$ and on the data named in the statements, and we assume $n\ge n_0(V)$. We use the following known facts.
\begin{enumerate}
\item[(F1)] $\theta_{k+1}-\theta_k\sim\frac1n$ for $0\le k\le n$, where $\theta_0:=0$ and $\theta_{n+1}:=\pi$~\cite{Ne79}; see also~\cite{MT10}.
\item[(F2)] $\lambda_n(x;V)\sim\frac1nV_n(x)\varphi_n(x)$ for $-1\le x\le1$~\cite{Ne79}, \cite{MT00}.
\item[(F3)] $p_n(x)^2\le C/\bigl(V_n(x)\varphi_n(x)\bigr)$ for $-1\le x\le1$~\cite{Ba74}.
\item[(F4)] $|p_n'(x_k)|\sim\frac{n}{\varphi_n(x_k)}\bigl(V_n(x_k)\varphi_n(x_k)\bigr)^{-1/2}$ for $1\le k\le n$~\cite{Ba74}, \cite{MV97}; see~\cite[Lemma~2.5]{VX05}.
\item[(F5)] $a_n\to\frac12$ and $b_n\to0$~\cite{Ra}.
\item[(F6)] $n\lambda_n(x;V)\to\pi\varphi(x)V(x)$ uniformly on compact subsets of $(-1,1)$~\cite{To00}; uniformity holds on compact sets where $V$ is continuous and positive~\cite{To09}.
\end{enumerate}
By (F1), $\theta_k\ge ck/n$ and $\pi-\theta_k\ge c(n+1-k)/n$. Hence $1-x_k\ge ck^2/n^2$, $1+x_k\ge c(n+1-k)^2/n^2$, $\varphi_n(x_k)\sim\varphi(x_k)$ and $V_n(x_k)\sim V(x_k)$, and (F2) gives $\mu_k\le Cn^{-1}V(x_k)\varphi(x_k)$. Moreover (F5) implies that the probability measures $\nu_n:=\sum_k\mu_kp_{n-1}(x_k)^2\delta_{x_k}$ and $p_n^2V\dd x$ converge weakly to $\frac2\pi\varphi\dd x$ and to $\frac1\pi\varphi^{-1}\dd x$. Indeed, the $j$-th moment of $\nu_n$ is $(J_n^j)_{n-1,n-1}$, where $J_n$ is the $n\times n$ Jacobi matrix, because the normalized eigenvectors of $J_n$ are $(\sqrt{\mu_k}\,p_i(x_k))_{i<n}$; by (F5) this tends to the corresponding entry for the one-sided Jacobi matrix with $a\equiv\frac12$, $b\equiv0$, whose spectral measure is $\frac2\pi\varphi\dd x$. Similarly, $\int x^jp_n^2V=(J^j)_{nn}$ for the infinite Jacobi matrix $J$.

\begin{lemma}\label{lem:gjest}
\textup{(a)} $\mu_kp_{n-1}(x_k)^2\le C\varphi(x_k)^2/n$ for $1\le k\le n$.

\textup{(b)} For $\varepsilon>0$ we have $p_n(t)^2V(t)\le C_\varepsilon(1-|t|)^{-1/2}$ if $1-|t|\ge\varepsilon n^{-2}$, and $\int_{1-|t|<\eta}p_n^2V\le C(\sqrt\eta+\frac1n)$ for $0<\eta\le1$.

\textup{(c)} Let $g$ be continuous on $[-1,1]$ and twice continuously differentiable on $(-1,1)$, and suppose that $g(t)=(1-t)^\kappa G(t)$ for $0\le t<1$, where $0\le\kappa<1$ and $G\in C^2[0,1]$. Let $\Phi(s)$ be either $\int_{-1}^1g[s,s,t]\,p_n(t)^2V(t)\dd t$ or $\frac1\pi\int_{-1}^1g[s,s,t]\,\varphi(t)^{-1}\dd t$. If $\kappa>0$, then $|\Phi(1-u)|\le C_\varepsilon u^{\kappa-3/2}$ for $\varepsilon n^{-2}\le u\le\frac12$ (for the second choice, which does not depend on $n$, for $0<u\le\frac12$); if $\kappa=0$, then $|\Phi(s)|\le C$ for $\frac12\le s<1$. The analogous statements hold near $-1$.
\end{lemma}
\begin{proof}
(a) The Christoffel--Darboux formula at $(x_k,x_k)$ and $p_n(x_k)=0$ give $1/\mu_k=K_n(x_k,x_k)=a_np_n'(x_k)p_{n-1}(x_k)$, hence $\mu_kp_{n-1}(x_k)^2=1/(a_n^2\mu_kp_n'(x_k)^2)$. By (F2) and (F4), $\mu_kp_n'(x_k)^2\ge cn\,\varphi_n(x_k)^{-2}$, and $a_n\ge\frac14$ by (F5). So $\mu_kp_{n-1}(x_k)^2\le C\varphi_n(x_k)^2/n\le C\varphi(x_k)^2/n$.

(b) Let $0\le t<1$ and $v:=1-t$. Then $\varphi_n(t)\ge\sqrt v+\frac1n$, and $V(t)/V_n(t)\le C\bigl(\sqrt v/(\sqrt v+\frac1n)\bigr)^{2\nu_1}\le C\bigl(1+(n^2v)^{\min(\nu_1,0)}\bigr)$. So (F3) gives $p_n(t)^2V(t)\le C\bigl(1+(n^2v)^{\min(\nu_1,0)}\bigr)(\sqrt v+\frac1n)^{-1}$. For $v\ge\varepsilon n^{-2}$ this is at most $C_\varepsilon v^{-1/2}$, and
\[
\begin{aligned}
\int_0^\eta p_n(1-v)^2V(1-v)\dd v&{}\le C\int_0^\eta\frac{\dd v}{\sqrt v}+Cn\int_0^{n^{-2}}(n^2v)^{\min(\nu_1,0)}\dd v\\
&{}\le C\sqrt\eta+\frac Cn,
\end{aligned}
\]
since $\nu_1>-1$. The case $t<0$ is the same.

(c) We treat the first choice of $\Phi$; for the second, $p_n^2V$ is replaced by $\pi^{-1}\varphi^{-1}$, which satisfies the bounds in~(b) for all $t$. Let $s=1-u$. If $\kappa=0$, then $|g[s,s,t]|\le\frac12\max_{[0,1]}|g''|$ for $t\ge0$, and $|g[s,s,t]|\le4(2\|g\|_\infty+|g'(s)|)\le C$ for $t<0$, because $|t-s|\ge\frac12$ there; so $|\Phi(s)|\le C\int p_n^2V=C$. Let now $\kappa>0$. Since $g=(1-t)^\kappa G$ on $[0,1)$, we have $|g(t)-g(t')|\le C|t-t'|^\kappa$ for $t,t'\in[0,1]$, and $|g'(t)|\le C(1-t)^{\kappa-1}$, $|g''(t)|\le C(1-t)^{\kappa-2}$ for $0\le t<1$. We split $[-1,1]$ into four sets. On $J_1:=\{|t-s|\le\frac u2\}$ we have $1-t\ge\frac u2$, so $|g[s,s,t]|\le\frac12\max_{J_1}|g''|\le Cu^{\kappa-2}$ and $p_n^2V\le C_\varepsilon u^{-1/2}$ by~(b); as $|J_1|\le u$, the contribution of $J_1$ is at most $C_\varepsilon u^{\kappa-3/2}$. On $J_2:=\{t>s+\frac u2\}$ and on $J_3:=\{0\le t<s-\frac u2\}$ we have $|t-s|\ge\frac u2$, hence
\[
|g[s,s,t]|\le\frac{|g(t)-g(s)|}{(t-s)^2}+\frac{|g'(s)|}{|t-s|}\le C|t-s|^{\kappa-2}+\frac{Cu^{\kappa-1}}{|t-s|}\le\frac{Cu^{\kappa-1}}{|t-s|}.
\]
On $J_2$ we use $|t-s|\ge\frac u2$ and $\int_{J_2}p_n^2V\le C(\sqrt u+\frac1n)\le C_\varepsilon\sqrt u$, by~(b) and $u\ge\varepsilon n^{-2}$. On $J_3$ we have $1-t\ge\frac32u$ and $|t-s|=(1-t)-u\ge\frac13(1-t)$, so by~(b) $\int_{J_3}|t-s|^{-1}p_n^2V\le C_\varepsilon\int_{3u/2}^1v^{-3/2}\dd v\le C_\varepsilon u^{-1/2}$. So $J_2$ and $J_3$ contribute at most $C_\varepsilon u^{\kappa-3/2}$. On $J_4:=[-1,0)$ we have $|t-s|\ge\frac12$, so $|g[s,s,t]|\le4(2\|g\|_\infty+|g'(s)|)\le Cu^{\kappa-1}$, and $J_4$ contributes at most $Cu^{\kappa-1}$.
\end{proof}
\begin{lemma}\label{lem:quaderr}
$2-\sum_{k=1}^n\mu_k/V(x_k)=O(n^{-2}\log n)$.
\end{lemma}

\begin{proof}
Put $F:=1/V$ and $\Psi(\theta):=F(\cos\theta)$, an even $2\pi$-periodic function that is $C^2$ off $\pi\mathbb Z$. Since $\Psi(\theta)=(2\sin^2\frac\theta2)^{-\nu_1}\Psi_1(\theta)$ with $\Psi_1\in C^2[0,\frac\pi2]$, we have $|\Psi^{(j)}(\theta)|\le C\theta^{-2\nu_1-j}$ for $0<\theta\le\frac\pi2$ and $j=0,1,2$, and similarly near $\pi$, with $\nu_2$.

\emph{Truncation.} By (F1) there is $c_0>0$ with $\theta_1\ge2c_0/n$ and $\pi-\theta_n\ge2c_0/n$. Fix an even $\varrho\in C^\infty(\mathbb R)$ with $1\le\varrho\le2$ on $[-2,2]$ and $\varrho(y)=|y|$ for $|y|\ge2$, put $\varrho_n(\theta):=\frac{c_0}n\varrho(\frac{n\theta}{c_0})$, and define $\tilde\Psi(\theta):=\Psi(\varrho_n(\theta))$ for $|\theta|\le\frac\pi2$ and $\tilde\Psi(\theta):=\Psi(\pi-\varrho_n(\pi-\theta))$ for $\frac\pi2<\theta\le\frac{3\pi}2$, extended $2\pi$-periodically. Then $\tilde\Psi$ is even and $C^2$, it equals $\Psi$ on $[\frac{2c_0}n,\pi-\frac{2c_0}n]$, in particular at every $\theta_k$, and $|\tilde\Psi^{(j)}(\theta)|\le C(|\theta|+\frac1n)^{-2\nu_1-j}$ for $|\theta|\le\frac\pi2$ and $j\le2$; similarly near $\pi$. Define $\tilde F$ by $\tilde F(\cos\theta)=\tilde\Psi(\theta)$. Since $\int FV=2$ and $\tilde F(x_k)=F(x_k)$,
\[
2-\sum_k\mu_kF(x_k)=\int_{-1}^1(F-\tilde F)V+E(\tilde F),\qquad E(\tilde F):=\int_{-1}^1\tilde FV-\sum_k\mu_k\tilde F(x_k).
\]
As $V(\cos\theta)\sin\theta\le C\theta^{2\nu_1+1}$ for $0\le\theta\le\frac\pi2$, the first term is at most
\[
C\int_0^{2c_0/n}\Bigl(\theta^{-2\nu_1}+\bigl(\theta+\tfrac1n\bigr)^{-2\nu_1}\Bigr)\theta^{2\nu_1+1}\dd\theta+(\text{the same near }\pi)\le Cn^{-2}.
\]

\emph{Approximation.} Let $\nu^*:=\max(\nu_1,\nu_2,0)$, let $r\ge\nu^*+2$ be an integer, $N:=\lfloor\frac{2n-1}r\rfloor+1$, and let $K(\phi)=\kappa_N\bigl(\sin\frac{N\phi}2/\sin\frac\phi2\bigr)^{2r}$ be Jackson's kernel, normalized by $\int_{-\pi}^\pi K=1$. It is an even trigonometric polynomial of degree $r(N-1)\le2n-1$, and $K(\phi)\le CN(1+N|\phi|)^{-2r}$ for $|\phi|\le\pi$~\cite[Ch.~7]{DL93}. Hence $T:=\tilde\Psi*K$ satisfies $T(\theta)=q(\cos\theta)$ for some $q\in\mathcal P_{2n-1}$, and $E(\tilde F)=E(\tilde F-q)$ because the Gauss rule is exact in degree $\le2n-1$. Moreover
\begin{gather*}
\tilde\Psi(\theta)-T(\theta)=-\frac12\int_{-\pi}^\pi\Delta_\phi^2\tilde\Psi(\theta)\,K(\phi)\dd\phi,\\
\Delta_\phi^2\tilde\Psi(\theta):=\tilde\Psi(\theta+\phi)+\tilde\Psi(\theta-\phi)-2\tilde\Psi(\theta).
\end{gather*}
Let $0\le\theta\le\frac\pi2$ and $\tau:=\theta+\frac1n$. For $|\phi|\le\frac\tau2$ we have $|\Delta_\phi^2\tilde\Psi(\theta)|\le\phi^2\max_{|\eta-\theta|\le\tau/2}|\tilde\Psi''(\eta)|\le C\phi^2\tau^{-2\nu_1-2}$; this part contributes at most $C\tau^{-2\nu_1-2}n^{-2}$. For $\frac\tau2<|\phi|\le\frac\pi4$, the points $\theta$ and $\theta\pm\phi$ lie in $[-\frac\pi4,\frac{3\pi}4]$. If $\nu_1\ge0$, then $|\tilde\Psi|\le Cn^{2\nu_1}$ there, and this part contributes at most $Cn^{2\nu_1}(n\tau)^{1-2r}\le C\tau^{-2\nu_1-2}n^{-2}(n\tau)^{3+2\nu_1-2r}\le C\tau^{-2\nu_1-2}n^{-2}$. If $\nu_1<0$, then $|\tilde\Psi(\eta)-\tilde\Psi(0)|\le C|\eta|^{-2\nu_1}$ for $|\eta|\le\frac{3\pi}4$ (integrate $\tilde\Psi'$, or, if $-2\nu_1>1$, use $\tilde\Psi'(0)=0$ and integrate $\tilde\Psi''$ twice), so $|\Delta^2_\phi\tilde\Psi(\theta)|\le C|\phi|^{-2\nu_1}$ because $|\theta|\le2|\phi|$, and this part contributes at most $C\tau^{-2\nu_1}(n\tau)^{1-2r}\le C\tau^{-2\nu_1-2}n^{-2}$. Finally, for $|\phi|>\frac\pi4$ we have $K(\phi)\le CN^{1-2r}$ and $|\Delta^2_\phi\tilde\Psi|\le4\|\tilde\Psi\|_\infty\le Cn^{2\nu^*}$, which contributes $O(n^{-3})$. So
\[
|\tilde\Psi(\theta)-T(\theta)|\le C\bigl(\theta+\tfrac1n\bigr)^{-2\nu_1-2}n^{-2}+Cn^{-3}\qquad(0\le\theta\le\tfrac\pi2),
\]
and similarly near $\pi$.

\emph{Conclusion.} We have $|E(\tilde F-q)|\le\int_0^\pi|\tilde\Psi-T|(\theta)\,V(\cos\theta)\sin\theta\dd\theta+\sum_k\mu_k|\tilde\Psi-T|(\theta_k)$. Since $\theta^{2\nu_1+1}(\theta+\frac1n)^{-2\nu_1-2}$ is at most $(\theta+\frac1n)^{-1}$ if $2\nu_1+1\ge0$, and at most $n(n\theta)^{2\nu_1+1}$ for $\theta\le\frac1n$ and $2\theta^{-1}$ for $\theta\ge\frac1n$ if $2\nu_1+1<0$, the integral over $[0,\frac\pi2]$ is $O(n^{-2}\log n)$. For the sum we use $\mu_k\le Cn^{-1}V(x_k)\varphi(x_k)\le Cn^{-1}\theta_k^{2\nu_1+1}$ and $\theta_k\ge ck/n$ for $\theta_k\le\frac\pi2$: then $\mu_k(\theta_k+\frac1n)^{-2\nu_1-2}n^{-2}\le Cn^{-3}\theta_k^{-1}\le Cn^{-2}k^{-1}$, while $\sum_k\mu_kn^{-3}=O(n^{-3})$. So the sum is $O(n^{-2}\log n)$; the same holds near $\pi$.
\end{proof}

\begin{lemma}\label{lem:lobend}
If $\nu_1>\frac12$ and $\nu_2<\frac52$, then $p_n(1)^2\ge cn^{2\nu_1+1}$ and $\int_{-1}^1(1+t)^2p_n(t)^2\dd t\le Cn^{2\nu_1-1}$.
\end{lemma}

\begin{proof}
By (F2), $K_n(1,1)=1/\lambda_n(1;V)\ge cn^{2\nu_1+2}$. The Gauss rule is exact for $K_n(\cdot,1)^2$, which has degree $2n-2$, and the Christoffel--Darboux formula with $p_n(x_k)=0$ gives $K_n(x_k,1)=a_np_{n-1}(x_k)p_n(1)/(1-x_k)$. Hence
\[
\begin{aligned}
K_n(1,1)&{}=\int_{-1}^1K_n(t,1)^2V(t)\dd t=\sum_k\mu_kK_n(x_k,1)^2\\
&{}=a_n^2p_n(1)^2\sum_k\frac{\mu_kp_{n-1}(x_k)^2}{(1-x_k)^2}.
\end{aligned}
\]
By Lemma~\ref{lem:gjest}(a) and $1-x_k\ge ck^2/n^2$, the last sum is at most $\frac Cn\sum_k\frac{1+x_k}{1-x_k}\le Cn\sum_kk^{-2}\le Cn$, so $p_n(1)^2\ge cn^{2\nu_1+1}$. By (F3), $(1+t)^2p_n(t)^2\le C(\sqrt{1-t}+\frac1n)^{-2\nu_1-1}$ for $0\le t\le1$, whose integral is at most $Cn^{2\nu_1-1}$ because $2\nu_1+1>2$, and $(1+t)^2p_n(t)^2\le C(1+t)^{3/2-\max(\nu_2,0)}$ for $-1\le t\le0$, which is integrable because $\nu_2<\frac52$.
\end{proof}

\begin{lemma}\label{lem:identify}
Let $w$ be as in Theorem~\ref{thm:gaussW}, $f:=(1-x^2)/w$, and $\Phi(s):=\frac1\pi\int_{-1}^1f[s,s,t]\,\varphi(t)^{-1}\dd t$. Then $w\Phi\in L^1(-1,1)$ and $\frac12\int_{-1}^1w\Phi=-\Lambda[w]$.
\end{lemma}

\begin{proof}
Near $1$ we have $f=(1-t)^{\kappa_1}G_1$ with $\kappa_1:=1-a_1\in[0,1)$ and $G_1:=(1+t)^{1-a_2}/h\in C^2[0,1]$, and similarly near $-1$. By Lemma~\ref{lem:gjest}(c) (second choice of $\Phi$), $|\Phi(1-u)|\le Cu^{-a_1-1/2}$ for $0<u\le\frac12$ if $a_1<1$, and $|\Phi(1-u)|\le C$ if $a_1=1$; since $w(1-u)\le Cu^{a_1}$, we get $|w\Phi|\le C(1-|s|)^{-1/2}$, which is integrable. Put $G:=f/\varphi=\varphi/w$. Since $\PV\int_{-1}^1\varphi(t)^{-1}(s-t)^{-1}\dd t=0$ for $|s|<1$, we have $\Hil G(s)=-\int_{-1}^1f[s,t]\,\varphi(t)^{-1}\dd t$, and differentiation under the integral sign, with $\partial_sf[s,t]=f[s,s,t]$, gives $(\Hil G)'=-\pi\Phi$ on $(-1,1)$. Moreover $|f[s,t]|\le C|t-s|^{\kappa_1-1}$ for $s,t\in[0,1]$ (and $|f[s,t]|\le C$ there if $\kappa_1=0$), and $|f[s,t]|\le C$ for $s\ge\frac12$, $t<0$. Hence $|\Hil G(s)|\le C\bigl(1+(1-s)^{\kappa_1-1/2}+\log\frac2{1-s}\bigr)$ for $\frac12\le s<1$. As $w(s)\le C(1-s)^{1-\kappa_1}$ and $|w'(s)|\le C(1-s)^{-\kappa_1}$, we get $w(s)\Hil G(s)\to0$ as $s\to1$ and $w'\Hil G\in L^1$ near $1$; similarly near $-1$. Integrating by parts on $[-1+\varepsilon,1-\varepsilon]$ and letting $\varepsilon\to0$,
\[
\frac12\int_{-1}^1w\Phi=-\frac1{2\pi}\int_{-1}^1w\,(\Hil G)'=\frac1{2\pi}\int_{-1}^1w'\,\Hil G .
\]
It remains to show that $\int w'\,\Hil G=-\int G\,\Hil w'$, with absolutely convergent integrals. Let $\chi:=\mathbf 1_{[0,1]}$ and split $w'=v_1+v_2$ and $G=G_1+G_2$, where $v_1:=\chi w'$, $v_2:=(1-\chi)w'$, $G_1:=\chi G$, $G_2:=(1-\chi)G$, all extended by $0$ outside $[-1,1]$. Near $1$ we have $|w'|\le C(1-x)^{-\kappa_1}$ and $|G|\le C(1-x)^{\kappa_1-1/2}$. Choose $p_1\in(1,\infty)$ with $\kappa_1<\frac1{p_1}<\min(1,\kappa_1+\frac12)$, and let $p_1'$ be the dual exponent. Then $v_1\in L^{p_1}(\mathbb R)$ and $G_1\in L^{p_1'}(\mathbb R)$. By M.~Riesz's theorem~\cite[Ch.~4]{Gr14}, $\Hil$ is bounded on $L^{p_1}(\mathbb R)$ and on $L^{p_1'}(\mathbb R)$, so the identity $\int u\,\Hil v=-\int v\,\Hil u$, valid for $u,v\in C_c^\infty(\mathbb R)$, extends by continuity to $u\in L^{p_1}$, $v\in L^{p_1'}$. Hence $\int v_1\Hil G_1=-\int G_1\Hil v_1$, and likewise $\int v_2\Hil G_2=-\int G_2\Hil v_2$, with an exponent $p_2$ chosen from $\kappa_2$. The mixed pairs need no singular integrals: $v_1$ and $G_2$ are integrable, bounded on $[-\frac12,\frac12]$, and supported on $[0,1]$ and $[-1,0]$, so $\iint|v_1(x)G_2(t)|\,|x-t|^{-1}\dd x\dd t<\infty$ (where $|x-t|<\frac12$ both points lie in $[-\frac12,\frac12]$, and $\int_0^{1/2}\!\int_{-1/2}^0(x-t)^{-1}\dd t\dd x<\infty$). So $\Hil G_2$ and $\Hil v_1$ are given by absolutely convergent integrals on the supports of $v_1$ and $G_2$, and Fubini's theorem gives $\int v_1\Hil G_2=-\int G_2\Hil v_1$; likewise for $v_2$, $G_1$. Adding the four identities gives $\int w'\,\Hil G=-\int G\,\Hil w'$. Hence $\frac12\int w\Phi=-\frac1{2\pi}\int_{-1}^1G\,\Hil w'=-\Lambda[w]$.
\end{proof}

\subsection{Proof of Theorem~\ref{thm:gaussW}}
Let $f:=(1-x^2)/w=(1-x)^{1-a_1}(1+x)^{1-a_2}/h$ and let $\Phi$ be as in Lemma~\ref{lem:identify}. The function $f$ is continuous on $[-1,1]$ and $C^2$ on $(-1,1)$, and near $\pm1$ it has the form required in Lemma~\ref{lem:gjest}(c), with $\kappa=1-a_1$ at $1$ and $\kappa=1-a_2$ at $-1$.

(a) Let $V:=W=w/(1-x^2)$, so that $\nu_i=a_i-1\in(-1,0]$ and $1/W=f$. By Lemma~\ref{lem:gaussid},
\begin{gather*}
n\bigl(I(\mathbf x)-2\bigr)=\sum_{k=1}^nT_k-n\Bigl(2-\sum_{k=1}^n\mu_kf(x_k)\Bigr),\\
T_k:=n\,a_n^2\mu_k^2p_{n-1}(x_k)^2\,\Phi_n(x_k),
\end{gather*}
and the last term tends to $0$ by Lemma~\ref{lem:quaderr}. Fix $\delta\in(0,\frac12]$.

\emph{Endpoint zones.} Let $1-x_k<\delta$ and $u_k:=1-x_k$, so that $u_k\ge cn^{-2}$. By (F2), $n\mu_k\le CW(x_k)\varphi(x_k)\le Cu_k^{a_1-1/2}$; by Lemma~\ref{lem:gjest}(a), $\mu_kp_{n-1}(x_k)^2\le Cu_k/n$; and by Lemma~\ref{lem:gjest}(c), $|\Phi_n(x_k)|\le Cu_k^{-a_1-1/2}$ if $a_1<1$, and $|\Phi_n(x_k)|\le C$ if $a_1=1$. In both cases $|T_k|\le C/n$. By (F1) there are at most $C(n\sqrt\delta+1)$ such $k$, so these terms contribute at most $C(\sqrt\delta+\frac1n)$. The same holds near $-1$.

\emph{Bulk.} The functions $t\mapsto f[s,s,t]$ with $|s|\le1-\delta$ are uniformly bounded and equicontinuous on $[-1,1]$, because $f$ is uniformly continuous on $[-1,1]$ and $C^2$ on $[-1+\frac\delta2,1-\frac\delta2]$. Since $p_n^2W\dd x\to\frac1\pi\varphi^{-1}\dd x$ weakly, $\Phi_n\to\Phi$ uniformly on $[-1+\delta,1-\delta]$. By (F5), (F6) and the weak convergence $\nu_n\to\frac2\pi\varphi\dd x$, whose limit gives no mass to $\pm(1-\delta)$,
\begin{align*}
\sum_{|x_k|\le1-\delta}T_k&=a_n^2\int_{|x|\le1-\delta}n\lambda_n(x;W)\,\Phi_n(x)\dd\nu_n(x)\\
&\to\frac14\int_{|x|\le1-\delta}\pi\varphi W\,\Phi\,\frac2\pi\varphi\dd x=\frac12\int_{|x|\le1-\delta}w\,\Phi\dd x .
\end{align*}
Letting $n\to\infty$ and then $\delta\to0$, and using $w\Phi\in L^1$, we get $n(I(\mathbf x)-2)\to\frac12\int_{-1}^1w\Phi=-\Lambda[w]$ by Lemma~\ref{lem:identify}.

(b) Let $V:=\hat w=(1-x^2)w$, so that $\nu_i=a_i+1\in(1,2]$, and let $m,y_k,\hat\mu_k,q_j,\hat a_j$ be as in Lemma~\ref{lem:lobid}, whose function $g=(1-x^2)/w$ is $f$. By Lemma~\ref{lem:lobid},
\[
n\bigl(I(\mathbf x)-2\bigr)=\sum_{k=1}^m\hat T_k-n\Bigl(2-\sum_{k=1}^m\frac{\hat\mu_k}{\hat w(y_k)}\Bigr)+n\int_{-1}^1\Bigl(\frac{(1+t)^2}{4q_m(1)^2}+\frac{(1-t)^2}{4q_m(-1)^2}\Bigr)q_m^2\dd t,
\]
with $\hat T_k:=n\,\hat a_m^2\hat\mu_k^2q_{m-1}(y_k)^2(1-y_k^2)^{-2}\,\hat\Phi_m(y_k)$. The second term tends to $0$ by Lemma~\ref{lem:quaderr}, and the third is $O(1/n)$ by Lemma~\ref{lem:lobend}, applied at both endpoints ($\frac12<\nu_i\le2<\frac52$). In the endpoint zone $1-y_k<\delta$, with $u_k:=1-y_k$, we have $n\hat\mu_k\le C\hat w(y_k)\varphi(y_k)\le Cu_k^{a_1+3/2}$, $\hat\mu_kq_{m-1}(y_k)^2\le Cu_k/n$, $(1-y_k^2)^{-2}\le Cu_k^{-2}$, and $|\hat\Phi_m(y_k)|\le Cu_k^{-a_1-1/2}$ if $a_1<1$ and $|\hat\Phi_m(y_k)|\le C$ if $a_1=1$. So again $|\hat T_k|\le C/n$, and the zone contributes at most $C(\sqrt\delta+\frac1n)$; the same holds near $-1$. In the bulk, $n\lambda_m(x;\hat w)\to\pi\varphi^3w$ uniformly on $[-1+\delta,1-\delta]$ by (F6), and as in~(a)
\[
\sum_{|y_k|\le1-\delta}\hat T_k\to\frac14\int_{|x|\le1-\delta}\pi\varphi^3w\,\Phi\,\varphi^{-4}\,\frac2\pi\varphi\dd x=\frac12\int_{|x|\le1-\delta}w\,\Phi\dd x .
\]
We conclude as in~(a).

Finally, $w=w_0r$ with $w_0=(1-x^2)^{1/4}$ and $r=(1-x)^{a_1-1/4}(1+x)^{a_2-1/4}h$, where $a_i-\frac14\in(-\frac14,\frac34]$. So Proposition~\ref{prop:groundstate} gives $\Lambda[w]\le\cstar$, with equality if and only if $r$ is constant, that is, if and only if $a_1=a_2=\frac14$ and $h$ is constant. \qed
\section{The function $c$: proof of Proposition~\ref{prop:c}}\label{sec:c}

Write $a=\alpha-1$, so that $c=2\,\Gamma(1+a)\Gamma(\frac32-a)/(\Gamma(1-a)\Gamma(\frac12+a))$. For $a\in(-\frac12,1)$ all four Gamma arguments lie in $(0,\infty)$, so $c$ is real-analytic and positive there. The substitution $a\mapsto\frac12-a$ permutes the arguments $(1+a,\frac32-a)$ and $(1-a,\frac12+a)$ in pairs, so $c(\alpha)=c(\frac52-\alpha)$. Moreover
\[
\frac{\dd^2}{\dd a^2}\log c=\psi'(1+a)-\psi'(\tfrac12+a)+\psi'(\tfrac32-a)-\psi'(1-a)<0,
\]
since the trigamma function $\psi'$ is strictly decreasing on $(0,\infty)$. At $a=0$ we get $c=2\Gamma(\frac32)/\Gamma(\frac12)=1$, and by symmetry $c=1$ at $a=\frac12$. Since $\log c$ is strictly concave and vanishes at $a=0$ and $a=\frac12$, it is positive exactly on $(0,\frac12)$. Being strictly concave and symmetric about $a=\frac14$, it attains its maximum there, where $c=2\Gamma(\frac54)^2/\Gamma(\frac34)^2$. Using $\Gamma(\frac54)=\frac14\Gamma(\frac14)$ and $\Gamma(\frac14)\Gamma(\frac34)=\pi\sqrt2$ we obtain $\Gamma(\frac14)^4/(16\pi^2)$. The remaining expressions in \eqref{eq:cstar} follow from $\varpi=\Gamma(\frac14)^2/(2\sqrt{2\pi})$ and Gauss's identity $\varpi/\pi=1/\agm(1,\sqrt2)$. The numerical value was computed from the AGM to 40 digits. \qed

The extreme cases are also informative: $c(\alpha)\to0$ as $\alpha\to2^-$ or $\alpha\to\frac12^+$, and $c$ is maximal for the weight $(1-x^2)^{1/4}$, exactly halfway between the Legendre weight ($\alpha=1$) and the Chebyshev weight of the second kind ($\alpha=\frac32$), the two weights for which $c=1$.

\section{The Christoffel function and a minorant for $I$}\label{sec:lower}

Throughout this section $n\ge3$, $\mathcal P_{n-1}$ denotes the polynomials of degree at most $n-1$, $K_n(x):=\sum_{k=0}^{n-1}(k+\frac12)P_k(x)^2$, and $\lambda_n:=1/K_n$. Since $\{\sqrt{k+1/2}\,P_k\}$ is orthonormal on $[-1,1]$, $\lambda_n$ is the Christoffel function of the Legendre weight~\cite[\S3.1]{Sz}:
\begin{equation}\label{eq:christoffel-extremal}
\lambda_n(y)=\min\Bigl\{\int_{-1}^1q^2\dd x:\ q\in\mathcal P_{n-1},\ q(y)=1\Bigr\}.
\end{equation}

\begin{lemma}\label{lem:minorant}
For all distinct nodes $x_1,\dots,x_n\in[-1,1]$, $I(\mathbf x)\ge\sum_{k=1}^n\lambda_n(x_k)$.
\end{lemma}
\begin{proof}
$\ell_k\in\mathcal P_{n-1}$ and $\ell_k(x_k)=1$, so $\int\ell_k^2\ge\lambda_n(x_k)$ by \eqref{eq:christoffel-extremal}.
\end{proof}
\begin{lemma}\label{lem:legendre-christoffel}
Let $z_1<\dots<z_{n-1}$ be the zeros of $P_n'$ and $f_2<\dots<f_{n-1}$ the zeros of $P_{n-1}'$. Put $f_1=z_0=-1$ and $f_n=z_n=1$, so that $f_1,\dots,f_n$ are Fej\'er's nodes.
\begin{enumerate}
\item[(a)] $K_n=\frac12\bigl(n^2P_{n-1}^2+(1-x^2)P_{n-1}'^2\bigr)$ and $K_n'=P_{n-1}'\,P_n'$.
\item[(b)] $z_{j-1}\le f_j\le z_j$ for $1\le j\le n$. On each cell $C_j:=[z_{j-1},z_j]$ the function $\lambda_n$ is nonincreasing on $[z_{j-1},f_j]$ and nondecreasing on $[f_j,z_j]$. In particular $\min_{C_j}\lambda_n=\lambda_n(f_j)$.
\item[(c)] $\lambda_n(f_j)=\frac{n-1}{n}\,w_j$, where $w_1,\dots,w_n$ are the weights of the $n$-point Gauss--Lobatto--Legendre rule. Hence $\sum_{j=1}^n\lambda_n(f_j)=2-\frac2n$.
\item[(d)] The total variation of $\lambda_n$ on $[-1,1]$ equals $V_n=4(2n-1)/n^2$.
\end{enumerate}
\end{lemma}
\begin{proof}
(a) The confluent Christoffel--Darboux formula~\cite[\S3.2]{Sz} reads $\sum_{k<n}(2k+1)P_k^2=n\,(P_n'P_{n-1}-P_{n-1}'P_n)$ for Legendre polynomials. Insert the classical relations $P_n=xP_{n-1}-\frac1n(1-x^2)P_{n-1}'$ and $P_n'=xP_{n-1}'+nP_{n-1}$~\cite[\S18.9]{DLMF}; this gives the formula for $K_n$. Differentiate it and use Legendre's equation $(1-x^2)P_{n-1}''=2xP_{n-1}'-n(n-1)P_{n-1}$. This gives $K_n'=P_{n-1}'\,(nP_{n-1}+xP_{n-1}')=P_{n-1}'P_n'$.

(b) By~\cite[(4.21.7)]{Sz}, $P_{n-1}'$ and $P_n'$ are positive multiples of $P^{(1,1)}_{n-2}$ and $P^{(1,1)}_{n-1}$, which are consecutive orthogonal polynomials. Hence their zeros strictly interlace~\cite[Thm.~3.3.2]{Sz}: $z_1<f_2<z_2<\dots<f_{n-1}<z_{n-1}$. Both derivatives have positive leading coefficients, so $K_n'>0$ on $(z_{n-1},1)$. Moreover $K_n'$ changes sign at each of its $2n-3$ simple zeros $z_1<f_2<\dots<f_{n-1}<z_{n-1}$. Hence $K_n$ increases on $[z_{n-1},1]$, decreases on $[f_{n-1},z_{n-1}]$, increases on $[z_{n-2},f_{n-1}]$, and so on, and $K_n$ decreases on $[-1,z_1]$. Since $\lambda_n=1/K_n$, this proves (b).

(c) At an interior $f_j$ we have $P_{n-1}'(f_j)=0$, so $K_n(f_j)=\frac{n^2}{2}P_{n-1}(f_j)^2$ by (a); also $K_n(\pm1)=n^2/2$. The $n$-point Gauss--Lobatto--Legendre rule has nodes $f_j$ and weights $w_j=2/(n(n-1)P_{n-1}(f_j)^2)$, including $j\in\{1,n\}$~\cite[25.4.32]{AS}. These weights sum to $2$. Hence $\lambda_n(f_j)=2/(n^2P_{n-1}(f_j)^2)=\frac{n-1}{n}w_j$.

(d) Apply (a) with $n+1$ in place of $n$ at a zero $z_j$ of $P_n'$: $K_{n+1}(z_j)=\frac{(n+1)^2}{2}P_n(z_j)^2$. Hence $K_n(z_j)=K_{n+1}(z_j)-(n+\frac12)P_n(z_j)^2=\frac{n^2}{2}P_n(z_j)^2$ and $\lambda_n(z_j)=\frac{n+1}{n}w_j'$. Here $w_j'=2/(n(n+1)P_n(z_j)^2)$ are the interior weights of the $(n+1)$-point Gauss--Lobatto--Legendre rule; they sum to $2-\frac{4}{n(n+1)}$. By (b), $\lambda_n$ is monotone between consecutive points of $f_1<z_1<f_2<\dots<z_{n-1}<f_n$. Therefore
\begin{align*}
V_n&=2\sum_{j=1}^{n-1}\lambda_n(z_j)-2\sum_{j=1}^n\lambda_n(f_j)+\lambda_n(-1)+\lambda_n(1)\\
&=2\Bigl(\frac{2(n+1)}{n}-\frac4{n^2}\Bigr)-2\Bigl(2-\frac2n\Bigr)+\frac4{n^2}=\frac{4(2n-1)}{n^2}.\qedhere
\end{align*}
\end{proof}
\section{An unconditional lower bound}\label{sec:uncond}
In this section we prove Theorem~\ref{thm:uncond}. Throughout, $n\ge3$,
\[
m:=n-1,\qquad N:=m+\tfrac12=n-\tfrac12,\qquad P:=P_m ,
\]
$p(y)=(p_0(y),\dots,p_{n-1}(y))^{\mathsf T}$ is the vector of orthonormal Legendre polynomials, $K_n(y):=K_n(y,y)=|p(y)|^2$ and $\lambda_n=1/K_n$, as in Section~\ref{sec:lower}. For a node system $\mathbf x$ let $c_k\in\mathbb R^n$ be the coefficient vector of $\ell_k$, so that $\ell_k=c_k^{\mathsf T}p$, $\int_{-1}^1\ell_j\ell_k=c_j^{\mathsf T}c_k$ and $I(\mathbf x)=\sum_k|c_k|^2$.
\subsection{A duality principle}
\begin{lemma}\label{lem:dual}
Let $Y$ be a real $n\times n$ matrix and $\delta\ge0$, and suppose that
\begin{equation}\label{eq:dualhyp}
|Yp(y)|^2\le\lambda_n(y)+\delta\qquad(-1\le y\le1).
\end{equation}
Then $I(\mathbf x)\ge\operatorname{tr}Y-\frac{n\delta}{2}$ for every system $\mathbf x$ of $n$ distinct nodes in $[-1,1]$.
\end{lemma}
\begin{proof}
Interpolating $p_j$ at the nodes gives $p_j=\sum_kp_j(x_k)\ell_k$, that is, $e_j=\sum_kp_j(x_k)c_k$ for every unit vector $e_j$. Hence $\sum_kc_k\,p(x_k)^{\mathsf T}=\mathrm{Id}$, and transposing, $\sum_kp(x_k)\,c_k^{\mathsf T}=\mathrm{Id}$. By the Cauchy--Schwarz inequality, \eqref{eq:dualhyp} and Lemma~\ref{lem:minorant},
\begin{align*}
\operatorname{tr}Y&=\sum_{k=1}^nc_k^{\mathsf T}\,Y\,p(x_k)\le\Bigl(\sum_k|c_k|^2\Bigr)^{1/2}\Bigl(\sum_k|Yp(x_k)|^2\Bigr)^{1/2}\\
&\le I^{1/2}\Bigl(\sum_k\lambda_n(x_k)+n\delta\Bigr)^{1/2}\le I^{1/2}(I+n\delta)^{1/2}.
\end{align*}
Finally $I^{1/2}(I+n\delta)^{1/2}\le I+\frac{n\delta}2$.
\end{proof}
Note that \eqref{eq:dualhyp} only asks for an \emph{additive} error $\delta=O(n^{-2})$; since $\lambda_n\ge2/n^2$, this allows $|Yp|^2$ to exceed $\lambda_n$ by a bounded factor near $\pm1$, where $\lambda_n$ is of order $n^{-2}$. 
\subsection{A certificate built on Fej\'er's nodes}

Let $f_1<\dots<f_n$ be Fej\'er's nodes, $\ell_k$ their fundamental polynomials with coefficient vectors $c_k$, and $w_k$ the weights of the $n$-point Gauss--Lobatto--Legendre rule. Put $\omega(y):=(1-y^2)P'(y)$; its zeros are exactly the $f_k$. We use three classical facts:
\begin{equation}\label{eq:facts}
\begin{gathered}
\omega'=-mn\,P,\qquad w_k=\frac{2}{mn\,P(f_k)^2}\ \ (1\le k\le n),\\
\text{the rule }\textstyle\sum_kw_kq(f_k)\text{ is exact for }\deg q\le2n-3 .
\end{gathered}
\end{equation}
The first is Legendre's differential equation $((1-y^2)P')'=-m(m+1)P$; for the other two see~\cite[25.4.32]{AS}.

Let $\kappa_k$ be the leading coefficient (of $y^{n-1}$) of $\ell_k$. The product $\ell_j\ell_k$ has degree $2n-2$, and the quadrature error vanishes in degree $\le2n-3$, so
\begin{equation}\label{eq:gram}
\int_{-1}^1\ell_j\ell_k=w_j\,\delta_{jk}+E\,\kappa_j\kappa_k,\qquad E:=\int_{-1}^1y^{2n-2}\dd y-\sum_iw_if_i^{2n-2}.
\end{equation}
Since $\ell_k=\omega/((y-f_k)\omega'(f_k))$, we have $\kappa_k=\kappa/\omega'(f_k)$, where $\kappa$ is the leading coefficient of $\omega$. By \eqref{eq:facts}, $\kappa_k^2=\kappa^2w_k/(2mn)$, so $E\kappa_k^2=-\vartheta w_k$ for a constant $\vartheta$. Summing $\int\ell_k^2=(1-\vartheta)w_k$ over $k$ and comparing with $I(X_n(1))=2-\frac2{2n-1}$ (Remark~\ref{rem:fejer}) gives $\vartheta=\frac1{2n-1}$. In particular $E<0$, and
\begin{equation}\label{eq:normlk}
\int_{-1}^1\ell_k^2=\Bigl(1-\frac1{2n-1}\Bigr)w_k\qquad(1\le k\le n).
\end{equation}

\begin{definition}\label{def:cert}
Put $a_k:=\frac\pi2\sqrt{mn}\,\sqrt{1-f_k^2}\,P(f_k)^2$ (so $a_1=a_n=0$) and $Y_n:=\sum_{k=1}^na_k\,c_kc_k^{\mathsf T}$.
\end{definition}
\begin{lemma}\label{lem:cert}
\textup{(a)} $\displaystyle\operatorname{tr}Y_n=\Bigl(1-\frac1{2n-1}\Bigr)\frac{\pi}{\sqrt{mn}}\sum_{k=1}^n\sqrt{1-f_k^2}$.

\textup{(b)} For $-1\le y\le1$ we have $|Y_np(y)|^2\le M_n(y)$, where
\begin{equation}\label{eq:Mn}
\begin{aligned}
M_n(y)&{}:=\frac{\pi^2(1-y^2)}{2}\Bigl[P(y)^2-\frac{2y\,P(y)P'(y)}{mn}\\
&\quad{}+\frac{(m^2-1)(1-y^2)P'(y)^2}{m^2n^2}\Bigr].
\end{aligned}
\end{equation}
\end{lemma}
\begin{proof}
(a) By \eqref{eq:normlk}, $\operatorname{tr}Y_n=\sum_ka_k|c_k|^2=(1-\frac1{2n-1})\sum_ka_kw_k$, and $a_kw_k=\pi\sqrt{1-f_k^2}/\sqrt{mn}$ by \eqref{eq:facts}.

(b) We have $Y_np(y)=\sum_ka_k\ell_k(y)c_k$, so by \eqref{eq:gram} and $E<0$,
\[
|Y_np(y)|^2=\sum_ka_k^2w_k\,\ell_k(y)^2+E\Bigl(\sum_ka_k\kappa_k\ell_k(y)\Bigr)^2\le\sum_ka_k^2w_k\,\ell_k(y)^2 .
\]
By \eqref{eq:facts}, $\omega'(f_k)=-mnP(f_k)$, so $a_k^2w_k\ell_k(y)^2=\frac{\pi^2}{2m^2n^2}(1-f_k^2)\,\omega(y)^2/(y-f_k)^2$. The terms $k=1,n$ vanish, and the remaining $f_k$ are the $m-1$ zeros of $r:=P'$. Write $1-f_k^2=(1-y^2)+2y(y-f_k)-(y-f_k)^2$ and use $\sum_k(y-f_k)^{-1}=r'/r$ and $\sum_k(y-f_k)^{-2}=(r'^2-rr'')/r^2$. Since $\omega=(1-y^2)r$, this gives
\[
\begin{aligned}
\sum_ka_k^2w_k\ell_k(y)^2&{}=\frac{\pi^2(1-y^2)^2}{2m^2n^2}\Bigl[(1-y^2)\bigl(P''^2-P'P'''\bigr)\\
&\quad{}+2yP'P''-(m-1)P'^2\Bigr].
\end{aligned}
\]
Legendre's equation $(1-y^2)P''=2yP'-mnP$ and its derivative $(1-y^2)P'''=4yP''+(2-mn)P'$ turn the bracket into $(1-y^2)P''^2-2yP'P''+(m^2-1)P'^2$. Multiplying by $1-y^2$ and inserting $(1-y^2)P''=2yP'-mnP$ once more,
\[
\begin{aligned}
(1-y^2)\bigl[(1-y^2)P''^2-2yP'P''\bigr]&{}=(2yP'-mnP)^2-2yP'(2yP'-mnP)\\
&{}=m^2n^2P^2-2mn\,yPP' .
\end{aligned}
\]
Collecting terms gives \eqref{eq:Mn}.
\end{proof}
\subsection{The key inequality}

For odd $m$ put $\varepsilon_m:=\frac{1}{4(N-1)(N^2+\frac14)}$, and put $\varepsilon_m:=0$ for even $m$. Let
\[
\begin{aligned}
\beta_n&{}:=\max\Bigl\{\frac{\pi n}{N}\bigl(1+(2N+1)\varepsilon_m\bigr),\ \pi(1+\varepsilon_m)\Bigl(1\\
&\quad{}+\frac1{m(n+1)}\Bigr),\ \frac{\pi^2n^2}{8N^2}\Bigl(2+\frac{m^2}{16N^2}\Bigr)-2\Bigr\}.
\end{aligned}
\]
One checks directly that $\beta_n<3.83$ for all $n\ge3$ (the maximum $3.820$ occurs at $n=4$), and $\beta_n=\pi+O(1/n)$.

\begin{lemma}\label{lem:key}
For $n\ge3$ and $-1\le y\le1$ we have $M_n(y)\le\lambda_n(y)+\beta_n/n^2$.
\end{lemma}
\begin{proof}
Both sides are even in $y$ (note that $yPP'$ is even), so we may assume $y=\cos\theta$ with $0\le\theta\le\frac\pi2$. Write $s=\sin\theta$, $c=\cos\theta$, and
\[
X:=nP(\cos\theta),\qquad Z:=\frac{\dd}{\dd\theta}P(\cos\theta)=-sP'(\cos\theta).
\]
Then $\lambda_n=2/(X^2+Z^2)$ by Lemma~\ref{lem:legendre-christoffel}(a), and \eqref{eq:Mn} reads
\begin{equation}\label{eq:MnXZ}
M_n=\frac{\pi^2s^2}{2n^2}\Bigl[X^2+\frac{2c}{ms}XZ+\Bigl(1-\frac1{m^2}\Bigr)Z^2\Bigr].
\end{equation}

\emph{Endpoint zone $Ns<\frac12$.} Here $|P|\le1$ and $|P'|\le P'(1)=\frac{mn}2$, so $|X|\le n$, $|Z|\le\frac{smn}2$, and the bracket in \eqref{eq:MnXZ} is at most $2n^2+\frac{s^2m^2n^2}4$. Hence $M_n<\frac{\pi^2}{8N^2}(2+\frac{m^2}{16N^2})$. By Lemma~\ref{lem:legendre-christoffel}(b),(c) and $|P(f_j)|\le1$, $\lambda_n\ge\frac{n-1}{n}\min_jw_j=\frac2{n^2}$. So $n^2(M_n-\lambda_n)$ is less than the third entry in the definition of $\beta_n$.

\emph{Bulk zone $Ns\ge\frac12$.} Let $u(\theta):=s^{1/2}P(\cos\theta)$. It satisfies $u''+Qu=0$ with $Q:=N^2+\frac{1}{4s^2}$~\cite[(4.24.2)]{Sz}. The Sonine--P\'olya function $S:=u^2+u'^2/Q$ satisfies $S'=-u'^2Q'/Q^2\ge0$ on $(0,\frac\pi2]$, so $S\le S^*:=S(\frac\pi2)$ there~\cite[Thm.~7.31.1]{Sz}. For even $m$, $S^*=P_m(0)^2=\bigl(\binom{m}{m/2}2^{-m}\bigr)^2<\frac{2}{\pi N}$ by Kazarinoff's inequality $\binom{2k}{k}4^{-k}<(\pi(k+\frac14))^{-1/2}$~\cite{Ka56}. For odd $m$, $S^*=P_m'(0)^2/(N^2+\frac14)=m^2P_{m-1}(0)^2/(N^2+\frac14)$, and the same inequality gives $S^*<\frac{2}{\pi N}(1+\varepsilon_m)$. So in both cases
\begin{equation}\label{eq:Sstar}
u^2\le S\le S^*\le\frac{2(1+\varepsilon_m)}{\pi N}.
\end{equation}
Now $X=ns^{-1/2}u$ and $Z=s^{-1/2}\bigl(u'-\frac{c}{2s}u\bigr)$. Put
\[
\rho:=\frac{\pi s}{2n}(X^2+Z^2)=\frac{\pi}{2n}\Bigl[n^2u^2+\Bigl(u'-\frac{c}{2s}u\Bigr)^2\Bigr],
\]
so that $\lambda_n=\pi s/(n\rho)$. Dropping the term $-Z^2/m^2$ in \eqref{eq:MnXZ} and using $sXZ=nu(u'-\frac c{2s}u)$, we get
\[
\frac{M_n}{\lambda_n}\le\rho^2+\frac{\pi c\rho}{ms}\Bigl(uu'-\frac{c}{2s}u^2\Bigr).
\]
Since $\beta_n/n^2=\lambda_n\cdot\beta_n\rho/(\pi ns)$, this gives $M_n-\lambda_n-\beta_n/n^2\le\lambda_n(\rho G-1)$ with $G:=\rho+\frac{\pi c}{ms}(uu'-\frac c{2s}u^2)-\frac{\beta_n}{\pi ns}$, so it suffices to show that $\rho G\le1$. As $\rho>0$, this holds if $G\le0$. If $G>0$, it holds as soon as $\rho+G\le2$, because $\rho G\le(\frac{\rho+G}2)^2$. Expanding the square in $\rho$,
\[
\rho+G=\frac\pi n\bigl(n^2u^2+u'^2\bigr)+\frac{\pi}{mn}\,\frac cs\,uu'-\frac{\pi(n+1)}{4mn}\Bigl(\frac cs\Bigr)^2u^2-\frac{\beta_n}{\pi ns}.
\]
By $ab\le\frac{n+1}4a^2+\frac{b^2}{n+1}$ with $a=\frac csu$ and $b=u'$, the middle two terms together are at most $\frac{\pi}{mn(n+1)}u'^2$. With $\kappa_1:=1+\frac1{m(n+1)}$ we get $\rho+G\le\frac\pi n(n^2u^2+\kappa_1u'^2)-\frac{\beta_n}{\pi ns}$. Since $u'^2=Q(S-u^2)\le Q(S^*-u^2)$ and $0\le u^2\le S^*$,
\[
n^2u^2+\kappa_1u'^2\le\kappa_1QS^*+(n^2-\kappa_1Q)u^2\le S^*\max(n^2,\kappa_1Q).
\]
If $n^2\ge\kappa_1Q$, then by \eqref{eq:Sstar} and $s\le1$,
\[
\rho+G\le\frac{2(1+\varepsilon_m)n}{N}-\frac{\beta_n}{\pi n}=2+2\varepsilon_m+\frac{1+\varepsilon_m}{N}-\frac{\beta_n}{\pi n}\le2,
\]
by the first entry in the definition of $\beta_n$. If $n^2<\kappa_1Q=\kappa_1(N^2+\frac1{4s^2})$, then
\[
\rho+G\le\frac{2(1+\varepsilon_m)\kappa_1N}{n}+\frac{(1+\varepsilon_m)\kappa_1}{2nNs^2}-\frac{\beta_n}{\pi ns}\le2,
\]
because $(1+\varepsilon_m)\kappa_1N<n$ for all $n\ge3$, and because $\frac{(1+\varepsilon_m)\kappa_1}{2Ns}\le(1+\varepsilon_m)\kappa_1\le\beta_n/\pi$ when $Ns\ge\frac12$.
\end{proof}
\subsection{The trace}
\begin{lemma}\label{lem:trace}
Let $0<\varphi_1<\dots<\varphi_{m-1}<\pi$ be the zeros of $\theta\mapsto P'(\cos\theta)$, so that $\{f_2,\dots,f_{n-1}\}=\{\cos\varphi_k\}$. Then
\begin{gather*}
\varphi_k>\frac{j_{1,k}}{N}\quad(1\le k\le m-1)\\
\text{and}\qquad\varphi_{k+1}-\varphi_k>\frac\pi N\quad(1\le k\le m-2),
\end{gather*}
where $j_{1,k}$ is the $k$-th positive zero of the Bessel function $J_1$. Consequently, with $j_{1,1}=3.8317\ldots$,
\begin{equation}\label{eq:sinsum}
\begin{aligned}
\sum_{k=1}^n\sqrt{1-f_k^2}&{}=\sum_{k=1}^{m-1}\sin\varphi_k\ \ge\ \frac{2N}{\pi}-\Bigl(\frac52-\frac{2j_{1,1}}{\pi}\Bigr)-\frac{(j_{1,1}-\frac\pi2)^2}{\pi N}\\
&{}\ge\ \frac{2N}\pi-0.061-\frac{1.63}N\qquad(n\ge4),
\end{aligned}
\end{equation}
and $\sum_k\sqrt{1-f_k^2}\ge\frac{2N}\pi-O\bigl(\frac{\log N}{N}\bigr)$ as $n\to\infty$.
\end{lemma}
\begin{proof}
Since $P'$ is a constant multiple of $P^{(1,1)}_{m-1}$, the function $v(\theta):=(\sin\theta)^{3/2}P'(\cos\theta)$ satisfies $v''+q_vv=0$ with $q_v:=N^2-\frac{3}{4\sin^2\theta}$~\cite[(4.24.2)]{Sz}.
For the spacing, let $\varphi_k<\varphi_{k+1}$ be consecutive zeros, with $v>0$ between them, say, and suppose that $\varphi_{k+1}\le\varphi_k+\pi/N$. Let $z(\theta)=\sin(N(\theta-\varphi_k))$. Then $z\ge0$ on $[\varphi_k,\varphi_{k+1}]$, $z''+N^2z=0$ and $N^2>q_v$. The Wronskian $W=v'z-vz'$ satisfies $W'=(N^2-q_v)vz>0$ on $(\varphi_k,\varphi_{k+1})$ and $W(\varphi_k)=0$. Hence $W(\varphi_{k+1})=v'(\varphi_{k+1})z(\varphi_{k+1})>0$, which contradicts $v'(\varphi_{k+1})\le0\le z(\varphi_{k+1})$.

For the first zero, compare with $w(\theta):=\theta^{1/2}J_1(N\theta)$. It satisfies $w''+q_ww=0$ with $q_w=N^2-\frac{3}{4\theta^2}>q_v$, because $\sin\theta<\theta$. Both $v$ and $w$ behave like constant multiples of $\theta^{3/2}$ as $\theta\to0^+$, so $W=v'w-vw'$ tends to $0$ there. If $w$ had no zero in $(0,\varphi_1)$, then $W'=(q_w-q_v)vw>0$ on $(0,\varphi_1)$ would give $W(\varphi_1)>0$, whereas $W(\varphi_1)=v'(\varphi_1)w(\varphi_1)\le0$. Hence $\varphi_1>j_{1,1}/N$. In the same way, if $w$ had no zero in some $(\varphi_k,\varphi_{k+1})$, then $W(\varphi_k)=v'(\varphi_k)w(\varphi_k)\ge0$ and $W'>0$ would contradict $W(\varphi_{k+1})=v'(\varphi_{k+1})w(\varphi_{k+1})\le0$ (with signs chosen so that $v,w>0$ inside). So $w$ has a zero in each of these intervals. So $w$ has at least $k$ zeros in $(0,\varphi_k)$, which means $\varphi_k>j_{1,k}/N$.

For \eqref{eq:sinsum}, note that $\varphi_{m-k}=\pi-\varphi_k$, and that $\varphi_{m/2}=\frac\pi2$ when $m$ is even. Let $K=\lfloor\frac{m-1}2\rfloor$. For $k\le K$ we have $(j_{1,1}+(k-1)\pi)/N<\varphi_k<\frac\pi2$, and $\sin$ is increasing on $[0,\frac\pi2]$ and concave on $[0,\pi]$. Put $h=\pi/N$ and $a=j_{1,1}/N$. Then $\sin(a+ih)\ge\frac1h\int_{a+(i-\frac12)h}^{a+(i+\frac12)h}\sin$, and therefore
\[
\sum_{k=1}^{m-1}\sin\varphi_k\ge\frac{2N}\pi\Bigl[\cos\frac{j_{1,1}-\frac\pi2}{N}-\cos\frac{j_{1,1}+(K-\frac12)\pi}{N}\Bigr]+\mathbf 1_{m\ \mathrm{even}} .
\]
For odd $m$ we have $\frac{j_{1,1}+(K-\frac12)\pi}{N}=\frac\pi2-\frac{5\pi/4-j_{1,1}}{N}$, and for even $m$ it equals $\frac\pi2-\frac{7\pi/4-j_{1,1}}{N}$. With $\cos x\ge1-\frac{x^2}2$ and $\cos(\frac\pi2-x)\le x$, both cases give \eqref{eq:sinsum}. The asymptotic statement follows in the same way from $\varphi_k>j_{1,k}/N$ and McMahon's expansion $j_{1,k}=(k+\frac14)\pi+O(1/k)$~\cite[10.21.19]{DLMF}.
\end{proof}
\subsection{Proof of Theorem~\ref{thm:uncond}}\label{subsec:proofa}

By Lemmas~\ref{lem:cert}(b) and~\ref{lem:key}, the matrix $Y_n$ satisfies \eqref{eq:dualhyp} with $\delta=\beta_n/n^2$. Lemma~\ref{lem:dual} then gives, for every node system,
\begin{equation}\label{eq:final}
I(\mathbf x)\ \ge\ \operatorname{tr}Y_n-\frac{\beta_n}{2n}.
\end{equation}
For $n=3$, Fej\'er's nodes are $-1,0,1$, so $\operatorname{tr}Y_3=\frac45\cdot\frac{\pi}{\sqrt6}=1.0260\ldots$ and $\beta_3=\frac{6\pi}5$; hence $I>2-4.81/3$. For $n\ge4$ we use Lemma~\ref{lem:cert}(a), $\sqrt{mn}<N$ and \eqref{eq:sinsum}:
\[
\operatorname{tr}Y_n\ge\Bigl(1-\frac1{2N}\Bigr)\Bigl(2-\frac{0.061\pi}{N}-\frac{1.63\pi}{N^2}\Bigr)\ge2-\frac{1.192}{N}-\frac{5.03}{N^2},
\]
so $n(2-\operatorname{tr}Y_n)\le\frac nN(1.192+\frac{5.03}N)\le3.01$. With $\beta_n<3.83$ this gives $I>2-4.93/n$. This proves Theorem~\ref{thm:uncond}. \qed

\section{The remainder, and regularity of competitive node systems}\label{sec:remarks}
\subsection{A self-certification inequality}\label{subsec:selfcert}
By Lemma~\ref{lem:minorant}, $\sum_k\lambda_n(x_k)\le I(\mathbf x)$ for every node system $\mathbf x$. The exact version of this inequality is an identity: with $\mathsf K:=(K_n(x_i,x_j))_{i,j}$, $\mathsf D:=\operatorname{diag}\mathsf K$ and $\mathsf A:=\mathsf D^{-1/2}\mathsf K\mathsf D^{-1/2}-\mathrm{Id}$ (so that $\operatorname{diag}\mathsf A=0$),
\begin{equation}\label{eq:remainder}
I(\mathbf x)=\operatorname{tr}\mathsf K^{-1}=\sum_k\lambda_n(x_k)+\operatorname{tr}\bigl[\mathsf D^{-1}\mathsf A^2(\mathrm{Id}+\mathsf A)^{-1}\bigr],
\end{equation}
which follows from $(\mathrm{Id}+\mathsf A)^{-1}=\mathrm{Id}-\mathsf A+\mathsf A^2(\mathrm{Id}+\mathsf A)^{-1}$. For a node system $\mathbf x^0$ let $c^0_k$ be the coefficient vectors of its fundamental polynomials $\ell^0_k$, and put
\begin{equation}\label{eq:Y0h}
Y^0:=\sum_{k=1}^nc^0_k\,{c^0_k}^{\mathsf T},\qquad h(y):=|Y^0p(y)|^2=\Bigl\|\sum_{k=1}^n\ell^0_k(y)\,\ell^0_k\Bigr\|_{L^2(-1,1)}^2 .
\end{equation}
Thus $Y^0$ is the certificate of Definition~\ref{def:cert} with all weights equal to $1$, built on $\mathbf x^0$ instead of Fej\'er's nodes; in matrix terms $Y^0=(V_0^{\mathsf T}V_0)^{-1}$, where $V_0=(p_j(x^0_k))_{k,j}$.

\begin{proposition}\label{prop:selfcert}
For all node systems $\mathbf x^0$ and $\mathbf x$,
\begin{equation}\label{eq:selfcert}
I(\mathbf x)\ \ge\ 2\,I(\mathbf x^0)-\sum_{k=1}^nh(x_k).
\end{equation}
Moreover $h(x^0_k)=\|\ell^0_k\|_2^2$, so that $\sum_kh(x^0_k)=I(\mathbf x^0)$, and $\partial I/\partial x_k(\mathbf x^0)=-h'(x^0_k)$. In particular, if $\mathbf x^0$ is a critical point of $I$ with respect to its interior nodes, these are critical points of $h$; this applies to computed minimizers, but not to $X_n(\frac54)$, which is not a critical point of $I$ for $n=4$ and in all our computations (see below). Finally, with the transfer matrix $T:=(\ell^0_j(x_k))_{k,j}$, $M:=T^{\mathsf T}T$ and the Gram matrix $B^0:=(\langle\ell^0_j,\ell^0_k\rangle)_{j,k}$,
\begin{equation}\label{eq:transfer}
I(\mathbf x)-\sum_kh(x_k)=\operatorname{tr}\bigl[B^0\bigl(M^{-1}-M\bigr)\bigr].
\end{equation}
\end{proposition}
\begin{proof}
For positive definite $Y$ and $G$, the matrix $(YG^{1/2}-G^{-1/2})(G^{1/2}Y-G^{-1/2})=YGY-2Y+G^{-1}$ is positive semidefinite, so $\operatorname{tr}(Y^2G)+\operatorname{tr}G^{-1}\ge2\operatorname{tr}Y$. Apply this with $Y=Y^0$ and $G=V^{\mathsf T}V$, $V=(p_j(x_k))_{k,j}$: then $\operatorname{tr}(Y^2G)=\sum_kp(x_k)^{\mathsf T}Y^2p(x_k)=\sum_kh(x_k)$, $\operatorname{tr}G^{-1}=\operatorname{tr}(VV^{\mathsf T})^{-1}=I(\mathbf x)$, and $\operatorname{tr}Y^0=\sum_k|c^0_k|^2=I(\mathbf x^0)$. Next, $Y^0p(x^0_k)=(V_0^{\mathsf T}V_0)^{-1}V_0^{\mathsf T}e_k=V_0^{-1}e_k=c^0_k$ (the columns of $V_0^{-1}$ are the $c^0_k$, because $\sum_kc^0_kp(x^0_k)^{\mathsf T}=\mathrm{Id}$), whence $h(x^0_k)=|c^0_k|^2$. For the derivative, $I=\operatorname{tr}(V^{\mathsf T}V)^{-1}$ gives $\partial I/\partial x_k=-\operatorname{tr}\bigl[(V^{\mathsf T}V)^{-2}\,\partial_{x_k}(V^{\mathsf T}V)\bigr]=-2\,p'(x_k)^{\mathsf T}(V^{\mathsf T}V)^{-2}p(x_k)$, which at $\mathbf x=\mathbf x^0$ equals $-2p'(x^0_k)^{\mathsf T}{Y^0}^2p(x^0_k)=-h'(x^0_k)$. Finally $V=TV_0$, so $\sum_kh(x_k)=\operatorname{tr}(V{Y^0}^2V^{\mathsf T})=\operatorname{tr}(TV_0{Y^0}^2V_0^{\mathsf T}T^{\mathsf T})=\operatorname{tr}(TB^0T^{\mathsf T})$, because $V_0{Y^0}^2V_0^{\mathsf T}=(V_0V_0^{\mathsf T})^{-1}=B^0$; and $I(\mathbf x)=\|V^{-1}\|_F^2=\|V_0^{-1}T^{-1}\|_F^2=\operatorname{tr}(T^{-\mathsf T}B^0T^{-1})=\operatorname{tr}(B^0M^{-1})$.
\end{proof}
The explicit configuration $X_n(\frac54)$ is not a critical point of $I$ for $n=4$, and numerically for all $n$ we computed. For $n=4$ it is $\{\pm1,\pm a\}$ with $a^2=\frac2{11}$; with the endpoints fixed, $\dd I/\dd(a^2)$ is a positive multiple of $21a^6+9a^4+3a^2-1$, which equals $-\frac{41}{1331}$ at $a^2=\frac2{11}$, and the symmetric critical point is $a^2=0.185472\ldots$.

The proof of Proposition~\ref{prop:selfcert} gives more than an inequality. With $G=V^{\mathsf T}V$, $V=(p_j(x_k))_{k,j}$,
\begin{equation}\label{eq:Dident}
\begin{gathered}
I(\mathbf x)=2I(\mathbf x^0)-\sum_{k=1}^nh(x_k)+D(\mathbf x;\mathbf x^0),\\
D(\mathbf x;\mathbf x^0):=\bigl\|Y^0G^{1/2}-G^{-1/2}\bigr\|_F^2\ \ge0,
\end{gathered}
\end{equation}
that is, $\sum_kh(x_k)-I(\mathbf x)=2\bigl(I(\mathbf x^0)-I(\mathbf x)\bigr)+D(\mathbf x;\mathbf x^0)$. The term $D(\mathbf x;\mathbf x^0)$ is locally quadratic in $\Delta:=G-G^0$, $G^0=V_0^{\mathsf T}V_0$, but the exact form contains the inverse $G^{-1}$, which depends on $\mathbf x$ (see also Lemma~\ref{lem:remainders}(b)): since $Y^0G-\mathrm{Id}=Y^0\Delta$, exactly $D(\mathbf x;\mathbf x^0)=\operatorname{tr}\bigl({Y^0}^2\Delta G^{-1}\Delta\bigr)=\operatorname{tr}\bigl({G^0}^{-1}\Delta{G^0}^{-1}\Delta{G^0}^{-1}\bigr)+O(\|\Delta\|^3)$.

\subsection{The ground-state form of $\Lambda$}\label{subsec:defect}
Recall the functional $\Lambda$ of~\eqref{eq:Lambda}. By Proposition~\ref{prop:limits}(c), $\Lambda[(1-x^2)^{\alpha-1}]=c(\alpha)$ for $1<\alpha<2$; this is the computation at the end of Section~\ref{subsec:gauss}. In particular $\Lambda[w_0]=c(\frac54)=\cstar$ for $w_0=(1-x^2)^{1/4}$.
\begin{proposition}\label{prop:groundstate}
Let $w_0=(1-x^2)^{1/4}$ and $w=w_0r$, where $r(x)=(1-x)^{\gamma_1}(1+x)^{\gamma_2}R(x)$ with $-\frac14<\gamma_1,\gamma_2<\frac54$ and $R\in C^2[-1,1]$ positive. Then
\begin{equation}\label{eq:groundstate}
\Lambda[w]=\cstar-\frac1{4\pi}\int_{-1}^1\!\!\int_{-1}^1\frac{w_0(x)\,w_0(y)}{(x-y)^2}\,\frac{\bigl(r(x)-r(y)\bigr)^2}{r(x)\,r(y)}\dd x\dd y .
\end{equation}
In particular $\Lambda[w]\le\cstar$, with equality if and only if $r$ is constant.
\end{proposition}
For smooth positive $r$ the identity~\eqref{eq:groundstate} is an instance of the ground state representation for the half-Laplacian~\cite{FS08}.
\begin{proof}
Put $f:=w=w_0r$ and $g:=\sqrt{1-x^2}/w=w_0/r$, both extended by $0$ outside $[-1,1]$, and let $d(x):=1-|x|$. Near $1$ we have $f\asymp d^{a}$ and $g\asymp d^{b}$ with $a:=\frac14+\gamma_1>0$ and $b:=\frac14-\gamma_1>-1$, and near $-1$ the same holds with $\gamma_2$ in place of $\gamma_1$; below, $a$ and $b$ denote the exponents at the endpoint under consideration, and in both cases $a+b=\frac12$. So $f$ is continuous on $\mathbb R$ and $f',g\in L^1$. For $|x|<1$, integration by parts on $[-1,x-\varepsilon]$ and $[x+\varepsilon,1]$, using $f(\pm1)=0$, gives
\[
(\Hil f')(x)=\lim_{\varepsilon\to0}\int_{|t-x|>\varepsilon}\frac{f(x)-f(t)}{(x-t)^2}\dd t\qquad(t\in\mathbb R);
\]
the boundary terms $f(x)/(1\mp x)$ produced at $t=\pm1$ are the contributions of $t\notin[-1,1]$. Splitting at $|t-x|=\frac12d(x)$ and using $|f''|\le Cd^{a-2}$ on $\{|t-x|\le\frac12d(x)\}$, the truncated integrals are bounded by $C\bigl(d(x)^{a-1}+\log\frac2{d(x)}\bigr)$ uniformly in $\varepsilon$, and $g\cdot\bigl(d^{a-1}+\log\frac2d\bigr)\le C\bigl(d^{-\frac12}+d^{b}\log\frac2d\bigr)$ is integrable. By dominated convergence, then exchanging $x$ and $t$ in the absolutely convergent truncated integrals and averaging,
\begin{align*}
2\pi\Lambda[w]&=\int_{-1}^1g\,\Hil f'\dd x=\lim_{\varepsilon\to0}\iint_{|x-t|>\varepsilon}\frac{g(x)\bigl(f(x)-f(t)\bigr)}{(x-t)^2}\dd x\dd t\\
&=\frac12\iint_{\mathbb R^2}\frac{\bigl(f(x)-f(t)\bigr)\bigl(g(x)-g(t)\bigr)}{(x-t)^2}\dd x\dd t .
\end{align*}
For the last equality we used that the symmetric integrand is absolutely integrable. Away from $\pm1$ it is bounded near the diagonal. Near $(1,1)$ (and $(-1,-1)$) we have $f\le Cd^a$, $|f'|\le Cd^{a-1}$, $g\le Cd^b$, $|g'|\le Cd^{b-1}$. Where $|x-t|\le\frac12\max(d(x),d(t))$ the two distances are comparable, the mean value theorem bounds the integrand by $Cd(x)^{a+b-2}=Cd(x)^{-3/2}$, and the set of such $t$ has length at most $2d(x)$; this contributes at most $C\int d(x)^{-1/2}\dd x<\infty$. Where $|x-t|>\frac12\max(d(x),d(t))$ the integrand is at most $C\max(d(x),d(t))^{a-2}\bigl(d(x)^b+d(t)^b\bigr)$, and $\int_0^\delta\!\int_0^v v^{a-2}(u^b+v^b)\dd u\dd v=C\int_0^\delta v^{a+b-1}\dd v<\infty$ because $b>-1$ and $a+b=\frac12$. For $x\in[-1,1]$, $t\notin[-1,1]$ the integrand equals $f(x)g(x)/(x-t)^2=w_0(x)^2/(x-t)^2$, whose integral is $2\int_{-1}^1(1-x^2)^{-1/2}\dd x$. The same formula with $r\equiv1$ gives $2\pi\cstar$. Since $fg=w_0^2$, the contributions of $x\notin[-1,1]$ or $t\notin[-1,1]$ coincide in the two formulas, while for $x,t\in[-1,1]$
\begin{align*}
&\bigl(f(x)-f(t)\bigr)\bigl(g(x)-g(t)\bigr)-\bigl(w_0(x)-w_0(t)\bigr)^2\\
&\qquad=-w_0(x)w_0(t)\Bigl(\frac{r(x)}{r(t)}+\frac{r(t)}{r(x)}-2\Bigr)\\
&\qquad=-w_0(x)w_0(t)\,\frac{\bigl(r(x)-r(t)\bigr)^2}{r(x)\,r(t)} .
\end{align*}
Subtracting the two formulas gives~\eqref{eq:groundstate}. The double integral is nonnegative, and it vanishes only if $r$ is constant.
\end{proof}
\emph{Consequences.} (i) For $r=1+\varepsilon\psi$ with $\psi$ smooth, \eqref{eq:groundstate} gives $\Lambda[w_0(1+\varepsilon\psi)]=\cstar-\frac{\varepsilon^2}{4\pi}\iint w_0(x)w_0(y)\frac{(\psi(x)-\psi(y))^2}{(x-y)^2}\dd x\dd y+O(\varepsilon^3)$: the weight $(1-x^2)^{1/4}$ is a critical point of $\Lambda$ in every direction, and the second variation is negative semidefinite; it vanishes exactly for constant $\psi$, which only rescales $w$ and leaves $\Lambda$ unchanged, so it is strictly negative modulo constant rescaling. Behind this is the identity $w_0^2=\sqrt{1-x^2}$, which singles out $\alpha=\frac54$ among the Jacobi weights.
(ii) Since $(r(x)-r(y))^2/(r(x)r(y))=4\sinh^2\frac{\psi(x)-\psi(y)}2$ with $\psi:=\log r$, \eqref{eq:groundstate} can be written as
\[
\cstar-\Lambda[w_0e^{\psi}]=\frac1\pi\int_{-1}^1\!\!\int_{-1}^1\frac{w_0(x)\,w_0(y)}{(x-y)^2}\,\sinh^2\frac{\psi(x)-\psi(y)}2\dd x\dd y ,
\]
which is a convex functional of $\psi$. So $\Lambda$ is a concave function of $\log w$ on the class of the proposition.

\emph{Gauss and Gauss--Lobatto nodes.} Theorem~\ref{thm:gaussW}, proved in Section~\ref{sec:gj}, shows that $\Lambda$ governs the Gauss nodes of $w/(1-x^2)$ and the Gauss--Lobatto nodes of $w$ for every generalized Jacobi weight $w=(1-x)^{a_1}(1+x)^{a_2}h$ with $0<a_i\le1$ and $h\in C^2[-1,1]$ positive.
\subsection{The Gram matrix at Gauss nodes}\label{subsec:quasi}
The identity of Lemma~\ref{lem:gaussid} extends to the whole Gram matrix of the fundamental polynomials.
\begin{lemma}[Gram matrix at Gauss nodes]\label{lem:gram}
Let $\sigma$ be a finite positive measure on $[-1,1]$ with infinitely many points in its support, with orthonormal polynomials $P_j$ and recurrence coefficients $A_j$, and let $x_1<\dots<x_n$ be the zeros of $P_n$ and $\mu_k$ the Gauss weights. Let $f\ge0$ be continuous on $[-1,1]$ and $C^2$ on $(-1,1)$ with $f\dd\sigma=\dd t$ (Lebesgue measure on $[-1,1]$), and put $\Psi(s):=\int_{-1}^1f[s,t]\,P_n(t)^2\dd\sigma(t)$ for $|s|<1$, so that $\Psi'(s)=\int f[s,s,t]P_n(t)^2\dd\sigma(t)$. Then the fundamental polynomials $\ell_k$ of $x_1,\dots,x_n$ satisfy
\begin{equation}\label{eq:lgram}
\langle\ell_j,\ell_k\rangle_{L^2(-1,1)}=\delta_{jk}\,\mu_kf(x_k)+\frac{\Psi[x_j,x_k]}{P_n'(x_j)P_n'(x_k)}\qquad(1\le j,k\le n),
\end{equation}
where $\Psi[x_j,x_k]$ is the divided difference for $j\ne k$ and $\Psi[x_k,x_k]:=\Psi'(x_k)$. In particular $I(\mathbf x)=\sum_k\mu_kf(x_k)+\sum_k\Psi'(x_k)/P_n'(x_k)^2$, which is~\eqref{eq:gaussid}, and
\begin{equation}\label{eq:gradgram}
\begin{gathered}
\frac{\partial I}{\partial x_k}(\mathbf x)=-2\sum_{j=1}^n\ell_j'(x_k)\,\langle\ell_j,\ell_k\rangle=-h_{\mathbf x}'(x_k),\\
\ell_j'(x_k)=\frac{P_n'(x_k)}{(x_k-x_j)P_n'(x_j)}\ \ (j\ne k),
\end{gathered}
\end{equation}
where $h_{\mathbf x}$ is the function~\eqref{eq:Y0h} built from $\mathbf x$ itself.
\end{lemma}
\begin{proof}
As in the proof of Lemma~\ref{lem:gaussid}, $\ell_k=\mu_kK_n(\cdot,x_k)$ and $(t-x_k)K_n(t,x_k)=A_nP_{n-1}(x_k)P_n(t)$, and $1/\mu_k=K_n(x_k,x_k)=A_nP_n'(x_k)P_{n-1}(x_k)$, so that $\mu_kA_nP_{n-1}(x_k)=1/P_n'(x_k)$. Since $f\dd\sigma=\dd t$,
\[
\langle\ell_j,\ell_k\rangle=\mu_j\mu_k\int K_n(t,x_j)K_n(t,x_k)f(t)\dd\sigma(t).
\]
For $j\ne k$ write $\frac1{(t-x_j)(t-x_k)}=\frac1{x_j-x_k}\bigl(\frac1{t-x_j}-\frac1{t-x_k}\bigr)$ and $f(t)=f(x_j)+(t-x_j)f[x_j,t]$: since $P_n(t)/(t-x_j)$ is a polynomial of degree $n-1$, $\int P_n(t)^2f(t)/(t-x_j)\dd\sigma=f(x_j)\int P_n\,\frac{P_n}{t-x_j}\dd\sigma+\Psi(x_j)=\Psi(x_j)$, and~\eqref{eq:lgram} follows. For $j=k$ the computation in the proof of Lemma~\ref{lem:gaussid} applies verbatim to $\sigma$ and gives $\mu_kf(x_k)+\Phi_n(x_k)/P_n'(x_k)^2$ with $\Phi_n(s)=\int f[s,s,t]P_n(t)^2\dd\sigma(t)$; and $\Phi_n=\Psi'$, because $\partial_sf[s,t]=f[s,s,t]$ and $f[s,s,\cdot]$ is bounded for $s$ in compact subsets of $(-1,1)$, so that differentiation under the integral sign is permitted. For~\eqref{eq:gradgram}: $\partial\ell_j/\partial x_k=-\ell_j'(x_k)\ell_k$ for all $j$ (for $j\ne k$ both sides equal $\omega(t)/\bigl((x_j-x_k)(t-x_k)\omega'(x_j)\bigr)$, where $\omega=\prod_i(t-x_i)$, and for $j=k$ both equal $-\ell_k\sum_{i\ne k}(x_k-x_i)^{-1}$), so $\partial I/\partial x_k=2\sum_j\langle\ell_j,\partial\ell_j/\partial x_k\rangle=-2\sum_j\ell_j'(x_k)\langle\ell_j,\ell_k\rangle$; the second form is Proposition~\ref{prop:selfcert}, and the formula for $\ell_j'(x_k)$ follows from $\ell_j=\omega/((t-x_j)\omega'(x_j))$.
\end{proof}
\subsection{The Hermite form of the self-certificate}\label{subsec:local}
\begin{lemma}[Hermite form of the certificate]\label{lem:hermite}
Let $\mathbf x=(x_1<\dots<x_n)$ be a node system with fundamental polynomials $\ell_k$, let $h$ be the polynomial~\eqref{eq:Y0h} built from $\mathbf x^0:=\mathbf x$, and put $b_k:=\|\ell_k\|_2^2$, $g_k:=h'(x_k)=-\partial I/\partial x_k(\mathbf x)$ and $v_k(t):=1-2\ell_k'(x_k)(t-x_k)$. Then for all $t\in\mathbb R$ and $1\le m\le n$
\begin{equation}\label{eq:hermite}
h(t)-h(x_m)=\sum_{k\ne m}(b_k-b_m)\,v_k(t)\,\ell_k(t)^2+\sum_{k=1}^ng_k\,(t-x_k)\,\ell_k(t)^2 ,
\end{equation}
and every node system $\mathbf y=(y_1<\dots<y_n)$ satisfies
\begin{equation}\label{eq:localsc}
I(\mathbf y)\ \ge\ I(\mathbf x)-\sum_{m=1}^n\bigl(h(y_m)-h(x_m)\bigr).
\end{equation}
\end{lemma}
\begin{proof}
The polynomials $v_k\ell_k^2$ and $(t-x_k)\ell_k^2$, of degree at most $2n-1$, are the fundamental polynomials of Hermite interpolation at $x_1,\dots,x_n$: $v_k\ell_k^2$ takes the value $\delta_{jk}$ at $x_j$ and has derivative $0$ there (for $j=k$ the derivative is $v_k'(x_k)+2\ell_k'(x_k)=0$), and $(t-x_k)\ell_k^2$ vanishes at every $x_j$ with derivative $\delta_{jk}$. So every polynomial $q$ of degree at most $2n-1$ satisfies $q=\sum_k\bigl(q(x_k)v_k+q'(x_k)(t-x_k)\bigr)\ell_k^2$. For $q=h$, which has degree at most $2n-2$ and satisfies $h(x_k)=b_k$ and $h'(x_k)=g_k$ (Proposition~\ref{prop:selfcert}), and for $q=1$ this gives $h=\sum_k\bigl(b_kv_k+g_k(t-x_k)\bigr)\ell_k^2$ and $\sum_kv_k\ell_k^2=1$; subtracting $b_m$ times the second identity from the first gives~\eqref{eq:hermite}. Inequality~\eqref{eq:localsc} is~\eqref{eq:selfcert} with $\mathbf x^0=\mathbf x$, since $\sum_mh(x_m)=I(\mathbf x)$.
\end{proof}

\subsection{Global regularity of competitive node systems}\label{subsec:regularity}
The results of this subsection hold for \emph{all} node systems whose value of $I$ exceeds $2$ by at most $O(1/n)$, with no closeness assumption. We call a node system $\mathbf y$ \emph{competitive} if $I(\mathbf y)\le I(X_n(\frac54))$; every global minimizer is competitive.

\emph{Notation.} For a node system $\mathbf y$ we write $y_k=\cos\theta_k$ with $0\le\theta_k\le\pi$, $\lambda_k:=\lambda_n(y_k)$, $b_k:=\|\ell_k\|^2$, $G:=(K_n(y_i,y_j))_{i,j}$, and
\[
\mathsf C:=\bigl(\lambda_i^{1/2}\lambda_j^{1/2}K_n(y_i,y_j)\bigr)_{i,j=1}^n ,
\]
the normalized kernel matrix, which is positive definite with unit diagonal. We write $R(\mathbf y):=I(\mathbf y)-\sum_k\lambda_k=\sum_k(b_k-\lambda_k)\ge0$ for the remainder in Lemma~\ref{lem:minorant}. For a matrix $Y$ and $\delta\ge0$ satisfying~\eqref{eq:dualhyp} we put
\begin{gather*}
L_Y:=\operatorname{tr}Y-\frac{n\delta}{2},\qquad \sigma_Y(t):=\lambda_n(t)+\delta-|Yp(t)|^2\ \ge0,\\
D_Y(\mathbf y):=\sum_{k=1}^n|c_k-Yp(y_k)|^2 ,
\end{gather*}
where $c_k$ is the coefficient vector of $\ell_k$; so $I\ge L_Y$ by Lemma~\ref{lem:dual}, and $D_{Y^0}(\mathbf y)=D(\mathbf y;\mathbf x^0)$ for the self-certificate $Y^0$ of Proposition~\ref{prop:selfcert}.

\begin{lemma}[Exact forms of the remainders]\label{lem:remainders}
Let $\mathbf y$ be a node system.
\begin{enumerate}
\item[(a)] $\ell_k=\sum_j(G^{-1})_{kj}K_n(y_j,\cdot)$ and $\langle\ell_j,\ell_k\rangle=(G^{-1})_{jk}$. Moreover
\begin{gather*}
b_k-\lambda_k=\|\ell_k-\lambda_kK_n(y_k,\cdot)\|^2=\lambda_k\bigl((\mathsf C^{-1})_{kk}-1\bigr),\\
R(\mathbf y)=\sum_k\lambda_k\bigl((\mathsf C^{-1})_{kk}-1\bigr).
\end{gather*}
\item[(b)] For every node system $\mathbf x^0$, with $T$, $M$ and $B^0$ as in Proposition~\ref{prop:selfcert},
\[
D(\mathbf y;\mathbf x^0)=\operatorname{tr}\bigl[B^0\bigl(M+M^{-1}-2\,\mathrm{Id}\bigr)\bigr]=\operatorname{tr}\bigl[B^0M^{-1}(M-\mathrm{Id})^2\bigr].
\]
\end{enumerate}
\end{lemma}
\begin{proof}
(a) The polynomial $\sum_j(G^{-1})_{kj}K_n(y_j,\cdot)$ has degree at most $n-1$ and takes the value $\sum_j(G^{-1})_{kj}G_{ji}=\delta_{ki}$ at $y_i$, so it equals $\ell_k$; the reproducing property then gives $\langle\ell_j,\ell_k\rangle=(G^{-1})_{jk}$. Since $\langle\ell_k,K_n(y_k,\cdot)\rangle=\ell_k(y_k)=1$ and $\|K_n(y_k,\cdot)\|^2=1/\lambda_k$, we get $\|\ell_k-\lambda_kK_n(y_k,\cdot)\|^2=b_k-2\lambda_k+\lambda_k$. Finally $G=\Lambda^{-1/2}\mathsf C\Lambda^{-1/2}$ with $\Lambda=\operatorname{diag}(\lambda_k)$, so $b_k=(G^{-1})_{kk}=\lambda_k(\mathsf C^{-1})_{kk}$.
(b) In the notation of Proposition~\ref{prop:selfcert}, $\sum_kh(y_k)=\sum_k|Y^0p(y_k)|^2=\operatorname{tr}(TB^0T^{\mathsf T})=\operatorname{tr}(B^0M)$ and $I(\mathbf x^0)=\operatorname{tr}B^0$, so \eqref{eq:transfer} gives $I(\mathbf y)=\operatorname{tr}(B^0M^{-1})$. Insert these three traces into \eqref{eq:Dident}.
\end{proof}
\begin{theorem}[A global identity for the remainders]\label{thm:remid}
Let $Y$ and $\delta$ satisfy~\eqref{eq:dualhyp}. Then for every node system $\mathbf y$
\begin{equation}\label{eq:remid}
2\bigl(I(\mathbf y)-L_Y\bigr)=D_Y(\mathbf y)+R(\mathbf y)+\sum_{k=1}^n\sigma_Y(y_k),
\end{equation}
and the three terms on the right are nonnegative.
\end{theorem}
\begin{proof}
By the proof of Lemma~\ref{lem:dual}, $\sum_kc_k^{\mathsf T}Yp(y_k)=\operatorname{tr}Y$. Hence $D_Y(\mathbf y)=I(\mathbf y)-2\operatorname{tr}Y+\sum_k|Yp(y_k)|^2$, and $\sum_k|Yp(y_k)|^2=\sum_k\lambda_k+n\delta-\sum_k\sigma_Y(y_k)=I(\mathbf y)-R(\mathbf y)+n\delta-\sum_k\sigma_Y(y_k)$.
\end{proof}
\begin{corollary}\label{cor:remainder}
\textup{(a)} For every $n\ge3$ and every node system $\mathbf y$, $D_{Y_n}(\mathbf y)+R(\mathbf y)+\sum_k\sigma_{Y_n}(y_k)<2\bigl(I(\mathbf y)-2\bigr)+9.86/n$, where $Y_n$ is the certificate of Definition~\ref{def:cert} with $\delta=\beta_n/n^2$.

\textup{(b)} In particular every node system $\mathbf y$ with $I(\mathbf y)\le2$, and so every global minimizer, satisfies
\begin{equation}\label{eq:Rbound}
n\Bigl(D_{Y_n}(\mathbf y)+R(\mathbf y)+\sum_k\sigma_{Y_n}(y_k)\Bigr)\ <\ 9.86 .
\end{equation}
\end{corollary}
\begin{proof}
By the proof of Theorem~\ref{thm:uncond} in Section~\ref{subsec:proofa}, $L_{Y_n}=\operatorname{tr}Y_n-\beta_n/(2n)>2-4.93/n$ for every $n\ge3$. Insert this into~\eqref{eq:remid}. For~\eqref{eq:Rbound} use $I(\mathbf y)\le2$, and note that $\min I\le I(X_n(1))=2-2/(2n-1)<2$ by~\eqref{eq:ESVV}.
\end{proof}
\begin{theorem}[Riesz bounds]\label{thm:riesz}
Let $\mathbf y$ be a node system and $B\subset\{1,\dots,n\}$ nonempty. Let $\mathsf C_B$ be the principal submatrix of $\mathsf C$ on $B$, put
\[
\mathcal T_B:=\sum_{k\in B}\bigl((\mathsf C^{-1})_{kk}-1\bigr),\qquad \nu_\pm(\mathcal T):=1+\frac{\mathcal T}2\pm\Bigl(\mathcal T+\frac{\mathcal T^2}4\Bigr)^{1/2},
\]
so that $\nu_+\nu_-=1$ and $\nu_+(\mathcal T)\le\mathcal T+2$, and write $\nu_\pm=\nu_\pm(\mathcal T_B)$. Note that $\mathcal T_B$ is built from the diagonal of the inverse of the full matrix $\mathsf C$.
\begin{enumerate}
\item[(a)] If $0<\theta_k<\pi$ for $k\in B$, then $\mathcal T_B\le\dfrac{2n}{\pi}\displaystyle\sum_{k\in B}\frac{b_k-\lambda_k}{\sin\theta_k}\le\dfrac{2n\,R(\mathbf y)}{\pi\min_{k\in B}\sin\theta_k}$.
\item[(b)] The eigenvalues of $\mathsf C_B$ lie in $[\nu_-,\nu_+]$, and $\sum_{i\ne j\in B}\mathsf C_{ij}^2\le\nu_+\mathcal T_B$.
\item[(c)] For all real $(a_k)_{k\in B}$, $\bigl\|\sum_{k\in B}a_k\ell_k\bigr\|^2\le(\nu_++\mathcal T_B)\sum_{k\in B}\lambda_ka_k^2$. In particular, for every $t\in[-1,1]$,
\[
\lambda_n(t)\sum_{k\in B}\frac{\ell_k(t)^2}{\lambda_k}\ \le\ \nu_++\mathcal T_B\ \le\ 2+2\mathcal T_B .
\]
\item[(d)] $|\mathsf C_{ij}|\le1-\nu_-$ for $i\ne j$ in $B$.
\item[(e)] For every $t\in[-1,1]$, with the sum over all nodes,
\[
\lambda_n(t)\sum_{k=1}^n\sin\theta_k\,\frac{\ell_k(t)^2}{\lambda_k}\ \le\ 4+\frac1{n^2}+\frac{R(\mathbf y)}2+\frac{16}{\pi}\,(\log_2n+1)\,nR(\mathbf y).
\]
\end{enumerate}
\end{theorem}
\begin{proof}
(a) By the sharp form of Bernstein's inequality for Legendre polynomials~\cite{AK81,Lo83}, $(\sin\theta)^{1/2}|P_k(\cos\theta)|<\bigl(\frac2\pi\bigr)^{1/2}(k+\frac12)^{-1/2}$ for $k\ge0$ and $0\le\theta\le\pi$. Hence $p_k(\cos\theta)^2=(k+\frac12)P_k(\cos\theta)^2<\frac{2}{\pi\sin\theta}$, so $K_n(\cos\theta,\cos\theta)<\frac{2n}{\pi\sin\theta}$, that is,
\begin{equation}\label{eq:AK}
\lambda_n(\cos\theta)\ >\ \frac{\pi\sin\theta}{2n}\qquad(0<\theta<\pi).
\end{equation}
By Lemma~\ref{lem:remainders}(a), $(\mathsf C^{-1})_{kk}-1=(b_k-\lambda_k)/\lambda_k$, and (a) follows.

(b) Write $\mathsf C^{-1}=\begin{pmatrix}E_{11}&E_{12}\\E_{12}^{\mathsf T}&E_{22}\end{pmatrix}$ in the splitting $B\cup B^c$. Then $\mathsf C_B^{-1}=E_{11}-E_{12}E_{22}^{-1}E_{12}^{\mathsf T}$ (Schur complement), so $(\mathsf C^{-1})_{BB}=E_{11}=\mathsf C_B^{-1}+A$ with $A\succeq0$. Let $\nu_1,\dots,\nu_{|B|}$ be the eigenvalues of $\mathsf C_B$. As $\mathsf C_B$ has unit diagonal, $\sum_j(\nu_j-1)=0$ and $\sum_j(\nu_j^{-1}-1)=\operatorname{tr}\mathsf C_B^{-1}-|B|\le\operatorname{tr}(\mathsf C^{-1})_{BB}-|B|=\mathcal T_B$. Adding, $\sum_j(\nu_j+\nu_j^{-1}-2)\le\mathcal T_B$. Every term is nonnegative, so $\nu_j+\nu_j^{-1}-2\le\mathcal T_B$ for each $j$, which means $\nu_-\le\nu_j\le\nu_+$. Finally $\sum_{i\ne j}\mathsf C_{ij}^2=\|\mathsf C_B-\mathrm{Id}\|_F^2=\sum_j(\nu_j-1)^2=\sum_j\nu_j(\nu_j+\nu_j^{-1}-2)\le\nu_+\mathcal T_B$.

(c) By Lemma~\ref{lem:remainders}(a), $\|\sum_{k\in B}a_k\ell_k\|^2=a^{\mathsf T}(G^{-1})_{BB}a=u^{\mathsf T}(\mathsf C^{-1})_{BB}u$ with $u_k=\lambda_k^{1/2}a_k$. In the notation of (b), $\operatorname{tr}\mathsf C_B^{-1}\ge|B|$ (the diagonal entries of the inverse of a positive definite matrix with unit diagonal are at least $1$), so $\operatorname{tr}A=\operatorname{tr}(\mathsf C^{-1})_{BB}-\operatorname{tr}\mathsf C_B^{-1}\le\mathcal T_B$, and $\lambda_{\max}((\mathsf C^{-1})_{BB})\le\lambda_{\max}(\mathsf C_B^{-1})+\operatorname{tr}A\le\nu_-^{-1}+\mathcal T_B=\nu_++\mathcal T_B$. For the pointwise bound let $a_k=\ell_k(t)/\lambda_k$ and $q=\sum_{k\in B}a_k\ell_k$. Then $q(t)=\sum_{k\in B}\ell_k(t)^2/\lambda_k=:\Sigma$, and by~\eqref{eq:christoffel-extremal}, $q(t)^2\le\|q\|^2/\lambda_n(t)\le(\nu_++\mathcal T_B)\Sigma/\lambda_n(t)$.

(d) The $2\times2$ principal submatrix of $\mathsf C_B$ on $\{i,j\}$ has the eigenvalue $1-|\mathsf C_{ij}|$, which is at least $\lambda_{\min}(\mathsf C_B)\ge\nu_-$ by Cauchy's interlacing theorem.

(e) Nodes at $\pm1$ contribute nothing. Let $J:=\lceil2\log_2n\rceil$. For $0\le j\le J$ let $L_j$ be the set of $k$ with $2^{-j-1}<\sin\theta_k\le2^{-j}$, and $B_j$ the set of $k$ with $\sin\theta_k>2^{-j-1}$. By (a), $\mathcal T_{B_j}\le2^{j+2}nR/\pi$, so by (c)
\[
\begin{aligned}
\lambda_n(t)\sum_{k\in L_j}\sin\theta_k\frac{\ell_k(t)^2}{\lambda_k}&{}\le2^{-j}\lambda_n(t)\sum_{k\in B_j}\frac{\ell_k(t)^2}{\lambda_k}\\
&{}\le2^{-j}(2+2\mathcal T_{B_j})\le2^{1-j}+\frac{8}{\pi}nR .
\end{aligned}
\]
For the remaining set $B'$ of nodes with $0<\sin\theta_k\le2^{-J-1}$ we use $\lambda_n\ge\lambda_n(1)=2/n^2$ (as $|P_k|\le1$), so $\mathcal T_{B'}\le n^2R/2$ and the same argument gives the bound $2^{-J-1}(2+n^2R)\le n^{-2}+R/2$. Summing over $0\le j\le J$, with $J+1\le2\log_2n+2$, gives (e).
\end{proof}

For the bulk we write $B_\varepsilon(\mathbf y):=\{k:\varepsilon\le\theta_k\le\pi-\varepsilon\}$ for $0<\varepsilon\le\frac\pi2$; by Theorem~\ref{thm:riesz}(a), $\mathcal T_{B_\varepsilon}\le2nR/(\pi\sin\varepsilon)$, so the conclusions of Theorem~\ref{thm:riesz} hold on $B_\varepsilon$ with constants that depend only on $\varepsilon$ and on $nR$.

\begin{proposition}[Pr\"ufer form of the Legendre kernel]\label{prop:prufer}
Let $N=n-\frac12$ and $P=P_{n-1}$. For $0<\theta<\pi$ define $\varrho(\theta)>0$ and a continuous $\chi(\theta)$ with $\chi(0^+)=0$ by
\[
n\,(\sin\theta)^{1/2}P(\cos\theta)+i\,(\sin\theta)^{3/2}P'(\cos\theta)=\varrho(\theta)\,e^{i\chi(\theta)} .
\]
Then $K_n(\cos\theta,\cos\theta)=\varrho(\theta)^2/(2\sin\theta)$,
\begin{equation}\label{eq:prufer-ode}
\begin{gathered}
\chi'(\theta)=N-\tfrac12\cos2\chi-\tfrac12\cot\theta\,\sin2\chi,\\
\text{so}\qquad|\chi'(\theta)-N|\le\frac{1}{2\sin\theta},
\end{gathered}
\end{equation}
and for $\theta\ne\phi$ in $(0,\pi)$ the normalized kernel
\[
\mathsf C(\theta,\phi):=K_n(\cos\theta,\cos\phi)\bigl(\lambda_n(\cos\theta)\lambda_n(\cos\phi)\bigr)^{1/2}
\]
is
\begin{equation}\label{eq:prufer-kernel}
\mathsf C(\theta,\phi)=\frac{\sin\bigl(\chi(\theta)-\chi(\phi)\bigr)}{2n\tan\frac{\theta-\phi}{2}}+\mathcal E(\theta,\phi),
\end{equation}
where
\[
\mathcal E(\theta,\phi)=\frac{1}{2n}\Bigl[2\cos\chi(\theta)\cos\chi(\phi)+\cot\frac{\theta+\phi}2\,\sin\bigl(\chi(\theta)+\chi(\phi)\bigr)\Bigr],
\]
so that $|\mathcal E(\theta,\phi)|\le\bigl(2+|\cot\frac{\theta+\phi}2|\bigr)/(2n)$. Moreover $P_{n-1}(\cos\theta)=\varrho\cos\chi/(n\sqrt{\sin\theta})$ and $P_n(\cos\theta)=\varrho\cos(\chi+\theta)/(n\sqrt{\sin\theta})$. So the interior Fej\'er nodes are the points with $\chi\equiv0\pmod\pi$, and the Gauss--Legendre nodes are the points with $\chi+\theta\equiv\frac\pi2\pmod\pi$.
\end{proposition}
\begin{proof}
Put $s=\sin\theta$, $c=\cos\theta$, $X=ns^{1/2}P(c)$ and $W=s^{3/2}P'(c)$, so that $X+iW=\varrho e^{i\chi}$; $X$ and $W$ have no common zero, $X>0$ near $\theta=0$ and $W/X\to0$ as $\theta\to0^+$. By Lemma~\ref{lem:legendre-christoffel}(a), $2K_n=n^2P^2+s^2P'^2=(X^2+W^2)/s$. Legendre's equation $(1-x^2)P''=2xP'-n(n-1)P$ gives $X'=\frac c{2s}X-nW$ and $W'=(n-1)X-\frac c{2s}W$, hence $\chi'=(XW'-WX')/\varrho^2=(n-1)\cos^2\chi+n\sin^2\chi-\frac cs\sin\chi\cos\chi$, which is~\eqref{eq:prufer-ode}; the bound follows from $|\frac12\cos2\chi+\frac12\cot\theta\sin2\chi|\le\frac12(1+\cot^2\theta)^{1/2}$. For the kernel we combine the Christoffel--Darboux formula $K_n(x,y)=\frac n2\,\frac{P_n(x)P(y)-P(x)P_n(y)}{x-y}$ with $(1-x^2)P'(x)=n\bigl(xP(x)-P_n(x)\bigr)$:
\[
K_n(x,y)=\frac n2P(x)P(y)-\frac12\,\frac{(1-x^2)P'(x)P(y)-(1-y^2)P'(y)P(x)}{x-y}.
\]
With $x=\cos\theta$, $y=\cos\phi$, $P(x)=X(\theta)/(n\sqrt{\sin\theta})$, $(1-x^2)P'(x)=\sqrt{\sin\theta}\,W(\theta)$ and $\lambda_n=2\sin\theta/\varrho^2$ this becomes
\[
\begin{aligned}
\mathsf C(\theta,\phi)&{}=\frac1n\Bigl[\cos\chi(\theta)\cos\chi(\phi)\\
&\quad{}-\frac{\sin\theta\sin\chi(\theta)\cos\chi(\phi)-\sin\phi\sin\chi(\phi)\cos\chi(\theta)}{\cos\theta-\cos\phi}\Bigr].
\end{aligned}
\]
Write the numerator as $\frac12(\sin\theta+\sin\phi)\sin(\chi(\theta)-\chi(\phi))+\frac12(\sin\theta-\sin\phi)\sin(\chi(\theta)+\chi(\phi))$ and use $\cos\theta-\cos\phi=-2\sin\frac{\theta+\phi}2\sin\frac{\theta-\phi}2$, $\sin\theta\pm\sin\phi=2\sin\frac{\theta+\phi}2\cos\frac{\theta-\phi}2$, resp.\ $2\cos\frac{\theta+\phi}2\sin\frac{\theta-\phi}2$; this gives~\eqref{eq:prufer-kernel}. Finally $P_n=xP-(1-x^2)P'/n=(cX-sW)/(ns^{1/2})$.
\end{proof}
\begin{theorem}[Separation and phase rigidity]\label{thm:phase}
Let $\mathbf y$ be a node system, $0<\varepsilon\le\frac\pi2$, $\emptyset\ne B\subset B_\varepsilon(\mathbf y)$, $\chi_k:=\chi(\theta_k)$, and $\nu_\pm=\nu_\pm(\mathcal T_B)$ as in Theorem~\ref{thm:riesz}.
\begin{enumerate}
\item[(a)] $\displaystyle\sum_{i\ne j\in B}\Bigl(\frac{\sin(\chi_i-\chi_j)}{2n\tan\frac{\theta_i-\theta_j}2}\Bigr)^2\ \le\ \Bigl((\nu_+\mathcal T_B)^{1/2}+\frac{|B|}{n}\bigl(1+\tfrac12\cot\varepsilon\bigr)\Bigr)^2$.
\item[(b)] If $n\sin\varepsilon\ge1$, then $n|\theta_i-\theta_j|\ge\min\bigl\{1,\bigl(6(\nu_--\kappa_\varepsilon/n)\bigr)_+^{1/2}\bigr\}$ for $i\ne j$ in $B$, where $\kappa_\varepsilon:=1.6+\frac{1+\cos\varepsilon}{2\sin\varepsilon}$.
\end{enumerate}
\end{theorem}
\begin{proof}
(a) For $i\ne j$ in $B$ write $\mathsf C_{ij}=F_{ij}+\mathcal E_{ij}$ according to~\eqref{eq:prufer-kernel}. Since $\frac{\theta_i+\theta_j}2\in[\varepsilon,\pi-\varepsilon]$, $|\mathcal E_{ij}|\le(2+\cot\varepsilon)/(2n)$, so the off-diagonal part of $(\mathcal E_{ij})$ has Frobenius norm at most $\frac{|B|}n(1+\frac12\cot\varepsilon)$. By Theorem~\ref{thm:riesz}(b) the off-diagonal part of $\mathsf C_B$ has Frobenius norm at most $(\nu_+\mathcal T_B)^{1/2}$. Apply the triangle inequality.

(b) Let $i\ne j$, $x:=|\theta_i-\theta_j|$ and $u:=nx$, and suppose $u<1$. Put $\sigma:=1/(2\sin\varepsilon)$. The interval between $\theta_i$ and $\theta_j$ lies in $[\varepsilon,\pi-\varepsilon]$, so by~\eqref{eq:prufer-ode} $\chi_i-\chi_j$ has the sign of $\theta_i-\theta_j$ and $x(N-\sigma)\le|\chi_i-\chi_j|\le x(N+\sigma)<1+\sigma/n\le\frac32$. Hence, using $\sin z\ge z-z^3/6$, $x(N-\sigma)\le u$, and $\tan\frac x2\le\frac x2(1+\frac{x^2}{10})$ for $0<x\le1$,
\[
F_{ij}\ \ge\ \frac{x(N-\sigma)-u^3/6}{nx\,(1+x^2/10)}\ \ge\ 1-\frac{u^2}6-\frac{\frac12+\sigma}{n}-\frac1{10n^2},
\]
and with $|\mathcal E_{ij}|\le(1+\frac12\cot\varepsilon)/n$ we get $\mathsf C_{ij}\ge1-u^2/6-\kappa_\varepsilon/n$. By Theorem~\ref{thm:riesz}(d), $\mathsf C_{ij}\le1-\nu_-$. Hence $u^2\ge6(\nu_--\kappa_\varepsilon/n)$.
\end{proof}
\section{The Christoffel function in Pr\"ufer variables, and smooth-phase node systems}\label{sec:phase}
Throughout, $N=n-\frac12$, $s=\sin\theta$, $c=\cos\theta$, $P=P_{n-1}$, and $X=n\sqrt s\,P(\cos\theta)$, $W=s^{3/2}P'(\cos\theta)$, $X+iW=\varrho e^{i\chi}$ as in Proposition~\ref{prop:prufer}, with $\chi$ continuous and $\chi(0^+)=0$. We write
\begin{equation}\label{eq:oscdef}
\begin{gathered}
\operatorname{osc}(\theta):=\cos2\chi(\theta)+\cot\theta\,\sin2\chi(\theta),\\
\text{so that}\qquad \chi'=N-\tfrac12\operatorname{osc},\quad|\operatorname{osc}(\theta)|\le\frac1{\sin\theta},
\end{gathered}
\end{equation}
by~\eqref{eq:prufer-ode}; the bound is $|\cos2\chi+\cot\theta\sin2\chi|\le(1+\cot^2\theta)^{1/2}$.

\subsection{The Christoffel function}
\begin{theorem}\label{thm:prufer-lambda}
Let $n\ge3$.
\begin{enumerate}
\item[(a)] $\chi$ is strictly increasing on $(0,\pi)$, with $\chi'(\theta)\ge\frac3{13}(n-1)$, and $\chi(\pi^-)=(n-1)\pi$.
\item[(b)] For $0<\theta<\pi$,
\begin{equation}\label{eq:prufer-lambda}
\begin{gathered}
\lambda_n(\cos\theta)=\frac{2}{K_n}\,\sin\theta\,\chi'(\theta)\,E(\theta),\\
E(\theta):=\exp\Bigl(-\int_{\pi/2}^\theta\frac{\sin2\chi(t)}{2\sin^2t\,\chi'(t)}\dd t\Bigr),
\end{gathered}
\end{equation}
where $K_n:=\varrho(\frac\pi2)^2\chi'(\frac\pi2)=n\bigl[P_{n-1}'(0)^2+n(n-1)P_{n-1}(0)^2\bigr]$.
\item[(c)] $K_n=\frac{2nN}{\pi}\bigl(1+O(n^{-2})\bigr)$, and there is an absolute constant $C$ such that $|E(\theta)-1|\le C(N\sin\theta)^{-2}$ whenever $N\sin\theta\ge1$, while $E(\theta)\ge c_0$ for all $\theta$, with an absolute constant $c_0>0$.
\end{enumerate}
\end{theorem}
\begin{proof}
Let $u:=\sqrt sP(\cos\theta)=X/n$. Legendre's equation gives, as in the proof of Proposition~\ref{prop:prufer}, $X'=\frac{c}{2s}X-nW$ and $W'=(n-1)X-\frac c{2s}W$, so that $W=\frac c{2s}u-u'$, and
\begin{equation}\label{eq:chiprime-u}
\begin{aligned}
\varrho^2\chi'&{}=XW'-WX'=(n-1)X^2+nW^2-\frac csXW\\
&{}=n\Bigl[u'^2+\Bigl(N^2-\frac1{4s^2}\Bigr)u^2\Bigr],
\end{aligned}
\end{equation}
where the last equality follows by inserting $W=\frac c{2s}u-u'$ and $(n-1)n=N^2-\frac14$, $\frac{c^2}{4s^2}=\frac1{4s^2}-\frac14$. In terms of $P$, $\varrho^2\chi'/n=s\bigl[(n-1)nP^2-cPP'+s^2P'^2\bigr]$.

(a) By symmetry ($P(-x)=(-1)^{n-1}P(x)$) it suffices to consider $0<\theta\le\frac\pi2$. If $\theta\ge\frac1n$, then $\sin\theta\ge\sin\frac1n\ge\frac{0.98}n$, and $\chi'=(n-1)\cos^2\chi+n\sin^2\chi-\frac{c}{2s}\sin2\chi\ge N-\frac1{2\sin\theta}\ge0.49\,n-\frac12\ge\frac3{13}(n-1)$, the lower bound $N-\frac12(1+\cot^2\theta)^{1/2}$ being the smaller eigenvalue of the matrix of this quadratic form in $(\cos\chi,\sin\chi)$. If $\theta<\frac1n$, then $1-\cos\theta\le\frac{\theta^2}2<\frac1{2n^2}$; on $[\cos\theta,1]$ the derivative $P'$ is positive and increasing, because the largest zero of $P''=P_{n-1}''$ lies at an angle larger than $\frac1n$ (it is the largest zero of a multiple of $P^{(2,2)}_{n-3}$, whose angle exceeds $j_{2,1}/N>\frac1n$ by Sturm comparison as in Lemma~\ref{lem:trace}). Hence $0<P'(\cos\theta)\le P'(1)=\frac{n(n-1)}2$ and $P(\cos\theta)\ge1-P'(1)\frac{\theta^2}2\ge1-\frac{n-1}{4n}\ge\frac34$. Therefore $\tan\chi=W/X=sP'/(nP)\le\frac23$, $\cos^2\chi\ge\frac9{13}$, and
\[
\begin{aligned}
\chi'&{}\ge\cos^2\chi\Bigl[(n-1)-\frac cs\tan\chi\Bigr]=\cos^2\chi\Bigl[(n-1)-\frac{cP'}{nP}\Bigr]\\
&{}\ge\frac9{13}\Bigl[(n-1)-\frac23(n-1)\Bigr]=\frac3{13}(n-1).
\end{aligned}
\]
Near $\theta=0$ we have $X>0$ and $W/X\to0$, so $\chi(0^+)=0$; as $\theta\to\pi^-$, $W/X\to0$ again, so $\chi(\pi^-)\in\pi\mathbb Z$. Since $\cos\chi=0$ exactly at the $n-1$ zeros of $P$ and $\chi$ is increasing, $\chi$ passes through the values $\frac\pi2+k\pi$, $0\le k\le n-2$, and through no others, so $\chi(\pi^-)=(n-1)\pi$.

(b) From $(\varrho^2)'=2XX'+2WW'=\varrho^2\bigl(\cot\theta\cos2\chi-\sin2\chi\bigr)$ and
\[
\begin{aligned}
\frac{\dd}{\dd\theta}\operatorname{osc}&{}=-2\chi'\sin2\chi-\frac{\sin2\chi}{s^2}+2\chi'\cot\theta\cos2\chi\\
&{}=2\chi'\bigl(\cot\theta\cos2\chi-\sin2\chi\bigr)-\frac{\sin2\chi}{s^2},
\end{aligned}
\]
together with $\chi''=-\frac12(\operatorname{osc})'$, we get $(\log\varrho^2)'=\cot\theta\cos2\chi-\sin2\chi=-\frac{\chi''}{\chi'}+\frac{\sin2\chi}{2s^2\chi'}$; here $\chi'>0$ by (a). Integrating from $\frac\pi2$ gives $\varrho^2\chi'=K_n\exp\bigl(\int_{\pi/2}^\theta\sin2\chi/(2s^2\chi')\bigr)$, and $\lambda_n=2s/\varrho^2$ (Lemma~\ref{lem:legendre-christoffel}(a)) gives~\eqref{eq:prufer-lambda}. The formula for $K_n$ is~\eqref{eq:chiprime-u} at $\theta=\frac\pi2$, where $u=P(0)$ and $u'=-P'(0)$.

(c) For odd $n$, $P'(0)=0$ and $K_n=n^2(n-1)P_{n-1}(0)^2$; for even $n$, $P(0)=0$, $P'(0)=(n-1)P_{n-2}(0)$ and $K_n=n(n-1)^2P_{n-2}(0)^2$. With $\binom{2k}{k}4^{-k}=(\pi k)^{-1/2}(1-\frac1{8k}+O(k^{-2}))$ both cases give $K_n=\frac{2nN}\pi(1+O(n^{-2}))$ (the coefficient of $n^{-2}$ is $\frac18$ for even and $-\frac38$ for odd $n$). For $E$, write $J(\theta):=\int_{\pi/2}^\theta\sin2\chi/(2s^2\chi')\dd t$ and integrate by parts with $\sin2\chi=-(\cos2\chi)'/(2\chi')$:
\[
J(\theta)=-\Bigl[\frac{\cos2\chi}{4s^2\chi'^2}\Bigr]_{\pi/2}^{\theta}+\int_{\pi/2}^\theta\cos2\chi\,\frac{\dd}{\dd t}\Bigl(\frac1{4s^2\chi'^2}\Bigr)\dd t .
\]
By~\eqref{eq:oscdef}, $|\chi''|=\frac12|(\operatorname{osc})'|\le\chi'/s+1/(2s^2)$, and for $Ns\ge1$ we have $\chi'\ge N-\frac1{2s}\ge\frac N2$; hence $\bigl|\frac{\dd}{\dd t}(4s^2\chi'^2)^{-1}\bigr|\le\frac{|c|}{2s^3\chi'^2}+\frac{|\chi''|}{2s^2\chi'^3}\le\frac{C}{N^2s^3}$ on $\{Nt\ge1\}$, and integrating gives $|J(\theta)|\le C(N\sin\theta)^{-2}$ for $N\sin\theta\ge1$, which gives the bound for $E-1$. Finally $E=\lambda_nK_n/(2s\chi')$ with $\lambda_n\ge\lambda_n(1)=2/n^2$ (as $|P_k|\le1$) and $s\chi'\le Ns+\frac12$, so $E\ge K_n/(n^2(Ns+\frac12))$, which is bounded below by a positive constant when $Ns\le\sqrt{2C}$, while $E\ge1-C(Ns)^{-2}\ge\frac12$ when $Ns\ge\sqrt{2C}$.
\end{proof}
\begin{corollary}\label{cor:oscgain}
There is an absolute constant $C$ such that every node system satisfies, with $x_k=\cos\theta_k$,
\begin{equation}\label{eq:oscgain}
\begin{gathered}
n\Bigl(2-\sum_{k=1}^n\lambda_n(x_k)\Bigr)\ \le\ 2n-\pi\sum_{k=1}^n\sin\theta_k+\frac\pi2+C\,e(\mathbf x)+\frac Cn,\\
e(\mathbf x):=\frac1N\sum_{k=1}^n\frac1{1+N\sin\theta_k}.
\end{gathered}
\end{equation}
For node systems with a bounded number of nodes in each cell near the endpoints, $e(\mathbf x)=O(\frac{\log n}n)$.
\end{corollary}
\begin{proof}
By Theorem~\ref{thm:prufer-lambda}, $\lambda_n(x_k)=\frac{2}{K_n}\sin\theta_k\chi'(\theta_k)E(\theta_k)\ge\frac2{K_n}(N\sin\theta_k-\frac12)E(\theta_k)$, since $\chi'\ge N-\frac1{2\sin\theta}$ and $E>0$. If $N\sin\theta_k\ge1$, then $(N\sin\theta_k-\frac12)E(\theta_k)\ge N\sin\theta_k-\frac12-C(N\sin\theta_k)^{-1}$; if $N\sin\theta_k<1$ we use $\lambda_n(x_k)\ge0\ge\frac2{K_n}(N\sin\theta_k-\frac12-\frac12)$. Summing, and using $\frac2{K_n}=\frac\pi{nN}(1+O(n^{-2}))$ and $\sum_k\sin\theta_k\le n$,
\[
\sum_k\lambda_n(x_k)\ \ge\ \frac\pi n\sum_k\sin\theta_k-\frac{\pi}{2N}-\frac{C}{nN}\sum_k\frac{1}{1+N\sin\theta_k}-\frac C{n^2},
\]
because $\frac12\le\frac1{1+N\sin\theta_k}$ when $N\sin\theta_k<1$ and $\frac1{N\sin\theta_k}\le\frac2{1+N\sin\theta_k}$ otherwise. Multiply by $n$. If at most $m$ nodes lie in each cell near the endpoints, then $\sum_k(1+N\sin\theta_k)^{-1}\le Cm\sum_{j\le n}j^{-1}$.
\end{proof}
\subsection{Smooth-phase node systems}\label{subsec:smoothphase}
\begin{definition}\label{def:smoothphase}
Let $\Phi\in C^2[0,\pi]$ with $0\le\Phi(0)<\pi$ and $-\pi<\Phi(\pi)\le0$, and let $n\ge3$ be so large that $\|\Phi'\|_\infty<\frac3{13}(n-1)$. The \emph{smooth-phase node system} $\mathbf x(\Phi)=\mathbf x_n(\Phi)$ consists of the points $\cos\theta$ with $\chi(\theta)-\Phi(\theta)\in\pi\mathbb Z$, $0\le\theta\le\pi$. We call $\Phi$ \emph{regular} if $\Phi(0)\in\{0,\frac\pi2\}$ and $\Phi(\pi)\in\{-\frac\pi2,0\}$.
\end{definition}
By Theorem~\ref{thm:prufer-lambda}(a), $\chi-\Phi$ increases strictly from $-\Phi(0)\in(-\pi,0]$ to $(n-1)\pi-\Phi(\pi)\in[(n-1)\pi,n\pi)$, so $\mathbf x(\Phi)$ consists of exactly $n$ nodes $\theta_1<\dots<\theta_n$, with $\chi(\theta_k)=\Phi(\theta_k)+(k-1)\pi$. The endpoint $1$ ($\theta=0$) is a node iff $\Phi(0)=0$, and $-1$ is a node iff $\Phi(\pi)=0$. Examples: $\Phi\equiv0$ gives Fej\'er's nodes ($W=0$ at the interior Fej\'er nodes); $\Phi(\theta)=\frac\pi2-\theta$ gives the Gauss--Legendre nodes ($P_n(\cos\theta)=\varrho\cos(\chi+\theta)/(n\sqrt s)$ by Proposition~\ref{prop:prufer}); $\Phi(\theta)=\frac\pi4-\frac\theta2$ gives, asymptotically, the Chebyshev nodes (Proposition~\ref{prop:jacobilayer} with $\beta=-\frac12$). For general $\Phi$ the nodes have one point in each ``cell'' $\{\chi-\Phi\in[(k-1)\pi,k\pi)\}$, and consecutive angles differ by $\pi/(\chi'-\Phi')=\frac\pi N(1+O(\frac1{n\sin\theta}))$.

For a function $\Phi$ as above define the symmetric kernel
\begin{equation}\label{eq:cPhi}
\begin{aligned}
c_\Phi(\theta,\theta')&{}:=\frac{\sin\bigl(\Phi(\theta)-\Phi(\theta')\bigr)}{2\tan\frac{\theta-\theta'}2}+\cos\Phi(\theta)\cos\Phi(\theta')\\
&\quad{}+\frac12\cot\frac{\theta+\theta'}2\,\sin\bigl(\Phi(\theta)+\Phi(\theta')\bigr)
\end{aligned}
\end{equation}
on $(0,\pi)^2$, with $c_\Phi(\theta,\theta):=\Phi'(\theta)+\cos^2\Phi(\theta)+\frac12\cot\theta\sin2\Phi(\theta)$ on the diagonal. Using $2\sin\frac{\theta+\theta'}2\sin\frac{\theta-\theta'}2=\cos\theta'-\cos\theta$, the kernel can also be written in the Christoffel--Darboux form
\begin{equation}\label{eq:cPhiCD}
\begin{aligned}
c_\Phi(\theta,\theta')&{}=\cos\Phi(\theta)\cos\Phi(\theta')\\
&\quad{}+\frac{\sin\theta\,\sin\Phi(\theta)\cos\Phi(\theta')-\sin\theta'\,\sin\Phi(\theta')\cos\Phi(\theta)}{\cos\theta'-\cos\theta},
\end{aligned}
\end{equation}
which shows that $c_\Phi$ is continuous on the closed square $[0,\pi]^2$ if $\Phi$ is regular. Otherwise $c_\Phi(\theta,\theta')=\sin(2\Phi(0))/(\theta+\theta')+O(1)$ near the corner $(0,0)$ (and similarly at $(\pi,\pi)$): a Carleman-type singularity, for which the operator $\mathcal K_\Phi$ below is bounded but not compact. In all cases $c_\Phi(\theta,\theta)\sin\theta$ is bounded. Note $c_\Phi(\theta,\theta)=\Phi'(\theta)+\frac12\bigl(1+\operatorname{osc}_\Phi(\theta)\bigr)$ with $\operatorname{osc}_\Phi:=\cos2\Phi+\cot\theta\sin2\Phi$, the value of~\eqref{eq:oscdef} at the phase $\Phi$.

\begin{lemma}[Exact structure of the kernel matrix]\label{lem:altstructure}
Let $\mathbf x=\mathbf x(\Phi)$ with angles $\theta_1<\dots<\theta_n$ and normalized kernel matrix $\mathsf C$ as in Section~\ref{subsec:regularity}. Then
\begin{equation}\label{eq:altstructure}
\mathsf C_{ik}=(-1)^{i-k}\,\frac{c_\Phi(\theta_i,\theta_k)}{n}\qquad(i\ne k),
\end{equation}
and the same holds for the Gauss--Legendre nodes with $c_\Phi\equiv0$.
\end{lemma}
\begin{proof}
Insert $\chi(\theta_i)=\Phi(\theta_i)+(i-1)\pi$ into~\eqref{eq:prufer-kernel}: $\sin(\chi_i-\chi_k)=(-1)^{i-k}\sin(\Phi_i-\Phi_k)$, $\cos\chi_i\cos\chi_k=(-1)^{i-k}\cos\Phi_i\cos\Phi_k$ and $\sin(\chi_i+\chi_k)=(-1)^{i-k}\sin(\Phi_i+\Phi_k)$. For the Gauss--Legendre nodes $\mathsf C=\mathrm{Id}$ (Lemma~\ref{lem:remainders}(a) with $\ell_k=\lambda_kK_n(x_k,\cdot)$), and indeed $c_\Phi\equiv0$ for $\Phi=\frac\pi2-\theta$ by~\eqref{eq:cPhiCD}: the numerator becomes $\sin\theta\cos\theta\sin\theta'-\sin\theta'\cos\theta'\sin\theta=\sin\theta\sin\theta'(\cos\theta-\cos\theta')$.
\end{proof}
For $\Phi$ as in Definition~\ref{def:smoothphase} with $\cos\Phi\ne0$ on $[0,\pi]$ put
\begin{equation}\label{eq:hPhi}
\begin{gathered}
h_\Phi(\cos\theta):=\frac{\cos(\theta+\Phi(\theta))}{\cos\Phi(\theta)}=\cos\theta-\sin\theta\tan\Phi(\theta)\\
(0\le\theta\le\pi),
\end{gathered}
\end{equation}
a continuous function on $[-1,1]$ which is $C^2$ on $(-1,1)$. For a function $h$ on an interval we write $h[x,x']:=(h(x)-h(x'))/(x-x')$ for $x\ne x'$ and $h[x,x]:=h'(x)$ (the Loewner kernel of $h$).

\begin{lemma}[Loewner form of the kernel]\label{lem:loewner}
If $\cos\Phi\ne0$ on $[0,\pi]$, then for all $\theta,\theta'\in(0,\pi)$
\begin{equation}\label{eq:loewner}
c_\Phi(\theta,\theta')=\cos\Phi(\theta)\cos\Phi(\theta')\;h_\Phi[\cos\theta,\cos\theta'],
\end{equation}
the diagonal included. Consequently $c_\Phi$ is a positive semidefinite kernel on $(0,\pi)^2$, that is, every matrix $(c_\Phi(\theta_i,\theta_k))_{i,k\le m}$ with distinct $\theta_i\in(0,\pi)$ is positive semidefinite, as soon as $h_\Phi$ is operator monotone on $(-1,1)$; by Loewner's theorem~\cite{Lo34,Bh97} this is the case if and only if $h_\Phi$ extends to an analytic function on $\mathbb C\setminus\bigl(\mathbb R\setminus(-1,1)\bigr)$ which maps the upper half plane into its closure (a Pick function).
\end{lemma}
\begin{proof}
Divide the Christoffel--Darboux form~\eqref{eq:cPhiCD} by $\cos\Phi(\theta)\cos\Phi(\theta')$ and write $x=\cos\theta$, $x'=\cos\theta'$: the quotient is $1-\frac{g(\theta)-g(\theta')}{x-x'}$ with $g:=\sin\theta\tan\Phi(\theta)$, and $x-g=h_\Phi(x)$. The diagonal case is the limit $\theta'\to\theta$, which was computed after~\eqref{eq:cPhiCD}: $\cos^2\Phi\,h_\Phi'(\cos\theta)=\Phi'+\cos^2\Phi+\frac12\cot\theta\sin2\Phi$. If $h_\Phi$ is a Pick function on $\mathbb C\setminus(\mathbb R\setminus(-1,1))$, real on $(-1,1)$, it has the Nevanlinna representation $h_\Phi(x)=a+bx+\int\bigl(\frac1{\lambda-x}-\frac\lambda{1+\lambda^2}\bigr)\dd\mu(\lambda)$ with $b\ge0$ and a positive measure $\mu$ on $\mathbb R\setminus(-1,1)$, so that $h_\Phi[x,x']=b+\int\frac{\dd\mu(\lambda)}{(\lambda-x)(\lambda-x')}$ is a positive semidefinite kernel on $(-1,1)$, and~\eqref{eq:loewner} is a congruence of it by the diagonal factor $\cos\Phi$. That all Loewner matrices of $h$ are positive semidefinite is Loewner's characterization of operator monotone functions~\cite{Lo34}; see~\cite[Chapter~V]{Bh97}.
\end{proof}

\begin{proposition}[The linear phases have positive kernels]\label{prop:linearpsd}
Let $\Phi_\varphi(\theta)=\varphi(1-\frac{2\theta}\pi)$ and $\sigma:=\frac{2\varphi}\pi$, so that $\Phi_\varphi(\theta)=\sigma\arcsin(\cos\theta)$. Then
\begin{equation}\label{eq:hsigma}
h_{\Phi_\varphi}(x)=\frac{\sin\bigl((1-\sigma)\arcsin x\bigr)}{\cos(\sigma\arcsin x)}\qquad(-1<x<1).
\end{equation}
For $0\le\varphi\le\frac\pi2$ ($0\le\sigma\le1$) this function is operator monotone on $(-1,1)$, and $c_{\Phi_\varphi}$ is positive semidefinite; for $\frac\pi2<\varphi<\pi$ ($1<\sigma<2$) the kernel $c_{\Phi_\varphi}$ is negative semidefinite. In particular, for $0\le\varphi\le\frac\pi2$, the operator $\mathcal K_{\Phi_\varphi}$ is positive semidefinite on $L^2(\nu)$, and for every $n$ and every choice of distinct points $\theta_1,\dots,\theta_n\in(0,\pi)$ (in $[0,\pi]$ when $\varphi\in\{0,\frac\pi2\}$, where the kernel is continuous on the closed square) the matrix $A_n:=\bigl(c_{\Phi_\varphi}(\theta_i,\theta_k)/n\bigr)_{i,k}$ is positive semidefinite.
\end{proposition}
\begin{proof}
With $u:=\arcsin x=\frac\pi2-\theta$ we have $\Phi_\varphi=\sigma u$ and $\cos(\theta+\Phi_\varphi)=\cos(\frac\pi2-u+\sigma u)=\sin((1-\sigma)u)$, which is~\eqref{eq:hsigma}. The map $x\mapsto u=\arcsin x$ sends the upper half plane conformally onto the half strip $\{|\operatorname{Re}u|<\frac\pi2,\ \operatorname{Im}u>0\}$, and $\cos(\sigma u)\ne0$ there for $0\le\sigma\le1$. Let $u=a+ib$ with $|a|<\frac\pi2$, $b>0$, and $A:=(1-\sigma)u$, $B:=\sigma u$. Then $\operatorname{Im}h=\operatorname{Im}(\sin A\,\overline{\cos B})/|\cos B|^2$ and $2\sin A\,\overline{\cos B}=\sin(A+\bar B)+\sin(A-\bar B)$ with $A+\bar B=a+i(1-2\sigma)b$, $A-\bar B=(1-2\sigma)a+ib$. Since $\operatorname{Im}\sin(p+iq)=\cos p\sinh q$,
\[
2\operatorname{Im}(\sin A\,\overline{\cos B})=\cos a\,\sinh\bigl((1-2\sigma)b\bigr)+\cos\bigl((1-2\sigma)a\bigr)\sinh b .
\]
For $0\le\sigma\le\frac12$ both terms are nonnegative. For $\frac12<\sigma\le1$ put $t:=2\sigma-1\in(0,1]$: the right side is $\cos(ta)\sinh b-\cos a\sinh(tb)\ge0$, because $\cos(ta)\ge\cos a$ (as $|ta|\le|a|<\frac\pi2$) and $\sinh b\ge\sinh(tb)$. So $h_{\Phi_\varphi}$ is a Pick function, real on $(-1,1)$, and Lemma~\ref{lem:loewner} applies ($\cos\Phi_\varphi=\cos(\sigma u)>0$ for $|u|<\frac\pi2$, $\sigma\le1$; at $\sigma=1$, $h\equiv0$). For $1<\sigma<2$ write $-h=\sin(tu)/\cos((1+t)u)$ with $t:=\sigma-1\in(0,1)$; the same computation gives $2\operatorname{Im}(\sin(tu)\overline{\cos((1+t)u)})=\cos a\sinh(cb)-\cos(ca)\sinh b$ with $c:=1+2t\in(1,3)$, and this is nonnegative: $\sinh(cb)\ge c\sinh b$ for $c\ge1$, and $c\cos a-\cos(ca)>0$ on $|a|\le\frac\pi2$ (it equals $c-1$ at $a=0$, $-\cos(\frac{c\pi}2)>0$ at $a=\pm\frac\pi2$, and $(c+1)\cos\frac\pi{c+1}>0$ at its interior critical points $a=\pm\frac\pi{c+1}$, where $\sin(ca)=\sin a$). Now $\cos((1+t)u)$ vanishes at the two real points $u=\pm\frac\pi{2(1+t)}$ of the strip, where $-h$ has simple poles; since $\operatorname{Im}(-h)\ge0$ in the upper half plane, they are of the form $m_j/(\lambda_j-x)$ with $m_j>0$, so $-h$ is a Pick function on $\mathbb C\setminus(\mathbb R\setminus(-1,1))$ minus these poles, its Nevanlinna measure has the point masses $m_j\delta_{\lambda_j}$, and $(-h)[x,x']$ is positive semidefinite on the points of $(-1,1)$ different from the poles. The factor $\cos\Phi_\varphi(\theta)\cos\Phi_\varphi(\theta')$ vanishes exactly at the poles, so $c_{\Phi_\varphi}=-\cos\Phi\cos\Phi'(-h)[x,x']$ is negative semidefinite off the poles and, by continuity, everywhere. Finally, the quadratic form of $\mathcal K_\Phi$ on the continuous functions with compact support in $(0,\pi)$ is a limit of Riemann sums of the positive semidefinite kernel, which is continuous on $(0,\pi)^2$; these functions are dense in $L^2(\nu)$, and the form is bounded on $L^2(\nu)$ (see before Lemma~\ref{lem:nystrom}); hence $\mathcal K_{\Phi_\varphi}\succeq0$. For $\varphi\in\{0,\frac\pi2\}$ the kernel is continuous on the closed square and the points $0,\pi$ are included by continuity; for $0<\varphi<\frac\pi2$ it is infinite at the corners, and these points are excluded.
\end{proof}
\begin{lemma}[The diagonal of the kernel at the nodes]\label{lem:diagbound}
Let $n\ge4$ and $\mathbf x=\mathbf x_n(\Phi)$. Then $c_\Phi(\theta_k,\theta_k)\le\frac23(n-1)+1+\|\Phi'\|_\infty$ for every node $\theta_k$.
\end{lemma}
\begin{proof}
Recall $c_\Phi(\theta,\theta)=\Phi'(\theta)+\cos^2\Phi(\theta)+\frac12\cot\theta\sin2\Phi(\theta)$. If $\frac1n\le\theta_k\le\pi-\frac1n$, then $|\frac12\cot\theta_k\sin2\Phi(\theta_k)|\le\frac12\cot\frac1n\le\frac n2\le\frac23(n-1)$. If $\theta_k<\frac1n$, then $k=1$ and $\chi(\theta_1)=\Phi(\theta_1)\in(0,\frac\pi2)$: indeed, by the proof of Theorem~\ref{thm:prufer-lambda}(a), for $\theta<\frac1n$ we have $P>0$, $P'>0$ and $\tan\chi(\theta)=\sin\theta\,P'/(nP)\le\frac23(n-1)\sin\theta<\frac23$, so $0<\chi<\frac\pi2$ on $(0,\frac1n)$, and the nodes there are the solutions of $\chi-\Phi\in\pi\mathbb Z$ with $\chi-\Phi\in(-\pi,\frac\pi2)$, that is, of $\chi=\Phi$. Hence $0<\Phi(\theta_1)<\frac\pi2$ and
\[
\begin{aligned}
\tfrac12\cot\theta_1\sin2\Phi(\theta_1)&{}\le\cot\theta_1\,\Phi(\theta_1)=\cot\theta_1\,\chi(\theta_1)\\
&{}\le\cot\theta_1\tan\chi(\theta_1)\le\tfrac23(n-1)\cos\theta_1 .
\end{aligned}
\]
If $\theta_k>\pi-\frac1n$, then $k=n$, and the symmetry $\chi(\pi-\theta)=(n-1)\pi-\chi(\theta)$ (a consequence of $P(-x)=(-1)^{n-1}P(x)$ and $P'(-x)=(-1)^nP'(x)$) gives $-\Phi(\theta_n)=\chi(\pi-\theta_n)\in(0,\frac\pi2)$ and $\frac12\cot\theta_n\sin2\Phi(\theta_n)=\frac12\cot(\pi-\theta_n)\sin(2\chi(\pi-\theta_n))\le\frac23(n-1)$ in the same way. If $\Phi(0)=0$ or $\Phi(\pi)=0$ the corresponding end node is $\theta=0$ or $\pi$, where $c_\Phi(\theta,\theta)=1+2\Phi'(\theta)$ (the limit of $\frac12\cot\theta\sin2\Phi(\theta)$ is $\Phi'(0)$).
\end{proof}
Let $\nu:=\frac{\dd\theta}\pi$ on $[0,\pi]$, let $\mathcal K_\Phi$ be the integral operator with kernel $c_\Phi$ on $L^2(\nu)$,
\[
(\mathcal K_\Phi f)(\theta):=\frac1\pi\int_0^\pi c_\Phi(\theta,\theta')f(\theta')\dd\theta',
\]
a bounded operator for every $\Phi$ of Definition~\ref{def:smoothphase}: by~\eqref{eq:cPhi} and $|\cot u|\le\frac1u+\frac1{\pi-u}$,
\begin{equation}\label{eq:cbound}
|c_\Phi(\theta,\theta')|\le2\|\Phi'\|_\infty+1+\frac{|\sin2\Phi(0)|}{\theta+\theta'}+\frac{|\sin2\Phi(\pi)|}{2\pi-\theta-\theta'},
\end{equation}
and the kernels $1/(\theta+\theta')$ and $1/(2\pi-\theta-\theta')$ define bounded operators on $L^2(\nu)$ by Hilbert's inequality~\cite[Thm.~316]{HLP}. If $\Phi$ is regular, $c_\Phi$ is continuous on the closed square, $\mathcal K_\Phi$ is Hilbert--Schmidt, and when $-1$ is not an eigenvalue of $\mathcal K_\Phi$ the operator $\mathcal K_\Phi(1+\mathcal K_\Phi)^{-1}=1-(1+\mathcal K_\Phi)^{-1}=\mathcal K_\Phi-\mathcal K_\Phi(1+\mathcal K_\Phi)^{-1}\mathcal K_\Phi$ is Hilbert--Schmidt with the continuous kernel $r_\Phi=c_\Phi-\mathcal K_\Phi(1+\mathcal K_\Phi)^{-1}c_\Phi$ with respect to $\nu$. If $\Phi$ is not regular, $c_\Phi$ is not square integrable near the corners, $\mathcal K_\Phi$ is bounded but not compact, and the right hypothesis is $-1\notin\sigma(\mathcal K_\Phi)$; we then write $r_\Phi$ for the kernel of the bounded operator $\mathcal K_\Phi(1+\mathcal K_\Phi)^{-1}$, whose diagonal is the function
\[
r_\Phi(\theta,\theta)=c_\Phi(\theta,\theta)-\bigl\langle c_\Phi(\cdot,\theta),(1+\mathcal K_\Phi)^{-1}c_\Phi(\cdot,\theta)\bigr\rangle_{L^2(\nu)}\qquad(0<\theta<\pi),
\]
well defined because $c_\Phi(\cdot,\theta)$ is bounded for each interior $\theta$. In all cases $\sin\theta\,|r_\Phi(\theta,\theta)|\le\sin\theta\,(|c_\Phi(\theta,\theta)|+\|(1+\mathcal K_\Phi)^{-1}\|\,\|c_\Phi(\cdot,\theta)\|^2_{L^2(\nu)})$ is bounded, by~\eqref{eq:cbound}, so the integral $F[\Phi]$ in~\eqref{eq:smoothphase} below converges absolutely.
\begin{lemma}[Nystr\"om approximation]\label{lem:nystrom}
Let $c$ be a continuous symmetric kernel on $[0,\pi]^2$, let $\nu_n=\frac1n\sum_k\delta_{\theta_k}$ be probability measures converging weakly to $\nu$, and let $\mathcal K$, $\mathcal K_n$ be the integral operators with kernel $c$ with respect to $\nu$ and $\nu_n$ on $C[0,\pi]$. Suppose that $-1$ is not an eigenvalue of $\mathcal K$. Then for all large $n$ the matrix $A_n:=(c(\theta_i,\theta_k)/n)_{i,k}$ satisfies: $\mathrm{Id}+A_n$ is invertible, $\|(\mathrm{Id}+A_n)^{-1}\|_{\infty\to\infty}\le C$, and $(\mathrm{Id}+A_n)^{-1}=\mathrm{Id}-\bigl(r_n(\theta_i,\theta_k)/n\bigr)_{i,k}$ with $\max_{i,k}|r_n(\theta_i,\theta_k)-r(\theta_i,\theta_k)|\to0$, where $r$ is the resolvent kernel of $\mathcal K$, that is, the continuous kernel of $\mathcal K(1+\mathcal K)^{-1}$ with respect to $\nu$.
\end{lemma}
\begin{proof}
This is the convergence theory of the Nystr\"om method for integral equations of the second kind; see~\cite[Chapter~4]{At97} and~\cite{An71}. The operators $\mathcal K_n$ on $C[0,\pi]$, $(\mathcal K_nf)(\theta)=\frac1n\sum_kc(\theta,\theta_k)f(\theta_k)$, converge pointwise to $\mathcal K$ by the weak convergence of $\nu_n$, and $\{\mathcal K_n\}$ is collectively compact by the uniform continuity of $c$ (Arzel\`a--Ascoli). Since $\mathcal K$ is compact and $-1\notin\operatorname{spec}\mathcal K$, Anselone's theorem~\cite[Thm.~4.1.2]{At97} gives that $(1+\mathcal K_n)^{-1}$ exists and is uniformly bounded for large $n$, with $(1+\mathcal K_n)^{-1}\to(1+\mathcal K)^{-1}$ strongly, uniformly on compact sets of functions. The matrix $\mathrm{Id}+A_n$ is the restriction of $1+\mathcal K_n$ to the values at the nodes, and Nystr\"om interpolation identifies the two inverses, which gives the bound on $(\mathrm{Id}+A_n)^{-1}$. Finally $\mathcal K_n(1+\mathcal K_n)^{-1}=\mathcal K_n-\mathcal K_n(1+\mathcal K_n)^{-1}\mathcal K_n$ has the kernel $r_n(\theta,\theta')=c(\theta,\theta')-\bigl[\mathcal K_n(1+\mathcal K_n)^{-1}c(\cdot,\theta')\bigr](\theta)$ with respect to $\nu_n$, and $\{c(\cdot,\theta')\}_{\theta'}$ is a compact subset of $C[0,\pi]$; the strong convergence, uniform on this compact set, gives $r_n\to r$ uniformly.
\end{proof}
\begin{lemma}\label{lem:diaginverse}
Let $\Phi$ be regular, $\mathbf x=\mathbf x(\Phi)$, and suppose $-1$ is not an eigenvalue of $\mathcal K_\Phi$. Then, uniformly in $k$,
\begin{equation}\label{eq:diaginverse}
n\bigl((\mathsf C^{-1})_{kk}-1\bigr)=c_\Phi(\theta_k,\theta_k)-r_\Phi(\theta_k,\theta_k)+o(1).
\end{equation}
\end{lemma}
\begin{proof}
The measures $\nu_n=\frac1n\sum_k\delta_{\theta_k}$ satisfy the hypotheses of Lemma~\ref{lem:nystrom}: $\frac1n\#\{k:\theta_k\le\theta\}=\frac{\chi(\theta)-\Phi(\theta)+\Phi(0)}{n\pi}+O(\frac1n)\to\frac\theta\pi$, and the spacing is $\ge c/n$. Write $\mathsf C=D(\mathrm{Id}+A_n-D_n)D$ with $D_n:=\operatorname{diag}(c_\Phi(\theta_k,\theta_k))/n$; since $\Phi$ is regular, $c_\Phi$ is continuous on the closed square and $\|D_n\|_\infty\le C/n$. Then
\[
(\mathrm{Id}+A_n-D_n)^{-1}=(\mathrm{Id}+A_n)^{-1}+(\mathrm{Id}+A_n)^{-1}D_n(\mathrm{Id}+A_n)^{-1}+O(n^{-2})
\]
in the $\infty$-norm, by Lemma~\ref{lem:nystrom}. The diagonal of the first term is $1-r_n(\theta_k,\theta_k)/n$; that of the second is $c_\Phi(\theta_k,\theta_k)/n+O(n^{-2})$, because $(\mathrm{Id}+A_n)^{-1}=\mathrm{Id}-(r_n/n)$ with bounded $r_n$. Since $(\mathsf C^{-1})_{kk}=((\mathrm{Id}+A_n-D_n)^{-1})_{kk}$, the lemma follows from $r_n\to r_\Phi$.
\end{proof}
\begin{proposition}[The gain of a smooth-phase system]\label{prop:gain}
Let $\mathbf x=\mathbf x(\Phi)$. Then
\begin{equation}\label{eq:gain}
\begin{aligned}
n\Bigl(2-\sum_{k=1}^n\lambda_n(x_k)\Bigr)&{}\longrightarrow\ \mathcal S[\Phi]:=1+\int_0^\pi\Bigl[\sin\theta\,\Phi'(\theta)+\tfrac12\sin\bigl(\theta\\
&\quad{}+2\Phi(\theta)\bigr)\Bigr]\dd\theta=\int_0^\pi\sin\theta\,c_\Phi(\theta,\theta)\dd\theta .
\end{aligned}
\end{equation}
The two pieces have separate meanings: $2n-\pi\sum_k\sin\theta_k\to1+\int_0^\pi\sin\theta\,\Phi'\dd\theta$ depends only on the angular distribution of the nodes, and the remainder, the oscillatory gain of Corollary~\ref{cor:oscgain}, tends to $\frac12\int_0^\pi\sin(\theta+2\Phi)\dd\theta=\frac12\int_0^\pi\sin\theta\operatorname{osc}_\Phi\dd\theta\le\frac\pi2$.
\end{proposition}
\begin{proof}
By Theorem~\ref{thm:prufer-lambda}, $\sum_k\lambda_n(x_k)=\frac2{K_n}\sum_k\sin\theta_k\chi'(\theta_k)E(\theta_k)$. At the nodes, $\chi(\theta_k)\equiv\Phi(\theta_k)\pmod\pi$, so $\operatorname{osc}(\theta_k)=\operatorname{osc}_\Phi(\theta_k)$ and
\[
\sin\theta_k\,\chi'(\theta_k)=N\sin\theta_k-\tfrac12\sin\theta_k\operatorname{osc}_\Phi(\theta_k)=N\sin\theta_k-\tfrac12\sin\bigl(\theta_k+2\Phi(\theta_k)\bigr)
\]
exactly. Let $u(\theta):=(\chi(\theta)-\Phi(\theta)+\Phi(0))/\pi$, an increasing $C^1$ function with $u(\theta_k)=k-1+\Phi(0)/\pi$ and $u'=(\chi'-\Phi')/\pi$. For a function $g\in C^1[0,\pi]$ the sum $\sum_kg(\theta_k)$ is a sum of $G:=g\circ u^{-1}$ over an arithmetic progression of step $1$, and by the Euler--Maclaurin formula $\sum_kG(k-1+\Phi(0)/\pi)=\int G\dd u+O(\|G\|_\infty+\|G'\|_\infty)=\frac1\pi\int_0^\pi g(\chi'-\Phi')\dd\theta+O(\|g\|_\infty+\|g'\|_\infty/n)$, the derivative bound by $u'\ge cn$. With $g=\sin\theta$ this gives $\sum_k\sin\theta_k=\frac1\pi\int_0^\pi\sin\theta(\chi'-\Phi')\dd\theta+O(1)$; moreover, by~\eqref{eq:oscdef}, $\int_0^\pi\sin\theta\,\chi'\dd\theta=2N-\frac12\int_0^\pi\sin(\theta+2\chi(\theta))\dd\theta$, and the last integral is $O(\frac{\log n}n)$: the set $\{N\sin\theta<1\}$ has measure $O(\frac1n)$, and on $\{N\sin\theta\ge1\}$ we integrate by parts once against $\dd(\theta+2\chi)$, using $(\theta+2\chi)'=1+2\chi'\ge cn$ and $|\chi''|\le\chi'/\sin\theta+1/(2\sin^2\theta)\le Cn/\sin\theta$ there, by~\eqref{eq:oscdef}. A finer version of the same argument (the error term of the Euler--Maclaurin formula for $\sin\theta$ is $O(\frac{\log n}n)$, because $(\sin\theta\circ u^{-1})''=O(n^{-2}(\sin\theta+\sin^{-1}\theta))$ where $N\sin\theta\ge1$, while the boundedly many nodes with $N\sin\theta<1$ and the corresponding part of the integral contribute $O(\frac1n)$) gives
\begin{equation}\label{eq:sinsum-phase}
\sum_k\sin\theta_k=\frac{2N}\pi-\frac1\pi\int_0^\pi\sin\theta\,\Phi'(\theta)\dd\theta+O\Bigl(\frac{\log n}n\Bigr),
\end{equation}
hence $2n-\pi\sum_k\sin\theta_k\to1+\int\sin\theta\Phi'$. With $g=\sin(\theta+2\Phi)$ the crude form gives $\sum_k\sin(\theta_k+2\Phi(\theta_k))=\frac N\pi\int_0^\pi\sin(\theta+2\Phi)\dd\theta+O(1)$. Next, $E(\theta_k)=1+O((N\sin\theta_k)^{-2})$ for $N\sin\theta_k\ge1$. For $N\sin\theta_k<1$ we use $E=\lambda_nK_n/(2s\chi')$ with $\lambda_n(\cos\theta)\le C(\sin\theta/n+n^{-2})$ and $\chi'\ge\frac3{13}(n-1)$, which gives $E(\theta)\le C(1+(n\sin\theta)^{-1})$. This is not bounded as $\theta\to0$ (for fixed $n$, $E(\theta)\sim2K_n/(n^2(n-1)\theta)$), but it is bounded at the nodes: if $\Phi(0)>0$, the first node satisfies $\chi(\theta_1)=\Phi(\theta_1)\ge\Phi(0)-\|\Phi'\|_\infty\theta_1$, while $\chi(\theta)\le\arctan(\frac23n\theta)\le\frac23n\theta$ for $\theta<\frac1n$ by the proof of Theorem~\ref{thm:prufer-lambda}(a); hence $n\theta_1\ge\Phi(0)$ for $n\ge3\|\Phi'\|_\infty$, and $E(\theta_k)\le C(1+2/\Phi(0))$ at all nodes of the left half. If $\Phi(0)=0$, the first node is $\theta_1=0$, where $\lambda_n(1)=2/n^2$ exactly; we take it out of the sum, its contribution to $\sum_k\lambda_n(x_k)$ being $O(n^{-2})$. The right end is symmetric. Moreover $\sin\theta_k\ge c\,k/n$ for the first $\lfloor n/2\rfloor$ nodes with $\theta_k>0$ (one node per cell, by Theorem~\ref{thm:prufer-lambda}(a), and $n\theta_1\ge\Phi(0)$); so
\[
\sum_k\sin\theta_k\chi'(\theta_k)\bigl(E(\theta_k)-1\bigr)=O\Bigl(\sum_{k\le n}\frac{Nk}{n}\min\Bigl(1,\frac{n^2}{N^2k^2}\Bigr)\Bigr)=O(\log n).
\]
Collecting terms and using $\frac2{K_n}=\frac\pi{nN}(1+O(n^{-2}))$,
\begin{align*}
\sum_k\lambda_n(x_k)&=\frac{\pi}{nN}\Bigl[N\Bigl(\frac{2N}\pi-\frac1\pi\int_0^\pi\sin\theta\,\Phi'\dd\theta\Bigr)\\
&\qquad-\frac{N}{2\pi}\int_0^\pi\sin(\theta+2\Phi)\dd\theta\Bigr]+O\Bigl(\frac{\log n}{n^2}\Bigr)\\
&=\frac{2N}n-\frac1n\int_0^\pi\Bigl[\sin\theta\,\Phi'+\frac12\sin(\theta+2\Phi)\Bigr]\dd\theta+O\Bigl(\frac{\log n}{n^2}\Bigr),
\end{align*}
and $n(2-\sum_k\lambda_n(x_k))=2n-2N+\int[\dots]+O(\frac{\log n}n)$, which is~\eqref{eq:gain} since $2n-2N=1=\int_0^\pi\frac12\sin\theta\dd\theta$ and $\sin\theta\,c_\Phi(\theta,\theta)=\sin\theta\Phi'+\frac12\sin\theta+\frac12\sin(\theta+2\Phi)$.
\end{proof}
\begin{theorem}[The deficit of a smooth-phase system]\label{thm:smoothphase}
Let $\Phi$ be regular, as in Definition~\ref{def:smoothphase}, and suppose that $-1$ is not an eigenvalue of $\mathcal K_\Phi$. Then
\begin{equation}\label{eq:smoothphase}
\lim_{n\to\infty}n\bigl(2-I(\mathbf x_n(\Phi))\bigr)=F[\Phi]:=\int_0^\pi\sin\theta\;r_\Phi(\theta,\theta)\dd\theta,
\end{equation}
and the remainder of Lemma~\ref{lem:minorant} satisfies $n\bigl(I(\mathbf x_n(\Phi))-\sum_k\lambda_n(x_k)\bigr)\to\int_0^\pi\sin\theta\,\bigl(c_\Phi-r_\Phi\bigr)(\theta,\theta)\dd\theta$.
\end{theorem}
\begin{proof}
By Lemma~\ref{lem:remainders}(a), $I(\mathbf x)=\sum_k\lambda_n(x_k)(\mathsf C^{-1})_{kk}$, so $I-\sum_k\lambda_n(x_k)=\sum_k\lambda_n(x_k)\bigl((\mathsf C^{-1})_{kk}-1\bigr)$. By Lemma~\ref{lem:diaginverse} and Theorem~\ref{thm:prufer-lambda}, $\lambda_n(x_k)=\frac{\pi\sin\theta_k}n(1+O(\frac1{n\sin\theta_k}))$ and $n((\mathsf C^{-1})_{kk}-1)=g(\theta_k)+o(1)$ uniformly, with the continuous function $g:=c_\Phi(\cdot,\cdot)-r_\Phi(\cdot,\cdot)$ on the diagonal. Hence
\[
\begin{aligned}
n\Bigl(I-\sum_k\lambda_n(x_k)\Bigr)&{}=\frac\pi n\sum_k\sin\theta_k\,g(\theta_k)+O\Bigl(\frac1{n^2}\sum_k|g(\theta_k)|\Bigr)+o(1)\\
&{}=\int_0^\pi\sin\theta\,g(\theta)\dd\theta+o(1),
\end{aligned}
\]
by the weak convergence $\nu_n\to\nu$. Subtracting from Proposition~\ref{prop:gain} gives~\eqref{eq:smoothphase}, since $\int\sin\theta\,c_\Phi(\theta,\theta)-\int\sin\theta(c_\Phi-r_\Phi)(\theta,\theta)=\int\sin\theta\,r_\Phi(\theta,\theta)$.
\end{proof}
\begin{theorem}[The deficit of uniformly conditioned node systems]\label{thm:psd}
Let $\Phi$ be as in Definition~\ref{def:smoothphase}, and for $n\ge n_0$ let $\mathbf y_n$ be a node system with angles $0\le\theta_1<\dots<\theta_n\le\pi$, Pr\"ufer phases $\chi_k:=\chi(\theta_k)$ and normalized kernel matrix $\mathsf C_n$. Suppose that, with constants $c,C,\delta>0$ independent of $n$:
\begin{enumerate}
\item[(i)] $|\theta_k-k\pi/n|\le C/n$ for all $k$;
\item[(ii)] $|(\mathsf C_n)_{ik}|\le\dfrac Cn\Bigl(1+\dfrac n{i+k}+\dfrac n{2n+2-i-k}\Bigr)$ for $i\ne k$;
\item[(iii)] the phases follow $\Phi$ in the bulk: with $\delta_k:=\chi_k-\Phi(\theta_k)-(k-1)\pi$, $\sup\{|\delta_k|:\varepsilon\le\theta_k\le\pi-\varepsilon\}\to0$ for every $\varepsilon>0$;
\item[(iv)] $\lambda_{\min}(\mathsf C_n)\ge\delta$.
\end{enumerate}
Then $1+\mathcal K_\Phi\succeq\min(1,\delta)$ is invertible, and
\begin{equation}\label{eq:psdlimit}
\lim_{n\to\infty}n\Bigl(I(\mathbf y_n)-\sum_k\lambda_n(y_k)\Bigr)=\int_0^\pi\sin\theta\,(c_\Phi-r_\Phi)(\theta,\theta)\dd\theta .
\end{equation}
If moreover $n(2-\sum_k\lambda_n(y_k))\to\mathcal S[\Phi]$, then $\lim_nn(2-I(\mathbf y_n))=F[\Phi]=\int_0^\pi\sin\theta\,r_\Phi(\theta,\theta)\dd\theta$.
\end{theorem}
For the smooth-phase systems $\mathbf y_n=\mathbf x_n(\Phi)$, (i) and (iii) hold ($\delta_k=0$; for the angles see below), (ii) is the kernel bound~\eqref{eq:cbound} together with $\theta_k\ge ck/n$, $\pi-\theta_k\ge c(n+1-k)/n$ (the bounds in the proof of Proposition~\ref{prop:gain}; when $\theta_1=0$ is a node the corner coefficient vanishes and $c_\Phi(\cdot,0)$ is bounded), the gain converges by Proposition~\ref{prop:gain}, and only (iv) is a genuine hypothesis. For the angles: by Proposition~\ref{prop:jacobibessel}(c) below, $|\chi(\theta)-\psi(N\theta)|\le C/n$ for $\frac1n\le\theta\le\frac\pi2$, where $\psi(z)=\arg(J_0(z)+iJ_1(z))=z+O(1)$ on $[0,\infty)$ (see the proof of Proposition~\ref{prop:bessel}); with $0<\chi<\frac\pi2$ on $(0,\frac1n)$ (proof of Lemma~\ref{lem:diagbound}) and the symmetry $\chi(\pi-\theta)=(n-1)\pi-\chi(\theta)$ this gives $\chi(\theta)=N\theta+O(1)$ uniformly on $[0,\pi]$, so that $N\theta_k=\Phi(\theta_k)+(k-1)\pi+O(1)$ and $\theta_k=k\pi/n+O(1/n)$. More generally, (ii) holds for every sequence with $\theta_{k+1}-\theta_k\ge c/n$, $\theta_k\ge ck/n$ ($k\le\frac n2$, $\theta_k>0$), the symmetric bound at $\pi$, and
\begin{equation}\label{eq:deltabound}
|\delta_k|\le\frac C{\min(k,n+1-k)}\qquad(1\le k\le n),
\end{equation}
which also implies (iii): by~\eqref{eq:prufer-kernel}, $n|(\mathsf C_n)_{ik}|\le\|\Phi'\|_\infty+\frac{(|\delta_i|+|\delta_k|)n}{c|i-k|}+1+\frac1{\theta_i+\theta_k}+\frac1{2\pi-\theta_i-\theta_k}$, and $(\frac1i+\frac1k)\frac n{|i-k|}\le\frac{5n}{i+k}$ for $i\ne k\le\frac n2$, with the symmetric bound in the other cases. 
\begin{proof}
Let $H:=L^2([0,\pi],\nu)$, $\nu=\dd t/\pi$, let $I^n_i:=((i-1)\pi/n,i\pi/n)$, and let $U_n:\mathbb R^n\to H$ be the isometry $U_ne_i:=\sqrt n\,\mathbf 1_{I^n_i}$. Put $D=\operatorname{diag}((-1)^k)$, $M_n:=D\mathsf C_nD=\mathrm{Id}+B_n$ with $(B_n)_{ik}=(-1)^{i-k}(\mathsf C_n)_{ik}$ for $i\ne k$ and $(B_n)_{kk}=0$, $w_k:=n\lambda_n(y_k)$, $W_n:=\operatorname{diag}(w_k)$ and $Y_n:=B_nW_n^{1/2}$. The exact identity $M_n^{-1}=\mathrm{Id}-B_n+B_nM_n^{-1}B_n$ (multiply by $M_n=\mathrm{Id}+B_n$) and $(B_n)_{kk}=0$ give
\begin{equation}\label{eq:nRtrace}
\begin{aligned}
nR_n&{}:=n\Bigl(I(\mathbf y_n)-\sum_k\lambda_n(y_k)\Bigr)\\
&{}=\sum_kw_k\bigl((M_n^{-1})_{kk}-1\bigr)=\operatorname{tr}\bigl(Y_n^{\mathsf T}M_n^{-1}Y_n\bigr).
\end{aligned}
\end{equation}
Set $\widehat B_n:=U_nB_nU_n^*$, $\widehat M_n:=\mathrm{Id}_H+\widehat B_n=U_nM_nU_n^*+(\mathrm{Id}_H-U_nU_n^*)$ and $\widehat Y_n:=U_nY_nU_n^*$. Then $\widehat M_n^{-1}=U_nM_n^{-1}U_n^*+(\mathrm{Id}_H-U_nU_n^*)$, so by (iv)
\begin{equation}\label{eq:hatMbound}
\widehat M_n\succeq\delta_0\,\mathrm{Id}_H,\qquad\|\widehat M_n^{-1}\|\le\delta_0^{-1},\qquad\delta_0:=\min(1,\delta),
\end{equation}
and $\operatorname{tr}(Y_n^{\mathsf T}M_n^{-1}Y_n)=\operatorname{tr}(\widehat Y_n^*\widehat M_n^{-1}\widehat Y_n)$, because $U_n^*U_n=\mathrm{Id}$ and $(\mathrm{Id}_H-U_nU_n^*)U_n=0$. The operator $\widehat B_n$ has the kernel $\hat b_n(t,s)=(B_n)_{ik}n=(1-\delta_{ik})(-1)^{i-k}n(\mathsf C_n)_{ik}$ for $(t,s)\in I^n_i\times I^n_k$ with respect to $\nu\otimes\nu$, and $\widehat Y_n$ the kernel $\hat y_n(t,s)=\hat b_n(t,s)\sqrt{w_k}$. For $t\in(0,\pi)$ let $i_n(t)$ be the index with $t\in I^n_{i_n(t)}$; by (i), $\theta_{i_n(t)}\to t$.

\emph{The kernels converge almost everywhere.} Let $t\ne s$ in $(0,\pi)$, $i=i_n(t)$, $k=i_n(s)$. For large $n$, $i\ne k$, and by~\eqref{eq:prufer-kernel}, $\hat b_n(t,s)=c(\theta_i,\theta_k;\chi_i,\chi_k)$, where $c(\theta,\theta';\chi,\chi'):=\frac{\sin(\chi-\chi')}{2\tan\frac{\theta-\theta'}2}+\cos\chi\cos\chi'+\frac12\cot\frac{\theta+\theta'}2\sin(\chi+\chi')$ is the exact normalized kernel of Proposition~\ref{prop:prufer} and $\chi_i=\Phi(\theta_i)+\delta_i+(i-1)\pi$, $\chi_k=\Phi(\theta_k)+\delta_k+(k-1)\pi$; the factors $(-1)^{i-k}$ cancel, $\delta_i,\delta_k\to0$ by (iii), and since $c$ is continuous in its four arguments off the diagonal $\theta=\theta'$, $\hat b_n(t,s)\to c_\Phi(t,s)$. Likewise $w_{i_n(s)}=n\lambda_n(\cos\theta_{i_n(s)})\to\pi\sin s$ by Theorem~\ref{thm:prufer-lambda}(c), so $\hat y_n(t,s)\to y(t,s):=c_\Phi(t,s)\sqrt{\pi\sin s}$, the kernel of $Y:=\sqrt\pi\,\mathcal K_\Phi S^{1/2}$, where $S$ is the multiplication by $\sin t$.

\emph{Bounds.} By (ii), for $(t,s)\in I^n_i\times I^n_k$, $i\ne k$, since $t\le i\pi/n$ and $s\le k\pi/n$ give $n/(i+k)\le\pi/(t+s)$, and symmetrically,
\begin{equation}\label{eq:bhatbound}
|\hat b_n(t,s)|\le C\Bigl(1+\frac1{t+s}+\frac1{2\pi-t-s}\Bigr).
\end{equation}
The Christoffel bound $n\lambda_n(\cos\theta)\le C(\sin\theta+\frac1n)$ and (i) give $w_k\le C\min(k,n+1-k)/n$, hence $w_k\,(n/(i+k))^2\le Ckn/(i+k)^2\le Cn/(i+k)\le C/(t+s)$ and symmetrically, so that
\begin{equation}\label{eq:yhatbound}
|\hat y_n(t,s)|^2\le C\Bigl(1+\frac1{t+s}+\frac1{2\pi-t-s}\Bigr),
\end{equation}
an integrable majorant on the square. Finally $\sup_n\|\widehat B_n\|=\sup_n\|B_n\|<\infty$: by (ii), $B_n$ is the sum of a matrix with entries $O(1/n)$, whose norm is at most its maximal row sum $O(1)$, and two matrices with entries at most $C/(i+k)$, resp.\ $C/((n+1-i)+(n+1-k))$, whose norms are bounded by Hilbert's inequality~\cite[Thm.~315]{HLP}. The operator $\mathcal K_\Phi$ is bounded for the same reason (see before Lemma~\ref{lem:nystrom}).

\emph{Strong convergence of $\widehat B_n$ and of the inverses.} Fix $\varepsilon>0$ and let $P_\varepsilon$ be the multiplication by $\mathbf 1_{[\varepsilon,\pi-\varepsilon]}$. The kernels of $\widehat B_nP_\varepsilon$ are bounded by $C(1+\varepsilon^{-1})$ by~\eqref{eq:bhatbound} and converge almost everywhere to the kernel of $\mathcal K_\Phi P_\varepsilon$, so $\widehat B_nP_\varepsilon\to\mathcal K_\Phi P_\varepsilon$ in Hilbert--Schmidt norm by dominated convergence. For $f\in H$, $\|(\widehat B_n-\mathcal K_\Phi)f\|\le\|(\widehat B_n-\mathcal K_\Phi)P_\varepsilon\|\,\|f\|+C\|(1-P_\varepsilon)f\|$, and $\|(1-P_\varepsilon)f\|\to0$ as $\varepsilon\to0$; hence $\widehat B_n\to\mathcal K_\Phi$ strongly, and $\widehat M_n\to M:=1+\mathcal K_\Phi$ strongly. The lower bound~\eqref{eq:hatMbound} passes to the strong limit: $\langle Mf,f\rangle=\lim\langle\widehat M_nf,f\rangle\ge\delta_0\|f\|^2$, so $M\succeq\delta_0$ is invertible with $\|M^{-1}\|\le\delta_0^{-1}$, and
\begin{equation}\label{eq:stronginv}
\begin{gathered}
\widehat M_n^{-1}\to M^{-1}\quad\text{strongly},\\
\text{because}\qquad\widehat M_n^{-1}-M^{-1}=\widehat M_n^{-1}(M-\widehat M_n)M^{-1}.
\end{gathered}
\end{equation}

\emph{Hilbert--Schmidt convergence of the weighted kernels.} The kernels $\hat y_n$ converge almost everywhere to $y$ and satisfy~\eqref{eq:yhatbound}; the limit satisfies the same bound. Dominated convergence gives $\|\widehat Y_n-Y\|_{HS}\to0$; in particular $Y$ is Hilbert--Schmidt. (No convergence of the unweighted kernels in Hilbert--Schmidt or operator norm is claimed, and none holds in the non-regular case.)

\emph{The trace.} By~\eqref{eq:nRtrace}, $nR_n=\operatorname{tr}(\widehat Y_n^*\widehat M_n^{-1}\widehat Y_n)$. Now
\[
\bigl|\operatorname{tr}(\widehat Y_n^*\widehat M_n^{-1}\widehat Y_n)-\operatorname{tr}(Y^*\widehat M_n^{-1}Y)\bigr|\le\delta_0^{-1}\|\widehat Y_n-Y\|_{HS}\bigl(\|\widehat Y_n\|_{HS}+\|Y\|_{HS}\bigr)\to0,
\]
and for an orthonormal basis $(e_m)$ of $H$,
\[
\operatorname{tr}\bigl(Y^*(\widehat M_n^{-1}-M^{-1})Y\bigr)=\sum_m\bigl\langle(\widehat M_n^{-1}-M^{-1})Ye_m,Ye_m\bigr\rangle\to0,
\]
the $m$-th term being bounded by $2\delta_0^{-1}\|Ye_m\|^2$, by~\eqref{eq:stronginv} and dominated convergence, since $\sum_m\|Ye_m\|^2=\|Y\|_{HS}^2<\infty$. Hence
\[
nR_n\to\operatorname{tr}(Y^*M^{-1}Y)=\pi\operatorname{tr}\bigl(S^{1/2}\mathcal K_\Phi(1+\mathcal K_\Phi)^{-1}\mathcal K_\Phi S^{1/2}\bigr).
\] The operator $\mathcal K_\Phi S^{1/2}$ is Hilbert--Schmidt with kernel $c_\Phi(t,s)\sin^{1/2}s$, and the trace formula for $X^*AX$ with $X$ Hilbert--Schmidt and $A$ bounded gives $\operatorname{tr}(Y^*M^{-1}Y)=\int_0^\pi\sin s\,\langle c_\Phi(\cdot,s),(1+\mathcal K_\Phi)^{-1}c_\Phi(\cdot,s)\rangle_H\dd s=\int_0^\pi\sin s\,(c_\Phi-r_\Phi)(s,s)\dd s$, which is~\eqref{eq:psdlimit}; the integral converges absolutely by~\eqref{eq:cbound}. The last statement follows from $n(2-I)=n(2-\sum_k\lambda_k)-nR_n$ and $\mathcal S[\Phi]-\int\sin\theta(c_\Phi-r_\Phi)=\int\sin\theta\,r_\Phi$.
\end{proof}
\begin{corollary}[Positive kernels]\label{cor:psd}
Let $\Phi$ be as in Definition~\ref{def:smoothphase}, regular or not.
\begin{enumerate}
\item[(a)] If $c_\Phi$ is a positive semidefinite kernel on $(0,\pi)^2$ --- for instance $\Phi=\Phi_\varphi$ with $0\le\varphi\le\frac\pi2$ (Proposition~\ref{prop:linearpsd}), in particular $\Phi=\Phi^*$ --- then the normalized kernel matrix of $\mathbf x_n(\Phi)$ satisfies $\lambda_{\min}(\mathsf C)\ge\frac13-\frac{1+\|\Phi'\|_\infty}n$ for $n\ge4$; equivalently, $\|p\|^2\le(3+O(\frac1n))\sum_k\lambda_n(x_k)p(x_k)^2$ for all $p\in\mathcal P_{n-1}$ (a Marcinkiewicz--Zygmund inequality at exact degree). Consequently
\begin{equation}\label{eq:psdF}
\begin{aligned}
&\lim_{n\to\infty}n\bigl(2-I(\mathbf x_n(\Phi))\bigr)=F[\Phi],\qquad\lim_{n\to\infty}n\Bigl(I(\mathbf x_n(\Phi))\\
&\qquad{}-\sum_k\lambda_n(x_k)\Bigr)=\int_0^\pi\sin\theta\,(c_\Phi-r_\Phi)(\theta,\theta)\dd\theta .
\end{aligned}
\end{equation}
\item[(b)] If $\inf\operatorname{spec}\mathcal K_\Phi>-1$, then $\limsup_nn(2-I(\mathbf x_n(\Phi)))\le F[\Phi]$ and $\liminf_nn(I(\mathbf x_n(\Phi))-\sum_k\lambda_n(x_k))\ge\int_0^\pi\sin\theta\,(c_\Phi-r_\Phi)(\theta,\theta)\dd\theta$.
\end{enumerate}
\end{corollary}
\begin{proof}
(a) Write $D\mathsf CD=\mathrm{Id}+A_n-D_n$ as in Lemma~\ref{lem:altstructure}, with $A_n=(c_\Phi(\theta_i,\theta_k)/n)_{i,k}$ (the full Nystr\"om matrix, diagonal included) and $D_n=\operatorname{diag}(c_\Phi(\theta_k,\theta_k))/n$. The nodes lie in $(0,\pi)$, except that $\theta=0$ or $\pi$ is a node when $\Phi(0)=0$ or $\Phi(\pi)=0$, where $c_\Phi$ extends continuously (Lemma~\ref{lem:diagbound}); so $A_n\succeq0$ by hypothesis and continuity, $D\mathsf CD\succeq\mathrm{Id}-D_n$, and Lemma~\ref{lem:diagbound} gives the eigenvalue bound. For the second form, Lemma~\ref{lem:remainders}(a) gives $\|\sum_ka_k\ell_k\|^2=u^{\mathsf T}\mathsf C^{-1}u\le\lambda_{\min}(\mathsf C)^{-1}\sum_k\lambda_ka_k^2$ with $u_k=\lambda_k^{1/2}a_k$; take $a_k=p(x_k)$. Then~\eqref{eq:psdF} is Theorem~\ref{thm:psd} with $\mathbf y_n=\mathbf x_n(\Phi)$ and Proposition~\ref{prop:gain}.

(b) Fix $\varepsilon\in(0,\frac\pi2)$, let $B_\varepsilon:=\{k:\varepsilon\le\theta_k\le\pi-\varepsilon\}$, $M:=D\mathsf CD$, and let $M_{BB}$ be its principal submatrix on $B_\varepsilon$. Since $(\mathsf C^{-1})_{kk}\ge1$ for all $k$, and $(M^{-1})_{BB}=(M_{BB}-E)^{-1}\succeq M_{BB}^{-1}$ by the Schur complement formula, with $E:=M_{BJ}M_{JJ}^{-1}M_{JB}\succeq0$, $J$ the complement of $B_\varepsilon$,
\[
nR_n=\sum_kn\lambda_k\bigl((\mathsf C^{-1})_{kk}-1\bigr)\ \ge\ \sum_{k\in B_\varepsilon}n\lambda_k\bigl((M_{BB}^{-1})_{kk}-1\bigr)=:Q_n^\varepsilon .
\]
The block $M_{BB}=\mathrm{Id}+A_{BB}-D_{BB}$ is the matrix of Lemma~\ref{lem:diaginverse} for the kernel $c_\Phi$ restricted to $[\varepsilon,\pi-\varepsilon]^2$, where it is continuous, with the measures $\frac1n\sum_{k\in B_\varepsilon}\delta_{\theta_k}\to\nu|_{[\varepsilon,\pi-\varepsilon]}$ and $\|D_{BB}\|\le C_\varepsilon/n$; the compact operator $\mathcal K^\varepsilon:=P_\varepsilon\mathcal K_\Phi P_\varepsilon$ satisfies $\mathcal K^\varepsilon\succeq\inf\operatorname{spec}\mathcal K_\Phi>-1$ on the range of $P_\varepsilon$, so $-1$ is not an eigenvalue, and Lemmas~\ref{lem:nystrom} and~\ref{lem:diaginverse} apply verbatim on $[\varepsilon,\pi-\varepsilon]$. With $n\lambda_k=\pi\sin\theta_k(1+O(\frac1{n\sin\theta_k}))$ this gives
\begin{gather*}
\lim_nQ_n^\varepsilon=\int_\varepsilon^{\pi-\varepsilon}\sin\theta\,(c_\Phi-r^\varepsilon)(\theta,\theta)\dd\theta=\pi\operatorname{tr}\bigl(X_\varepsilon(1+\mathcal K^\varepsilon)^{-1}X_\varepsilon^*\bigr),\\
X_\varepsilon:=P_\varepsilon S^{1/2}\mathcal K_\Phi P_\varepsilon,
\end{gather*}
where $r^\varepsilon(\theta,\theta)=c_\Phi(\theta,\theta)-\langle P_\varepsilon c_\Phi(\cdot,\theta),(1+\mathcal K^\varepsilon)^{-1}P_\varepsilon c_\Phi(\cdot,\theta)\rangle$ is the diagonal of the resolvent kernel of $\mathcal K^\varepsilon$ and the second equality is the trace formula for the Hilbert--Schmidt operator $X_\varepsilon$. As $\varepsilon\to0$, $X_\varepsilon\to X:=S^{1/2}\mathcal K_\Phi$ in Hilbert--Schmidt norm ($X$ is Hilbert--Schmidt by~\eqref{eq:cbound}), $\mathcal K^\varepsilon\to\mathcal K_\Phi$ strongly, and $(1+\mathcal K^\varepsilon)^{-1}\to(1+\mathcal K_\Phi)^{-1}$ strongly with norms bounded by $(1+\inf\operatorname{spec}\mathcal K_\Phi)^{-1}$; the argument at the end of the proof of Theorem~\ref{thm:psd} gives $\pi\operatorname{tr}(X_\varepsilon(1+\mathcal K^\varepsilon)^{-1}X_\varepsilon^*)\to\pi\operatorname{tr}(X(1+\mathcal K_\Phi)^{-1}X^*)=\int_0^\pi\sin\theta\,(c_\Phi-r_\Phi)(\theta,\theta)\dd\theta$. Hence $\liminf_nnR_n\ge\int_0^\pi\sin\theta(c_\Phi-r_\Phi)(\theta,\theta)\dd\theta$, and Proposition~\ref{prop:gain} gives the bound for the deficit.
\end{proof}
\begin{lemma}[Lower semicontinuity of the remainder functional]\label{lem:lsc}
Let $M_n,M$ be bounded self-adjoint operators on a Hilbert space $H$ with $\delta\,\mathrm{Id}\preceq M_n\preceq C\,\mathrm{Id}$ for all $n$, $M_n\to M$ in the weak operator topology, and let $Y_n\rightharpoonup Y$ weakly in the Hilbert--Schmidt class. Then $\delta\,\mathrm{Id}\preceq M\preceq C\,\mathrm{Id}$ and
\begin{equation}\label{eq:lsc}
\operatorname{tr}(Y^*M^{-1}Y)\le\liminf_{n\to\infty}\operatorname{tr}(Y_n^*M_n^{-1}Y_n).
\end{equation}
\end{lemma}
\begin{proof}
The bounds pass to the weak limit. For $M\succeq\delta$ and $Y$ Hilbert--Schmidt, completing the square gives, for every Hilbert--Schmidt $Z$, $2\operatorname{Re}\operatorname{tr}(Z^*Y)-\operatorname{tr}(Z^*MZ)=\operatorname{tr}(Y^*M^{-1}Y)-\operatorname{tr}\bigl((Z-M^{-1}Y)^*M(Z-M^{-1}Y)\bigr)$, so that
\[
\operatorname{tr}(Y^*M^{-1}Y)=\sup_Z\bigl\{2\operatorname{Re}\operatorname{tr}(Z^*Y)-\operatorname{tr}(Z^*MZ)\bigr\},
\]
and likewise for $M_n,Y_n$. Fix $Z$. Then $\operatorname{tr}(Z^*Y_n)\to\operatorname{tr}(Z^*Y)$ by the weak convergence in the Hilbert--Schmidt class, and $\operatorname{tr}(Z^*M_nZ)=\sum_m\langle M_nZe_m,Ze_m\rangle\to\sum_m\langle MZe_m,Ze_m\rangle=\operatorname{tr}(Z^*MZ)$ for an orthonormal basis $(e_m)$, by the weak operator convergence and dominated convergence, each term being bounded by $C\|Ze_m\|^2$. Hence $\liminf_n\operatorname{tr}(Y_n^*M_n^{-1}Y_n)\ge2\operatorname{Re}\operatorname{tr}(Z^*Y)-\operatorname{tr}(Z^*MZ)$ for every $Z$, and the supremum over $Z$ gives~\eqref{eq:lsc}.
\end{proof}
\subsection{The phase of the extremal systems}\label{subsec:phaseconj}
Let $\Phi^*(\theta):=\frac\pi8-\frac\theta4$. By Proposition~\ref{prop:jacobilayer} below, this is the phase that the nodes of $X_n(\frac54)$ and of $Z_n(-\frac34,-\frac34)$ follow, with residuals $O(1/\min(k,n+1-k))$; near the endpoints the residuals form a layer at the scale of the cells, with an explicit limit. Number the interior nodes of $X_n(\frac54)$ from the endpoint $\theta=0$ as $\theta_1<\theta_2<\dots$ (the node $\theta_0=0$ has $\chi=0$), and put $d_k^{(n)}:=\chi(\theta_k)-k\pi-\Phi^*(\theta_k)$. Let $j_{a,k}$ be the $k$-th positive zero of the Bessel function $J_a$, and let $\psi(z):=\arg\bigl(J_0(z)+iJ_1(z)\bigr)$, continuous on $[0,\infty)$ with $\psi(0)=0$.

\begin{proposition}[The endpoint layer]\label{prop:bessel}
For fixed $k\ge1$,
\begin{equation}\label{eq:bessellaw}
\begin{gathered}
\lim_{n\to\infty}d_k^{(n)}=d_k:=\psi(j_{5/4,k})-k\pi-\frac\pi8,\\
d_k=-\frac{\frac{17}4-\sqrt2}{8\pi\,(k+\frac38)}+O(k^{-2})=-\frac{0.11283\ldots}{k+\frac38}+O(k^{-2}).
\end{gathered}
\end{equation}
For $Z_n(-\frac34,-\frac34)$, with the nodes numbered $\theta_1<\theta_2<\dots$ from $\theta=0$ and $d_k^{(n)}:=\chi(\theta_k)-(k-1)\pi-\Phi^*(\theta_k)$, the limit is $\psi(j_{-3/4,k})-(k-1)\pi-\frac\pi8=\frac{\sqrt2-\frac14}{8\pi(k-\frac58)}+O(k^{-2})=\frac{0.04632\ldots}{k-\frac58}+O(k^{-2})$.
\end{proposition}
\begin{proof}
The $k$-th interior node of $X_n(\frac54)$ is the $k$-th zero of $P^{(5/4,5/4)}_{n-2}(\cos\theta)$, and $(n-\frac14)\theta_k\to j_{5/4,k}$ for fixed $k$~\cite[Thm.~8.1.2]{Sz}; hence $N\theta_k\to j_{5/4,k}$. By the Mehler--Heine formula~\cite[Thm.~8.1.1]{Sz}, $P_{n-1}(\cos(z/N))\to J_0(z)$ uniformly on compact sets of the complex plane, hence together with the $z$-derivative: $\frac1N\frac{\dd}{\dd\theta}P_{n-1}(\cos\theta)\big|_{\theta=z/N}\to-J_1(z)$. In the notation of Proposition~\ref{prop:prufer}, $X=n\sqrt sP$ and $W=s^{3/2}P'(\cos\theta)=-\sqrt s\,\frac{\dd}{\dd\theta}P(\cos\theta)$, so at $\theta=z/N$ we get $X/(n\sqrt s)\to J_0(z)$ and $W/(N\sqrt s)\to J_1(z)$, uniformly on compact subsets of $[0,\infty)$. Since $J_0$ and $J_1$ have no common zero, the continuous arguments of $X+iW$ and of $J_0+iJ_1$, both vanishing at $z=0$, converge as well: $\chi(z/N)\to\psi(z)$ uniformly on compact sets. Therefore $\chi(\theta_k)\to\psi(j_{5/4,k})$, while $\Phi^*(\theta_k)\to\frac\pi8$, which is the first part of~\eqref{eq:bessellaw}. For the expansion we use Hankel's asymptotics~\cite[10.17.3]{DLMF}, with $\omega:=z-\frac\pi4$: $J_0(z)=\sqrt{2/(\pi z)}\,[\cos\omega+\frac1{8z}\sin\omega+O(z^{-2})]$ and $J_1(z)=\sqrt{2/(\pi z)}\,[\sin\omega+\frac3{8z}\cos\omega+O(z^{-2})]$, so that $J_0+iJ_1\propto e^{i\omega}+\frac1{8z}(\sin\omega+3i\cos\omega)+O(z^{-2})$ and
\[
\psi(z)=\omega+\frac{3\cos^2\omega-\sin^2\omega}{8z}+O(z^{-2})=z-\frac\pi4+\frac{1+2\sin2z}{8z}+O(z^{-2}),
\]
because $3\cos^2\omega-\sin^2\omega=1+2\cos2\omega$ and $\cos2\omega=\sin2z$. McMahon's expansion~\cite[10.21.19]{DLMF} gives $j_{a,k}=\beta-\frac{4a^2-1}{8\beta}+O(\beta^{-3})$ with $\beta=(k+\frac a2-\frac14)\pi$. For $a=\frac54$, $\beta=(k+\frac38)\pi$, $4a^2-1=\frac{21}4$ and $\sin2j_{5/4,k}=\sin(2\beta)+O(k^{-1})=\sin\frac{3\pi}4+O(k^{-1})=\frac{\sqrt2}2+O(k^{-1})$, so
\[
d_k=\beta-\frac\pi4-k\pi-\frac\pi8+\frac{1+\sqrt2}{8\beta}-\frac{21}{32\beta}+O(k^{-2})=\frac{4\sqrt2-17}{32\beta}+O(k^{-2}),
\]
which is~\eqref{eq:bessellaw}. For $Z_n(-\frac34,-\frac34)$ the nodes are the zeros of $P_n^{(-3/4,-3/4)}$, with $(n-\frac14)\theta_k\to j_{-3/4,k}$, $\beta=(k-\frac58)\pi$, $4a^2-1=\frac54$ and $\sin2\beta=\frac{\sqrt2}2$, which gives $\frac{4\sqrt2-1}{32\beta}$.
\end{proof}

An arbitrary node system $\mathbf y$ with angles $\theta_k$ has phases
\[
\chi(\theta_k)=\Phi(\theta_k)+\delta_k+m_k\pi,\qquad m_k\in\mathbb Z,\quad\delta_k\in(-\tfrac\pi2,\tfrac\pi2],
\]
for any smooth $\Phi$; the integers $m_k$ count the cells, and $m_{k+1}-m_k\ne1$ is a \emph{phase slip} (an empty or a doubly occupied cell), while the $\delta_k$ are the \emph{rough residuals}. 
\subsection{The phase form of the ground-state functional}\label{subsec:phasegs}
Let $w_0=(1-x^2)^{1/4}$ and
\begin{equation}\label{eq:dictw}
\begin{gathered}
w=w_0\,r,\qquad r(x)=(1-x)^{\gamma_1}(1+x)^{\gamma_2}\exp\Bigl(-2\sum_{m=1}^Ms_mT_m(x)\Bigr),\\
-\tfrac14<\gamma_1,\gamma_2<\tfrac54,
\end{gathered}
\end{equation}
the weights of Proposition~\ref{prop:groundstate} with a trigonometric polynomial as smooth factor ($T_m$ the Chebyshev polynomials); $\Lambda$ is defined on this whole range, while the asymptotic Theorem~\ref{thm:gaussW} covers the subrange $-\frac14<\gamma_i\le\frac34$, where $a_i=\frac14+\gamma_i\in(0,1]$. The Gauss--Lobatto nodes of $w$ are $\pm1$ together with the Gauss nodes of $(1-x)^{\frac54+\gamma_1}(1+x)^{\frac54+\gamma_2}R$, $R:=\exp(-2\sum s_mT_m)$, and for $\gamma_i>-\frac14$ the Gauss nodes of $(1-x)^{-\frac34+\gamma_1}(1+x)^{-\frac34+\gamma_2}R$ are a second node system with the same deficit by Theorem~\ref{thm:gaussW} when $\gamma_i\le\frac34$ (at $\gamma_i=-\frac14$, Fej\'er's case, this weight is not integrable and only the Lobatto representation applies). The Szeg\H{o} asymptotics of the orthogonal polynomials of these weights give, in the bulk, the Pr\"ufer phase
\begin{equation}\label{eq:dictPhi}
\Phi_w(\theta)=\frac\pi8+\frac{\pi\gamma_1}2-\Bigl(\frac14+\frac{\gamma_1+\gamma_2}2\Bigr)\theta+\sum_{m=1}^Ms_m\sin(m\theta):
\end{equation}
the slope is the density of the interior Lobatto nodes, $(n-2+\frac{\alpha_1+\alpha_2+1}2)/\pi$ with $\alpha_i=\frac54+\gamma_i$, and the sine series is $-\frac12$ times the conjugate function of $\log R(\cos\theta)=-2\sum s_m\cos(m\theta)$, the classical phase shift of the Szeg\H{o} function: $\Phi_w(\theta)=-\arg D_w(e^{i\theta})$, where $D_w$ is the Szeg\H{o} function of $w(\cos\theta)$ (see~\eqref{eq:szegophase}). The map $w\mapsto\Phi_w$ is a bijection from~\eqref{eq:dictw} (with $M$ arbitrary) onto the phases $\Phi$ with $\Phi(0)\in(0,\frac{3\pi}4)$, $\Phi(\pi)\in(-\frac{3\pi}4,0)$ and $\Phi-\Phi^*$ equal to a linear function plus a trigonometric sine polynomial. On this class the deficit functional $F$ coincides with the ground-state functional $\Lambda$ of Proposition~\ref{prop:groundstate}:
\begin{equation}\label{eq:FLambda}
\begin{aligned}
F[\Phi_w]&{}=\Lambda[w]\\
&{}=\cstar-\frac1{4\pi}\int_{-1}^1\!\!\int_{-1}^1\frac{w_0(x)w_0(y)}{(x-y)^2}\,\frac{\bigl(r(x)-r(y)\bigr)^2}{r(x)r(y)}\dd x\dd y .
\end{aligned}
\end{equation}
Theorem~\ref{thm:fullrange} proves~\eqref{eq:FLambda} for $-\frac14<\gamma_1,\gamma_2<\frac54$. In terms of $\Phi$ alone, with $g:=\log r$ the function determined by $\Phi-\Phi^*$ through~\eqref{eq:dictPhi}, \eqref{eq:FLambda} reads
\[
F[\Phi]=\cstar-\frac1{2\pi}\int_{-1}^1\!\!\int_{-1}^1\frac{w_0(x)w_0(y)}{(x-y)^2}\Bigl(\cosh\bigl(g(x)-g(y)\bigr)-1\Bigr)\dd x\dd y .
\]

\begin{lemma}[The gain depends only on the phase]\label{lem:gaincompare}
Let $\Phi$ be as in Definition~\ref{def:smoothphase}, and let $\mathbf y_n$ be node systems with angles $\theta_1<\dots<\theta_n$ and phases $\chi(\theta_k)=\Phi(\theta_k)+(k-1)\pi+\delta_k$ satisfying~\eqref{eq:deltabound}, with $\theta_k\ge ck/n$ for $k\le\frac n2$ with $\theta_k>0$ and $\pi-\theta_k\ge c(n+1-k)/n$ for $k>\frac n2$ with $\theta_k<\pi$. Let $\theta_k^0$ be the angles of $\mathbf x_n(\Phi)$. Then $\sum_k\bigl|n\lambda_n(\cos\theta_k)-n\lambda_n(\cos\theta^0_k)\bigr|\le C\frac{\log n}n$; in particular $n(2-\sum_k\lambda_n(y_k))\to\mathcal S[\Phi]$.
\end{lemma}
\begin{proof}
The function $\chi-\Phi$ is increasing with derivative at least $\frac3{13}(n-1)-\|\Phi'\|_\infty\ge cn$, and $(\chi-\Phi)(\theta_k)-(\chi-\Phi)(\theta_k^0)=\delta_k$, so $|\theta_k-\theta_k^0|\le|\delta_k|/(cn)$. By Lemma~\ref{lem:legendre-christoffel}(a) and the proof of Theorem~\ref{thm:prufer-lambda}(b), $\lambda_n(\cos\theta)=2\sin\theta/\varrho^2$ and $(\log\varrho^2)'=\cot\theta\cos2\chi-\sin2\chi$, hence
\[
\begin{aligned}
\frac{\dd}{\dd\theta}\lambda_n(\cos\theta)&{}=\frac2{\varrho^2}\bigl[\cos\theta-\sin\theta(\cot\theta\cos2\chi-\sin2\chi)\bigr]\\
&{}=\lambda_n(\cos\theta)\,\frac{2\sin\chi\sin(\theta+\chi)}{\sin\theta},
\end{aligned}
\]
so $|\frac{\dd}{\dd\theta}(n\lambda_n(\cos\theta))|\le2n\lambda_n(\cos\theta)/\sin\theta\le C(1+(n\sin\theta)^{-1})$. For $k\le\frac n2$ the segment between $\theta_k$ and $\theta_k^0$ lies in $[c'k/n,\frac\pi2+C/n]$ (both angles are $k\pi/n+O(1/n)$ and at least $c'k/n$; for $\theta_k^0$ see the remarks after Theorem~\ref{thm:psd}), where $\sin\theta\ge c''k/n$; symmetrically for $k>\frac n2$. Hence $|n\lambda_n(\cos\theta_k)-n\lambda_n(\cos\theta_k^0)|\le C|\theta_k-\theta_k^0|\le C|\delta_k|/n\le C/(n\min(k,n+1-k))$, and the sum over $k$ is $O(\log n/n)$. If $\Phi(0)=0$, so that $\theta_1^0=0$, then $\theta_1\le C/n$ (because $\chi(\theta)\ge\frac3{13}(n-1)\theta$ and $\chi(\theta_1)=\Phi(\theta_1)+\delta_1$ is bounded), and the two terms $n\lambda_n(\cos\theta_1)$, $n\lambda_n(1)=2/n$ are $O(1/n)$; the same at $\pi$. Finally $n(2-\sum_k\lambda_n(y_k))=n(2-\sum_k\lambda_n(x_k))+O(\log n/n)\to\mathcal S[\Phi]$ by Proposition~\ref{prop:gain}.
\end{proof}
\subsection{The operator form of the phase kernel, and the resolvent in closed form}\label{subsec:opform}
\emph{Notation.} Let $\mathbb T=\mathbb R/2\pi\mathbb Z$ and $L^2(\mathbb T)=L^2((-\pi,\pi),\frac{\dd\theta}{2\pi})$, with $z=e^{i\theta}$. Let $P_+$ be the Riesz projection, the orthogonal projection of $L^2(\mathbb T)$ onto the Hardy space $H^2$, the closed span of $\{z^k:k\ge0\}$; let $P_0f:=\frac1{2\pi}\int_{-\pi}^\pi f$, $P_-:=1-P_+$, and $\overline P_+:=1-P_++P_0$, the orthogonal projection onto the closed span of $\{z^k:k\le0\}$, so that $\overline{P_+g}=\overline P_+\overline g$. The conjugation operator $\mathcal Cg=\tilde g$, $\mathcal C\cos k\theta=\sin k\theta$, $\mathcal C\sin k\theta=-\cos k\theta$ ($k\ge1$), $\mathcal C1=0$, is $\mathcal C=-i(2P_+-1-P_0)$, and for $g\in L^2(\mathbb T)$
\begin{equation}\label{eq:conjop}
(\mathcal Cg)(\theta)=\PV\frac1{2\pi}\int_{-\pi}^{\pi}\cot\frac{\theta-\theta'}2\,g(\theta')\dd\theta'\qquad\text{for a.e. }\theta .
\end{equation}
We identify $f\in L^2((0,\pi),\nu)$, $\nu=\frac{\dd\theta}\pi$, with its even extension to $(-\pi,\pi)$; this is an isometry onto the even functions in $L^2(\mathbb T)$. A phase $\Phi$ as in Definition~\ref{def:smoothphase} is extended to $(-\pi,0)$ as an odd function, $\Phi(-\theta):=-\Phi(\theta)$, and we put $u=u_\Phi:=e^{i\Phi}\in L^\infty(\mathbb T)$; thus $u(-\theta)=\overline{u(\theta)}$, and $u$ has jumps at $\theta=0$ and $\theta=\pi$ unless $\Phi(0),\Phi(\pi)\in\pi\mathbb Z$.

\begin{theorem}[Two projections]\label{thm:twoproj}
Let $\Phi$ be as in Definition~\ref{def:smoothphase}, regular or not, and $u=e^{i\Phi}$. For every $f\in L^2(\nu)$, as an even function on $\mathbb T$,
\begin{equation}\label{eq:twoproj}
\begin{gathered}
(1+\mathcal K_\Phi)f=\overline u\,P_+(uf)+u\,\overline P_+(\overline uf),\\
\text{and}\qquad(1+\mathcal K_\Phi)f=2\operatorname{Re}\bigl[\overline u\,P_+(uf)\bigr]\quad\text{if $f$ is real.}
\end{gathered}
\end{equation}
Consequently:
\begin{enumerate}
\item[(a)] $0\preceq1+\mathcal K_\Phi\preceq2$, that is, $\sigma(\mathcal K_\Phi)\subset[-1,1]$, and $\langle(1+\mathcal K_\Phi)f,f\rangle_{L^2(\nu)}=2\,\|P_+(uf)\|^2_{L^2(\mathbb T)}$ for real $f$;
\item[(b)] $\|\mathcal K_\Phi-\mathcal K_\Psi\|\le4\|\Phi-\Psi\|_\infty$ for any two such phases;
\item[(c)] the hypothesis $\inf\operatorname{spec}\mathcal K_\Phi>-1$ of Corollary~\ref{cor:psd}(b) is equivalent to $-1\notin\sigma(\mathcal K_\Phi)$, and $c_\Phi$ is a positive semidefinite kernel if and only if $\|P_+(uf)\|^2\ge\frac12\|f\|^2$ for all real even $f$;
\item[(d)] if $\kappa:=\min_{[0,\pi]}\cos2\Phi>0$, that is, $\|\Phi\|_\infty<\frac\pi4$, then $1+\mathcal K_\Phi\succeq\frac{2\kappa^4}{4+\kappa^4}$; in particular $-1\notin\sigma(\mathcal K_\Phi)$.
\end{enumerate}
\end{theorem}
\begin{proof}
Let $f\in L^2(\nu)$ and $0<\theta<\pi$. Since $\Phi$ is odd, $\Phi(\theta)+\Phi(\theta')=\Phi(\theta)-\Phi(-\theta')$, and $\cos\Phi(\theta)\cos\Phi(\theta')=\frac12\cos(\Phi(\theta)-\Phi(\theta'))+\frac12\cos(\Phi(\theta)-\Phi(-\theta'))$. So the three terms of~\eqref{eq:cPhi} are $k(\theta,\theta')+k(\theta,-\theta')$ with
\[
\begin{aligned}
k(\theta,\theta')&{}:=\frac{\sin(\Phi(\theta)-\Phi(\theta'))}{2\tan\frac{\theta-\theta'}2}+\frac12\cos\bigl(\Phi(\theta)-\Phi(\theta')\bigr)\\
&{}=\operatorname{Im}\bigl(u(\theta)\overline{u(\theta')}\bigr)\,\tfrac12\cot\tfrac{\theta-\theta'}2+\tfrac12\operatorname{Re}\bigl(u(\theta)\overline{u(\theta')}\bigr),
\end{aligned}
\]
and, $f$ being even, $(\mathcal K_\Phi f)(\theta)=\frac1\pi\int_{-\pi}^\pi k(\theta,\theta')f(\theta')\dd\theta'$. The integral converges absolutely for every $\theta\in(0,\pi)$ (near $\theta'=\theta$ the kernel is bounded because $\Phi$ is Lipschitz on $(0,\pi)$, and $\cot\frac{\theta-\theta'}2$ is bounded elsewhere), so it is the limit of the integrals over $|\theta-\theta'|>\epsilon$. Writing $\operatorname{Im}(u\overline{u'})=\frac1{2i}(u\overline{u'}-\overline uu')$ and using~\eqref{eq:conjop} for $\overline uf$ and $uf$,
\[
\mathcal K_\Phi f=\frac1{2i}\bigl[u\,\mathcal C(\overline uf)-\overline u\,\mathcal C(uf)\bigr]+\frac12\bigl[u\,P_0(\overline uf)+\overline u\,P_0(uf)\bigr]\qquad\text{a.e.}
\]
Insert $\mathcal C=-i(2P_+-1-P_0)$: the first bracket becomes $-\frac12[2uP_+\overline u-2\overline uP_+u-uP_0\overline u+\overline uP_0u]f$, and therefore
\begin{gather*}
\mathcal K_\Phi=\overline uP_+u-uP_+\overline u+uP_0\overline u,\\
1+\mathcal K_\Phi=\overline uP_+u+u(1-P_++P_0)\overline u=\overline uP_+u+u\overline P_+\overline u
\end{gather*}
on even functions, where $u$ and $\overline u$ act by multiplication. For real $f$, $u\overline P_+(\overline uf)=\overline{\overline uP_+(uf)}$, which gives the second form in~\eqref{eq:twoproj}. Since $u$ is unimodular, $\overline uP_+u$ and $u\overline P_+\overline u$ are orthogonal projections on $L^2(\mathbb T)$, and the reflection $\theta\mapsto-\theta$ exchanges them, so their sum maps even functions to even functions and satisfies $0\preceq\overline uP_+u+u\overline P_+\overline u\preceq2$. This is (a), with $\langle\overline uP_+(uf),f\rangle=\|P_+(uf)\|^2$ and $\|\overline P_+(\overline uf)\|=\|P_+(uf)\|$ for real $f$. For (b), $\|\overline uP_+u-\overline vP_+v\|\le2\|u-v\|_\infty\le2\|\Phi-\Psi\|_\infty$, and the same for the second projection. (c) restates (a): the spectrum is closed and contained in $[-1,1]$, and $\mathcal K_\Phi\succeq0$ means $\langle(1+\mathcal K_\Phi)f,f\rangle\ge\|f\|^2$; positive semidefiniteness of the continuous kernel $c_\Phi$ on $(0,\pi)^2$ is equivalent to $\mathcal K_\Phi\succeq0$.

(d) Since $\mathcal K_\Phi$ has a real kernel, by (a) it suffices to show $p:=\|P_+(uf)\|^2\ge\kappa^4/(4+\kappa^4)$ for real $f$ with $\|f\|=1$; as $\kappa\le1$, we may assume $p<\frac12$. Put $F:=uf$ and $G:=F-P_+F$, which has only negative frequencies, and $\|G\|^2=1-p$. Since $f$ is real, $\overline F=\overline uf=\overline vF$ with $v:=u^2$. Let $P_+^0:=P_+-P_0$. Then $P_+^0\overline F=\overline G$, and $\overline F=\overline vP_+F+\overline vG$ gives $\|P_+^0(\overline vG)\|\ge\|G\|-\|P_+F\|=\sqrt{1-p}-\sqrt p>0$. Hence $\|(1-P_+)(\overline vG)\|^2\le\|G\|^2-\|P_+^0(\overline vG)\|^2\le2\sqrt{p(1-p)}$. As $G=(1-P_+)G$ and $\operatorname{Re}\overline v=\cos2\Phi\ge\kappa$,
\[
\begin{aligned}
\kappa\,(1-p)&{}\le\operatorname{Re}\langle\overline vG,G\rangle=\operatorname{Re}\bigl\langle(1-P_+)(\overline vG),G\bigr\rangle\\
&{}\le\bigl(2\sqrt{p(1-p)}\bigr)^{1/2}(1-p)^{1/2},
\end{aligned}
\]
that is, $\kappa^4(1-p)\le4p$.
\end{proof}
\subsubsection*{The dictionary is the Szeg\H{o} function}

Let $\mathcal W$ be the set of weights $w(x)=(1-x)^{a_1}(1+x)^{a_2}h(x)$ with $0<a_1,a_2<1$ and $h\in C^3[-1,1]$ positive. For $w\in\mathcal W$ let
\[
D_w(z):=\exp\Bigl(\frac1{4\pi}\int_{-\pi}^{\pi}\log w(\cos t)\,\frac{e^{it}+z}{e^{it}-z}\dd t\Bigr)\qquad(|z|<1)
\]
be the Szeg\H{o} function of the even weight $w(\cos\theta)$ on the circle~\cite[Section~10.2]{Sz}: $D_w$ is analytic and zero-free in the disc, has real Taylor coefficients, $D_w(0)>0$, and $|D_w(e^{i\theta})|^2=w(\cos\theta)$. Since $1\mp\cos\theta=\frac12|1\mp e^{i\theta}|^2$,
\[
D_w(z)=2^{-(a_1+a_2)/2}(1-z)^{a_1}(1+z)^{a_2}D_h(z),
\]
with the principal branches, where $D_h$ is the Szeg\H{o} function of $h(\cos\theta)$; as $\log h(\cos\theta)\in C^3(\mathbb T)$, $D_h$ extends to a zero-free $C^2$ function on the closed disc, with $\arg D_h(e^{i\theta})=\frac12\,\mathcal C[\log h(\cos\cdot)](\theta)$. For $0<\theta<\pi$, $\arg(1-e^{i\theta})=\frac{\theta-\pi}2$ and $\arg(1+e^{i\theta})=\frac\theta2$, so
\begin{equation}\label{eq:szegophase}
\begin{gathered}
\Phi_w(\theta):=-\arg D_w(e^{i\theta})=\frac{\pi a_1}2-\frac{a_1+a_2}2\,\theta-\frac12\,\mathcal C\bigl[\log h(\cos\cdot)\bigr](\theta)\\
(0<\theta<\pi).
\end{gathered}
\end{equation}
This is a phase in the sense of Definition~\ref{def:smoothphase}: $\Phi_w\in C^2[0,\pi]$, $\Phi_w(0)=\frac{\pi a_1}2\in(0,\frac\pi2)$ and $\Phi_w(\pi)=-\frac{\pi a_2}2\in(-\frac\pi2,0)$, because the conjugate function of an even function vanishes at $0$ and $\pi$.

In the rest of this subsection $L^2_{\rm e}$ and $L^2_{\rm o}$ denote the real even and the real odd functions in $L^2(\mathbb T)$; $L^2_{\rm e}$ is identified with the real functions in $L^2(\nu)$, as above. For a phase $\Phi$ as in Definition~\ref{def:smoothphase} put
\begin{gather*}
a_1:=\tfrac2\pi\Phi(0),\qquad a_2:=-\tfrac2\pi\Phi(\pi),\\
\Phi_{\rm lin}(\theta):=\tfrac\pi2a_1-\tfrac{a_1+a_2}2\,\theta,\qquad\Phi_0:=\Phi-\Phi_{\rm lin},
\end{gather*}
so that $a_1,a_2\in[0,2)$ and $\Phi_0$ vanishes at $0$ and at $\pi$; let $\mathfrak g_\Phi:=2\,\mathcal C\Phi_0$ be twice the conjugate function of the odd extension of $\Phi_0$, and define
\begin{equation}\label{eq:wPhi}
\begin{gathered}
w_\Phi(x):=(1-x)^{a_1}(1+x)^{a_2}R_\Phi(x),\\
R_\Phi(\cos\theta):=e^{\mathfrak g_\Phi(\theta)},\qquad v_\Phi(x):=\frac{\sqrt{1-x^2}}{w_\Phi(x)} .
\end{gathered}
\end{equation}
For $\Phi=\Phi_w$ with $w\in\mathcal W$ the weight $w_\Phi$ is a constant multiple of $w$, by~\eqref{eq:szegophase} and $\mathcal C^2g=-g+P_0g$. For $a\in L^2_{\rm e}$ we write $w^{1/2}a$ for the function $w(\cos\theta)^{1/2}a(\theta)$, and put
\begin{equation}\label{eq:Tdef}
\begin{gathered}
Ta:=w^{-1/2}\,\mathcal C\bigl[w^{1/2}a\bigr],\\
\operatorname{dom}T:=\bigl\{a\in L^2_{\rm e}:\ Ta\in L^2(\mathbb T)\bigr\},\qquad w=w_\Phi;
\end{gathered}
\end{equation}
$Ta$ is an odd function. For a function $h$ on $\mathbb T$ let $h^\sharp(\theta):=\overline{h(-\theta)}$.

\begin{lemma}[The weight of a phase, and the range of $\overline uP_+u$]\label{lem:graphT}
Let $\Phi$ be as in Definition~\ref{def:smoothphase}, $u=e^{i\Phi}$, and let $w=w_\Phi$, $R=R_\Phi$, $v=v_\Phi$, $\mathfrak g=\mathfrak g_\Phi$ and $T$ be as in~\eqref{eq:wPhi} and~\eqref{eq:Tdef}.
\begin{enumerate}
\item[(a)] $\mathfrak g$ is even and continuous on $\mathbb T$, so $R$ is positive and continuous on $[-1,1]$. If $\Phi\in C^3[0,\pi]$, then moreover $\mathfrak g\in C^1(\mathbb T)\cap C^2(\mathbb T\setminus\{0,\pi\})$, $|\mathfrak g'(\theta)|\le C|\sin\theta|\,(1+|\log|\sin\theta||)$ and $|\mathfrak g''(\theta)|\le C(1+|\log|\sin\theta||)$; hence $R\in C^2(-1,1)$, and $(1-x^2)|R'|+(1-x^2)^2|R''|$ is bounded on $(-1,1)$.
\item[(b)] $\mathcal C[\log w(\cos\cdot)]=-2\Phi$ on $(0,\pi)$.
\item[(c)] $w$ is bounded, and the outer function $D$ with $|D|^2=w(\cos\theta)$ belongs to $H^\infty$ and satisfies $D/|D|=\overline u$, that is, $u=|D|/D$, almost everywhere on $\mathbb T$.
\item[(d)] $\{a+iTa:\ a\in\operatorname{dom}T\}=\{h\in\overline uH^2:\ h^\sharp=h\}$. In particular the graph of $T$ is closed in $L^2_{\rm e}\times L^2_{\rm o}$.
\item[(e)] For every $f\in L^2_{\rm e}$ the function $a:=\frac12(1+\mathcal K_\Phi)f$ belongs to $\operatorname{dom}T$, $\overline uP_+(uf)=a+iTa$, and
\begin{equation}\label{eq:graphid}
\langle f-a,b\rangle=\langle Ta,Tb\rangle\qquad\text{for all }b\in\operatorname{dom}T .
\end{equation}
\item[(f)] Let $a,b\in\operatorname{dom}T$ with $a(\theta)=\alpha(\cos\theta)$ and $b(\theta)=\beta(\cos\theta)$, and put $\psi_a:=w^{1/2}\alpha/\sqrt{1-x^2}$ and $\psi_b:=w^{1/2}\beta/\sqrt{1-x^2}$ on $(-1,1)$. Then, with $\Hil$ as in~\eqref{eq:Lambda},
\begin{gather*}
Ta(\theta)=-\frac{\sin\theta}\pi\,w(\cos\theta)^{-1/2}\,(\Hil\psi_a)(\cos\theta)\qquad(0<\theta<\pi),\\
\langle a,b\rangle=\frac1\pi\int_{-1}^1\psi_a\psi_b\,v\dd x,\qquad\langle Ta,Tb\rangle=\frac1{\pi^3}\int_{-1}^1\Hil\psi_a\,\Hil\psi_b\,v\dd x .
\end{gather*}
So $a\mapsto\psi_a$ is an isometry of $L^2_{\rm e}$ onto $L^2_v:=L^2\bigl((-1,1),v\frac{\dd x}\pi\bigr)$, $\operatorname{dom}T$ corresponds to $\{\psi\in L^2_v:\Hil\psi\in L^2_v\}$, and $\|Ta\|=\|\frac1\pi\Hil\psi_a\|_{L^2_v}$.
\end{enumerate}
\end{lemma}
\begin{proof}
(a) The odd extension of $\Phi_0$ is $C^1$ on $\mathbb T$ with a Lipschitz derivative, because $\Phi_0(0)=\Phi_0(\pi)=0$; so $\mathfrak g=2\,\mathcal C\Phi_0$ is continuous, and even because $\Phi_0$ is odd. Now let $\Phi\in C^3[0,\pi]$. The second derivative $\psi_2$ of the odd extension of $\Phi_0$, defined off $\{0,\pi\}$, is odd and piecewise $C^1$, with the jumps $2\Phi_0''(0)$ at $0$ and $-2\Phi_0''(\pi)$ at $\pi$. Let $\beta(\theta):=\sum_{m\ge1}\frac{\sin m\theta}m$, which equals $\frac{\pi-\theta}2$ on $(0,2\pi)$ and has the jump $\pi$ at $0$. Then $\lambda:=\psi_2-\frac{2\Phi_0''(0)}\pi\beta+\frac{2\Phi_0''(\pi)}\pi\beta(\cdot-\pi)$ is Lipschitz on $\mathbb T$. The conjugate function commutes with differentiation, $\mathcal C\beta=-\sum_m\frac{\cos m\theta}m=\log|2\sin\frac\theta2|$, and $\mathcal C$ maps Lipschitz functions to H\"older continuous functions (Privalov's theorem~\cite[Ch.~III, \S13]{Zy02}). Hence $\mathfrak g'=2\,\mathcal C[\Phi_0']$ is continuous and
\[
\mathfrak g''=\frac{4\Phi_0''(0)}\pi\log\Bigl|2\sin\frac\theta2\Bigr|-\frac{4\Phi_0''(\pi)}\pi\log\Bigl|2\cos\frac\theta2\Bigr|+2\,\mathcal C\lambda
\]
off $\{0,\pi\}$, which gives the bound for $\mathfrak g''$. The conjugate of an odd function is even, so $\mathfrak g'$ is odd, $\mathfrak g'(0)=\mathfrak g'(\pi)=0$, and integrating $\mathfrak g''$ gives the bound for $\mathfrak g'$. Since $\frac{\dd}{\dd x}=-\frac1{\sin\theta}\frac{\dd}{\dd\theta}$, we get $R'=-R\,\mathfrak g'/\sin\theta$ and $R''=R\,(\mathfrak g'^2+\mathfrak g''-\mathfrak g'\cot\theta)/\sin^2\theta$, hence $|R'|\le C(1+|\log(1-x^2)|)$ and $|R''|\le C(1+|\log(1-x^2)|)/(1-x^2)$.

(b) From the Fourier series
\begin{gather*}
\log(1-\cos\theta)=-\log2-2\sum_{m\ge1}\frac{\cos m\theta}m,\\
\log(1+\cos\theta)=-\log2+2\sum_{m\ge1}(-1)^{m+1}\frac{\cos m\theta}m
\end{gather*}
we get $\mathcal C[\log(1-\cos\theta)]=-2\beta(\theta)=\theta-\pi$ and $\mathcal C[\log(1+\cos\theta)]=\theta$ on $(0,\pi)$. Moreover $\mathcal C\mathfrak g=2\,\mathcal C^2\Phi_0=-2\Phi_0$, because the odd function $\Phi_0$ has mean zero. Hence $\mathcal C[\log w(\cos\cdot)]=a_1(\theta-\pi)+a_2\theta-2\Phi_0=-2\Phi_{\rm lin}-2\Phi_0$ on $(0,\pi)$.

(c) $w$ is bounded because $a_1,a_2\ge0$ and $R$ is continuous, by (a), so $D\in H^\infty$; by (b), $\arg D=\frac12\mathcal C[\log w(\cos\cdot)]=-\Phi$ on $(0,\pi)$, and on $(-\pi,0)$ both $\arg D$ and $-\Phi$ are the odd extensions.

(d) By (c), $\overline u=D/|D|=w^{-1/2}D$ on $\mathbb T$. Let $a\in\operatorname{dom}T$ and $F:=w^{1/2}a+i\,\mathcal C[w^{1/2}a]=2P_+(w^{1/2}a)-P_0(w^{1/2}a)\in H^2$. Then $|F/D|=w^{-1/2}|F|=|a+iTa|\in L^2(\mathbb T)$, so $A:=F/D\in H^2$ by Smirnov's theorem, and $\overline uA=w^{-1/2}F=a+iTa$; moreover $(a+iTa)^\sharp=a+iTa$, because $a$ is even, $Ta$ is odd, and both are real. Conversely let $h=\overline uA$ with $A\in H^2$ and $h^\sharp=h$. Then $F:=DA\in H^2$, $h=w^{-1/2}F$ and $F^\sharp=F$, so the Fourier coefficients $c_m$ of $F$ are real: $\operatorname{Re}F=\sum_{m\ge0}c_m\cos m\theta$ is even and $\operatorname{Im}F=\sum_{m\ge1}c_m\sin m\theta=\mathcal C[\operatorname{Re}F]$. With $a:=\operatorname{Re}h=w^{-1/2}\operatorname{Re}F\in L^2_{\rm e}$ this gives $\operatorname{Im}h=w^{-1/2}\mathcal C[w^{1/2}a]=Ta\in L^2$, so $a\in\operatorname{dom}T$ and $h=a+iTa$. The set on the right is closed in $L^2(\mathbb T)$, and $h\mapsto(\operatorname{Re}h,\operatorname{Im}h)$ is an isometry, so the graph of $T$ is closed.

(e) Let $h:=\overline uP_+(uf)\in\overline uH^2$. Since $u^\sharp=u$, $f^\sharp=f$ and $(P_+k)^\sharp=P_+(k^\sharp)$ (the map $k\mapsto k^\sharp$ conjugates every Fourier coefficient), $h^\sharp=h$, and by (d) $h=a+iTa$ with $a=\operatorname{Re}h\in\operatorname{dom}T$; by~\eqref{eq:twoproj}, $a=\frac12(1+\mathcal K_\Phi)f$. Since $\overline uP_+u$ is the orthogonal projection of $L^2(\mathbb T)$ onto $\overline uH^2$, the function $f-h$ is orthogonal to $b+iTb$ for every $b\in\operatorname{dom}T$, by (d). The real part of $\langle(f-a)-iTa,\,b+iTb\rangle_{L^2(\mathbb T)}$ is $\langle f-a,b\rangle-\langle Ta,Tb\rangle$, which is~\eqref{eq:graphid}.

(f) For an even function $k(\theta)=\gamma(\cos\theta)$ and $0<\theta<\pi$, pairing $t$ with $-t$ in~\eqref{eq:conjop} and using $\cot\frac{\theta-t}2+\cot\frac{\theta+t}2=\frac{2\sin\theta}{\cos t-\cos\theta}$,
\begin{gather*}
(\mathcal Ck)(\theta)=\frac{\sin\theta}\pi\PV\int_0^\pi\frac{k(t)\dd t}{\cos t-\cos\theta}=-\frac{\sin\theta}\pi\PV\int_{-1}^1\frac{\gamma(y)}{\sqrt{1-y^2}}\,\frac{\dd y}{x-y},\\
x=\cos\theta .
\end{gather*}
With $\gamma=w^{1/2}\alpha$ this is the formula for $Ta$. The substitution $x=\cos\theta$, $\dd\theta=\dd x/\sqrt{1-x^2}$, gives $\langle a,b\rangle=\frac1\pi\int\alpha\beta\frac{\dd x}{\sqrt{1-x^2}}=\frac1\pi\int\psi_a\psi_b\,v\dd x$, and
\[
\langle Ta,Tb\rangle=\frac1\pi\int_0^\pi\frac{\sin^2\theta}{\pi^2w(\cos\theta)}\,(\Hil\psi_a\,\Hil\psi_b)(\cos\theta)\dd\theta=\frac1{\pi^3}\int_{-1}^1\Hil\psi_a\,\Hil\psi_b\,v\dd x .
\]
The formula for $Ta$ holds for every $a\in L^2_{\rm e}$, which gives the description of $\operatorname{dom}T$.
\end{proof}
\begin{lemma}[Symmetric form of $\Lambda$]\label{lem:Lambdasym}
Let $w=(1-x)^{a_1}(1+x)^{a_2}R$ with $0\le a_1,a_2<\frac32$, where $R$ is positive and continuous on $[-1,1]$, $R\in C^2(-1,1)$, and $(1-x^2)|R'|+(1-x^2)^2|R''|$ is bounded. Let $v:=\sqrt{1-x^2}/w$, let $f$ and $g$ be the functions $w$ and $v$ extended by $0$ outside $[-1,1]$, and $r:=w/w_0$ with $w_0=(1-x^2)^{1/4}$.
\begin{enumerate}
\item[(a)] The function $(f(x)-f(t))(g(x)-g(t))/(x-t)^2$ is absolutely integrable on $\mathbb R^2$, and
\begin{equation}\label{eq:Lambdasym}
\begin{aligned}
\Lambda[w]&:=\frac1{4\pi}\iint_{\mathbb R^2}\frac{(f(x)-f(t))(g(x)-g(t))}{(x-t)^2}\dd x\dd t\\
&\;=\cstar-\frac1{4\pi}\int_{-1}^1\!\!\int_{-1}^1\frac{w_0(x)\,w_0(y)}{(x-y)^2}\,\frac{\bigl(r(x)-r(y)\bigr)^2}{r(x)\,r(y)}\dd x\dd y .
\end{aligned}
\end{equation}
In particular $\Lambda[w]\le\cstar$, with equality if and only if $w$ is a constant multiple of $w_0$. If $a_1,a_2>0$ and $R\in C^2[-1,1]$, this $\Lambda[w]$ is the functional~\eqref{eq:Lambda}.
\item[(b)] $G:=\frac1\pi\Hil v$ belongs to $C^1(-1,1)$, with
\begin{equation}\label{eq:Gprime}
\begin{gathered}
\pi\,G'(x)=\lim_{\eta\to0}\int_{|t-x|>\eta}\frac{g(x)-g(t)}{(x-t)^2}\dd t\\
(-1<x<1,\ t\in\mathbb R),
\end{gathered}
\end{equation}
$wG'\in L^1(-1,1)$, and $\frac12\int_{-1}^1w\,G'\dd x=\Lambda[w]$.
\end{enumerate}
\end{lemma}
\begin{proof}
Let $d(x):=1-|x|$. Near the endpoint $1$ put $a:=a_1$ and $b:=\frac12-a_1\in(-1,\frac12]$; near $-1$ the same with $a_2$. The hypotheses on $R$ give
\begin{equation}\label{eq:fgest}
\begin{gathered}
f\le Cd^a,\quad|f'|\le Cd^{a-1},\quad|f''|\le Cd^{a-2},\\
g\le Cd^b,\quad|g'|\le Cd^{b-1},\quad|g''|\le Cd^{b-2}
\end{gathered}
\end{equation}
on $(-1,1)$, with $a\ge0$, $b>-1$ and $a+b=\frac12$.

(a) The proof of Proposition~\ref{prop:groundstate} uses its hypotheses only through~\eqref{eq:fgest}, with $a>0$ and $R\in C^2[-1,1]$ for the first step (the identity $2\pi\Lambda[w]=\int g\,\Hil f'$ for the functional~\eqref{eq:Lambda}, which needs $f(\pm1)=0$), and with $a\ge0$ for the absolute integrability of the symmetric integrand and for the subtraction of the same formula with $r\equiv1$, where $\frac1{4\pi}\iint_{\mathbb R^2}(w_0(x)-w_0(t))^2(x-t)^{-2}\dd x\dd t=\Lambda[w_0]=\cstar$. This gives (a).

(b) For $-1<x<1$, $\pi G(x)=\int_{-1}^1\frac{g(t)-g(x)}{x-t}\dd t+g(x)\log\frac{1+x}{1-x}$, where the integrand is continuous at $t=x$. Differentiation under the integral sign is justified because $g\in C^2(-1,1)\cap L^1$, and gives
\[
\pi G'(x)=-\int_{-1}^1\frac{g(t)-g(x)-g'(x)(t-x)}{(x-t)^2}\dd t+g'(x)\log\frac{1+x}{1-x}+\frac{2g(x)}{1-x^2},
\]
a continuous function of $x$. Since $\int_{\eta<|t-x|,\,|t|<1}\frac{t-x}{(x-t)^2}\dd t=\log\frac{1-x}{1+x}$ for small $\eta$ and $\int_{|t|>1}\frac{\dd t}{(x-t)^2}=\frac2{1-x^2}$, this is~\eqref{eq:Gprime}. Next we bound the truncated integrals in~\eqref{eq:Gprime} uniformly in $\eta$, for $x$ near $1$. On $\eta<|t-x|\le\frac12d(x)$ the linear term $g'(x)(t-x)$ integrates to zero, so this part is at most $\frac12d(x)\sup_{|s-x|\le d(x)/2}|g''(s)|\le Cd(x)^{b-1}$. On $|t-x|>\frac12d(x)$ we have $|g(x)|\int\frac{\dd t}{(x-t)^2}\le Cd(x)^{b-1}$; the part of $\int|g(t)|(x-t)^{-2}\dd t$ with $t>x$ is at most $\frac4{d(x)^2}\int_0^{d(x)/2}C\tau^b\dd\tau\le Cd(x)^{b-1}$; the part with $0\le t<x-\frac12d(x)$, where $x-t\ge\frac13d(t)$, is at most $C\int_{d(x)}^1\tau^{b-2}\dd\tau\le Cd(x)^{b-1}$; and the part with $t<0$ is at most $C\|g\|_{L^1}$. So the truncated integrals are bounded by $C(d(x)^{b-1}+1)$, and $f(x)\,(d(x)^{b-1}+1)\le C(d(x)^{-1/2}+1)$ is integrable. By dominated convergence, and then exchanging $x$ and $t$ in the truncated integrals (which converge absolutely) and averaging,
\[
\begin{aligned}
\int_{-1}^1f\,\pi G'\dd x&{}=\lim_{\eta\to0}\iint_{|x-t|>\eta}\frac{f(x)\bigl(g(x)-g(t)\bigr)}{(x-t)^2}\dd t\dd x\\
&{}=\frac12\iint_{\mathbb R^2}\frac{(f(x)-f(t))(g(x)-g(t))}{(x-t)^2}\dd x\dd t
\end{aligned}
\]
by (a). Dividing by $2\pi$ gives $\frac12\int wG'=\Lambda[w]$.
\end{proof}
By Lemma~\ref{lem:graphT}(a), the weight $w_\Phi$ of a phase $\Phi\in C^3[0,\pi]$ with $\Phi(0)<\frac{3\pi}4$ and $\Phi(\pi)>-\frac{3\pi}4$ satisfies the hypotheses of Lemma~\ref{lem:Lambdasym}.
\begin{theorem}[The resolvent on the full range]\label{thm:fullrange}
Let $\Phi$ be as in Definition~\ref{def:smoothphase}, and let $w=w_\Phi$, $v=v_\Phi$ and $T$ be as in~\eqref{eq:wPhi} and~\eqref{eq:Tdef}.
\begin{enumerate}
\item[(a)] If $\Phi(0)<\frac{3\pi}4$ and $\Phi(\pi)>-\frac{3\pi}4$, then $T$ is a bounded operator from $L^2_{\rm e}$ to $L^2_{\rm o}$, $1+\mathcal K_\Phi$ is invertible, and
\begin{equation}\label{eq:Tinverse}
\begin{gathered}
(1+\mathcal K_\Phi)^{-1}=\tfrac12\bigl(1+T^*T\bigr),\\
\min\sigma(1+\mathcal K_\Phi)=\frac2{1+\|T\|^2}>0 .
\end{gathered}
\end{equation}
\item[(b)] If moreover $\Phi\in C^3[0,\pi]$, the kernel of $\mathcal K_\Phi(1+\mathcal K_\Phi)^{-1}$ is a Loewner kernel: with $G:=\frac1\pi\Hil v$ on $(-1,1)$, for all $\theta,\theta'\in(0,\pi)$, $x=\cos\theta$, $x'=\cos\theta'$,
\begin{equation}\label{eq:rfull}
\begin{gathered}
r_\Phi(\theta,\theta')=\tfrac12\sqrt{w(x)\,w(x')}\;G[x,x'],\\
\text{in particular}\qquad r_\Phi(\theta,\theta)=\tfrac12\,w(x)\,G'(x).
\end{gathered}
\end{equation}
\item[(c)] Under the hypotheses of (b), $F[\Phi]=\frac12\int_{-1}^1w\,G'\dd x=\Lambda[w_\Phi]$, with $\Lambda$ as in~\eqref{eq:Lambdasym}, and
\[
\limsup_{n\to\infty}n\bigl(2-I(\mathbf x_n(\Phi))\bigr)\ \le\ F[\Phi]=\Lambda[w_\Phi]\ \le\ \cstar ,
\]
with $F[\Phi]=\cstar$ if and only if $\Phi=\Phi^*$. If the normalized kernel matrices of $\mathbf x_n(\Phi)$ are uniformly conditioned, in particular if $c_\Phi$ is positive semidefinite, then $n(2-I(\mathbf x_n(\Phi)))\to\Lambda[w_\Phi]$. For the linear phases, $F[\Phi_\varphi]=c(1+\frac{2\varphi}\pi)$ for $0\le\varphi<\frac{3\pi}4$, with the formula~\eqref{eq:main} for $c(\alpha)$, now for $1\le\alpha<\frac52$; this value is negative for $2<\alpha<\frac52$.
\item[(d)] If $\Phi(0)>\frac{3\pi}4$, then $f_0:=w^{1/2}/(1-x)$ is an eigenfunction of $\mathcal K_\Phi$ with the eigenvalue $-1$; if $\Phi(\pi)<-\frac{3\pi}4$, the same holds for $w^{1/2}/(1+x)$. In both cases $n(2-I(\mathbf x_n(\Phi)))\to-\infty$.
\item[(e)] If $\Phi(0)=\frac{3\pi}4$ or $\Phi(\pi)=-\frac{3\pi}4$, then $-1\in\sigma(\mathcal K_\Phi)$.
\end{enumerate}
\end{theorem}
\begin{proof}
(a) Here $b_i:=\frac12-a_i\in(-1,\frac12]$ and $v=(1-x)^{b_1}(1+x)^{b_2}/R$ with $R$ continuous and positive (Lemma~\ref{lem:graphT}(a)), so $v$ is the restriction to $(-1,1)$ of a weight on $\mathbb R$ of Muckenhoupt's class $A_2$, for instance $|1-x|^{b_1}|1+x|^{b_2}(1+|x|)^{-b_1-b_2}$ times a continuous function with positive bounds. By the theorem of Hunt, Muckenhoupt and Wheeden~\cite{HMW73} the Hilbert transform is bounded on $L^2$ of this weight, hence $\Hil$ is bounded on $L^2_v$. By Lemma~\ref{lem:graphT}(f), $\operatorname{dom}T=L^2_{\rm e}$ and $T$ is bounded, with $\|T\|$ equal to the norm of $\frac1\pi\Hil$ on $L^2_v$, and~\eqref{eq:graphid} says $f-a=T^*Ta$ with $a=\frac12(1+\mathcal K_\Phi)f$; that is, $\frac12(1+T^*T)(1+\mathcal K_\Phi)=1$ on $L^2_{\rm e}$. Since $1+T^*T\succeq1$ is invertible, $1+\mathcal K_\Phi=2(1+T^*T)^{-1}$, which is~\eqref{eq:Tinverse}.

(b) Let $\psi,\chi$ be bounded functions with compact support in $(-1,1)$, and write $\Hil_\pi:=\frac1\pi\Hil$. We have $v\in L^p(-1,1)$ for some $p>1$, and $\Hil_\pi\psi\in L^q$ for all $q<\infty$. Tricomi's relation~\cite{Tr51}, $\Hil_\pi(\varphi_1\Hil_\pi\varphi_2+\varphi_2\Hil_\pi\varphi_1)=\Hil_\pi\varphi_1\,\Hil_\pi\varphi_2-\varphi_1\varphi_2$ for $\varphi_i\in L^{p_i}$ with $\frac1{p_1}+\frac1{p_2}<1$, applied to $\varphi_1=v$ and $\varphi_2=\psi$, gives almost everywhere on $(-1,1)$
\[
\begin{aligned}
\Hil_\pi\bigl(v\,\Hil_\pi\psi\bigr)&{}=-v\psi+\bigl[G\,\Hil_\pi\psi-\Hil_\pi(\psi G)\bigr]\\
&{}=-v(x)\psi(x)+\frac1\pi\int_{-1}^1G[x,t]\,\psi(t)\dd t,
\end{aligned}
\]
where $G\in C^1(-1,1)$ by Lemma~\ref{lem:Lambdasym}(b), so that the last integrand is continuous. The Hilbert transform is antisymmetric, $\int p\,\Hil_\pi q=-\int q\,\Hil_\pi p$, so
\begin{align*}
\frac1\pi\int_{-1}^1v\,\Hil_\pi\psi\,\Hil_\pi\chi\dd x&=-\frac1\pi\int_{-1}^1\chi\,\Hil_\pi\bigl(v\,\Hil_\pi\psi\bigr)\dd x\\
&=\frac1\pi\int_{-1}^1v\psi\chi\dd x-\frac1{\pi^2}\int_{-1}^1\!\!\int_{-1}^1G[x,t]\,\psi(t)\chi(x)\dd t\dd x .
\end{align*}
Let $a,b\in L^2_{\rm e}$ be the functions with $\psi_a=\psi$ and $\psi_b=\chi$ in Lemma~\ref{lem:graphT}(f); they are bounded with compact support in $(0,\pi)$, and $\psi(t)\dd t=w(\cos\theta')^{1/2}a(\theta')\dd\theta'$ for $t=\cos\theta'$. By that lemma the last identity becomes
\begin{gather*}
\langle Ta,Tb\rangle=\langle a,b\rangle-2\iint_{[0,\pi]^2}r(\theta,\theta')\,a(\theta')\,b(\theta)\dd\nu(\theta')\dd\nu(\theta),\\
r(\theta,\theta'):=\tfrac12\sqrt{w(x)w(x')}\,G[x,x'] .
\end{gather*}
By (a), $\mathcal K_\Phi(1+\mathcal K_\Phi)^{-1}=1-(1+\mathcal K_\Phi)^{-1}=\frac12(1-T^*T)$, so $\langle b,\mathcal K_\Phi(1+\mathcal K_\Phi)^{-1}a\rangle=\iint r\,a\,b\dd\nu\dd\nu$ for all such $a,b$. The same holds with $r_\Phi(\theta,\theta')=c_\Phi(\theta,\theta')-\langle c_\Phi(\cdot,\theta),(1+\mathcal K_\Phi)^{-1}c_\Phi(\cdot,\theta')\rangle$ in place of $r$, by $\mathcal K_\Phi(1+\mathcal K_\Phi)^{-1}=\mathcal K_\Phi-\mathcal K_\Phi(1+\mathcal K_\Phi)^{-1}\mathcal K_\Phi$. Both kernels are continuous on the open square ($\theta\mapsto c_\Phi(\cdot,\theta)$ is continuous from $(0,\pi)$ to $L^2(\nu)$ by~\eqref{eq:cbound}), so they coincide on $(0,\pi)^2$, the diagonal included, where $G[x,x]=G'(x)$.

(c) By (b) and the definition~\eqref{eq:smoothphase},
\[
F[\Phi]=\int_0^\pi\sin\theta\,\frac12w(\cos\theta)G'(\cos\theta)\dd\theta=\frac12\int_{-1}^1wG'\dd x,
\]
which is $\Lambda[w]$ by Lemma~\ref{lem:Lambdasym}(b). By Lemma~\ref{lem:Lambdasym}(a), $\Lambda[w]\le\cstar$, with equality only if $w$ is a multiple of $w_0$, that is, $a_1=a_2=\frac14$ and $\mathfrak g$ constant; then $\Phi_0=-\frac12\mathcal C\mathfrak g=0$ and $\Phi=\Phi_{\rm lin}=\frac\pi8-\frac\theta4=\Phi^*$. The bound for the deficit is Corollary~\ref{cor:psd}(b), and the limit for uniformly conditioned kernel matrices is Theorem~\ref{thm:psd}. For the linear phases $\Phi_\varphi$ we have $a_1=a_2=\frac{2\varphi}\pi=\alpha-1$, $w=(1-x^2)^{\alpha-1}$ and $v=(1-x^2)^{3/2-\alpha}$. If $\alpha=1$, then $G=\frac1\pi\Hil\sqrt{1-t^2}=x$ and $F=\frac12\int G'=1=c(1)$. If $1<\alpha<\frac52$, Lemma~\ref{lem:hilbert} with $\nu=\frac32-\alpha$ gives $G(x)=-\frac1\pi B(-\frac12,\frac52-\alpha)\,x\,{}_2F_1(1,\alpha-1;\frac32;x^2)$, and $wG\to0$ at $\pm1$, so $F=-\frac12\int w'G=(\alpha-1)\int_{-1}^1x(1-x^2)^{\alpha-2}G(x)\dd x$. With $s=x^2$, termwise integration and Gauss's summation theorem,
\[
\begin{aligned}
&\int_0^1s^{1/2}(1-s)^{\alpha-2}\,{}_2F_1(1,\alpha-1;\tfrac32;s)\dd s\\
&\qquad{}=B(\tfrac32,\alpha-1)\,{}_2F_1(1,\alpha-1;\alpha+\tfrac12;1)=\frac{2\,\Gamma(\frac32)\Gamma(\alpha-1)}{\Gamma(\alpha-\frac12)},
\end{aligned}
\]
and with $B(-\frac12,\frac52-\alpha)=-2\sqrt\pi\,\Gamma(\frac52-\alpha)/\Gamma(2-\alpha)$ we get $F=2\Gamma(\alpha)\Gamma(\frac52-\alpha)/(\Gamma(2-\alpha)\Gamma(\alpha-\frac12))$.

(d) Let $a_1>\frac32$ and let $D$ be the outer function of Lemma~\ref{lem:graphT}(c). Since $w^{1/2}\asymp\theta^{a_1}$ near $\theta=0$, $f_0\in L^2(\nu)$. On $\mathbb T$, with $z=e^{i\theta}$, $1-\cos\theta=-\frac{(1-z)^2}{2z}$, so $uf_0=\overline D/(1-\cos\theta)=\overline k$ with $k(z):=-2zD(z)/(1-z)^2$, the factor $1/(1-\cos\theta)$ being real. The function $k$ is the quotient of a function of $H^\infty$ and the outer function $(1-z)^2$, and $|k|=f_0\in L^2(\mathbb T)$, so $k\in H^2$ by Smirnov's theorem, and $k(0)=0$. Hence $uf_0$ has only negative frequencies, $P_+(uf_0)=0$, and $(1+\mathcal K_\Phi)f_0=0$ by~\eqref{eq:twoproj}. For the deficit, fix $\varepsilon>0$ and let $P_\varepsilon$ be the multiplication by $\mathbf 1_{[\varepsilon,\pi-\varepsilon]}$. The number $-1$ is not an eigenvalue of $\mathcal K^\varepsilon:=P_\varepsilon\mathcal K_\Phi P_\varepsilon$: as $\mathcal K^\varepsilon$ has a real kernel, it suffices to consider real $f$, and if $f=P_\varepsilon f$ and $(1+\mathcal K^\varepsilon)f=0$, then $\|P_+(uf)\|^2=\frac12\langle f,(1+\mathcal K_\Phi)f\rangle=0$ by Theorem~\ref{thm:twoproj}(a), so $\overline{uf}\in H^2$; this function vanishes for $|\theta|<\varepsilon$, hence identically, and $f=0$. The first part of the proof of Corollary~\ref{cor:psd}(b), which uses the hypothesis $\inf\sigma(\mathcal K_\Phi)>-1$ only for this purpose, gives
\begin{gather*}
\limsup_{n\to\infty}n\bigl(2-I(\mathbf x_n(\Phi))\bigr)\le\mathcal S[\Phi]-q_\varepsilon,\\
q_\varepsilon:=\pi\operatorname{tr}\bigl(X_\varepsilon(1+\mathcal K^\varepsilon)^{-1}X_\varepsilon^*\bigr),\quad X_\varepsilon=P_\varepsilon S^{1/2}\mathcal K_\Phi P_\varepsilon .
\end{gather*}
For a unit vector $e$ in the range of $P_\varepsilon$ and $M:=1+\mathcal K^\varepsilon$ we have $\operatorname{tr}(X_\varepsilon M^{-1}X_\varepsilon^*)=\|X_\varepsilon M^{-1/2}\|_{HS}^2\ge\|X_\varepsilon e\|^2/\langle e,Me\rangle$ (apply $X_\varepsilon M^{-1/2}$ to the unit vector $M^{1/2}e/\|M^{1/2}e\|$). Take $e:=P_\varepsilon f_0/\|P_\varepsilon f_0\|$. As $\varepsilon\to0$, $X_\varepsilon e\to S^{1/2}\mathcal K_\Phi f_0/\|f_0\|=-S^{1/2}f_0/\|f_0\|\ne0$ and $\langle e,Me\rangle\to\langle f_0,(1+\mathcal K_\Phi)f_0\rangle/\|f_0\|^2=0$. So $q_\varepsilon\to\infty$. The case $a_2>\frac32$ is symmetric.

(e) Let $a_1=\frac32$ and suppose that $1+\mathcal K_\Phi$ is invertible. By Lemma~\ref{lem:graphT}(e) its range is contained in $\operatorname{dom}T$, so $\operatorname{dom}T=L^2_{\rm e}$. The graph of $T$ is closed (Lemma~\ref{lem:graphT}(d)), so $T$ is bounded, and by Lemma~\ref{lem:graphT}(f) $\Hil$ is bounded on $L^2_v$. But $v\asymp(1-x)^{-1}$ near $x=1$ is not integrable there, while for $\psi:=v^{-1/2}\mathbf 1_{[-\frac12,0]}\in L^2_v$ we have $\Hil\psi\ge c>0$ on $(\frac12,1)$, so $\Hil\psi\notin L^2_v$: a contradiction.
\end{proof}

\begin{lemma}[Continuity of $F$]\label{lem:Fcont}
Let $\Phi$ and $\Phi_j$, $j\ge1$, be as in Definition~\ref{def:smoothphase}, with $\|\Phi_j-\Phi\|_{C^1[0,\pi]}\to0$ and $-1\notin\sigma(\mathcal K_\Phi)$. Then $-1\notin\sigma(\mathcal K_{\Phi_j})$ for large $j$, and $F[\Phi_j]\to F[\Phi]$.
\end{lemma}
\begin{proof}
By Theorem~\ref{thm:twoproj}(b), $M_j:=1+\mathcal K_{\Phi_j}\to M:=1+\mathcal K_\Phi$ in operator norm, so $M_j$ is invertible for large $j$ and $M_j^{-1}\to M^{-1}$ in norm. Put $\epsilon_j:=\|\Phi_j-\Phi\|_{C^1}$. By~\eqref{eq:cPhi}, $|\sin A-\sin B|\le|A-B|$ and $|\theta-\theta'|\le|2\tan\frac{\theta-\theta'}2|$,
\[
\bigl|c_{\Phi_j}-c_\Phi\bigr|(\theta,\theta')\le\epsilon_j\Bigl(3+\bigl|\cot\tfrac{\theta+\theta'}2\bigr|\Bigr)\le C\,\epsilon_j\Bigl(1+\frac1{\theta+\theta'}+\frac1{2\pi-\theta-\theta'}\Bigr),
\]
and the square of the last factor is integrable against $\sin\theta'\dd\theta\dd\theta'$. So $Y_j:=\sqrt\pi\,\mathcal K_{\Phi_j}S^{1/2}\to Y:=\sqrt\pi\,\mathcal K_\Phi S^{1/2}$ in Hilbert--Schmidt norm, where $S$ is the multiplication by $\sin\theta$. As at the end of the proof of Theorem~\ref{thm:psd}, $\int_0^\pi\sin\theta\,(c_\Phi-r_\Phi)(\theta,\theta)\dd\theta=\operatorname{tr}(Y^*M^{-1}Y)$ whenever $-1\notin\sigma(\mathcal K_\Phi)$, so $F[\Phi]=\mathcal S[\Phi]-\operatorname{tr}(Y^*M^{-1}Y)$ with $\mathcal S$ as in~\eqref{eq:gain}, and likewise for $\Phi_j$. Now $\mathcal S[\Phi_j]\to\mathcal S[\Phi]$ and $\operatorname{tr}(Y_j^*M_j^{-1}Y_j)\to\operatorname{tr}(Y^*M^{-1}Y)$.
\end{proof}
The next lemma shows that a summand of class $H^{1/2}$ in the phase, of any size, does not destroy the invertibility of the two-projection operator. For $m\in L^2(\mathbb T)$ let
\[
|m|_{1/2}^2:=\sum_{l\in\mathbb Z}|l|\,|\hat m(l)|^2=\frac1{16\pi^2}\int_{-\pi}^\pi\!\!\int_{-\pi}^\pi\frac{|m(t)-m(s)|^2}{\sin^2\frac{t-s}2}\dd t\dd s\ \in[0,\infty],
\]
and for a measurable function $u$ on $\mathbb T$ with $|u|=1$ and $u(-\theta)=\overline{u(\theta)}$ let $\mathcal K_u:=\overline uP_+u+u\overline P_+\overline u-1$ on the even functions of $L^2(\mathbb T)$, as in~\eqref{eq:twoproj}; parts (a), (b) and (d) of Theorem~\ref{thm:twoproj} hold for all such $u$, with the same proofs.

\begin{lemma}[Phases of class $H^{1/2}$]\label{lem:hhalf}
\begin{enumerate}
\item[(a)] Let $\psi\in L^2(\mathbb T)$ be real with $|\psi|_{1/2}<\infty$, and let $\epsilon>0$. Then there are real functions $a,b\in L^\infty(\mathbb T)$ and a number $c\in\mathbb R$ with
\[
\psi=c+a+\mathcal Cb,\qquad\|a\|_\infty\le\epsilon,\qquad\|b\|_\infty\le\sqrt\pi\,|\psi|_{1/2}+\frac{\pi\,|\psi|_{1/2}^2}{4\epsilon}.
\]
If $\psi$ is odd, one can take $c=0$, $a$ odd and $b$ even.
\item[(b)] Let $u$ be as above and let $b\in L^\infty(\mathbb T)$ be real and even. If $1+\mathcal K_u\succeq\mu$ for some $\mu\ge0$, then $1+\mathcal K_{u\exp(i\mathcal Cb)}\succeq e^{-4\|b\|_\infty}\mu$.
\item[(c)] Let $u$ be as above with $1+\mathcal K_u\succeq\mu>0$, and let $\psi$ be a real odd function on $\mathbb T$ with $|\psi|_{1/2}<\infty$. Then
\[
1+\mathcal K_{u\exp(i\psi)}\ \succeq\ \frac\mu2\,\exp\Bigl(-4\sqrt\pi\,|\psi|_{1/2}-\frac{8\pi\,|\psi|_{1/2}^2}\mu\Bigr).
\]
\end{enumerate}
\end{lemma}
\begin{proof}
(a) \emph{An inequality.} Let $g\in L^2(\mathbb T)$ be real with $\hat g(0)=0$. Then $G:=g+i\,\mathcal Cg=2\sum_{k\ge1}\hat g(k)z^k$ belongs to $H^2$, and Hardy's inequality $\sum_{k\ge0}|c_k|/(k+1)\le\pi\|f\|_{L^1(\mathbb T)}$ for $f=\sum_{k\ge0}c_kz^k\in H^1$~\cite[Section~3.6]{Du70}, applied to $G/z$, gives
\[
2\sum_{k\ge1}\frac{|\hat g(k)|}k\le\pi\,\|G\|_{L^1(\mathbb T)}\le\pi\bigl(\|g\|_1+\|\mathcal Cg\|_1\bigr),
\]
with the norms of $L^1(\mathbb T)=L^1(\frac{\dd\theta}{2\pi})$. So $V:=2\operatorname{Re}\sum_{k\ge1}\frac{\hat g(k)}kz^k$ is a continuous real function with $\hat V(l)=\hat g(l)/|l|$ for $l\ne0$ and $\|V\|_\infty\le\pi(\|g\|_1+\|\mathcal Cg\|_1)$, and $\sum_{l\ne0}|\hat g(l)|^2/|l|=\langle g,V\rangle\le\|g\|_1\|V\|_\infty$. The function $\mathcal Cg$ is real and has mean zero, $\mathcal C\mathcal Cg=-g$, and its Fourier coefficients have the same moduli as those of $g$. Applying the estimate to $\mathcal Cg$ in place of $g$ we get
\begin{equation}\label{eq:hminushalf}
\sum_{l\ne0}\frac{|\hat g(l)|^2}{|l|}\ \le\ \pi\,\|\mathcal Cg\|_1\bigl(\|g\|_1+\|\mathcal Cg\|_1\bigr).
\end{equation}
\emph{Duality.} Put $E:=|\psi|_{1/2}$ and $B:=\sqrt\pi E+\pi E^2/(4\epsilon)$, and let $\mathsf K$ be the set of all functions $c+a+\mathcal Cb$ with $c\in\mathbb R$ and real $a,b\in L^\infty(\mathbb T)$, $\|a\|_\infty\le\epsilon$, $\|b\|_\infty\le B$. This is a convex subset of the real Hilbert space of the real functions in $L^2(\mathbb T)$, and it is closed: if $c_j+a_j+\mathcal Cb_j\to x$ in $L^2$, then along a subsequence $a_j\to a$ and $b_j\to b$ weakly in $L^2$, with $\|a\|_\infty\le\epsilon$ and $\|b\|_\infty\le B$; then $\mathcal Cb_j\to\mathcal Cb$ weakly, $c_j=\langle c_j+a_j+\mathcal Cb_j,1\rangle-\langle a_j,1\rangle$ converges to some $c$, and $x=c+a+\mathcal Cb$. Suppose that $\psi\notin\mathsf K$. Then there is a real $g\in L^2(\mathbb T)$ with $\langle\psi,g\rangle>\sup_{x\in\mathsf K}\langle x,g\rangle$. The supremum is finite only if $\hat g(0)=0$, and then it equals $\epsilon\|g\|_1+B\|\mathcal Cg\|_1$, because $\langle\mathcal Cb,g\rangle=-\langle b,\mathcal Cg\rangle$. On the other hand, by the Cauchy--Schwarz inequality and~\eqref{eq:hminushalf}, with $X:=\|g\|_1$ and $Z:=\|\mathcal Cg\|_1$,
\[
\begin{aligned}
\langle\psi,g\rangle&{}\le E\,\Bigl(\sum_{l\ne0}\frac{|\hat g(l)|^2}{|l|}\Bigr)^{1/2}\le\sqrt\pi\,E\bigl(Z+\sqrt{XZ}\bigr)\\
&{}\le\sqrt\pi\,EZ+\epsilon X+\frac{\pi E^2}{4\epsilon}Z=\epsilon X+BZ,
\end{aligned}
\]
a contradiction. So $\psi\in\mathsf K$. If $\psi$ is odd and $\psi=c+a+\mathcal Cb$, then $\psi(\theta)=\frac12(\psi(\theta)-\psi(-\theta))=a_{\rm o}(\theta)+(\mathcal Cb_{\rm e})(\theta)$ with the odd part $a_{\rm o}$ of $a$ and the even part $b_{\rm e}$ of $b$, because $\mathcal C$ maps even functions to odd functions and odd functions to even functions.

(b) The function $\beta:=b+i\,\mathcal Cb$ belongs to $H^2$, and its real part is $b$. So $\mathcal E:=e^\beta$ is analytic in the unit disc with $e^{-\|b\|_\infty}\le|\mathcal E|\le e^{\|b\|_\infty}$; that is, $\mathcal E$ and $1/\mathcal E$ belong to $H^\infty$, and on $\mathbb T$ we have $|\mathcal E|=e^b$ and $e^{i\mathcal Cb}=\mathcal E/|\mathcal E|=e^b/\overline{\mathcal E}$. Let $f$ be real and even, $f_1:=e^bf$, which is real and even, and $g:=uf_1$; then $u\,e^{i\mathcal Cb}f=g/\overline{\mathcal E}$. Multiplication by $\overline{\mathcal E}$ or by $1/\overline{\mathcal E}$ maps the range of $P_-$ into itself. Hence $P_+(g/\overline{\mathcal E})=P_+\bigl((P_+g)/\overline{\mathcal E}\bigr)$ and
\[
P_+g=P_+\Bigl(\overline{\mathcal E}\cdot\frac{P_+g}{\overline{\mathcal E}}\Bigr)=P_+\Bigl(\overline{\mathcal E}\,P_+\Bigl(\frac{P_+g}{\overline{\mathcal E}}\Bigr)\Bigr)=P_+\Bigl(\overline{\mathcal E}\,P_+\Bigl(\frac g{\overline{\mathcal E}}\Bigr)\Bigr),
\]
so that $\|P_+(uf_1)\|\le e^{\|b\|_\infty}\|P_+(u\,e^{i\mathcal Cb}f)\|$. By Theorem~\ref{thm:twoproj}(a),
\begin{align*}
\bigl\langle(1+\mathcal K_{u\exp(i\mathcal Cb)})f,f\bigr\rangle&=2\,\|P_+(u\,e^{i\mathcal Cb}f)\|^2\ge2\,e^{-2\|b\|_\infty}\|P_+(uf_1)\|^2\\
&=e^{-2\|b\|_\infty}\bigl\langle(1+\mathcal K_u)f_1,f_1\bigr\rangle\ge e^{-2\|b\|_\infty}\mu\,\|f_1\|^2,
\end{align*}
and $\|f_1\|^2\ge e^{-2\|b\|_\infty}\|f\|^2$. Both operators are real, so the bound extends to all even $f\in L^2(\mathbb T)$.

(c) By (a) with $\epsilon:=\frac\mu8$, $\psi=a+\mathcal Cb$ with $a$ odd, $b$ even, $\|a\|_\infty\le\frac\mu8$ and $\|b\|_\infty\le\sqrt\pi\,|\psi|_{1/2}+2\pi|\psi|_{1/2}^2/\mu$. Since $|ue^{ia}-u|\le|a|$, Theorem~\ref{thm:twoproj}(b) gives $\|\mathcal K_{u\exp(ia)}-\mathcal K_u\|\le4\|a\|_\infty\le\frac\mu2$, hence $1+\mathcal K_{u\exp(ia)}\succeq\frac\mu2$, and (b), applied to $ue^{ia}$, gives the claim.
\end{proof}
\begin{theorem}[The phase form of the upper bound]\label{thm:Fbound}
Let $\Phi\in C^2[0,\pi]$, put $a_1:=\frac2\pi\Phi(0)$, $a_2:=-\frac2\pi\Phi(\pi)$, and let $\Phi_0(\theta):=\Phi(\theta)-\frac{\pi a_1}2+\frac{a_1+a_2}2\theta$, extended to an odd function on $\mathbb T$.
\begin{enumerate}
\item[(a)] If $0\le\Phi(0)<\frac{3\pi}4$ and $-\frac{3\pi}4<\Phi(\pi)\le0$, then $-1\notin\sigma(\mathcal K_\Phi)$, and consequently
\[
\limsup_{n\to\infty}n\bigl(2-I(\mathbf x_n(\Phi))\bigr)\le F[\Phi].
\]
\item[(b)] If $0\le\Phi(0)<\frac{3\pi}4$ and $-\frac{3\pi}4<\Phi(\pi)\le0$, let $w_\Phi$ be the weight~\eqref{eq:wPhi},
\begin{gather*}
w_\Phi(\cos\theta)=(1-\cos\theta)^{a_1}(1+\cos\theta)^{a_2}\exp\bigl(2\,(\mathcal C\Phi_0)(\theta)\bigr),\\
\rho_\Phi:=w_\Phi/w_0,\quad w_0=(1-x^2)^{1/4}.
\end{gather*}
Then
\begin{equation}\label{eq:Fbound}
\begin{aligned}
F[\Phi]&{}\le\ \cstar\\
&\quad{}-\frac1{4\pi}\int_{-1}^1\!\!\int_{-1}^1\frac{w_0(x)\,w_0(y)}{(x-y)^2}\,\frac{\bigl(\rho_\Phi(x)-\rho_\Phi(y)\bigr)^2}{\rho_\Phi(x)\,\rho_\Phi(y)}\dd x\dd y\\
&{}\le\ \cstar ,
\end{aligned}
\end{equation}
and $F[\Phi]=\cstar$ if and only if $\Phi=\Phi^*$. If $\Phi\in C^3[0,\pi]$, the first inequality in~\eqref{eq:Fbound} is an equality, $F[\Phi]=\Lambda[w_\Phi]$ (Theorem~\ref{thm:fullrange}). Consequently $\limsup_{n\to\infty}n\bigl(2-I(\mathbf x_n(\Phi))\bigr)\le\cstar$.
\item[(c)] \emph{Phases of class $H^{1/2}$.} Let $\phi=\Phi+\psi$, where $\Phi$ is as in \textup{(b)} and $\psi$ is a bounded real function on $(0,\pi)$ whose odd extension belongs to $H^{1/2}(\mathbb T)$, that is, $\psi=\sum_{k\ge1}b_k\sin k\theta$ with $\sum_kk\,b_k^2<\infty$. Let $u:=e^{i\phi}$, extended by $u(-\theta)=\overline{u(\theta)}$, and $\mathcal K_\phi:=\overline uP_+u+u\overline P_+\overline u-1$ on the even functions, as in~\eqref{eq:twoproj}. Then $-1\notin\sigma(\mathcal K_\phi)$; more precisely, $1+\mathcal K_\phi\succeq\frac\mu2\exp\bigl(-4\sqrt\pi\,|\psi|_{1/2}-8\pi|\psi|_{1/2}^2/\mu\bigr)$, where $\mu:=\min\sigma(1+\mathcal K_\Phi)>0$ and $|\psi|_{1/2}$ is the seminorm of the odd extension of $\psi$ (Lemma~\ref{lem:hhalf}). The operators $\mathcal K_\phi-\mathcal K_\Phi$ and $Y:=\sqrt\pi\,\mathcal K_\phi S^{1/2}$ are Hilbert--Schmidt, and the functional
\[
\begin{aligned}
F[\phi]&{}:=1-\int_0^\pi\cos\theta\,\phi(\theta)\dd\theta+\frac12\int_0^\pi\sin\bigl(\theta+2\phi(\theta)\bigr)\dd\theta\\
&\quad{}-\operatorname{tr}\bigl(Y^*(1+\mathcal K_\phi)^{-1}Y\bigr),
\end{aligned}
\]
which coincides with the functional of Theorem~\ref{thm:smoothphase} when $\psi=0$, satisfies~\eqref{eq:Fbound} with $\rho_\phi:=w_\phi/w_0$, $w_\phi(\cos\theta):=(1-\cos\theta)^{a_1}(1+\cos\theta)^{a_2}\exp\bigl(2\,\mathcal C(\Phi_0+\psi)(\theta)\bigr)$. Moreover $F[\phi]=\cstar$ if and only if $\phi=\Phi^*$ almost everywhere.
\item[(d)] \emph{Bounded phases with a weighted $H^{1/2}$ condition, and no condition at the endpoints.} For a measurable real function $\psi$ on $(0,\pi)$ let
\[
[\psi]_w^2:=\int_0^\pi\!\!\int_0^\pi\frac{|\psi(t)-\psi(s)|^2}{|t-s|^2}\,(\sin t+\sin s)\dd t\dd s\ \in[0,\infty].
\]
Let $\phi=\Phi+\psi+\psi_2$, where $\Phi$ is as in \textup{(b)}; $\psi$ is a measurable real function with $[\psi]_w<\infty$ and either \textup{(i)} $\Phi=0$ and $\|\psi\|_\infty<\frac\pi4$, or \textup{(ii)} $4\|\psi\|_\infty<\min\sigma(1+\mathcal K_\Phi)$, which is positive by \textup{(a)}; and $\psi_2$ is a bounded real function on $(0,\pi)$ whose odd extension belongs to $H^{1/2}(\mathbb T)$, as in \textup{(c)}, of any size (for instance $\psi_2=0$). Define $u$, $\mathcal K_\phi$, $Y$, $F[\phi]$, $w_\phi$ and $\rho_\phi$ as in \textup{(c)}, with $\psi+\psi_2$ in place of $\psi$; in case \textup{(i)}, $w_\phi=\exp(2\,\mathcal C\phi)$ with the conjugate function of the odd extension of $\phi$. Then $-1\notin\sigma(\mathcal K_\phi)$, the operator $Y$ is Hilbert--Schmidt, \eqref{eq:Fbound} holds for $\phi$, and $F[\phi]=\cstar$ if and only if $\phi=\Phi^*$ almost everywhere.
\end{enumerate}
\end{theorem}
\begin{proof}
(a) \emph{The operator $1+\mathcal K_\Phi$ is Fredholm.} In~\eqref{eq:cPhi} the first two terms are bounded by $\|\Phi'\|_\infty+1$; the function $\frac12\cot\frac{\theta+\theta'}2-\frac1{\theta+\theta'}$ is bounded for $\theta+\theta'\le\pi$ and $\frac12\cot\frac{\theta+\theta'}2+\frac1{2\pi-\theta-\theta'}$ is bounded for $\theta+\theta'\ge\pi$; and $\sin(\Phi(\theta)+\Phi(\theta'))$ differs from $\sin2\Phi(0)$ by $O(\theta+\theta')$ and from $\sin2\Phi(\pi)$ by $O(2\pi-\theta-\theta')$. Hence
\[
\mathcal K_\Phi=s_0\,\mathcal A_0+s_\pi\,\mathcal A_\pi+\mathcal B,\qquad s_0:=\sin2\Phi(0),\quad s_\pi:=-\sin2\Phi(\pi),
\]
where $\mathcal A_0$ and $\mathcal A_\pi$ are the integral operators on $L^2(\nu)$ with the kernels $\mathbf 1_{[0,1]^2}(\theta,\theta')/(\theta+\theta')$ and $\mathbf 1_{[\pi-1,\pi]^2}(\theta,\theta')/(2\pi-\theta-\theta')$, and $\mathcal B$ has a bounded kernel, so it is Hilbert--Schmidt. The operators $\mathcal A_0,\mathcal A_\pi$ are positive semidefinite, because $\frac1{\theta+\theta'}=\int_0^\infty e^{-t\theta}e^{-t\theta'}\dd t$; they have norm at most $1$ by Hilbert's inequality~\cite[Thm.~316]{HLP}; and they act on functions supported in the disjoint intervals $[0,1]$ and $[\pi-1,\pi]$. So $1+s_0\mathcal A_0+s_\pi\mathcal A_\pi\succeq1-\max(-s_0,-s_\pi,0)$. Under the hypothesis of (a), $2\Phi(0)\in[0,\frac{3\pi}2)$ and $2\Phi(\pi)\in(-\frac{3\pi}2,0]$, so $s_0>-1$ and $s_\pi>-1$. Thus $1+\mathcal K_\Phi$ is a compact perturbation of a positive definite operator; being self-adjoint, it is invertible as soon as it is injective.

\emph{Injectivity.} Here $a_1,a_2\in[0,\frac32)$, and $\Phi_0\in C^2[0,\pi]$ vanishes at $0$ and at $\pi$, so its odd extension is $C^1$ on $\mathbb T$ and $\mathcal C\Phi_0$ is continuous. Let $\sum_{k\ge1}b_k\sin k\theta$ be the Fourier series of $\Phi_0$ and
\[
D_0(z):=\exp\Bigl(-\sum_{k\ge1}b_kz^k\Bigr),\qquad D(z):=(1-z)^{a_1}(1+z)^{a_2}D_0(z)\qquad(|z|<1).
\]
On $\mathbb T$, $\sum_kb_kz^k=-\mathcal C\Phi_0+i\Phi_0$, so $D_0$ and $1/D_0$ are bounded, $|D_0|=e^{\mathcal C\Phi_0}$ and $\arg D_0=-\Phi_0$; as in~\eqref{eq:szegophase}, $\arg D(e^{i\theta})=-\Phi(\theta)$ for $0<\theta<\pi$, and $D$ has real Taylor coefficients, so $u=e^{i\Phi}=\overline D/|D|$ on $\mathbb T$. Let $f\in L^2(\nu)$ with $(1+\mathcal K_\Phi)f=0$; since $\mathcal K_\Phi$ has a real kernel we may assume that $f$ is real. By Theorem~\ref{thm:twoproj}(a), $P_+(uf)=0$. The function $uf$ has real Fourier coefficients, because $(uf)(-\theta)=\overline{(uf)(\theta)}$; so $g:=\overline uf$ belongs to $H^2$, $g(0)=0$, and $g$ has real Taylor coefficients. Since $f=ug$ is real, $\overline g=u^2g=(\overline D/D)\,g$, that is, $q:=g/D$ is real almost everywhere on $\mathbb T$; and $q$ is even, because $g/D$ has real Taylor coefficients. Put
\[
Q:=(1-z^2)\,\frac gD=(1-z)^{1-a_1}(1+z)^{1-a_2}\,\frac g{D_0}.
\]
As $a_i<\frac32$, the function $(1-z)^{1-a_1}(1+z)^{1-a_2}$ belongs to $H^p$ for some $p>2$, so $Q\in H^s$ for some $s>1$; moreover $Q(0)=0$, so $Q_1:=Q/z\in H^s$. On $\mathbb T$ we have $1-z^2=-2iz\sin\theta$, hence $Q_1=-2i\sin\theta\,q$ is purely imaginary almost everywhere. A function in $H^s$, $s\ge1$, is the Poisson integral of its boundary values; so $\operatorname{Re}Q_1\equiv0$, $Q_1$ is an imaginary constant $ic$, and $q=-c/(2\sin\theta)$. This function is odd, and $q$ is even; so $c=0$, $g=0$ and $f=0$. The statement about $\mathbf x_n(\Phi)$ is Corollary~\ref{cor:psd}(b) with Theorem~\ref{thm:twoproj}(c).

(b) By (a), $-1\notin\sigma(\mathcal K_\Phi)$. For a positive measurable function $\rho$ on $(-1,1)$ let $\mathcal D[\rho]\in[0,\infty]$ denote the double integral in~\eqref{eq:Fbound}, with $\rho$ in place of $\rho_\Phi$ and with the factor $\frac1{4\pi}$; its integrand is nonnegative.

\emph{Phases of class $C^3$.} If $\Phi\in C^3[0,\pi]$, then $F[\Phi]=\Lambda[w_\Phi]=\cstar-\mathcal D[\rho_\Phi]$ by Theorem~\ref{thm:fullrange}(c) and Lemma~\ref{lem:Lambdasym}(a); this is~\eqref{eq:Fbound}, with equality in the first inequality.

\emph{General case.} The odd $2\pi$-periodic extension of $\Phi_0$ is $C^1$ on $\mathbb T$, since $\Phi_0(0)=\Phi_0(\pi)=0$; in particular $\mathcal C\Phi_0$ is continuous. Its Fej\'er means $\sigma_m$ are sine polynomials, and $\sigma_m\to\Phi_0$, $\sigma_m'\to\Phi_0'$ uniformly, by Fej\'er's theorem applied to $\Phi_0$ and to $\Phi_0'$. The phases $\Phi_m:=\Phi-\Phi_0+\sigma_m$ are real analytic, have the endpoint values of $\Phi$, and converge to $\Phi$ in $C^1[0,\pi]$. By Lemma~\ref{lem:Fcont}, $F[\Phi_m]\to F[\Phi]$, and $F[\Phi_m]=\cstar-\mathcal D[\rho_{\Phi_m}]$ by the first case. The function $\Phi_0$ of $\Phi_m$ is $\sigma_m$, and $\mathcal C\sigma_m$ is the Fej\'er mean of the continuous function $\mathcal C\Phi_0$; so $w_{\Phi_m}\to w_\Phi$ uniformly on $[-1,1]$ and $\rho_{\Phi_m}\to\rho_\Phi$ pointwise on $(-1,1)$. Fatou's lemma gives $\mathcal D[\rho_\Phi]\le\liminf_m\mathcal D[\rho_{\Phi_m}]=\cstar-F[\Phi]$, which is~\eqref{eq:Fbound}.

\emph{The case of equality.} If $F[\Phi]=\cstar$, then $\mathcal D[\rho_\Phi]=0$, so the continuous function $\rho_\Phi$ is constant on $(-1,1)$: $(1-x)^{a_1-\frac14}(1+x)^{a_2-\frac14}\exp(2\,\mathcal C\Phi_0)$ is constant. As $\mathcal C\Phi_0$ is bounded, $a_1=a_2=\frac14$; then $\mathcal C\Phi_0$ is constant, hence zero, since conjugate functions have mean zero; so the odd function $\Phi_0$ is constant, $\Phi_0=0$, and $\Phi=\frac\pi8-\frac\theta4=\Phi^*$. Conversely $F[\Phi^*]=\cstar$ by Theorem~\ref{thm:fullrange}(c). The statement about $\mathbf x_n(\Phi)$ follows from (a).

(c) \emph{Invertibility.} By (a), $\mu=\min\sigma(1+\mathcal K_\Phi)>0$, and Lemma~\ref{lem:hhalf}(c), applied to $e^{i\Phi}$ and to the odd extension of $\psi$, gives the lower bound for $1+\mathcal K_\phi$.

\emph{A Hilbert--Schmidt perturbation.} For $m\in L^\infty(\mathbb T)$ the commutator $[P_+,m]$ has the matrix entries $\hat m(j-k)(\mathbf 1_{j\ge0}-\mathbf 1_{k\ge0})$ in the basis $(z^k)_{k\in\mathbb Z}$, so
\[
\bigl\|[P_+,m]\bigr\|_{HS}^2=\sum_{l\in\mathbb Z}|l|\,|\hat m(l)|^2=\frac1{16\pi^2}\int_{-\pi}^\pi\!\!\int_{-\pi}^\pi\frac{|m(t)-m(s)|^2}{\sin^2\frac{t-s}2}\dd t\dd s=|m|_{1/2}^2 .
\]
Let $U:=e^{i\Phi}$ and $m:=e^{i\psi}$, with the odd extensions of $\Phi$ and $\psi$; then $|m|_{1/2}\le|\psi|_{1/2}<\infty$, because $|m(t)-m(s)|\le|\psi(t)-\psi(s)|$. Since $u=Um$ and $|m|=1$,
\begin{gather*}
\overline uP_+u=\overline m\,(\overline UP_+U)\,m=\overline UP_+U+\overline m\,\overline U\,[P_+,m]\,U,\\
u\overline P_+\overline u=U\overline P_+\overline U+m\,U\,[\overline P_+,\overline m]\,\overline U,
\end{gather*}
and $[\overline P_+,\overline m]=-[P_+,\overline m]+[P_0,\overline m]$, where $[P_0,\overline m]$ has rank at most two. So $\mathcal K_\phi-\mathcal K_\Phi$ is Hilbert--Schmidt. Now let $\psi_j$ be the Fej\'er means of $\psi$; they are sine polynomials with $|\psi_j|\le\|\psi\|_\infty$, and $\psi_j\to\psi$ almost everywhere and in $H^{1/2}(\mathbb T)$. Put $m_j:=e^{i\psi_j}$ and $\phi_j:=\Phi+\psi_j$. Then $|m_j-m|_{1/2}\to0$: in the double integral for $|m_j-m|_{1/2}^2$ the integrand tends to zero almost everywhere and is at most $2(|\psi_j(t)-\psi_j(s)|^2+|\psi(t)-\psi(s)|^2)/\sin^2\frac{t-s}2$, and these majorants converge almost everywhere and in $L^1$, so the generalized dominated convergence theorem applies. Consequently
\[
\begin{aligned}
&\overline m_j\,\overline U[P_+,m_j]U-\overline m\,\overline U[P_+,m]U\\
&\qquad=\overline m_j\,\overline U[P_+,m_j-m]U+(\overline m_j-\overline m)\,\overline U[P_+,m]U\longrightarrow0
\end{aligned}
\]
in Hilbert--Schmidt norm: the first term has norm $|m_j-m|_{1/2}$, and in the second the multiplications by $\overline m_j-\overline m$ are uniformly bounded and tend to zero strongly, while $\overline U[P_+,m]U$ is a fixed Hilbert--Schmidt operator. The other commutators are treated in the same way ($\|[P_0,\overline m_j-\overline m]\|_{HS}\le2\|m_j-m\|_{L^2}$). Hence $\|\mathcal K_{\phi_j}-\mathcal K_\phi\|_{HS}\to0$.

\emph{The functional.} The functions $\phi_j=\Phi+\psi_j$ belong to $C^2[0,\pi]$ and have the endpoint values of $\Phi$, so (a) and (b) apply to them: $F[\phi_j]\le\cstar-\mathcal D[\rho_{\phi_j}]$, and $F[\phi_j]=\mathcal S[\phi_j]-\operatorname{tr}(Y_j^*M_j^{-1}Y_j)$ with $M_j:=1+\mathcal K_{\phi_j}$ and the Hilbert--Schmidt operators $Y_j:=\sqrt\pi\,\mathcal K_{\phi_j}S^{1/2}$, as in the proof of Lemma~\ref{lem:Fcont}; here $\mathcal S[\phi_j]=1-\int_0^\pi\cos\theta\,\phi_j+\frac12\int_0^\pi\sin(\theta+2\phi_j)$, by an integration by parts in~\eqref{eq:gain}. By the first step, $M_j\to M:=1+\mathcal K_\phi$ in operator norm and $Y_j\to Y$ in Hilbert--Schmidt norm; in particular $Y$ is Hilbert--Schmidt. Since $M$ is invertible, $M_j^{-1}\to M^{-1}$ in norm, so $\operatorname{tr}(Y_j^*M_j^{-1}Y_j)\to\operatorname{tr}(Y^*M^{-1}Y)$; the two integrals converge by bounded convergence. Thus $F[\phi_j]\to F[\phi]$, and for $\psi=0$ the definition of $F[\phi]$ is the formula of Lemma~\ref{lem:Fcont}. The function $\Phi_0$ of $\phi_j$ is $\Phi_0+\psi_j$, and $\mathcal C\psi_j$, the Fej\'er mean of $\mathcal C\psi\in L^2(\mathbb T)$, converges to $\mathcal C\psi$ almost everywhere; so $\rho_{\phi_j}\to\rho_\phi$ almost everywhere, and Fatou's lemma gives $\mathcal D[\rho_\phi]\le\liminf_j\mathcal D[\rho_{\phi_j}]\le\cstar-F[\phi]$, which is~\eqref{eq:Fbound}.

\emph{Equality.} If $F[\phi]=\cstar$, then $\rho_\phi$ is almost everywhere constant, that is, $2\,\mathcal C(\Phi_0+\psi)=c-(a_1-\frac14)\log(1-\cos\theta)-(a_2-\frac14)\log(1+\cos\theta)$ almost everywhere. The left side belongs to $H^{1/2}(\mathbb T)$, because the odd extension of $\Phi_0$ is $C^1$ and $\mathcal C$ preserves $H^{1/2}(\mathbb T)$. On the right, $\log(1\mp\cos\theta)=-\log2-2\sum_{k\ge1}(\pm1)^k\frac{\cos k\theta}k$, so the $k$-th cosine coefficient is $\frac2k\bigl[(a_1-\frac14)+(-1)^k(a_2-\frac14)\bigr]$, and $\sum_kk\,|\cdot|^2<\infty$ forces $a_1=a_2=\frac14$. Then $\mathcal C(\Phi_0+\psi)$ is constant, hence zero, so $\Phi_0+\psi=0$ and $\phi=\Phi^*$ almost everywhere.

(d) Put $r:=\|\psi\|_\infty$ and $U:=e^{i\Phi}$, and choose $\epsilon>0$ with $r+\epsilon<\frac\pi4$ in case (i) and with $4(r+\epsilon)<\min\sigma(1+\mathcal K_\Phi)$ in case (ii). By Lemma~\ref{lem:hhalf}(a) the odd extension of $\psi_2$ is $a+\mathcal Cb$ with bounded real functions $a$, odd, and $b$, even, and $\|a\|_\infty\le\epsilon$.

\emph{Uniform invertibility.} There is $c>0$ such that $1+\mathcal K_{\Phi+\psi'+a'+\mathcal Cb'}\succeq c$ for all measurable real functions $\psi'$, $a'$, $b'$ on $\mathbb T$ with $\psi'$ and $a'$ odd, $b'$ even, $|\psi'|\le r$, $|a'|\le\epsilon$ and $|b'|\le\|b\|_\infty$. Indeed, let $c_0:=2\kappa^4/(4+\kappa^4)$ with $\kappa:=\cos2(r+\epsilon)$ in case (i), and $c_0:=\min\sigma(1+\mathcal K_\Phi)-4(r+\epsilon)$ in case (ii). Then $1+\mathcal K_{\Phi+\psi'+a'}\succeq c_0$: in case (i) this is Theorem~\ref{thm:twoproj}(d), which holds for measurable phases; in case (ii), $u'=Ue^{i(\psi'+a')}$ satisfies $\|u'-U\|_\infty\le r+\epsilon$, so $\|\overline{u'}P_+u'-\overline UP_+U\|\le2(r+\epsilon)$, and likewise for the second projection in~\eqref{eq:twoproj}. By Lemma~\ref{lem:hhalf}(b) the claim holds with $c:=e^{-4\|b\|_\infty}c_0$. In particular $M:=1+\mathcal K_\phi\succeq c$.

\emph{The operator $Y$.} The proof of Theorem~\ref{thm:twoproj} applies to every measurable unimodular $u$ with $u(-\theta)=\overline{u(\theta)}$ (see~\eqref{eq:Ku} below): for $f\in L^2(\nu)$ and almost every $t$, $(\mathcal K_\phi f)(t)=\PV\int_0^\pi c_\phi(t,s)f(s)\dd\nu(s)$, where $c_\phi$ is given by~\eqref{eq:cPhi} with $\phi$ in place of $\Phi$. We claim that $c_\phi(t,s)(\sin s)^{1/2}$ is square integrable on $(0,\pi)^2$. For the first term of~\eqref{eq:cPhi}, $|\sin(\phi(t)-\phi(s))|\le\|\Phi'\|_\infty|t-s|+|\psi(t)-\psi(s)|+|\psi_2(t)-\psi_2(s)|$ and $|2\tan\frac{t-s}2|\ge|t-s|\ge2|\sin\frac{t-s}2|$, so its square, times $\sin s$, is at most $3\|\Phi'\|_\infty^2+3|\psi(t)-\psi(s)|^2|t-s|^{-2}\sin s+\frac34|\psi_2(t)-\psi_2(s)|^2\sin^{-2}\frac{t-s}2$, which is integrable because $[\psi]_w<\infty$ and $|\psi_2|_{1/2}<\infty$. The second term is bounded. For the third, $\frac12|\cot\frac{t+s}2|\le\max\bigl(\frac1{t+s},\frac1{2\pi-t-s}\bigr)$, and $\frac{\sin s}{(t+s)^2}\le\frac s{(t+s)^2}$, $\frac{\sin s}{(2\pi-t-s)^2}\le\frac{\pi-s}{((\pi-t)+(\pi-s))^2}$ are integrable on $(0,\pi)^2$, since $\int_0^\pi\frac{s\dd t}{(t+s)^2}\le1$. Hence, for $g\in L^2(\nu)$, the integral $\int_0^\pi c_\phi(t,s)(\sin s)^{1/2}g(s)\dd\nu(s)$ converges absolutely for almost every $t$ and equals $(\mathcal K_\phi S^{1/2}g)(t)$: the operator $Y=\sqrt\pi\,\mathcal K_\phi S^{1/2}$ is Hilbert--Schmidt, with the kernel $\sqrt\pi\,c_\phi(t,s)(\sin s)^{1/2}$ with respect to $\nu\otimes\nu$.

\emph{Approximation.} We claim that there are $\psi_j\in C_c^\infty(0,\pi)$ with $|\psi_j|\le r$, $\psi_j\to\psi$ almost everywhere and $[\psi_j-\psi]_w\to0$. Let $\eta\in C^\infty(\mathbb R)$ with $0\le\eta\le1$, $\eta=0$ on $(-\infty,1]$ and $\eta=1$ on $[2,\infty)$, and $\eta_\epsilon(t):=\eta(\frac t\epsilon)\,\eta(\frac{\pi-t}\epsilon)$ for $0<\epsilon<\frac12$. Since $(1-\eta_\epsilon)(t)\psi(t)-(1-\eta_\epsilon)(s)\psi(s)=(1-\eta_\epsilon(t))(\psi(t)-\psi(s))+\psi(s)(\eta_\epsilon(s)-\eta_\epsilon(t))$,
\[
[(1-\eta_\epsilon)\psi]_w^2\le2\iint_{\{t\le2\epsilon\}\cup\{t\ge\pi-2\epsilon\}}\frac{|\psi(t)-\psi(s)|^2}{|t-s|^2}(\sin t+\sin s)\dd t\dd s+2r^2[\eta_\epsilon]_w^2 .
\]
The first term tends to zero as $\epsilon\to0$, by dominated convergence. In $[\eta_\epsilon]_w^2$ the integrand vanishes unless $t$ or $s$ lies within $2\epsilon$ of an endpoint; by symmetry it suffices to consider $t<2\epsilon$. The part with $s<3\epsilon$ is at most $6\epsilon\cdot\|\eta'\|_\infty^2\epsilon^{-2}\cdot(3\epsilon)^2=54\|\eta'\|_\infty^2\epsilon$ (the weight is at most $6\epsilon$ and $|\eta_\epsilon(t)-\eta_\epsilon(s)|\le\|\eta'\|_\infty|t-s|/\epsilon$ there), and the part with $s\ge3\epsilon$ is at most $\int_0^{2\epsilon}\!\int_{3\epsilon}^\pi\frac{2s}{(s/3)^2}\dd s\dd t\le36\,\epsilon\log\frac2\epsilon$ (there $|t-s|\ge\frac s3$ and the weight is at most $2s$). So $[\eta_\epsilon]_w\to0$ and $[\eta_\epsilon\psi-\psi]_w\to0$: in the weighted seminorm the endpoints have capacity zero. Now fix $\epsilon$ and let $g:=\eta_\epsilon\psi$, extended by zero to $\mathbb R$; it is bounded by $r$, supported in $[\epsilon,\pi-\epsilon]$, and $\iint_{\mathbb R^2}|g(t)-g(s)|^2|t-s|^{-2}\dd t\dd s<\infty$: on $(\frac\epsilon2,\pi-\frac\epsilon2)^2$ the weight $\sin t+\sin s$ is bounded below and $[g]_w\le[\psi]_w+[(1-\eta_\epsilon)\psi]_w<\infty$, and elsewhere $g(t)-g(s)\ne0$ only if $|t-s|\ge\frac\epsilon2$. So $g\in H^{1/2}(\mathbb R)$, and the mollifications $g*\varrho_\delta$ with a nonnegative mollifier $\varrho_\delta$ supported in $(-\delta,\delta)$, $\delta<\frac\epsilon2$, belong to $C_c^\infty(0,\pi)$, are bounded by $r$, and converge to $g$ in $H^{1/2}(\mathbb R)$ and almost everywhere along a sequence $\delta\to0$; as the weight is at most $2$, $[g*\varrho_\delta-g]_w\to0$. A diagonal sequence gives the $\psi_j$. For $\psi_2$ we take the Fej\'er means $\psi_{2,j}$ of its odd extension, as in the proof of (c): they are sine polynomials with $|\psi_{2,j}|\le\|\psi_2\|_\infty$, $\psi_{2,j}\to\psi_2$ almost everywhere and $|\psi_{2,j}-\psi_2|_{1/2}\to0$. The Fej\'er means commute with $\mathcal C$ and preserve parity, so $\psi_{2,j}=a_j+\mathcal Cb_j$ with the Fej\'er means $a_j$, $b_j$ of $a$ and $b$, and $|a_j|\le\epsilon$, $|b_j|\le\|b\|_\infty$.

\emph{The functional.} Let $\phi_j:=\Phi+\psi_j+\psi_{2,j}$. These are $C^2$ functions with the endpoint values of $\Phi$, so (a) and (b) apply: $F[\phi_j]\le\cstar-\mathcal D[\rho_{\phi_j}]$ and $F[\phi_j]=\mathcal S[\phi_j]-\operatorname{tr}(Y_j^*M_j^{-1}Y_j)$, with $Y_j:=\sqrt\pi\,\mathcal K_{\phi_j}S^{1/2}$ and $M_j:=1+\mathcal K_{\phi_j}\succeq c$, by the first step with $\psi'=\psi_j$, $a'=a_j$ and $b'=b_j$. The kernels of $Y_j$ converge to the kernel of $Y$ in $L^2(\nu\otimes\nu)$: in the first term of~\eqref{eq:cPhi}, $|\sin(\phi_j(t)-\phi_j(s))-\sin(\phi(t)-\phi(s))|$ is at most $|(\psi_j-\psi)(t)-(\psi_j-\psi)(s)|+|(\psi_{2,j}-\psi_2)(t)-(\psi_{2,j}-\psi_2)(s)|$, so the difference has norm at most $C[\psi_j-\psi]_w+C|\psi_{2,j}-\psi_2|_{1/2}$; the other two terms converge almost everywhere and are dominated by the square integrable functions found above. So $Y_j\to Y$ in Hilbert--Schmidt norm. The multiplications by $u_j=e^{i\phi_j}$ converge strongly to the multiplication by $u$, hence $M_j\to M$ strongly, and $M_j^{-1}-M^{-1}=M_j^{-1}(M-M_j)M^{-1}\to0$ strongly, with $\|M_j^{-1}\|\le\frac1c$. For a fixed Hilbert--Schmidt operator $Y$ this gives $(M_j^{-1}-M^{-1})Y\to0$ in Hilbert--Schmidt norm, and therefore $\operatorname{tr}(Y_j^*M_j^{-1}Y_j)\to\operatorname{tr}(Y^*M^{-1}Y)$. The integrals in $\mathcal S[\phi_j]=1-\int_0^\pi\cos\theta\,\phi_j+\frac12\int_0^\pi\sin(\theta+2\phi_j)$ converge by bounded convergence. Thus $F[\phi_j]\to F[\phi]$. Finally $\Phi_0+\psi_j+\psi_{2,j}\to\Phi_0+\psi+\psi_2$ in $L^2(\mathbb T)$, so $\mathcal C(\Phi_0+\psi_j+\psi_{2,j})\to\mathcal C(\Phi_0+\psi+\psi_2)$ in $L^2(\mathbb T)$ and, along a subsequence, almost everywhere; then $\rho_{\phi_j}\to\rho_\phi$ almost everywhere, and Fatou's lemma gives $\mathcal D[\rho_\phi]\le\liminf_j\mathcal D[\rho_{\phi_j}]\le\cstar-F[\phi]$, which is~\eqref{eq:Fbound}.

\emph{Equality.} Write $\psi_3:=\psi+\psi_2$. If $F[\phi]=\cstar$, then $\rho_\phi$ is constant almost everywhere: $2\,\mathcal C(\Phi_0+\psi_3)=c'-(a_1-\frac14)\log(1-\cos\theta)-(a_2-\frac14)\log(1+\cos\theta)$. Both sides belong to $L^2(\mathbb T)$. If $\Phi_0+\psi_3=\sum_{k\ge1}b_k\sin k\theta$, the left side is $-2\sum_kb_k\cos k\theta$, and the expansion of $\log(1\mp\cos\theta)$ in the proof of (c) gives $b_k=-\frac1k\bigl[(a_1-\frac14)+(-1)^k(a_2-\frac14)\bigr]$. Since $\sum_k\frac{\sin k\theta}k=\frac{\pi-\theta}2$ and $\sum_k(-1)^k\frac{\sin k\theta}k=-\frac\theta2$ on $(0,\pi)$, this means $\Phi_0+\psi_3=-(a_1-\frac14)\frac{\pi-\theta}2+(a_2-\frac14)\frac\theta2$, that is, $\phi=\frac{\pi a_1}2-\frac{a_1+a_2}2\theta+\Phi_0+\psi_3=\frac\pi8-\frac\theta4$ almost everywhere. Conversely $F[\Phi^*]=\cstar$, and the functional of (d) does not depend on the decomposition $\phi=\Phi+\psi+\psi_2$. For $\Phi=0$ we have $a_1=a_2=0$ and $\Phi_0=0$, so $w_\phi=\exp(2\,\mathcal C\phi)$.
\end{proof}
\subsection{Limit phases and a comparison theorem}\label{subsec:comparison}
\emph{Notation.} For a node system $\mathbf y_n$ with angles $0\le\theta_1<\dots<\theta_n\le\pi$ let $R_n:=I(\mathbf y_n)-\sum_k\lambda_n(y_k)\ge0$, let $I^n_k:=(\frac{(k-1)\pi}n,\frac{k\pi}n)$, and
\[
\gamma_n:=2n-\pi\sum_{k=1}^n\sin\theta_k,\qquad v_n(t):=e^{2i\chi(\theta_k)}\quad\text{for }t\in I^n_k,\ 1\le k\le n .
\]
So $\gamma_n$ is the geometric part of the gain (Proposition~\ref{prop:gain}), and the step function $v_n$ on $(0,\pi)$ records the phases of the nodes modulo $\pi$. For a measurable function $u$ on $(0,\pi)$ with $|u|=1$, extended by $u(-\theta):=\overline{u(\theta)}$, let $\mathcal K_u:=\overline uP_+u-uP_+\overline u+uP_0\overline u$ on the even functions of $L^2(\mathbb T)$, that is, on $H:=L^2((0,\pi),\nu)$. The proof of Theorem~\ref{thm:twoproj} applies to every such $u$ (the principal value in~\eqref{eq:conjop} exists almost everywhere for functions in $L^2$): with $a(x):=\frac12\cot\frac x2$,
\begin{equation}\label{eq:Ku}
\begin{aligned}
(\mathcal K_uf)(t)&{}=\PV\!\int_0^\pi\Bigl[\operatorname{Im}\bigl(u(t)\overline{u(s)}\bigr)\,a(t-s)+\operatorname{Re}u(t)\operatorname{Re}u(s)\\
&\quad{}+a(t+s)\operatorname{Im}\bigl(u(t)u(s)\bigr)\Bigr]f(s)\dd\nu(s),
\end{aligned}
\end{equation}
$1+\mathcal K_u=\overline uP_+u+u\overline P_+\overline u$, $0\preceq1+\mathcal K_u\preceq2$, and $\mathcal K_u=\mathcal K_\Phi$ if $u=e^{i\Phi}$ with $\Phi$ as in Definition~\ref{def:smoothphase}. For $0<\varepsilon<\frac\pi2$ let $P_\varepsilon$ be the multiplication by $\mathbf 1_{[\varepsilon,\pi-\varepsilon]}$ and $S$ the multiplication by $\sin t$. If $P_\varepsilon\mathcal K_uP_\varepsilon$ is Hilbert--Schmidt and $1+P_\varepsilon\mathcal K_uP_\varepsilon$ is invertible, put
\begin{gather*}
\mathcal Q_\varepsilon[u]:=\pi\operatorname{tr}\bigl(X_\varepsilon(1+P_\varepsilon\mathcal K_uP_\varepsilon)^{-1}X_\varepsilon^*\bigr),\\
X_\varepsilon:=P_\varepsilon S^{1/2}\mathcal K_uP_\varepsilon,\qquad\mathcal Q[u]:=\sup_{\varepsilon}\mathcal Q_\varepsilon[u],
\end{gather*}
and for measurable $v$ with $|v|=1$ let $\mathcal S_{\rm osc}[v]:=\frac12\int_0^\pi\operatorname{Im}\bigl(e^{i\theta}v(\theta)\bigr)\dd\theta\le\frac\pi2$. These quantities depend only on $u^2$: if $\sigma$ is measurable with values $\pm1$, then $\mathcal K_{\sigma u}=\sigma\mathcal K_u\sigma$, and the multiplication by $\sigma$ commutes with $P_\varepsilon$ and $S$. For $\Phi$ as in Definition~\ref{def:smoothphase} with $-1\notin\sigma(\mathcal K_\Phi)$ we write
\[
\mathcal S_{\rm geom}[\Phi]:=1+\int_0^\pi\sin\theta\,\Phi'(\theta)\dd\theta,\qquad\mathcal Q[\Phi]:=\int_0^\pi\sin\theta\,(c_\Phi-r_\Phi)(\theta,\theta)\dd\theta,
\]
so that $\mathcal S[\Phi]=\mathcal S_{\rm geom}[\Phi]+\mathcal S_{\rm osc}[e^{2i\Phi}]$ and $F[\Phi]=\mathcal S[\Phi]-\mathcal Q[\Phi]$ (Proposition~\ref{prop:gain}); by the end of the proof of Corollary~\ref{cor:psd}(b), $\mathcal Q_\varepsilon[e^{i\Phi}]\to\mathcal Q[\Phi]$ as $\varepsilon\to0$, so $\mathcal Q[e^{i\Phi}]\ge\mathcal Q[\Phi]$. 
\begin{theorem}[Limit phases of node systems with bounded remainder]\label{thm:comparison}
Let $\mathbf y_n$, $n\in\mathcal N$, be node systems for an infinite set $\mathcal N$ of degrees, with $C_R:=\sup_nnR_n<\infty$. By Corollary~\ref{cor:remainder}\textup{(a)} this holds whenever $n(I(\mathbf y_n)-2)$ is bounded above, and $nR_n<9.86$ whenever $I(\mathbf y_n)\le2$, by~\eqref{eq:Rbound}. Put $\tau_\varepsilon:=2C_R/(\pi\sin\varepsilon)$. Then:
\begin{enumerate}
\item[(a)] \emph{Equidistribution and separation.} $\max_k|\theta_k-\frac{k\pi}n|\to0$, and for every $\varepsilon\in(0,\frac\pi2)$ there are $c_\varepsilon>0$ and $n_\varepsilon$ with $n|\theta_i-\theta_j|\ge c_\varepsilon$ for all $i\ne j$ in $B_\varepsilon(\mathbf y_n)$ and $n\ge n_\varepsilon$.
\item[(b)] \emph{Limit phases.} The sequence $(v_n)$ is precompact in $L^2(\nu)$.
\end{enumerate}
Let $v$ be the limit of $v_n$ along a subsequence $\mathcal N'\subset\mathcal N$, and let $u$ be measurable with $u^2=v$. Then, as $n\to\infty$ in $\mathcal N'$:
\begin{enumerate}
\item[(c)] \emph{Gain.} $n\bigl(2-\sum_k\lambda_n(y_k)\bigr)=\gamma_n+\mathcal S_{\rm osc}[v]+o(1)$.
\item[(d)] \emph{Remainder.} For every $\varepsilon$ the operator $P_\varepsilon\mathcal K_uP_\varepsilon$ is Hilbert--Schmidt, so that $\iint_{[\varepsilon,\pi-\varepsilon]^2}|v(t)-v(s)|^2|t-s|^{-2}\dd t\dd s<\infty$; moreover $\nu_-(\tau_\varepsilon)\preceq1+P_\varepsilon\mathcal K_uP_\varepsilon\preceq\nu_+(\tau_\varepsilon)$, and
\[
\liminf_{n\in\mathcal N'}nR_n\ \ge\ \mathcal Q[u].
\]
\item[(e)] \emph{Deficit.} $n\bigl(2-I(\mathbf y_n)\bigr)=\gamma_n+\mathcal S_{\rm osc}[v]-nR_n+o(1)\ \le\ \gamma_n+\mathcal S_{\rm osc}[v]-\mathcal Q[u]+o(1)$.
\end{enumerate}
\end{theorem}
\begin{proof}
\emph{Step 1: equidistribution and separation.} Since $\lambda_n=1/K_n(x,x)\le2$, we have $\|\ell_k\|^2\le I(\mathbf y_n)\le2n+C_R$, and $|\ell_k(x)|\le K_n(x,x)^{1/2}\|\ell_k\|\le\frac n{\sqrt2}(2n+C_R)^{1/2}$ on $[-1,1]$, because $K_n(x,x)\le K_n(1,1)=\frac{n^2}2$. So $\max_k\|\ell_k\|_\infty^{1/n}\to1$, and by a theorem of Erd\H{o}s and Tur\'an~\cite[Theorem~XII]{ET40} the nodes are uniformly distributed in angle: $\frac1n\#\{k:\alpha\le\theta_k\le\beta\}\to\frac{\beta-\alpha}\pi$ for all $0\le\alpha<\beta\le\pi$. The distribution functions $\frac1n\#\{k:\theta_k\le t\}$ are nondecreasing and converge pointwise to the continuous function $t/\pi$, hence uniformly, which is $\eta_n:=\max_k|\theta_k-\frac{k\pi}n|\to0$. For the separation, Theorem~\ref{thm:riesz}(a) gives $\mathcal T_B\le\tau_\varepsilon$ for $B=B_\varepsilon(\mathbf y_n)$, and Theorem~\ref{thm:phase}(b) gives $n|\theta_i-\theta_j|\ge\min\{1,(6(\nu_-(\tau_\varepsilon)-\kappa_\varepsilon/n))_+^{1/2}\}$ for $i\ne j$ in $B$.

\emph{Step 2: the gain of an arbitrary node system.} We claim that for every node system, with $e(\mathbf y)$ as in~\eqref{eq:oscgain} and an absolute constant $C$,
\begin{equation}\label{eq:gainformula}
\begin{aligned}
&\Bigl|\,n\Bigl(2-\sum_k\lambda_n(y_k)\Bigr)-\gamma_n-\frac\pi{2N}\sum_k\sin\bigl(\theta_k+2\chi(\theta_k)\bigr)\Bigr|\\
&\qquad{}\le C\Bigl(e(\mathbf y)+\frac1n\Bigr).
\end{aligned}
\end{equation}
Indeed, for $0<\theta_k<\pi$, $\lambda_n(y_k)=\frac2{K_n}s_k\chi'(\theta_k)E(\theta_k)$ with $s_k=\sin\theta_k$ and $s_k\chi'(\theta_k)=Ns_k-\frac12\sin(\theta_k+2\chi(\theta_k))$ exactly, by~\eqref{eq:oscdef}. If $Ns_k\ge1$, then $|s_k\chi'(E-1)|\le(Ns_k+\frac12)C(Ns_k)^{-2}\le C/(1+Ns_k)$ by Theorem~\ref{thm:prufer-lambda}(c); if $Ns_k<1$, then $s_k\chi'E=\frac12K_n\lambda_n\le C$, by the Christoffel bound $n\lambda_n(\cos\theta)\le C(\sin\theta+\frac1n)$, and $0<s_k\chi'\le\frac32$, so again $|s_k\chi'(E-1)|\le C/(1+Ns_k)$. Summing over $k$, using $\frac2{K_n}=\frac\pi{nN}(1+O(n^{-2}))$, and noting that a node at $\pm1$ contributes $\lambda_n(\pm1)=2/n^2$, we get~\eqref{eq:gainformula}. Now let $\mathbf y_n$ be as in the theorem. By Step~1, $\#\{k:\sin\theta_k\le\eta\}\le(\eta+2\eta_n)n+2$ for every $\eta>0$, so $e(\mathbf y_n)\le\frac nN(\eta+2\eta_n+\frac2n)+\frac{n}{N(1+N\eta)}$, and $e(\mathbf y_n)\to0$. Moreover $\sin(\theta_k+2\chi(\theta_k))=\operatorname{Im}(e^{i\theta_k}v_n(t))$ for $t\in I^n_k$, and $|\theta_k-t|\le\eta_n+\frac\pi n$ there, so
\[
\frac\pi{2N}\sum_k\sin\bigl(\theta_k+2\chi(\theta_k)\bigr)=\frac{\pi n}{2N}\int_0^\pi\operatorname{Im}\bigl(e^{it}v_n(t)\bigr)\dd\nu(t)+o(1)\ \longrightarrow\ \mathcal S_{\rm osc}[v]
\]
along every subsequence on which $v_n\to v$ in $L^2(\nu)$. This proves (c), and (e) follows from (c), (d) and $n(2-I)=n(2-\sum_k\lambda_n(y_k))-nR_n$.

\emph{Step 3: compactness.} Fix $\varepsilon$, let $B=B_\varepsilon(\mathbf y_n)$, a set of consecutive indices, and $v_k:=e^{2i\chi(\theta_k)}$. Since $|v_i-v_j|=2|\sin(\chi(\theta_i)-\chi(\theta_j))|$ and $|2\tan\frac x2|\le C_\varepsilon|x|$ for $|x|\le\pi-2\varepsilon$, Theorem~\ref{thm:phase}(a) gives
\[
\mathfrak E_n:=\sum_{i\ne j\in B}\frac{|v_i-v_j|^2}{n^2(\theta_i-\theta_j)^2}\le E_\varepsilon,
\]
with $E_\varepsilon$ depending only on $\varepsilon$ and $C_R$. We claim that for every $\ell\ge1$
\begin{equation}\label{eq:translation}
\frac1n\sum_{a:\,a,a+\ell\in B}|v_{a+\ell}-v_a|^2\le(4E_\varepsilon+4\pi)\Bigl(\frac\ell n\Bigr)^{1/3}.
\end{equation}
Let $A:=(n/\ell)^{1/3}$, and call $a$ \emph{good} if $n(\theta_{a+\ell}-\theta_a)\le A\ell$. Since $\sum_a(\theta_{a+\ell}-\theta_a)\le\ell\pi$, at most $\pi n/A$ indices are not good, and they contribute at most $4\pi/A$ to the left side. If $\ell=1$, each good $a$ has $|v_{a+1}-v_a|^2\le A^2|v_{a+1}-v_a|^2/(n(\theta_{a+1}-\theta_a))^2$, and the good indices contribute at most $A^2\mathfrak E_n/n$. If $\ell\ge2$ and $a$ is good, we average $|v_{a+\ell}-v_a|^2\le2|v_{a+\ell}-v_j|^2+2|v_j-v_a|^2$ over $a<j<a+\ell$; all pairs that occur have $n|\theta_i-\theta_j|\le A\ell$, and each pair $\{i,j\}$ occurs at most twice, so the good indices contribute at most $\frac4{n(\ell-1)}A^2\ell^2\,\frac{\mathfrak E_n}2\le4A^2\ell\,\mathfrak E_n/n$. In both cases the sum is at most $4A^2\ell E_\varepsilon/n+4\pi/A$, which is~\eqref{eq:translation}. By Step~1, for large $n$ every $I^n_k$ that meets $[2\varepsilon,\pi-2\varepsilon]$ has $k\in B$. For $0<h<\varepsilon$ and $t\in[2\varepsilon,\pi-2\varepsilon-h]$ the indices of the cells containing $t$ and $t+h$ differ by $\ell$ or $\ell+1$, where $\ell:=\lfloor hn/\pi\rfloor$; if $\ell\ge1$, \eqref{eq:translation} gives $\int_{2\varepsilon}^{\pi-2\varepsilon-h}|v_n(t+h)-v_n(t)|^2\dd\nu(t)\le C_\varepsilon'h^{1/3}$, and if $\ell=0$ the same integral is at most $\frac{hn}\pi\cdot\frac1n\sum_a|v_{a+1}-v_a|^2\le C_\varepsilon'hn^{2/3}\le C_\varepsilon'h^{1/3}$. So the translates of $v_n$ are equicontinuous in $L^2(2\varepsilon,\pi-2\varepsilon)$, uniformly in $n\ge n_\varepsilon$, and by the Kolmogorov--Riesz theorem $(v_n)$ is precompact in $L^2(3\varepsilon,\pi-3\varepsilon)$. A diagonal argument over $\varepsilon\to0$ and $|v_n|=1$ give (b).

\emph{Step 4: the bulk blocks and the choice of signs.} From now on $n\in\mathcal N'$, so $v_n\to v$ in $L^2(\nu)$; then $|v|=1$ almost everywhere. Fix $\varepsilon$, $B=B_\varepsilon(\mathbf y_n)$, and let $T_n:=\bigcup_{k\in B}I^n_k$; by Step~1, $\mathbf 1_{T_n}\to\mathbf 1_{[\varepsilon,\pi-\varepsilon]}$ in $L^2(\nu)$. Let $m_k$ be the mean value of $u$ on $I^n_k$, so $|m_k|\le1$, and for $k\in B$ choose $\sigma_k\in\{\pm1\}$ such that $u_k:=\sigma_ke^{i\chi(\theta_k)}$ is at least as close to $m_k$ as $-u_k$. For complex $p,q$ with $|p|=1\ge|q|$ we have $\min(|p-q|,|p+q|)\le|p^2-q^2|$, because the larger of the two factors of $|p^2-q^2|=|p-q|\,|p+q|$ is at least $1$. Hence, for $t\in I^n_k$,
\[
|u_k-u(t)|\le|v_k-m_k^2|+|m_k-u(t)|\le|v_n(t)-v(t)|+3\,|u(t)-m_k|,
\]
and the step functions $u_n:=\sum_{k\in B}u_k\mathbf 1_{I^n_k}$ satisfy $\|(u_n-u)\mathbf 1_{T_n}\|_{L^2(\nu)}\le\|v_n-v\|+3\|u-\mathsf E_nu\|\to0$, where $\mathsf E_n$ is the conditional expectation onto the step functions on the cells $I^n_k$. Let $D_\sigma:=\operatorname{diag}(\sigma_k)_{k\in B}$ and let $M=\mathrm{Id}+B_n$ be the principal submatrix of $\mathsf C_n$ on $B$, conjugated by $D_\sigma$; so $B_n$ has zero diagonal and, by~\eqref{eq:prufer-kernel}, for $i\ne k$ in $B$
\begin{equation}\label{eq:Bnu}
\begin{aligned}
n\,(B_n)_{ik}&{}=\operatorname{Im}(u_i\overline{u_k})\,a(\theta_i-\theta_k)+\operatorname{Re}u_i\operatorname{Re}u_k\\
&\quad{}+a(\theta_i+\theta_k)\operatorname{Im}(u_iu_k).
\end{aligned}
\end{equation}
By Theorem~\ref{thm:riesz}(a),(b), $\nu_-(\tau_\varepsilon)\preceq M\preceq\nu_+(\tau_\varepsilon)$ and $\|B_n\|_F^2\le\nu_+(\tau_\varepsilon)\tau_\varepsilon$. With $w_k:=n\lambda_n(y_k)$, $W:=\operatorname{diag}(w_k)_{k\in B}$ and $Y_n:=B_nW^{1/2}$, as in the proof of Corollary~\ref{cor:psd}(b) and in~\eqref{eq:nRtrace},
\[
nR_n\ \ge\ Q_n^\varepsilon:=\sum_{k\in B}w_k\bigl((M^{-1})_{kk}-1\bigr)=\operatorname{tr}\bigl(Y_n^{\mathsf T}M^{-1}Y_n\bigr);
\]
the conjugation by $D_\sigma$ does not change the diagonal of the inverse.

\emph{Step 5: weak limits.} Let $V_n:\mathbb R^B\to H$ be the isometry $V_ne_k:=\sqrt n\,\mathbf 1_{I^n_k}$, and put $\widehat M_n:=\mathrm{Id}_H+V_nB_nV_n^*$ and $\widehat Y_n:=V_nY_nV_n^*$. As in the proof of Theorem~\ref{thm:psd}, $\nu_-(\tau_\varepsilon)\preceq\widehat M_n\preceq\nu_+(\tau_\varepsilon)$ and $Q_n^\varepsilon=\operatorname{tr}(\widehat Y_n^*\widehat M_n^{-1}\widehat Y_n)$. We show that
\begin{equation}\label{eq:weaklimits}
\begin{aligned}
\widehat M_n&\to1+P_\varepsilon\mathcal K_uP_\varepsilon&&\text{in the weak operator topology},\\
\widehat Y_n&\rightharpoonup\sqrt\pi\,P_\varepsilon\mathcal K_uP_\varepsilon S^{1/2}&&\text{weakly in the Hilbert--Schmidt class.}
\end{aligned}
\end{equation}
The second and third terms of~\eqref{eq:Bnu} give operators $V_n(\cdot)V_n^*$ whose kernels with respect to $\nu\otimes\nu$ are $\operatorname{Re}u_n(t)\operatorname{Re}u_n(s)+a(\theta_i+\theta_k)\operatorname{Im}(u_n(t)u_n(s))$ on $I^n_i\times I^n_k$, $i\ne k$ in $B$; here $|a(\theta_i+\theta_k)|\le\frac12\cot\varepsilon$, $a(\theta_i+\theta_k)-a(t+s)\to0$ uniformly, and $u_n\mathbf 1_{T_n}\to u\mathbf 1_{[\varepsilon,\pi-\varepsilon]}$ in $L^2(\nu)$, so these operators converge in Hilbert--Schmidt norm to $P_\varepsilon(\cdot)P_\varepsilon$ of the corresponding terms of~\eqref{eq:Ku}. The first term of~\eqref{eq:Bnu} is the matrix $\frac1{2i}(\mathcal U_nA_n\mathcal U_n^*-\mathcal U_n^*A_n\mathcal U_n)$, where $\mathcal U_n:=\operatorname{diag}(u_k)_{k\in B}$ and $A_n:=(a(\theta_i-\theta_k)/n)_{i\ne k\in B}$, with zero diagonal. The matrices $A_n$ are uniformly bounded: $a(x)=\frac1x+b(x)$ with $b$ bounded on $|x|\le\pi-2\varepsilon$, the matrix $(b(\theta_i-\theta_k)/n)$ has Frobenius norm at most $C_\varepsilon$, and the real antisymmetric matrix $(1/(n\theta_i-n\theta_k))_{i\ne k}$ has norm at most $\pi/c_\varepsilon$ by Hilbert's inequality for separated points~\cite[Theorem~1]{MV74} and (a). Next, $V_nA_nV_n^*\to P_\varepsilon\mathcal C_0P_\varepsilon$ in the weak operator topology, where $(\mathcal C_0f)(t):=\PV\int_0^\pi a(t-s)f(s)\dd\nu(s)$: for real $f,g\in C^1[0,\pi]$ with mean values $f_k,g_k$ on $I^n_k$, the antisymmetry of $a$ gives
\[
\langle V_nA_nV_n^*f,g\rangle=\frac1{2n^2}\sum_{i\ne k\in B}a(\theta_i-\theta_k)\,(f_kg_i-f_ig_k),
\]
the summands are bounded, because $|f_kg_i-f_ig_k|\le C|i-k|/n$ and $|a(\theta_i-\theta_k)|\le C_\varepsilon n/(c_\varepsilon|i-k|)$ by (a), and they converge to $a(t-s)(f(s)g(t)-f(t)g(s))$ for $t\in I^n_i$, $s\in I^n_k$, $t\ne s$; so the right side converges to $\frac12\iint_{[\varepsilon,\pi-\varepsilon]^2}a(t-s)(f(s)g(t)-f(t)g(s))\dd\nu\dd\nu=\langle\mathcal C_0P_\varepsilon f,P_\varepsilon g\rangle$, and the uniform bound extends the convergence to all $f,g\in H$. Since $V_n\mathcal U_n=u_nV_n$, we have $\langle V_n\mathcal U_nA_n\mathcal U_n^*V_n^*f,g\rangle=\langle V_nA_nV_n^*(\overline{u_n}f),\overline{u_n}g\rangle$, and $\overline{u_n}\mathbf 1_{T_n}f\to\overline uP_\varepsilon f$ in $H$; weak operator convergence with uniformly bounded norms, applied to strongly convergent arguments, gives the limit $\langle\mathcal C_0P_\varepsilon\overline uf,P_\varepsilon\overline ug\rangle$, and likewise with $u_n$ in place of $\overline{u_n}$. Altogether $V_nB_nV_n^*\to P_\varepsilon\mathcal K_uP_\varepsilon$ in the weak operator topology, by~\eqref{eq:Ku}, which is the first part of~\eqref{eq:weaklimits}. For the second, $\widehat Y_n=(V_nB_nV_n^*)\,\hat w_n^{1/2}$, where $\hat w_n$ is the step function with the values $w_k$ on $I^n_k$, $k\in B$, and $w_k=\pi\sin\theta_k(1+O(\frac1n))$ uniformly on $B$ (Theorem~\ref{thm:prufer-lambda}(c)); so $\hat w_n^{1/2}\mathbf 1_{T_n}f\to(\pi\sin)^{1/2}P_\varepsilon f$ in $H$ and $\langle\widehat Y_nf,g\rangle\to\sqrt\pi\langle P_\varepsilon\mathcal K_uP_\varepsilon S^{1/2}f,g\rangle$ for all $f,g\in H$. Since $\|\widehat Y_n\|_{HS}=\|Y_n\|_F\le C\|B_n\|_F$ is bounded, every subsequence of $(\widehat Y_n)$ has a weakly convergent subsequence in the Hilbert--Schmidt class, and the limit is determined by the numbers $\langle\widehat Y_nf,g\rangle$. This proves~\eqref{eq:weaklimits}; the same argument for $V_nB_nV_n^*$ shows that $P_\varepsilon\mathcal K_uP_\varepsilon$ is Hilbert--Schmidt.

\emph{Step 6: conclusion.} By Lemma~\ref{lem:lsc} and~\eqref{eq:weaklimits}, $\nu_-(\tau_\varepsilon)\preceq1+P_\varepsilon\mathcal K_uP_\varepsilon\preceq\nu_+(\tau_\varepsilon)$ and
\[
\begin{aligned}
\liminf_{n\in\mathcal N'}nR_n&{}\ge\ \liminf_{n\in\mathcal N'}Q_n^\varepsilon\\
&{}\ge\ \pi\operatorname{tr}\bigl(S^{1/2}P_\varepsilon\mathcal K_uP_\varepsilon(1+P_\varepsilon\mathcal K_uP_\varepsilon)^{-1}P_\varepsilon\mathcal K_uP_\varepsilon S^{1/2}\bigr)=\mathcal Q_\varepsilon[u]
\end{aligned}
\]
for every $\varepsilon$. Finally, the kernel of the Hilbert--Schmidt operator $P_\varepsilon\mathcal K_uP_\varepsilon$ is the function in brackets in~\eqref{eq:Ku}, almost everywhere on $[\varepsilon,\pi-\varepsilon]^2$ (test against bounded functions with disjoint supports); its last two terms are bounded there, and $|\operatorname{Im}(u(t)\overline{u(s)})|=\frac12|v(t)-v(s)|$, so $|v(t)-v(s)|\,|a(t-s)|$ is square integrable on $[\varepsilon,\pi-\varepsilon]^2$. This proves (d).
\end{proof}
\subsubsection*{Example: the layers of the Jacobi systems}
The tool is a comparison of Pr\"ufer phases with those of Bessel functions.

\begin{lemma}[Pr\"ufer comparison]\label{lem:prufercompare}
Let $\mathcal N>0$, $0<\theta_0<\theta_1$, and let $q_1,q_2$ be continuous on $[\theta_0,\theta_1]$ with $|q_1-q_2|\le A$ and $|q_2(\theta)|\le B\theta^{-2}$. For $j=1,2$ let $y_j$ be a nontrivial real solution of $y_j''+(\mathcal N^2+q_j)y_j=0$ and $\phi_j$ a continuous function with $y_j'+i\mathcal Ny_j=|y_j'+i\mathcal Ny_j|\,e^{i\phi_j}$. Then $\phi_j'=\mathcal N+q_j\sin^2\phi_j/\mathcal N$, and for $\theta_0\le\theta\le\theta_1$
\[
|\phi_1(\theta)-\phi_2(\theta)|\le\Bigl(|\phi_1(\theta_0)-\phi_2(\theta_0)|+\frac{A(\theta-\theta_0)}{\mathcal N}\Bigr)\,e^{B/(\mathcal N\theta_0)} .
\]
\end{lemma}
\begin{proof}
With $\zeta=y'+i\mathcal Ny$ we have $\phi'=\operatorname{Im}(\overline\zeta\zeta')/|\zeta|^2=\mathcal N(y'^2-yy'')/|\zeta|^2=\mathcal N+q\sin^2\phi/\mathcal N$. So $\Delta:=\phi_1-\phi_2$ satisfies $\mathcal N\Delta'=(q_1-q_2)\sin^2\phi_1+q_2(\sin^2\phi_1-\sin^2\phi_2)$, and $|\sin^2\phi_1-\sin^2\phi_2|\le|\Delta|$ gives $|\Delta'|\le\frac A{\mathcal N}+\frac B{\mathcal N\theta^2}|\Delta|$. Gronwall's inequality, with $\int_{\theta_0}^\infty\frac{B}{\mathcal Nt^2}\dd t=\frac B{\mathcal N\theta_0}$, gives the claim.
\end{proof}

For $\alpha,\beta>-1$ and $n\ge1$ let $\mathcal N:=n+\frac{\alpha+\beta+1}2$ and
\[
y_J(\theta):=\bigl(\sin\tfrac\theta2\bigr)^{\alpha+\frac12}\bigl(\cos\tfrac\theta2\bigr)^{\beta+\frac12}P_n^{(\alpha,\beta)}(\cos\theta),\qquad y_B(\theta):=\theta^{1/2}J_\alpha(\mathcal N\theta).
\]
They satisfy $y''+(\mathcal N^2+q)y=0$ with $q_J=\frac{\frac14-\alpha^2}{4\sin^2\frac\theta2}+\frac{\frac14-\beta^2}{4\cos^2\frac\theta2}$~\cite[(4.24.2)]{Sz} and $q_B=(\frac14-\alpha^2)\theta^{-2}$. Both functions are positive to the left of their first positive zeros; let $\phi_J$, $\phi_B$ be their Pr\"ufer phases as in Lemma~\ref{lem:prufercompare}, normalized by $0<\phi<\pi$ there. Since $\phi'=\mathcal N>0$ at every zero, the $k$-th positive zero of $y_J$, resp.\ $y_B$, is the unique point where $\phi_J$, resp.\ $\phi_B$, equals $k\pi$. Moreover $\phi_B(\theta)=\Theta_\alpha(\mathcal N\theta)$, where $\Theta_\alpha$ is the Pr\"ufer phase of $z^{1/2}J_\alpha(z)$ for the equation $y''+(1+(\frac14-\alpha^2)z^{-2})y=0$; so $\Theta_\alpha$ does not depend on $n$, $\Theta_\alpha(j_{\alpha,k})=k\pi$, and $\Theta_\alpha'=1+(\frac14-\alpha^2)\sin^2\Theta_\alpha/z^2$.

\begin{proposition}[Jacobi polynomials against Bessel functions, in Pr\"ufer form]\label{prop:jacobibessel}
Let $\alpha,\beta>-1$ and $0<c<j_{\alpha,1}$. There are $n_0$ and $C$ such that for $n\ge n_0$:
\begin{enumerate}
\item[(a)] $y_J>0$ on $(0,\frac cn]$, and $|\phi_J(\theta)-\phi_B(\theta)|\le C\theta/n$ for $\frac cn\le\theta\le\frac\pi2$;
\item[(b)] the zeros $\theta_1<\theta_2<\cdots$ of $P_n^{(\alpha,\beta)}(\cos\theta)$ in $(0,\frac\pi2]$ satisfy $|\mathcal N\theta_k-j_{\alpha,k}|\le C\theta_k/n$; in particular $\theta_k\ge ck/n$ and $\theta_{k+1}-\theta_k\ge c/n$ with some $c>0$;
\item[(c)] for the Pr\"ufer phase $\chi$ of Proposition~\ref{prop:prufer} and $\psi(z)=\arg(J_0(z)+iJ_1(z))$ as in Proposition~\ref{prop:bessel}, if $c\le1$, then $|\chi(\theta)-\psi(N\theta)|\le C/n$ for $\frac cn\le\theta\le\frac\pi2$, where $N=n-\frac12$.
\end{enumerate}
\end{proposition}
\begin{proof}
(a) Put $\theta_0:=c/n$. By the formula of Hilb's type~\cite[Theorem~8.21.12]{Sz}, \cite[18.15.6--7]{DLMF}, uniformly for $0<\theta\le\theta_0$,
\begin{equation}\label{eq:hilb}
y_J(\theta)=\kappa_n\bigl[y_B(\theta)+\theta^{\alpha+\frac52}O(n^\alpha)\bigr],\qquad\kappa_n:=\frac{\Gamma(n+\alpha+1)}{2^{1/2}\mathcal N^\alpha\,n!}\asymp1 .
\end{equation}
Since $J_\alpha(z)\ge c'z^\alpha$ on $(0,c]$, the error is $O(\theta^2)$ relative to $y_B$; so $y_J>0$ on $(0,\theta_0]$ for large $n$, and $y_J(\theta_0)=\kappa_ny_B(\theta_0)(1+O(n^{-2}))$. For the derivative we use $\frac{\dd}{\dd x}P_n^{(\alpha,\beta)}=\frac12(n+\alpha+\beta+1)P_{n-1}^{(\alpha+1,\beta+1)}$~\cite[(4.21.7)]{Sz} and~\eqref{eq:hilb} for $P^{(\alpha+1,\beta+1)}_{n-1}$, which has the same $\mathcal N$. With $p:=(\sin\frac\theta2)^{\alpha+\frac12}(\cos\frac\theta2)^{\beta+\frac12}$, $s:=\frac{\alpha+\beta+1}2$ and $n(n+\alpha+\beta+1)=\mathcal N^2-s^2$ this gives
\begin{gather*}
y_J'=\frac{p'}p\,y_J-\kappa_n\Bigl(\mathcal N-\frac{s^2}{\mathcal N}\Bigr)\bigl[\theta^{1/2}J_{\alpha+1}(\mathcal N\theta)+\theta^{\alpha+\frac72}O(n^{\alpha+1})\bigr],\\
y_B'=\frac{\alpha+\frac12}\theta\,y_B-\mathcal N\theta^{1/2}J_{\alpha+1}(\mathcal N\theta),
\end{gather*}
the second by $J_\alpha'=\frac\alpha zJ_\alpha-J_{\alpha+1}$. Since $\frac{p'}p=\frac{\alpha+\frac12}\theta+O(\theta)$, we obtain at $\theta_0$, where $|y_B|\asymp n^{-1/2}$: $|y_J'-\kappa_ny_B'|+\mathcal N|y_J-\kappa_ny_B|=O(n^{-3/2})$, while $|y_B'+i\mathcal Ny_B|\ge\mathcal N|y_B|\ge c'n^{1/2}$. Both phases lie in $(0,\pi)$ at $\theta_0$, so $|\phi_J(\theta_0)-\phi_B(\theta_0)|=O(n^{-2})$. On $(0,\frac\pi2]$ the difference $q_J-q_B$ is bounded and $|q_B|\le|\frac14-\alpha^2|\theta^{-2}$, so Lemma~\ref{lem:prufercompare} gives $|\phi_J-\phi_B|\le C(n^{-2}+\theta/n)\le C\theta/n$ on $[\theta_0,\frac\pi2]$.

(b) By (a), every zero $\theta_k\le\frac\pi2$ lies in $[\theta_0,\frac\pi2]$ and $\Theta_\alpha(\mathcal N\theta_k)=\phi_B(\theta_k)=k\pi+O(\theta_k/n)$. The function $\Theta_\alpha(z)-k\pi$ has the sign of $z-j_{\alpha,k}$, because $\Theta_\alpha$ crosses the multiples of $\pi$ only at the zeros and only upwards; $\Theta_\alpha'=1$ at the zeros; $\frac12\le\Theta_\alpha'\le\frac32$ for $z\ge z_*:=(2|\frac14-\alpha^2|)^{1/2}$; and only finitely many zeros lie below $z_*$. A compactness argument on $[c,z_*]$ therefore gives $\kappa>0$ with $|\Theta_\alpha(z)-k\pi|\ge\kappa\min(1,|z-j_{\alpha,k}|)$ for all $k\ge1$ and $z\ge c$. Hence $|\mathcal N\theta_k-j_{\alpha,k}|\le C\theta_k/n$ for large $n$. The lower bounds follow from $j_{\alpha,k}\ge ck$ and $j_{\alpha,k+1}-j_{\alpha,k}\ge c$, which hold by McMahon's expansion for large $k$ and trivially for the others.

(c) Apply (a) with $\alpha=\beta=0$ and $n-1$ in place of $n$, so that $\mathcal N=N$, $y_J=2^{-1/2}y_1$ with $y_1:=(\sin\theta)^{1/2}P_{n-1}(\cos\theta)$, and $y_B=y_2:=\theta^{1/2}J_0(N\theta)$; let $\phi_1,\phi_2$ be the phases. In the notation of Proposition~\ref{prop:prufer}, $X=ny_1$ and $W=\frac12\cot\theta\,y_1-y_1'$, and $J_1=-J_0'$ gives $N\theta^{1/2}J_1(N\theta)=\frac1{2\theta}y_2-y_2'$. Hence, with $Z(\phi;m,a):=m\sin\phi+i(a\sin\phi-N\cos\phi)$,
\begin{align*}
\varrho\,e^{i\chi}=X+iW&=|y_1'+iNy_1|\,N^{-1}Z\bigl(\phi_1;n,\tfrac12\cot\theta\bigr),\\
N\theta^{1/2}(J_0+iJ_1)(N\theta)&=|y_2'+iNy_2|\,N^{-1}Z\bigl(\phi_2;N,\tfrac1{2\theta}\bigr).
\end{align*}
For $\frac cn\le\theta\le\frac\pi2$, $m\in\{n,N\}$ and $0\le a\le\frac n{2c}$, the quadratic form $|Z|^2$ in $(\sin\phi,\cos\phi)$ has determinant $m^2N^2$ and trace $m^2+a^2+N^2$, so $|Z|\ge mN(m^2+a^2+N^2)^{-1/2}\ge\kappa n$ with $\kappa=\kappa(c)>0$, and $|\partial_\phi Z|\le Cn$; moreover $|Z(\phi;n,\frac12\cot\theta)-Z(\phi;N,\frac1{2\theta})|\le\frac12+\frac12|\cot\theta-\frac1\theta|\le1$. Therefore
\[
\bigl|e^{i\chi(\theta)}-e^{i\psi(N\theta)}\bigr|\le\frac{2}{\kappa n}\bigl(Cn\,|\phi_1(\theta)-\phi_2(\theta)|+1\bigr)\le\frac Cn\qquad\bigl(\tfrac cn\le\theta\le\tfrac\pi2\bigr)
\]
by (a). At $\theta=\frac cn$ both $\chi$ and $\psi(N\theta)$ lie in $(0,\frac\pi2)$ (for $\chi$ see the proof of Lemma~\ref{lem:diagbound}), and $\chi(\theta)-\psi(N\theta)$ is continuous, so the bound for the exponentials gives $|\chi(\theta)-\psi(N\theta)|\le C/n$ on the whole interval.
\end{proof}
\begin{proposition}[The layers of the Jacobi systems]\label{prop:jacobilayer}
Let $-1<\beta<1$, $\Phi(\theta):=\frac{\pi(\beta+1)}2-(\beta+1)\theta$, and let $\theta_1<\dots<\theta_n$ be the angles of $Z_n(\beta,\beta)$. Then the residuals $\delta_k=\chi(\theta_k)-\Phi(\theta_k)-(k-1)\pi$ satisfy $\delta_{n+1-k}=-\delta_k$ and, uniformly for $1\le k\le\frac n2$,
\begin{equation}\label{eq:jacobilayer}
\begin{aligned}
\delta_k&{}=e_\beta(k)+O\Bigl(\frac1n\Bigr),\qquad e_\beta(k):=\psi(j_{\beta,k})-(k-1)\pi-\frac{\pi(\beta+1)}2\\
&{}=\frac{1-2\beta^2-\cos\pi\beta}{4\pi\,(k+\frac\beta2-\frac14)}+O(k^{-2}).
\end{aligned}
\end{equation}
For $X_n(\alpha)$, $1\le\alpha<3$, with $\Phi(\theta):=\frac{\pi(\alpha-1)}2-(\alpha-1)\theta$ and the angles $0=\theta_1<\dots<\theta_n=\pi$: $\delta_1=-\frac{\pi(\alpha-1)}2=-\delta_n$, and~\eqref{eq:jacobilayer} holds for $2\le k\le\frac n2$ with $e_\beta(k)$ replaced by $\psi(j_{\alpha,k-1})-(k-1)\pi-\frac{\pi(\alpha-1)}2=\frac{1-2\alpha^2-\cos\pi\alpha}{4\pi(k-\frac54+\frac\alpha2)}+O(k^{-2})$. In both cases
\[
|\delta_k|\le\frac C{\min(k,n+1-k)},\qquad\theta_{k+1}-\theta_k\ge\frac cn,\qquad\frac1n\sum_k|\delta_k|\le\frac{C\log n}n,
\]
for all $k$.
\end{proposition}
\begin{proof}
Let $1\le k\le\frac n2$, so that $\theta_k\le\frac\pi2$ by symmetry, and apply Proposition~\ref{prop:jacobibessel} with $\alpha=\beta$, $\mathcal N=n+\beta+\frac12$ and $c:=\min(1,\frac13j_{\beta,1})$. By (b), $N\theta_k=\mathcal N\theta_k-(\beta+1)\theta_k=j_{\beta,k}-(\beta+1)\theta_k+O(\theta_k/n)$. The function $\psi$ satisfies $\psi'=1-J_0J_1/(z(J_0^2+J_1^2))$, so $|\psi'|\le\frac32$ and $|\psi'(z)-1|\le\frac1{2z}$; since $\theta_k/j_{\beta,k}\le C/n$, this gives $\psi(N\theta_k)=\psi(j_{\beta,k})-(\beta+1)\theta_k+O(\frac1n)$, and (c) gives $\chi(\theta_k)=\psi(j_{\beta,k})-(\beta+1)\theta_k+O(\frac1n)$, which is the first part of~\eqref{eq:jacobilayer}. The expansion of $e_\beta(k)$ follows from $\psi(z)=z-\frac\pi4+\frac{1+2\sin2z}{8z}+O(z^{-2})$ and McMahon's expansion $j_{\beta,k}=b-\frac{4\beta^2-1}{8b}+O(k^{-3})$, $b=(k+\frac\beta2-\frac14)\pi$, as in the proof of Proposition~\ref{prop:bessel}: the terms of order one cancel, and $\sin2j_{\beta,k}=-\cos\pi\beta+O(\frac1k)$. The symmetry $\delta_{n+1-k}=-\delta_k$ follows from $\chi(\pi-\theta)=(n-1)\pi-\chi(\theta)$ and $\Phi(\pi-\theta)=-\Phi(\theta)$. For $X_n(\alpha)$ the interior node $\theta_k$ is the $(k-1)$-st zero of $P^{(\alpha,\alpha)}_{n-2}(\cos\theta)$, with $\mathcal N=n+\alpha-\frac32=N+(\alpha-1)$, and the same computation applies; at the end nodes $\chi(0)=0$ and $\chi(\pi)=(n-1)\pi$. The bound for $|\delta_k|$ follows; the gaps are bounded below by Proposition~\ref{prop:jacobibessel}(b) (for even $n$ the middle gap is $\pi-2\theta_{n/2}=(\pi+O(\frac1n))/\mathcal N$, by (b) and McMahon's expansion).
\end{proof}
\subsection{Limit phases without slips, and counting in the bulk}\label{subsec:kadec}
\begin{proposition}[Limit phases without slips]\label{prop:supbound}
Let $\mathbf y_n$, $\mathcal N'$, $v$ be as in Theorem~\ref{thm:comparison}, and let $\phi$ be a bounded measurable real function on $(0,\pi)$ with $e^{2i\phi}=v$. Suppose that there are $\delta>0$, $\eta>0$ and $\theta_0\in(0,\frac\pi2]$ such that
\begin{equation}\label{eq:noslip}
\begin{gathered}
|\phi(t)-\phi(s)|\le\pi-\delta\quad\text{for almost all $t,s\in(0,\pi)$ with }|t-s|\le\eta,\\
|\phi|\le\tfrac\pi4-\delta\quad\text{almost everywhere on }(0,\theta_0)\cup(\pi-\theta_0,\pi).
\end{gathered}
\end{equation}
Then $[\phi]_w<\infty$, the function $\phi$ satisfies the hypotheses of Theorem~\ref{thm:Fbound}\textup{(d)}, case \textup{(i)}, and as $n\to\infty$ in $\mathcal N'$,
\begin{equation}\label{eq:supbound}
\begin{aligned}
n\bigl(2-I(\mathbf y_n)\bigr)&{}\le\ F[\phi]+\gamma_n-\mathcal S_{\rm geom}[\phi]+o(1)\\
&{}\le\ \cstar+\gamma_n-\mathcal S_{\rm geom}[\phi]+o(1),
\end{aligned}
\end{equation}
where $F[\phi]$ is the functional of Theorem~\ref{thm:Fbound}\textup{(d)} and $\mathcal S_{\rm geom}[\phi]=1-\int_0^\pi\cos\theta\,\phi\dd\theta$. In particular this holds for $\phi=\frac12\operatorname{Arg}v$ if $\operatorname{Re}v\ge\kappa$ almost everywhere, for some $\kappa>0$.
\end{proposition}
\begin{proof}
Let $u:=e^{i\phi}$, so that $u^2=v$. By Theorem~\ref{thm:comparison}(d), $\mathcal Q_\varepsilon[u]\le\liminf nR_n\le C_R$ for every $\varepsilon$. Since $1+P_\varepsilon\mathcal K_uP_\varepsilon\preceq2$, we have $\mathcal Q_\varepsilon[u]\ge\frac\pi2\|X_\varepsilon\|_{HS}^2$, and the kernel of $X_\varepsilon=P_\varepsilon S^{1/2}\mathcal K_uP_\varepsilon$ is $(\sin t)^{1/2}c_u(t,s)$ on $[\varepsilon,\pi-\varepsilon]^2$, where $c_u$ denotes the function in brackets in~\eqref{eq:Ku} (Step~6 of the proof of Theorem~\ref{thm:comparison}). Letting $\varepsilon\to0$ we get $\iint_{(0,\pi)^2}\sin t\,|c_u(t,s)|^2\dd\nu\dd\nu\le\frac{2C_R}\pi$. The last two terms of $c_u$ are square integrable against $\sin t\dd\nu\dd\nu$, as in the proof of Theorem~\ref{thm:Fbound}(d); hence so is the first, $\sin(\phi(t)-\phi(s))\,\frac12\cot\frac{t-s}2$. We may assume $\eta\le\frac\pi2$. For $|t-s|\le\eta$ we have $|\phi(t)-\phi(s)|\le\pi-\delta$, so $|\sin(\phi(t)-\phi(s))|\ge\frac{\sin\delta}{\pi-\delta}|\phi(t)-\phi(s)|$, because $\frac{\sin y}y$ decreases on $(0,\pi)$, and $\frac12|\cot\frac{t-s}2|\ge\frac c{|t-s|}$; and $|\phi(t)-\phi(s)|^2|t-s|^{-2}$ is bounded for $|t-s|\ge\eta$. Therefore $[\phi]_w<\infty$.

Now let $\zeta\in C^\infty[0,\pi]$ with $0\le\zeta\le1$, $\zeta=1$ on $[0,\frac{\theta_0}2]\cup[\pi-\frac{\theta_0}2,\pi]$ and $\zeta=0$ on $[\theta_0,\pi-\theta_0]$ (for $\theta_0=\frac\pi2$ take $\zeta\equiv1$), and put $\psi:=\zeta\phi$ and $\psi_2:=(1-\zeta)\phi$. Then $|\psi|\le\frac\pi4-\delta$, by the second part of~\eqref{eq:noslip}, and $[\psi]_w^2\le2[\phi]_w^2+4\pi^2\|\phi\|_\infty^2\|\zeta'\|_\infty^2<\infty$, because $\zeta(t)\phi(t)-\zeta(s)\phi(s)=\zeta(t)(\phi(t)-\phi(s))+\phi(s)(\zeta(t)-\zeta(s))$; likewise $[\psi_2]_w<\infty$. The function $\psi_2$ is bounded and vanishes outside $J:=[\frac{\theta_0}2,\pi-\frac{\theta_0}2]$, and its odd extension belongs to $H^{1/2}(\mathbb T)$. Indeed, in the double integral for $|\psi_2|_{1/2}^2$ the part over $(0,\pi)^2$, which equals the part over $(-\pi,0)^2$, is at most $\pi^2[\psi_2]_w^2/\sin\frac{\theta_0}2$: the integrand vanishes unless $t\in J$ or $s\in J$, and then $\sin t+\sin s\ge\sin\frac{\theta_0}2$, while $\sin^2\frac{t-s}2\ge(t-s)^2/\pi^2$. In the two mixed parts the integrand is $|\psi_2(t)+\psi_2(s)|^2\sin^{-2}\frac{t+s}2$ with $t,s\in(0,\pi)$; it is bounded, because it vanishes unless $\frac{\theta_0}4\le\frac{t+s}2\le\pi-\frac{\theta_0}4$. So $\phi=\psi+\psi_2$ satisfies the hypotheses of Theorem~\ref{thm:Fbound}(d), case (i), with $\Phi=0$. By that theorem $M:=1+\mathcal K_u\succeq c$ for some $c>0$, and $Y:=\sqrt\pi\,\mathcal K_uS^{1/2}$ and its adjoint $\sqrt\pi\,S^{1/2}\mathcal K_u$ are Hilbert--Schmidt. As $\varepsilon\to0$, $X_\varepsilon^*\to\mathcal K_uS^{1/2}$ in Hilbert--Schmidt norm and $1+P_\varepsilon\mathcal K_uP_\varepsilon\to M$ strongly, with $1+P_\varepsilon\mathcal K_uP_\varepsilon=(1-P_\varepsilon)+P_\varepsilon MP_\varepsilon\succeq\min(1,c)$; so the inverses converge strongly and $\mathcal Q_\varepsilon[u]\to\operatorname{tr}(Y^*M^{-1}Y)$, as in the proof of Theorem~\ref{thm:Fbound}(d). Hence $\mathcal Q[u]\ge\operatorname{tr}(Y^*M^{-1}Y)$, and Theorem~\ref{thm:comparison}(e) gives
\[
\begin{aligned}
n\bigl(2-I(\mathbf y_n)\bigr)&{}\le\gamma_n+\mathcal S_{\rm osc}[v]-\operatorname{tr}(Y^*M^{-1}Y)+o(1)\\
&{}=F[\phi]+\gamma_n-\mathcal S_{\rm geom}[\phi]+o(1),
\end{aligned}
\]
since $\mathcal S_{\rm osc}[v]=\frac12\int_0^\pi\sin(\theta+2\phi)\dd\theta$. The second inequality in~\eqref{eq:supbound} is Theorem~\ref{thm:Fbound}(d). Finally, if $\operatorname{Re}v\ge\kappa=\sin2\delta$ with $0<\delta\le\frac\pi4$, then $\phi=\frac12\operatorname{Arg}v$ has values in $[-\frac\pi4+\delta,\frac\pi4-\delta]$, and~\eqref{eq:noslip} holds with $\theta_0=\frac\pi2$ and every $\eta$.
\end{proof}
For a node system $\mathbf y$ with angles $0\le\theta_1<\dots<\theta_n\le\pi$ we write $\phi_k:=\chi(\theta_k)-(k-1)\pi$, $1\le k\le n$, for its \emph{unwrapped phases}.
\begin{proposition}[Counting in the bulk]\label{prop:noholes}
Let $\mathbf y_n$, $n\in\mathcal N$, be node systems with $C_R:=\sup_nnR_n<\infty$. Let $0<\varepsilon<\frac\pi4$ and $\tau:=2C_R/(\pi\sin\varepsilon)$, and let $\nu_\pm$ be as in Theorem~\ref{thm:riesz}.
\begin{enumerate}
\item[(a)] \emph{No large gaps.} Let $\sigma_0:=\min\{1,(6\nu_-(\tau))^{1/2}\}$, and let $G>0$ be a number with $\frac2{G^2}+\frac2{\sigma_0G}<\frac1{\nu_+(\tau)+\tau}$; for instance $G=3(\nu_+(\tau)+\tau)/\sigma_0$. Then, for all large $n$, every point of $[2\varepsilon,\pi-2\varepsilon]$ lies within $\frac Gn$ of a node of $\mathbf y_n$, while any two nodes in $[\varepsilon,\pi-\varepsilon]$ are at least $\frac\sigma n$ apart, for every $\sigma<\sigma_0$.
\item[(b)] \emph{One node in every window.} Let $0<m<\frac12$, and suppose that $\operatorname{dist}(\chi(\theta_k),\pi\mathbb Z)\le m$ for all nodes with $\varepsilon\le\theta_k\le\pi-\varepsilon$ and all $n$. Let $h(m):=2\sin^2m\sum_{j\ge1}(j\pi-m)^{-2}$, and suppose that
\begin{equation}\label{eq:noholes}
2m<\bigl(6\,\nu_-(\tau)\bigr)^{1/2}\qquad\text{and}\qquad h(m)\,\bigl(\nu_+(\tau)+\tau\bigr)<1 .
\end{equation}
Then, for all large $n$, every window $W_j:=\{\theta:|\chi(\theta)-j\pi|\le m\}$ that is contained in $[2\varepsilon,\pi-2\varepsilon]$ contains exactly one node of $\mathbf y_n$, and there is an integer $m_0=m_0(n)$ with $|\phi_k-\pi m_0|\le m$ for all nodes in these windows.
\end{enumerate}
\end{proposition}
\begin{proof}
\emph{Step 1: an identity.} For every node system and every $t\in[-1,1]$,
\[
K_n(\cdot,t)=\sum_{k=1}^n\ell_k(t)\,K_n(\cdot,y_k):
\]
both sides are polynomials of degree less than $n$, and their inner products with $\ell_j$ are $\ell_j(t)$, because $\langle K_n(\cdot,y_k),\ell_j\rangle=\ell_j(y_k)=\delta_{jk}$. Evaluating at $t$ and multiplying by $\lambda_n(t)$ we get, with $t=\cos\theta_t$,
\begin{equation}\label{eq:lebesgueid}
\begin{gathered}
1=\sum_{k=1}^nc_k\,\mathsf C(\theta_t,\theta_k),\\
c_k:=\ell_k(t)\Bigl(\frac{\lambda_n(t)}{\lambda_k}\Bigr)^{1/2},\qquad\mathsf C(\theta_t,\theta_k)=K_n(t,y_k)\bigl(\lambda_n(t)\lambda_k\bigr)^{1/2},
\end{gathered}
\end{equation}
where $\sum_{k\in B}c_k^2=\lambda_n(t)\sum_{k\in B}\ell_k(t)^2/\lambda_k$ is the part of the weighted Lebesgue function that Theorem~\ref{thm:riesz}(c) bounds. From now on $\theta_t\in[2\varepsilon,\pi-2\varepsilon]$ and $B:=B_\varepsilon(\mathbf y_n)$; the constants $C$ depend on $\varepsilon$ and $C_R$ only, and $\eta_n:=\max_k|\theta_k-\frac{k\pi}n|\to0$ by Theorem~\ref{thm:comparison}(a).

\emph{Step 2: the nodes outside the bulk are negligible in~\eqref{eq:lebesgueid}.} If $0<\theta_k<\pi$ and $k\notin B$, then $\varepsilon\le|\theta_t-\theta_k|\le\pi-2\varepsilon$ and $\frac{\theta_t+\theta_k}2\in[\varepsilon,\pi-\varepsilon]$, so~\eqref{eq:prufer-kernel} gives $|\mathsf C(\theta_t,\theta_k)|\le\frac1{2n\tan(\varepsilon/2)}+\frac{2+\cot\varepsilon}{2n}\le\frac3{n\varepsilon}$. For $0\le j\le J:=\lceil\log_2n\rceil$ let $L_j$ be the set of these $k$ with $2^{-j-1}<\sin\theta_k\le2^{-j}$. As in the proof of Theorem~\ref{thm:riesz}(e), $\sum_{k\in L_j}c_k^2\le2+2^{j+3}C_R/\pi$, and $\#L_j\le n2^{-j}+n\eta_n+2$, because at most $\frac n\pi(a+\eta_n)+1$ nodes lie within $a$ of an endpoint. By the Cauchy--Schwarz inequality,
\[
\Bigl|\sum_{k\in L_j}c_k\,\mathsf C(\theta_t,\theta_k)\Bigr|\le\frac C{\sqrt n}\bigl(1+2^{j/2}\bigr)\bigl(2^{-j/2}+\eta_n^{1/2}+n^{-1/2}\bigr),
\]
and the sum of the right sides over $0\le j\le J$ is at most $C(n^{-1/2}\log n+\eta_n^{1/2})$. The remaining nodes in $(0,\pi)$ have $0<\sin\theta_k\le2^{-J-1}\le\frac1{2n}$; they form a set $B'$ with at most $2+n\eta_n$ elements, and $\sum_{k\in B'}c_k^2\le2+nC_R$, as in the same proof (there $\lambda_k\ge2/n^2$); so their contribution is at most $(2+nC_R)^{1/2}(2+n\eta_n)^{1/2}\frac3{n\varepsilon}\le C(n^{-1/2}+\eta_n^{1/2})$. Finally, a node at $\pm1$ contributes $\ell_k(t)\lambda_n(t)K_n(t,\pm1)$; here $|\ell_k(t)|\le K_n(t,t)^{1/2}\|\ell_k\|$ with $\|\ell_k\|^2\le\lambda_n(\pm1)+R_n\le(2+C_R)/n$, $\lambda_n(t)\le C/n$, and $|K_n(t,\pm1)|=\frac n2|P_n(t)\mp P_{n-1}(t)|/(1\mp t)\le C\sqrt n$ by the Christoffel--Darboux formula and the sharp form of Bernstein's inequality quoted in the proof of Theorem~\ref{thm:riesz}(a); so the contribution is at most $Cn^{-1/2}$. Altogether $\bigl|\sum_{k\notin B}c_k\mathsf C(\theta_t,\theta_k)\bigr|\le\epsilon_n$ with $\epsilon_n\to0$, uniformly in $\theta_t\in[2\varepsilon,\pi-2\varepsilon]$.

\emph{Step 3: a lower bound for the bulk nodes.} By Theorem~\ref{thm:riesz}(a),(c), $\sum_{k\in B}c_k^2\le\nu_+(\mathcal T_B)+\mathcal T_B\le\nu_+(\tau)+\tau$. With~\eqref{eq:lebesgueid} and Step~2,
\begin{equation}\label{eq:samplingbulk}
\sum_{k\in B}\mathsf C(\theta_t,\theta_k)^2\ \ge\ \frac{(1-\epsilon_n)^2}{\nu_+(\tau)+\tau}\qquad\text{for all }\theta_t\in[2\varepsilon,\pi-2\varepsilon] .
\end{equation}

\emph{Step 4: gaps.} By Theorem~\ref{thm:phase}(b), two nodes in $B$ satisfy $n|\theta_i-\theta_j|\ge\min\{1,(6(\nu_-(\tau)-\kappa_\varepsilon/n))_+^{1/2}\}$, and the right side tends to $\sigma_0$. Let $\sigma<\sigma_0$ be so close to $\sigma_0$ that $\frac2{G^2}+\frac2{\sigma G}<\frac1{\nu_+(\tau)+\tau}$; for large $n$ the nodes in $B$ are at least $\frac\sigma n$ apart. Let $\theta_t\in[2\varepsilon,\pi-2\varepsilon]$, and let $D$ be the distance from $\theta_t$ to the nearest node in $B$. On each side of $\theta_t$ the $j$-th nearest node of $B$, $j=0,1,2,\dots$, is at distance at least $D+j\frac\sigma n$ from $\theta_t$, and by~\eqref{eq:prufer-kernel}, $|\mathsf C(\theta_t,\theta_k)|\le\frac1{n|\theta_t-\theta_k|}+\frac Cn$ for $k\in B$. Hence
\[
\begin{aligned}
\Bigl(\sum_{k\in B}\mathsf C(\theta_t,\theta_k)^2\Bigr)^{1/2}&{}\le\Bigl(2\sum_{j\ge0}\frac1{(nD+j\sigma)^2}\Bigr)^{1/2}+\frac C{\sqrt n}\\
&{}\le\Bigl(\frac2{(nD)^2}+\frac2{\sigma\,nD}\Bigr)^{1/2}+\frac C{\sqrt n}.
\end{aligned}
\]
If $nD\ge G$, the first term on the right is at most $(\frac2{G^2}+\frac2{\sigma G})^{1/2}$, which is less than $(\nu_+(\tau)+\tau)^{-1/2}$; for large $n$ this contradicts~\eqref{eq:samplingbulk}. So $nD<G$, which is (a). For $G=3(\nu_+(\tau)+\tau)/\sigma_0$ the condition on $G$ holds, because $\frac2{\sigma_0G}=\frac23(\nu_+(\tau)+\tau)^{-1}$ and $\frac2{G^2}\le\frac29(\nu_+(\tau)+\tau)^{-2}\le\frac29(\nu_+(\tau)+\tau)^{-1}$.

\emph{Step 5: windows.} Now let $m$ be as in (b). By the separation of the nodes in $B$ quoted in Step~4, and since $|\chi(\theta_i)-\chi(\theta_j)|\ge(N-\frac1{2\sin\varepsilon})|\theta_i-\theta_j|$ by~\eqref{eq:prufer-ode} and $2m<\min\{1,(6\nu_-(\tau))^{1/2}\}$, for large $n$ no window contains two nodes of $B$. Suppose that $W_j\subset[2\varepsilon,\pi-2\varepsilon]$ contains no node, and let $\theta_t$ be its centre, $\chi(\theta_t)=j\pi$. Every $k\in B$ lies in a window $W_{j(k)}$ with $j(k)\ne j$, and distinct nodes lie in distinct windows. Then $|\sin(\chi(\theta_t)-\chi(\theta_k))|\le\sin m$ and $(n+\frac1{2\sin\varepsilon})|\theta_t-\theta_k|\ge|\chi(\theta_t)-\chi(\theta_k)|\ge|j-j(k)|\pi-m$, so the first term of~\eqref{eq:prufer-kernel} is at most $(1+\frac Cn)\sin m/(|j-j(k)|\pi-m)$ in absolute value, and the second is at most $\frac C n$. Hence
\[
\begin{aligned}
\Bigl(\sum_{k\in B}\mathsf C(\theta_t,\theta_k)^2\Bigr)^{1/2}&{}\le\Bigl(1+\frac Cn\Bigr)\Bigl(2\sin^2m\sum_{i\ge1}\frac1{(i\pi-m)^2}\Bigr)^{1/2}+\frac C{\sqrt n}\\
&{}=h(m)^{1/2}+O(n^{-1/2}).
\end{aligned}
\]
For large $n$ this contradicts~\eqref{eq:samplingbulk}, because $h(m)(\nu_+(\tau)+\tau)<1$. So every window contained in $[2\varepsilon,\pi-2\varepsilon]$ contains exactly one node. All nodes between the nodes of two consecutive such windows belong to $B$, hence to one of these two windows; so the nodes of consecutive windows are consecutive nodes, and $\phi_k-j(k)\pi+(k-1)\pi=\chi(\theta_k)-j(k)\pi\in[-m,m]$ with $j(k)-k+1=:m_0$ independent of $k$.
\end{proof}
\section{Comparison with a matched reference system}\label{sec:compare}
\subsection{The comparison identity}\label{subsec:pd}
For a system $\mathbf z$ of $n$ distinct nodes in $[-1,1]$ with fundamental polynomials $\ell^{\mathbf z}_j$ let $h_{\mathbf z}$ be the function $h$ of~\eqref{eq:Y0h} for $\mathbf x^0=\mathbf z$, and put
\begin{equation}\label{eq:defectdef}
\begin{gathered}
h_{\mathbf z}(t)=\Bigl\|\sum_{j=1}^n\ell^{\mathbf z}_j(t)\,\ell^{\mathbf z}_j\Bigr\|^2_{L^2(-1,1)},\\
d_{\mathbf z}(t):=h_{\mathbf z}(t)-\lambda_n(t)\qquad(-1\le t\le1).
\end{gathered}
\end{equation}
We call $d_{\mathbf z}$ the \emph{defect function} of $\mathbf z$. As before, $R(\mathbf y)=I(\mathbf y)-\sum_k\lambda_n(y_k)\ge0$ is the remainder of a node system $\mathbf y$, and $D(\mathbf y;\mathbf z)\ge0$ is the quantity in~\eqref{eq:Dident}.
\begin{proposition}[Comparison identity]\label{prop:pd}
Let $\mathbf y$ and $\mathbf z$ be systems of $n$ distinct nodes in $[-1,1]$. Then $d_{\mathbf z}(z_j)=\|\ell^{\mathbf z}_j\|^2-\lambda_n(z_j)\ge0$ for all $j$, $\sum_jd_{\mathbf z}(z_j)=R(\mathbf z)$, and
\begin{equation}\label{eq:pd}
2\bigl(I(\mathbf y)-I(\mathbf z)\bigr)=D(\mathbf y;\mathbf z)+R(\mathbf y)-\sum_{k=1}^nd_{\mathbf z}(y_k).
\end{equation}
Consequently:
\begin{enumerate}
\item[(a)] $I(\mathbf y)-I(\mathbf z)\ \ge\ \frac12\bigl(R(\mathbf y)-R(\mathbf z)\bigr)-\frac12\Bigl(\sum_kd_{\mathbf z}(y_k)-\sum_jd_{\mathbf z}(z_j)\Bigr)$;
\item[(b)] $R(\mathbf y)-R(\mathbf z)=D(\mathbf y;\mathbf z)+2\Bigl(\sum_j\lambda_n(z_j)-\sum_k\lambda_n(y_k)\Bigr)-\Bigl(\sum_kd_{\mathbf z}(y_k)-\sum_jd_{\mathbf z}(z_j)\Bigr)$;
\item[(c)] if $\mathbf y$ arises from $\mathbf z$ by replacing the nodes $z_j$, $j\in A$, by points $t_j$, then
\begin{gather*}
I(\mathbf y)-I(\mathbf z)\ \ge\ \sum_{j\in A}\bigl(\|\ell^{\mathbf z}_j\|^2-h_{\mathbf z}(t_j)\bigr),\\
R(\mathbf y)-R(\mathbf z)\ \ge\ \sum_{j\in A}\Bigl(2\bigl(\lambda_n(z_j)-\lambda_n(t_j)\bigr)-d_{\mathbf z}(t_j)+d_{\mathbf z}(z_j)\Bigr).
\end{gather*}
\end{enumerate}
\end{proposition}
\begin{proof}
By Proposition~\ref{prop:selfcert}, $h_{\mathbf z}(z_j)=\|\ell^{\mathbf z}_j\|^2$, which is at least $\lambda_n(z_j)$ by Lemma~\ref{lem:remainders}(a), and $\sum_jh_{\mathbf z}(z_j)=I(\mathbf z)$. By~\eqref{eq:Dident}, $I(\mathbf y)=2I(\mathbf z)-\sum_kh_{\mathbf z}(y_k)+D(\mathbf y;\mathbf z)$; adding $I(\mathbf y)=\sum_k\lambda_n(y_k)+R(\mathbf y)$ gives~\eqref{eq:pd}. Part (a) is~\eqref{eq:pd} with $D\ge0$ and $\sum_jd_{\mathbf z}(z_j)=R(\mathbf z)$, and (b) is~\eqref{eq:pd} with $I=\sum\lambda_n+R$ inserted for both systems. In (c) the common nodes cancel: by~\eqref{eq:selfcert}, $I(\mathbf y)-I(\mathbf z)\ge I(\mathbf z)-\sum_kh_{\mathbf z}(y_k)=\sum_jh_{\mathbf z}(z_j)-\sum_kh_{\mathbf z}(y_k)$, and the second inequality is (b) with $D\ge0$.
\end{proof}
\begin{lemma}[The defect function in normalized form]\label{lem:defect}
Let $\mathbf z$ be a node system with $\lambda_j:=\lambda_n(z_j)$ and normalized kernel matrix $\mathsf C=(K_n(z_i,z_j)(\lambda_i\lambda_j)^{1/2})_{i,j}$. For $t\in[-1,1]$ let
\begin{gather*}
\kappa_j:=K_n(t,z_j)\bigl(\lambda_n(t)\lambda_j\bigr)^{1/2},\qquad a:=\mathsf C^{-1}\kappa,\\
\Lambda_t:=\operatorname{diag}\bigl(\lambda_j/\lambda_n(t)\bigr),\qquad\mathcal L_{\mathbf z}(t):=\sum_{j=1}^n\ell^{\mathbf z}_j(t)^2 .
\end{gather*}
Then $\ell^{\mathbf z}_j(t)=(\lambda_j/\lambda_n(t))^{1/2}a_j$, $a^{\mathsf T}\kappa=\kappa^{\mathsf T}\mathsf C^{-1}\kappa=1$, $\mathcal L_{\mathbf z}(t)=a^{\mathsf T}\Lambda_ta$, and
\begin{equation}\label{eq:defectform}
d_{\mathbf z}(t)=\lambda_n(t)\Bigl[\mathcal L_{\mathbf z}(t)^2-1+w^{\mathsf T}\mathsf C^{-1}w\Bigr],\qquad w:=\Lambda_ta-\mathcal L_{\mathbf z}(t)\,\kappa .
\end{equation}
In particular $d_{\mathbf z}\ge\lambda_n\,(\mathcal L_{\mathbf z}^2-1)\ge-\lambda_n$.
\end{lemma}
\begin{proof}
By the identity $K_n(\cdot,t)=\sum_j\ell^{\mathbf z}_j(t)K_n(\cdot,z_j)$ of Step~1 of the proof of Proposition~\ref{prop:noholes}, evaluated at the nodes, $\sum_jK_n(z_i,z_j)\ell^{\mathbf z}_j(t)=K_n(z_i,t)$; multiplying by $(\lambda_i\lambda_n(t))^{1/2}$ gives $\mathsf C\,b=\kappa$ for $b_j:=(\lambda_n(t)/\lambda_j)^{1/2}\ell^{\mathbf z}_j(t)$, so $b=a$. Evaluated at $t$, the same identity gives $K_n(t,t)=\sum_j\ell^{\mathbf z}_j(t)K_n(t,z_j)$, that is, $a^{\mathsf T}\kappa=1$; and $\mathcal L_{\mathbf z}=\sum_j(\lambda_j/\lambda_n(t))a_j^2$. By Lemma~\ref{lem:remainders}(a), $\|\sum_jc_j\ell^{\mathbf z}_j\|^2=u^{\mathsf T}\mathsf C^{-1}u$ with $u_j=\lambda_j^{1/2}c_j$; for $c_j=\ell^{\mathbf z}_j(t)$ this is $h_{\mathbf z}(t)=\lambda_n(t)\,(\Lambda_ta)^{\mathsf T}\mathsf C^{-1}(\Lambda_ta)$. Since $(\Lambda_ta)^{\mathsf T}\mathsf C^{-1}\kappa=(\Lambda_ta)^{\mathsf T}a=\mathcal L_{\mathbf z}$ and $\kappa^{\mathsf T}\mathsf C^{-1}\kappa=1$, we get $w^{\mathsf T}\mathsf C^{-1}w=h_{\mathbf z}/\lambda_n-\mathcal L_{\mathbf z}^2$, which is~\eqref{eq:defectform}.
\end{proof}
\subsection{The defect function of a smooth-phase system in the bulk}\label{subsec:bulkdefect}
\begin{proposition}[The defect function in the bulk]\label{prop:bulkdefect}
Let $\Phi\in C^3[0,\pi]$ be as in Definition~\ref{def:smoothphase}, and suppose that there are $\mu>0$ and $n_0$ with $\lambda_{\min}(\mathsf C(\mathbf x_n(\Phi)))\ge\mu$ for all $n\ge n_0$; by Corollary~\ref{cor:psd}(a) this holds if $c_\Phi$ is a positive semidefinite kernel, in particular for $\Phi^*$ and for the other linear phases $\Phi_\varphi$, $0\le\varphi\le\frac\pi2$. Then for every $\varepsilon\in(0,\frac\pi2)$ there are $A$ and $n_1$ such that
\begin{gather*}
\bigl|d_{\mathbf x_n(\Phi)}(\cos\theta)\bigr|\le\frac A{n^2}\qquad\text{and}\qquad\Bigl|\frac{\dd}{\dd\theta}\,d_{\mathbf x_n(\Phi)}(\cos\theta)\Bigr|\le\frac An\\
(\varepsilon\le\theta\le\pi-\varepsilon,\ n\ge n_1).
\end{gather*}
\end{proposition}
\begin{proof}
Let $\mathbf z=\mathbf x_n(\Phi)$, with angles $\theta_1<\dots<\theta_n$, $\lambda_k=\lambda_n(z_k)$ and normalized kernel matrix $\mathsf C$, and let $\psi:=\chi-\Phi$, so that $\psi(\theta_k)=(k-1)\pi$. Put $J:=[\varepsilon,\pi-\varepsilon]$, $J'':=[\frac{3\varepsilon}4,\pi-\frac{3\varepsilon}4]$, $J':=[\frac\varepsilon2,\pi-\frac\varepsilon2]$, and let $B'$, $B''$ be the sets of indices $k$ with $\theta_k\in J'$, resp.\ $\theta_k\in J''$. Constants $C$ depend only on $\Phi$, $\mu$ and $\varepsilon$, and $n$ is large. By~\eqref{eq:prufer-ode} and its derivative, $\chi''=(\sin2\chi-\cot\theta\cos2\chi)\chi'+\frac{\sin2\chi}{2\sin^2\theta}$, we have
\begin{equation}\label{eq:psibounds}
\frac n2\le\psi'\le2n\qquad\text{and}\qquad|\psi''|\le Cn\qquad\text{on }J'.
\end{equation}
Fix $\theta\in J$, not one of the $\theta_k$ (this suffices, since $d_{\mathbf z}$ is continuous), let $t=\cos\theta$, let $m$ be an index for which $|\psi(\theta)-(m-1)\pi|$ is minimal, and put $\delta:=\psi(\theta)-(m-1)\pi\in[-\frac\pi2,\frac\pi2]$, $\delta\ne0$, and $\Delta_k:=\theta-\theta_k$.

\emph{Step 1: the lattice.} For $k\in B'$, $\psi(\theta)-\psi(\theta_k)=\delta+(m-k)\pi$, and by~\eqref{eq:psibounds} $\frac n2|\Delta_k|\le|\delta+(m-k)\pi|\le2n|\Delta_k|$; here $|\delta+(m-k)\pi|\ge\frac\pi2|m-k|$ for $k\ne m$, and $|\delta|\ge|\sin\delta|$. Hence
\begin{equation}\label{eq:L12}
\sum_{k\in B'}\frac1{(n\Delta_k)^2}\le\frac C{\sin^2\delta},\qquad\sum_{k\in B'}\frac1{n|\Delta_k|}\le C\Bigl(\frac1{|\sin\delta|}+\log n\Bigr).
\end{equation}
The sum of the numbers $1/\Delta_k$ themselves is much smaller, by cancellation: \emph{if $q_k$, $k\in B'$, are real numbers with $|q_k|\le Q_0$ and $|q_k-q_l|\le Q_1(|\theta_k-\theta_l|+\frac1n)$ for all $k,l\in B'$, then}
\begin{equation}\label{eq:L4}
\Bigl|\frac1n\sum_{k\in B'}\frac{q_k}{\Delta_k}\Bigr|\le\frac{C\,(Q_0+Q_1)}{|\sin\delta|},
\end{equation}
\emph{and the same holds with $B''$ in place of $B'$.} To prove this let $g:=\psi^{-1}$ on $\psi(J')$; by~\eqref{eq:psibounds}, $|g'|\le\frac2n$ and $|g''|=|\psi''|/\psi'^3\le\frac C{n^2}$. For $j\ge1$ with $m\pm j\in B'$, $\Delta_{m\pm j}=g(\psi(\theta))-g(\psi(\theta)-\delta\pm j\pi)$, so Taylor's formula gives $|\Delta_{m+j}+\Delta_{m-j}|\le C(\frac{|\delta|}n+\frac{j^2}{n^2})$, while $|\Delta_{m+j}\Delta_{m-j}|\ge\frac{j^2}{2n^2}$, because $n|\Delta_{m\pm j}|\ge\frac12(j\pi-\frac\pi2)\ge\frac{\pi j}4$. Hence $|\frac1{\Delta_{m+j}}+\frac1{\Delta_{m-j}}|\le C(\frac{n|\delta|}{j^2}+1)$, and the sum of these terms over $j$ is at most $Cn$. If only one of the indices $m\pm j$ belongs to $B'$, then $j\pi\ge\frac{n\varepsilon}4-2\pi$, because $\theta$ has distance at least $\frac\varepsilon2$ from the complement of $J'$ and $\psi'\ge\frac n2$ on $J'$; so the index that belongs to $B'$ has $|\Delta_{m\pm j}|\ge\frac1{2n}(j\pi-\frac\pi2)\ge\frac\varepsilon{16}$ for large $n$, and these terms contribute at most $Cn$. Finally $|\Delta_m|^{-1}\le2n/|\delta|$. So $|\sum_{k\in B'}\Delta_k^{-1}|\le Cn/|\sin\delta|$. Now $\sum_kq_k/\Delta_k=q_m\sum_k\Delta_k^{-1}+\sum_{k\ne m}(q_k-q_m)/\Delta_k$, and the last sum is at most $Q_1\sum_{k\ne m}(1+\frac1{n|\Delta_k|})\le CQ_1n$, because $n|\Delta_k|\ge\frac\pi4|m-k|$ for $k\ne m$. This proves~\eqref{eq:L4}; for $B''$ the proof is the same, since $\theta$ has distance at least $\frac\varepsilon4$ from the complement of $J''$.

\emph{Step 2: the vector $\kappa$.} Let $\kappa$ be as in Lemma~\ref{lem:defect}. By~\eqref{eq:prufer-kernel}, with $\chi(\theta_k)=\Phi(\theta_k)+(k-1)\pi$ and $\chi(\theta)=\Phi(\theta)+\delta+(m-1)\pi$, and with $\sin(x+\delta)=\sin\delta\cos x+\cos\delta\sin x$ for $x=\Phi(\theta)-\Phi(\theta_k)$,
\begin{equation}\label{eq:kappaform}
\sigma_k:=(-1)^{m-k}\kappa_k=\frac1n\Bigl[\sin\delta\,\frac{\alpha(\theta_k)}{\Delta_k}+g_\delta(\theta_k)\Bigr]\qquad(1\le k\le n),
\end{equation}
where, for $\tau\in[0,\pi]$,
\begin{align*}
\alpha(\tau)&:=\cos\bigl(\Phi(\theta)-\Phi(\tau)\bigr)\,\frac{(\theta-\tau)/2}{\tan\frac{\theta-\tau}2},\\
g_\delta(\tau)&:=\cos\delta\,\frac{\sin(\Phi(\theta)-\Phi(\tau))}{2\tan\frac{\theta-\tau}2}+\cos\bigl(\Phi(\theta)+\delta\bigr)\cos\Phi(\tau)\\
&\qquad+\frac12\cot\frac{\theta+\tau}2\,\sin\bigl(\Phi(\theta)+\delta+\Phi(\tau)\bigr).
\end{align*}
Since $\varepsilon\le\theta\le\pi-\varepsilon$, we have $|\theta-\tau|\le\pi-\varepsilon$ and $\frac\varepsilon2\le\frac{\theta+\tau}2\le\pi-\frac\varepsilon2$; so $\alpha\in C^1[0,\pi]$ and $g_\delta$ is bounded, with bounds independent of $\theta$, $\delta$ and $n$. Hence $|\sigma_k|\le\frac Cn(1+\frac{|\sin\delta|}{|\Delta_k|})$ for $k\in B'$ and $|\sigma_k|\le\frac Cn$ for $k\notin B'$, where $|\Delta_k|\ge\frac\varepsilon2$, and by~\eqref{eq:L12}
\begin{equation}\label{eq:kappabounds}
|\kappa|^2=\sum_k\sigma_k^2\le C,\qquad\sum_k\Bigl(|\Delta_k|+\frac1n\Bigr)^2\sigma_k^2\le\frac Cn .
\end{equation}

\emph{Step 3: the vector $r:=(\mathsf C-\mathrm{Id})\kappa$.} By Lemma~\ref{lem:altstructure}, $\mathsf C_{ik}=(-1)^{i-k}c_{ik}/n$ for $i\ne k$, with $c_{ik}:=c_\Phi(\theta_i,\theta_k)$, so the signs cancel:
\[
\rho_i:=(-1)^{m-i}r_i=\frac1n\sum_{k\ne i}c_{ik}\,\sigma_k .
\]
By the bound (ii) of Theorem~\ref{thm:psd}, which holds for the systems $\mathbf x_n(\Phi)$ (see the remarks after that theorem), the numbers $L_i:=1+\frac1n\sum_{k\ne i}|c_{ik}|$ satisfy $L_i\le C(1+\log\frac{2n}i+\log\frac{2n}{n+1-i})$, so that
\begin{equation}\label{eq:Lsums}
\sum_{i=1}^nL_i\le Cn,\qquad\sum_{i=1}^nL_i^2\le Cn,\qquad L_i\le C\ \text{ for }i\in B''.
\end{equation}
The kernel $c_\Phi$ of~\eqref{eq:cPhi} is of class $C^2$ on $(0,\pi)^2$, because $\Phi\in C^3$: $\sin(\Phi(s)-\Phi(\tau))=(s-\tau)\,\Phi[s,\tau]\,E(\Phi(s)-\Phi(\tau))$ with the divided difference $\Phi[s,\tau]\in C^2$ and the entire function $E(x)=\frac{\sin x}x$. Hence the functions $F_i(\tau):=c_\Phi(\theta_i,\tau)\,\alpha(\tau)$ satisfy
\begin{equation}\label{eq:Fi}
\begin{gathered}
\|F_i\|_{C^1(J')}\le C\ \ (1\le i\le n),\\
\|F_i-F_j\|_{C^1(J')}\le C|\theta_i-\theta_j|\ \ (i,j\in B''),
\end{gathered}
\end{equation}
where for $\theta_i\notin J'$ we use that $c_\Phi(\theta_i,\cdot)$ is $C^1$ on $J'$ with bounds independent of $\theta_i\in[0,\pi]$: the first term of~\eqref{eq:cPhi} is $C^1$ on $[0,\pi]^2$, and in the third $\frac\varepsilon4\le\frac{\theta_i+\tau}2\le\pi-\frac\varepsilon4$. Likewise $|c_\Phi(s,\tau)-c_\Phi(s',\tau)|\le C|s-s'|$ for $s,s'\in J''$ and all $\tau\in[0,\pi]$. By~\eqref{eq:kappaform}, $n\rho_i=a_i+b_i+e_i$ with
\begin{gather*}
a_i:=\frac{\sin\delta}n\sum_{k\in B'}\frac{F_i(\theta_k)}{\Delta_k},\qquad b_i:=-\frac{\sin\delta\,F_i(\theta_i)}{n\Delta_i}\,\mathbf 1_{B'}(i),\\
e_i:=\frac1n\sum_{k\ne i}c_{ik}\,g_\delta(\theta_k)+\frac{\sin\delta}n\sum_{k\notin B',\,k\ne i}\frac{c_{ik}\,\alpha(\theta_k)}{\Delta_k}.
\end{gather*}
By~\eqref{eq:L4}, applied to $q_k=F_i(\theta_k)$ and to $q_k=(F_i-F_j)(\theta_k)$, and by~\eqref{eq:Fi},
\begin{equation}\label{eq:abe}
\begin{gathered}
|a_i|\le C\ \ (1\le i\le n),\qquad|a_i-a_j|\le C|\theta_i-\theta_j|\ \ (i,j\in B''),\\
|b_i|\le\frac{C|\sin\delta|}{n|\Delta_i|},\qquad|e_i|\le CL_i ,
\end{gathered}
\end{equation}
and $|e_i-e_j|\le C(|\theta_i-\theta_j|+\frac1n)$ for $i,j\in B''$, by the Lipschitz bound for $c_\Phi$ in its first argument (the terms with $k\in\{i,j\}$ contribute at most $\frac Cn$). From~\eqref{eq:abe}, \eqref{eq:L12} and~\eqref{eq:Lsums},
\begin{equation}\label{eq:E1}
|r|^2=\sum_i\rho_i^2\le\frac3{n^2}\sum_i\bigl(a_i^2+b_i^2+e_i^2\bigr)\le\frac Cn .
\end{equation}

\emph{Step 4: the number $\kappa^{\mathsf T}r$.} We have $\kappa^{\mathsf T}r=\sum_i\sigma_i\rho_i=\frac1{n^2}\sum_i\bigl[\sin\delta\,\frac{\alpha(\theta_i)}{\Delta_i}+g_\delta(\theta_i)\bigr](a_i+b_i+e_i)$, and we claim that
\begin{equation}\label{eq:E2}
|\kappa^{\mathsf T}(\mathsf C-\mathrm{Id})\kappa|\le\frac Cn .
\end{equation}
The terms with $g_\delta$ contribute at most $\frac C{n^2}\sum_i(1+L_i+\frac{|\sin\delta|}{n|\Delta_i|}\mathbf 1_{B'}(i))\le\frac Cn$, by~\eqref{eq:L12} and~\eqref{eq:Lsums}. In the terms with $\frac{\alpha(\theta_i)}{\Delta_i}$, the indices $i\notin B''$ have $|\Delta_i|\ge\frac\varepsilon4$ and contribute at most $\frac C{n^2}\sum_i(1+L_i)\le\frac Cn$. For $i\in B''$, the numbers $q_i:=\alpha(\theta_i)(a_i+e_i)$ are bounded and satisfy $|q_i-q_j|\le C(|\theta_i-\theta_j|+\frac1n)$, by~\eqref{eq:abe} and~\eqref{eq:Lsums}; so~\eqref{eq:L4} for $B''$ gives $|\frac{\sin\delta}{n^2}\sum_{i\in B''}\frac{q_i}{\Delta_i}|\le\frac Cn$. Finally $\frac{\sin\delta}{n^2}\sum_{i\in B''}\frac{\alpha(\theta_i)b_i}{\Delta_i}=-\frac{\sin^2\delta}n\sum_{i\in B''}\frac{\alpha(\theta_i)F_i(\theta_i)}{(n\Delta_i)^2}$, which is at most $\frac Cn$ in absolute value by~\eqref{eq:L12}.

\emph{Step 5: the weights.} Let $\tilde\lambda_k:=\lambda_k/\lambda_n(t)$. By Theorem~\ref{thm:prufer-lambda}(b),(c) and~\eqref{eq:prufer-ode}, $n\lambda_n(\cos\tau)=\pi\sin\tau\,(1+O(\frac1n))$ uniformly on $J'$, and $n\lambda_n\le C$ on $[-1,1]$; so $\tilde\lambda_k\le C$ for all $k$, and for $k\in B'$
\[
\tilde\lambda_k-1=-\Delta_k\,\omega_k+O\bigl(\tfrac1n\bigr),\qquad\omega_k:=\frac{\sin\theta-\sin\theta_k}{(\theta-\theta_k)\sin\theta},
\]
where the numbers $\omega_k$ are bounded and $|\omega_k-\omega_l|\le C|\theta_k-\theta_l|$. Hence, by~\eqref{eq:kappabounds},
\begin{equation}\label{eq:E3a}
\begin{aligned}
|(\Lambda_t-\mathrm{Id})\kappa|^2&{}=\sum_k(\tilde\lambda_k-1)^2\sigma_k^2\\
&{}\le C\sum_k\Bigl(|\Delta_k|+\frac1n\Bigr)^2\sigma_k^2+C\sum_{k\notin B'}\sigma_k^2\le\frac Cn .
\end{aligned}
\end{equation}
Moreover $\sum_k(\tilde\lambda_k-1)\sigma_k^2=-\sum_{k\in B'}\Delta_k\omega_k\sigma_k^2+O(\frac1n)$, and by~\eqref{eq:kappaform}, $\Delta_k\sigma_k^2=\frac1{n^2}\bigl[\sin^2\delta\,\frac{\alpha(\theta_k)^2}{\Delta_k}+2\sin\delta\,\alpha(\theta_k)g_\delta(\theta_k)+g_\delta(\theta_k)^2\Delta_k\bigr]$; the last two terms contribute $O(\frac1n)$, and~\eqref{eq:L4} with $q_k=\omega_k\alpha(\theta_k)^2$ bounds the contribution of the first by $\frac{C|\sin\delta|}n$. So
\begin{equation}\label{eq:E3}
\bigl|\kappa^{\mathsf T}(\Lambda_t-\mathrm{Id})\kappa\bigr|\le\frac Cn .
\end{equation}

\emph{Step 6: conclusion.} Let $a=\mathsf C^{-1}\kappa$ and $\varrho:=a-\kappa=-\mathsf C^{-1}r$; by~\eqref{eq:E1}, $|\varrho|^2\le\mu^{-2}|r|^2\le\frac Cn$. Since $a^{\mathsf T}\kappa=1$ (Lemma~\ref{lem:defect}), $a^{\mathsf T}a-1=a^{\mathsf T}\varrho=\kappa^{\mathsf T}\varrho+|\varrho|^2$ and $\kappa^{\mathsf T}\varrho=-a^{\mathsf T}r=-\kappa^{\mathsf T}r-\varrho^{\mathsf T}r$; so $|a^{\mathsf T}a-1|\le\frac Cn$ by~\eqref{eq:E2} and~\eqref{eq:E1}. Next,
\[
\mathcal L_{\mathbf z}(t)-1=(a^{\mathsf T}a-1)+\kappa^{\mathsf T}(\Lambda_t-\mathrm{Id})\kappa+2\varrho^{\mathsf T}(\Lambda_t-\mathrm{Id})\kappa+\varrho^{\mathsf T}(\Lambda_t-\mathrm{Id})\varrho ,
\]
so $|\mathcal L_{\mathbf z}(t)-1|\le\frac Cn$ by~\eqref{eq:E3}, \eqref{eq:E3a} and $\|\Lambda_t\|\le C$. Finally $w=\Lambda_ta-\mathcal L_{\mathbf z}\kappa=(\Lambda_t-\mathrm{Id})\kappa+\Lambda_t\varrho+(1-\mathcal L_{\mathbf z})\kappa$, so $|w|^2\le\frac Cn$ by~\eqref{eq:E3a} and~\eqref{eq:kappabounds}, and~\eqref{eq:defectform} gives
\[
|d_{\mathbf z}(t)|\le\lambda_n(t)\Bigl[|\mathcal L_{\mathbf z}-1|\,(\mathcal L_{\mathbf z}+1)+\frac{|w|^2}\mu\Bigr]\le\frac C{n^2}.
\]

\emph{Step 7: the derivative.} Apply the bound just proved on $J_0:=[\frac\varepsilon2,\pi-\frac\varepsilon2]$, and let $\mathsf a:=\cos\frac\varepsilon2$. The function $q(x):=h_{\mathbf z}(x)K_n(x,x)-1=d_{\mathbf z}(x)/\lambda_n(x)$ is a polynomial of degree at most $4n-4$, and $|q|\le\frac Cn$ on $[-\mathsf a,\mathsf a]$, because $n\lambda_n\ge c>0$ there. By Bernstein's inequality on $[-\mathsf a,\mathsf a]$, $|q'(x)|\le(4n-4)\,\|q\|_{[-\mathsf a,\mathsf a]}\,(\mathsf a^2-x^2)^{-1/2}\le C$ for $x=\cos\theta$, $\theta\in J$. By~\eqref{eq:prufer-lambda} and~\eqref{eq:prufer-ode}, $\frac{\dd}{\dd\theta}\log\lambda_n(\cos\theta)=\cot\theta+\frac{\chi''}{\chi'}-\frac{\sin2\chi}{2\sin^2\theta\,\chi'}=2\sin\chi\,\frac{\sin(\theta+\chi)}{\sin\theta}$, so $|\frac{\dd}{\dd\theta}\lambda_n(\cos\theta)|\le\frac Cn$ on $J$. Since $d_{\mathbf z}=q\,\lambda_n$, this gives $|\frac{\dd}{\dd\theta}d_{\mathbf z}(\cos\theta)|\le\frac Cn$ on $J$.
\end{proof}
\subsection{Reference systems with Fej\'er's nodes near the endpoints}\label{subsec:hybrid}
\emph{Notation.} Throughout this subsection $\Phi\in C^3[0,\pi]$ is a phase with
\[
0\le\Phi(0)<\frac\pi4\qquad\text{and}\qquad-\frac\pi4<\Phi(\pi)\le0 ;
\]
in particular it is a phase as in Definition~\ref{def:smoothphase}. Let $L:=\|\Phi'\|_\infty$ and $\|\Phi\|_{C^3}:=\max_{j\le3}\|\Phi^{(j)}\|_\infty$. We fix numbers $c_0=c_0(\Phi)\in(0,\frac\pi4]$ and $b_0=b_0(\Phi)\in[0,\frac\pi4)$ such that $|\Phi|\le b_0$ on $[0,2c_0]\cup[\pi-2c_0,\pi]$, $\Phi\ge0$ on $[0,2c_0]$ if $\Phi(0)>0$, and $\Phi\le0$ on $[\pi-2c_0,\pi]$ if $\Phi(\pi)<0$; such numbers exist because $\Phi$ is continuous. Put
\[
e_\Phi:=\frac{b_0}\pi+\frac14\in\bigl[\tfrac14,\tfrac12\bigr),\qquad\varepsilon_\Phi:=\min\Bigl(\frac\pi{32},\frac{c_0}6\Bigr),
\]
so that $\frac{2b_0}\pi<e_\Phi<\frac12$, because $b_0<\frac\pi4$. By $C$, $C_\Phi$, $M_\Phi$, $\mu_\Phi,\dots$ we denote positive constants that depend only on $\Phi$. The reflected phase $\widetilde\Phi(\theta):=-\Phi(\pi-\theta)$ is of the same kind, with the same $L$, $\|\Phi\|_{C^3}$, $c_0$ and $b_0$, and $\mathbf x_n(\widetilde\Phi)=-\mathbf x_n(\Phi)$, because $\chi(\pi-\theta)=(n-1)\pi-\chi(\theta)$; so every statement proved below near the endpoint $\theta=0$ holds near $\theta=\pi$ as well, and the constants are chosen so that they serve for both phases.

Let $S\in C^3(\mathbb R)$ be the function with $S=0$ on $(-\infty,0]$, $S=1$ on $[1,\infty)$ and $S(u)=35u^4-84u^5+70u^6-20u^7$ on $[0,1]$, so that $0\le S'(u)=140\,u^3(1-u)^3\le\frac{35}{16}$ there. For $0<\varepsilon\le\varepsilon_\Phi$ put
\begin{equation}\label{eq:hybrid}
\Phi_\varepsilon(\theta):=\Phi(\theta)\,S\Bigl(\frac\theta\varepsilon-1\Bigr)\,S\Bigl(\frac{\pi-\theta}\varepsilon-1\Bigr)\qquad(0\le\theta\le\pi).
\end{equation}
The phase formed in this way from $\widetilde\Phi$ is the reflection of $\Phi_\varepsilon$.

\begin{lemma}[The phases $\Phi_\varepsilon$]\label{lem:hybrid}
Let $0<\varepsilon\le\varepsilon_\Phi$.
\begin{enumerate}
\item[(a)] $\Phi_\varepsilon\in C^3[0,\pi]$, $\Phi_\varepsilon=0$ on $[0,\varepsilon]\cup[\pi-\varepsilon,\pi]$, $\Phi_\varepsilon=\Phi$ on $[2\varepsilon,\pi-2\varepsilon]$, and $|\Phi_\varepsilon|\le|\Phi|$ on $[0,\pi]$. There is a constant $M_\Phi$ such that $|\Phi_\varepsilon'(\tau)|\le M_\Phi/\tau$ for $0<\tau\le\frac\pi2$ and
\begin{equation}\label{eq:mikhlin}
\begin{gathered}
\bigl|\Phi_\varepsilon^{(j)}(\tau)\bigr|\le M_\Phi\,\vartheta^{-j}\\
(j=1,2,3;\ 0<\vartheta\le2\varepsilon;\ 0\le\tau\le8\vartheta).
\end{gathered}
\end{equation}
\item[(b)] $c_{\Phi_\varepsilon}(\theta,\theta')\ge-14L$ for all $\theta,\theta'\in[0,2c_0]$.
\item[(c)] $\Phi_\varepsilon$ is regular, and $1+\mathcal K_{\Phi_\varepsilon}\succeq\mu_\Phi$ with a constant $\mu_\Phi\in(0,\frac25]$ that depends only on $\Phi$, not on $\varepsilon$; if $b:=\|\Phi\|_\infty<\frac\pi4$, one can take $\mu_\Phi=\frac{2\cos^42b}{4+\cos^42b}$. There is $n_0(\varepsilon)$ such that $\lambda_{\min}(\mathsf C(\mathbf x_n(\Phi_\varepsilon)))\ge\frac12\mu_\Phi$ for all $n\ge n_0(\varepsilon)$. Moreover $n(2-I(\mathbf x_n(\Phi_\varepsilon)))\to F[\Phi_\varepsilon]\le\cstar$ and $nR(\mathbf x_n(\Phi_\varepsilon))\to\mathcal Q[\Phi_\varepsilon]$ as $n\to\infty$.
\item[(d)] $-1\notin\sigma(\mathcal K_\Phi)$, $\mathcal S[\Phi_\varepsilon]\to\mathcal S[\Phi]$ and $\liminf_{\varepsilon\to0}\mathcal Q[\Phi_\varepsilon]\ge\mathcal Q[\Phi]$; consequently
\begin{equation}\label{eq:hybridlimit}
\limsup_{\varepsilon\to0}\Bigl(F[\Phi_\varepsilon]+\tfrac12\bigl(\mathcal Q[\Phi_\varepsilon]-\mathcal Q[\Phi]\bigr)\Bigr)\ \le\ F[\Phi]\ \le\ \cstar .
\end{equation}
\item[(e)] For $\Phi=\Phi^*=\frac\pi8-\frac\theta4$ one can take $c_0=\frac\pi4$ and $b_0=\frac\pi8$, and then $\varepsilon_\Phi=\frac\pi{32}$, $e_\Phi=\frac38$ and $\mu_\Phi=\frac2{17}$. Moreover, in this case $\Phi_\varepsilon(\pi-\theta)=-\Phi_\varepsilon(\theta)$, $\Phi_\varepsilon'\ge-\frac14$, $c_{\Phi_\varepsilon}(\theta,\theta)\ge\frac35$ for $0\le\theta\le\pi$, and $c_{\Phi_\varepsilon}(\theta,\theta')>0$ for all $\theta,\theta'\in[0,\pi]$.
\end{enumerate}
\end{lemma}
\begin{proof}
(a) On $[0,\frac\pi2]$ the last factor in~\eqref{eq:hybrid} equals $1$, because $\frac{\pi-\theta}\varepsilon-1\ge\frac\pi{2\varepsilon}-1>1$; so $\Phi_\varepsilon=\Phi\,S(\frac\theta\varepsilon-1)$ there, and likewise $\Phi_\varepsilon=\Phi\,S(\frac{\pi-\theta}\varepsilon-1)$ on $[\frac\pi2,\pi]$. The first four statements follow from $0\le S\le1$. On $[\varepsilon,2\varepsilon]$ the Leibniz rule gives $|\Phi_\varepsilon^{(j)}|\le M\|\Phi\|_{C^3}\varepsilon^{-j}$ for $j=1,2,3$, with a constant $M\ge1$ that depends only on $S$; on $(2\varepsilon,\frac\pi2]$ we have $\Phi_\varepsilon=\Phi$; and on $[0,\varepsilon]$ all derivatives vanish. This gives $|\Phi_\varepsilon'(\tau)|\le2M\|\Phi\|_{C^3}/\tau$ on $(0,\frac\pi2]$. Let $0<\vartheta\le2\varepsilon$ and $\tau\le8\vartheta$, so that $\tau\le\frac\pi2$. If $\tau\le2\varepsilon$ and $\Phi_\varepsilon^{(j)}(\tau)\ne0$, then $\tau\ge\varepsilon$, so $\varepsilon\le8\vartheta$ and $|\Phi_\varepsilon^{(j)}(\tau)|\le M\|\Phi\|_{C^3}(8/\vartheta)^j$; if $\tau>2\varepsilon$, then $|\Phi_\varepsilon^{(j)}(\tau)|\le\|\Phi\|_{C^3}\le\|\Phi\|_{C^3}\vartheta^{-j}$. So~\eqref{eq:mikhlin} holds with $M_\Phi:=8^3M\|\Phi\|_{C^3}$.

(b) Recall $c_\Phi(\theta,\theta)=\Phi'(\theta)+\cos^2\Phi(\theta)+\frac12\cot\theta\sin2\Phi(\theta)$, with the value $1+2\Phi'(\theta)$ at $\theta\in\{0,\pi\}$ when $\Phi$ vanishes there. Let $0<\tau\le2c_0$; then $\tau\le\frac\pi2$, and $\Phi_\varepsilon=\Phi S$, $\Phi_\varepsilon'=\Phi'S+\Phi S'/\varepsilon$ with $S=S(\frac\tau\varepsilon-1)$ and $S'=S'(\frac\tau\varepsilon-1)\ge0$. If $\Phi(0)>0$, then $\Phi\ge0$ on $[0,2c_0]$; so $\Phi_\varepsilon'(\tau)\ge-L$ and $\cot\tau\sin2\Phi_\varepsilon(\tau)\ge0$, because $0\le2\Phi_\varepsilon(\tau)\le2b_0<\frac\pi2$, and therefore $c_{\Phi_\varepsilon}(\tau,\tau)\ge-L$. If $\Phi(0)=0$, then $|\Phi(\tau)|\le L\tau$; the term $\Phi S'/\varepsilon$ vanishes outside $(\varepsilon,2\varepsilon)$ and is at most $L\cdot2\varepsilon\cdot\frac{35}{16}/\varepsilon<5L$ in absolute value, and $|\frac12\cot\tau\sin2\Phi_\varepsilon(\tau)|\le\frac1{2\tau}\cdot2L\tau=L$; so $c_{\Phi_\varepsilon}(\tau,\tau)\ge-7L$. Hence $c_{\Phi_\varepsilon}(\tau,\tau)\ge-7L$ for $0<\tau\le2c_0$ in both cases, and $c_{\Phi_\varepsilon}(0,0)=1$. Now $\cos\Phi_\varepsilon\ge\cos b_0>0$ on $[0,2c_0]$, so the proof of Lemma~\ref{lem:loewner} applies there: with $h(\cos\tau):=\cos(\tau+\Phi_\varepsilon(\tau))/\cos\Phi_\varepsilon(\tau)$ for $0\le\tau\le2c_0$, as in~\eqref{eq:hPhi}, we have $c_{\Phi_\varepsilon}(\theta,\theta')=\cos\Phi_\varepsilon(\theta)\cos\Phi_\varepsilon(\theta')\,h[\cos\theta,\cos\theta']$ for $\theta,\theta'\in(0,2c_0]$, and $h'(\cos\tau)=c_{\Phi_\varepsilon}(\tau,\tau)/\cos^2\Phi_\varepsilon(\tau)\ge-7L/\cos^2b_0\ge-14L$ for $0<\tau\le2c_0$. The function $h$ is continuous on $[\cos2c_0,1]$ and differentiable in the interior, so by the mean value theorem $h[x,x']\ge-14L$ for all $x\ne x'$ in $[\cos2c_0,1]$. Since $c_{\Phi_\varepsilon}$ is continuous on the closed square, the Loewner form holds on $[0,2c_0]^2$ off the diagonal, and $0<\cos\Phi_\varepsilon(\theta)\cos\Phi_\varepsilon(\theta')\le1$. This gives (b).

(c) $\Phi_\varepsilon$ is of class $C^3$ and vanishes at $0$ and $\pi$, so it is regular. Suppose first that $b=\|\Phi\|_\infty<\frac\pi4$. Since $\kappa:=\min\cos2\Phi_\varepsilon\ge\cos2b>0$ and $x\mapsto\frac{2x}{4+x}$ is increasing, Theorem~\ref{thm:twoproj}(d) gives $1+\mathcal K_{\Phi_\varepsilon}\succeq\frac{2\kappa^4}{4+\kappa^4}\ge\frac{2\cos^42b}{4+\cos^42b}$. In general let
\[
\eta(\theta):=1-S\Bigl(\frac\theta{c_0}-1\Bigr)S\Bigl(\frac{\pi-\theta}{c_0}-1\Bigr),\qquad\Phi_0:=\Phi\,\eta,\qquad\psi_0:=\Phi-\Phi_0 .
\]
Then $0\le\eta\le1$, $\eta=1$ on $[0,c_0]\cup[\pi-c_0,\pi]$ and $\eta=0$ on $[2c_0,\pi-2c_0]$. So $\Phi_0\in C^3[0,\pi]$ has the endpoint values of $\Phi$ and satisfies $\|\Phi_0\|_\infty\le b_0<\frac\pi4$, and $\psi_0\in C^3[0,\pi]$ vanishes on $[0,c_0]\cup[\pi-c_0,\pi]$; in particular the odd extension of $\psi_0$ to $\mathbb T$ is of class $C^3$, hence of class $H^{1/2}$. Since $2\varepsilon\le c_0$, the two factors $S$ in~\eqref{eq:hybrid} equal $1$ on the support of $\psi_0$; so $\Phi_\varepsilon=(\Phi_0)_\varepsilon+\psi_0$, where $(\Phi_0)_\varepsilon$ is formed from $\Phi_0$ as in~\eqref{eq:hybrid}. By the first case, applied to $\Phi_0$, $1+\mathcal K_{(\Phi_0)_\varepsilon}\succeq\mu_0:=\frac{2\cos^42b_0}{4+\cos^42b_0}$. Lemma~\ref{lem:hhalf}(c), with $u=e^{i(\Phi_0)_\varepsilon}$, $\mu=\mu_0$ and the odd extension of $\psi_0$, gives
\[
1+\mathcal K_{\Phi_\varepsilon}\ \succeq\ \mu_\Phi:=\frac{\mu_0}2\exp\Bigl(-4\sqrt\pi\,|\psi_0|_{1/2}-\frac{8\pi|\psi_0|_{1/2}^2}{\mu_0}\Bigr);
\]
here $\mathcal K_u=\mathcal K_{(\Phi_0)_\varepsilon}$ and $\mathcal K_{ue^{i\psi_0}}=\mathcal K_{\Phi_\varepsilon}$, by Theorem~\ref{thm:twoproj}. In both cases $\mu_\Phi\le\frac25$, and $\mu_\Phi$ does not depend on $\varepsilon$. For the matrices write $D\mathsf CD=\mathrm{Id}+A_n-D_n$ as in the proof of Corollary~\ref{cor:psd}(a), with $A_n=(c(\theta_i,\theta_k)/n)_{i,k}$, $c:=c_{\Phi_\varepsilon}$, and $\|D_n\|\le\max|c|/n$. We claim that $\liminf_n\lambda_{\min}(\mathrm{Id}+A_n)\ge\mu_\Phi$. If not, there are $\mu_1<\mu_\Phi$, infinitely many $n$, and for each of them a number $\lambda\le\mu_1-1<-\frac12$ and a vector $v\in\mathbb R^n$ with $A_nv=\lambda v$ and $\frac1n\sum_kv_k^2=1$; here $|\lambda|\le\max|c|$. The functions $f_n(\theta):=\frac1{\lambda n}\sum_kc(\theta,\theta_k)v_k$ satisfy $f_n(\theta_i)=v_i$ and $|f_n|\le2\max|c|$, and they are equicontinuous, because $c$ is uniformly continuous on $[0,\pi]^2$. Along a subsequence $f_n\to f$ uniformly and $\lambda\to\lambda_0\le\mu_1-1$. The measures $\nu_n=\frac1n\sum_k\delta_{\theta_k}$ converge weakly to $\nu$ (proof of Lemma~\ref{lem:diaginverse}), so $\int f^2\dd\nu=\lim\frac1n\sum_kf_n(\theta_k)^2=1$ and $\lambda_0f(\theta)=\lim\frac1n\sum_kc(\theta,\theta_k)f_n(\theta_k)=(\mathcal K_{\Phi_\varepsilon}f)(\theta)$ for every $\theta$. So $\lambda_0\le\mu_1-1$ is an eigenvalue of $\mathcal K_{\Phi_\varepsilon}$, which contradicts $1+\mathcal K_{\Phi_\varepsilon}\succeq\mu_\Phi$. Hence $\lambda_{\min}(\mathsf C)\ge\lambda_{\min}(\mathrm{Id}+A_n)-\max|c|/n\ge\frac12\mu_\Phi$ for large $n$. The two limits are Theorem~\ref{thm:smoothphase}, and $F[\Phi_\varepsilon]\le\cstar$ is Theorem~\ref{thm:Fbound}(b).

(d) By Theorem~\ref{thm:Fbound}(a) and Theorem~\ref{thm:twoproj}(c), $\inf\operatorname{spec}\mathcal K_\Phi>-1$; so $\mathcal Q[\Phi]$ and $F[\Phi]=\mathcal S[\Phi]-\mathcal Q[\Phi]$ are defined (Section~\ref{subsec:comparison}). By~\eqref{eq:gain} and an integration by parts, $\mathcal S[\Psi]=1-\int_0^\pi\cos\theta\,\Psi\dd\theta+\frac12\int_0^\pi\sin(\theta+2\Psi)\dd\theta$ for every phase $\Psi$ of Definition~\ref{def:smoothphase}; as $|\Phi_\varepsilon|\le\|\Phi\|_\infty$ and $\Phi_\varepsilon\to\Phi$ pointwise on $(0,\pi)$, bounded convergence gives $\mathcal S[\Phi_\varepsilon]\to\mathcal S[\Phi]$. For the remainder functional fix $\varepsilon'\in(0,\frac\pi2)$ and let $\varepsilon\le\frac{\varepsilon'}2$. The proof of Corollary~\ref{cor:psd}(b) applies to $\Phi_\varepsilon$, by (c), and shows that $nR(\mathbf x_n(\Phi_\varepsilon))\ge Q_n^{\varepsilon'}$ with $Q_n^{\varepsilon'}\to\pi\operatorname{tr}\bigl(X_{\varepsilon'}(1+\mathcal K^{\varepsilon'})^{-1}X_{\varepsilon'}^*\bigr)=\mathcal Q_{\varepsilon'}[e^{i\Phi_\varepsilon}]$, in the notation of Section~\ref{subsec:comparison}. This number depends only on the restriction of the kernel $c_{\Phi_\varepsilon}$ to $[\varepsilon',\pi-\varepsilon']^2$, where it coincides with $c_\Phi$. So $\mathcal Q[\Phi_\varepsilon]=\lim_nnR(\mathbf x_n(\Phi_\varepsilon))\ge\mathcal Q_{\varepsilon'}[e^{i\Phi}]$ for all $\varepsilon\le\frac{\varepsilon'}2$, and $\mathcal Q_{\varepsilon'}[e^{i\Phi}]\to\mathcal Q[\Phi]$ as $\varepsilon'\to0$, by the end of the same proof for $\Phi$. Finally the expression in~\eqref{eq:hybridlimit} is $\mathcal S[\Phi_\varepsilon]-\frac12\mathcal Q[\Phi_\varepsilon]-\frac12\mathcal Q[\Phi]$, so its upper limit is at most $\mathcal S[\Phi]-\mathcal Q[\Phi]=F[\Phi]$, and $F[\Phi]\le\cstar$ by Theorem~\ref{thm:Fbound}(b).

(e) For $\Phi^*$ we have $\|\Phi^*\|_\infty=\frac\pi8$, $\Phi^*\ge0$ on $[0,\frac\pi2]$ and $\Phi^*\le0$ on $[\frac\pi2,\pi]$; so $c_0=\frac\pi4$ and $b_0=\frac\pi8$ are admissible, $e_\Phi=\frac38$, and by (c) one can take $\mu_\Phi=\frac{2\cos^4(\pi/4)}{4+\cos^4(\pi/4)}=\frac2{17}$. The symmetry follows from $\Phi^*(\pi-\theta)=-\Phi^*(\theta)$. On $[0,\frac\pi2]$, where $\Phi^*\ge0$, $\Phi_\varepsilon'=-\frac14S+\Phi^*S'/\varepsilon\ge-\frac14$ and $\cot\theta\sin2\Phi_\varepsilon\ge0$, so $c_{\Phi_\varepsilon}(\theta,\theta)\ge-\frac14+\cos^2\frac\pi8>\frac35$ for $0<\theta\le\frac\pi2$; by the symmetry the same holds on $[\frac\pi2,\pi)$, and the value at the endpoints is $1$. So $h=h_{\Phi_\varepsilon}$ is strictly increasing on $[-1,1]$, all its divided differences are positive, and the Loewner form gives $c_{\Phi_\varepsilon}>0$ on the closed square, as in (b).
\end{proof}
\section{Gauss--Jacobi nodes as reference systems, and the proof of Theorem~\ref{conj:optimal}}\label{sec:gjref}
\subsection{A quadrature inequality with the constant one}\label{subsec:opconc}

Throughout this section $-1<\beta\le0$ and $W(x)=(1-x^2)^\beta$; $p_n$ are the orthonormal polynomials of $W\dd x$ on $[-1,1]$, with positive leading coefficients $\gamma_n$; $z_k=\cos\vartheta_k$, $0<\vartheta_1<\dots<\vartheta_n<\pi$, are the zeros of $p_n$, that is, the nodes $Z_n(\beta,\beta)$; $\mu_k$ are the Gauss weights of $W$, and $\ell_k$ the fundamental polynomials of $Z_n(\beta,\beta)$. We put
\begin{gather*}
m_k:=\frac{\mu_k}{W(z_k)}=\mu_k\,(1-z_k^2)^{-\beta},\\
N_\beta:=n+\beta+\tfrac12,\qquad \varphi(x):=\sqrt{1-x^2}.
\end{gather*}
As everywhere in the paper, $\lambda_n$ is the Christoffel function of the Legendre weight and $N=n-\frac12$. We write $\Phi_\beta(\theta):=(\beta+1)(\frac\pi2-\theta)$; this is the phase of the nodes $Z_n(\beta,\beta)$ (Proposition~\ref{prop:jacobilayer}), and $\Phi_{-3/4}=\Phi^*$. The letters $c$, $C$ denote positive constants that depend only on $\beta$, and on $\varepsilon$ where this is stated; their values may change from line to line, and $n\ge n_0(\beta)$.

\begin{lemma}[A quadrature inequality]\label{lem:opconc}
Let $-1<\beta\le0$. For every real polynomial $q$ of degree less than $n$,
\begin{equation}\label{eq:opconc}
\int_{-1}^1q(x)^2\dd x\ \le\ \sum_{k=1}^nm_k\,q(z_k)^2 .
\end{equation}
Equivalently, the Gram matrix $B=(\langle\ell_j,\ell_k\rangle)_{j,k}$ of the fundamental polynomials satisfies $B\preceq\operatorname{diag}(m_1,\dots,m_n)$. More precisely, if $\beta<0$, $p:=-\beta$ and $S_n(a):=\int_{-1}^1p_n(t)^2W(t)(a-t)^{-1}\dd t$ for $a>1$, then
\begin{equation}\label{eq:opconcexact}
\begin{aligned}
&\sum_{k=1}^nm_k\,q(z_k)^2-\int_{-1}^1q^2\dd x\\
&\qquad{}=\frac{\sin p\pi}{2\pi}\int_0^\infty\lambda^{p}\,\frac{S_n(a)\bigl(q(a)^2+q(-a)^2\bigr)}{a\,p_n(a)^2}\dd\lambda,\qquad a=\sqrt{1+\lambda},
\end{aligned}
\end{equation}
so that equality holds in \eqref{eq:opconc} only for $q=0$.
\end{lemma}
\begin{proof}
For $\beta=0$ the nodes are the Gauss--Legendre nodes and \eqref{eq:opconc} is the Gauss rule, with equality. Let $\beta<0$, $p=-\beta\in(0,1)$ and $f:=1/W=(1-x^2)^p$. Lemma~\ref{lem:gram} applies to $\sigma=W\dd x$ and $f$: $f\ge0$ is continuous on $[-1,1]$ and $C^2$ on $(-1,1)$, and $f\dd\sigma=\dd t$. Let $c\in\mathbb{R}^n$, $q:=\sum_kc_k\ell_k$ and $\tilde c_k:=c_k/p_n'(z_k)$. In the notation of that lemma, $\Psi[z_j,z_k]=\int f[z_j,z_k,t]\,p_n(t)^2W(t)\dd t$ for all $j,k$, with the second divided difference of $f$ (for $j=k$ this is the formula for $\Psi'$ stated there), so \eqref{eq:lgram} gives
\begin{equation}\label{eq:gramformula}
\begin{aligned}
\int_{-1}^1q^2\dd x&{}=\sum_{j,k}c_jc_k\langle\ell_j,\ell_k\rangle\\
&{}=\sum_km_kc_k^2+\int_{-1}^1p_n(t)^2W(t)\sum_{j,k}\tilde c_j\tilde c_k\,f[z_j,z_k,t]\dd t .
\end{aligned}
\end{equation}
For $u\ge0$ we have $u^p=\frac{\sin p\pi}{\pi}\int_0^\infty\frac{u}{u+\lambda}\lambda^{p-1}\dd\lambda$. With $u=1-x^2$ and $a=\sqrt{1+\lambda}$,
\[
\frac{u}{u+\lambda}=1-\frac{\lambda}{a^2-x^2}=1-\frac{\lambda}{2a}\Bigl(\frac1{a-x}+\frac1{a+x}\Bigr),
\]
and the second divided differences of $x\mapsto(a-x)^{-1}$ and of $x\mapsto(a+x)^{-1}$ at three points $x_1,x_2,x_3$ are $\prod_i(a-x_i)^{-1}$ and $\prod_i(a+x_i)^{-1}$. Hence, for $x_1,x_2,x_3\in(-1,1)$, distinct or not,
\begin{equation}\label{eq:ddformula}
f[x_1,x_2,x_3]=-\frac{\sin p\pi}{2\pi}\int_0^\infty\frac{\lambda^{p}}{a}\Bigl(\prod_{i=1}^3\frac1{a-x_i}+\prod_{i=1}^3\frac1{a+x_i}\Bigr)\dd\lambda ;
\end{equation}
for distinct points this is the definition of the divided difference, applied under the integral sign, and the general case follows by continuity, because the integrand is at most $2\lambda^pa^{-1}(a-r)^{-3}$ when $|x_i|\le r<1$. Since $\ell_k(x)=p_n(x)/((x-z_k)p_n'(z_k))$, we have $\sum_k\tilde c_k(a-z_k)^{-1}=q(a)/p_n(a)$ and $\sum_k\tilde c_k(a+z_k)^{-1}=-q(-a)/p_n(-a)$. So, by \eqref{eq:ddformula},
\[
\begin{aligned}
\sum_{j,k}\tilde c_j\tilde c_k\,f[z_j,z_k,t]&{}=-\frac{\sin p\pi}{2\pi}\int_0^\infty\frac{\lambda^{p}}{a}\Bigl(\frac{q(a)^2}{p_n(a)^2(a-t)}+\frac{q(-a)^2}{p_n(-a)^2(a+t)}\Bigr)\dd\lambda\\
&{}\le\ 0
\end{aligned}
\]
for $-1<t<1$. We insert this into \eqref{eq:gramformula} and exchange the integrations, which is permitted because the integrand has a fixed sign. The weight $W$ is even and $p_n(-x)=(-1)^np_n(x)$, so $p_n(-a)^2=p_n(a)^2$ and $\int p_n(t)^2W(t)(a+t)^{-1}\dd t=S_n(a)$. This gives \eqref{eq:opconcexact}. Every polynomial of degree less than $n$ is $\sum_kq(z_k)\ell_k$, and $S_n(a)>0$; so \eqref{eq:opconc} holds, with equality only if $q(\pm a)=0$ for all $a>1$.
\end{proof}
\begin{corollary}\label{cor:opconc}
Let $-1<\beta\le0$, $z=Z_n(\beta,\beta)$, $\lambda_k:=\lambda_n(z_k)$, $b_k:=\|\ell_k\|^2$, and let $\mathbf C$ be the normalized kernel matrix of $z$ (Section~\ref{subsec:regularity}).
\begin{enumerate}
\item[(a)] $\lambda_k\le b_k\le m_k$ for all $k$; consequently $I(z)\le\sum_km_k$ and $R(z)\le\sum_k(m_k-\lambda_k)$.
\item[(b)] $\mathbf C\succeq\operatorname{diag}(\lambda_k/m_k)$; in particular $\lambda_{\min}(\mathbf C)\ge\min_k\lambda_k/m_k$.
\item[(c)] $h_z(t)\le\sum_km_k\,\ell_k(t)^2$ for all real $t$, where $h_z$ is the function \eqref{eq:defectdef}; consequently
\[
d_z(t)\ \le\ \sum_{k=1}^nm_k\,\ell_k(t)^2-\lambda_n(t)\qquad(-1\le t\le1).
\]
\end{enumerate}
\end{corollary}
\begin{proof}
(a) Take $q=\ell_k$ in \eqref{eq:opconc}; $b_k\ge\lambda_k$ by Lemma~\ref{lem:remainders}(a). (b) By Lemma~\ref{lem:remainders}, $B=\Lambda^{1/2}\mathbf C^{-1}\Lambda^{1/2}$ with $\Lambda=\operatorname{diag}(\lambda_k)$; so Lemma~\ref{lem:opconc} gives $\mathbf C^{-1}\preceq\operatorname{diag}(m_k/\lambda_k)$, and inversion reverses the order. (c) Take $q=\sum_k\ell_k(t)\ell_k$ in \eqref{eq:opconc}: then $\|q\|^2=h_z(t)$ by~\eqref{eq:defectdef}, and $q(z_k)=\ell_k(t)$.
\end{proof}
\subsection{Two estimates for Gegenbauer polynomials}\label{subsec:gegenbauer}

The coefficients $m_k$ and the Markov function of $W$ are controlled by the Pr\"ufer amplitudes of two solutions of the differential equation of the Gegenbauer polynomials. No asymptotic formula is used.

\begin{lemma}[Pr\"ufer amplitude and Christoffel numbers]\label{lem:amplitude}
Let $-1<\beta<0$, $c_\beta:=|\frac14-\beta^2|$ and
\begin{gather*}
y(\theta):=(\sin\theta)^{\beta+\frac12}\,p_n(\cos\theta),\\
a(\theta):=\bigl(y'(\theta)^2+N_\beta^2\,y(\theta)^2\bigr)^{1/2}\qquad(0<\theta<\pi).
\end{gather*}
\begin{enumerate}
\item[(a)] $y''+\bigl(N_\beta^2+(\frac14-\beta^2)\sin^{-2}\theta\bigr)y=0$ on $(0,\pi)$, and for every real solution $\tilde y\ne0$ of this equation the amplitude $\tilde a:=(\tilde y'^2+N_\beta^2\tilde y^2)^{1/2}$ satisfies
\[
e^{-c_\beta|\cot\theta|/N_\beta}\ \le\ \frac{\tilde a(\theta)^2}{\tilde a(\frac\pi2)^2}\ \le\ e^{c_\beta|\cot\theta|/N_\beta}\qquad(0<\theta<\pi).
\]
\item[(b)] $\mu_k\,(1-z_k^2)\,p_n'(z_k)^2=2N_\beta$ and $m_k=2N_\beta\sin\vartheta_k/a(\vartheta_k)^2$ for $1\le k\le n$.
\item[(c)] $a(\frac\pi2)^2\ge\frac{2N_\beta^2}{\pi}\bigl(1-\frac3{2N_\beta}\bigr)$ for $n\ge2$.
\item[(d)] $m_k\le\frac\pi n\,\varphi(z_k)+\frac C{n^2}$ for $1\le k\le n$.
\end{enumerate}
\end{lemma}
\begin{proof}
(a) The equation is \cite[(4.24.2)]{Sz} for $\alpha=\beta$, as before Proposition~\ref{prop:jacobibessel}. There the function
\[
u(\theta)=\bigl(\sin\tfrac\theta2\cos\tfrac\theta2\bigr)^{\beta+\frac12}P_n^{(\beta,\beta)}(\cos\theta)
\]
is a constant multiple of $y$, and the potential is $(\frac14-\beta^2)\bigl(\frac1{4\sin^2(\theta/2)}+\frac1{4\cos^2(\theta/2)}\bigr)=(\frac14-\beta^2)\sin^{-2}\theta=:\varrho(\theta)$. For a solution $\tilde y$ we have
\[
(\tilde a^2)'=2\tilde y'\tilde y''+2N_\beta^2\,\tilde y\tilde y'=-2\varrho\,\tilde y\tilde y',\qquad 2N_\beta|\tilde y\tilde y'|\le\tilde a^2,
\]
so $|(\log\tilde a^2)'|\le c_\beta/(N_\beta\sin^2\theta)$, and $\int_\theta^{\pi/2}\sin^{-2}t\dd t=\cot\theta$.

(b) By \cite[(15.3.1) and (4.3.3)]{Sz} the Christoffel numbers of the weight $W$ satisfy $\mu_k(1-z_k^2)\bigl(P_n^{(\beta,\beta)}\bigr)'(z_k)^2=2^{2\beta+1}\Gamma(n+\beta+1)^2/(\Gamma(n+1)\Gamma(n+2\beta+1))=(2n+2\beta+1)\,h_n$, where $h_n=\int(P_n^{(\beta,\beta)})^2W$; and $p_n=P_n^{(\beta,\beta)}/\sqrt{h_n}$. At $\vartheta_k$ we have $y=0$ and $y'=-(\sin\vartheta_k)^{\beta+\frac32}p_n'(z_k)$, hence $a(\vartheta_k)^2=(\sin\vartheta_k)^{2\beta+1}(1-z_k^2)p_n'(z_k)^2=2N_\beta W(z_k)\sin\vartheta_k/\mu_k$.

(c) We have $y(\frac\pi2)=p_n(0)$ and $y'(\frac\pi2)=-p_n'(0)$. If $n=2m$, then $p_n$ is even and $a(\frac\pi2)^2=N_\beta^2p_n(0)^2$; if $n=2m+1$, then $p_n$ is odd and $a(\frac\pi2)^2=p_n'(0)^2$. By \cite[(4.1.5), (4.1.4) and (4.3.3)]{Sz} and the duplication formula of the Gamma function,
\begin{gather*}
p_{2m}(0)^2=\frac{N_\beta}{\pi}\,\frac{\Gamma(m+\frac12)\,\Gamma(m+\beta+\frac12)}{\Gamma(m+1)\,\Gamma(m+\beta+1)},\\
p_{2m+1}'(0)^2=\frac{4N_\beta}{\pi}\,\frac{\Gamma(m+\frac32)\,\Gamma(m+\beta+\frac32)}{\Gamma(m+1)\,\Gamma(m+\beta+1)},
\end{gather*}
with $N_\beta=2m+\beta+\frac12$, resp.\ $N_\beta=2m+\beta+\frac32$, and $m\ge1$. By Gautschi's inequality $x^{1/2}<\Gamma(x+1)/\Gamma(x+\frac12)<(x+1)^{1/2}$ for $x>0$ \cite[5.6.4]{DLMF}, applied with $x=m$, $m+\beta$, resp.\ $x=m+\frac12$, $m+\beta+\frac12$, the first quotient of Gamma functions is at least $((m+1)(m+\beta+1))^{-1/2}=2\,((N_\beta+\frac32)^2-\beta^2)^{-1/2}\ge2/(N_\beta+\frac32)$, and the second is at least $((m+\frac12)(m+\beta+\frac12))^{1/2}=\frac12((N_\beta-\frac12)^2-\beta^2)^{1/2}\ge\frac12(N_\beta-\frac32)$. So $a(\frac\pi2)^2\ge\frac{2N_\beta^2}{\pi}\cdot\frac{N_\beta}{N_\beta+3/2}$ for even $n$ and $a(\frac\pi2)^2\ge\frac{2N_\beta}{\pi}(N_\beta-\frac32)$ for odd $n$, and both bounds are at least $\frac{2N_\beta^2}{\pi}(1-\frac3{2N_\beta})$.

(d) By (b), (a) and (c), $m_k\le\frac{\pi}{N_\beta}(1-\frac3{2N_\beta})^{-1}\sin\vartheta_k\,e^{c_\beta|\cot\vartheta_k|/N_\beta}$. By (F1) for $V=W$, $N_\beta\sin\vartheta_k\ge c>0$ for all $k$; so $x:=c_\beta|\cot\vartheta_k|/N_\beta\le c_\beta/c$, $e^x\le1+e^{c_\beta/c}x$, and $\sin\vartheta_k\,e^{x}\le\sin\vartheta_k+C/N_\beta$. Since $1/N_\beta=\frac1n+O(n^{-2})$ and $\sin\vartheta_k=\varphi(z_k)$, this gives (d).
\end{proof}
\begin{lemma}[The function of the second kind]\label{lem:secondkind}
Let $-1<\beta<0$, and for $-1<x<1$ let
\[
\widetilde Q_n(x):=\PV\int_{-1}^1\frac{p_n(s)W(s)}{x-s}\dd s,\qquad (\Hil W)(x):=\PV\int_{-1}^1\frac{W(s)}{x-s}\dd s,
\]
and, for $x$ different from the nodes, $M(x):=\sum_{k=1}^n\mu_k/(x-z_k)$.
\begin{enumerate}
\item[(a)] $p_n(x)\,M(x)=p_n(x)\,(\Hil W)(x)-\widetilde Q_n(x)$.
\item[(b)] $\varphi(x)\,|p_n(x)\,\widetilde Q_n(x)|\le2\exp\bigl(c_\beta|x|/(N_\beta\varphi(x))\bigr)$ for $-1<x<1$, with $c_\beta$ as in Lemma~\ref{lem:amplitude}.
\item[(c)] If $-1<\beta<-\frac12$, then $|(\Hil W)(x)|\le\pi\cot(\pi\beta)\,|x|\,W(x)$ for $-1<x<1$.
\end{enumerate}
\end{lemma}
\begin{proof}
(a) For fixed $x$ the function $s\mapsto(p_n(x)-p_n(s))/(x-s)$ is a polynomial of degree $n-1$, so the Gauss rule integrates it exactly against $W$: its integral is $\sum_k\mu_kp_n(x)/(x-z_k)=p_n(x)M(x)$. On the other hand the integral equals $p_n(x)(\Hil W)(x)-\widetilde Q_n(x)$; both principal values exist, because $W$ is integrable and smooth on $(-1,1)$.

(b) For $\operatorname{Im}z>0$ let $q_n(z):=\int_{-1}^1p_n(s)W(s)(z-s)^{-1}\dd s$ and $W_c(z):=(z-1)^\beta(z+1)^\beta$, with the principal branches of the powers. The function $q_n/W_c$ is a constant multiple of the Jacobi function of the second kind and solves the differential equation $(1-z^2)Y''-(2\beta+2)zY'+n(n+2\beta+1)Y=0$ of $p_n$ \cite[Section~4.61, (4.2.1)]{Sz}. The Wronskian $w:=p_n(q_n/W_c)'-p_n'(q_n/W_c)$ therefore satisfies $(1-z^2)w'=(2\beta+2)zw$, so that $(z^2-1)W_c(z)\,w(z)$ is constant in the upper half-plane. As $z\to\infty$ we have $p_n(z)=\gamma_nz^n(1+O(z^{-1}))$, $W_c(z)=z^{2\beta}(1+O(z^{-2}))$ and, by the orthogonality of $p_n$ to the polynomials of lower degree, $q_n(z)=\gamma_n^{-1}z^{-n-1}(1+O(z^{-1}))$; these expansions may be differentiated, so $w(z)=-(2n+2\beta+1)z^{-2\beta-2}(1+O(z^{-1}))$ and the constant is $-2N_\beta$. Now let $z\to x\in(-1,1)$ from the upper half-plane. Then $z^2-1\to-(1-x^2)$, $W_c(z)\to e^{i\pi\beta}W(x)$, and $q_n(z)\to\widetilde Q_n(x)-i\pi p_n(x)W(x)$ by the Sokhotski--Plemelj formula~\cite{Mu}; since $p_nW$ is real analytic on $(-1,1)$, $q_n$ extends analytically across this interval, so the derivatives converge as well. Hence $e^{i\pi\beta}q_n/W_c\to\widetilde Q_n/W-i\pi p_n$. This limit is a solution of the differential equation on $(-1,1)$, and so is $\widetilde Q_n/W$, because $p_n$ is a solution; in the Wronskian the terms with $i\pi p_n$ cancel, and
\begin{equation}\label{eq:wronski}
(1-x^2)\,W(x)\Bigl[p_n\Bigl(\frac{\widetilde Q_n}{W}\Bigr)'-p_n'\,\frac{\widetilde Q_n}{W}\Bigr](x)=2N_\beta\qquad(-1<x<1).
\end{equation}
Let $y_2(\theta):=(\sin\theta)^{\beta+\frac12}\widetilde Q_n(\cos\theta)/W(\cos\theta)$. Like $y$, it solves the equation of Lemma~\ref{lem:amplitude}(a), and $y\,y_2'-y'y_2=-(\sin\theta)^{2\beta+2}[p_n(\widetilde Q_n/W)'-p_n'\widetilde Q_n/W](\cos\theta)=-2N_\beta$ by \eqref{eq:wronski}. Since $W$ is even and $p_n(-x)=(-1)^np_n(x)$, we have $\widetilde Q_n(-x)=-(-1)^n\widetilde Q_n(x)$. If $n$ is even, then $y'(\frac\pi2)=-p_n'(0)=0$ and $y_2(\frac\pi2)=\widetilde Q_n(0)=0$; if $n$ is odd, then $y(\frac\pi2)=0$ and $y_2'(\frac\pi2)=0$. In both cases only one term of the Wronskian at $\frac\pi2$ is different from zero, and the amplitudes $a$ of $y$ and $a_2$ of $y_2$ satisfy $a(\frac\pi2)\,a_2(\frac\pi2)=N_\beta\,|y\,y_2'-y'y_2|=2N_\beta^2$. By Lemma~\ref{lem:amplitude}(a), applied to $y$ and to $y_2$,
\[
N_\beta^2\,|y(\theta)\,y_2(\theta)|\ \le\ a(\theta)\,a_2(\theta)\ \le\ 2N_\beta^2\,e^{c_\beta|\cot\theta|/N_\beta},
\]
and $|y\,y_2|=(\sin\theta)^{2\beta+1}|p_n\widetilde Q_n|/W=\sin\theta\,|p_n\widetilde Q_n|$ at $x=\cos\theta$. This is (b).

(c) By Lemma~\ref{lem:hilbert} with $\nu=\beta$, $(\Hil W)(x)=-B(-\frac12,\beta+1)\,x\,{}_2F_1(1,\frac12-\beta;\frac32;x^2)$, and by Euler's transformation \cite[15.8.1]{DLMF}, ${}_2F_1(1,\frac12-\beta;\frac32;u)=(1-u)^{\beta}\,{}_2F_1(\frac12,1+\beta;\frac32;u)$. The last function has positive Taylor coefficients, and $\frac32-\frac12-(1+\beta)=-\beta>0$; so on $[0,1)$ it increases to its value $\Gamma(\frac32)\Gamma(-\beta)/\Gamma(\frac12-\beta)$ at $u=1$ \cite[15.4.20]{DLMF}. For $-1<\beta<-\frac12$ we have $B(-\frac12,\beta+1)=\Gamma(-\frac12)\Gamma(\beta+1)/\Gamma(\beta+\frac12)>0$, and by the reflection formula
\[
\begin{aligned}
B(-\tfrac12,\beta+1)\,\frac{\Gamma(\frac32)\,\Gamma(-\beta)}{\Gamma(\frac12-\beta)}&{}=-\pi\,\frac{\Gamma(\beta+1)\Gamma(-\beta)}{\Gamma(\beta+\frac12)\Gamma(\frac12-\beta)}\\
&{}=\pi\,\frac{\cos\pi\beta}{\sin\pi\beta}=\pi\cot(\pi\beta)>0 .
\end{aligned}
\]
Hence $|(\Hil W)(x)|\le\pi\cot(\pi\beta)\,|x|\,(1-x^2)^\beta$.
\end{proof}
\subsection{A Fej\'er-type sum, and the defect function on the whole interval}\label{subsec:gjdefect}
\begin{proposition}[Fej\'er-type sums over the Gegenbauer zeros]\label{prop:fejersum}
Let $z=Z_n(\beta,\beta)$ and $L_z(t)=\sum_k\ell_k(t)^2$.
\begin{enumerate}
\item[(a)] If $-1<\beta<0$, then $L_z(t)\le1/|\beta|$ for $-1\le t\le1$.
\item[(b)] If $-1<\beta<-\frac12$, then $\sum_k\varphi(z_k)\,\ell_k(t)^2\le\varphi(t)+\frac Cn$ for $-1\le t\le1$.
\item[(c)] If $-1<\beta<-\frac12$, then $|L_z(t)-1|\le C/(1+n\varphi(t))$ for $-1\le t\le1$.
\end{enumerate}
\end{proposition}
\begin{proof}
Put $e(t):=p_n(t)^2/(2N_\beta)$ and $m_0:=\int_{-1}^1W=\sum_k\mu_k$. By Lemma~\ref{lem:amplitude}(b) and $\ell_k(t)=p_n(t)/((t-z_k)p_n'(z_k))$,
\begin{equation}\label{eq:ellsquare}
\ell_k(t)^2=e(t)\,\frac{\mu_k\,(1-z_k^2)}{(t-z_k)^2}\qquad(t\ne z_k).
\end{equation}

\emph{Step 1: the sum of the squares.} By the proof of Lemma~\ref{lem:hermite} (Hermite interpolation of the constant $1$), $\sum_kv_k(t)\ell_k(t)^2=1$ with $v_k(t)=1-2\ell_k'(z_k)(t-z_k)$, and $2\ell_k'(z_k)=p_n''(z_k)/p_n'(z_k)=(2\beta+2)z_k/(1-z_k^2)$ by the differential equation of $p_n$ at a zero. For $|t|\le1$,
\[
\begin{aligned}
(1-z_k^2)\,v_k(t)&{}=1-(2\beta+2)z_kt+(2\beta+1)z_k^2\\
&{}\ge\ (1-|z_k|)\bigl(1-(2\beta+1)|z_k|\bigr),
\end{aligned}
\]
so $v_k(t)\ge(1-(2\beta+1)|z_k|)/(1+|z_k|)\ge-\beta$, because $u\mapsto(1-(2\beta+1)u)/(1+u)$ decreases on $[0,1]$ and equals $-\beta$ at $u=1$. Hence $|\beta|L_z\le\sum_kv_k\ell_k^2=1$, which is (a). Moreover, by \eqref{eq:ellsquare}, $\frac{z_k}{t-z_k}=\frac{t}{t-z_k}-1$ and the definition of $M$ in Lemma~\ref{lem:secondkind},
\begin{equation}\label{eq:Lminus1}
\begin{aligned}
L_z(t)-1&{}=\sum_k(1-v_k(t))\,\ell_k(t)^2=(2\beta+2)\,e(t)\sum_k\frac{\mu_kz_k}{t-z_k}\\
&{}=(2\beta+2)\,e(t)\,\bigl(t\,M(t)-m_0\bigr).
\end{aligned}
\end{equation}

\emph{Step 2: an identity.} For $s\ne t$ in $(-1,1)$ let
\[
D(t,s):=\frac{\varphi(s)^2\bigl(\varphi(s)-\varphi(t)\bigr)+t\,\varphi(t)\,(s-t)}{(s-t)^2},\qquad A(t):=t\,\varphi(t)\,e(t)\,M(t).
\]
By \eqref{eq:ellsquare}, $\sum_k\varphi(z_k)\ell_k(t)^2-\varphi(t)L_z(t)=e(t)\sum_k\mu_k\varphi(z_k)^2(\varphi(z_k)-\varphi(t))(z_k-t)^{-2}$, and $A(t)=-e(t)\sum_k\mu_k\,t\varphi(t)(z_k-t)(z_k-t)^{-2}$. So for $t\in(-1,1)$ different from the nodes
\begin{equation}\label{eq:fejeridentity}
\sum_k\varphi(z_k)\,\ell_k(t)^2-\varphi(t)\,L_z(t)=A(t)+e(t)\sum_k\mu_k\,D(t,z_k).
\end{equation}
The function $D$ has no singularity on the diagonal:
\begin{equation}\label{eq:Dbound}
|D(t,s)|\ \le\ \frac5{\max(\varphi(s),\varphi(t))}\qquad(s\ne t\ \text{in}\ (-1,1)).
\end{equation}
Indeed, let $G:=\varphi^3=(1-x^2)^{3/2}$, so that $G'=-3x\varphi$ and $G''=3(2x^2-1)/\varphi$. A direct computation, with $(s-t)(s+2t)=\varphi(t)^2-\varphi(s)^2+t(s-t)$, gives $G(s)-G(t)-G'(t)(s-t)+\varphi(t)(s-t)^2=\varphi(s)^2(\varphi(s)-\varphi(t))+t\varphi(t)(s-t)$, that is,
\[
D(t,s)=\int_0^1(1-u)\,G''\bigl(t+u(s-t)\bigr)\dd u+\varphi(t).
\]
Since $1-x^2$ is concave, $\varphi(t+u(s-t))^2\ge(1-u)\varphi(t)^2+u\varphi(s)^2$; with $|G''|\le3/\varphi$ the integral is at most $3\min\{\varphi(t)^{-1}\int_0^1(1-u)^{1/2}\dd u,\ \varphi(s)^{-1}\int_0^1(1-u)u^{-1/2}\dd u\}\le4/\max(\varphi(s),\varphi(t))$ in absolute value, and $\varphi(t)\le1$.

\emph{Step 3: sizes.} From now on $-1<\beta<-\frac12$. We use (F1)--(F3) of Section~\ref{subsec:gjweights} for $V=W$: $\varphi(z_k)\sim\min(k,n+1-k)/n$, $\mu_k\le Cn^{-1}\varphi(z_k)^{2\beta+1}$, and $p_n(t)^2\le C/(W_n(t)\varphi_n(t))$ with $\varphi_n=\varphi+\frac1n$ and $W_n(t)=\bigl((\sqrt{1-t}+\frac1n)(\sqrt{1+t}+\frac1n)\bigr)^{2\beta}$. Here $W_n(t)\varphi_n(t)\ge c\,(\varphi(t)+\frac1n)^{2\beta+1}$, because $(\sqrt{1-t}+\frac1n)(\sqrt{1+t}+\frac1n)\le3(\varphi(t)+\frac1n)$ and $2\beta<0$. So
\begin{equation}\label{eq:esize}
e(t)\ \le\ \frac Cn\Bigl(\varphi(t)+\frac1n\Bigr)^{-2\beta-1}\qquad(-1\le t\le1),
\end{equation}
and for every $\alpha\in[0,1]$
\begin{equation}\label{eq:musum}
\sum_{k=1}^n\frac{\mu_k}{\max(\varphi(z_k),\alpha)}\ \le\ C\Bigl(\alpha+\frac1n\Bigr)^{2\beta+1}.
\end{equation}
To prove \eqref{eq:musum} it suffices, by symmetry, to consider $k\le\frac n2$, where $\varphi(z_k)\sim k/n$. If $\alpha\le\frac1n$, the sum is at most $Cn^{-1}\sum_k(k/n)^{2\beta}\le Cn^{-2\beta-1}$, because $2\beta<-1$. If $\alpha>\frac1n$, the terms with $k\le\alpha n$ contribute at most $C(n\alpha)^{-1}\sum_{k\le\alpha n}(k/n)^{2\beta+1}\le C\alpha^{2\beta+1}$, because $2\beta+1>-1$, and the terms with $k>\alpha n$ at most $Cn^{-1}\sum_{k>\alpha n}(k/n)^{2\beta}\le C\alpha^{2\beta+1}$. By \eqref{eq:Dbound}, \eqref{eq:esize} and \eqref{eq:musum} with $\alpha=\varphi(t)$,
\begin{equation}\label{eq:Dterm}
\Bigl|e(t)\sum_k\mu_k\,D(t,z_k)\Bigr|\ \le\ \frac Cn\qquad(-1<t<1,\ t\ne z_k).
\end{equation}

\emph{Step 4: the Markov term.} Let $N_\beta\varphi(t)\ge1$. By Lemma~\ref{lem:secondkind}(a), $A(t)=\frac{t\varphi(t)}{2N_\beta}\bigl[p_n(t)^2(\Hil W)(t)-p_n(t)\widetilde Q_n(t)\bigr]$. Here $\varphi|p_n\widetilde Q_n|\le2e^{c_\beta}$ by Lemma~\ref{lem:secondkind}(b), and $\varphi\,p_n^2\,|\Hil W|\le\pi\cot(\pi\beta)\,\varphi\,p_n^2W\le C$ by Lemma~\ref{lem:secondkind}(c) and Lemma~\ref{lem:gjest}(b), which applies because $1-|t|\ge\frac12\varphi(t)^2\ge\frac12n^{-2}$. So $|A(t)|\le C/n$.

\emph{Step 5: the bulk and the transition zones.} Let $N_\beta\varphi(t)\ge1$ and $t\ne z_k$. By \eqref{eq:Lminus1}, $\varphi(L_z-1)=(2\beta+2)(A-m_0\varphi e)\le(2\beta+2)|A|$. With \eqref{eq:fejeridentity}, \eqref{eq:Dterm} and Step~4,
\[
\begin{aligned}
\sum_k\varphi(z_k)\,\ell_k(t)^2-\varphi(t)&{}=\Bigl[A+e\sum_k\mu_kD(t,z_k)\Bigr]+\varphi\,(L_z-1)\\
&{}\le\ (2\beta+3)\,|A|+\frac Cn\ \le\ \frac Cn,
\end{aligned}
\]
and $|L_z-1|\le(2\beta+2)(|A|/\varphi+m_0e)\le C/(n\varphi(t))$, because $e\le C/n$ by \eqref{eq:esize}.

\emph{Step 6: the zones of the endpoints.} Let $N_\beta\varphi(t)<1$ and, by symmetry, $t\ge0$; then $1-t\le\varphi(t)^2<N_\beta^{-2}$ and $e(t)\le Cn^{2\beta}$ by \eqref{eq:esize}. For the nodes with $1-z_k\ge2(1-t)$ we have $|t-z_k|\ge\frac12(1-z_k)\ge\frac14\varphi(z_k)^2$, so by \eqref{eq:ellsquare} $\varphi(z_k)\ell_k(t)^2\le16\,e(t)\mu_k/\varphi(z_k)\le Cn^{2\beta-1}\varphi(z_k)^{2\beta}$, and the sum of these terms is at most $Cn^{-1}\sum_{j\ge1}j^{2\beta}\le C/n$. The other nodes have $\varphi(z_k)^2\le2(1-z_k)<4N_\beta^{-2}$, and by (a) they contribute at most $2N_\beta^{-1}L_z(t)\le C/n$. So $\sum_k\varphi(z_k)\ell_k(t)^2\le C/n$, and (c) is trivial in this zone, by (a).

Steps 5 and 6 give (b) and (c) for all $t\in[-1,1]$ different from the nodes, and both sides are continuous.
\end{proof}
\begin{theorem}[The defect function of the Gauss--Gegenbauer nodes]\label{thm:gjdefect}
Let $-1<\beta<-\frac12$ and $z_n:=Z_n(\beta,\beta)$.
\begin{enumerate}
\item[(a)] There are $A_\beta$ and $n_0$ such that
\[
d_{z_n}(t)\ \le\ \frac{A_\beta}{n^2}\qquad\text{for all }t\in[-1,1]\text{ and }n\ge n_0 .
\]
\item[(b)] For every $\varepsilon\in(0,\frac\pi2)$ there are $A$ and $n_1$ such that, for $\varepsilon\le\theta\le\pi-\varepsilon$ and $n\ge n_1$,
\[
|d_{z_n}(\cos\theta)|\le\frac A{n^2}\qquad\text{and}\qquad\Bigl|\frac{\dd}{\dd\theta}\,d_{z_n}(\cos\theta)\Bigr|\le\frac An .
\]
\item[(c)] $0\le\|\ell_k\|^2-\lambda_n(z_k)\le C/n^2$ for all $k$, and $\lambda_{\min}(\mathbf C(z_n))\ge c>0$; these two statements hold for all $-1<\beta<0$.
\end{enumerate}
\end{theorem}
\begin{proof}
By Theorem~\ref{thm:prufer-lambda}, with $N=n-\frac12$,
\begin{equation}\label{eq:lambdalower}
\Bigl|\lambda_n(\cos\theta)-\frac\pi n\sin\theta\Bigr|\ \le\ \frac C{n^2}\qquad(0\le\theta\le\pi),
\end{equation}
with an absolute constant $C$. Indeed, if $N\sin\theta\ge1$, then $\lambda_n=\frac2{K_n}\sin\theta\,\chi'E$ with $\frac2{K_n}=\frac{\pi}{nN}(1+O(n^{-2}))$, $|\sin\theta\,\chi'-N\sin\theta|\le\frac12$ by \eqref{eq:oscdef} and $|E-1|\le C(N\sin\theta)^{-2}$; if $N\sin\theta<1$, both $\lambda_n$ and $\frac\pi n\sin\theta$ are at most $C/n^2$, by the Christoffel bound $n\lambda_n(\cos\theta)\le C(\sin\theta+\frac1n)$.

(a) By Corollary~\ref{cor:opconc}(c), Lemma~\ref{lem:amplitude}(d) and Proposition~\ref{prop:fejersum}(a),(b),
\[
h_{z_n}(t)\ \le\ \sum_k\Bigl(\frac\pi n\,\varphi(z_k)+\frac C{n^2}\Bigr)\ell_k(t)^2\ \le\ \frac\pi n\,\varphi(t)+\frac C{n^2}\qquad(-1\le t\le1),
\]
and \eqref{eq:lambdalower} gives $d_{z_n}=h_{z_n}-\lambda_n\le C/n^2$.

(b) By Lemma~\ref{lem:defect}, $d_{z_n}\ge\lambda_n(L_z^2-1)$, and by Proposition~\ref{prop:fejersum}(a),(c) and $n\lambda_n\le C$ the right side is at least $-C/n^2$ on $[\frac\varepsilon2,\pi-\frac\varepsilon2]$. Together with (a) this gives $|d_{z_n}(\cos\theta)|\le A/n^2$ there. The bound for the derivative on $[\varepsilon,\pi-\varepsilon]$ follows as in Step~7 of the proof of Proposition~\ref{prop:bulkdefect}, which uses only this bound on $[\frac\varepsilon2,\pi-\frac\varepsilon2]$, the fact that $h_zK_n(x,x)-1$ is a polynomial of degree at most $4n-4$, and Bernstein's inequality.

(c) Let $-1<\beta<0$. By Corollary~\ref{cor:opconc}(a), Lemma~\ref{lem:amplitude}(d) and \eqref{eq:lambdalower}, $0\le b_k-\lambda_n(z_k)\le m_k-\lambda_n(z_k)\le C/n^2$. By the same estimates $\lambda_n(z_k)/m_k\ge1-C/(n\varphi(z_k))$, and by (F2), for the Legendre weight and for $W$, $\lambda_n(z_k)/m_k\ge c$ for all $k$; so Corollary~\ref{cor:opconc}(b) gives the lower bound for $\lambda_{\min}(\mathbf C)$.
\end{proof}
\subsection{The term $D$ as a distance of discrete reproducing kernels}\label{subsec:relenergy}
For a system $\mathbf z$ of $n$ distinct nodes in $[-1,1]$, with the node polynomial $\omega_{\mathbf z}(x)=\prod_j(x-z_j)$ and the fundamental polynomials $\ell^{\mathbf z}_j$, let
\begin{equation}\label{eq:Hz}
H_{\mathbf z}(x,t):=\sum_{j=1}^n\ell^{\mathbf z}_j(x)\,\ell^{\mathbf z}_j(t),\qquad W_{\mathbf z}(t):=\sum_{j=1}^n\frac1{\omega_{\mathbf z}'(z_j)^2\,(t-z_j)} .
\end{equation}

\begin{proposition}[The discrete reproducing kernel]\label{prop:relenergy}
Let $\mathbf y$ and $\mathbf z$ be systems of $n$ distinct nodes in $[-1,1]$.
\begin{enumerate}
\item[(a)] $H_{\mathbf z}$ is the reproducing kernel of the polynomials of degree less than $n$ with respect to the counting measure of the nodes: $q(x)=\sum_jH_{\mathbf z}(x,z_j)\,q(z_j)$ for every such polynomial $q$. Moreover $H_{\mathbf z}(\cdot,z_k)=\ell^{\mathbf z}_k$, $H_{\mathbf z}(t,t)=\mathcal L_{\mathbf z}(t)$, and $h_{\mathbf z}(t)=\|H_{\mathbf z}(\cdot,t)\|^2$ for the function $h_{\mathbf z}$ of~\eqref{eq:defectdef}.
\item[(b)] For real $x\ne t$ that are not nodes of $\mathbf z$,
\[
H_{\mathbf z}(x,t)=\omega_{\mathbf z}(x)\,\omega_{\mathbf z}(t)\,\frac{W_{\mathbf z}(x)-W_{\mathbf z}(t)}{t-x}.
\]
\item[(c)] Let $\mathsf H:=\bigl(H_{\mathbf z}(y_i,y_k)\bigr)_{i,k}$, let $\Gamma_{\mathbf y}:=(\langle\ell^{\mathbf y}_i,\ell^{\mathbf y}_k\rangle)_{i,k}$ be the Gram matrix of the fundamental polynomials of $\mathbf y$, $\lambda_k:=\lambda_n(y_k)$, and let $\mathsf C_{\mathbf y}$ be the normalized kernel matrix of $\mathbf y$. Then
\begin{equation}\label{eq:Dkernel}
\begin{aligned}
D(\mathbf y;\mathbf z)&{}=\sum_{k=1}^n\bigl\|H_{\mathbf z}(\cdot,y_k)-H_{\mathbf y}(\cdot,y_k)\bigr\|^2\\
&{}=\operatorname{tr}\bigl[(\mathsf H-\mathrm{Id})\,\Gamma_{\mathbf y}\,(\mathsf H-\mathrm{Id})\bigr],
\end{aligned}
\end{equation}
and consequently
\begin{equation}\label{eq:Denergy}
\frac{\min_k\lambda_k}{\lambda_{\max}(\mathsf C_{\mathbf y})}\,\bigl\|\mathsf H-\mathrm{Id}\bigr\|_F^2\ \le\ D(\mathbf y;\mathbf z)\ \le\ \frac{\max_k\lambda_k}{\lambda_{\min}(\mathsf C_{\mathbf y})}\,\bigl\|\mathsf H-\mathrm{Id}\bigr\|_F^2 .
\end{equation}
\item[(d)] Let $\mathbf z=Z_n(\beta,\beta)$ with $-1<\beta<0$, in the notation of Section~\ref{subsec:gegenbauer}, let $m_0=\int_{-1}^1W$, and put $\mathfrak N_n(x):=(1-x^2)\bigl(p_n(x)\,(\Hil W)(x)-\widetilde Q_n(x)\bigr)+m_0\,x\,p_n(x)$ for $-1<x<1$. Then, for $x\ne t$ in $(-1,1)$,
\begin{equation}\label{eq:Hgegenbauer}
H_{\mathbf z}(x,t)=\frac{p_n(t)\,\mathfrak N_n(x)-p_n(x)\,\mathfrak N_n(t)}{2N_\beta\,(t-x)} .
\end{equation}
\item[(e)] For the same systems, with $p=-\beta$, $m_k$ and $S_n$ as in Lemma~\ref{lem:opconc} and $a=\sqrt{1+\lambda}$, the function $h_{\mathbf z}$ of~\eqref{eq:defectdef} is
\begin{equation}\label{eq:hexact}
\begin{aligned}
&h_{\mathbf z}(t)=\sum_{k=1}^nm_k\,\ell_k(t)^2\\
&\qquad{}-\frac{\sin p\pi}{2\pi}\int_0^\infty\lambda^{p}\,\frac{S_n(a)\,\bigl(H_{\mathbf z}(a,t)^2+H_{\mathbf z}(-a,t)^2\bigr)}{a\,p_n(a)^2}\dd\lambda\\
&\qquad(-1\le t\le1).
\end{aligned}
\end{equation}
\end{enumerate}
\end{proposition}
\begin{proof}
(a) Since $\ell^{\mathbf z}_i(z_j)=\delta_{ij}$, we have $H_{\mathbf z}(x,z_j)=\ell^{\mathbf z}_j(x)$, and $\sum_j\ell^{\mathbf z}_j(x)q(z_j)=q(x)$ for polynomials of degree less than $n$. The value on the diagonal is the definition of $\mathcal L_{\mathbf z}$ in Lemma~\ref{lem:defect}, and $h_{\mathbf z}(t)=\|\sum_j\ell^{\mathbf z}_j(t)\ell^{\mathbf z}_j\|^2$ by~\eqref{eq:defectdef}.

(b) We have $\ell^{\mathbf z}_j(x)\ell^{\mathbf z}_j(t)=\omega_{\mathbf z}(x)\omega_{\mathbf z}(t)\,\omega_{\mathbf z}'(z_j)^{-2}(x-z_j)^{-1}(t-z_j)^{-1}$ and $(x-z_j)^{-1}(t-z_j)^{-1}=(t-x)^{-1}\bigl((x-z_j)^{-1}-(t-z_j)^{-1}\bigr)$.

(c) By (a) for the system $\mathbf y$, $H_{\mathbf y}(\cdot,y_k)=\ell^{\mathbf y}_k$. The polynomial $\ell^{\mathbf z}_j$ has degree less than $n$, so $\ell^{\mathbf z}_j=\sum_k\ell^{\mathbf z}_j(y_k)\ell^{\mathbf y}_k$, and therefore
\[
\sum_k\bigl\langle H_{\mathbf z}(\cdot,y_k),\ell^{\mathbf y}_k\bigr\rangle=\sum_j\Bigl\langle\ell^{\mathbf z}_j,\sum_k\ell^{\mathbf z}_j(y_k)\ell^{\mathbf y}_k\Bigr\rangle=\sum_j\|\ell^{\mathbf z}_j\|^2=I(\mathbf z).
\]
With (a), $\sum_k\|H_{\mathbf z}(\cdot,y_k)-\ell^{\mathbf y}_k\|^2=\sum_kh_{\mathbf z}(y_k)-2I(\mathbf z)+I(\mathbf y)$, which is $D(\mathbf y;\mathbf z)$ by~\eqref{eq:Dident}. The polynomial $H_{\mathbf z}(\cdot,y_k)-\ell^{\mathbf y}_k$ has degree less than $n$ and the values $(\mathsf H-\mathrm{Id})_{ik}$ at the nodes $y_i$; so it equals $\sum_i(\mathsf H-\mathrm{Id})_{ik}\ell^{\mathbf y}_i$, its norm squared is $\sum_{i,i'}(\mathsf H-\mathrm{Id})_{ik}(\Gamma_{\mathbf y})_{ii'}(\mathsf H-\mathrm{Id})_{i'k}$, and the sum over $k$ is the trace in~\eqref{eq:Dkernel}, because $\mathsf H$ is symmetric. By Lemma~\ref{lem:remainders}, $\Gamma_{\mathbf y}=\Lambda^{1/2}\mathsf C_{\mathbf y}^{-1}\Lambda^{1/2}$ with $\Lambda=\operatorname{diag}(\lambda_k)$, so $\frac{\min_k\lambda_k}{\lambda_{\max}(\mathsf C_{\mathbf y})}\mathrm{Id}\preceq\Gamma_{\mathbf y}\preceq\frac{\max_k\lambda_k}{\lambda_{\min}(\mathsf C_{\mathbf y})}\mathrm{Id}$, which gives~\eqref{eq:Denergy}.

(d) Here $\omega_{\mathbf z}=p_n/\gamma_n$, and by Lemma~\ref{lem:amplitude}(b) $\omega_{\mathbf z}'(z_j)^{-2}=\gamma_n^2\mu_j(1-z_j^2)/(2N_\beta)$. So (b) reads $H_{\mathbf z}(x,t)=p_n(x)p_n(t)\,\bigl(\mathfrak M(x)-\mathfrak M(t)\bigr)/(2N_\beta(t-x))$ with $\mathfrak M(x):=\sum_j\mu_j(1-z_j^2)/(x-z_j)$. Since $1-z_j^2=(1-x^2)+(x-z_j)(x+z_j)$ and $\sum_j\mu_jz_j=\int_{-1}^1sW(s)\dd s=0$, we get $\mathfrak M(x)=(1-x^2)M(x)+m_0x$ with the function $M$ of Lemma~\ref{lem:secondkind}, and $p_n(x)\mathfrak M(x)=\mathfrak N_n(x)$ by Lemma~\ref{lem:secondkind}(a). This gives~\eqref{eq:Hgegenbauer} for $x\ne t$ different from the nodes, and both sides are continuous on $\{x\ne t\}$.

(e) Apply~\eqref{eq:opconcexact} to the polynomial $q:=H_{\mathbf z}(\cdot,t)=\sum_k\ell_k(t)\ell_k$, which has degree less than $n$: $q(z_k)=\ell_k(t)$, and $\|q\|^2=h_{\mathbf z}(t)$ by (a).
\end{proof}
\subsection{The limit profile of the defect function, and the deficit of an arbitrary sequence}\label{subsec:profile}
In this subsection and the next, $-1<\beta<-\frac12$ unless another range is stated, $p:=-\beta$, $f:=1/W=(1-x^2)^p$ and $\mathbf z_n:=Z_n(\beta,\beta)$. We use the notation of Sections~\ref{subsec:opconc}--\ref{subsec:relenergy}: $p_n$, $z_k=\cos\vartheta_k$, $\mu_k$, $m_k$, $N_\beta$, $\varphi$, $m_0=\int_{-1}^1W$, the solutions $y$ and $y_2$ of the differential equation of Lemma~\ref{lem:amplitude}(a) with the amplitude $a$ of $y$, the functions $\widetilde Q_n$, $\Hil W$ and $M$ of Lemma~\ref{lem:secondkind}, and
\begin{gather*}
\mathfrak N_n(x)=(1-x^2)\bigl(p_n(x)\,(\Hil W)(x)-\widetilde Q_n(x)\bigr)+m_0\,x\,p_n(x),\\
g(x)=(1-x^2)\,(\Hil W)(x)+m_0\,x,
\end{gather*}
so that $\mathfrak N_n=g\,p_n-(1-x^2)\,\widetilde Q_n$. We write $\varrho_\beta(\theta):=(\frac14-\beta^2)\sin^{-2}\theta$ for the potential in that differential equation, $a_2:=(y_2'^2+N_\beta^2\,y_2^2)^{1/2}$ for the amplitude of $y_2$, and
\[
\mathsf g_\beta(\theta):=\frac{g(\cos\theta)}{\pi\,(\sin\theta)^{2\beta+2}}\qquad(0<\theta<\pi).
\]
As before, $\chi$ is the Pr\"ufer phase of $P_{n-1}$, $N=n-\frac12$, and $C$, $c$ denote positive constants that depend only on $\beta$, and on $\varepsilon$ where this is indicated by a subscript.

\begin{lemma}[Pr\"ufer variables of the two solutions]\label{lem:pruferpair}
Let $-1<\beta<0$ and $n\ge2$. There are unique continuous functions $\varsigma$ and $\varsigma_2$ on $(0,\pi)$ with
\begin{equation}\label{eq:pruferpair}
\begin{aligned}
N_\beta\,y&=a\cos\varsigma,&\qquad y'&=-a\sin\varsigma,&\qquad\varsigma(\vartheta_1)&=\tfrac\pi2,\\
N_\beta\,y_2&=-a_2\sin\varsigma_2,&\qquad y_2'&=-a_2\cos\varsigma_2,&\qquad\varsigma_2(\tfrac\pi2)&=\varsigma(\tfrac\pi2).
\end{aligned}
\end{equation}
Put $\Delta:=\varsigma_2-\varsigma$ and $\mathsf a:=(\frac\pi2)^{1/2}\,a/N_\beta$.
\begin{enumerate}
\item[(a)] $\varsigma'=N_\beta+\frac{\varrho_\beta}{N_\beta}\cos^2\varsigma$ and $\varsigma_2'=N_\beta+\frac{\varrho_\beta}{N_\beta}\sin^2\varsigma_2$; $\varsigma(\vartheta_k)=(k-\frac12)\pi$ for $1\le k\le n$; and for $0<\theta<\pi$
\[
a\,a_2\cos\Delta=2N_\beta^2,\qquad|\Delta(\theta)|<\frac\pi2,\qquad|\Delta(\theta)|\le\frac{c_\beta\,|\cot\theta|}{N_\beta}.
\]
\item[(b)] $\mathsf a(\frac\pi2)^2=1+O(n^{-2})$; for every $\varepsilon\in(0,\frac\pi2)$ we have $|\mathsf a(\theta)^2-1|\le C_\varepsilon n^{-2}$ for $\varepsilon\le\theta\le\pi-\varepsilon$; and for all $k$
\[
m_k=\frac{\pi}{N_\beta}\,\frac{\sin\vartheta_k}{\mathsf a(\vartheta_k)^{2}},\qquad\bigl|\mathsf a(\vartheta_k)^{-2}-1\bigr|\le\frac C{n\sin\vartheta_k}.
\]
\item[(c)] For every $\varepsilon\in(0,\frac\pi2)$, $\bigl|\varsigma(\theta)-\frac\pi2-\chi(\theta)+\Phi_\beta(\theta)\bigr|\le C_\varepsilon/n$ for $\varepsilon\le\theta\le\pi-\varepsilon$.
\item[(d)] For $0<\theta<\pi$, with $x=\cos\theta$, $s=\sin\theta$ and $\mathsf g_n(\theta):=\tan\Delta(\theta)+\mathsf a(\theta)^2\,\mathsf g_\beta(\theta)$,
\begin{equation}\label{eq:pnprufer}
\begin{gathered}
p_n(x)=\sqrt{\tfrac2\pi}\;s^{-\beta-\frac12}\,\mathsf a\cos\varsigma,\\
\widetilde Q_n(x)=-\sqrt{2\pi}\;\frac{s^{\beta-\frac12}}{\mathsf a}\,\bigl(\sin\varsigma+\tan\Delta\,\cos\varsigma\bigr),\\
\mathfrak N_n(x)=\sqrt{2\pi}\;\frac{s^{\beta+\frac32}}{\mathsf a}\,\bigl(\sin\varsigma+\mathsf g_n\cos\varsigma\bigr).
\end{gathered}
\end{equation}
\end{enumerate}
\end{lemma}
\begin{proof}
A nontrivial solution of the differential equation and its derivative have no common zero, so $a>0$ and $a_2>0$ on $(0,\pi)$, and continuous functions $\varsigma$, $\varsigma_2$ with the first two relations in each line of~\eqref{eq:pruferpair} exist and are unique up to constants in $2\pi\mathbb Z$. At $\vartheta_1$ we have $y=0$ and $y'=-(\sin\vartheta_1)^{\beta+\frac32}p_n'(z_1)<0$, because $z_1$ is the largest zero of $p_n$; so $\sin\varsigma(\vartheta_1)=1$, and the normalization of $\varsigma$ is possible.

(a) Differentiating $N_\beta y=a\cos\varsigma$ and $y'=-a\sin\varsigma$ and using $y''=-(N_\beta^2+\varrho_\beta)y$ we get
\begin{gather*}
a'\cos\varsigma-a\,\varsigma'\sin\varsigma=-N_\beta\,a\sin\varsigma,\\
a'\sin\varsigma+a\,\varsigma'\cos\varsigma=\Bigl(N_\beta+\frac{\varrho_\beta}{N_\beta}\Bigr)a\cos\varsigma .
\end{gather*}
Multiplying the first equation by $-\sin\varsigma$, the second by $\cos\varsigma$, and adding gives the equation for $\varsigma'$. In the same way, the relations $a_2'\sin\varsigma_2+a_2\varsigma_2'\cos\varsigma_2=N_\beta a_2\cos\varsigma_2$ and $-a_2'\cos\varsigma_2+a_2\varsigma_2'\sin\varsigma_2=(N_\beta+\varrho_\beta/N_\beta)a_2\sin\varsigma_2$ give the equation for $\varsigma_2'$. The zeros of $y$ in $(0,\pi)$ are $\vartheta_1<\dots<\vartheta_n$, and they are the points with $\cos\varsigma=0$; there $\varsigma'=N_\beta>0$. Between two consecutive zeros $\varsigma$ stays in an interval $((j-\frac12)\pi,(j+\frac12)\pi)$; since it increases at both zeros, it starts at the lower end of this interval and arrives at the upper end. So $\varsigma(\vartheta_{k+1})=\varsigma(\vartheta_k)+\pi$, and $\varsigma(\vartheta_k)=(k-\frac12)\pi$. By~\eqref{eq:pruferpair},
\[
y\,y_2'-y'y_2=-\frac{a\,a_2}{N_\beta}\bigl(\cos\varsigma\cos\varsigma_2+\sin\varsigma\sin\varsigma_2\bigr)=-\frac{a\,a_2}{N_\beta}\cos(\varsigma_2-\varsigma),
\]
and this Wronskian equals $-2N_\beta$ (proof of Lemma~\ref{lem:secondkind}). Hence $a\,a_2\cos(\varsigma_2-\varsigma)=2N_\beta^2>0$ on $(0,\pi)$, for every choice of $\varsigma_2$. At $\frac\pi2$ either $y'=y_2=0$ or $y=y_2'=0$, by the parities used in that proof; so $\sin\varsigma=\sin\varsigma_2=0$ or $\cos\varsigma=\cos\varsigma_2=0$ there, $\varsigma_2(\frac\pi2)-\varsigma(\frac\pi2)\in\pi\mathbb Z$, and since the cosine of this number is positive, it lies in $2\pi\mathbb Z$. So the normalization of $\varsigma_2$ is possible; then $\Delta$ is continuous, $\Delta(\frac\pi2)=0$ and $\cos\Delta>0$, hence $|\Delta|<\frac\pi2$. Finally $\Delta'=\frac{\varrho_\beta}{N_\beta}(\sin^2\varsigma_2-\cos^2\varsigma)$, so $|\Delta'|\le c_\beta/(N_\beta\sin^2\theta)$ and $|\Delta(\theta)|\le c_\beta|\cot\theta|/N_\beta$.

(b) By the proof of Lemma~\ref{lem:amplitude}(a), $(a^2)'=-2\varrho_\beta\,yy'=-\varrho_\beta\,(y^2)'$. An integration by parts gives
\[
a(\theta)^2-a(\tfrac\pi2)^2=-\varrho_\beta(\theta)\,y(\theta)^2+\varrho_\beta(\tfrac\pi2)\,y(\tfrac\pi2)^2+\int_{\pi/2}^\theta\varrho_\beta'\,y^2 .
\]
On $[\varepsilon,\pi-\varepsilon]$ the functions $\varrho_\beta$ and $\varrho_\beta'$ are bounded, and $y^2\le a^2/N_\beta^2\le C_\varepsilon\,a(\frac\pi2)^2/N_\beta^2$ by Lemma~\ref{lem:amplitude}(a); so $|a(\theta)^2/a(\frac\pi2)^2-1|\le C_\varepsilon n^{-2}$ there. For $a(\frac\pi2)^2$ we use the two formulas in the proof of Lemma~\ref{lem:amplitude}(c) and the expansion $\Gamma(w+\alpha_1)/\Gamma(w+\alpha_2)=w^{\alpha_1-\alpha_2}\bigl(1+\frac{(\alpha_1-\alpha_2)(\alpha_1+\alpha_2-1)}{2w}+O(w^{-2})\bigr)$ as $w\to\infty$ \cite[\S5.11(iii)]{DLMF}, with $w:=\frac12N_\beta$. If $n=2m$, then $m+\frac12=w+\frac14-\frac\beta2$, $m+1=w+\frac34-\frac\beta2$, $m+\beta+\frac12=w+\frac14+\frac\beta2$ and $m+\beta+1=w+\frac34+\frac\beta2$, so
\[
\begin{aligned}
\frac{\Gamma(m+\frac12)\,\Gamma(m+\beta+\frac12)}{\Gamma(m+1)\,\Gamma(m+\beta+1)}&{}=\frac1w\Bigl(1+\frac\beta{4w}+O(w^{-2})\Bigr)\Bigl(1-\frac\beta{4w}+O(w^{-2})\Bigr)\\
&{}=\frac2{N_\beta}\bigl(1+O(n^{-2})\bigr),
\end{aligned}
\]
and $a(\frac\pi2)^2=N_\beta^2\,p_{2m}(0)^2=\frac{2N_\beta^2}\pi(1+O(n^{-2}))$. If $n=2m+1$, then $m+\frac32=w+\frac34-\frac\beta2$, $m+1=w+\frac14-\frac\beta2$, $m+\beta+\frac32=w+\frac34+\frac\beta2$ and $m+\beta+1=w+\frac14+\frac\beta2$; the quotient of Gamma functions in the formula for $p_{2m+1}'(0)^2$ is $w(1-\frac\beta{4w}+O(w^{-2}))(1+\frac\beta{4w}+O(w^{-2}))=\frac12N_\beta(1+O(n^{-2}))$, and again $a(\frac\pi2)^2=\frac{2N_\beta^2}\pi(1+O(n^{-2}))$. This proves the first two statements. The formula for $m_k$ is Lemma~\ref{lem:amplitude}(b). By Lemma~\ref{lem:amplitude}(a) and (F1), $\mathsf a(\vartheta_k)^2/\mathsf a(\frac\pi2)^2$ lies between $e^{-x}$ and $e^{x}$ with $x:=c_\beta|\cot\vartheta_k|/N_\beta\le C/(n\sin\vartheta_k)\le C$, which gives the last bound.

(c) Let $\omega:=\varsigma-\frac\pi2-\chi+\Phi_\beta$. By (a), by $\chi'=N-\frac12\operatorname{osc}$ \eqref{eq:oscdef}, and since $N_\beta-N-(\beta+1)=0$, we have $\omega'=\frac{\varrho_\beta}{N_\beta}\cos^2\varsigma+\frac12\operatorname{osc}$, so $|\omega'|\le C_\varepsilon$ on $[\frac\varepsilon2,\pi-\frac\varepsilon2]$. At the nodes, $\omega(\vartheta_k)=(k-1)\pi-\chi(\vartheta_k)+\Phi_\beta(\vartheta_k)$ is minus the residual $\delta_k$ of Proposition~\ref{prop:jacobilayer}, so $|\omega(\vartheta_k)|\le C/\min(k,n+1-k)$, which is at most $C_\varepsilon/n$ for the nodes in $[\frac\varepsilon2,\pi-\frac\varepsilon2]$, by (F1). Every $\theta\in[\varepsilon,\pi-\varepsilon]$ has such a node within the distance $C/n$, for large $n$; this gives (c).

(d) By the definitions of $y$, $y_2$ and $\mathsf a$: $p_n(x)=s^{-\beta-\frac12}y=s^{-\beta-\frac12}\frac a{N_\beta}\cos\varsigma$, which is the first formula, and $\widetilde Q_n(x)=W(x)\,s^{-\beta-\frac12}y_2=-s^{\beta-\frac12}\frac{a_2}{N_\beta}\sin\varsigma_2$. By (a), $\frac{a_2}{N_\beta}=\frac{2N_\beta}{a\cos\Delta}=\frac{\sqrt{2\pi}}{\mathsf a\cos\Delta}$, and $\sin\varsigma_2=\sin\varsigma\cos\Delta+\cos\varsigma\sin\Delta$; this is the second formula. The third follows from $\mathfrak N_n=g\,p_n-(1-x^2)\widetilde Q_n$ and $g(x)=\pi s^{2\beta+2}\mathsf g_\beta(\theta)$.
\end{proof}

By (c), the Pr\"ufer phase of the Gegenbauer function $y$, shifted by $\frac\pi2$, is the phase of a point relative to $\Phi_\beta$, up to $O(\frac1n)$ in the bulk. So by (d) and (b) the functions $p_n$ and $\mathfrak N_n$ are, in the bulk and up to $O(\frac1n)$, explicit functions of $\theta$ and of $\delta=\chi(\theta)-\Phi_\beta(\theta)$:
\begin{equation}\label{eq:pnlimit}
\begin{gathered}
p_n(\cos\theta)=-\sqrt{\tfrac2\pi}\;s^{-\beta-\frac12}\sin\delta+O_\varepsilon\bigl(\tfrac1n\bigr),\\
\mathfrak N_n(\cos\theta)=\sqrt{2\pi}\;s^{\beta+\frac32}\bigl(\cos\delta-\mathsf g_\beta(\theta)\sin\delta\bigr)+O_\varepsilon\bigl(\tfrac1n\bigr)
\end{gathered}
\end{equation}
uniformly for $\varepsilon\le\theta\le\pi-\varepsilon$, because $\cos\varsigma=-\sin\delta+O_\varepsilon(\frac1n)$, $\sin\varsigma=\cos\delta+O_\varepsilon(\frac1n)$, $|\tan\Delta|\le C_\varepsilon/n$ and $\mathsf g_\beta$ is bounded there.

The limit profile contains three integrals. For $|x|<1$ let
\begin{equation}\label{eq:Psibeta}
\begin{aligned}
\Psi_n(x)&:=\int_{-1}^1f[x,t]\,p_n(t)^2W(t)\dd t,\\
\Psi_\beta(x)&:=\frac1\pi\int_{-1}^1f[x,t]\,\frac{\dd t}{\sqrt{1-t^2}}\\
&\phantom{:}=\frac{B(-\frac12,p+\frac12)}{\pi}\;x\;{}_2F_1\bigl(1,1-p;\tfrac32;x^2\bigr).
\end{aligned}
\end{equation}
So $\Psi_n$ is the function $\Psi$ of Lemma~\ref{lem:gram} for $\sigma=W\dd x$ and $f$, as in the proof of Lemma~\ref{lem:opconc}. The closed form of $\Psi_\beta$ follows from Lemma~\ref{lem:hilbert}: $f[x,t]\,(1-t^2)^{-1/2}=\bigl(f(x)(1-t^2)^{-1/2}-(1-t^2)^{p-\frac12}\bigr)/(x-t)$, the principal value integral of the first term vanishes (the case $\nu=-\frac12$ of that lemma), and the second gives $-\frac1\pi\Hil[(1-t^2)^{p-\frac12}](x)$. With the function $D(x,t)$ of Step~2 of the proof of Proposition~\ref{prop:fejersum} and $\varkappa_k:=\mu_k(1-z_k^2)$, let
\begin{equation}\label{eq:limitints}
\begin{aligned}
\mathfrak D(x)&:=\int_{-1}^1W(t)\,D(x,t)\dd t,\\
\mathfrak B_1(x)&:=\int_{-1}^1(1-t^2)\,W(t)\,\Psi_\beta[x,x,t]\dd t,\\
\mathfrak B_2(x)&:=\int_{-1}^1\!\!\int_{-1}^1(1-t^2)(1-t'^2)\,W(t)\,W(t')\,\Psi_\beta[t,x,x,t']\dd t\dd t' .
\end{aligned}
\end{equation}

\begin{lemma}\label{lem:threesums}
Let $0<\varepsilon<\frac\pi2$ and $K:=[-\cos\varepsilon,\cos\varepsilon]$.
\begin{enumerate}
\item[(a)] $\Psi_n\in C^\infty(-1,1)$, and $\Psi_n^{(j)}\to\Psi_\beta^{(j)}$ uniformly on $K$ for $j=0,1,2,3$.
\item[(b)] There are $c_0>0$ and $C$ such that $1-|z_k|\ge c_0n^{-2}$ for all $k$ and
\begin{gather*}
|\Psi_n(x)|\le C,\qquad|\Psi_n'(x)|\le C\,(1-|x|)^{p-\frac32}\\
\text{whenever }1-|x|\ge c_0n^{-2};
\end{gather*}
the function $\Psi_\beta$ satisfies the same two bounds for all $x\in(-1,1)$.
\item[(c)] The integrals~\eqref{eq:limitints} converge absolutely, the functions $\mathfrak D$, $\mathfrak B_1$, $\mathfrak B_2$ are continuous on $(-1,1)$, and uniformly for $x\in K$
\begin{gather*}
\sum_k\mu_kD(x,z_k)\to\mathfrak D(x),\quad\ \sum_k\varkappa_k\Psi_n[x,x,z_k]\to\mathfrak B_1(x),\\
\sum_{j,k}\varkappa_j\varkappa_k\Psi_n[z_j,x,x,z_k]\to\mathfrak B_2(x).
\end{gather*}
\end{enumerate}
\end{lemma}
\begin{proof}
(a) Let $j\le3$. The function $(x,t)\mapsto\partial_x^jf[x,t]$ is continuous on $K\times[-1,1]$: for $t$ in a compact neighbourhood $K'\subset(-1,1)$ of $K$ it is a constant multiple of a divided difference of the function $f$, which is smooth on $(-1,1)$, and for $t\notin K'$ we have $f[x,t]=(f(x)-f(t))/(x-t)$ with $|x-t|\ge c>0$ and $f$ continuous on $[-1,1]$. So $\Psi_n$ may be differentiated under the integral sign, and the functions $\partial_x^jf[x,\cdot]$, $x\in K$, form a bounded and equicontinuous family in $C[-1,1]$. The probability measures $p_n^2W\dd t$ converge weakly to $\frac1\pi(1-t^2)^{-1/2}\dd t$ (Section~\ref{subsec:gjweights}), and weak convergence is uniform on such families.

(b) The bound for the nodes follows from (F1). Since $|u_1^p-u_2^p|\le|u_1-u_2|^p$ for $u_1,u_2\ge0$, we have $|f(x)-f(t)|\le4|x-t|^p$ on $[-1,1]$, so $|f[x,t]|\le4|x-t|^{p-1}$. Let $0\le x<1$ and $u:=1-x\ge c_0n^{-2}$. On $\{|t-x|\le\frac u2\}$ we have $p_n^2W\le Cu^{-1/2}$ by Lemma~\ref{lem:gjest}(b), and $\int|x-t|^{p-1}\dd t\le Cu^p$ there. On $\{t>x+\frac u2\}$, $|x-t|^{p-1}\le Cu^{p-1}$ and $\int_{1-t<u/2}p_n^2W\le C(\sqrt u+\frac1n)\le C\sqrt u$. On $\{-\frac12\le t<x-\frac u2\}$, $p_n(t)^2W(t)\le C(1-t)^{-1/2}\le C(x-t)^{-1/2}$, and $\int_0^2\tau^{p-\frac32}\dd\tau<\infty$ because $p>\frac12$. On the rest of $[-1,1]$, $|x-t|\ge\frac14$ and $\int p_n^2W=1$. So $|\Psi_n(x)|\le C(u^{p-\frac12}+1)\le C$; the case $x<0$ is symmetric. The bound for $\Psi_n'(x)=\int f[x,x,t]\,p_n(t)^2W(t)\dd t$ is Lemma~\ref{lem:gjest}(c) for $V=W$ and the function $f=(1-t)^p(1+t)^p$, with $\kappa=p$, when $\frac12\le|x|\le1-c_0n^{-2}$; for $|x|\le\frac12$ the function $f[x,x,\cdot]$ is bounded on $[-1,1]$. For $\Psi_\beta$ the same proofs apply with $\frac1\pi(1-t^2)^{-1/2}$ in place of $p_n^2W$, for all $x$ (the second choice in Lemma~\ref{lem:gjest}(c)).

(c) Let $x\in K$, $K':=[-\cos\frac\varepsilon2,\cos\frac\varepsilon2]$, and let $\Psi$ be $\Psi_n$ or $\Psi_\beta$; in the first case the points $t$, $t'$ below are restricted to $\{1-|t|\ge c_0n^{-2}\}$, an interval that contains all nodes. \emph{Bounds.} For $t\in K'$, $|\Psi[x,x,t]|\le\frac12\sup_{K'}|\Psi''|\le C_\varepsilon$ by (a); for $t\notin K'$, $|t-x|\ge c_\varepsilon$ and $\Psi[x,x,t]=(\Psi(t)-\Psi(x)-\Psi'(x)(t-x))/(t-x)^2$ is bounded by (a) and (b). So $|\Psi[x,x,t]|\le C_\varepsilon$. Let $F(t):=\Psi[t,x,x]$, so that $\Psi[t,x,x,t']=F[t,t']$, with $F[t,t]=F'(t)$. For $t\in K'$, $|F'(t)|\le C\sup_{K'}|\Psi'''|\le C_\varepsilon$, and for $t\notin K'$, $F'(t)=(\Psi'(t)-\Psi'(x))/(t-x)^2-2F(t)/(t-x)$, so that $|F'(t)|\le C_\varepsilon(1-|t|)^{p-\frac32}$ in both cases, by (b). Since $1-|\cdot|$ is concave, $1-|t'+w(t-t')|\ge w\,(1-|t|)$ for $0\le w\le1$, and therefore
\[
\begin{aligned}
\bigl|\Psi[t,x,x,t']\bigr|&{}=\Bigl|\int_0^1F'\bigl(t'+w(t-t')\bigr)\dd w\Bigr|\\
&{}\le C_\varepsilon\,(1-|t|)^{p-\frac32}\int_0^1w^{p-\frac32}\dd w\le C_\varepsilon\,(1-|t|)^{p-\frac32}.
\end{aligned}
\]
\emph{Tails.} By Section~\ref{subsec:gjweights}, $\mu_k\le Cn^{-1}W(z_k)\varphi(z_k)$, so with $u_k:=1-|z_k|$ we have $\varkappa_k\le Cn^{-1}u_k^{\frac32-p}$ and $\varkappa_k\le2\mu_ku_k$; and $\#\{k:u_k\le\eta\}\le C(n\sqrt\eta+1)$ for $0<\eta<1$, by (F1). Hence the terms with $u_k\le\eta$ contribute at most $C_\varepsilon\eta$ to the second sum in (c), and the terms with $u_j\le\eta$ or $u_k\le\eta$ contribute at most $2C_\varepsilon\sum_{u_j\le\eta}\varkappa_ju_j^{p-\frac32}\sum_k\varkappa_k\le C_\varepsilon(\sqrt\eta+\frac1n)$ to the third. In the same way the parts of the integrals $\mathfrak B_1$ and $\mathfrak B_2$ over $\{1-|t|\le\eta\}$ are at most $C_\varepsilon\eta$ and $C_\varepsilon\sqrt\eta$, because $(1-t^2)W(t)(1-|t|)^{p-\frac32}\le2(1-|t|)^{-1/2}$; in particular these integrals converge absolutely. \emph{The main parts.} On $\{|t|,|t'|\le1-\eta\}$ the functions $\Psi_n[x,x,t]$ and $\Psi_n[t,x,x,t']$ converge to those of $\Psi_\beta$, uniformly in $t$, $t'$ and $x\in K$, by (a) and the integral representations of divided differences. The Gauss rules $\sum_k\mu_k\delta_{z_k}$ converge weakly to $W\dd t$, their products converge weakly to $W\dd t\otimes W\dd t'$, the limit measures do not charge the boundaries of these sets, and the functions $(1-t^2)\Psi_\beta[x,x,t]$ and $(1-t^2)(1-t'^2)\Psi_\beta[t,x,x,t']$, $x\in K$, are bounded and equicontinuous there. So the main parts of the sums converge to the main parts of the integrals, uniformly on $K$, and $\eta\to0$ gives the second and the third limit. For the first, $D$ extends continuously to $K\times[-1,1]$, by its definition for $t\ne x$ and by the integral representation in the proof of Proposition~\ref{prop:fejersum} near the diagonal; so the functions $D(x,\cdot)$, $x\in K$, are bounded and equicontinuous on $[-1,1]$. The continuity of the three limit functions follows from the same bounds.
\end{proof}

For $0<\theta<\pi$, with $x=\cos\theta$ and $s=\sin\theta$, put
\begin{align*}
\mathfrak a_1(\theta)&:=\pi(2\beta+3)\,x-s\,\mathfrak B_1(x),\\
\mathfrak a_2(\theta)&:=-m_0\,s^{-2\beta-2}\bigl((2\beta+3)\,x^2+(2\beta+2)\,s^2\bigr)+s^{-2\beta-1}\Bigl(\mathfrak D(x)+\frac{\mathfrak B_2(x)}{2\pi}\Bigr),\\
\mathfrak a_3(\theta)&:=\frac\pi2\,s^{2\beta+3}\,\Psi_\beta'(x),
\end{align*}
and for real $\delta$ let
\begin{equation}\label{eq:profile}
\begin{aligned}
\mathfrak p_\beta(\theta,\delta):={}&-\pi\bigl(\beta+\tfrac12\bigr)\sin\theta+\frac\pi2\sin\bigl(\theta+2\Phi_\beta(\theta)+2\delta\bigr)\\
&-\mathfrak a_1\sin\delta\,\bigl(\cos\delta-\mathsf g_\beta\sin\delta\bigr)+\mathfrak a_2\sin^2\delta\\
&+\mathfrak a_3\,\bigl(\cos\delta-\mathsf g_\beta\sin\delta\bigr)^2 ,
\end{aligned}
\end{equation}
with $\mathfrak a_j=\mathfrak a_j(\theta)$ and $\mathsf g_\beta=\mathsf g_\beta(\theta)$. This function is continuous on $(0,\pi)\times\mathbb R$ and $\pi$-periodic in $\delta$: with $\mathfrak b:=\mathfrak a_1\mathsf g_\beta+\mathfrak a_2+\mathfrak a_3\mathsf g_\beta^2$,
\begin{equation}\label{eq:profiletrig}
\begin{gathered}
\mathfrak p_\beta(\theta,\delta)=\mathfrak p_0(\theta)+\mathfrak p_{\rm c}(\theta)\cos2\delta+\mathfrak p_{\rm s}(\theta)\sin2\delta,\\
\mathfrak p_0:=-\pi\bigl(\beta+\tfrac12\bigr)\sin\theta+\tfrac12(\mathfrak a_3+\mathfrak b),\\
\mathfrak p_{\rm c}:=\tfrac\pi2\sin(\theta+2\Phi_\beta)+\tfrac12(\mathfrak a_3-\mathfrak b),\\
\mathfrak p_{\rm s}:=\tfrac\pi2\cos(\theta+2\Phi_\beta)-\tfrac12(\mathfrak a_1+2\mathfrak a_3\mathsf g_\beta).
\end{gathered}
\end{equation}
For a complex number $v$ with $|v|=1$ we put $\mathfrak p_\beta(\theta;v):=\mathfrak p_0(\theta)+\operatorname{Re}\bigl[(\mathfrak p_{\rm c}(\theta)-i\,\mathfrak p_{\rm s}(\theta))\,e^{-2i\Phi_\beta(\theta)}\,v\bigr]$, so that $\mathfrak p_\beta(\theta;e^{2i(\Phi_\beta(\theta)+\delta)})=\mathfrak p_\beta(\theta,\delta)$.

\begin{proposition}[The limit profile of the defect function]\label{prop:profile}
Let $-1<\beta<-\frac12$ and $0<\varepsilon<\frac\pi2$. Then
\[
\sup_{\varepsilon\le\theta\le\pi-\varepsilon}\Bigl|\,n^2\,d_{\mathbf z_n}(\cos\theta)-\mathfrak p_\beta\bigl(\theta,\chi(\theta)-\Phi_\beta(\theta)\bigr)\Bigr|\ \longrightarrow\ 0\qquad(n\to\infty).
\]
\end{proposition}
\begin{proof}
Let $K=[-\cos\varepsilon,\cos\varepsilon]$, $x=\cos\theta\in K$, $s=\sin\theta$ and $\delta=\chi(\theta)-\Phi_\beta(\theta)$. All error terms below are uniform on $K$. By~\eqref{eq:pnlimit}, $p_n$ and $\mathfrak N_n$ are bounded on $K$.

\emph{Step 1: two parts.} By~\eqref{eq:defectdef} and Lemma~\ref{lem:gram} for $\sigma=W\dd x$ and $f$ (see the proof of Lemma~\ref{lem:opconc}),
\begin{gather*}
h_{\mathbf z_n}(x)=\sum_{j,k}\ell_j(x)\,\ell_k(x)\,\langle\ell_j,\ell_k\rangle=T_1(x)+T_2(x),\\
T_1(x):=\sum_km_k\,\ell_k(x)^2,\qquad T_2(x):=\sum_{j,k}\frac{\ell_j(x)\,\ell_k(x)}{p_n'(z_j)\,p_n'(z_k)}\,\Psi_n[z_j,z_k].
\end{gather*}

\emph{Step 2: the diagonal part.} By Lemma~\ref{lem:pruferpair}(b),
\[
T_1(x)-\frac\pi{N_\beta}\sum_k\varphi(z_k)\,\ell_k(x)^2=\frac\pi{N_\beta}\sum_k\varphi(z_k)\,\bigl(\mathsf a(\vartheta_k)^{-2}-1\bigr)\,\ell_k(x)^2 .
\]
The nodes with $\vartheta_k\in[\frac\varepsilon2,\pi-\frac\varepsilon2]$ contribute at most $C_\varepsilon n^{-3}\sum_k\ell_k(x)^2\le C_\varepsilon n^{-3}$ to the right side, by Proposition~\ref{prop:fejersum}(a). For the other nodes $\varphi(z_k)|\mathsf a(\vartheta_k)^{-2}-1|\le C/n$, and $\ell_k(x)^2\le C_\varepsilon n^{-1}\mu_k$ by~\eqref{eq:ellsquare}, because $|x-z_k|\ge c_\varepsilon$ and $p_n(x)^2\le C_\varepsilon$; since $\sum_k\mu_k=m_0$, they contribute at most $C_\varepsilon n^{-3}$ as well. Next, by~\eqref{eq:fejeridentity} and~\eqref{eq:Lminus1}, with $e=p_n^2/(2N_\beta)$,
\[
\begin{aligned}
\sum_k\varphi(z_k)\,\ell_k(x)^2-\varphi(x)&{}=e(x)\Bigl[(2\beta+3)\,x\,\varphi(x)\,M(x)\\
&\quad{}-(2\beta+2)\,m_0\,\varphi(x)+\sum_k\mu_k\,D(x,z_k)\Bigr],
\end{aligned}
\]
and $(1-x^2)\,p_n(x)^2M(x)=p_n(x)\,\mathfrak N_n(x)-m_0\,x\,p_n(x)^2$ by Lemma~\ref{lem:secondkind}(a) and the definition of $\mathfrak N_n$. With Lemma~\ref{lem:threesums}(c) we obtain
\begin{equation}\label{eq:T1formula}
\begin{aligned}
N_\beta^2\Bigl(T_1-\frac\pi{N_\beta}\,\varphi\Bigr)&{}=\frac\pi2\Bigl[(2\beta+3)\,\frac x{\varphi}\,p_n\mathfrak N_n-m_0\,p_n^2\Bigl((2\beta+3)\frac{x^2}\varphi\\
&\quad{}+(2\beta+2)\,\varphi\Bigr)+p_n^2\,\mathfrak D\Bigr]+o(1).
\end{aligned}
\end{equation}

\emph{Step 3: the part with $\Psi_n$.} By Lemma~\ref{lem:amplitude}(b), $\ell_k(x)/p_n'(z_k)=p_n(x)\,\varkappa_k/(2N_\beta(x-z_k))$. For points $t,t',x$ in $(-1,1)$ Newton's formula gives
\[
\begin{aligned}
\Psi_n[t,t']&{}=\Psi_n'(x)+(t-x)\,\Psi_n[t,x,x]+(t'-x)\,\Psi_n[x,x,t']\\
&\quad{}+(t-x)(t'-x)\,\Psi_n[t,x,x,t'],
\end{aligned}
\]
and $p_n(x)\sum_k\varkappa_k/(x-z_k)=\mathfrak N_n(x)$ by the proof of Proposition~\ref{prop:relenergy}(d). Hence
\begin{equation}\label{eq:T2formula}
\begin{aligned}
4N_\beta^2\,T_2(x)&{}=\Psi_n'(x)\,\mathfrak N_n(x)^2-2\,p_n(x)\,\mathfrak N_n(x)\sum_k\varkappa_k\Psi_n[x,x,z_k]\\
&\quad{}+p_n(x)^2\sum_{j,k}\varkappa_j\varkappa_k\Psi_n[z_j,x,x,z_k],
\end{aligned}
\end{equation}
an exact identity, and by Lemma~\ref{lem:threesums}(a),(c), $4N_\beta^2T_2=\Psi_\beta'\,\mathfrak N_n^2-2p_n\mathfrak N_n\,\mathfrak B_1+p_n^2\,\mathfrak B_2+o(1)$.

\emph{Step 4: the Christoffel function.} As in the proof of~\eqref{eq:lambdalower}, $\lambda_n(\cos\theta)=\frac2{K_n}\sin\theta\,\chi'E$ with $\frac2{K_n}=\frac\pi{nN}(1+O(n^{-2}))$, $\sin\theta\,\chi'=N\sin\theta-\frac12\sin(\theta+2\chi)$ by~\eqref{eq:oscdef}, and $|E-1|\le C_\varepsilon n^{-2}$. So
\[
n^2\lambda_n(\cos\theta)=\pi n\sin\theta-\frac\pi2\sin\bigl(\theta+2\chi(\theta)\bigr)+O_\varepsilon\bigl(\tfrac1n\bigr).
\]

\emph{Step 5: conclusion.} Since $n^2/N_\beta=n-(\beta+\frac12)+O(\frac1n)$ and $n^2/N_\beta^2=1+O(\frac1n)$, Steps~1--4 give
\begin{align*}
n^2d_{\mathbf z_n}(x)={}&-\pi\bigl(\beta+\tfrac12\bigr)s+\frac\pi2\sin(\theta+2\chi)+\bigl[\text{right side of~\eqref{eq:T1formula}}\bigr]\\
&+\frac14\bigl[\Psi_\beta'\,\mathfrak N_n^2-2p_n\mathfrak N_n\,\mathfrak B_1+p_n^2\,\mathfrak B_2\bigr]+o(1).
\end{align*}
By~\eqref{eq:pnlimit}, with $\mathsf c:=-\sin\delta$ and $\mathsf e:=\cos\delta-\mathsf g_\beta\sin\delta$, we have $p_n\mathfrak N_n=2s\,\mathsf c\,\mathsf e+O(\frac1n)$, $p_n^2=\frac2\pi s^{-2\beta-1}\mathsf c^2+O(\frac1n)$ and $\mathfrak N_n^2=2\pi s^{2\beta+3}\mathsf e^2+O(\frac1n)$. Inserting this, and $\theta+2\chi=\theta+2\Phi_\beta+2\delta$, we get $n^2d_{\mathbf z_n}(x)=-\pi(\beta+\frac12)s+\frac\pi2\sin(\theta+2\Phi_\beta+2\delta)+\mathfrak a_1\mathsf c\,\mathsf e+\mathfrak a_2\mathsf c^2+\mathfrak a_3\mathsf e^2+o(1)$, which is the claim.
\end{proof}

For a measurable function $v$ on $(0,\pi)$ with $|v|=1$ let
\begin{equation}\label{eq:Lbeta}
\begin{aligned}
\mathfrak L_\beta[v]&{}:=\int_0^\pi\mathfrak p_\beta\bigl(\theta;v(\theta)\bigr)\dd\nu(\theta)\\
&{}=\frac1\pi\int_0^\pi\Bigl(\mathfrak p_0+\operatorname{Re}\bigl[(\mathfrak p_{\rm c}-i\,\mathfrak p_{\rm s})\,e^{-2i\Phi_\beta}\,v\bigr]\Bigr)\dd\theta ;
\end{aligned}
\end{equation}
the integrand is bounded, by part (a) of the next theorem. In its statement $\mathcal Q[u]$, $\mathcal S_{\rm osc}$ and the limit phases are those of Theorem~\ref{thm:comparison}, and $c(\cdot)$ is the function of Theorem~\ref{thm:main}.

\begin{theorem}[The linear statistic and the deficit of an arbitrary sequence]\label{thm:deficitformula}
Let $-1<\beta<-\frac12$ and $\mathbf z_n=Z_n(\beta,\beta)$.
\begin{enumerate}
\item[(a)] \emph{Two-sided bounds.} There are $A_\beta$ and $n_0$ such that $|d_{\mathbf z_n}(t)|\le A_\beta/n^2$ for all $t\in[-1,1]$ and $n\ge n_0$, and $|\mathfrak p_\beta(\theta,\delta)|\le A_\beta$ for all $\theta\in(0,\pi)$ and $\delta\in\mathbb R$.
\item[(b)] \emph{The linear statistic.} Let $\mathbf y_n$, $n\in\mathcal N$, be node systems with $\sup_nnR(\mathbf y_n)<\infty$, and let $v$ be the limit in $L^2(\nu)$ of the functions $v_n$ of Theorem~\ref{thm:comparison} along a subsequence $\mathcal N'$. Then, as $n\to\infty$ in $\mathcal N'$,
\begin{equation}\label{eq:statlimit}
n\sum_{k=1}^nd_{\mathbf z_n}(y_k)\ \longrightarrow\ \mathfrak L_\beta[v],
\end{equation}
and therefore
\begin{equation}\label{eq:deficitformula}
\begin{aligned}
n\bigl(2-I(\mathbf y_n)\bigr)&{}=c(2+\beta)+\frac12\,\mathfrak L_\beta[v]\\
&\quad{}-\frac n2\Bigl(D(\mathbf y_n;\mathbf z_n)+R(\mathbf y_n)\Bigr)+o(1).
\end{aligned}
\end{equation}
Moreover the geometric part $\gamma_n=2n-\pi\sum_k\sin\theta_k$ of the gain of $\mathbf y_n$ satisfies
\begin{equation}\label{eq:gammaformula}
\begin{aligned}
\gamma_n&{}=c(2+\beta)+\frac12\,\mathfrak L_\beta[v]-\mathcal S_{\rm osc}[v]\\
&\quad{}+\frac n2\Bigl(R(\mathbf y_n)-D(\mathbf y_n;\mathbf z_n)\Bigr)+o(1).
\end{aligned}
\end{equation}
\item[(c)] \emph{Consequences.} In the situation of \textup{(b)}, if $u$ is measurable with $u^2=v$, then
\begin{equation}\label{eq:deficitbound}
\begin{aligned}
&\limsup_{n\in\mathcal N'}n\bigl(2-I(\mathbf y_n)\bigr)\ \le\ c(2+\beta)+\frac12\bigl(\mathfrak L_\beta[v]-\mathcal Q[u]\bigr)\\
&\qquad{}\le\ c(2+\beta)+\frac12\int_0^\pi\Bigl(\mathfrak p_0+\bigl(\mathfrak p_{\rm c}^2+\mathfrak p_{\rm s}^2\bigr)^{1/2}\Bigr)\dd\nu ,
\end{aligned}
\end{equation}
and the last integral is $\sup_v\mathfrak L_\beta[v]$. In particular $\limsup_nn(2-\min I)$ is at most the right side of~\eqref{eq:deficitbound}, for every $\beta\in(-1,-\frac12)$. If moreover $\liminf_{n\in\mathcal N'}n(2-I(\mathbf y_n))\ge c(2+\beta)$, then
\[
\limsup_{n\in\mathcal N'}\,n\Bigl(D(\mathbf y_n;\mathbf z_n)+R(\mathbf y_n)\Bigr)\ \le\ \mathfrak L_\beta[v];
\]
for $\beta=-\frac34$ this applies to the global minimizers and to every sequence with $I(\mathbf y_n)\le I(X_n(\frac54))$.
\end{enumerate}
\end{theorem}
\begin{proof}
(a) The upper bound for $d_{\mathbf z_n}$ is Theorem~\ref{thm:gjdefect}(a). By Lemma~\ref{lem:defect}, $d_{\mathbf z_n}\ge\lambda_n\,(L_z^2-1)\ge-\lambda_n\,|L_z-1|\,(L_z+1)$; here $L_z\le1/|\beta|$ and $|L_z(t)-1|\le C/(1+n\varphi(t))$ by Proposition~\ref{prop:fejersum}(a),(c), and $n\lambda_n(t)\le C(\varphi(t)+\frac1n)$ by the Christoffel bound used in the proof of~\eqref{eq:lambdalower}. So $d_{\mathbf z_n}(t)\ge-C\,(\varphi(t)+\frac1n)\,n^{-1}(1+n\varphi(t))^{-1}=-C/n^2$ on $[-1,1]$. For the profile, let $\theta\in(0,\pi)$ and $\delta\in\mathbb R$. For large $n$ the function $\chi-\Phi_\beta$ increases with a derivative of at least $\frac n2$ near $\theta$, so there are $\theta_n\to\theta$ with $\chi(\theta_n)-\Phi_\beta(\theta_n)\in\delta+\pi\mathbb Z$; then $n^2d_{\mathbf z_n}(\cos\theta_n)=\mathfrak p_\beta(\theta_n,\delta)+o(1)\to\mathfrak p_\beta(\theta,\delta)$ by Proposition~\ref{prop:profile} and the continuity of $\mathfrak p_\beta$, and so $|\mathfrak p_\beta(\theta,\delta)|\le A_\beta$.

(b) Let $\theta_k$ be the angles of $\mathbf y_n$, fix $\varepsilon\in(0,\frac\pi2)$, let $B:=\{k:\varepsilon\le\theta_k\le\pi-\varepsilon\}$ and $T_n:=\bigcup_{k\in B}I^n_k$. By Theorem~\ref{thm:comparison}(a), $\eta_n:=\max_k|\theta_k-\frac{k\pi}n|\to0$; so $\#\{k\notin B\}\le(\frac{2\varepsilon}\pi+o(1))\,n$ and $\mathbf 1_{T_n}\to\mathbf 1_{[\varepsilon,\pi-\varepsilon]}$ in $L^2(\nu)$. Since $\nu(I^n_k)=\frac1n$ and $v_n=e^{2i\chi(\theta_k)}$ on $I^n_k$, Proposition~\ref{prop:profile} gives
\[
\begin{aligned}
n\sum_{k\in B}d_{\mathbf z_n}(y_k)&{}=\sum_{k\in B}\int_{I^n_k}\mathfrak p_\beta\bigl(\theta_k;v_n(t)\bigr)\dd\nu(t)+o(1)\\
&{}=\int_{T_n}\mathfrak p_\beta\bigl(t;v_n(t)\bigr)\dd\nu(t)+o(1);
\end{aligned}
\]
in the second step we used that $|\theta_k-t|\le\eta_n+\frac\pi n$ for $t\in I^n_k$ and that the functions $\mathfrak p_0$ and $(\mathfrak p_{\rm c}-i\mathfrak p_{\rm s})e^{-2i\Phi_\beta}$ are uniformly continuous on $[\frac\varepsilon2,\pi-\frac\varepsilon2]$. The function $\mathfrak p_\beta(t;\cdot)$ is affine with coefficients that are bounded on this interval, and $v_n\to v$ in $L^2(\nu)$; so the last integral tends to $\int_\varepsilon^{\pi-\varepsilon}\mathfrak p_\beta(t;v(t))\dd\nu(t)$. By (a), the nodes outside $B$ contribute at most $A_\beta(\frac{2\varepsilon}\pi+o(1))$ to $n\sum_kd_{\mathbf z_n}(y_k)$ in absolute value, and $|\int_{(0,\varepsilon)\cup(\pi-\varepsilon,\pi)}\mathfrak p_\beta(t;v)\dd\nu|\le\frac{2\varepsilon}\pi A_\beta$. Hence $\limsup_n|n\sum_kd_{\mathbf z_n}(y_k)-\mathfrak L_\beta[v]|\le\frac{4\varepsilon}\pi A_\beta$ for every $\varepsilon$, which is~\eqref{eq:statlimit}. By~\eqref{eq:pd}, $n(2-I(\mathbf y_n))=n(2-I(\mathbf z_n))+\frac n2\sum_kd_{\mathbf z_n}(y_k)-\frac n2(D(\mathbf y_n;\mathbf z_n)+R(\mathbf y_n))$, and $n(2-I(\mathbf z_n))\to c(2+\beta)$ by Theorem~\ref{thm:gauss}; this gives~\eqref{eq:deficitformula}. By Theorem~\ref{thm:comparison}(e), $n(2-I(\mathbf y_n))=\gamma_n+\mathcal S_{\rm osc}[v]-nR(\mathbf y_n)+o(1)$, and the comparison with~\eqref{eq:deficitformula} gives~\eqref{eq:gammaformula}.

(c) Since $D\ge0$ and $\liminf_nnR(\mathbf y_n)\ge\mathcal Q[u]\ge0$ by Theorem~\ref{thm:comparison}(d), \eqref{eq:deficitformula} gives the first inequality in~\eqref{eq:deficitbound}. For every $\theta$ the maximum of $\mathfrak p_\beta(\theta;v)$ over $|v|=1$ is $\mathfrak p_0+(\mathfrak p_{\rm c}^2+\mathfrak p_{\rm s}^2)^{1/2}$, and it is attained at a point that can be chosen measurably in $\theta$; this gives the second inequality and the value of the supremum. For global minimizers $nR$ is bounded (Theorem~\ref{thm:comparison}), every subsequence has a subsequence along which $v_n$ converges, and the bound follows. The inequality for $D+R$ is~\eqref{eq:deficitformula} again; for $\beta=-\frac34$ its hypothesis holds if $I(\mathbf y_n)\le I(X_n(\frac54))$, because $n(2-I(X_n(\frac54)))\to\cstar=c(\frac54)$ (Theorem~\ref{thm:main}).
\end{proof}

For $\beta=-\frac34$ the three integrals~\eqref{eq:limitints} and the profile can be evaluated in closed form. For $\nu>-1$ let
\begin{align*}
h_\nu(x)&:=\Hil\bigl[(1-t^2)^\nu\bigr](x)\\
&\phantom{:}=-B(-\tfrac12,\nu+1)\;x\;{}_2F_1\bigl(1,\tfrac12-\nu;\tfrac32;x^2\bigr)\qquad(-1<x<1),\\
c_\nu&:=\int_{-1}^1(1-t^2)^\nu\dd t=B(\tfrac12,\nu+1),
\end{align*}
by Lemma~\ref{lem:hilbert}. So $\Hil W=h_\beta$, $m_0=c_\beta$, and $\Psi_\beta=-\frac1\pi h_{p-\frac12}$ by~\eqref{eq:Psibeta}.

\begin{lemma}[Finite Hilbert transforms]\label{lem:tricomi}
The functions $h_\nu$ and the finite Hilbert transform $\Hil$ have the following properties.
\begin{enumerate}
\item[(a)] $h_{\nu+1}(x)=(1-x^2)\,h_\nu(x)+c_\nu\,x$ for $\nu>-1$. In particular $g=h_{\beta+1}=\Hil[(1-t^2)W]$ for $-1<\beta<0$.
\item[(b)] $(1-x^2)\,h_\nu'(x)=-2\nu\,\bigl(x\,h_\nu(x)-c_{\nu-1}\bigr)$ for $\nu>0$.
\item[(c)] Let $f$ be a bounded measurable function on $(-1,1)$ and $g_f:=\Hil f$. Then, almost everywhere on $(-1,1)$,
\begin{gather*}
\Hil(f\,g_f)=\frac12\bigl(g_f^2-\pi^2f^2\bigr),\\
\Hil(f\,g_f^2)=\frac13\bigl(g_f^3-3\pi^2f^2g_f+\pi^2\,\Hil(f^3)\bigr).
\end{gather*}
\item[(d)] $\int_{-1}^1f_1\,\Hil f_2\dd x=-\int_{-1}^1f_2\,\Hil f_1\dd x$ for bounded measurable functions $f_1$, $f_2$ on $(-1,1)$.
\end{enumerate}
\end{lemma}
\begin{proof}
(a) Since $1-t^2=(1-x^2)+(x-t)(x+t)$, we have $h_{\nu+1}(x)=(1-x^2)h_\nu(x)+\int_{-1}^1(x+t)(1-t^2)^\nu\dd t$, and the last integral is $c_\nu x$. For $\nu=\beta$ the right side is the definition of $g$. (b) By the formula above, $h_\nu(x)=-B(-\frac12,\nu+1)\sum_{k\ge0}a_kx^{2k+1}$ for $|x|<1$, with $a_k:=(\frac12-\nu)_k/(\frac32)_k$. Hence
\[
\begin{aligned}
&(1-x^2)\,h_\nu'+2\nu\,x\,h_\nu\\
&\qquad{}=-B(-\tfrac12,\nu+1)\Bigl[a_0+\sum_{k\ge0}\bigl((2k+3)\,a_{k+1}-(2k+1-2\nu)\,a_k\bigr)x^{2k+2}\Bigr],
\end{aligned}
\]
and the right side is $-B(-\frac12,\nu+1)$,
because $(2k+3)a_{k+1}=(2k+1-2\nu)a_k$ and $a_0=1$; and $-B(-\frac12,\nu+1)=2\nu B(\frac12,\nu)=2\nu c_{\nu-1}$, because $\Gamma(-\frac12)=-2\Gamma(\frac12)$. (c) and (d) are Tricomi's relations~\cite{Tr51}. As in the proof of Theorem~\ref{thm:fullrange}(b), the operator $\Hil_\pi=\frac1\pi\Hil$ satisfies $\Hil_\pi(\varphi_1\Hil_\pi\varphi_2+\varphi_2\Hil_\pi\varphi_1)=\Hil_\pi\varphi_1\Hil_\pi\varphi_2-\varphi_1\varphi_2$ for $\varphi_i\in L^{p_i}(-1,1)$ with $\frac1{p_1}+\frac1{p_2}<1$. For $\varphi_1=\varphi_2=f$ this is the first formula in (c). For $\varphi_1=f$ and $\varphi_2=f\,\Hil_\pi f$, which lies in $L^q$ for all $q<\infty$, it reads $\Hil_\pi\bigl(f\,\Hil_\pi(f\Hil_\pi f)+f(\Hil_\pi f)^2\bigr)=\Hil_\pi f\,\Hil_\pi(f\Hil_\pi f)-f^2\,\Hil_\pi f$, and with the first formula it gives $\Hil_\pi\bigl(3f(\Hil_\pi f)^2-f^3\bigr)=(\Hil_\pi f)^3-3f^2\Hil_\pi f$, which is the second. The relation (d) is the Parseval formula of~\cite{Tr51}.
\end{proof}
\subsection{Lower semicontinuity of the relative energy}\label{subsec:lscD}

\begin{proposition}[The kernel $H_{\mathbf z}$ in Pr\"ufer variables]\label{prop:Hprufer}
Let $-1<\beta<0$ and $\mathbf z=Z_n(\beta,\beta)$. For $0<\theta<\pi$ let $\zeta(\theta):=e^{i(\varsigma(\theta)-\frac\pi2)}$ and $r_n(\theta):=(\beta+1)\log\sin\theta-\log\mathsf a(\theta)$, in the notation of Lemma~\ref{lem:pruferpair}. Then for $\theta\ne\theta'$ in $(0,\pi)$, with $\zeta=\zeta(\theta)$, $\zeta'=\zeta(\theta')$, $r=r_n(\theta)$ and $r'=r_n(\theta')$,
\begin{equation}\label{eq:Hprufer}
\begin{aligned}
&N_\beta\,(\cos\theta'-\cos\theta)\,H_{\mathbf z}(\cos\theta,\cos\theta')\\
&\quad=\sqrt{\sin\theta\sin\theta'}\;\Bigl\{\cosh(r-r')\operatorname{Im}\bigl(\zeta\overline{\zeta'}\bigr)-\sinh(r-r')\operatorname{Im}\bigl(\zeta\zeta'\bigr)\\
&\qquad+\bigl(e^{r-r'}\mathsf g_n(\theta)-e^{r'-r}\mathsf g_n(\theta')\bigr)\operatorname{Im}\zeta\,\operatorname{Im}\zeta'\Bigr\}.
\end{aligned}
\end{equation}
\end{proposition}
\begin{proof}
By~\eqref{eq:Hgegenbauer}, $2N_\beta(x'-x)H_{\mathbf z}(x,x')=p_n(x')\mathfrak N_n(x)-p_n(x)\mathfrak N_n(x')$ for $x=\cos\theta$, $x'=\cos\theta'$. By~\eqref{eq:pnprufer}, and since $(\sin\theta)^{\beta+1}/\mathsf a(\theta)=e^{r}$, $\sin\varsigma=\operatorname{Re}\zeta$ and $\cos\varsigma=-\operatorname{Im}\zeta$,
\[
p_n(x')\,\mathfrak N_n(x)=2\sqrt{\sin\theta\sin\theta'}\;e^{r-r'}\bigl(-\operatorname{Re}\zeta\operatorname{Im}\zeta'+\mathsf g_n(\theta)\operatorname{Im}\zeta\operatorname{Im}\zeta'\bigr),
\]
and $p_n(x)\mathfrak N_n(x')$ is the same expression with $\theta$ and $\theta'$ exchanged. The claim follows from $-e^{d}\operatorname{Re}\zeta\operatorname{Im}\zeta'+e^{-d}\operatorname{Im}\zeta\operatorname{Re}\zeta'=\cosh d\,\operatorname{Im}(\zeta\overline{\zeta'})-\sinh d\,\operatorname{Im}(\zeta\zeta')$.
\end{proof}

By Lemma~\ref{lem:pruferpair}, in the bulk $\zeta=e^{i(\chi-\Phi_\beta)}(1+O(\frac1n))$, $r_n=(\beta+1)\log\sin\theta+O(n^{-2})$ and $\mathsf g_n=\mathsf g_\beta+O(\frac1n)$. This suggests the following limit kernel. Let $r_\beta(t):=(\beta+1)\log\sin t$, and for $t\ne s$ in $(0,\pi)$ and complex numbers $p$, $q$ let
\begin{equation}\label{eq:jkernel}
\begin{aligned}
\mathsf j_\beta(t,p;s,q):={}&\frac{\sqrt{\sin t\sin s}}{\cos s-\cos t}\Bigl\{\cosh\bigl(r_\beta(t)-r_\beta(s)\bigr)\operatorname{Im}(p\,\overline q)\\
&\qquad-\sinh\bigl(r_\beta(t)-r_\beta(s)\bigr)\operatorname{Im}(p\,q)\Bigr\}\\
&+\frac{g(\cos t)-g(\cos s)}{\pi\,(\sin t\sin s)^{\beta+\frac12}\,(\cos s-\cos t)}\operatorname{Im}p\,\operatorname{Im}q ;
\end{aligned}
\end{equation}
the last coefficient is $\sqrt{\sin t\sin s}\,\bigl(e^{r_\beta(t)-r_\beta(s)}\mathsf g_\beta(t)-e^{r_\beta(s)-r_\beta(t)}\mathsf g_\beta(s)\bigr)/(\cos s-\cos t)$. For a measurable function $u$ on $(0,\pi)$ with $|u|=1$ put
\[
J_u(t,s):=\mathsf j_\beta\bigl(t,e^{-i\Phi_\beta(t)}u(t);\,s,e^{-i\Phi_\beta(s)}u(s)\bigr)\qquad(t\ne s).
\]
The kernel $J_u$ is real and symmetric, $J_{\sigma u}(t,s)=\sigma(t)\sigma(s)J_u(t,s)$ for measurable $\sigma$ with values $\pm1$, and $J_u=0$ if $u^2=e^{2i\Phi_\beta}$. Its singularity on the diagonal is that of the kernel~\eqref{eq:Ku} of $\mathcal K_u$: with $a(x)=\frac12\cot\frac x2$, there are finitely many functions $\kappa_1,\dots,\kappa_L$, continuous on $(0,\pi)^2$, and maps $\phi_l,\psi_l\in\{\operatorname{Re},\operatorname{Im}\}$ such that for all $t\ne s$ and all complex $p$, $q$
\begin{equation}\label{eq:Jdecomp}
\begin{aligned}
\mathsf j_\beta\bigl(t,e^{-i\Phi_\beta(t)}p;\,s,e^{-i\Phi_\beta(s)}q\bigr)&{}=a(t-s)\operatorname{Im}(p\,\overline q)\\
&\quad{}+\sum_{l=1}^L\kappa_l(t,s)\,\phi_l(p)\,\psi_l(q).
\end{aligned}
\end{equation}
Indeed, $\cos s-\cos t=2\sin\frac{t+s}2\sin\frac{t-s}2$, so the first coefficient in~\eqref{eq:jkernel} is $a(t-s)F(t,s)$ with the function $F(t,s):=\sqrt{\sin t\sin s}\,\cosh(r_\beta(t)-r_\beta(s))/(\sin\frac{t+s}2\cos\frac{t-s}2)$, which is real analytic on $(0,\pi)^2$ and equal to $1$ on the diagonal; hence $a(t-s)(F(t,s)-1)$ extends continuously to the diagonal. So do $\sinh(r_\beta(t)-r_\beta(s))/(\cos s-\cos t)$ and $(g(\cos t)-g(\cos s))/(\cos s-\cos t)$, and the functions $a(t-s)(\cos(\Phi_\beta(t)-\Phi_\beta(s))-1)$ and $a(t-s)\sin(\Phi_\beta(t)-\Phi_\beta(s))$, which appear when $\operatorname{Im}(e^{-i(\Phi_\beta(t)-\Phi_\beta(s))}p\overline q)$ is expanded; all the other factors are real bilinear in $(p,q)$ with coefficients that are continuous in $(t,s)$.

For $0<\varepsilon<\frac\pi2$ let $\mathcal J_u^\varepsilon$ be the operator on $H=L^2((0,\pi),\nu)$ with
\[
(\mathcal J_u^\varepsilon f)(t):=\mathbf 1_{[\varepsilon,\pi-\varepsilon]}(t)\ \PV\!\int_\varepsilon^{\pi-\varepsilon}J_u(t,s)\,f(s)\dd\nu(s).
\]
By~\eqref{eq:Jdecomp} and~\eqref{eq:Ku}, $\mathcal J_u^\varepsilon-P_\varepsilon\mathcal K_uP_\varepsilon$ is an integral operator with a bounded kernel. So the principal value exists almost everywhere, $\mathcal J_u^\varepsilon$ is bounded and self-adjoint, and it is Hilbert--Schmidt if and only if $P_\varepsilon\mathcal K_uP_\varepsilon$ is. If $P_\varepsilon\mathcal K_uP_\varepsilon$ is Hilbert--Schmidt and $1+P_\varepsilon\mathcal K_uP_\varepsilon$ is invertible for every $\varepsilon$, we put, with the multiplication $S$ by $\sin t$ and the functionals $\mathcal Q_\varepsilon$ of Section~\ref{subsec:comparison},
\begin{equation}\label{eq:Ebeta}
\begin{gathered}
\mathcal E_{\beta,\varepsilon}[u]:=\pi\operatorname{tr}\Bigl(\mathcal J_u^\varepsilon\,S^{1/2}\bigl(1+P_\varepsilon\mathcal K_uP_\varepsilon\bigr)^{-1}S^{1/2}\,\mathcal J_u^\varepsilon\Bigr),\\
\mathcal G_\beta[u]:=\sup_{0<\varepsilon<\pi/2}\Bigl(\mathcal E_{\beta,\varepsilon}[u]+\mathcal Q_\varepsilon[u]\Bigr)\in[0,\infty].
\end{gathered}
\end{equation}
Like $\mathcal Q_\varepsilon[u]$, these numbers depend only on $u^2$.

\begin{theorem}[Lower semicontinuity of the relative energy]\label{thm:lscD}
Let $-1<\beta<-\frac12$ and $\mathbf z_n=Z_n(\beta,\beta)$. Let $\mathbf y_n$, $n\in\mathcal N$, be node systems with $\sup_nnR(\mathbf y_n)<\infty$, let $v$ be the limit in $L^2(\nu)$ of the functions $v_n$ of Theorem~\ref{thm:comparison} along a subsequence $\mathcal N'$, and let $u$ be measurable with $u^2=v$. Then $\mathcal J_u^\varepsilon$ is Hilbert--Schmidt for every $\varepsilon\in(0,\frac\pi2)$, and
\begin{equation}\label{eq:lscD}
\begin{gathered}
\liminf_{n\in\mathcal N'}\,n\,D(\mathbf y_n;\mathbf z_n)\ \ge\ \mathcal E_{\beta,\varepsilon}[u],\\
\liminf_{n\in\mathcal N'}\,n\Bigl(D(\mathbf y_n;\mathbf z_n)+R(\mathbf y_n)\Bigr)\ \ge\ \mathcal G_\beta[u].
\end{gathered}
\end{equation}
Consequently
\begin{equation}\label{eq:deficitG}
\limsup_{n\in\mathcal N'}\,n\bigl(2-I(\mathbf y_n)\bigr)\ \le\ c(2+\beta)+\frac12\Bigl(\mathfrak L_\beta[v]-\mathcal G_\beta[u]\Bigr).
\end{equation}
\end{theorem}
\begin{proof}
Fix $\varepsilon$. We use the notation and the results of Steps~4 and~5 of the proof of Theorem~\ref{thm:comparison}: the set $B=B_\varepsilon(\mathbf y_n)$ of the indices with $\varepsilon\le\theta_k\le\pi-\varepsilon$, the union $T_n$ of the cells $I^n_k$, $k\in B$, the signs $\sigma_k$ and the numbers $u_k=\sigma_ke^{i\chi(\theta_k)}$, the step functions $u_n$ with $\|(u_n-u)\mathbf 1_{T_n}\|_{L^2(\nu)}\to0$, the matrices $D_\sigma=\operatorname{diag}(\sigma_k)_{k\in B}$ and $M=\mathrm{Id}+B_n$, which is the block $\mathsf C_B$ of the normalized kernel matrix of $\mathbf y_n$ conjugated by $D_\sigma$, the bounds $\nu_-(\tau_\varepsilon)\preceq M\preceq\nu_+(\tau_\varepsilon)$, the isometries $V_n$, and $\widehat M_n=\mathrm{Id}_H+V_nB_nV_n^*$. We write $w_k=n\lambda_n(y_k)$ and $\Omega:=\operatorname{diag}(w_k)_{k\in B}$ for the matrix called $W$ there.

\emph{Step 1: compression to the bulk.} Let $\mathsf E:=\mathsf H-\mathrm{Id}$ with $\mathsf H=(H_{\mathbf z_n}(y_i,y_k))_{i,k=1}^n$, and let $\mathsf e_k$ be its columns. By Proposition~\ref{prop:relenergy}(c) and Lemma~\ref{lem:remainders}, $D(\mathbf y_n;\mathbf z_n)=\sum_{k=1}^n\mathsf e_k^{\mathsf T}\Lambda^{1/2}\mathsf C^{-1}\Lambda^{1/2}\mathsf e_k$ with $\Lambda=\operatorname{diag}(\lambda_n(y_k))$ and the normalized kernel matrix $\mathsf C$ of $\mathbf y_n$. For a positive definite matrix $\mathsf C$ and a vector $b$ we have $b^{\mathsf T}\mathsf C^{-1}b=\sup_x(2x^{\mathsf T}b-x^{\mathsf T}\mathsf Cx)$, and the supremum over the vectors $x$ supported in $B$ is $b_B^{\mathsf T}\mathsf C_B^{-1}b_B$, where $b_B$ is the restriction of $b$ to $B$. Dropping the columns with $k\notin B$ and applying this to the others, we get
\begin{gather*}
n\,D(\mathbf y_n;\mathbf z_n)\ \ge\ \sum_{k\in B}\bigl(\Omega^{1/2}\mathsf E_B\,\mathsf e'_k\bigr)^{\mathsf T}\mathsf C_B^{-1}\bigl(\Omega^{1/2}\mathsf E_B\,\mathsf e'_k\bigr)=\operatorname{tr}\bigl(Y_D^{\mathsf T}M^{-1}Y_D\bigr),\\
Y_D:=\Omega^{1/2}\,\widetilde{\mathsf E},\qquad\widetilde{\mathsf E}:=D_\sigma\mathsf E_BD_\sigma,
\end{gather*}
where $\mathsf E_B$ is the principal submatrix of $\mathsf E$ on $B$ and $\mathsf e'_k$ are the unit vectors of $\mathbb R^B$; the last equality holds because $\mathsf C_B=D_\sigma MD_\sigma$ and $D_\sigma$ commutes with $\Omega$. As in the proof of Theorem~\ref{thm:psd}, $\operatorname{tr}(Y_D^{\mathsf T}M^{-1}Y_D)=\operatorname{tr}(\widehat Y_D^*\widehat M_n^{-1}\widehat Y_D)$ with $\widehat Y_D:=V_nY_DV_n^*$.

\emph{Step 2: the entries of $\widetilde{\mathsf E}$.} The diagonal entries are $L_z(y_k)-1$, and $|L_z(y_k)-1|\le C_\varepsilon/n$ for $k\in B$, by Proposition~\ref{prop:fejersum}(c). Let $i\ne k$ in $B$, and let $\tilde u_k:=e^{-i\Phi_\beta(\theta_k)}u_k=\sigma_ke^{i(\chi(\theta_k)-\Phi_\beta(\theta_k))}$. By Lemma~\ref{lem:pruferpair}(a)--(c), $\zeta(\theta_k)=\sigma_k\tilde u_k\,(1+O_\varepsilon(\frac1n))$, $r_n(\theta_k)=r_\beta(\theta_k)+O_\varepsilon(n^{-2})$ and $\mathsf g_n(\theta_k)=\mathsf g_\beta(\theta_k)+O_\varepsilon(\frac1n)$. The right side of~\eqref{eq:Hprufer} is real bilinear in $(\zeta,\zeta')$ with bounded coefficients, so~\eqref{eq:Hprufer} and~\eqref{eq:jkernel} give
\[
\begin{aligned}
N_\beta\,(\cos\theta_k-\cos\theta_i)\,\sigma_i\sigma_k\,H_{\mathbf z_n}(y_i,y_k)&{}=(\cos\theta_k-\cos\theta_i)\;\mathsf j_\beta\bigl(\theta_i,\tilde u_i;\theta_k,\tilde u_k\bigr)\\
&\quad{}+\rho_{ik},\qquad|\rho_{ik}|\le\frac{C_\varepsilon}n .
\end{aligned}
\]
By Theorem~\ref{thm:comparison}(a), $n|\theta_i-\theta_k|\ge c_\varepsilon|i-k|$ for $i,k\in B$, and $|\cos\theta_k-\cos\theta_i|\ge c_\varepsilon|\theta_i-\theta_k|$. Hence
\begin{equation}\label{eq:Etilde}
\begin{gathered}
n\,\widetilde{\mathsf E}_{ik}=\frac n{N_\beta}\;\mathsf j_\beta\bigl(\theta_i,\tilde u_i;\theta_k,\tilde u_k\bigr)+\rho'_{ik},\\
|\rho'_{ik}|\le\frac{C_\varepsilon}{|i-k|}\qquad(i\ne k\ \text{in}\ B),
\end{gathered}
\end{equation}
and the matrix $(\rho'_{ik}/n)_{i\ne k}$, completed by the diagonal of $\widetilde{\mathsf E}$, has a Frobenius norm of at most $C_\varepsilon n^{-1/2}$.

\emph{Step 3: weak limits.} By~\eqref{eq:Jdecomp}, the first term on the right of~\eqref{eq:Etilde} is $\frac n{N_\beta}$ times
\[
a(\theta_i-\theta_k)\operatorname{Im}(u_i\overline{u_k})+\sum_{l=1}^L\kappa_l(\theta_i,\theta_k)\,\phi_l(u_i)\,\psi_l(u_k).
\]
The first of these terms is the first term of~\eqref{eq:Bnu}. By Step~5 of the proof of Theorem~\ref{thm:comparison}, the operators $V_n(\cdot)V_n^*$ of the matrices $(a(\theta_i-\theta_k)\operatorname{Im}(u_i\overline{u_k})/n)_{i\ne k\in B}$ are uniformly bounded and converge in the weak operator topology to the operator with the principal value kernel $a(t-s)\operatorname{Im}(u(t)\overline{u(s)})$ on $[\varepsilon,\pi-\varepsilon]^2$; and these matrices have bounded Frobenius norms, because $\|B_n\|_F$ is bounded and the other two terms of~\eqref{eq:Bnu} are bounded by a constant $C_\varepsilon$. The terms with $\kappa_l$ give operators whose kernels with respect to $\nu\otimes\nu$ are $\kappa_l(\theta_i,\theta_k)\phi_l(u_n(t))\psi_l(u_n(s))$ on $I^n_i\times I^n_k$, $i\ne k$ in $B$; since $\kappa_l$ is uniformly continuous on $[\frac\varepsilon2,\pi-\frac\varepsilon2]^2$, $\max_k|\theta_k-\frac{k\pi}n|\to0$ and $u_n\mathbf 1_{T_n}\to u\mathbf 1_{[\varepsilon,\pi-\varepsilon]}$ in $L^2(\nu)$, they converge in Hilbert--Schmidt norm to the operators with the kernels $\kappa_l(t,s)\phi_l(u(t))\psi_l(u(s))$ on $[\varepsilon,\pi-\varepsilon]^2$. With Step~2 and $n/N_\beta\to1$ we obtain: $\|\widetilde{\mathsf E}\|_F\le C_\varepsilon$, and $V_n\widetilde{\mathsf E}V_n^*\to\mathcal J_u^\varepsilon$ in the weak operator topology, with uniformly bounded norms. As in that proof, $w_k=\pi\sin\theta_k(1+O_\varepsilon(\frac1n))$ on $B$, so $\widehat Y_D$ is $V_n\widetilde{\mathsf E}V_n^*$ followed by the multiplication by a step function that converges to $(\pi\sin t)^{1/2}\mathbf 1_{[\varepsilon,\pi-\varepsilon]}$ boundedly and in $L^2(\nu)$; and $\|\widehat Y_D\|_{HS}=\|Y_D\|_F\le C_\varepsilon$. Hence $\mathcal J_u^\varepsilon$ is Hilbert--Schmidt and
\[
\widehat Y_D\ \rightharpoonup\ \sqrt\pi\,S^{1/2}\mathcal J_u^\varepsilon\qquad\text{weakly in the Hilbert--Schmidt class.}
\]

\emph{Step 4: conclusion.} By~\eqref{eq:weaklimits}, $\widehat M_n\to1+P_\varepsilon\mathcal K_uP_\varepsilon$ in the weak operator topology, and $\nu_-(\tau_\varepsilon)\preceq\widehat M_n\preceq\nu_+(\tau_\varepsilon)$. Lemma~\ref{lem:lsc} and Steps~1 and~3 give
\[
\liminf_{n\in\mathcal N'}\,n\,D(\mathbf y_n;\mathbf z_n)\ \ge\ \pi\operatorname{tr}\Bigl(\mathcal J_u^\varepsilon S^{1/2}\bigl(1+P_\varepsilon\mathcal K_uP_\varepsilon\bigr)^{-1}S^{1/2}\mathcal J_u^\varepsilon\Bigr)=\mathcal E_{\beta,\varepsilon}[u].
\]
By Steps~4--6 of the proof of Theorem~\ref{thm:comparison}, $nR(\mathbf y_n)\ge Q_n^\varepsilon$ and $\liminf_nQ_n^\varepsilon\ge\mathcal Q_\varepsilon[u]$ for the same $\varepsilon$. Adding the two bounds and taking the supremum over $\varepsilon$ gives the second inequality in~\eqref{eq:lscD}, and~\eqref{eq:deficitG} follows from~\eqref{eq:deficitformula}.
\end{proof}
\subsection{No loss for smooth phases}\label{subsec:noloss}
Throughout, $-1<\beta<-\frac12$, $\sigma:=\beta+1\in(0,\frac12)$, $a(x)=\frac12\cot\frac x2$, and $k_u(t,s)$ denotes the kernel in~\eqref{eq:Ku}. For $t\ne s$ in $(0,\pi)$ let
\begin{gather*}
A_\beta(t,s):=\frac{\sqrt{\sin t\sin s}\,\cosh\bigl(r_\beta(t)-r_\beta(s)\bigr)}{\cos s-\cos t},\\
B_\beta(t,s):=\frac{\sqrt{\sin t\sin s}\,\sinh\bigl(r_\beta(t)-r_\beta(s)\bigr)}{\cos s-\cos t},
\end{gather*}
and $C_\beta(t,s):=\bigl(g(\cos t)-g(\cos s)\bigr)/\bigl(\pi(\sin t\sin s)^{\beta+\frac12}(\cos s-\cos t)\bigr)$, so that~\eqref{eq:jkernel} reads $\mathsf j_\beta(t,p;s,q)=A_\beta\operatorname{Im}(p\overline q)-B_\beta\operatorname{Im}(pq)+C_\beta\operatorname{Im}p\operatorname{Im}q$. For a real measurable function $\psi$ on $(0,\pi)$ and $u=e^{i(\Phi_\beta+\psi)}$ we have $e^{-i\Phi_\beta}u=e^{i\psi}$, hence
\begin{equation}\label{eq:Jpsi}
\begin{aligned}
J_u(t,s)&{}=A_\beta(t,s)\sin\bigl(\psi(t)-\psi(s)\bigr)-B_\beta(t,s)\sin\bigl(\psi(t)+\psi(s)\bigr)\\
&\quad{}+C_\beta(t,s)\sin\psi(t)\sin\psi(s).
\end{aligned}
\end{equation}
We use the weighted seminorm $[\psi]_w$ of Theorem~\ref{thm:Fbound}(d), and we let $\mathcal U$ be the set of all measurable functions $u$ on $(0,\pi)$ with $|u|=1$ such that, for every $\varepsilon\in(0,\frac\pi2)$, $P_\varepsilon\mathcal K_uP_\varepsilon$ is Hilbert--Schmidt and $1+P_\varepsilon\mathcal K_uP_\varepsilon$ is invertible.

\begin{lemma}[The limit kernel up to the endpoints]\label{lem:jbounds}
\begin{enumerate}
\item[(a)] For all $t\ne s$ in $(0,\pi)$,
\begin{gather*}
|A_\beta(t,s)|\le|a(t-s)|,\qquad|B_\beta(t,s)|\le|a(t+s)|,\\
|C_\beta(t,s)|\le c_\beta'\,\bigl(1+|a(t+s)|\bigr),
\end{gather*}
with a constant $c'_\beta$ that depends only on $\beta$.
\item[(b)] Let $\psi$ be a real measurable function on $(0,\pi)$ with $[\psi]_w<\infty$, and $u:=e^{i(\Phi_\beta+\psi)}$. Then the functions $(\pi\sin t)^{1/2}J_u(t,s)$ and $k_u(t,s)(\pi\sin s)^{1/2}$ are square integrable on $(0,\pi)^2$ with respect to $\nu\otimes\nu$. We write $Y^D_u$ and $Y^R_u$ for the Hilbert--Schmidt operators on $H$ with these kernels; $Y^R_u=\sqrt\pi\,\mathcal K_uS^{1/2}$.
\item[(c)] Let $\psi_j$, $j\ge1$, be real measurable functions with $\psi_j\to\psi$ almost everywhere and $[\psi_j-\psi]_w\to0$, and $u_j:=e^{i(\Phi_\beta+\psi_j)}$. Then $Y^D_{u_j}\to Y^D_u$ and $Y^R_{u_j}\to Y^R_u$ in Hilbert--Schmidt norm.
\item[(d)] In the situation of \textup{(b)} suppose that $M_u:=1+\mathcal K_u\succeq\mu$ on $H$ for some $\mu>0$. Then $u\in\mathcal U$, the numbers $\mathcal E_{\beta,\varepsilon}[u]$ and $\mathcal Q_\varepsilon[u]$ increase as $\varepsilon$ decreases, and
\begin{equation}\label{eq:Gfull}
\begin{gathered}
\lim_{\varepsilon\to0}\mathcal E_{\beta,\varepsilon}[u]=\operatorname{tr}\bigl((Y^D_u)^*M_u^{-1}Y^D_u\bigr)=:\mathcal E_\beta[u],\\
\mathcal Q[u]=\operatorname{tr}\bigl((Y^R_u)^*M_u^{-1}Y^R_u\bigr),\\
\mathcal G_\beta[u]=\mathcal E_\beta[u]+\mathcal Q[u]<\infty .
\end{gathered}
\end{equation}
\item[(e)] In the situation of \textup{(c)} suppose that $1+\mathcal K_{u_j}\succeq\mu$ for all $j$, with one $\mu>0$. Then $1+\mathcal K_u\succeq\mu$, and $\mathcal E_\beta[u_j]\to\mathcal E_\beta[u]$, $\mathcal Q[u_j]\to\mathcal Q[u]$, $\mathcal G_\beta[u_j]\to\mathcal G_\beta[u]$.
\end{enumerate}
\end{lemma}
\begin{proof}
(a) Let $x:=\sin t$, $y:=\sin s$ and $r:=r_\beta(t)-r_\beta(s)$; we may assume $x\ge y$, and put $\tau:=y/x\in(0,1]$. Since $e^{r}=\tau^{-\sigma}$, we have $\sqrt{xy}\,e^{\pm r}=x\,\tau^{\frac12\mp\sigma}$ and
\begin{align*}
\tfrac12(x+y)-\sqrt{xy}\cosh r&=\tfrac x2\bigl(1-\tau^{\frac12-\sigma}\bigr)\bigl(1-\tau^{\frac12+\sigma}\bigr)\ \ge0,\\
\tfrac12(x-y)-\sqrt{xy}\,|\sinh r|&=\tfrac x2\bigl(1-\tau^{\frac12-\sigma}\bigr)\bigl(1+\tau^{\frac12+\sigma}\bigr)\ \ge0.
\end{align*}
Now $\frac12(\sin t+\sin s)=\sin\frac{t+s}2\cos\frac{t-s}2$, $\frac12|\sin t-\sin s|=|\cos\frac{t+s}2\sin\frac{t-s}2|$ and $|\cos s-\cos t|=2\sin\frac{t+s}2|\sin\frac{t-s}2|$, which gives the first two bounds. We record the second inequality in the form
\begin{equation}\label{eq:powerineq}
(xy)^{\frac12-\sigma}\,\bigl|x^{2\sigma}-y^{2\sigma}\bigr|\le|x-y|\qquad(x,y>0).
\end{equation}
For the third bound we use a formula for $g=h_\sigma$ (Lemma~\ref{lem:tricomi}(a)). By Lemma~\ref{lem:tricomi}(b), $\bigl((1-x^2)^{-\sigma}g\bigr)'=(1-x^2)^{-\sigma-1}\bigl((1-x^2)g'+2\sigma xg\bigr)=2\sigma c_{\sigma-1}(1-x^2)^{-\sigma-1}$, and $g(0)=0$ because $g$ is odd. With $2\sigma\int_0^x\tau(1-\tau^2)^{-\sigma-1}\dd\tau=(1-x^2)^{-\sigma}-1$ we get, for $0\le x<1$,
\begin{equation}\label{eq:gformula}
\begin{gathered}
g(x)=c_{\sigma-1}\Bigl[1-(1-x^2)^\sigma\bigl(1-2\sigma E(x)\bigr)\Bigr],\\
E(x):=\int_0^x(1-\tau)^{-\sigma}(1+\tau)^{-\sigma-1}\dd\tau\in\Bigl[0,\frac1{1-\sigma}\Bigr].
\end{gathered}
\end{equation}
Let first $t,s\in(0,\frac\pi2]$, $t\le s$, and write $E_t:=E(\cos t)$. By~\eqref{eq:gformula},
\[
\begin{aligned}
g(\cos t)-g(\cos s)&{}=-c_{\sigma-1}\bigl(1-2\sigma E_s\bigr)\bigl(\sin^{2\sigma}t-\sin^{2\sigma}s\bigr)\\
&\quad{}+2\sigma c_{\sigma-1}\sin^{2\sigma}t\,\bigl(E_t-E_s\bigr).
\end{aligned}
\]
By~\eqref{eq:powerineq}, $(\sin t\sin s)^{\frac12-\sigma}|\sin^{2\sigma}t-\sin^{2\sigma}s|\le|\sin t-\sin s|$, and $|\sin t-\sin s|/|\cos s-\cos t|=|\cot\frac{t+s}2|$. By the mean value theorem, $|E_t-E_s|\le|\cos t-\cos s|\,(1-\cos t)^{-\sigma}$, and $1-\cos t\ge\frac12\sin^2t$ on $(0,\frac\pi2]$; so the last term, multiplied by $(\sin t\sin s)^{\frac12-\sigma}/|\cos s-\cos t|$, is at most $2^{1+\sigma}\sigma c_{\sigma-1}$. Since $-\beta-\frac12=\frac12-\sigma$, this gives $\pi|C_\beta(t,s)|\le c_{\sigma-1}(1+\frac{2\sigma}{1-\sigma})|\cot\frac{t+s}2|+2^{1+\sigma}\sigma c_{\sigma-1}$. The kernel $C_\beta$ is symmetric, and $C_\beta(\pi-t,\pi-s)=C_\beta(t,s)$ because $g$ is odd; so the same bound holds for $t,s\in[\frac\pi2,\pi)$. Finally let $t\le\frac\pi2\le s$. By~\eqref{eq:gformula}, $1-(1-x^2)^\sigma\le x^2$ and $(1-x^2)^\sigma E(x)\le2^\sigma x$ for $0\le x<1$, we have $|g(x)|\le c_{\sigma-1}(1+2^{1+\sigma}\sigma)|x|$ on $(-1,1)$; hence $|g(\cos t)-g(\cos s)|\le C(\cos t+|\cos s|)=C|\cos s-\cos t|$ and $|C_\beta(t,s)|\le C$.

(b) We use $|a(x)|\le1/|x|$ for $0<|x|<\pi$ and $|a(t+s)|\le\frac1{t+s}+\frac1{2\pi-t-s}$. The function $(1+|a(t+s)|)^2$ is integrable on $(0,\pi)^2$ against $\sin t\dd t\dd s$ and against $\sin s\dd t\dd s$: near the corner $(0,0)$, $\int_0^1\!\!\int_0^1t\,(t+s)^{-2}\dd t\dd s<\infty$, and the corner $(\pi,\pi)$ is symmetric. By~\eqref{eq:Jpsi} and (a), $|J_u(t,s)|\le|\psi(t)-\psi(s)|/|t-s|+(1+c'_\beta)(1+|a(t+s)|)$, and by~\eqref{eq:Ku}, with $|\operatorname{Im}(u(t)\overline{u(s)})|\le\sigma|t-s|+|\psi(t)-\psi(s)|$, $|k_u(t,s)|\le\sigma+|\psi(t)-\psi(s)|/|t-s|+1+|a(t+s)|$. The first terms are square integrable against $\sin t$, resp.\ $\sin s$, because $[\psi]_w<\infty$.

(c) Let $m_j:=\psi_j-\psi$. By~\eqref{eq:Jpsi}, (a) and $|\sin X-\sin X'|\le|X-X'|$,
\begin{gather*}
\bigl|J_{u_j}-J_u\bigr|(t,s)\le\frac{|m_j(t)-m_j(s)|}{|t-s|}+\Delta_j(t,s),\\
0\le\Delta_j\le2(1+c'_\beta)\bigl(1+|a(t+s)|\bigr),\\
\begin{aligned}
\Delta_j:={}&|B_\beta|\,\bigl|\sin(\psi_j(t)+\psi_j(s))-\sin(\psi(t)+\psi(s))\bigr|\\
&+|C_\beta|\,\bigl|\sin\psi_j(t)\sin\psi_j(s)-\sin\psi(t)\sin\psi(s)\bigr|,
\end{aligned}
\end{gather*}
and $\Delta_j$ tends to zero almost everywhere. The first term tends to zero in $L^2(\sin t\dd t\dd s)$ because $[m_j]_w\to0$, and the second one by dominated convergence. The same argument applies to $k_{u_j}-k_u$, whose first term is bounded by $|a(t-s)|\,|m_j(t)-m_j(s)|$ and whose other two terms are bounded by $2(1+|a(t+s)|)$ and tend to zero almost everywhere.

(d) On $[\varepsilon,\pi-\varepsilon]^2$ the kernel $k_u$ is square integrable by (b), so $P_\varepsilon\mathcal K_uP_\varepsilon$ is Hilbert--Schmidt, and $1+P_\varepsilon\mathcal K_uP_\varepsilon=P_\varepsilon M_uP_\varepsilon+(1-P_\varepsilon)\succeq\min(1,\mu)$; so $u\in\mathcal U$. The kernel of $\mathcal J^\varepsilon_u$ is the restriction of $J_u$ to $[\varepsilon,\pi-\varepsilon]^2$, which is square integrable, so the principal value is an absolutely convergent integral for almost every $t$, and $\sqrt\pi\,S^{1/2}\mathcal J^\varepsilon_u=P_\varepsilon Y^D_uP_\varepsilon$; likewise $\sqrt\pi\,X_\varepsilon^*=P_\varepsilon Y^R_uP_\varepsilon$. Let $N_\varepsilon:=(1+P_\varepsilon\mathcal K_uP_\varepsilon)^{-1}$. For $b\in H$,
\[
\begin{aligned}
\langle N_\varepsilon P_\varepsilon b,P_\varepsilon b\rangle&{}=\sup_{x\in P_\varepsilon H}\bigl(2\langle x,b\rangle-\langle M_ux,x\rangle\bigr)\\
&{}\le\ \sup_{x\in H}\bigl(2\langle x,b\rangle-\langle M_ux,x\rangle\bigr)=\langle M_u^{-1}b,b\rangle,
\end{aligned}
\]
and the left side increases as $\varepsilon$ decreases. Applying this to the columns $b=Ye_m$ of $Y\in\{Y^D_u,Y^R_u\}$ for an orthonormal basis $(e_m)$ of $P_\varepsilon H$, completed to bases of $P_{\varepsilon'}H$, $\varepsilon'<\varepsilon$, and of $H$, we get that $\operatorname{tr}(P_\varepsilon Y^*P_\varepsilon N_\varepsilon P_\varepsilon YP_\varepsilon)$ increases as $\varepsilon$ decreases and is at most $\operatorname{tr}(Y^*M_u^{-1}Y)$. These numbers are $\mathcal E_{\beta,\varepsilon}[u]$ and $\mathcal Q_\varepsilon[u]$. As $\varepsilon\to0$, $P_\varepsilon YP_\varepsilon\to Y$ in Hilbert--Schmidt norm and $1+P_\varepsilon\mathcal K_uP_\varepsilon\to M_u$ strongly, with the lower bound $\min(1,\mu)$; hence $N_\varepsilon\to M_u^{-1}$ strongly, as in~\eqref{eq:stronginv}, and the argument at the end of the proof of Theorem~\ref{thm:psd} gives the convergence of the traces. This is~\eqref{eq:Gfull}; the supremum in~\eqref{eq:Ebeta} is the limit, by monotonicity.

(e) For $f\in L^2(\mathbb T)$, $\overline{u_j}P_+(u_jf)\to\overline uP_+(uf)$ in $L^2$, by dominated convergence and the continuity of $P_+$; so $1+\mathcal K_{u_j}\to1+\mathcal K_u$ strongly, the lower bound $\mu$ passes to the limit, and the inverses converge strongly. With (c) and the argument at the end of the proof of Theorem~\ref{thm:psd}, $\operatorname{tr}(Y_j^*M_{u_j}^{-1}Y_j)\to\operatorname{tr}(Y^*M_u^{-1}Y)$ for $Y_j=Y^D_{u_j}$, $Y=Y^D_u$ and for $Y_j=Y^R_{u_j}$, $Y=Y^R_u$, and (d) gives the claim.
\end{proof}

For a phase $\Phi$ of Definition~\ref{def:smoothphase} with $-1\notin\sigma(\mathcal K_\Phi)$ the number $\mathcal Q[e^{i\Phi}]$ of~\eqref{eq:Gfull} is $\mathcal Q[\Phi]$, by the last display in the proof of Theorem~\ref{thm:psd}; and for the phases $\phi$ of Theorem~\ref{thm:Fbound}(c),(d) the functional defined there is $F[\phi]=\mathcal S[\phi]-\mathcal Q[e^{i\phi}]$, with $\mathcal S[\phi]:=1-\int_0^\pi\cos\theta\,\phi\dd\theta+\frac12\int_0^\pi\sin(\theta+2\phi)\dd\theta$.

Let $\vartheta_1<\dots<\vartheta_n$ be the angles of $\mathbf z_n=Z_n(\beta,\beta)$ and $\delta^z_k:=\chi(\vartheta_k)-\Phi_\beta(\vartheta_k)-(k-1)\pi$.

\begin{proposition}[The Gauss--Jacobi nodes displaced in the bulk]\label{prop:displaced}
Let $\psi\in C^2[0,\pi]$ be real with compact support in $(0,\pi)$, $\Phi:=\Phi_\beta+\psi$ and $u:=e^{i\Phi}$. For $n\ge n_0(\psi)$ let $\mathbf y_n$ be the node system with the angles $\theta_1<\dots<\theta_n$ defined by
\begin{equation}\label{eq:displaced}
\chi(\theta_k)-\psi(\theta_k)=\chi(\vartheta_k)\qquad(1\le k\le n).
\end{equation}
\begin{enumerate}
\item[(a)] $\theta_k=\vartheta_k$ if and only if $\psi(\vartheta_k)=0$; $|\theta_k-\vartheta_k|\le C/n$; and $\chi(\theta_k)=\Phi(\theta_k)+(k-1)\pi+\delta_k$ with $\delta_k=\delta^z_k+\Phi_\beta(\vartheta_k)-\Phi_\beta(\theta_k)$, so that $|\delta_k|\le C/\min(k,n+1-k)$.
\item[(b)] $\liminf_n\lambda_{\min}(\mathsf C(\mathbf y_n))>0$.
\item[(c)] $nR(\mathbf y_n)\to\mathcal Q[\Phi]$, $n(2-\sum_k\lambda_n(y_k))\to\mathcal S[\Phi]$ and $n(2-I(\mathbf y_n))\to F[\Phi]$.
\item[(d)] $n\,D(\mathbf y_n;\mathbf z_n)\to\mathcal E_\beta[u]$.
\item[(e)] $\mathcal G_\beta[u]=\mathfrak L_\beta[u^2]+2\bigl(c(2+\beta)-F[\Phi]\bigr)$.
\end{enumerate}
\end{proposition}
\begin{proof}
(a) For large $n$ the function $\chi-\psi$ is strictly increasing on $(0,\pi)$, with derivative at least $\frac3{13}(n-1)-\|\psi'\|_\infty\ge cn$ (Theorem~\ref{thm:prufer-lambda}(a)), and it coincides with $\chi$ near the endpoints; so~\eqref{eq:displaced} has exactly one solution for each $k$, the solutions are increasing in $k$, and $|\theta_k-\vartheta_k|\le\|\psi\|_\infty/(cn)$. If $\psi(\vartheta_k)=0$, then $\vartheta_k$ solves~\eqref{eq:displaced}; if $\theta_k=\vartheta_k$, then $\psi(\vartheta_k)=0$ by~\eqref{eq:displaced}. The formula for $\delta_k$ is~\eqref{eq:displaced} with $\chi(\vartheta_k)=\Phi_\beta(\vartheta_k)+(k-1)\pi+\delta^z_k$. By Proposition~\ref{prop:jacobilayer}, $|\delta^z_k|\le C/\min(k,n+1-k)$, and $\delta_k\ne\delta_k^z$ only if $\vartheta_k$ lies in the support of $\psi$, where $\min(k,n+1-k)\ge cn$.

(b) By (a), Proposition~\ref{prop:jacobilayer} and the remarks after Theorem~\ref{thm:psd}, both $\mathbf z_n$, with the phase $\Phi_\beta$, and $\mathbf y_n$, with the phase $\Phi$, satisfy the hypotheses (i)--(iii) of that theorem: the gaps of $\mathbf y_n$ are those of $\mathbf z_n$ up to a factor $1+O(\frac1n)$, because $\chi'\dd\vartheta=(\chi'-\psi')\dd\theta$ along~\eqref{eq:displaced}. The systems $\mathbf z_n$ also satisfy (iv), by Theorem~\ref{thm:gjdefect}(c). We use the notation of the proof of Theorem~\ref{thm:psd} and write $\widehat B_n^z$, $\widehat M_n^z=\mathrm{Id}_H+\widehat B^z_n$ and $\widehat B_n^y$, $\widehat M_n^y$ for the operators formed from the two systems. By that proof, $\widehat M_n^z\to M_*:=1+\mathcal K_{\Phi_\beta}$ strongly, $\widehat M_n^z\succeq\delta_0>0$ and $(\widehat M_n^z)^{-1}\to M_*^{-1}$ strongly; and the kernels of $\widehat B_n^y$ and $\widehat B_n^z$ converge almost everywhere to $c_\Phi$ and $c_{\Phi_\beta}$. Let $[a_1,b_1]\subset(0,\pi)$ be a neighbourhood of the support of $\psi$. The kernel of $\widehat B_n^y-\widehat B_n^z$ vanishes on $I^n_i\times I^n_k$ unless $\vartheta_i$ or $\vartheta_k$ lies in the support of $\psi$. In that case one of the angles lies in $[a_1,b_1]$, so that $|\cot\frac{\theta_i+\theta_k}2|\le C$; and by~\eqref{eq:prufer-kernel} and (a) the kernels of both operators are bounded on $I^n_i\times I^n_k$ by $C+C(|\delta_i|+|\delta_k|+|\delta^z_i|+|\delta^z_k|)/|\theta_i-\theta_k|$, which is at most $C'$: if both angles lie in $[\frac{a_1}2,\frac{\pi+b_1}2]$, the four residuals are $O(\frac1n)$ and $|\theta_i-\theta_k|\ge c|i-k|/n$; otherwise one angle lies in the support of $\psi$ and the other outside $[\frac{a_1}2,\frac{\pi+b_1}2]$, so that $|\theta_i-\theta_k|\ge c$, and the residuals are bounded. By bounded convergence,
\begin{equation}\label{eq:compactdiff}
\widehat B_n^y-\widehat B_n^z\ \longrightarrow\ \mathcal K_\Phi-\mathcal K_{\Phi_\beta}\qquad\text{in Hilbert--Schmidt norm,}
\end{equation}
and the limit is a compact operator. Suppose that $\lambda_{\min}(\mathsf C(\mathbf y_n))\to0$ along a subsequence. Then there are unit vectors $f_n\in H$ with $\widehat M_n^yf_n\to0$, because $0\preceq\widehat M_n^y$ and the norms $\|\widehat M_n^y\|$ are bounded. Along a further subsequence $f_n\to f$ weakly; by~\eqref{eq:compactdiff}, $(\widehat B_n^y-\widehat B_n^z)f_n\to(\mathcal K_\Phi-\mathcal K_{\Phi_\beta})f$ in norm, hence $\widehat M_n^zf_n\to-(\mathcal K_\Phi-\mathcal K_{\Phi_\beta})f$ in norm, and $f_n\to-M_*^{-1}(\mathcal K_\Phi-\mathcal K_{\Phi_\beta})f$ in norm. So $\|f\|=1$ and $(1+\mathcal K_\Phi)f=0$. This contradicts Theorem~\ref{thm:Fbound}(a): $\Phi\in C^2[0,\pi]$ has the endpoint values $\pm\frac{\pi\sigma}2$ of $\Phi_\beta$.

(c) By (a) and (b), Theorem~\ref{thm:psd} and Lemma~\ref{lem:gaincompare} apply to $\mathbf y_n$ and $\Phi$.

(d) Let $\mathsf E:=\mathsf H-\mathrm{Id}$, $\mathsf H=(H_{\mathbf z_n}(y_i,y_k))_{i,k}$, $D_\sigma:=\operatorname{diag}((-1)^k)$, $\Omega:=\operatorname{diag}(n\lambda_n(y_k))$ and $Y_D:=\Omega^{1/2}D_\sigma\mathsf ED_\sigma$. As in Step~1 of the proof of Theorem~\ref{thm:lscD}, without dropping any column,
\begin{gather*}
n\,D(\mathbf y_n;\mathbf z_n)=\operatorname{tr}\bigl(Y_D^{\mathsf T}M_n^{-1}Y_D\bigr)=\operatorname{tr}\bigl(\widehat Y_D^*(\widehat M_n^y)^{-1}\widehat Y_D\bigr),\\
M_n=D_\sigma\mathsf C(\mathbf y_n)D_\sigma,\quad\widehat Y_D:=U_nY_DU_n^* .
\end{gather*}
The kernel of $\widehat Y_D$ on $I^n_i\times I^n_k$ is $\hat y_n:=(n\lambda_n(y_i))^{1/2}(-1)^{i-k}\,n\,\mathsf E_{ik}$. We claim that $\widehat Y_D\to Y^D_u$ in Hilbert--Schmidt norm. Fix $\varepsilon_0>0$ such that $\psi$ vanishes outside $[4\varepsilon_0,\pi-4\varepsilon_0]$.

\emph{Unmoved pairs.} If $\psi(\vartheta_i)=\psi(\vartheta_k)=0$, then $y_i=z_i$, $y_k=z_k$ and $\mathsf E_{ik}=\ell^{\mathbf z}_k(z_i)-\delta_{ik}=0$; and $J_u(t,s)=0$ whenever $\psi(t)=\psi(s)=0$, by~\eqref{eq:Jpsi}.

\emph{Pairs in the bulk.} Let $0<\varepsilon\le\varepsilon_0$ and $i\ne k$ with $\theta_i,\theta_k\in[\varepsilon,\pi-\varepsilon]$. By (a), $\chi(\theta_k)-\Phi_\beta(\theta_k)=\psi(\theta_k)+(k-1)\pi+\delta_k$ with $|\delta_k|\le C_\varepsilon/n$, so Lemma~\ref{lem:pruferpair}(c) gives $\zeta(\theta_k)=(-1)^{k-1}e^{i\psi(\theta_k)}(1+O_\varepsilon(\frac1n))$ for the numbers of Proposition~\ref{prop:Hprufer}. As in Step~2 of the proof of Theorem~\ref{thm:lscD}, \eqref{eq:Hprufer}, \eqref{eq:jkernel} and~\eqref{eq:Jpsi} give
\begin{equation}\label{eq:bulkpairs}
(-1)^{i-k}\,n\,\mathsf E_{ik}=\frac n{N_\beta}\,J_u(\theta_i,\theta_k)+\rho'_{ik},\qquad|\rho'_{ik}|\le\frac{C_\varepsilon}{|i-k|},
\end{equation}
where we used $n|\theta_i-\theta_k|\ge c|i-k|$. Since $\psi\in C^1$, the function $J_u$ is bounded on $[\varepsilon,\pi-\varepsilon]^2$ and extends continuously to the diagonal. For $i=k$, $|\mathsf E_{kk}|=|L_{\mathbf z_n}(y_k)-1|\le C_\varepsilon/n$, by Proposition~\ref{prop:fejersum}(c).

\emph{A node of the endpoint zones and a moved node.} Let $\theta_i\notin[\varepsilon_0,\pi-\varepsilon_0]$ and $\psi(\vartheta_k)\ne0$. Then $y_i=z_i$ for large $n$, $\theta_k\in[3\varepsilon_0,\pi-3\varepsilon_0]$, and $\mathsf E_{ik}=\mathsf E_{ki}=\ell^{\mathbf z}_i(y_k)=p_n(y_k)/((y_k-z_i)p_n'(z_i))$. By~\eqref{eq:pnprufer} and Lemma~\ref{lem:pruferpair}(a),(b), $|p_n(y_k)|\le C$ and $|p_n'(z_i)|=(\frac2\pi)^{1/2}N_\beta\,\mathsf a(\vartheta_i)\,(\sin\vartheta_i)^{-\beta-\frac32}\ge cn$: at a zero of $p_n$ we have $\cos\varsigma=0$ and $\varsigma'=N_\beta$, and $\mathsf a(\vartheta_i)^{-2}\le1+C/(n\sin\vartheta_i)\le C'$, because $n\sin\vartheta_i\ge c$ for all $i$ ($n\vartheta_1$ tends to the first positive zero of the Bessel function $J_\beta$~\cite[Thm.~8.1.2]{Sz}, and the nodes are symmetric). As $|y_k-z_i|\ge c$, we get $n|\mathsf E_{ik}|\le C$.

\emph{Conclusion.} Write $\hat y_n=\hat y_n^{(1)}+\hat y_n^{(2)}$, where $\hat y_n^{(2)}$ consists of the terms with $\rho'_{ik}$ in~\eqref{eq:bulkpairs}, for $\varepsilon=\varepsilon_0$, and of the diagonal terms. Then $\iint|\hat y_n^{(2)}|^2\dd\nu\dd\nu\le C\sum_{i\ne k}n^{-2}|i-k|^{-2}+C\sum_kn^{-2}\to0$. The three cases cover all pairs for large $n$, and $n\lambda_n(y_i)\le C$; so $|\hat y_n^{(1)}|\le C$ on $(0,\pi)^2$. For almost every $(t,s)$ with $t\ne s$, \eqref{eq:bulkpairs} with $\varepsilon:=\frac12\min(t,s,\pi-t,\pi-s,\varepsilon_0)$, $n\lambda_n(\cos\theta_{i_n(t)})\to\pi\sin t$ and the continuity of $J_u$ off the diagonal give $\hat y_n^{(1)}(t,s)\to(\pi\sin t)^{1/2}J_u(t,s)$. By bounded convergence $\widehat Y_D\to Y^D_u$ in Hilbert--Schmidt norm. By (b) and the proof of Theorem~\ref{thm:psd}, $(\widehat M_n^y)^{-1}\to(1+\mathcal K_\Phi)^{-1}$ strongly, with uniformly bounded norms, and the argument at the end of that proof gives $nD(\mathbf y_n;\mathbf z_n)\to\operatorname{tr}((Y^D_u)^*M_u^{-1}Y^D_u)=\mathcal E_\beta[u]$.

(e) By (a), $\frac1n\sum_k|\delta_k|\to0$, so the functions $v_n$ of $\mathbf y_n$ converge to $u^2=e^{2i\Phi}$ in $L^2(\nu)$, and~\eqref{eq:deficitformula} applies with $v=u^2$. By (c) and (d) its left side tends to $F[\Phi]$ and $n(D+R)$ tends to $\mathcal E_\beta[u]+\mathcal Q[\Phi]$, which is $\mathcal G_\beta[u]$ by Lemma~\ref{lem:jbounds}(d); here $1+\mathcal K_u\succeq\mu>0$ by Theorem~\ref{thm:Fbound}(a), and $[\psi]_w<\infty$ because $\psi$ is Lipschitz.
\end{proof}
\begin{theorem}[No loss]\label{thm:noloss}
Let $-1<\beta<-\frac12$.
\begin{enumerate}
\item[(a)] Let $\Phi\in C^2[0,\pi]$ with $0\le\Phi(0)<\frac\pi4$ and $-\frac\pi4<\Phi(\pi)\le0$, and $u:=e^{i\Phi}$. Then $u\in\mathcal U$ and
\begin{equation}\label{eq:noloss}
\mathcal G_\beta[u]=\mathfrak L_\beta\bigl[u^2\bigr]+2\bigl(c(2+\beta)-F[\Phi]\bigr).
\end{equation}
\item[(b)] Let $\phi$ be a phase as in Theorem~\ref{thm:Fbound}\textup{(c)} or \textup{(d)}, formed with a function $\Phi$ as in \textup{(a)}: $\phi=\Phi+\psi+\psi_2$, where $\psi_2$ is bounded and its odd extension belongs to $H^{1/2}(\mathbb T)$, and $\psi$ is measurable with $[\psi]_w<\infty$ and either $\Phi=0$ and $\|\psi\|_\infty<\frac\pi4$, or $4\|\psi\|_\infty<\min\sigma(1+\mathcal K_\Phi)$ (for instance $\psi=0$). Let $u:=e^{i\phi}$. Then $u\in\mathcal U$, $1+\mathcal K_u$ is invertible on $H$, and~\eqref{eq:noloss} holds with $F[\phi]$ in place of $F[\Phi]$.
\item[(c)] \emph{Summands of class $H^{1/2}$ that are not bounded; phases in the cell near the endpoints.} The statements of \textup{(b)} remain true if $\psi_2$ is not bounded. Let $\phi=\Phi+\psi+\psi_2$ with $\Phi$ and $\psi$ as in \textup{(b)} and a real function $\psi_2\in L^2(0,\pi)$ whose odd extension belongs to $H^{1/2}(\mathbb T)$, and let $u:=e^{i\phi}$. Then $u\in\mathcal U$, $1+\mathcal K_u$ is invertible on $H$, the operator $Y:=\sqrt\pi\,\mathcal K_uS^{1/2}$ is Hilbert--Schmidt, and with
\[
\begin{aligned}
F[\phi]&{}:=1-\int_0^\pi\cos\theta\,\phi(\theta)\dd\theta+\frac12\int_0^\pi\sin\bigl(\theta+2\phi(\theta)\bigr)\dd\theta\\
&\quad{}-\operatorname{tr}\bigl(Y^*(1+\mathcal K_u)^{-1}Y\bigr),
\end{aligned}
\]
the identity~\eqref{eq:noloss} holds for $\phi$, the bound~\eqref{eq:Fbound} holds for $\phi$ with the function $\rho_\phi$ of Theorem~\ref{thm:Fbound}\textup{(d)}, and $F[\phi]=\cstar$ if and only if $\phi=\Phi^*$ almost everywhere. In particular, all this holds for every real measurable function $\phi$ on $(0,\pi)$ with $[\phi]_w<\infty$ for which there are numbers $c_0>0$ and $b_0<\frac\pi4$ with $|\phi|\le b_0$ almost everywhere on $(0,c_0)\cup(\pi-c_0,\pi)$.
\item[(d)] For $\beta=-\frac34$ and $u$, $\phi$ as in \textup{(a)}, \textup{(b)} or \textup{(c)},
\[
\begin{aligned}
&\mathcal G_{-3/4}[u]-\mathfrak L_{-3/4}\bigl[u^2\bigr]=2\bigl(\cstar-F[\phi]\bigr)\\
&\qquad{}\ge\ \frac1{2\pi}\int_{-1}^1\!\!\int_{-1}^1\frac{w_0(x)\,w_0(y)}{(x-y)^2}\,\frac{\bigl(\rho_\phi(x)-\rho_\phi(y)\bigr)^2}{\rho_\phi(x)\,\rho_\phi(y)}\dd x\dd y\ \ge0,
\end{aligned}
\]
with $\rho_\phi$ as in Theorem~\ref{thm:Fbound}, and the left side vanishes if and only if $\phi=\Phi^*$ almost everywhere.
\end{enumerate}
\end{theorem}
\begin{proof}
(a) Let $\psi:=\Phi-\Phi_\beta\in C^2[0,\pi]$, and for small $\varepsilon>0$ let $\eta_\varepsilon(\theta):=S(\frac\theta\varepsilon-1)S(\frac{\pi-\theta}\varepsilon-1)$ with the function $S$ of~\eqref{eq:hybrid}, $\psi_\varepsilon:=\eta_\varepsilon\psi$, $\Phi^{(\varepsilon)}:=\Phi_\beta+\psi_\varepsilon$ and $u_\varepsilon:=e^{i\Phi^{(\varepsilon)}}$. Then $\psi_\varepsilon\in C^2[0,\pi]$ has compact support in $(0,\pi)$, and Proposition~\ref{prop:displaced}(e) gives~\eqref{eq:noloss} for $\Phi^{(\varepsilon)}$. We let $\varepsilon\to0$.

\emph{Uniform invertibility.} The endpoint values of $\Phi$ and of $\Phi_\beta$ have modulus less than $\frac\pi4$. So there are $c_0\in(0,\frac\pi4]$ and $b_0<\frac\pi4$ with $|\Phi|\le b_0$ and $|\Phi_\beta|\le b_0$ on $[0,2c_0]\cup[\pi-2c_0,\pi]$. Let $\tilde\eta:=1-\eta_{c_0}$, which equals $1$ on $[0,c_0]\cup[\pi-c_0,\pi]$ and vanishes on $[2c_0,\pi-2c_0]$, and let $2\varepsilon\le c_0$. Then $\Phi^{(\varepsilon)}=\tilde\eta\,\Phi^{(\varepsilon)}+\psi_0$ with $\psi_0:=(1-\tilde\eta)\Phi$, which does not depend on $\varepsilon$, belongs to $C^2[0,\pi]$ and vanishes near the endpoints. Since $\Phi^{(\varepsilon)}=\eta_\varepsilon\Phi+(1-\eta_\varepsilon)\Phi_\beta$ lies between $\Phi$ and $\Phi_\beta$, $|\tilde\eta\,\Phi^{(\varepsilon)}|\le b_0$. As in the proof of Lemma~\ref{lem:hybrid}(c), Theorem~\ref{thm:twoproj}(d), which holds for every measurable unimodular function, and Lemma~\ref{lem:hhalf}(c) give
\begin{gather*}
1+\mathcal K_{u_\varepsilon}\ \succeq\ \mu_\Phi:=\frac{\mu_0}2\exp\Bigl(-4\sqrt\pi\,|\psi_0|_{1/2}-\frac{8\pi|\psi_0|_{1/2}^2}{\mu_0}\Bigr),\\
\mu_0:=\frac{2\cos^42b_0}{4+\cos^42b_0},
\end{gather*}
for all $\varepsilon\le\frac{c_0}2$.

\emph{Convergence.} Clearly $\psi_\varepsilon\to\psi$ pointwise on $(0,\pi)$ and $|\psi_\varepsilon|\le|\psi|$. The function $m:=\psi-\psi_\varepsilon=(1-\eta_\varepsilon)\psi$ vanishes on $[2\varepsilon,\pi-2\varepsilon]$, and $|m|\le\|\psi\|_\infty$, $|m'|\le C/\varepsilon$. So $|m(t)-m(s)|^2/|t-s|^2\le C\varepsilon^{-2}$ on $[0,4\varepsilon]^2$, where $\sin t+\sin s\le8\varepsilon$, and for $t\le2\varepsilon$, $s\ge4\varepsilon$ the integrand of $[m]_w^2$ is at most $\|\psi\|_\infty^2(t+s)/(s-t)^2\le6\|\psi\|_\infty^2/s$; the other endpoint is symmetric. Hence $[\psi-\psi_\varepsilon]_w^2\le C\varepsilon+C\varepsilon\log\frac1\varepsilon\to0$. By Lemma~\ref{lem:jbounds}(e), $1+\mathcal K_u\succeq\mu_\Phi$, $u\in\mathcal U$, and $\mathcal G_\beta[u_\varepsilon]\to\mathcal G_\beta[u]$, $\mathcal Q[u_\varepsilon]\to\mathcal Q[u]=\mathcal Q[\Phi]$. Moreover $\mathcal S[\Phi^{(\varepsilon)}]\to\mathcal S[\Phi]$ by bounded convergence, so $F[\Phi^{(\varepsilon)}]\to F[\Phi]$; and $\mathfrak L_\beta[u_\varepsilon^2]\to\mathfrak L_\beta[u^2]$, because $\mathfrak L_\beta[v]$ is the integral of a function of $\theta$ and $v(\theta)$ that is affine in $v$ with bounded coefficients (Theorem~\ref{thm:deficitformula}(a)). This proves~\eqref{eq:noloss}.

(b) The proof of Theorem~\ref{thm:Fbound}(c),(d) provides functions $\phi_j\in C^2[0,\pi]$ with the endpoint values of $\Phi$, of the form $\phi_j=\Phi+\psi_j+\psi_{2,j}$, such that: $\psi_j\in C_c^\infty(0,\pi)$, $\psi_j\to\psi$ almost everywhere and $[\psi_j-\psi]_w\to0$ ($\psi_j=0$ if $\psi=0$); $\psi_{2,j}$ are the Fej\'er means of the odd extension of $\psi_2$, sine polynomials with $\psi_{2,j}\to\psi_2$ almost everywhere, boundedly, and $|\psi_{2,j}-\psi_2|_{1/2}\to0$; $1+\mathcal K_{\phi_j}\succeq c>0$ for all large $j$; and $F[\phi_j]\to F[\phi]$. By (a), \eqref{eq:noloss} holds for every $\phi_j$. For the odd extension of $m:=\psi_{2,j}-\psi_2$ we have $\iint_{(0,\pi)^2}|m(t)-m(s)|^2|t-s|^{-2}\dd t\dd s\le\frac14\iint_{(0,\pi)^2}|m(t)-m(s)|^2\sin^{-2}\frac{t-s}2\dd t\dd s\le4\pi^2|m|_{1/2}^2$; so $[\phi_j-\phi]_w\to0$, and Lemma~\ref{lem:jbounds}(e), applied to $\phi_j-\Phi_\beta$ and $\phi-\Phi_\beta$ (the function $\Phi-\Phi_\beta$ is Lipschitz), gives $u\in\mathcal U$, $1+\mathcal K_u\succeq c$ and $\mathcal G_\beta[e^{i\phi_j}]\to\mathcal G_\beta[u]$. As in (a), $\mathfrak L_\beta[e^{2i\phi_j}]\to\mathfrak L_\beta[u^2]$.

(c) Let $r:=\|\psi\|_\infty$ and $U:=e^{i(\Phi+\psi)}$. As in the first step of the proof of Theorem~\ref{thm:Fbound}(d), $1+\mathcal K_U\succeq c_1>0$, where $c_1:=2\kappa^4/(4+\kappa^4)$ with $\kappa:=\cos2r$ if $\Phi=0$ and $r<\frac\pi4$ (Theorem~\ref{thm:twoproj}(d)), and $c_1:=\min\sigma(1+\mathcal K_\Phi)-4r$ otherwise (Theorem~\ref{thm:twoproj}(b)). Let $\psi_{2,j}$ be the Fej\'er means of the odd extension of $\psi_2$. They are sine polynomials, $\psi_{2,j}\to\psi_2$ almost everywhere and in $L^2$, $|\psi_{2,j}|_{1/2}\le|\psi_2|_{1/2}$, and $|\psi_{2,j}-\psi_2|_{1/2}\to0$. So $\phi_j:=\Phi+\psi+\psi_{2,j}$ is a phase as in (b): \eqref{eq:noloss} holds for $\phi_j$, and $F[\phi_j]\le\cstar-\mathcal D[\rho_{\phi_j}]$ by Theorem~\ref{thm:Fbound}(d), with the functional $\mathcal D$ of its proof. By Lemma~\ref{lem:hhalf}(c), applied to $U$ and to $\psi_{2,j}$,
\[
1+\mathcal K_{\phi_j}\ \succeq\ \mu:=\frac{c_1}2\exp\Bigl(-4\sqrt\pi\,|\psi_2|_{1/2}-\frac{8\pi|\psi_2|_{1/2}^2}{c_1}\Bigr)\qquad\text{for all }j.
\]
By the inequality in the proof of (b), $[m]_w^2\le2\iint_{(0,\pi)^2}|m(t)-m(s)|^2|t-s|^{-2}\dd t\dd s\le8\pi^2|m|_{1/2}^2$ for $m=\psi_2$ and for $m=\psi_{2,j}-\psi_2$. So $[\phi-\Phi_\beta]_w<\infty$, because $\Phi-\Phi_\beta$ is Lipschitz and $[\psi]_w<\infty$, and $[\phi_j-\phi]_w\to0$. Lemma~\ref{lem:jbounds}(b),(d),(e), applied to $\phi_j-\Phi_\beta$ and $\phi-\Phi_\beta$, shows that $Y=Y^R_u$ is Hilbert--Schmidt, $1+\mathcal K_u\succeq\mu$, $u\in\mathcal U$, $\mathcal G_\beta[e^{i\phi_j}]\to\mathcal G_\beta[u]$ and $\mathcal Q[e^{i\phi_j}]\to\mathcal Q[u]=\operatorname{tr}(Y^*(1+\mathcal K_u)^{-1}Y)$. In $F[\phi_j]=1-\int_0^\pi\cos\theta\,\phi_j+\frac12\int_0^\pi\sin(\theta+2\phi_j)-\mathcal Q[e^{i\phi_j}]$ the first integral converges because $\psi_{2,j}\to\psi_2$ in $L^2$, and the second by bounded convergence. Hence $F[\phi_j]\to F[\phi]$; and $\mathfrak L_\beta[e^{2i\phi_j}]\to\mathfrak L_\beta[u^2]$ as in (a). This proves~\eqref{eq:noloss} for $\phi$. Moreover $\Phi_0+\psi+\psi_{2,j}\to\Phi_0+\psi+\psi_2$ in $L^2(\mathbb T)$, with the function $\Phi_0$ of Theorem~\ref{thm:Fbound}; so the conjugate functions converge in $L^2(\mathbb T)$ and, along a subsequence, almost everywhere. Then $\rho_{\phi_j}\to\rho_\phi$ almost everywhere, and Fatou's lemma gives $\mathcal D[\rho_\phi]\le\liminf_j\mathcal D[\rho_{\phi_j}]\le\cstar-F[\phi]$, which is~\eqref{eq:Fbound}. If $F[\phi]=\cstar$, then $\mathcal D[\rho_\phi]=0$ and $\rho_\phi$ is constant almost everywhere, and the last step of the proof of Theorem~\ref{thm:Fbound}(d), which uses only that $\Phi_0+\psi+\psi_2\in L^2(\mathbb T)$, gives $\phi=\Phi^*$ almost everywhere; conversely $F[\Phi^*]=\cstar$.

\emph{The last statement of \textup{(c)}.} We may assume that $c_0\le1$ and, after a change of $\phi$ on a null set, that $|\phi|\le b_0$ everywhere on $Z:=(0,c_0)\cup(\pi-c_0,\pi)$. Let $\tilde\eta\in C^\infty[0,\pi]$ with $0\le\tilde\eta\le1$, $\tilde\eta=1$ on $[0,\frac{c_0}3]\cup[\pi-\frac{c_0}3,\pi]$ and $\tilde\eta=0$ on $[\frac{2c_0}3,\pi-\frac{2c_0}3]$, and put $\psi:=\tilde\eta\,\phi$, $\psi_2:=(1-\tilde\eta)\,\phi$. Then $\|\psi\|_\infty\le b_0<\frac\pi4$, and for all $t,s\in(0,\pi)$
\[
|\psi(t)-\psi(s)|\le|\phi(t)-\phi(s)|+b_0\|\tilde\eta'\|_\infty|t-s|:
\]
if $s\in Z$, write $\psi(t)-\psi(s)=\tilde\eta(t)(\phi(t)-\phi(s))+\phi(s)(\tilde\eta(t)-\tilde\eta(s))$; if $s\notin Z$, then $\tilde\eta(s)=0$ and $\psi(t)-\psi(s)=\phi(t)(\tilde\eta(t)-\tilde\eta(s))$, which vanishes unless $t\in Z$. Hence $[\psi]_w\le[\phi]_w+2\sqrt\pi\,b_0\|\tilde\eta'\|_\infty<\infty$, because $\iint(\sin t+\sin s)\dd t\dd s=4\pi$, and $|\psi_2(t)-\psi_2(s)|\le2|\phi(t)-\phi(s)|+b_0\|\tilde\eta'\|_\infty|t-s|$. The function $\psi_2$ vanishes outside $K:=[\frac{c_0}3,\pi-\frac{c_0}3]$. On $K_1:=[\frac{c_0}6,\pi-\frac{c_0}6]$ the weight $\sin t+\sin s$ is at least $2\sin\frac{c_0}6$, so $\iint_{K_1^2}|\psi_2(t)-\psi_2(s)|^2|t-s|^{-2}\dd t\dd s<\infty$; as $\psi_2=0$ on $K_1\setminus K$, which has positive measure, and $|t-s|\le\pi$, it follows that $\psi_2\in L^2(0,\pi)$. For the odd extension of $\psi_2$ the integrand of the double integral for $|\psi_2|_{1/2}^2$ vanishes unless $t$ or $s$ belongs to $K\cup(-K)$; on $K_1^2$ and on $(-K_1)^2$ it is at most $\pi^2|\psi_2(t)-\psi_2(s)|^2|t-s|^{-2}$; and if $t\in\pm K$ and $s$ does not belong to the interval $\pm K_1$ with the same sign, the distance of $t$ and $s$ on $\mathbb T$ is at least $\frac{c_0}6$, and the integrand is at most $2(\psi_2(t)^2+\psi_2(s)^2)/\sin^2\frac{c_0}{12}$. So $|\psi_2|_{1/2}<\infty$, and $\phi=0+\psi+\psi_2$ is a phase as in the first part of (c), with $\Phi=0$.

(d) For $\beta=-\frac34$ we have $c(2+\beta)=\cstar$, so the identity is~\eqref{eq:noloss}; the inequalities and the case of equality are Theorem~\ref{thm:Fbound}(b)--(d) and part (c).
\end{proof}
\begin{proposition}[Winding, and the Hankel form]\label{prop:winding}
Let $u$ be a measurable function on $(0,\pi)$ with $|u|=1$, extended by $u(-\theta)=\overline{u(\theta)}$, and $v:=u^2$.
\begin{enumerate}
\item[(a)] Let $u_1(\theta):=e^{i\theta}u(\theta)$ on $(0,\pi)$ and $g:=\operatorname{Re}u_1$. Then $k_{u_1}(t,s)=k_u(t,s)+2g(t)g(s)$, that is, $\mathcal K_{u_1}=\mathcal K_u+2\langle\,\cdot\,,g\rangle g$. In particular $1+\mathcal K_{u_1}\succeq1+\mathcal K_u$.
\item[(b)] Let $T:H\to H^2$, $Tf:=P_+(uf)$, where $f$ is identified with its even extension. Then $1+\mathcal K_u=2T^*T$ and $2TT^*=1+\Gamma_v$, where $\Gamma_v$ is the Hankel operator on $H^2$ with the matrix $(\hat v(j+k))_{j,k\ge0}$ in the basis $(z^k)_{k\ge0}$. Consequently $\sigma(\mathcal K_u)\setminus\{-1\}=\sigma(\Gamma_v)\setminus\{-1\}$.
\item[(c)] Let $\Phi$ be as in Theorem~\ref{thm:noloss}\textup{(a)} and $u_1:=e^{i(\Phi+\theta)}$. Then $u_1\in\mathcal U$, $1+\mathcal K_{u_1}$ is invertible and $\mathcal G_\beta[u_1]<\infty$. But the weight $\exp(2\,\mathcal C(\Phi+\theta))$ of the lift $\Phi+\theta$, formed with the odd extension as in Theorem~\ref{thm:Fbound}, is a constant multiple of $(1+x)^{-2}w_\Phi$, and with $\rho:=(1+x)^{-2}\rho_\Phi$ the double integral of Theorem~\ref{thm:noloss}\textup{(d)} is infinite.
\end{enumerate}
\end{proposition}
\begin{proof}
(a) By~\eqref{eq:twoproj}, $1+\mathcal K_u=\overline uP_+u+u\overline P_+\overline u$ on the even functions. For $h\in L^2(\mathbb T)$, $\overline zP_+(zh)=P_+h+\hat h(-1)\overline z$ and $z\overline P_+(\overline zh)=\overline P_+h+\hat h(1)z$. For a real even $f$ and $h=uf$ we have $\hat h(-1)=\frac1{2\pi}\int_{-\pi}^\pi ufz\dd\theta=\langle f,g\rangle$, because $zu$ takes conjugate values at $\pm\theta$; likewise $\widehat{\overline uf}(1)=\langle f,g\rangle$. Hence $(1+\mathcal K_{u_1})f=(1+\mathcal K_u)f+\langle f,g\rangle(\overline{zu}+zu)=(1+\mathcal K_u)f+2\langle f,g\rangle g$. (For $u=e^{i\Phi}$ this is the identity $c_{\Phi+\theta}(\theta,\theta')=c_\Phi(\theta,\theta')+2\cos(\Phi(\theta)+\theta)\cos(\Phi(\theta')+\theta')$, which follows from~\eqref{eq:cPhi} by the addition theorems.)

(b) For real even $f$, $\langle(1+\mathcal K_u)f,f\rangle=2\|P_+(uf)\|^2$ (Theorem~\ref{thm:twoproj}(a)), and both sides are Hermitian forms on the complex even functions that are real on real functions; so $1+\mathcal K_u=2T^*T$. For $G\in H^2$ and even $f$, $\langle Tf,G\rangle=\langle f,\overline uG\rangle$, so $T^*G$ is the even part of $\overline uG$: $(T^*G)(\theta)=\frac12(\overline{u(\theta)}G(e^{i\theta})+u(\theta)G(e^{-i\theta}))$. Hence $2TT^*G=P_+(G+v\,G(\overline z))=G+P_+(v\,G(\overline z))$, and $\langle P_+(v\overline z^{\,j}),z^k\rangle=\hat v(j+k)$. The nonzero spectra of $T^*T$ and $TT^*$ coincide.

(c) By (a) and Theorem~\ref{thm:Fbound}(a), $1+\mathcal K_{u_1}\succeq1+\mathcal K_\Phi\succeq\mu>0$; and $\Phi+\theta-\Phi_\beta$ is Lipschitz, so Lemma~\ref{lem:jbounds}(d) applies. The odd $2\pi$-periodic extension of $\theta$ is $2\sum_{k\ge1}(-1)^{k+1}\frac{\sin k\theta}k$, its conjugate function is $-2\sum_{k\ge1}(-1)^{k+1}\frac{\cos k\theta}k=-2\log(2\cos\frac\theta2)$, and $\exp(-4\log(2\cos\frac\theta2))=\frac14(1+\cos\theta)^{-2}$. The function $\rho_\Phi$ is $(1-x)^{a_1-\frac14}(1+x)^{a_2-\frac14}$ times a positive continuous function on $[-1,1]$, with $0\le a_2<\frac12$. So for $x$ in a fixed compact subinterval of $(-1,1)$ and $y$ near $-1$ we have $\rho(y)/\rho(x)\ge c\,(1+y)^{a_2-\frac94}$, and the integrand, which is at least $w_0(x)w_0(y)(x-y)^{-2}(\rho(y)/\rho(x)-2)$, is at least $c'(1+y)^{a_2-2}-C$ there; this is not integrable, because $a_2-2<-1$.
\end{proof}
\subsection{Squares of polynomials on the nodes, and two lower bounds for the limit phases}\label{subsec:winding}
Throughout this section $\mathsf p_j:=(j+\frac12)^{1/2}P_j$ are the orthonormal Legendre polynomials, so that $K_n(x,t)=\sum_{j<n}\mathsf p_j(x)\mathsf p_j(t)$; for polynomials, $\|\cdot\|$ and $\langle\cdot,\cdot\rangle$ are the norm and the inner product of $L^2(-1,1)$; and
\begin{gather*}
\mathsf w_n:=n\max_{-1\le x\le1}\lambda_n(x),\qquad\mathsf k_n(\tau):=\frac4{\bigl(\sqrt\tau+\sqrt{\tau+4\mathsf w_n}\bigr)^2},\\
\mathsf k(\tau):=\frac4{\bigl(\sqrt\tau+\sqrt{\tau+4\pi}\bigr)^2}
\end{gather*}
for $\tau\ge0$. So $s=\mathsf k_n(\tau)$ is the solution of $\mathsf w_ns+\sqrt{\tau s}=1$, the functions $\mathsf k_n$ and $\mathsf k$ are decreasing, $\mathsf k(0)=\frac1\pi$, and $|\mathsf w_n-\pi|\le C/n$ by~\eqref{eq:lambdalower}, so that $\mathsf k_n\to\mathsf k$ uniformly on $[0,\infty)$.
\begin{lemma}[Squares of polynomials on a node system]\label{lem:mz}
Let $\mathbf y$ be a system of $n$ nodes in $[-1,1]$, $\lambda_k=\lambda_n(y_k)$, and $r_k:=\ell_k-\lambda_kK_n(y_k,\cdot)$, so that $\sum_k\|r_k\|^2=R(\mathbf y)$ by Lemma~\ref{lem:remainders}\textup{(a)}.
\begin{enumerate}
\item[(a)] For every polynomial $q$ of degree less than $n$,
\begin{equation}\label{eq:mzid}
\begin{gathered}
\int_{-1}^1q^2\dd x-\sum_{k=1}^n\lambda_k\,q(y_k)^2=\sum_{k=1}^nq(y_k)\,\langle r_k,q\rangle,\\
\Bigl|\int_{-1}^1q^2\dd x-\sum_{k=1}^n\lambda_k\,q(y_k)^2\Bigr|\ \le\ \|q\|\,\Bigl(R(\mathbf y)\sum_{k=1}^nq(y_k)^2\Bigr)^{1/2}.
\end{gathered}
\end{equation}
\item[(b)] For every polynomial $q$ of degree less than $n$,
\begin{equation}\label{eq:mz}
\frac1n\sum_{k=1}^nq(y_k)^2\ \ge\ \mathsf k_n\bigl(nR(\mathbf y)\bigr)\int_{-1}^1q^2\dd x .
\end{equation}
Equivalently, with $\mathsf k_n=\mathsf k_n(nR(\mathbf y))$: for all $a\in\mathbb R^n$ we have $\|\sum_ka_k\ell_k\|^2\le|a|^2/(n\,\mathsf k_n)$, and $\mathsf C\succeq\mathsf k_n\operatorname{diag}(n\lambda_k)$.
\item[(c)] For every $t\in[-1,1]$, $\ \sum_{k=1}^n\ell_k(t)^2\le\bigl(\mathsf k_n(nR(\mathbf y))\,n\lambda_n(t)\bigr)^{-1}$.
\end{enumerate}
\end{lemma}
\begin{proof}
(a) By the reproducing property, $\langle\ell_k,q\rangle=\lambda_kq(y_k)+\langle r_k,q\rangle$. Multiply by $q(y_k)$ and sum over $k$; since $q=\sum_kq(y_k)\ell_k$, the left side becomes $\|q\|^2$. The inequality follows from the Cauchy--Schwarz inequality, applied to each inner product and then to the sum.

(b) Let $q\ne0$ and $\mathsf m:=\sum_kq(y_k)^2/(n\|q\|^2)$. By (a) and $n\lambda_k\le\mathsf w_n$,
\[
\begin{aligned}
\|q\|^2&{}\le\sum_k\lambda_kq(y_k)^2+\|q\|\Bigl(R(\mathbf y)\sum_kq(y_k)^2\Bigr)^{1/2}\\
&{}\le\Bigl(\mathsf w_n\mathsf m+\bigl(nR(\mathbf y)\,\mathsf m\bigr)^{1/2}\Bigr)\|q\|^2 .
\end{aligned}
\]
The function $s\mapsto\mathsf w_ns+(nR(\mathbf y)s)^{1/2}$ increases, and it equals $1$ at $s=\mathsf k_n(nR(\mathbf y))$; so $\mathsf m\ge\mathsf k_n(nR(\mathbf y))$. Every polynomial of degree less than $n$ is $q=\sum_ka_k\ell_k$ with $a_k=q(y_k)$, and $\|q\|^2=a^{\mathsf T}G^{-1}a$ by Lemma~\ref{lem:remainders}(a); so~\eqref{eq:mz} says $G^{-1}\preceq(n\,\mathsf k_n)^{-1}$, that is, $G\succeq n\,\mathsf k_n$, and $\mathsf C=\Lambda^{1/2}G\Lambda^{1/2}\succeq n\,\mathsf k_n\Lambda$ with $\Lambda=\operatorname{diag}(\lambda_k)$.

(c) Let $a_k:=\ell_k(t)$ and $q:=\sum_ka_k\ell_k$, so that $q(t)=|a|^2=\sum_k\ell_k(t)^2$. By~\eqref{eq:christoffel-extremal} and (b), $q(t)^2\le\|q\|^2/\lambda_n(t)\le|a|^2/(n\,\mathsf k_n\lambda_n(t))$.
\end{proof}
\begin{lemma}[Legendre polynomials of the highest degrees in Pr\"ufer variables]\label{lem:pruferhigh}
Let $a\ge0$ be an integer, $n\ge2(a+1)^2$, and $w(\theta):=n\lambda_n(\cos\theta)$. Then, with $\chi(0):=0$ and $\chi(\pi):=(n-1)\pi$,
\begin{equation}\label{eq:pruferhigh}
\begin{gathered}
\Bigl|\Bigl(\frac{w(\theta)}2\Bigr)^{1/2}\mathsf p_{n-1-a}(\cos\theta)-\cos\bigl(\chi(\theta)-a\theta\bigr)\Bigr|\ \le\ \frac{4(a+1)^2}n\\
(0\le\theta\le\pi).
\end{gathered}
\end{equation}
Consequently, if $G(z)=\sum_{a=0}^Ag_az^a$ is a polynomial with real coefficients, $n\ge2(A+1)^2$ and
\begin{equation}\label{eq:qn}
q_n:=\sum_{a=0}^Ag_a\,\mathsf p_{n-1-a},
\end{equation}
then $\|q_n\|^2=\sum_ag_a^2=\int_0^\pi|G(e^{i\theta})|^2\dd\nu(\theta)$ and, with $C_G:=4\sum_{a=0}^A(a+1)^2|g_a|$,
\begin{equation}\label{eq:qnprufer}
\begin{gathered}
\Bigl|\Bigl(\frac{w(\theta)}2\Bigr)^{1/2}q_n(\cos\theta)-\operatorname{Re}\bigl(e^{-i\chi(\theta)}G(e^{i\theta})\bigr)\Bigr|\ \le\ \frac{C_G}n\\
(0\le\theta\le\pi).
\end{gathered}
\end{equation}
\end{lemma}
\begin{proof}
Let $0<\theta<\pi$ and $x=\cos\theta$. By Proposition~\ref{prop:prufer}, $K_n(x,x)=\varrho^2/(2\sin\theta)$, so $\varrho/(n\sqrt{\sin\theta})=(2/(n\,w(\theta)))^{1/2}$, and the numbers
\[
\Pi_a:=\Bigl(\frac{n\,w(\theta)}2\Bigr)^{1/2}P_{n-1-a}(x)\qquad(-1\le a\le n-1)
\]
satisfy $\Pi_{-1}=\cos(\chi+\theta)$ and $\Pi_0=\cos\chi$. The recurrence $(k+1)P_{k+1}=(2k+1)xP_k-kP_{k-1}$ with $k=n-1-a$ reads
\[
\Pi_{a+1}=2x\,\Pi_a-\Pi_{a-1}+f_a,\qquad f_a:=\frac{x\,\Pi_a-\Pi_{a-1}}{n-1-a}\qquad(0\le a\le n-2).
\]
The numbers $c_a:=\cos(\chi-a\theta)$ satisfy $c_{a+1}=2xc_a-c_{a-1}$, $c_{-1}=\Pi_{-1}$ and $c_0=\Pi_0$. So $e_a:=\Pi_a-c_a$ satisfies $e_{-1}=e_0=0$ and $e_{a+1}=2xe_a-e_{a-1}+f_a$, and therefore
\[
e_a=\sum_{j=0}^{a-1}U_{a-1-j}(x)\,f_j\qquad(a\ge1),
\]
with the Chebyshev polynomials of the second kind, for which $|U_m(x)|\le m+1$; both sides satisfy the same recurrence and vanish for $a=0$, and $e_1=f_0$. Now let $a\ge1$ and $n\ge2(a+1)^2$, and put $\epsilon_b:=\max_{j\le b}|e_j|$. For $j<b\le a$ we have $|f_j|\le(2+|e_j|+|e_{j-1}|)/(n-a)\le2(1+\epsilon_{b-1})/(n-a)$, hence
\[
|e_b|\le\frac{2(1+\epsilon_{b-1})}{n-a}\sum_{j=0}^{b-1}(b-j)=\frac{b(b+1)}{n-a}\,(1+\epsilon_{b-1})\le\frac{1+\epsilon_{b-1}}2 ,
\]
because $n-a\ge2a(a+1)$. By induction $\epsilon_b\le1$ for $b\le a$, and then $|e_a|\le2a(a+1)/(n-a)\le4a(a+1)/n$. Finally $(w/2)^{1/2}\mathsf p_{n-1-a}(x)=\bigl(1-\frac{a+1/2}n\bigr)^{1/2}\Pi_a$ and $0\le1-(1-y)^{1/2}\le y$ for $0\le y\le1$, so the left side of~\eqref{eq:pruferhigh} is at most $|e_a|+\frac{a+1/2}n(1+|e_a|)\le(4a(a+1)+2a+1)/n\le4(a+1)^2/n$; for $a=0$ it is at most $\frac1{2n}$. Both sides of~\eqref{eq:pruferhigh} are continuous on $[0,\pi]$, which gives the endpoints. For~\eqref{eq:qnprufer} note that $\cos(\chi-a\theta)=\operatorname{Re}(e^{-i\chi}e^{ia\theta})$ and sum~\eqref{eq:pruferhigh} with the coefficients $g_a$. The polynomials $\mathsf p_j$ are orthonormal, and $\sum_ag_a^2=\frac1{2\pi}\int_{-\pi}^\pi|G(e^{i\theta})|^2\dd\theta$, where $|G(e^{-i\theta})|=|G(e^{i\theta})|$.
\end{proof}
In the next theorem $H^2$ is the Hardy space of the unit disc with the norm $\|G\|^2=\frac1{2\pi}\int_{-\pi}^\pi|G(e^{i\theta})|^2\dd\theta$, and $G$ stands for the boundary function $G(e^{i\theta})$ where a function on $(0,\pi)$ is meant.
\begin{theorem}[Two lower bounds for the limit phases]\label{thm:twobounds}
Let $\mathbf y_n$, $\mathcal N'$, $v$ and $u$ be as in Theorem~\ref{thm:comparison}, let $\tau_*:=\liminf_{n\in\mathcal N'}nR_n\le C_R$, and let $T:H\to H^2$, $Tf=P_+(uf)$, be the operator of Proposition~\ref{prop:winding}\textup{(b)}.
\begin{enumerate}
\item[(a)] \emph{A lower bound for $T$.} $1+\mathcal K_u\succeq\pi\,\mathsf k(\tau_*)\,S$ on $H$; that is,
\begin{equation}\label{eq:primalbound}
\begin{gathered}
2\,\|Tf\|^2=\bigl\langle(1+\mathcal K_u)f,f\bigr\rangle\ \ge\ \pi\,\mathsf k(\tau_*)\int_0^\pi\sin t\,|f(t)|^2\dd\nu(t)\\
(f\in H).
\end{gathered}
\end{equation}
In particular $-1$ is not an eigenvalue of $\mathcal K_u$.
\item[(b)] \emph{Polynomials on the nodes.} Let $G$ be a polynomial with real coefficients and $q_n$ the polynomials~\eqref{eq:qn}. As $n\to\infty$ in $\mathcal N'$,
\begin{equation}\label{eq:nodesums}
\sum_{k=1}^n\lambda_n(y_k)\,q_n(y_k)^2\ \longrightarrow\ 2\int_0^\pi\bigl(\operatorname{Re}(\overline uG)\bigr)^2\dd\nu,
\end{equation}
and if $G=(1-z^2)E$ with a polynomial $E$, then
\begin{equation}\label{eq:Qv}
\frac1n\sum_{k=1}^nq_n(y_k)^2\ \longrightarrow\ \mathfrak Q_v(G):=\frac2\pi\int_0^\pi\frac{\bigl(\operatorname{Re}(\overline uG)\bigr)^2}{\sin\theta}\dd\nu(\theta) .
\end{equation}
Here $2(\operatorname{Re}(\overline uG))^2=|G|^2+\operatorname{Re}(\overline vG^2)$ depends only on $v$.
\item[(c)] \emph{A lower bound for $T^*$.} Let $E\in H^2$ have real Taylor coefficients and $G:=(1-z^2)E$. Then $T^*G=\operatorname{Re}(\overline uG)$ on $(0,\pi)$, $\mathfrak Q_v(G)=\frac2\pi\|S^{-1/2}T^*G\|^2\le\frac8\pi\|E\|^2$, and
\begin{equation}\label{eq:dualbound}
\begin{gathered}
\Bigl|\,\|G\|^2-2\,\|T^*G\|^2\Bigr|\ \le\ \|G\|\,\bigl(\tau_*\,\mathfrak Q_v(G)\bigr)^{1/2},\\
\mathfrak Q_v(G)\ \ge\ \mathsf k(\tau_*)\,\|G\|^2 .
\end{gathered}
\end{equation}
In particular $\operatorname{Re}(\overline uG)$ does not vanish almost everywhere on $(0,\pi)$ unless $G=0$.
\end{enumerate}
\end{theorem}
\begin{proof}
Passing to a subsequence of $\mathcal N'$ we may assume that $nR_n\to\tau_*$.

(a) It suffices to consider real $f$. Fix $\varepsilon\in(0,\frac\pi2)$. We use the notation of Steps~4 and~5 of the proof of Theorem~\ref{thm:comparison}: the set $B=B_\varepsilon(\mathbf y_n)$, the union $T_n$ of the cells $I^n_k$, $k\in B$, the matrix $M=\mathrm{Id}+B_n$, which is the block $\mathsf C_B$ of the normalized kernel matrix of $\mathbf y_n$ conjugated by the diagonal matrix $D_\sigma$ of signs, $W=\operatorname{diag}(w_k)_{k\in B}$ with $w_k=n\lambda_n(y_k)$, the isometries $V_n$, and $\widehat M_n=\mathrm{Id}_H+V_nB_nV_n^*$. By Lemma~\ref{lem:mz}(b), $\mathsf C\succeq\mathsf k_n(nR_n)\operatorname{diag}(w_k)$. This inequality passes to the principal submatrices on $B$, and the conjugation by $D_\sigma$ does not change a diagonal matrix; so $M\succeq\mathsf k_n(nR_n)W$, and for $f\in H$
\[
\begin{aligned}
\langle\widehat M_nf,f\rangle&{}=\|f\|^2-\|V_n^*f\|^2+\langle MV_n^*f,V_n^*f\rangle\\
&{}\ge\ \|f\|^2-\|V_n^*f\|^2+\mathsf k_n(nR_n)\,\langle WV_n^*f,V_n^*f\rangle .
\end{aligned}
\]
Here $V_nV_n^*f=\mathbf 1_{T_n}\mathsf E_nf$ with the conditional expectation $\mathsf E_n$ onto the step functions on the cells, and $\mathbf 1_{T_n}\to\mathbf 1_{[\varepsilon,\pi-\varepsilon]}$ in $L^2(\nu)$; so $V_nV_n^*f\to P_\varepsilon f$ in $H$ and $\|V_n^*f\|^2\to\|P_\varepsilon f\|^2$. Moreover $\langle WV_n^*f,V_n^*f\rangle=\int\hat w_n|V_nV_n^*f|^2\dd\nu$, where $\hat w_n$ is the step function with the values $w_k$ on $I^n_k$, $k\in B$; and $|w_k-\pi\sin t|\le C/n+\pi\max_j|\theta_j-\frac{j\pi}n|+\frac{\pi^2}n$ for $t\in I^n_k$, by~\eqref{eq:lambdalower}, which tends to zero by Theorem~\ref{thm:comparison}(a). Hence the right side tends to $\|f\|^2-\|P_\varepsilon f\|^2+\pi\,\mathsf k(\tau_*)\langle SP_\varepsilon f,P_\varepsilon f\rangle$, and the left side tends to $\langle(1+P_\varepsilon\mathcal K_uP_\varepsilon)f,f\rangle$ by~\eqref{eq:weaklimits}. For $f=P_\varepsilon f$ this is $\langle(1+\mathcal K_u)f,f\rangle\ge\pi\,\mathsf k(\tau_*)\langle Sf,f\rangle$. The functions with $f=P_\varepsilon f$ for some $\varepsilon$ are dense in $H$, and both sides are continuous on $H$; this proves~\eqref{eq:primalbound}, where the first equality is Proposition~\ref{prop:winding}(b). If $(1+\mathcal K_u)f=0$, then $\int_0^\pi\sin t\,|f|^2\dd\nu=0$ and $f=0$.

(b) Let $w_k:=n\lambda_n(y_k)$, $\chi_k:=\chi(\theta_k)$, $G_k:=G(e^{i\theta_k})$, $\eta_n:=\max_k|\theta_k-\frac{k\pi}n|$, which tends to zero by Theorem~\ref{thm:comparison}(a), and for $t\in I^n_k$ let $\theta_n(t):=\theta_k$, so that $|\theta_n(t)-t|\le\eta_n+\frac\pi n$. By~\eqref{eq:qnprufer}, $w_kq_n(y_k)^2=2(\operatorname{Re}(e^{-i\chi_k}G_k)+\rho_k)^2$ with $|\rho_k|\le C_G/n$, and $2(\operatorname{Re}(e^{-i\chi_k}G_k))^2=|G_k|^2+\operatorname{Re}(\overline{v_n(t)}\,G_k^2)$ for $t\in I^n_k$. Hence
\begin{align*}
\sum_{k=1}^n\lambda_n(y_k)\,q_n(y_k)^2&=\frac1n\sum_{k=1}^nw_kq_n(y_k)^2\\
&=\int_0^\pi\Bigl(\bigl|G(e^{i\theta_n(t)})\bigr|^2+\operatorname{Re}\bigl(\overline{v_n(t)}\,G(e^{i\theta_n(t)})^2\bigr)\Bigr)\dd\nu(t)\\
&\quad+O\Bigl(\frac{C_G(\|G\|_\infty+C_G)}n\Bigr),
\end{align*}
and~\eqref{eq:nodesums} follows, because $G$ is uniformly continuous on the circle and $v_n\to v$ in $L^2(\nu)$.

Now let $G=(1-z^2)E$, so that $|G(e^{i\theta})|=2\sin\theta\,|E(e^{i\theta})|$, and fix $\varepsilon\in(0,\frac\pi2)$ and $B=B_\varepsilon(\mathbf y_n)$. For every $k$ we have $w_k\ge\frac\pi2\sin\theta_k$ by~\eqref{eq:AK} and $w_k\ge n\lambda_n(\pm1)=\frac2n$. So for $k\notin B$
\[
q_n(y_k)^2\le\frac4{w_k}\Bigl(|G_k|^2+\frac{C_G^2}{n^2}\Bigr)\le\frac{32}\pi\,\|E\|_\infty^2\sin\theta_k+\frac{2C_G^2}n\le\frac{32}\pi\,\|E\|_\infty^2\,\varepsilon+\frac{2C_G^2}n,
\]
and there are at most $\frac{2n}\pi(\varepsilon+\eta_n)+2$ such indices. Therefore $\limsup_n\frac1n\sum_{k\notin B}q_n(y_k)^2\le\frac{64}{\pi^2}\|E\|_\infty^2\varepsilon^2$. For $k\in B$ we have $|w_k-\pi\sin\theta_k|\le C/n$ by~\eqref{eq:lambdalower} and $\sin\theta_k\ge\sin\varepsilon$; so $q_n(y_k)^2=\frac2{\pi\sin\theta_k}(\operatorname{Re}(e^{-i\chi_k}G_k))^2+O(\frac1n)$ uniformly in $k\in B$, with a constant that depends on $\varepsilon$ and $G$, and as before
\begin{align*}
\frac1n\sum_{k\in B}q_n(y_k)^2&=\int_{T_n}\frac{|G(e^{i\theta_n(t)})|^2+\operatorname{Re}\bigl(\overline{v_n(t)}\,G(e^{i\theta_n(t)})^2\bigr)}{\pi\sin\theta_n(t)}\dd\nu(t)+O\Bigl(\frac1n\Bigr)\\
&\longrightarrow\ \frac2\pi\int_\varepsilon^{\pi-\varepsilon}\frac{\bigl(\operatorname{Re}(\overline uG)\bigr)^2}{\sin t}\dd\nu(t),
\end{align*}
because $\mathbf 1_{T_n}\to\mathbf 1_{[\varepsilon,\pi-\varepsilon]}$ in $L^2(\nu)$ and $\theta_n(t)\in[\varepsilon,\pi-\varepsilon]$ on $T_n$. The integrand of $\mathfrak Q_v(G)$ is at most $\frac8\pi\sin t\,|E|^2$, so the last integral differs from $\mathfrak Q_v(G)$ by at most $\frac8{\pi^2}\|E\|_\infty^2\varepsilon^2$. Letting $\varepsilon\to0$ we get~\eqref{eq:Qv}.

(c) By the proof of Proposition~\ref{prop:winding}(b), $(T^*G)(\theta)=\frac12(\overline{u(\theta)}G(e^{i\theta})+u(\theta)G(e^{-i\theta}))$, and $G(e^{-i\theta})=\overline{G(e^{i\theta})}$ because the Taylor coefficients of $G$ are real; so $T^*G=\operatorname{Re}(\overline uG)$, and $\mathfrak Q_v(G)=\frac2\pi\|S^{-1/2}T^*G\|^2\le\frac2\pi\int_0^\pi|G|^2(\sin\theta)^{-1}\dd\nu=\frac8\pi\int_0^\pi\sin\theta\,|E|^2\dd\nu\le\frac8\pi\|E\|^2$. First let $E$ be a polynomial. By Lemma~\ref{lem:mz}(a) for $\mathbf y_n$ and the polynomials $q_n$ of~\eqref{eq:qn},
\[
\Bigl|\,\|q_n\|^2-\sum_k\lambda_n(y_k)\,q_n(y_k)^2\Bigr|\le\|q_n\|\,\Bigl(nR_n\cdot\frac1n\sum_kq_n(y_k)^2\Bigr)^{1/2},
\]
and with $\|q_n\|=\|G\|$ (Lemma~\ref{lem:pruferhigh}), (b) and $nR_n\to\tau_*$ this gives the first inequality in~\eqref{eq:dualbound}. Since $\sin\theta\le1$, $2\|T^*G\|^2\le\pi\,\mathfrak Q_v(G)$; so for $G\ne0$ the number $s:=\mathfrak Q_v(G)/\|G\|^2$ satisfies $1\le\pi s+\sqrt{\tau_*s}$, that is, $s\ge\mathsf k(\tau_*)$. For a general $E$ let $E_j$ be the Taylor polynomials of $E$ and $G_j:=(1-z^2)E_j$. Then $E_j\to E$ and $G_j\to G$ in $H^2$, $T^*G_j\to T^*G$ in $H$, and $|\mathfrak Q_v(G_j)^{1/2}-\mathfrak Q_v(G)^{1/2}|\le\mathfrak Q_v(G_j-G)^{1/2}\le(\frac8\pi)^{1/2}\|E_j-E\|$, because $\mathfrak Q_v^{1/2}$ is a seminorm. So~\eqref{eq:dualbound} passes to the limit.
\end{proof}
\subsection{No loss on the sharp range of endpoint values}\label{subsec:sharprange}

\begin{lemma}[The cutoffs of a phase in the sharp range]\label{lem:cutoffs}
Let $-1<\beta<-\frac12$ and $\sigma=\beta+1$, let $\Phi\in C^2[0,\pi]$ with $0\le\Phi(0)<\frac{3\pi}4$ and $-\frac{3\pi}4<\Phi(\pi)\le0$, and put $\psi:=\Phi-\Phi_\beta$, $h_0:=\psi(0)$, $h_\pi:=\psi(\pi)$. For $0<\varepsilon\le\frac14$ let
\[
\eta_\varepsilon(\theta):=S\Bigl(\frac\theta\varepsilon-1\Bigr)\,S\Bigl(\frac{\pi-\theta}\varepsilon-1\Bigr),\qquad\Phi^{(\varepsilon)}:=\Phi_\beta+\eta_\varepsilon\psi,
\]
with the function $S$ of~\eqref{eq:hybrid}; these are the phases in the proof of Theorem~\ref{thm:noloss}\textup{(a)}.
\begin{enumerate}
\item[(a)] There is a constant $C_1$, which depends only on $\|\psi\|_\infty+\|\psi'\|_\infty$, such that for all $\varepsilon\in(0,\frac14]$, $0<\theta<\pi$ and $x=\cos\theta$ the conjugate function of the odd extension of $\eta_\varepsilon\psi$ satisfies
\begin{equation}\label{eq:cutoffconj}
\begin{aligned}
&\Bigl|\,2\,\mathcal C[\eta_\varepsilon\psi](\theta)-\frac{2h_0}\pi\log\max\bigl(1-x,\varepsilon^2\bigr)\\
&\qquad{}+\frac{2h_\pi}\pi\log\max\bigl(1+x,\varepsilon^2\bigr)\Bigr|\ \le\ C_1 .
\end{aligned}
\end{equation}
\item[(b)] There is a constant $\mu>0$, which depends only on $\beta$ and $\Phi$, such that $1+\mathcal K_{\Phi^{(\varepsilon)}}\succeq\mu$ for all $\varepsilon\in(0,\frac14]$.
\end{enumerate}
\end{lemma}
\begin{proof}
(a) We use two facts. For an odd function $f\in L^2(\mathbb T)$ and $0<\theta<\pi$, \eqref{eq:conjop} and $f(-s)=-f(s)$ give, with $x=\cos\theta$,
\begin{equation}\label{eq:conjodd}
\begin{aligned}
(\mathcal Cf)(\theta)&=\PV\frac1{2\pi}\int_0^\pi\Bigl(\cot\frac{\theta-s}2-\cot\frac{\theta+s}2\Bigr)f(s)\dd s\\
&=\PV\frac1\pi\int_0^\pi\frac{\sin s\,f(s)}{\cos s-\cos\theta}\dd s=\PV\frac1\pi\int_{-1}^1\frac{f(\arccos y)}{y-x}\dd y .
\end{aligned}
\end{equation}
And if $g$ is Lipschitz on $\mathbb T$ with the constant $L$, then $(\mathcal Cg)(\theta)=\frac1{2\pi}\int_0^\pi\cot\frac s2\,(g(\theta-s)-g(\theta+s))\dd s$ and $s\cot\frac s2\le2$, so $\|\mathcal Cg\|_\infty\le2L$.

Let $\zeta_0:=\frac12(1+\cos\theta)$ and $\zeta_\pi:=\frac12(1-\cos\theta)$, so that $\psi_{\rm r}:=\psi-h_0\zeta_0-h_\pi\zeta_\pi$ vanishes at $0$ and at $\pi$, and let $\eta^0_\varepsilon(\theta):=S(\frac\theta\varepsilon-1)$ and $\eta^\pi_\varepsilon(\theta):=S(\frac{\pi-\theta}\varepsilon-1)$. Then
\begin{gather*}
\eta_\varepsilon\psi=h_0\,\eta^0_\varepsilon\zeta_0+h_\pi\,\eta^\pi_\varepsilon\zeta_\pi+\rho_\varepsilon,\\
\rho_\varepsilon:=\eta_\varepsilon\psi_{\rm r}-h_0\,(1-\eta^\pi_\varepsilon)\,\eta^0_\varepsilon\zeta_0-h_\pi\,(1-\eta^0_\varepsilon)\,\eta^\pi_\varepsilon\zeta_\pi .
\end{gather*}
The three terms of $\rho_\varepsilon$ vanish at $0$ and at $\pi$, and their derivatives are bounded by a constant that depends only on $\|\psi\|_\infty+\|\psi'\|_\infty$: we have $|\eta_\varepsilon'|\le\frac{35}{16\varepsilon}$, the derivative $\eta_\varepsilon'$ vanishes outside $[\varepsilon,2\varepsilon]\cup[\pi-2\varepsilon,\pi-\varepsilon]$, where $|\psi_{\rm r}|\le2\varepsilon\|\psi_{\rm r}'\|_\infty$; and $(1-\eta^\pi_\varepsilon)\eta^0_\varepsilon\zeta_0$ vanishes outside $[\pi-2\varepsilon,\pi]$, where $\zeta_0\le\varepsilon^2$ and $|\zeta_0'|\le\varepsilon$, and likewise for the third term. So the odd extension of $\rho_\varepsilon$ is Lipschitz on $\mathbb T$, uniformly in $\varepsilon$, and $\|\mathcal C\rho_\varepsilon\|_\infty\le C$.

In the variable $y=\cos\theta$ the function $\eta^0_\varepsilon\zeta_0$ is $k_\varepsilon(y):=\kappa_\varepsilon(y)\,\frac{1+y}2$ with $\kappa_\varepsilon(y):=S(\frac{\arccos y}\varepsilon-1)$, and $\eta^\pi_\varepsilon\zeta_\pi$ is $k_\varepsilon(-y)$. By~\eqref{eq:conjodd},
\begin{gather*}
\mathcal C[\eta^0_\varepsilon\zeta_0](\theta)=\frac1\pi\,\mathcal J_\varepsilon(x),\qquad\mathcal C[\eta^\pi_\varepsilon\zeta_\pi](\theta)=-\frac1\pi\,\mathcal J_\varepsilon(-x),\\
\mathcal J_\varepsilon(x):=\PV\int_{-1}^1\frac{k_\varepsilon(y)}{y-x}\dd y .
\end{gather*}
So~\eqref{eq:cutoffconj} follows from the bound
\begin{equation}\label{eq:Jeps}
\bigl|\mathcal J_\varepsilon(x)-\log\max\bigl(1-x,\varepsilon^2\bigr)\bigr|\le C\qquad(-1<x<1,\ 0<\varepsilon\le\tfrac14),
\end{equation}
with an absolute constant $C$, which we now prove. Let $\delta:=\varepsilon^2\le\frac1{16}$. Since $1-\cos\varepsilon\ge0.45\,\delta$ and $1-\cos2\varepsilon\le2\delta$, we have $\kappa_\varepsilon(y)=0$ for $1-y\le0.45\,\delta$ and $\kappa_\varepsilon(y)=1$ for $1-y\ge2\delta$; and $|\kappa_\varepsilon'(y)|\le\frac{35}{16}\cdot\frac1{\varepsilon\sin\theta}\le\frac4\delta$ for $y=\cos\theta$, $\varepsilon\le\theta\le2\varepsilon$, because $\sin\theta\ge\frac{2\varepsilon}\pi$ there. So $|k_\varepsilon'|\le\frac5\delta$ on $[-1,1]$. We use the formula
\begin{gather*}
\PV\int_{\alpha}^{\gamma}\frac{1+y}{2\,(y-x)}\dd y=\frac{\gamma-\alpha}2+\frac{1+x}2\,\log\Bigl|\frac{\gamma-x}{\alpha-x}\Bigr|\\
(-1\le\alpha<\gamma\le1,\ x\ne\alpha,\gamma)
\end{gather*}
and the bound $\frac t2|\log t|\le\log2$ for $0<t\le2$.

\emph{The case $1-x\ge4\delta$.} Let $\gamma:=1-2\delta$. Then $k_\varepsilon(y)=\frac{1+y}2$ for $y\le\gamma$, and $\frac12(1-x)\le\gamma-x\le1-x$; so the part of $\mathcal J_\varepsilon(x)$ over $(-1,\gamma)$ is $\frac{1+x}2\log(1-x)+E_1$ with $|E_1|\le1+2\log2$. The part over $(\gamma,1)$ lies between $0$ and $2\delta/(\gamma-x)\le1$. Since $|\frac{1-x}2\log(1-x)|\le\log2$, we get $|\mathcal J_\varepsilon(x)-\log(1-x)|\le2+3\log2$.

\emph{The case $1-x<4\delta$.} Let $\alpha:=1-8\delta\ge\frac12$, so that $4\delta<x-\alpha\le8\delta$. The part of $\mathcal J_\varepsilon(x)$ over $(-1,\alpha)$ is $\frac{\alpha+1}2+\frac{1+x}2\log\frac{x-\alpha}{1+x}=\frac{1+x}2\log\delta+E_2$ with $|E_2|\le1+4\log2$. The part over $(\alpha,1)$ is
\[
\int_\alpha^1\frac{k_\varepsilon(y)-k_\varepsilon(x)}{y-x}\dd y+k_\varepsilon(x)\,\log\frac{1-x}{x-\alpha} ;
\]
the first term is at most $\frac5\delta\cdot8\delta=40$ in absolute value, and the second vanishes if $1-x\le0.45\,\delta$ and is at most $\log\frac8{0.45}\le3$ in absolute value otherwise. Finally $|\frac{1-x}2\log\delta|\le2\delta|\log\delta|\le1$ and $\log\delta\le\log\max(1-x,\delta)\le\log\delta+\log4$. This proves~\eqref{eq:Jeps}.

(b) The function $\Phi^{(\varepsilon)}$ belongs to $C^2[0,\pi]$ and has the endpoint values $\pm\frac{\pi\sigma}2$ of $\Phi_\beta$. So in the notation of~\eqref{eq:wPhi} its exponents are $a_1=a_2=\sigma$, its linear part is $\Phi_\beta$, and $v_\varepsilon:=v_{\Phi^{(\varepsilon)}}=(1-x^2)^{\frac12-\sigma}\exp(-2\,\mathcal C[\eta_\varepsilon\psi])$. By (a),
\[
e^{-C_1}\,W_\varepsilon\le v_\varepsilon\le e^{C_1}\,W_\varepsilon\quad\text{on }(-1,1),\qquad W_\varepsilon(x):=\omega_0(1-x)\,\omega_\pi(1+x),
\]
where $\omega_j(t):=t^{\,b}\max(t,\varepsilon^2)^{c_j}$ for $j\in\{0,\pi\}$, with $b:=\frac12-\sigma\in(0,\frac12)$, $c_0:=-\frac{2h_0}\pi$ and $c_\pi:=\frac{2h_\pi}\pi$. The exponents satisfy
\[
b+c_0=\frac12-\frac2\pi\Phi(0)\in\bigl(-1,\tfrac12\bigr],\qquad b+c_\pi=\frac12+\frac2\pi\Phi(\pi)\in\bigl(-1,\tfrac12\bigr].
\]
For a weight $W$ on an interval $J$ let $[W]_J$ be the supremum of $(\frac1{|I|}\int_IW)(\frac1{|I|}\int_IW^{-1})$ over the intervals $I\subset J$.

\emph{One point.} Let $-1<b<1$, $-1<b+c<1$, $\delta>0$ and $\omega(t):=|t|^b\max(|t|,\delta)^c$ on $\mathbb R$. Then $[\omega]_{\mathbb R}\le A(b,c)$ with a constant that does not depend on $\delta$. By the substitution $t\mapsto\delta t$ we may assume $\delta=1$. Let $I$ be an interval and $r:=\sup_{t\in I}|t|$. If $|I|\le\frac r2$, then $\frac r2\le|t|\le r$ on $I$, the values of $\omega$ on $I$ differ at most by the factor $2^{|b|+|c|}$, and the product of the two means is at most $4^{|b|+|c|}$. If $|I|>\frac r2$, then $I\subset[-r,r]$, and the product is at most $16\,r^{-2}\int_0^r\omega\int_0^r\omega^{-1}$. For $r\le1$ this is $16/(1-b^2)$; for $r>1$, $\int_0^r\omega\le(\frac1{1+b}+\frac1{1+b+c})r^{1+b+c}$ and $\int_0^r\omega^{-1}\le(\frac1{1-b}+\frac1{1-b-c})r^{1-b-c}$.

\emph{The weights $W_\varepsilon$.} Let $I\subset(-1,1)$ be an interval. If $I\subset(-\frac12,1)$, then $\frac12\le1+x\le2$ on $I$ and $\omega_\pi(1+x)=(1+x)^{b+c_\pi}\in[\frac12,2]$, so the product of the means of $W_\varepsilon$ and $W_\varepsilon^{-1}$ over $I$ is at most $16A(b,c_0)$; likewise for $I\subset(-1,\frac12)$. In the remaining case $|I|\ge1$, and the product is at most $\int_{-1}^1W_\varepsilon\int_{-1}^1W_\varepsilon^{-1}$, which is bounded uniformly in $\varepsilon$: on $(0,2]$ we have $\omega_0(t)\le2^{|c_0|}\max(t^b,t^{b+c_0})$ and $\omega_0(t)^{-1}\le2^{|c_0|}\max(t^{-b},t^{-b-c_0})$, the same holds for $\omega_\pi$, and all exponents lie in $(-1,1)$. Hence $[v_\varepsilon]_{(-1,1)}\le e^{2C_1}[W_\varepsilon]_{(-1,1)}\le A_1$ with a constant $A_1$ that depends only on $\beta$ and $\Phi$.

\emph{The Hilbert transform.} Let $\widetilde v_\varepsilon$ be the function on $\mathbb R$ with period $4$ that equals $v_\varepsilon$ on $(-1,1)$ and satisfies $\widetilde v_\varepsilon(2-x)=\widetilde v_\varepsilon(x)$. Then $[\widetilde v_\varepsilon]_{\mathbb R}\le9A_1$. Indeed, let $I\subset\mathbb R$ be an interval. If $|I|\ge4$, then $I$ is covered by at most $\frac{|I|}4+2$ periods, so the mean of $\widetilde v_\varepsilon$ over $I$ is at most three times its mean over $(-1,1)$, and the same holds for $\widetilde v_\varepsilon^{\,-1}$. If $|I|<4$, then $I$ contains at most two odd integers. If it contains none, it is a translate or a reflection of an interval in $(-1,1)$. If it contains exactly one, $p$, let $I'\subset I$ be the larger of the two parts into which $p$ divides $I$; then $|I'|\ge\frac12|I|$, and by the symmetry about $p$ the integrals of $\widetilde v_\varepsilon$ and of $\widetilde v_\varepsilon^{\,-1}$ over $I$ are at most twice those over $I'$. If it contains two, $p$ and $p+2$, then $|I|\ge2$ and $I\subset(p-2,p+4)$, so the two integrals over $I$ are at most three times those over $(p,p+2)$. By the theorem of Hunt, Muckenhoupt and Wheeden~\cite{HMW73} the Hilbert transform is bounded on $L^2(\mathbb R,\widetilde v_\varepsilon\dd x)$, with a norm that is bounded in terms of $[\widetilde v_\varepsilon]_{\mathbb R}$. Applied to functions that vanish outside $(-1,1)$, this shows that the norm of $\Hil$ on $L^2((-1,1),v_\varepsilon\dd x)$ is at most a constant $C_2$ that depends only on $\beta$ and $\Phi$. By Theorem~\ref{thm:fullrange}(a) and its proof, $\min\sigma(1+\mathcal K_{\Phi^{(\varepsilon)}})=2/(1+\|T\|^2)$, where $\|T\|$ is the norm of $\frac1\pi\Hil$ on this space; so (b) holds with $\mu:=2/(1+C_2^2/\pi^2)$.
\end{proof}
\subsection{Phases with a Muckenhoupt weight, and a closed form of $\mathcal G_\beta$}\label{subsec:muckenhoupt}
\emph{Notation.} For a real function $f\in L^1(\mathbb T)$ let $\|f\|_*:=\sup_I|I|^{-1}\int_I|f-f_I|\dd\theta$, where $I$ runs over the arcs of $\mathbb T$ and $f_I$ is the mean of $f$ over $I$; $f$ has \emph{bounded mean oscillation} if $\|f\|_*<\infty$. By the theorem of Fefferman~\cite{FS72} this holds if and only if $f=c+a+\mathcal Cb$ with a constant $c$ and $a,b\in L^\infty(\mathbb T)$; consequently $\mathcal Cf$ has bounded mean oscillation with $f$, and $f\in L^p(\mathbb T)$ for every $p<\infty$, by the theorem of M.~Riesz. Bounded functions and, by Lemma~\ref{lem:hhalf}(a), functions of class $H^{1/2}(\mathbb T)$ have bounded mean oscillation. A real function $\phi$ on $(0,\pi)$ is identified with its odd $2\pi$-periodic extension. If this is integrable, we put
\begin{equation}\label{eq:gphi}
\begin{gathered}
\mathfrak g_\phi:=2\,\mathcal C\phi,\qquad w_\phi(\cos\theta):=e^{\mathfrak g_\phi(\theta)},\\
v_\phi(x):=\frac{\sqrt{1-x^2}}{w_\phi(x)}\quad(-1<x<1);
\end{gathered}
\end{equation}
$\mathfrak g_\phi$ is even, so $w_\phi$ is defined almost everywhere on $(-1,1)$. For $\Phi\in C^2[0,\pi]$ the conjugate function of the odd extension of $\Phi_{\rm lin}$ is $a_1\log(2\sin\frac\theta2)+a_2\log(2\cos\frac\theta2)$ on $(0,\pi)$, by the series for $\log(1\mp\cos\theta)$, $\frac{\pi-\theta}2$ and $\frac\theta2$ in the proof of Theorem~\ref{thm:Fbound}(c),(d) (here $a_1$, $a_2$, $\Phi_{\rm lin}$ and $\Phi_0$ are as in~\eqref{eq:wPhi}); so $w_\phi=2^{a_1+a_2}w_\Phi$ and $v_\phi=2^{-a_1-a_2}v_\Phi$ with the weights~\eqref{eq:wPhi}, and for the phases of Theorem~\ref{thm:Fbound}(c),(d) the weight $w_\phi$ of~\eqref{eq:gphi} is a constant multiple of the weight defined there. The double integral in~\eqref{eq:Fbound} does not change if $\rho$ is multiplied by a constant; we write $\rho_\phi:=w_\phi/w_0$. For a positive measurable function $v$ on $(-1,1)$ let
\[
[v]_{A_2}:=\sup_I\Bigl(\frac1{|I|}\int_Iv\dd x\Bigr)\Bigl(\frac1{|I|}\int_I\frac{\dd x}v\Bigr)\ \in[1,\infty],
\]
where $I$ runs over the subintervals of $(-1,1)$; this is the Muckenhoupt condition on the interval. With $I=(\cos b,\cos a)$,
\begin{equation}\label{eq:A2theta}
[v_\phi]_{A_2}=\sup_{0\le a<b\le\pi}\ \frac1{(\cos a-\cos b)^2}\int_a^b\sin^2\theta\,e^{-\mathfrak g_\phi(\theta)}\dd\theta\int_a^be^{\mathfrak g_\phi(\theta)}\dd\theta .
\end{equation}
Let $\mathfrak A$ be the set of all real measurable functions $\phi$ on $(0,\pi)$ such that the odd extension of $\phi$ has bounded mean oscillation, $[\phi]_w<\infty$, and $[v_\phi]_{A_2}<\infty$. Finally we fix an even function $\kappa\in C^\infty(\mathbb R)$ with $\kappa\ge0$, $\kappa=0$ outside $(-1,1)$ and $\int\kappa=1$, and put $\kappa_\delta(x):=\delta^{-1}\kappa(x/\delta)$ and $\phi_\delta:=\kappa_\delta*\phi$ for $0<\delta\le\frac14$, the convolution on $\mathbb T$ with the odd extension. Then $\phi_\delta\in C^\infty(\mathbb T)$ is odd, so $\phi_\delta(0)=\phi_\delta(\pi)=0$, and $\mathfrak g_{\phi_\delta}=\kappa_\delta*\mathfrak g_\phi$.
\begin{lemma}[The Muckenhoupt condition and mollification]\label{lem:mollify}
\begin{enumerate}
\item[(a)] There is a nondecreasing function $\mathsf h:[1,\infty)\to(0,\infty)$ such that for every positive measurable function $v$ on $(-1,1)$ with $[v]_{A_2}<\infty$ and all $\psi\in L^2((-1,1),v\dd x)$,
\[
\int_{-1}^1|\Hil\psi|^2\,v\dd x\ \le\ \mathsf h\bigl([v]_{A_2}\bigr)^2\int_{-1}^1\psi^2\,v\dd x .
\]
\item[(b)] Let $\phi$ be a real function on $(0,\pi)$ whose odd extension has bounded mean oscillation, with $[v_\phi]_{A_2}<\infty$. Then there is a constant $C_\kappa$, which depends only on $\kappa$, such that for all $\delta\in(0,\frac14]$
\begin{equation}\label{eq:mollA2}
[v_{\phi_\delta}]_{A_2}\ \le\ C_\kappa\Bigl([v_\phi]_{A_2}+\exp\bigl(C_\kappa\|\mathfrak g_\phi\|_*\bigr)\Bigr).
\end{equation}
\item[(c)] Let $\phi$ be a real function on $(0,\pi)$ whose odd extension has bounded mean oscillation, with $[\phi]_w<\infty$. Then $\phi_\delta\to\phi$ almost everywhere and $[\phi_\delta-\phi]_w\to0$ as $\delta\to0$.
\end{enumerate}
\end{lemma}
\begin{proof}
(a) Let $r:\mathbb R\to[-1,1]$ be the $4$-periodic function with $r(x)=x$ for $|x|\le1$ and $r(x)=2-x$ for $1\le x\le3$, and $\tilde v:=v\circ r$. Let $I\subset\mathbb R$ be an interval. If $|I|\le2$, then $I$ contains at most one of the points $2j+1$, $j\in\mathbb Z$, in its interior; so $r(I)$ is an interval with $\frac12|I|\le|r(I)|\le|I|$, every point of $r(I)$ has at most two preimages in $I$, and $\int_I\tilde v^{\pm1}\le2\int_{r(I)}v^{\pm1}$. Hence the product of the means of $\tilde v$ and of $1/\tilde v$ over $I$ is at most $4[v]_{A_2}$. If $|I|>2$, then $I$ is covered by at most $\frac12|I|+2\le\frac32|I|$ of the intervals $[2j-1,2j+1]$, on each of which the integral of $\tilde v^{\pm1}$ is $\int_{-1}^1v^{\pm1}$; so the product of the two means is at most $9[v]_{A_2}$. Thus $\tilde v$ satisfies the Muckenhoupt condition on $\mathbb R$ with a constant at most $9[v]_{A_2}$, and by the theorem of Hunt, Muckenhoupt and Wheeden~\cite{HMW73} the Hilbert transform is bounded on $L^2(\mathbb R,\tilde v\dd x)$ with a norm that is bounded by a function of this constant. For a function $\psi$ on $(-1,1)$, extended by zero, $\Hil\psi$ is $\pi$ times its Hilbert transform on $(-1,1)$.

(b) Let $\mathfrak g:=\mathfrak g_\phi$, $\mathfrak g_\delta:=\kappa_\delta*\mathfrak g=\mathfrak g_{\phi_\delta}$, $A:=[v_\phi]_{A_2}$, $V_1:=\sin^2\theta\,e^{-\mathfrak g}$ and $V_2:=e^{\mathfrak g}$; these functions are even and $2\pi$-periodic, hence also symmetric about $\pi$. For an interval $J=(a,b)\subset(0,\pi)$ let $|J|_s:=\int_J\sin\theta\dd\theta=\cos a-\cos b=2\sin\frac{a+b}2\sin\frac{b-a}2$. By~\eqref{eq:A2theta} we have to bound $\int_J\sin^2\theta\,e^{-\mathfrak g_\delta}\int_Je^{\mathfrak g_\delta}$ by a multiple of $|J|_s^2$, and we know that $\int_JV_1\int_JV_2\le A|J|_s^2$.

\emph{Two pointwise bounds.} By Jensen's inequality, $e^{\mathfrak g_\delta}\le\kappa_\delta*V_2$. Next, for all $\theta$,
\begin{equation}\label{eq:logsin}
\bigl(\kappa_\delta*\log|\sin|\bigr)(\theta)\ \ge\ \log|\sin\theta|-\log\pi-2\|\kappa\|_\infty .
\end{equation}
Indeed, if $|\sin\theta|\ge2\delta$, then $|\sin(\theta-\tau)|\ge|\sin\theta|-\delta\ge\frac12|\sin\theta|$ for $|\tau|\le\delta$, and the left side is at least $\log|\sin\theta|-\log2$. If $|\sin\theta|<2\delta$, let $\theta_0$ be the difference of $\theta$ and the nearest multiple of $\pi$; then $|\theta_0|\le\frac\pi2|\sin\theta|<\pi\delta$, and for $|\tau|\le\delta$ the distance of $\theta-\tau$ to this multiple is $|\theta_0-\tau|\le(\pi+1)\delta<\frac\pi2$, so that $|\sin(\theta-\tau)|\ge\frac2\pi|\theta_0-\tau|$. Hence the left side of~\eqref{eq:logsin} is at least $\log\frac{2\delta}\pi+\int\kappa(x)\log|\theta_0/\delta-x|\dd x\ge\log\frac{2\delta}\pi-2\|\kappa\|_\infty$, because $\int_{|x-y|<1}|\log|x-y||\dd x=2$; and $\log|\sin\theta|<\log2\delta$. Since $\kappa_\delta*\log V_1=2\kappa_\delta*\log|\sin|-\mathfrak g_\delta$, \eqref{eq:logsin} and Jensen's inequality give
\begin{gather*}
\sin^2\theta\,e^{-\mathfrak g_\delta(\theta)}\ \le\ c_1\exp\bigl((\kappa_\delta*\log V_1)(\theta)\bigr)\ \le\ c_1\,(\kappa_\delta*V_1)(\theta),\\
c_1:=\pi^2e^{4\|\kappa\|_\infty}.
\end{gather*}

\emph{Long intervals: $b-a\ge\delta$.} Let $J'':=(\max(a-\delta,0),\min(b+\delta,\pi))$. Then $\int_J\kappa_\delta*V_i\le\int_{a-\delta}^{b+\delta}V_i\le2\int_{J''}V_i$, because the parts of $(a-\delta,b+\delta)$ outside $(0,\pi)$ have length at most $\delta$ and are mapped into $J''$ by the reflections at $0$ and at $\pi$. So the product in question is at most $4c_1A|J''|_s^2$. Here $J\subset J''$ and $|J''|\le3|J|$, hence $\sin\frac{|J''|}2\le3\sin\frac{|J|}2$; and the midpoints $m$ of $J$ and $m''$ of $J''$ satisfy $|m''-m|\le\delta\le|J|$ and $\sin m\ge\frac2\pi\min(m,\pi-m)\ge\frac1\pi|J|$, hence $\sin m''\le(1+\pi)\sin m$. Thus $|J''|_s\le3(1+\pi)|J|_s$.

\emph{Short intervals away from the endpoints: $b-a<\delta\le a$ and $b\le\pi-\delta$.} Let $J_2:=(a-\delta,b+\delta)\subset(0,\pi)$. For $\theta\in J$ we have $\kappa_\delta*V_i(\theta)\le\|\kappa\|_\infty\delta^{-1}\int_{J_2}V_i$, so the product is at most $c_1\|\kappa\|_\infty^2(|J|/\delta)^2A|J_2|_s^2$. For $\theta\in J_2$ and $\theta'\in J$ we have $|\theta-\theta'|<2\delta$ and $\sin\theta'\ge\frac2\pi\delta$, so $\sin\theta\le(1+\pi)\sin\theta'$; hence $|J_2|_s\le3\delta\,(1+\pi)\inf_J\sin\le3(1+\pi)\,\delta\,|J|_s/|J|$, and the product is at most $9(1+\pi)^2c_1\|\kappa\|_\infty^2A\,|J|_s^2$.

\emph{Short intervals near an endpoint: $b-a<\delta$ and $a<\delta$} (the case $b>\pi-\delta$ is symmetric). Then $J\subset(0,2\delta)$. Since $\int\kappa_\delta'=0$, for every $\theta$ and the mean $c$ of $\mathfrak g$ over $(\theta-\delta,\theta+\delta)$,
\[
\begin{aligned}
|\mathfrak g_\delta'(\theta)|&{}=\Bigl|\int\kappa_\delta'(\tau)\bigl(\mathfrak g(\theta-\tau)-c\bigr)\dd\tau\Bigr|\\
&{}\le\frac{\|\kappa'\|_\infty}{\delta^2}\int_{\theta-\delta}^{\theta+\delta}|\mathfrak g-c|\ \le\ \frac{2\|\kappa'\|_\infty\|\mathfrak g\|_*}\delta ,
\end{aligned}
\]
and $\|\mathfrak g\|_*<\infty$ because $\phi$ has bounded mean oscillation. So $\mathfrak g_\delta$ varies by at most $c_3:=2\|\kappa'\|_\infty\|\mathfrak g\|_*$ on $J$, and the product is at most $e^{2c_3}|J|\int_J\sin^2\le e^{2c_3}b^2|J|^2$, while $|J|_s\ge\frac2{\pi^2}(a+b)(b-a)\ge\frac2{\pi^2}\,b\,|J|$. The three cases give~\eqref{eq:mollA2}.

(c) The convergence almost everywhere is Lebesgue's theorem. Let $\omega(t,s):=|\sin t|+|\sin s|$, and for a function $f$ on $\mathbb T$ let $\Psi_f(t,s):=(f(t)-f(s))\,\omega(t,s)^{1/2}/(2\sin\frac{t-s}2)$ on $\mathbb T^2$. For an odd function $f$ and $0<t,s<\pi$ we have $|\Psi_f(t,s)|\ge|f(t)-f(s)|\,\omega^{1/2}/|t-s|$, so $[f]_w^2\le\frac12\|\Psi_f\|^2_{L^2(\mathbb T^2)}$; and
\[
\begin{aligned}
\|\Psi_\phi\|^2_{L^2(\mathbb T^2)}&{}=2\iint_{(0,\pi)^2}\frac{|\phi(t)-\phi(s)|^2\,\omega}{4\sin^2\frac{t-s}2}\dd t\dd s\\
&\quad{}+2\iint_{(0,\pi)^2}\frac{|\phi(t)+\phi(s)|^2\,\omega}{4\sin^2\frac{t+s}2}\dd t\dd s<\infty :
\end{aligned}
\]
the first integral is at most $\frac{\pi^2}4[\phi]_w^2$, and in the second one $\omega=2\sin\frac{t+s}2\cos\frac{t-s}2$, so its integrand is at most $(\phi(t)^2+\phi(s)^2)/\sin\frac{t+s}2\le\pi(\phi(t)^2+\phi(s)^2)(\frac1{t+s}+\frac1{2\pi-t-s})$, and the integral is at most $2\pi\int_0^\pi\phi(t)^2\log\frac{4\pi^2}{t(\pi-t)}\dd t$, which is finite because $\phi\in L^4(\mathbb T)$. It suffices to show that $\Psi_{\phi_\delta}\to\Psi_\phi$ in $L^2(\mathbb T^2)$. Since $\sin\frac{t-s}2$ does not change under a simultaneous shift of $t$ and $s$,
\begin{gather*}
\Psi_{\phi_\delta}(t,s)=\int\kappa_\delta(\tau)\,\Psi_\phi(t-\tau,s-\tau)\,\varrho_\tau(t,s)\dd\tau,\\
\varrho_\tau(t,s):=\Bigl(\frac{\omega(t,s)}{\omega(t-\tau,s-\tau)}\Bigr)^{1/2}.
\end{gather*}
Let $0<\eta\le1$ and $8\delta\le\eta$, and split $\mathbb T^2$ into $D_1:=\{\omega\ge\eta\}$, $D_2:=\{4\delta\le\omega<\eta\}$ and $D_3:=\{\omega<4\delta\}$. If $\omega(t,s)\ge4\delta$ and $|\tau|\le\delta$, then $|\omega(t-\tau,s-\tau)-\omega(t,s)|\le2\delta\le\frac12\omega(t,s)$, so $\varrho_\tau\le\sqrt2$ and $|\varrho_\tau-1|\le|\varrho_\tau^2-1|\le4\delta/\omega(t,s)$. By Minkowski's inequality,
\[
\|\Psi_{\phi_\delta}-\Psi_\phi\|_{L^2(D_1)}\le\sqrt2\sup_{|\tau|\le\delta}\bigl\|\Psi_\phi(\cdot-\tau,\cdot-\tau)-\Psi_\phi\bigr\|_{L^2(\mathbb T^2)}+\frac{4\delta}\eta\,\|\Psi_\phi\|_{L^2(\mathbb T^2)},
\]
which tends to zero as $\delta\to0$, by the continuity of translations in $L^2(\mathbb T^2)$; and $\|\Psi_{\phi_\delta}\|_{L^2(D_2)}\le\sqrt2\,\|\Psi_\phi\|_{L^2(\{\omega<2\eta\})}$, because $\omega(t-\tau,s-\tau)<\eta+2\delta$ on $D_2$. On $D_3$ we use that $|\phi_\delta'|\le2\|\kappa'\|_\infty\|\phi\|_*/\delta$, as in (b), and that the distance of $t$ and $s$ on $\mathbb T$ is at most $\pi|\sin\frac{t-s}2|$: so $|\Psi_{\phi_\delta}|\le\pi\|\kappa'\|_\infty\|\phi\|_*\delta^{-1}(4\delta)^{1/2}$ on $D_3$, and $|D_3|\le(8\pi\delta)^2$, because $|\sin t|<4\delta$ only on two arcs of length at most $4\pi\delta$. Hence $\|\Psi_{\phi_\delta}\|^2_{L^2(D_3)}\le256\pi^4\|\kappa'\|_\infty^2\|\phi\|_*^2\,\delta$. Altogether $\limsup_{\delta\to0}\|\Psi_{\phi_\delta}-\Psi_\phi\|_{L^2(\mathbb T^2)}\le(1+\sqrt2)\|\Psi_\phi\|_{L^2(\{\omega<2\eta\})}$ for every $\eta$, and the right side tends to zero as $\eta\to0$.
\end{proof}
\begin{theorem}[No loss for phases with a Muckenhoupt weight]\label{thm:nolossA2}
Let $-1<\beta<-\frac12$, $\phi\in\mathfrak A$ and $u:=e^{i\phi}$.
\begin{enumerate}
\item[(a)] $u\in\mathcal U$, the operator $1+\mathcal K_u$ is invertible on $H$, and $1+\mathcal K_{\phi_\delta}\succeq\mu$ for all $\delta\in(0,\frac14]$, with a constant $\mu>0$.
\item[(b)] The operator $Y:=\sqrt\pi\,\mathcal K_uS^{1/2}$ is Hilbert--Schmidt, and with
\[
\begin{aligned}
F[\phi]&{}:=1-\int_0^\pi\cos\theta\,\phi(\theta)\dd\theta+\frac12\int_0^\pi\sin\bigl(\theta+2\phi(\theta)\bigr)\dd\theta\\
&\quad{}-\operatorname{tr}\bigl(Y^*(1+\mathcal K_u)^{-1}Y\bigr)
\end{aligned}
\]
the identity~\eqref{eq:noloss} holds: $\mathcal G_\beta[u]=\mathfrak L_\beta[u^2]+2\bigl(c(2+\beta)-F[\phi]\bigr)$.
\item[(c)] The bound~\eqref{eq:Fbound} holds for $\phi$ with $\rho_\phi=w_\phi/w_0$, and $F[\phi]=\cstar$ if and only if $\phi=\Phi^*$ almost everywhere.
\item[(d)] For $\beta=-\frac34$,
\[
\begin{aligned}
&\mathcal G_{-3/4}[u]-\mathfrak L_{-3/4}\bigl[u^2\bigr]=2\bigl(\cstar-F[\phi]\bigr)\\
&\qquad{}\ge\ \frac1{2\pi}\int_{-1}^1\!\!\int_{-1}^1\frac{w_0(x)\,w_0(y)}{(x-y)^2}\,\frac{\bigl(\rho_\phi(x)-\rho_\phi(y)\bigr)^2}{\rho_\phi(x)\,\rho_\phi(y)}\dd x\dd y\ \ge0,
\end{aligned}
\]
and the left side vanishes if and only if $\phi=\Phi^*$ almost everywhere.
\end{enumerate}
\end{theorem}
\begin{proof}
\emph{The mollified phases.} For $0<\delta\le\frac14$ the function $\phi_\delta$ is of class $C^\infty$ on $[0,\pi]$ and vanishes at $0$ and at $\pi$. So it is a phase as in Definition~\ref{def:smoothphase}, as in Theorem~\ref{thm:Fbound}(a),(b) and as in Theorem~\ref{thm:noloss}(a); in the notation of~\eqref{eq:wPhi}, $a_1=a_2=0$, $\Phi_0=\phi_\delta$, $w_{\phi_\delta}$ is the weight of~\eqref{eq:wPhi} and $v_{\phi_\delta}$ the function $v_\Phi$ there. By Theorem~\ref{thm:fullrange}(a) and Lemma~\ref{lem:graphT}(f), $\min\sigma(1+\mathcal K_{\phi_\delta})=2/(1+N_\delta^2)$, where $N_\delta$ is the norm of $\frac1\pi\Hil$ on $L^2((-1,1),v_{\phi_\delta}\dd x)$. By Lemma~\ref{lem:mollify}(a),(b), $N_\delta\le\frac1\pi\mathsf h(A')$ with the right side $A'$ of~\eqref{eq:mollA2}; note that $\|\mathfrak g_\phi\|_*<\infty$. Hence
\[
1+\mathcal K_{\phi_\delta}\ \succeq\ \mu:=\frac{2\pi^2}{\pi^2+\mathsf h(A')^2}\qquad\text{for all }\delta\in(0,\tfrac14].
\]
By Theorem~\ref{thm:noloss}(a), \eqref{eq:noloss} holds for $\phi_\delta$, and by Theorem~\ref{thm:Fbound}(b), $F[\phi_\delta]\le\cstar-\mathcal D[\rho_{\phi_\delta}]$, where $\mathcal D[\rho]$ denotes the double integral in~\eqref{eq:Fbound} with its factor $\frac1{4\pi}$.

\emph{The limit.} The function $\Phi_\beta$ is Lipschitz, so $[\phi-\Phi_\beta]_w<\infty$, and by Lemma~\ref{lem:mollify}(c), $\phi_\delta-\Phi_\beta\to\phi-\Phi_\beta$ almost everywhere and in the weighted seminorm. By Lemma~\ref{lem:jbounds}(b),(d),(e), applied to these functions along a sequence $\delta_j\to0$: $Y=Y^R_u$ is Hilbert--Schmidt, $1+\mathcal K_u\succeq\mu$, $u\in\mathcal U$, $\mathcal G_\beta[e^{i\phi_\delta}]\to\mathcal G_\beta[u]$ and $\mathcal Q[e^{i\phi_\delta}]\to\mathcal Q[u]=\operatorname{tr}(Y^*(1+\mathcal K_u)^{-1}Y)$. Since $\phi_\delta\to\phi$ in $L^1(0,\pi)$ and almost everywhere, the two integrals in the definition of $F$ converge, so $F[\phi_\delta]\to F[\phi]$; and $\mathfrak L_\beta[e^{2i\phi_\delta}]\to\mathfrak L_\beta[u^2]$ by bounded convergence, as in the proof of Theorem~\ref{thm:noloss}(a). This proves (a) and (b). Moreover $\mathcal C\phi_\delta=\kappa_\delta*\mathcal C\phi\to\mathcal C\phi$ almost everywhere, so $\rho_{\phi_\delta}\to\rho_\phi$ almost everywhere on $(-1,1)$, and Fatou's lemma gives $\mathcal D[\rho_\phi]\le\liminf_{\delta\to0}\mathcal D[\rho_{\phi_\delta}]\le\cstar-F[\phi]$, which is~\eqref{eq:Fbound}.

\emph{Equality.} If $F[\phi]=\cstar$, then $\mathcal D[\rho_\phi]=0$ and $\rho_\phi$ is constant almost everywhere: $2\,\mathcal C\phi=c'+\frac14\log(1-\cos\theta)+\frac14\log(1+\cos\theta)$. Both sides belong to $L^2(\mathbb T)$. If $\phi=\sum_{k\ge1}b_k\sin k\theta$, the left side is $-2\sum_kb_k\cos k\theta$, and the expansion of $\log(1\mp\cos\theta)$ in the proof of Theorem~\ref{thm:Fbound}(c) gives $b_k=\frac1{4k}(1+(-1)^k)$, that is, $\phi=\frac14\cdot\frac{\pi-\theta}2-\frac14\cdot\frac\theta2=\Phi^*$ on $(0,\pi)$. Conversely $F[\Phi^*]=\cstar$. (d) follows from (b) and (c), because $c(\frac54)=\cstar$.
\end{proof}
For $0<\theta<\pi$ put
\begin{gather*}
L(\theta):=\log\cot\frac\theta2,\qquad\text{so that}\quad\cos\theta=\tanh L,\\
\sin\theta=\frac1{\cosh L},\quad\frac{\dd L}{\dd\theta}=-\frac1{\sin\theta};
\end{gather*}
$L$ decreases from $+\infty$ at $\theta=0$ to $-\infty$ at $\theta=\pi$, and $L(\theta)=\log\frac2\theta+O(\theta^2)$ as $\theta\to0$. Every function of class $C^1$ on $[0,\pi]$ is a bounded Lipschitz function of $L$.
\begin{proposition}[Phases that are Lipschitz in the logarithmic scale]\label{prop:loglip}
Let $g:\mathbb R\to\mathbb R$ be bounded and Lipschitz, $G(L):=\int_0^Lg(M)\dd M$, and $\phi(\theta):=g(L(\theta))$ for $0<\theta<\pi$.
\begin{enumerate}
\item[(a)] For $0<\theta<\pi$ and $L=L(\theta)$,
\begin{equation}\label{eq:logconj}
\begin{gathered}
(\mathcal C\phi)(\theta)=\PV\frac1\pi\int_{-\infty}^\infty g(M)\,\bigl[\coth(M-L)-\tanh M\bigr]\dd M,\\
\Bigl|\,\pi\,(\mathcal C\phi)(\theta)+2\,G(L)\Bigr|\le2\bigl(\|g\|_\infty+\|g'\|_\infty\bigr).
\end{gathered}
\end{equation}
\item[(b)] $[\phi]_w^2\le12\pi\|g'\|_\infty^2+24\pi\log(4\pi)\,\|g\|_\infty^2$.
\item[(c)] Suppose that there are numbers $\ell>0$, $L_0\ge0$ and $\varepsilon_0>0$ such that
\begin{equation}\label{eq:windowmeans}
\begin{gathered}
-\frac\pi4+\varepsilon_0\le\frac1\ell\int_L^{L+\ell}g\le\frac{3\pi}4-\varepsilon_0\quad(L\ge L_0),\\
-\frac{3\pi}4+\varepsilon_0\le\frac1\ell\int_{L-\ell}^{L}g\le\frac\pi4-\varepsilon_0\quad(L\le-L_0).
\end{gathered}
\end{equation}
Then $\phi\in\mathfrak A$, so that Theorem~\ref{thm:nolossA2} applies to $\phi$.
\item[(d)] \emph{Examples.} Let $\Phi\in C^1[0,\pi]$ with $-\frac\pi4<\Phi(0)<\frac{3\pi}4$ and $-\frac{3\pi}4<\Phi(\pi)<\frac\pi4$, let $c,\tau,\vartheta$ be real, $\tau\ne0$, and
\[
\phi(\theta):=\Phi(\theta)+c\,\sin\Bigl(\tau\log\tan\frac\theta2+\vartheta\Bigr).
\]
Then $\phi\in\mathfrak A$, for every amplitude $c$. For $\vartheta=0$ the outer function of $\phi-\Phi$ is explicit: the function
\[
q(z):=\frac12\Bigl(\Bigl(\frac{1-z}{1+z}\Bigr)^{i\tau}+\Bigl(\frac{1-z}{1+z}\Bigr)^{-i\tau}\Bigr)
\]
is bounded and analytic in the unit disc, with real Taylor coefficients and $q(0)=1$, and $\exp\bigl(i(\phi-\Phi)-\mathcal C(\phi-\Phi)\bigr)=\exp\bigl(c\,(q-1)/\sinh\frac{\pi\tau}2\bigr)$ on $\mathbb T$; in particular $\mathcal C\phi=\mathcal C\Phi-c\coth\frac{\pi\tau}2\cos(\tau\log\tan\frac\theta2)+c/\sinh\frac{\pi\tau}2$ on $(0,\pi)$.
\end{enumerate}
\end{proposition}
\begin{proof}
(a) By~\eqref{eq:conjodd}, $(\mathcal C\phi)(\theta)=\PV\frac1\pi\int_0^\pi\phi(s)\sin s\,(\cos s-\cos\theta)^{-1}\dd s$; the principal value exists for every $\theta$, because $\phi$ is locally Lipschitz. With $M=L(s)$ we have $\sin s\dd s=-\cosh^{-2}M\dd M$ and $\cos s-\cos\theta=\tanh M-\tanh L=\sinh(M-L)/(\cosh M\cosh L)$, so the integrand becomes $g(M)\cosh L/(\cosh M\sinh(M-L))$, and $\cosh L=\cosh M\cosh(M-L)-\sinh M\sinh(M-L)$ gives the formula. For the bound we write $\coth(M-L)-\tanh M=k_1(M-L)+k_2(M)+k_3(M)$ with $k_1(x):=\coth x-\operatorname{sgn}x$, $k_2(M):=\operatorname{sgn}(M-L)-\operatorname{sgn}M$ and $k_3(M):=\operatorname{sgn}M-\tanh M$. Here $\int g\,k_2=-2G(L)$ for both signs of $L$; $|\int g\,k_3|\le2\|g\|_\infty\int_0^\infty(1-\tanh M)\dd M=2\log2\,\|g\|_\infty$; and, since $k_1$ is odd,
\begin{align*}
&\Bigl|\PV\!\int g(M)\,k_1(M-L)\dd M\Bigr|=\Bigl|\int_0^\infty\bigl(g(L+x)-g(L-x)\bigr)k_1(x)\dd x\Bigr|\\
&\qquad\le2\|g'\|_\infty\int_0^1x\,k_1(x)\dd x+2\|g\|_\infty\int_1^\infty k_1(x)\dd x,
\end{align*}
where $\int_0^1xk_1\le\int_0^1(1+\frac{x^2}3-x)\dd x=\frac{11}{18}$ and $\int_1^\infty k_1=1-\log(2\sinh1)<0.15$.

(b) We have $|\phi(t)-\phi(s)|\le\min(2\|g\|_\infty,\|g'\|_\infty|L(t)-L(s)|)$ and $|L(t)-L(s)|\le|t-s|/m$ with $m=m(t,s):=\min(\sin t,\sin s)$, because $\sin$ is concave on $[0,\pi]$. Where $|t-s|\le m$, the larger of $\sin t,\sin s$ is at most $2m$, and the integrand of $[\phi]_w^2$ is at most $3\|g'\|_\infty^2/m$; for fixed $t$ these $s$ form a set of measure at most $2\sin t$ on which $m\ge\frac12\sin t$, so this region contributes at most $12\pi\|g'\|_\infty^2$. Where $|t-s|>m$, we have $\sin t+\sin s\le2m+|t-s|\le3|t-s|$ and $|t-s|>\frac12\sin t$ (since $m\ge\sin t-|t-s|$), so the integrand is at most $12\|g\|_\infty^2/|t-s|$, and this region contributes at most $12\|g\|^2_\infty\int_0^\pi2\log\frac{2\pi}{\sin t}\dd t=24\pi\log(4\pi)\|g\|_\infty^2$.

(c) The function $\phi$ is bounded, so its odd extension has bounded mean oscillation, and $[\phi]_w<\infty$ by (b). By (a), $v_\phi$ lies between two constant multiples of the function $\bar v$ on $(-1,1)$ with $\bar v(\tanh L)=\exp\Theta(L)$, $\Theta(L):=-\log\cosh L+\frac4\pi G(L)$; so it suffices to show that $[\bar v]_{A_2}<\infty$. We claim that there are $\varepsilon\in(0,1]$ and $C$ with
\begin{equation}\label{eq:slope}
\bigl|\Theta(L_2)-\Theta(L_1)\bigr|\ \le\ (2-\varepsilon)\,|L_2-L_1|+C\qquad\text{for all }L_1,L_2\in\mathbb R .
\end{equation}
Let $L_0\le L_1<L_2$ and $d:=L_2-L_1$. By~\eqref{eq:windowmeans}, applied to $\lfloor d/\ell\rfloor$ consecutive windows, $\frac4\pi\int_{L_1}^{L_2}g$ lies between $(-1+\varepsilon_1)d-c_1$ and $(3-\varepsilon_1)d+c_1$, with $\varepsilon_1:=\frac4\pi\varepsilon_0$ and $c_1:=\ell\,(3+\frac4\pi\|g\|_\infty)$ (the window means have modulus at most $\frac{3\pi}4$, and the remaining interval is shorter than $\ell$); and $\int_{L_1}^{L_2}\tanh$ lies between $d-\log2$ and $d$. So $\Theta(L_2)-\Theta(L_1)=\int_{L_1}^{L_2}(\frac4\pi g-\tanh)$ lies between $(-2+\varepsilon_1)d-c_1$ and $(2-\varepsilon_1)d+c_1+\log2$. For $L_1<L_2\le-L_0$ the second condition in~\eqref{eq:windowmeans} gives the same bounds with the roles of the two ends exchanged, and the part of $[L_1,L_2]$ in $[-L_0,L_0]$ contributes at most $2L_0(1+\frac4\pi\|g\|_\infty)$ in modulus. This proves~\eqref{eq:slope}, with $\varepsilon:=\min(\varepsilon_1,1)$.

Now let $I=(\tanh L_1,\tanh L_2)$ and $d:=L_2-L_1$; recall $\dd x=\cosh^{-2}L\dd L$ and $\cosh^{-2}L\le4e^{-2|L|}$. Suppose first that $L_1\ge0$. By~\eqref{eq:slope}, $\bar v(\tanh L)^{\pm1}\le e^C\bar v(\tanh L_1)^{\pm1}e^{(2-\varepsilon)(L-L_1)}$ on $[L_1,L_2]$, so
\[
\begin{aligned}
\int_I\bar v^{\pm1}\dd x&{}\le4e^C\,\bar v(\tanh L_1)^{\pm1}e^{-2L_1}\int_0^de^{-\varepsilon x}\dd x\\
&{}\le4e^C\,\bar v(\tanh L_1)^{\pm1}e^{-2L_1}\,\frac{\min(d,1)}\varepsilon ,
\end{aligned}
\]
while $|I|=\sinh d/(\cosh L_1\cosh L_2)\ge\frac12e^{-2L_1}(1-e^{-2d})\ge\frac13e^{-2L_1}\min(d,1)$. So the product of the two means over $I$ is at most $144e^{2C}/\varepsilon^2$. The case $L_2\le0$ is symmetric. If $L_1<0<L_2$, we split $I$ at $0$: the two integrals are at most $4e^C\bar v(0)^{\pm1}\varepsilon^{-1}(\min(|L_1|,1)+\min(L_2,1))$, and $|I|=\tanh|L_1|+\tanh L_2\ge\tanh1\cdot(\min(|L_1|,1)+\min(L_2,1))$. Hence $[\bar v]_{A_2}\le144e^{2C}/\varepsilon^2$.

(d) The function $\Phi$ is $g_0(L)$ with $g_0(L):=\Phi(2\operatorname{arccot}e^L)$, and $g_0'=-\Phi'\sin\theta$ is bounded; $g_0(L)\to\Phi(0)$ as $L\to\infty$ and $g_0(L)\to\Phi(\pi)$ as $L\to-\infty$. Since $\log\tan\frac\theta2=-L$, $\phi=g(L)$ with $g(L)=g_0(L)-c\sin(\tau L-\vartheta)$, and the means of the second term over windows of length $\ell:=2\pi/|\tau|$ vanish. So~\eqref{eq:windowmeans} holds for large $L_0$, and (c) applies. For $|z|<1$ the number $\frac{1-z}{1+z}$ has a positive real part, and the powers are formed with the principal branch of the logarithm; so $|(\frac{1-z}{1+z})^{\pm i\tau}|\le e^{\pi|\tau|/2}$, and $\overline{q(\overline z)}=q(z)$. For $z=e^{i\theta}$, $0<\theta<\pi$, we have $\frac{1-z}{1+z}=-i\tan\frac\theta2$, hence, with $\lambda:=\tau\log\tan\frac\theta2$,
\[
q(e^{i\theta})=\tfrac12\bigl(e^{\pi\tau/2}e^{i\lambda}+e^{-\pi\tau/2}e^{-i\lambda}\bigr)=\cosh\frac{\pi\tau}2\,\cos\lambda+i\,\sinh\frac{\pi\tau}2\,\sin\lambda .
\]
So $c\,(q-1)/\sinh\frac{\pi\tau}2$ is a bounded analytic function that vanishes at $0$, with the imaginary part $c\sin\lambda=\phi-\Phi$ on the upper half of $\mathbb T$; its real part there is therefore $-\mathcal C(\phi-\Phi)$, and it equals $c\coth\frac{\pi\tau}2\cos\lambda-c/\sinh\frac{\pi\tau}2$.
\end{proof}

So a lift that oscillates near an endpoint on all scales, with any amplitude, is admissible as long as its means in the logarithmic scale stay in a compact subset of the range. The range cannot be enlarged: if $g$ is constant near $+\infty$ and near $-\infty$, with the values $\frac\pi2a_1$ and $-\frac\pi2a_2$, then by (a) $v_\phi$ lies between two constant multiples of $(1-x)^{\frac12-a_1}(1+x)^{\frac12-a_2}$, and this weight satisfies the Muckenhoupt condition if and only if $-\frac12<a_1,a_2<\frac32$. We now describe the class $\mathfrak A$ through the operator $T$ of Proposition~\ref{prop:winding}(b). Let $H^2_{\rm r}$ be the real Hilbert space of the functions in $H^2$ with real Taylor coefficients, with the norm of $L^2(\mathbb T,\frac{\dd\theta}{2\pi})$. For a measurable $u$ with $|u|=1$ and $u(-\theta)=\overline{u(\theta)}$, the operator $Tf=P_+(uf)$ maps $H$ to $H^2_{\rm r}$, its adjoint is $T^*G=\operatorname{Re}(\overline uG)$ on $(0,\pi)$, and $1+\mathcal K_u=2T^*T$. For a phase $\phi$ with $w_\phi\in L^1(\mathbb T)$ and $y\in H$ let
\[
\Theta_\phi\,y:=w_\phi^{-1/2}\,\mathcal C\bigl[w_\phi^{1/2}y\bigr],
\]
an odd function that is defined almost everywhere, because $w_\phi^{1/2}y\in L^1(\mathbb T)$; here $w_\phi$ stands for the function $e^{\mathfrak g_\phi}$ on $\mathbb T$. This is the operator~\eqref{eq:Tdef} for the weight $w_\phi$.

\begin{proposition}[The Toeplitz form for rough phases]\label{prop:toeplitz}
Let $\phi$ be a real function on $(0,\pi)$ whose odd extension belongs to $L^2(\mathbb T)$, with $w_\phi\in L^1(\mathbb T)$, and let $u:=e^{i\phi}$, $v:=v_\phi$.
\begin{enumerate}
\item[(a)] The function $\mathsf D:=\exp(\mathcal C\phi-i\phi)$ is an outer function in $H^2_{\rm r}$ with $|\mathsf D|^2=w_\phi$ and $\mathsf D/|\mathsf D|=\overline u$ on $\mathbb T$.
\item[(b)] $T^*$ is injective on $H^2_{\rm r}$. A function $y\in H$ belongs to the range of $T^*$ if and only if $\Theta_\phi y\in L^2(\mathbb T)$, and then $y=T^*G$ for exactly one $G\in H^2_{\rm r}$, namely
\begin{equation}\label{eq:toeplitzsol}
G=u\,\bigl(y+i\,\Theta_\phi y\bigr)\quad\text{on }\mathbb T,\qquad\|G\|^2=\|y\|^2+\|\Theta_\phi y\|^2 .
\end{equation}
\item[(c)] For every $y\in H$,
\begin{equation}\label{eq:toeplitzmin}
\begin{aligned}
&\sup_{f\in H}\Bigl(2\langle f,y\rangle-\bigl\langle(1+\mathcal K_u)f,f\bigr\rangle\Bigr)\\
&\qquad{}=\frac12\Bigl(\|y\|^2+\|\Theta_\phi y\|^2\Bigr)\ \in(0,\infty]\qquad(y\ne0).
\end{aligned}
\end{equation}
\item[(d)] The following are equivalent: $1+\mathcal K_u$ is invertible on $H$; $T$ is an isomorphism of $H$ onto $H^2_{\rm r}$; $\Theta_\phi$ is a bounded operator on $H$; the finite Hilbert transform is bounded on $L^2((-1,1),v\dd x)$. In this case
\[
(1+\mathcal K_u)^{-1}=\tfrac12\bigl(1+\Theta_\phi^*\Theta_\phi\bigr),\qquad\min\sigma(1+\mathcal K_u)=\frac2{1+N^2},
\]
where $N$ is the norm of $\frac1\pi\Hil$ on $L^2((-1,1),v\dd x)$. In particular all this holds if $[v]_{A_2}<\infty$.
\item[(e)] Let $c>0$. Then $1+\mathcal K_u\succeq c\,S$ on $H$ if and only if
\begin{equation}\label{eq:twoweight}
\int_{-1}^1\Bigl(\psi^2+\frac1{\pi^2}|\Hil\psi|^2\Bigr)v\dd x\ \le\ \frac2c\int_{-1}^1\psi^2\,\frac{v}{\sqrt{1-x^2}}\dd x
\end{equation}
for all measurable functions $\psi$ on $(-1,1)$ for which the right side is finite.
\end{enumerate}
\end{proposition}
\begin{proof}
(a) The function $\phi+i\,\mathcal C\phi$ is the boundary function of a function $h\in H^2$ with real part $\phi$, and $h(0)=0$ because $\phi$ is odd; so $\mathsf D=\exp(-ih)$ is analytic in the disc, with real Taylor coefficients, $\log|\mathsf D|=\operatorname{Im}h$ is the Poisson integral of $\mathcal C\phi\in L^2(\mathbb T)$, so $\mathsf D$ is outer, and $|\mathsf D|^2=e^{2\mathcal C\phi}=w_\phi\in L^1(\mathbb T)$ gives $\mathsf D\in H^2$~\cite[Chapter~2]{Du70}.

(b) Let $G\in H^2_{\rm r}$ and $y:=T^*G=\operatorname{Re}(\overline uG)$. Then $K:=\mathsf DG\in H^1$ has real Taylor coefficients, and on $\mathbb T$ we have $K=|\mathsf D|\,\overline uG$; so $\operatorname{Re}K=w_\phi^{1/2}y$, and $\operatorname{Im}K=\mathcal C[\operatorname{Re}K]$ because a function of $H^1$ is the Poisson integral of its boundary function and $\operatorname{Im}K(0)=0$. Hence $\operatorname{Im}(\overline uG)=\Theta_\phi y$, which gives~\eqref{eq:toeplitzsol}, $\Theta_\phi y\in L^2$, and $G=0$ if $y=0$. Conversely let $y\in H$ with $\Theta_\phi y\in L^2(\mathbb T)$, and let $K$ be the analytic function in the disc with $\operatorname{Re}K=$ the Poisson integral of $w_\phi^{1/2}y\in L^1(\mathbb T)$ and $K(0)$ real. Then $K\in H^p$ for every $p<1$, with the boundary function $w_\phi^{1/2}y+i\,\mathcal C[w_\phi^{1/2}y]$~\cite[Chapter~4]{Du70}, so $G:=K/\mathsf D$ belongs to the Smirnov class and has the boundary function $u(y+i\Theta_\phi y)\in L^2(\mathbb T)$; hence $G\in H^2$ by Smirnov's theorem, $G$ has real Taylor coefficients, and $T^*G=y$.

(c) Let $q(y)$ denote the left side. If $y=T^*G$, then $2\langle f,y\rangle-2\|Tf\|^2=2\langle Tf,G\rangle-2\|Tf\|^2\le\frac12\|G\|^2$, with equality in the supremum because the range of $T$ is dense in $H^2_{\rm r}$, by (b); so $q(y)=\frac12\|G\|^2$, and~\eqref{eq:toeplitzsol} gives the claim. If $q(y)<\infty$, then $|\langle f,y\rangle|\le(2q(y))^{1/2}\|Tf\|$ for all $f\in H$ (replace $f$ by $tf$ and optimize over $t$), so $f\mapsto\langle f,y\rangle$ is a bounded linear functional of $Tf$, and by the Riesz representation theorem $\langle f,y\rangle=\langle Tf,G\rangle$ for some $G\in H^2_{\rm r}$, that is, $y=T^*G$. Hence $q(y)=\infty$ if $y$ is not in the range of $T^*$, and then $\|\Theta_\phi y\|=\infty$ by (b).

(d) $1+\mathcal K_u=2T^*T\succeq c>0$ if and only if $q(y)\le\frac1c\|y\|^2$ for all $y$, that is, by (c), $\|\Theta_\phi y\|^2\le(\frac2c-1)\|y\|^2$. In this case $T$ is bounded below and has a dense range, so it is an isomorphism onto $H^2_{\rm r}$, and $\langle(1+\mathcal K_u)^{-1}y,y\rangle=\frac12\|(T^*)^{-1}y\|^2=\frac12(\|y\|^2+\|\Theta_\phi y\|^2)$. The computation of Lemma~\ref{lem:graphT}(f) uses only the definition~\eqref{eq:Tdef}: with $y(\theta)=\alpha(\cos\theta)$ and $\psi_y:=w_\phi^{1/2}\alpha/\sqrt{1-x^2}$,
\begin{equation}\label{eq:dictionary}
\begin{gathered}
\|y\|^2=\frac1\pi\int_{-1}^1\!\psi_y^2\,v\dd x,\quad\ \|\Theta_\phi y\|^2=\frac1{\pi^3}\int_{-1}^1\!|\Hil\psi_y|^2\,v\dd x,\\
\|S^{-1/2}y\|^2=\frac1\pi\int_{-1}^1\!\frac{\psi_y^2\,v}{\sqrt{1-x^2}}\dd x,
\end{gathered}
\end{equation}
and $y\mapsto\psi_y$ maps $H$ onto $L^2((-1,1),v\frac{\dd x}\pi)$. This gives the equivalence with the boundedness of $\Hil$ and the formula for the smallest point of the spectrum, and Lemma~\ref{lem:mollify}(a) gives the last statement.

(e) If $1+\mathcal K_u\succeq cS$, then $q(y)\le\sup_f(2\langle S^{1/2}f,S^{-1/2}y\rangle-c\|S^{1/2}f\|^2)\le\frac1c\|S^{-1/2}y\|^2$ for all $y$ in the range of $S^{1/2}$. Conversely, if $q(y)\le\frac1c\|S^{-1/2}y\|^2$ for these $y$, then for $f\in H$ and $y:=cSf$ we get $2c\langle Sf,f\rangle-\langle(1+\mathcal K_u)f,f\rangle\le q(y)\le c\langle Sf,f\rangle$. By (c) and~\eqref{eq:dictionary} the inequality $q(y)\le\frac1c\|S^{-1/2}y\|^2$ is~\eqref{eq:twoweight} for $\psi=\psi_y$.
\end{proof}

By Theorem~\ref{thm:twobounds}(a), every limit phase $e^{2i\phi}$ of node systems with bounded $nR$ that has a lift $\phi$ with a square integrable odd extension and with $w_\phi\in L^1(\mathbb T)$ satisfies the two-weight inequality~\eqref{eq:twoweight}, with $c=\pi\,\mathsf k(\tau_*)$ (Proposition~\ref{prop:columnsL1}(c)); the class $\mathfrak A$ requires the same inequality without the factor $(1-x^2)^{-1/2}$ on the right. The two differ only near the endpoints.

On the class $\mathfrak A$ the inverse in~\eqref{eq:Gfull} can be carried out in closed form. Let $\sigma=\beta+1$ and $g=h_\sigma$, as in Section~\ref{subsec:noloss}, and let
\begin{gather*}
\mathsf A(z):=(1-z^2)^{-\sigma},\qquad\mathsf b(z):=\sum_{k\ge1}\mathsf b_kz^k,\\
\mathsf b_k:=\frac{2^{2\sigma+1}}\pi\int_0^\pi\sin^{2\sigma}\vartheta\,\sin k\vartheta\dd\vartheta,\qquad\mathsf B:=\mathsf A\,\mathsf b
\end{gather*}
for $|z|<1$.
The numbers $\mathsf b_k$ are the sine coefficients of the odd function that equals $(2\sin t)^{2\sigma}$ on $(0,\pi)$; so $\mathsf b\in H^2$ has real Taylor coefficients, $\operatorname{Im}\mathsf b(e^{it})=(2\sin t)^{2\sigma}$ for $0<t<\pi$, and $\operatorname{Re}\mathsf b$ is minus the conjugate function of this odd function. By~\eqref{eq:conjodd} and Lemma~\ref{lem:tricomi}(a) this is $\frac{2^{2\sigma}}\pi\Hil[(1-y^2)^\sigma](\cos t)=2^{2\sigma}g(\cos t)/\pi$. Hence, for $0<t<\pi$,
\begin{equation}\label{eq:ABboundary}
\begin{gathered}
\mathsf A(e^{it})=(2\sin t)^{-\sigma}e^{i\Phi_\beta(t)},\\
\mathsf b(e^{it})=2^{2\sigma}\Bigl(\frac{g(\cos t)}\pi+i\,\sin^{2\sigma}t\Bigr),\qquad\operatorname{Im}\bigl(\overline{\mathsf A}\,\mathsf B\bigr)(e^{it})=1 ;
\end{gathered}
\end{equation}
for the first formula note that $1-z^2=-2iz\sin t$ on $\mathbb T$. The boundary function of $\mathsf b$ is bounded, by~\eqref{eq:gformula}, and continuous on $\mathbb T\setminus\{\pm1\}$; so $\mathsf b$, the Poisson integral of its boundary function, is bounded in the disc and continuous on the closed disc without the points $\pm1$, and so are $(1-z^2)\mathsf A$ and $(1-z^2)\mathsf B$.

\begin{proposition}[The columns in closed form]\label{prop:columns}
Let $-1<\beta<-\frac12$, $\phi\in\mathfrak A$, $u=e^{i\phi}$, and let $\mathsf O:=1/\mathsf D=\exp(i\phi-\mathcal C\phi)$ with the outer function $\mathsf D$ of Proposition~\ref{prop:toeplitz}\textup{(a)}; so $\mathsf O/|\mathsf O|=u$ and $|\mathsf O|^{-2}=w_\phi$ on $\mathbb T$. (For $\phi\in\mathfrak A$ we have $w_\phi\in L^1(\mathbb T)$, by~\eqref{eq:A2theta} with $a=0$ and $b=\pi$, so Proposition~\ref{prop:toeplitz} applies.) For $s\in(0,\pi)$, $\zeta:=e^{is}$ and $|z|<1$ let
\begin{align*}
\Pi^0_s(z)&:=\cos\phi(s)+\sin\phi(s)\,\sin s\,\frac{2z}{1-z^2},\\
\Pi_s(z)&:=\operatorname{Im}\bigl(\overline{u(s)}\,\mathsf B(\zeta)\bigr)\,\mathsf A(z)-\operatorname{Im}\bigl(\overline{u(s)}\,\mathsf A(\zeta)\bigr)\,\mathsf B(z),
\end{align*}
the real linear combinations of $1$ and $2z/(1-z^2)$, respectively of $\mathsf A$ and $\mathsf B$, that take the value $u(s)$ at $z=\zeta$, and
\begin{equation}\label{eq:GsEs}
\begin{aligned}
G_s(z)&:=\cos\phi(s)+\frac{1-z^2}{(\zeta-z)(\overline\zeta-z)}\Bigl(\Pi^0_s(z)-\frac{\mathsf O(z)}{|\mathsf O(\zeta)|}\Bigr),\\
E_s(z)&:=(\sin s)^{1/2}\,\frac{1-z^2}{(\zeta-z)(\overline\zeta-z)}\Bigl(\Pi_s(z)-\frac{\mathsf O(z)}{|\mathsf O(\zeta)|}\Bigr).
\end{aligned}
\end{equation}
Then for almost every $s\in(0,\pi)$ the functions $G_s$ and $E_s$ belong to $H^2_{\rm r}$,
\[
T^*G_s=k_u(\cdot,s),\qquad T^*E_s=(\sin\cdot)^{1/2}J_u(\cdot,s),
\]
with the kernels~\eqref{eq:Ku} and~\eqref{eq:Jpsi}, and
\begin{equation}\label{eq:closedform}
\begin{gathered}
\mathcal Q[u]=\frac1{2\pi}\int_0^\pi\!\!\int_0^\pi\sin s\,\bigl|G_s(e^{it})\bigr|^2\dd t\dd s,\\
\mathcal E_\beta[u]=\frac1{2\pi}\int_0^\pi\!\!\int_0^\pi\bigl|E_s(e^{it})\bigr|^2\dd t\dd s .
\end{gathered}
\end{equation}
If $\phi=\Phi_\beta$, then $E_s=0$ for all $s$.
\end{proposition}
\begin{proof}
\emph{The boundary values.} Let $z=e^{it}$ with $0<t<\pi$, $t\ne s$. Then $(\zeta-z)(\overline\zeta-z)=2z(\cos t-\cos s)$ and $1-z^2=-2iz\sin t$, so the factor in front of the brackets in~\eqref{eq:GsEs} is $i\varkappa$ with $\varkappa:=\sin t/(\cos s-\cos t)$; and $\overline{u(t)}\,\mathsf O(z)=|\mathsf O(z)|$ is real. Hence $\operatorname{Re}(\overline{u(t)}G_s(z))=\cos\phi(s)\cos\phi(t)-\varkappa\operatorname{Im}(\overline{u(t)}\Pi^0_s(z))$ and $\operatorname{Re}(\overline{u(t)}E_s(z))=-(\sin s)^{1/2}\varkappa\operatorname{Im}(\overline{u(t)}\Pi_s(z))$. Since $2z/(1-z^2)=i/\sin t$, we have $\Pi^0_s(z)=\cos\phi(s)+i\sin\phi(s)\sin s/\sin t$ and
\[
-\varkappa\operatorname{Im}\bigl(\overline{u(t)}\,\Pi^0_s(z)\bigr)=\frac{\sin t\,\sin\phi(t)\cos\phi(s)-\sin s\,\sin\phi(s)\cos\phi(t)}{\cos s-\cos t};
\]
with the first term this is the expression~\eqref{eq:cPhiCD} for the values $\phi(t)$, $\phi(s)$, that is, the kernel $k_u(t,s)$ of~\eqref{eq:Ku}: the identity between~\eqref{eq:cPhi} and~\eqref{eq:cPhiCD} is trigonometric. Next let $\psi:=\phi-\Phi_\beta$, and write $\mathsf b=\mathsf b_1+i\mathsf b_2$ on the upper half of $\mathbb T$. By~\eqref{eq:ABboundary}, $\overline{u(t)}\mathsf A(z)=|\mathsf A(z)|e^{-i\psi(t)}$ and $|\mathsf A|^2\mathsf b_2=1$, so
\begin{gather*}
\operatorname{Im}\bigl(\overline{u(t)}\mathsf A(z)\bigr)=-|\mathsf A(z)|\sin\psi(t),\\
\operatorname{Im}\bigl(\overline{u(t)}\mathsf B(z)\bigr)=\frac{\cos\psi(t)}{|\mathsf A(z)|}-|\mathsf A(z)|\,\mathsf b_1(t)\sin\psi(t),
\end{gather*}
and the same at $s$. Therefore, with $r:=r_\beta(t)-r_\beta(s)$, so that $|\mathsf A(z)|/|\mathsf A(\zeta)|=(\sin s/\sin t)^\sigma=e^{-r}$,
\begin{align*}
-\operatorname{Im}\bigl(\overline{u(t)}\Pi_s(z)\bigr)={}&e^{-r}\sin\psi(t)\cos\psi(s)-e^{r}\cos\psi(t)\sin\psi(s)\\
&+|\mathsf A(z)\mathsf A(\zeta)|\,\bigl(\mathsf b_1(t)-\mathsf b_1(s)\bigr)\sin\psi(t)\sin\psi(s) .
\end{align*}
The first line is $\cosh r\sin(\psi(t)-\psi(s))-\sinh r\sin(\psi(t)+\psi(s))$, and in the second line
\[
|\mathsf A(z)\mathsf A(\zeta)|\,\bigl(\mathsf b_1(t)-\mathsf b_1(s)\bigr)=\frac{g(\cos t)-g(\cos s)}{\pi\,(\sin t\sin s)^{\sigma}} .
\]
Since $(\sin s)^{1/2}\varkappa=(\sin t)^{1/2}\sqrt{\sin t\sin s}/(\cos s-\cos t)$ and $\sigma-\frac12=\beta+\frac12$, comparison with the definition of $A_\beta$, $B_\beta$, $C_\beta$ and with~\eqref{eq:Jpsi} gives $\operatorname{Re}(\overline{u(t)}E_s(z))=(\sin t)^{1/2}J_u(t,s)$.

\emph{The Hardy space.} By Lemma~\ref{lem:jbounds}(b) the columns $y^R:=k_u(\cdot,s)$ and $y^D:=(\sin\cdot)^{1/2}J_u(\cdot,s)$ belong to $H$ for almost every $s$. For almost every $s$ the function $\mathsf D\in H^2$ has a radial limit $\mathsf D(\zeta)\ne0$ at $\zeta$, equal to its boundary function there, so that $\mathsf O(r\zeta)\to\mathsf O(\zeta)$ as $r\to1$ and $\mathsf O(\zeta)/|\mathsf O(\zeta)|=u(s)$. Fix such an $s$. By Proposition~\ref{prop:toeplitz}(d) there is $G\in H^2_{\rm r}$ with $T^*G=y^R$. The function $X:=G-G_s$ is analytic in the disc, and
\[
P(z):=(\zeta-z)(\overline\zeta-z)\,\mathsf D(z)\,X(z)
\]
belongs to $H^1$ and has real Taylor coefficients: $\mathsf DG\in H^1$, $\mathsf D\in H^2$, $(1-z^2)\Pi^0_s(z)$ is a polynomial, and $(1-z^2)\mathsf D\mathsf O=1-z^2$. On $\mathbb T$ we have $\mathsf DX=|\mathsf D|\,\overline u(G-G_s)$, whose real part vanishes almost everywhere by the first step, and $(\zeta-z)(\overline\zeta-z)=2z(\cos t-\cos s)$; so $\overline zP$ is purely imaginary, that is, $P=-z^2\overline P$ almost everywhere on $\mathbb T$. Comparing Fourier coefficients we get $P=p_0(1-z^2)$ with a real number $p_0$, hence $X=p_0(1-z^2)/((\zeta-z)(\overline\zeta-z)\mathsf D(z))$. Now $(1-r)(1-r^2\zeta^2)/((\zeta-r\zeta)(\overline\zeta-r\zeta))\to1$ as $r\to1$, so $(1-r)X(r\zeta)\to p_0\mathsf O(\zeta)$. On the other hand $(1-r)G(r\zeta)\to0$, because $|G(r\zeta)|\le\|G\|(1-r^2)^{-1/2}$, and $(1-r)G_s(r\zeta)\to\Pi^0_s(\zeta)-\mathsf O(\zeta)/|\mathsf O(\zeta)|=0$. Hence $p_0=0$ and $G_s=G\in H^2_{\rm r}$. The same argument applies to $E_s$ and $y^D$: $(1-z^2)\mathsf A=(1-z^2)^{1-\sigma}$ and $(1-z^2)\mathsf B$ are bounded, so $(1-z^2)\Pi_s\mathsf D\in H^2$, and $\Pi_s$ is continuous at $\zeta$ with $\Pi_s(\zeta)=u(s)$, by~\eqref{eq:ABboundary}.

\emph{The traces.} By Proposition~\ref{prop:toeplitz}(d), $\langle(1+\mathcal K_u)^{-1}y,y\rangle=\frac12\|(T^*)^{-1}y\|^2$ for $y\in H$. The columns of $Y^R_u$ and $Y^D_u$ are $(\pi\sin s)^{1/2}T^*G_s$ and $\pi^{1/2}T^*E_s$, so~\eqref{eq:Gfull} gives $\mathcal Q[u]=\int_0^\pi\frac\pi2\sin s\,\|G_s\|^2\dd\nu(s)$ and $\mathcal E_\beta[u]=\int_0^\pi\frac\pi2\|E_s\|^2\dd\nu(s)$, and $\|G\|^2=\frac1\pi\int_0^\pi|G(e^{it})|^2\dd t$ for $G\in H^2_{\rm r}$. If $\phi=\Phi_\beta$, then $\mathsf O$ is a positive multiple of $\mathsf A$, $\operatorname{Im}(\overline{u(s)}\mathsf A(\zeta))=0$ and $\operatorname{Im}(\overline{u(s)}\mathsf B(\zeta))=1/|\mathsf A(\zeta)|$ by~\eqref{eq:ABboundary}, so $\Pi_s=\mathsf A/|\mathsf A(\zeta)|=\mathsf O/|\mathsf O(\zeta)|$.
\end{proof}
\begin{proposition}[The closed form without the Muckenhoupt condition]\label{prop:columnsL1}
Let $-1<\beta<-\frac12$, let $\phi$ be a real function on $(0,\pi)$ whose odd extension belongs to $L^2(\mathbb T)$, with $w_\phi\in L^1(\mathbb T)$, and let $u:=e^{i\phi}$. Suppose that $u\in\mathcal U$ and that
\begin{equation}\label{eq:weightedv}
\int_0^\pi\!\!\int_0^\pi\sin t\,\sin^2\bigl(\phi(t)-\phi(s)\bigr)\cot^2\frac{t-s}2\dd t\dd s<\infty ;
\end{equation}
this holds if $[\phi]_w<\infty$. For $y\in H$ let $q(y)\in[0,\infty]$ denote the left side of~\eqref{eq:toeplitzmin}, let $G_s$ and $E_s$ be the functions~\eqref{eq:GsEs}, and for a measurable function $G$ on the upper half of $\mathbb T$ put $\|G\|^2:=\frac1\pi\int_0^\pi|G(e^{it})|^2\dd t\in[0,\infty]$.
\begin{enumerate}
\item[(a)] For almost every $s\in(0,\pi)$ the functions $y^R_s:=k_u(\cdot,s)$ and $y^D_s:=(\sin\cdot)^{1/2}J_u(\cdot,s)$ belong to $H$. The numbers $\mathcal E_{\beta,\varepsilon}[u]$ and $\mathcal Q_\varepsilon[u]$ increase as $\varepsilon$ decreases, and with $\mathcal E_\beta[u]:=\sup_\varepsilon\mathcal E_{\beta,\varepsilon}[u]$,
\begin{gather*}
\mathcal Q[u]=\int_0^\pi\sin s\;q\bigl(y^R_s\bigr)\dd s,\qquad\mathcal E_\beta[u]=\int_0^\pi q\bigl(y^D_s\bigr)\dd s,\\
\mathcal G_\beta[u]=\mathcal E_\beta[u]+\mathcal Q[u]\ \in[0,\infty].
\end{gather*}
\item[(b)] For almost every $s$ the functions $G_s$ and $E_s$ have radial limits almost everywhere on $\mathbb T$, these boundary functions satisfy $\operatorname{Re}(\overline uG_s)=y^R_s$ and $\operatorname{Re}(\overline uE_s)=y^D_s$ almost everywhere on $(0,\pi)$, and
\[
q\bigl(y^R_s\bigr)=\tfrac12\|G_s\|^2,\qquad q\bigl(y^D_s\bigr)=\tfrac12\|E_s\|^2 ;
\]
these numbers are finite if and only if $G_s$, respectively $E_s$, belongs to $H^2_{\rm r}$. Hence~\eqref{eq:closedform} holds for $u$, with values in $[0,\infty]$.
\item[(c)] \emph{Limit phases.} Let $\mathbf y_n$, $\mathcal N'$ and $v$ be as in Theorem~\ref{thm:comparison}, and suppose that $v=e^{2i\phi}$ with a real function $\phi$ on $(0,\pi)$ whose odd extension belongs to $L^2(\mathbb T)$ and for which $w_\phi\in L^1(\mathbb T)$. Then $u=e^{i\phi}$ satisfies the hypotheses above, the two-weight inequality~\eqref{eq:twoweight} holds with $c=\pi\,\mathsf k(\tau_*)$, $G_s\in H^2_{\rm r}$ for almost every $s$, and with the reference systems $\mathbf z_n=Z_n(\beta,\beta)$ of Theorem~\ref{thm:lscD}
\begin{gather*}
\liminf_{n\in\mathcal N'}nR(\mathbf y_n)\ \ge\ \frac1{2\pi}\int_0^\pi\!\!\int_0^\pi\sin s\,\bigl|G_s(e^{it})\bigr|^2\dd t\dd s,\\
\liminf_{n\in\mathcal N'}n\bigl(D(\mathbf y_n;\mathbf z_n)+R(\mathbf y_n)\bigr)\ \ge\ \mathcal G_\beta[u],
\end{gather*}
where $\mathcal G_\beta[u]$ is the sum of the two double integrals in~\eqref{eq:closedform}. For $\beta=-\frac34$ consider the inequality
\begin{equation}\label{eq:explicit}
\begin{aligned}
&\frac1{2\pi}\int_0^\pi\!\!\int_0^\pi\Bigl(\sin s\,\bigl|G_s(e^{it})\bigr|^2+\bigl|E_s(e^{it})\bigr|^2\Bigr)\dd t\dd s\\
&\qquad{}\ge\ \mathfrak L_{-3/4}\bigl[e^{2i\phi}\bigr].
\end{aligned}
\end{equation}
For $\phi\in\mathfrak A$ this inequality holds, and the difference of its two sides is $2(\cstar-F[\phi])$ (Theorem~\ref{thm:nolossA2}(d)). By Theorem~\ref{thm:nolossL1} it holds for every such lift.
\end{enumerate}
\end{proposition}
\begin{proof}
(a) \emph{The columns.} Let $\psi:=\phi-\Phi_\beta$. Then $|\sin(\psi(t)-\psi(s))|\le|\sin(\phi(t)-\phi(s))|+\sigma|t-s|$ and $|a(t-s)|\,|t-s|\le1$, so Lemma~\ref{lem:jbounds}(a) and~\eqref{eq:Jpsi} give
\[
|J_u(t,s)|\ \le\ |a(t-s)|\,\bigl|\sin\bigl(\phi(t)-\phi(s)\bigr)\bigr|+\sigma+(1+c_\beta')\bigl(1+|a(t+s)|\bigr),
\]
and by~\eqref{eq:Ku}, $|k_u(t,s)|\le|a(t-s)|\,|\sin(\phi(t)-\phi(s))|+1+|a(t+s)|$. The function $\sin t\,a(t+s)^2$ is integrable on $(0,\pi)^2$, and $\cot^2\frac x2=4a(x)^2$. So by~\eqref{eq:weightedv} the functions $(\sin t)^{1/2}J_u(t,s)$ and $(\sin t)^{1/2}k_u(t,s)$ are square integrable on $(0,\pi)^2$; as $k_u$ is symmetric, so is $k_u(t,s)(\sin s)^{1/2}$, and Fubini's theorem gives the first statement. If $[\phi]_w<\infty$, then~\eqref{eq:weightedv} holds because $|\sin x|\le|x|$ and $|\cot\frac x2|\le\frac2{|x|}$ for $0<|x|<\pi$.

\emph{The compressions.} Let $M:=1+\mathcal K_u$, $0<\varepsilon<\frac\pi2$ and $H_\varepsilon:=P_\varepsilon H$. Since $1+P_\varepsilon\mathcal K_uP_\varepsilon=(1-P_\varepsilon)+P_\varepsilon MP_\varepsilon$ is invertible and $M\succeq0$, the compression of $M$ to $H_\varepsilon$ is positive definite, and for $y\in H$
\[
\bigl\langle(1+P_\varepsilon\mathcal K_uP_\varepsilon)^{-1}P_\varepsilon y,P_\varepsilon y\bigr\rangle=\sup_{f\in H_\varepsilon}\bigl(2\langle f,y\rangle-\langle Mf,f\rangle\bigr)=:q_\varepsilon(y).
\]
The numbers $q_\varepsilon(y)$ increase as $\varepsilon$ decreases, and $\sup_\varepsilon q_\varepsilon(y)=q(y)$, because the union of the spaces $H_\varepsilon$ is dense in $H$ and the function $f\mapsto2\langle f,y\rangle-\langle Mf,f\rangle$ is continuous on $H$. For a Hilbert--Schmidt operator $Z$ on $H$ with the kernel $Z(t,s)$ and a bounded operator $B\succeq0$ we have $\operatorname{tr}(Z^*BZ)=\int_0^\pi\langle BZ(\cdot,s),Z(\cdot,s)\rangle\dd\nu(s)$. We apply this with $B=(1+P_\varepsilon\mathcal K_uP_\varepsilon)^{-1}$ to $Z=X_\varepsilon^*=P_\varepsilon\mathcal K_uS^{1/2}P_\varepsilon$ and to $Z=S^{1/2}\mathcal J^\varepsilon_u$; their columns are $(\sin s)^{1/2}P_\varepsilon y^R_s$ and $P_\varepsilon y^D_s$ for $\varepsilon\le s\le\pi-\varepsilon$, and they vanish for the other $s$. So
\[
\mathcal Q_\varepsilon[u]=\int_\varepsilon^{\pi-\varepsilon}\sin s\;q_\varepsilon\bigl(y^R_s\bigr)\dd s,\qquad\mathcal E_{\beta,\varepsilon}[u]=\int_\varepsilon^{\pi-\varepsilon}q_\varepsilon\bigl(y^D_s\bigr)\dd s .
\]
Both increase as $\varepsilon$ decreases, and the monotone convergence theorem gives the formulas for $\mathcal Q[u]$ and $\mathcal E_\beta[u]$; then $\mathcal G_\beta[u]=\sup_\varepsilon(\mathcal E_{\beta,\varepsilon}[u]+\mathcal Q_\varepsilon[u])$ is their sum.

(b) The outer function $\mathsf D\in H^2$ of Proposition~\ref{prop:toeplitz}(a) has radial limits almost everywhere on $\mathbb T$, which are different from zero and equal to its boundary function $\exp(\mathcal C\phi-i\phi)$; so $\mathsf O=1/\mathsf D$ has radial limits almost everywhere, and so have $G_s$ and $E_s$ for almost every $s$, because the other functions in~\eqref{eq:GsEs} are continuous on the closed disc without the points $\pm1$, $\zeta$ and $\overline\zeta$. The first step of the proof of Proposition~\ref{prop:columns} uses only these boundary values, and it gives $\operatorname{Re}(\overline uG_s)=y^R_s$ and $\operatorname{Re}(\overline uE_s)=y^D_s$ almost everywhere on $(0,\pi)$. Now fix $s$ such that $y^R_s,y^D_s\in H$ and $\mathsf D$ has a radial limit $\mathsf D(\zeta)\ne0$ at $\zeta=e^{is}$ which is equal to its boundary function there; almost every $s$ has these properties. The function $(\zeta-z)(\overline\zeta-z)\,\mathsf D\,G_s$ belongs to $H^2$, because $(1-z^2)\Pi^0_s$ is a polynomial, and $(\zeta-z)(\overline\zeta-z)\,\mathsf D$ is outer. So if $\|G_s\|<\infty$, then $G_s\in H^2$ by Smirnov's theorem~\cite[Chapter~2]{Du70}; it has real Taylor coefficients, $T^*G_s=y^R_s$, and $q(y^R_s)=\frac12\|G_s\|^2$ by Proposition~\ref{prop:toeplitz}(b),(c). If $q(y^R_s)<\infty$, then by Proposition~\ref{prop:toeplitz}(b),(c) there is $G\in H^2_{\rm r}$ with $T^*G=y^R_s$, and the second step of the proof of Proposition~\ref{prop:columns}, in which the Muckenhoupt condition serves only to provide this function $G$, shows that $G=G_s$. Hence $q(y^R_s)=\frac12\|G_s\|^2$ in all cases. The same argument applies to $y^D_s$ and $E_s$, because $(1-z^2)\Pi_s$ is bounded. With (a) this gives~\eqref{eq:closedform}.

(c) By Theorem~\ref{thm:comparison}(d), $u\in\mathcal U$ and $\mathcal Q[u]\le\liminf nR(\mathbf y_n)<\infty$. The first paragraph of the proof of Proposition~\ref{prop:supbound} uses only that $u^2=v$, and it gives~\eqref{eq:weightedv}. So (a) and (b) apply, and $\mathcal Q[u]<\infty$ shows that $\|G_s\|<\infty$ for almost every $s$. Theorem~\ref{thm:twobounds}(a) and Proposition~\ref{prop:toeplitz}(e) give~\eqref{eq:twoweight}, and~\eqref{eq:lscD} gives the bound for $n(D+R)$. The left side of~\eqref{eq:explicit} is $\mathcal G_{-3/4}[u]$, and for $\phi\in\mathfrak A$ the inequality is Theorem~\ref{thm:nolossA2}(d).
\end{proof}
By~\eqref{eq:GsEs},
\begin{equation}\label{eq:Ns}
\begin{gathered}
E_s=(\sin s)^{1/2}\bigl(G_s+N_s\bigr),\\
N_s(z):=\frac{1-z^2}{(\zeta-z)(\overline\zeta-z)}\bigl(\Pi_s(z)-\Pi^0_s(z)\bigr)-\cos\phi(s),
\end{gathered}
\end{equation}
and the function $N_s$ does not contain the outer function: it depends on $\phi$ only through $u(s)$, and $N_s=\cos\phi(s)\,n_{\rm c}(s,\cdot)+\sin\phi(s)\,n_{\rm s}(s,\cdot)$ with two functions $n_{\rm c}$, $n_{\rm s}$ that depend only on $\beta$. So the difference $\mathcal E_\beta-\mathcal Q$ is linear in the columns $G_s$, and it passes to weak limits.
\begin{theorem}[The identity in the limit]\label{thm:equalloss}
Let $-1<\beta<-\frac12$, and let $\phi$ and $u=e^{i\phi}$ satisfy the hypotheses of Proposition~\ref{prop:columnsL1}. Suppose that there are functions $\phi_j\in\mathfrak A$, $j\ge1$, such that $\phi_j\to\phi$ in $L^1(0,\pi)$ and almost everywhere, $\mathcal C\phi_j\to\mathcal C\phi$ almost everywhere, and $\sup_j\mathcal Q[u_j]<\infty$, where $u_j:=e^{i\phi_j}$.
\begin{enumerate}
\item[(a)] $\mathcal Q[u]\le\liminf_j\mathcal Q[u_j]$ and $\mathcal E_\beta[u]\le\liminf_j\mathcal E_\beta[u_j]$, both are finite, and the two differences have the same limit:
\[
\lim_{j\to\infty}\bigl(\mathcal E_\beta[u_j]-\mathcal Q[u_j]\bigr)=\mathcal E_\beta[u]-\mathcal Q[u].
\]
\item[(b)] With $F[\phi]:=1-\int_0^\pi\cos\theta\,\phi(\theta)\dd\theta+\frac12\int_0^\pi\sin\bigl(\theta+2\phi(\theta)\bigr)\dd\theta-\mathcal Q[u]$ the identity~\eqref{eq:noloss} holds:
$\mathcal G_\beta[u]=\mathfrak L_\beta[u^2]+2\bigl(c(2+\beta)-F[\phi]\bigr)$.
\item[(c)] Let $\mathbf y_n$, $n\in\mathcal N$, be node systems with bounded $nR(\mathbf y_n)$ whose functions $v_n$ converge to $e^{2i\phi}$ in $L^2(\nu)$ along a subsequence $\mathcal N'$. Then $\limsup_{n\in\mathcal N'}n(2-I(\mathbf y_n))\le F[\phi]$.
\end{enumerate}
The hypothesis on the functions $\phi_j$ holds, for instance, for the mollified phases $\phi_j=\phi_{\delta_j}$ with $\delta_j\to0$, if the numbers $\mathcal Q[e^{i\phi_{\delta_j}}]$ are bounded.
\end{theorem}
\begin{proof}
Let $G^j_s$, $E^j_s$ and $N^j_s$ be the functions~\eqref{eq:GsEs} and~\eqref{eq:Ns} for $\phi_j$, and let $\mu$ be the measure $\sin s\dd s\dd t$ on $(0,\pi)^2$; we regard $G_s(e^{it})$, $N_s(e^{it})$ and their analogues as functions of $(t,s)$.

\emph{The functions $n_{\rm c}$ and $n_{\rm s}$.} The definitions of $\Pi^0_s$ and $\Pi_s$ are real-linear in $(\cos\phi(s),\sin\phi(s))$; this gives the representation of $N_s$. The phases $\Phi_\beta$ and $\Phi_\beta+\frac\pi4$ are of class $C^1$, with the endpoint values $\pm\frac\pi2\sigma$ and $\frac\pi4\pm\frac\pi2\sigma$, so they belong to $\mathfrak A$ by Proposition~\ref{prop:loglip}(d) with $c=0$. For a phase in $\mathfrak A$ the two double integrals in~\eqref{eq:closedform} are finite, so that $G_s$ and $(\sin s)^{-1/2}E_s$, hence also $N_s$, belong to $L^2(\mu)$. For the two phases this says that $\cos\Phi_\beta\,n_{\rm c}+\sin\Phi_\beta\,n_{\rm s}$ and $\cos(\Phi_\beta+\frac\pi4)\,n_{\rm c}+\sin(\Phi_\beta+\frac\pi4)\,n_{\rm s}$ belong to $L^2(\mu)$, and the determinant of this system is $\sin\frac\pi4$; so $n_{\rm c},n_{\rm s}\in L^2(\mu)$. Since $\phi_j\to\phi$ almost everywhere, dominated convergence gives $N^j\to N$ in $L^2(\mu)$.

\emph{Weak convergence of the columns.} By~\eqref{eq:GsEs} and the first step of the proof of Proposition~\ref{prop:columns}, for almost every $(t,s)$
\[
\begin{aligned}
G_s(e^{it})&{}=\cos\phi(s)+\frac{i\sin t}{\cos s-\cos t}\Bigl(\cos\phi(s)\\
&\quad{}+i\,\frac{\sin s}{\sin t}\,\sin\phi(s)-\exp\bigl(i\phi(t)-\mathcal C\phi(t)+\mathcal C\phi(s)\bigr)\Bigr),
\end{aligned}
\]
and the same holds for $\phi_j$; so $G^j_s(e^{it})\to G_s(e^{it})$ almost everywhere. By Proposition~\ref{prop:columns}, $\int|G^j|^2\dd\mu=2\pi\,\mathcal Q[u_j]$, which is bounded. Hence $G^j\to G$ weakly in $L^2(\mu)$, and Fatou's lemma and Proposition~\ref{prop:columnsL1}(b) give $\mathcal Q[u]=\frac1{2\pi}\int|G|^2\dd\mu\le\liminf_j\mathcal Q[u_j]$.

\emph{The difference.} By~\eqref{eq:Ns}, Proposition~\ref{prop:columns} and Proposition~\ref{prop:columnsL1}(b),
\begin{align*}
\mathcal E_\beta[u_j]-\mathcal Q[u_j]&=\frac1{2\pi}\int\Bigl(2\operatorname{Re}\bigl(G^j\,\overline{N^j}\bigr)+|N^j|^2\Bigr)\dd\mu\\
&\longrightarrow\ \frac1{2\pi}\int\Bigl(2\operatorname{Re}\bigl(G\,\overline N\bigr)+|N|^2\Bigr)\dd\mu=\mathcal E_\beta[u]-\mathcal Q[u],
\end{align*}
because $G^j\to G$ weakly and $N^j\to N$ in norm; here $\mathcal E_\beta[u]=\frac1{2\pi}\int|G+N|^2\dd\mu$ is finite. On the other hand, by Theorem~\ref{thm:nolossA2}(b) and~\eqref{eq:Gfull}, $\mathcal E_\beta[u_j]-\mathcal Q[u_j]=\mathfrak L_\beta[u_j^2]+2c(2+\beta)-2\,\mathcal S[\phi_j]$, where $\mathcal S[\phi]$ denotes the sum of the first three terms of $F[\phi]$; and $\mathcal S[\phi_j]\to\mathcal S[\phi]$ and $\mathfrak L_\beta[u_j^2]\to\mathfrak L_\beta[u^2]$, as in the proof of Theorem~\ref{thm:nolossA2}. So the numbers $\mathcal E_\beta[u_j]$ are bounded, $\mathcal E_\beta[u]\le\liminf_j\mathcal E_\beta[u_j]$ by Fatou's lemma, and
\[
\mathcal E_\beta[u]-\mathcal Q[u]=\mathfrak L_\beta[u^2]+2c(2+\beta)-2\,\mathcal S[\phi].
\]
This proves (a), and with $\mathcal G_\beta[u]=\mathcal E_\beta[u]+\mathcal Q[u]$ (Proposition~\ref{prop:columnsL1}(a)) it is (b). Part (c) follows from (b) and~\eqref{eq:deficitG}. Finally, the mollified phases $\phi_\delta$ are Lipschitz and the functions $\mathfrak g_{\phi_\delta}$ are continuous, so that $v_{\phi_\delta}$ lies between two constant multiples of $\sqrt{1-x^2}$ and $\phi_\delta\in\mathfrak A$; moreover $\phi_\delta\to\phi$ in $L^1$ and almost everywhere, and $\mathcal C\phi_\delta=\kappa_\delta*\mathcal C\phi\to\mathcal C\phi$ almost everywhere.
\end{proof}
\subsection{Phases with integrable weights: an exact formula for $F$, and the identity~\eqref{eq:noloss}}\label{subsec:integrable}
\emph{Notation.} For $m=(m_1,m_2)\in\{0,1\}^2$ let $P_m(z):=(1-z)^{m_1}(1+z)^{m_2}$, so that $|P_m(e^{i\theta})|^2=2^{m_1+m_2}(1-\cos\theta)^{m_1}(1+\cos\theta)^{m_2}$. Let $\mathfrak W$ be the set of all real measurable functions $\phi$ on $(0,\pi)$ whose odd extension belongs to $L^2(\mathbb T)$ and for which there is $m\in\{0,1\}^2$ such that $w_\phi/|P_m|^2$ and $|P_m|^2/w_\phi$ are integrable on $\mathbb T$, with $w_\phi=e^{\mathfrak g_\phi}$ as in~\eqref{eq:gphi}. For $\phi\in\mathfrak W$ let $\mathsf O=\exp(i\phi-\mathcal C\phi)$ and $\mathsf D=1/\mathsf O$ be the outer functions of Proposition~\ref{prop:toeplitz}(a); they have real Taylor coefficients, $\mathsf O(0)=\mathsf D(0)=1$, and $|\mathsf O|^2=1/w_\phi$, $|\mathsf D|^2=w_\phi$ on $\mathbb T$. The outer functions $\widetilde{\mathsf O}:=P_m\mathsf O$ and $\widetilde{\mathsf D}:=\mathsf D/P_m$ have square integrable boundary values, so they belong to $H^2$~\cite[Chapter~2]{Du70}, and so does $\mathsf D=P_m\widetilde{\mathsf D}$. More generally, for every real function $\phi$ on $(0,\pi)$ whose odd extension belongs to $L^2(\mathbb T)$ we put $\mathsf D:=\exp(-ih)$ and $\mathsf O:=\exp(ih)=1/\mathsf D$, where $h\in H^2$ is the function with $h(0)=0$ whose boundary function has the real part $\phi$, as in the proof of Proposition~\ref{prop:toeplitz}(a). Since $\log|\mathsf D|=\operatorname{Im}h$ is the Poisson integral of $\mathcal C\phi\in L^2(\mathbb T)$, these are outer functions; they have real Taylor coefficients, $\mathsf O(0)=\mathsf D(0)=1$, and the boundary values $\mathsf O=\exp(i\phi-\mathcal C\phi)$, so that $|\mathsf D|^2=w_\phi$ and $\mathsf O/|\mathsf O|=e^{i\phi}$ on the upper half of $\mathbb T$. Let $\mathfrak W_1\supseteq\mathfrak W$ be the set of all real measurable functions $\phi$ on $(0,\pi)$ whose odd extension belongs to $L^2(\mathbb T)$ and for which $|\sin\theta|\,w_\phi$ and $\sin^2\theta/w_\phi$ are integrable on $\mathbb T$; for $\phi\in\mathfrak W$ we have $|\sin\theta|\,w_\phi\le4w_\phi/|P_m|^2$ and $\sin^2\theta/w_\phi\le|P_m|^2/w_\phi$. For $\phi\in\mathfrak W_1$ the outer function $(1-z^2)\mathsf O$ has a square integrable boundary function, so it belongs to $H^2$, and $|\sin s|\,|\mathsf D(e^{is})|$ is integrable on $\mathbb T$, by the Cauchy--Schwarz inequality. Lemmas~\ref{lem:integrand}, \ref{lem:regular}(b) and~\ref{lem:clamp} are stated for the class $\mathfrak W_1$, which is used in Sections~\ref{subsec:rangeT} and~\ref{subsec:canonical}. We write $w(\theta):=w_\phi(\cos\theta)=e^{\mathfrak g_\phi(\theta)}$ and
\[
\varrho(\theta):=\mathfrak g_\phi(\theta)-\tfrac12\log|\sin\theta|,\qquad\text{so that}\quad e^{\varrho(\theta)}=\rho_\phi(\cos\theta)\quad(0<\theta<\pi);
\]
$w$ and $\varrho$ are even functions on $\mathbb T$, and $\varrho\in L^2(\mathbb T)$. Let $G_s$ be the functions~\eqref{eq:GsEs}, which are defined for every $\phi$ with a square integrable odd extension, and
\begin{gather*}
\mathcal Q_{\rm cl}[\phi]:=\frac1{2\pi}\int_0^\pi\!\!\int_0^\pi\sin s\,\bigl|G_s(e^{it})\bigr|^2\dd t\dd s\in[0,\infty],\\
\mathcal S[\phi]:=1-\int_0^\pi\cos\theta\,\phi(\theta)\dd\theta+\frac12\int_0^\pi\sin\bigl(\theta+2\phi(\theta)\bigr)\dd\theta ,
\end{gather*}
and let $\mathcal D[\rho]$ be the double integral in~\eqref{eq:Fbound} with its factor $\frac1{4\pi}$. With $x=\cos t$, $y=\cos s$ we have $w_0(x)w_0(y)\dd x\dd y=(\sin t\sin s)^{3/2}\dd t\dd s$ and $(\rho(x)-\rho(y))^2/(\rho(x)\rho(y))=4\sinh^2\frac{\log\rho(x)-\log\rho(y)}2$, so
\begin{equation}\label{eq:Dtheta}
\mathcal D[\rho_\phi]=\frac1\pi\int_0^\pi\!\!\int_0^\pi\frac{(\sin t\sin s)^{3/2}}{(\cos t-\cos s)^2}\,\sinh^2\frac{\varrho(t)-\varrho(s)}2\dd t\dd s .
\end{equation}

\begin{lemma}[The integrand of the closed form]\label{lem:integrand}
Let $\phi\in\mathfrak W_1$ and $u:=e^{i\phi}$, extended by $u(-\theta)=\overline{u(\theta)}$, and put $G_s:=G_{-s}$ for $-\pi<s<0$. For $(t,s)\in\mathbb T^2$ with $t\ne\pm s$ let $\lambda:=e^{it}$, $\zeta:=e^{is}$,
\[
X:=\mathsf O(\lambda)\,\mathsf D(\zeta),\qquad c_1:=\frac{\lambda^2-1}{(\lambda-\zeta)(\lambda-\overline\zeta)},\qquad c_2:=\frac\zeta{\lambda-\zeta}+\frac{\overline\zeta\,\overline{u(s)}^{\,2}}{\lambda-\overline\zeta},
\]
with the boundary values of $\mathsf O$ and $\mathsf D$, and let $c_1^\flat$, $c_2^\flat$ be $c_1$, $c_2$ with $t$ and $s$ exchanged. Then for almost every $(t,s)\in\mathbb T^2$:
\begin{enumerate}
\item[(a)] $|G_s(\lambda)|=|Xc_1-c_2|$, $|c_1|=|\sin t|/|\cos s-\cos t|$ and $|X|^2=w(s)/w(t)$;
\item[(b)] with
\begin{gather*}
Q(t,s):=|\sin s|\,|G_s(\lambda)|^2+|\sin t|\,|G_t(\zeta)|^2,\\
\mathfrak d(t,s):=\frac{4|\sin t\sin s|^{3/2}}{(\cos s-\cos t)^2}\,\sinh^2\frac{\varrho(t)-\varrho(s)}2,
\end{gather*}
we have
\begin{equation}\label{eq:Qsplit}
\begin{aligned}
Q-\mathfrak d={}&\frac{2|\sin t\sin s|^{3/2}}{(\cos s-\cos t)^2}+|\sin s|\,|c_2|^2+|\sin t|\,|c_2^\flat|^2\\
&-2|\sin s|\operatorname{Re}\bigl(Xc_1\overline{c_2}\bigr)-2|\sin t|\operatorname{Re}\bigl(X^{-1}c_1^\flat\overline{c_2^\flat}\bigr);
\end{aligned}
\end{equation}
\item[(c)] $\mathcal Q_{\rm cl}[\phi]=\frac1{16\pi}\iint_{\mathbb T^2}Q\dd t\dd s$ and $\mathcal D[\rho_\phi]=\frac1{16\pi}\iint_{\mathbb T^2}\mathfrak d\dd t\dd s$, with values in $[0,\infty]$.
\end{enumerate}
\end{lemma}
\begin{proof}
(a) Let $0<s<\pi$ be such that $\mathsf O$ has the nontangential limit $\mathsf O(\zeta)=|\mathsf O(\zeta)|u(s)$ at $\zeta$; then $\mathsf O(\overline\zeta)=\overline{\mathsf O(\zeta)}$. We claim that for $|z|<1$
\begin{equation}\label{eq:Ghat}
|\mathsf O(\zeta)|\,G_s(z)=\mathsf O(z)+\zeta\,\frac{\mathsf O(z)-\mathsf O(\zeta)}{z-\zeta}+\overline\zeta\,\frac{\mathsf O(z)-\mathsf O(\overline\zeta)}{z-\overline\zeta}.
\end{equation}
Indeed, after multiplication by $(z-\zeta)(z-\overline\zeta)=1-2z\cos s+z^2$ both sides become $(z^2-1)\mathsf O(z)+2|\mathsf O(\zeta)|\bigl(\cos\phi(s)-z\cos(s+\phi(s))\bigr)$: for the left side by~\eqref{eq:GsEs} and the definition of $\Pi^0_s$, and for the right side because $\zeta\mathsf O(\zeta)(z-\overline\zeta)+\overline\zeta\mathsf O(\overline\zeta)(z-\zeta)=2|\mathsf O(\zeta)|\bigl(z\cos(s+\phi(s))-\cos\phi(s)\bigr)$. The right side of~\eqref{eq:Ghat} does not change if $\zeta$ is replaced by $\overline\zeta$, so~\eqref{eq:Ghat} holds for $-\pi<s<0$ as well. Since $1+\frac\zeta{z-\zeta}+\frac{\overline\zeta}{z-\overline\zeta}=\frac{z^2-1}{(z-\zeta)(z-\overline\zeta)}$, and since on $\mathbb T$ we have $\mathsf D(\zeta)\mathsf O(\zeta)=1$, $\mathsf D(\zeta)\mathsf O(\overline\zeta)=\overline{u(s)}^{\,2}$ and $|\mathsf D(\zeta)|\,|\mathsf O(\zeta)|=1$, multiplying the boundary values of~\eqref{eq:Ghat} at $z=\lambda$ by $\mathsf D(\zeta)$ gives $|G_s(\lambda)|=|Xc_1-c_2|$. On $\mathbb T$, $\lambda^2-1=2i\lambda\sin t$ and $(\lambda-\zeta)(\lambda-\overline\zeta)=2\lambda(\cos t-\cos s)$, so $c_1=i\sin t/(\cos t-\cos s)$; and $|X|^2=|\mathsf O(\lambda)|^2|\mathsf D(\zeta)|^2=w(s)/w(t)$.

(b) Expand $|Xc_1-c_2|^2=|X|^2|c_1|^2-2\operatorname{Re}(Xc_1\overline{c_2})+|c_2|^2$, and the same with $t$ and $s$ exchanged, where $\mathsf O(\zeta)\mathsf D(\lambda)=X^{-1}$ takes the place of $X$. By (a) and $w=e^{\varrho}|\sin\theta|^{1/2}$ the two quadratic terms add up to
\[
\begin{aligned}
&\frac{|\sin t\sin s|\,\bigl(|\sin t|\,w(s)/w(t)+|\sin s|\,w(t)/w(s)\bigr)}{(\cos s-\cos t)^2}\\
&\qquad{}=\frac{|\sin t\sin s|^{3/2}\bigl(e^{\varrho(s)-\varrho(t)}+e^{\varrho(t)-\varrho(s)}\bigr)}{(\cos s-\cos t)^2},
\end{aligned}
\]
and $e^x+e^{-x}=2+4\sinh^2\frac x2$.

(c) The functions $G_s$ have real Taylor coefficients, so $|G_s(\overline\lambda)|=|G_s(\lambda)|$; with $G_{-s}=G_s$ this gives $\iint_{\mathbb T^2}|\sin s|\,|G_s(\lambda)|^2\dd t\dd s=4\iint_{(0,\pi)^2}\sin s\,|G_s(e^{it})|^2\dd t\dd s=8\pi\,\mathcal Q_{\rm cl}[\phi]$. Since $\varrho$ is even, $\iint_{\mathbb T^2}\mathfrak d=4\iint_{(0,\pi)^2}\mathfrak d=16\pi\,\mathcal D[\rho_\phi]$ by~\eqref{eq:Dtheta}.
\end{proof}
\begin{lemma}[A regularization]\label{lem:regular}
For $0<r<1$ and $\lambda,\zeta\in\mathbb T$ let $\psi_r(\lambda,\zeta):=r|\lambda-\zeta|^2/|\lambda-r\zeta|^2$ and $\chi_r(\lambda,\zeta):=\psi_r(\lambda,\zeta)\,\psi_r(\lambda,\overline\zeta)$.
\begin{enumerate}
\item[(a)] $0\le\chi_r<1$; $\chi_r$ is symmetric in $\lambda$ and $\zeta$ and does not change if $\lambda$ or $\zeta$ is replaced by its conjugate; $\chi_r$ increases with $r$, and $\chi_r\to1$ as $r\to1$ if $\lambda\notin\{\zeta,\overline\zeta\}$. On $\mathbb T$,
\begin{equation}\label{eq:chirational}
\begin{gathered}
\chi_r=\frac{r^2(\lambda-\zeta)^2(\lambda-\overline\zeta)^2}{(\lambda-r\zeta)(\lambda-r\overline\zeta)(1-r\overline\zeta\lambda)(1-r\zeta\lambda)},\\
\frac{\chi_r}{(\cos s-\cos t)^2}=\frac{4r^2}{|\lambda-r\zeta|^2\,|\lambda-r\overline\zeta|^2}.
\end{gathered}
\end{equation}
\item[(b)] Let $\phi\in\mathfrak W_1$, with the notation of Lemma~\ref{lem:integrand}. Then $\chi_r\,(Q-\mathfrak d)$ is integrable on $\mathbb T^2$, and
\begin{equation}\label{eq:Jsplit}
\frac1{16\pi}\iint_{\mathbb T^2}\chi_r\,(Q-\mathfrak d)\dd t\dd s=U(r)+E_r[\phi]+\Lambda_r[\phi],
\end{equation}
where, with $\lambda=e^{it}$, $\zeta=e^{is}$ and $\varepsilon:=1-r^2$,
\begin{align*}
U(r)&:=\frac1{2\pi}\int_0^\pi\!\!\int_0^\pi\frac{4r^2(\sin t\sin s)^{3/2}}{|\lambda-r\zeta|^2\,|\lambda-r\overline\zeta|^2}\dd t\dd s\\
&\qquad+\int_{-\pi}^\pi\frac{r^2|\sin s|\,\bigl((1-r)^2+2r\sin^2s\bigr)}{\varepsilon\,(\varepsilon^2+4r^2\sin^2s)}\dd s,\\
E_r[\phi]&:=\int_{-\pi}^\pi\frac{r^2(1-r)^2|\sin s|\cos s\,\cos\bigl(s+2\phi(s)\bigr)}{\varepsilon\,(\varepsilon^2+4r^2\sin^2s)}\dd s,\\
\Lambda_r[\phi]&:=-\frac r{2\varepsilon}\int_{-\pi}^\pi\operatorname{sgn}(s)\operatorname{Im}\bigl(A_r(s)Y_r(s)\bigr)\dd s,
\end{align*}
with $A_r(s):=2i\sin s-(1-r)\,e^{is}\bigl(1+u(s)^2\bigr)$ and $Y_r(s):=\mathsf O(re^{is})\,\mathsf D(e^{is})$.
\end{enumerate}
\end{lemma}
\begin{proof}
(a) Since $|\lambda-r\zeta|^2=(1-r)^2+r|\lambda-\zeta|^2$, we have $\psi_r=|\lambda-\zeta|^2/(|\lambda-\zeta|^2+(1-r)^2/r)$, and $(1-r)^2/r$ decreases on $(0,1)$. The symmetries are clear from $|\lambda-r\zeta|=|\zeta-r\lambda|$ and $|\lambda-r\overline\zeta|=|\overline\lambda-r\zeta|$. On $\mathbb T$, $|\lambda-\zeta|^2=-\overline\zeta(\lambda-\zeta)^2/\lambda$, $|\lambda-\overline\zeta|^2=-\zeta(\lambda-\overline\zeta)^2/\lambda$, $|\lambda-r\zeta|^2=(\lambda-r\zeta)(1-r\overline\zeta\lambda)/\lambda$ and $|\lambda-r\overline\zeta|^2=(\lambda-r\overline\zeta)(1-r\zeta\lambda)/\lambda$; and $4(\cos s-\cos t)^2=|\lambda-\zeta|^2|\lambda-\overline\zeta|^2$.

(b) By~\eqref{eq:Qsplit}, $Q-\mathfrak d=\mathfrak u+\mathfrak k+\mathfrak l$, where $\mathfrak u$ is the first term, $\mathfrak k:=|\sin s|\,|c_2|^2+|\sin t|\,|c_2^\flat|^2$, and $\mathfrak l$ is the sum of the two terms with $X^{\pm1}$. By~\eqref{eq:chirational}, $\chi_r\mathfrak u$ is bounded. The functions $c_1$ and $c_2$ have at most simple poles at $\lambda=\zeta$ and $\lambda=\overline\zeta$, and $\chi_r\le r^2|\lambda-\zeta|^2|\lambda-\overline\zeta|^2(1-r)^{-4}$; so $\chi_r|c_2|^2\le C_r$ and $\chi_r|c_1c_2|\le C_r|\lambda^2-1|$. Moreover $|\sin s|\,|\lambda^2-1|\,|X|=|(\lambda^2-1)\mathsf O(\lambda)|\,|\sin s|\,|\mathsf D(\zeta)|$, which is integrable on $\mathbb T^2$, because $(1-z^2)\mathsf O\in H^2$ and $|\sin s|\,|\mathsf D(e^{is})|$ is integrable; this bounds the first term of $\chi_r\mathfrak l$, and the second term is the first one with $t$ and $s$ exchanged. So $\chi_r(Q-\mathfrak d)$ is integrable. By (a) the measure $\chi_r\dd t\dd s$ is invariant under the exchange of $t$ and $s$, so the two terms of $\chi_r\mathfrak k$, and the two terms of $\chi_r\mathfrak l$, have the same integrals.

The term $\mathfrak u$ gives the first part of $U(r)$, by~\eqref{eq:chirational} and because the integrand is even in $t$ and in $s$. For $\mathfrak k$ note that on $\mathbb T$, $\overline{c_2}=-\lambda/(\lambda-\zeta)-u(s)^2\lambda/(\lambda-\overline\zeta)$. By~\eqref{eq:chirational}, $\chi_r|c_2|^2$ is therefore a rational function of $\lambda$ whose poles in the closed disc are $r\zeta$ and $r\overline\zeta$, and the residue theorem gives
\[
\int_{-\pi}^\pi\chi_r|c_2|^2\dd t=\frac{8\pi r^2\bigl((1-r)^2\bigl(1+\cos s\cos(s+2\phi(s))\bigr)+2r\sin^2s\bigr)}{\varepsilon\,(\varepsilon^2+4r^2\sin^2s)} .
\]
Hence $\frac1{16\pi}\iint\chi_r\mathfrak k=\frac1{8\pi}\int_{-\pi}^\pi|\sin s|\int_{-\pi}^\pi\chi_r|c_2|^2\dd t\dd s$ is the second part of $U(r)$ plus $E_r[\phi]$. For $\mathfrak l$, by~\eqref{eq:chirational},
\[
\chi_rc_1\overline{c_2}=-\frac{r^2\lambda(\lambda^2-1)\bigl((\lambda-\overline\zeta)+u(s)^2(\lambda-\zeta)\bigr)}{(\lambda-r\zeta)(\lambda-r\overline\zeta)(1-r\overline\zeta\lambda)(1-r\zeta\lambda)}\qquad\text{on }\mathbb T .
\]
The function $(\lambda^2-1)\mathsf O(\lambda)$ belongs to $H^2$, so by Cauchy's formula $\int_{-\pi}^\pi\chi_rc_1\overline{c_2}\,\mathsf O(\lambda)\dd t$ is $2\pi$ times the sum of the residues of $\chi_rc_1\overline{c_2}\,\mathsf O(\lambda)/\lambda$ at $r\zeta$ and $r\overline\zeta$:
\[
\begin{aligned}
\int_{-\pi}^\pi\chi_rc_1\overline{c_2}\,\mathsf O(\lambda)\dd t&{}=\frac{2\pi r}{(\zeta-\overline\zeta)\,\varepsilon}\Bigl(A_r(s)\,\mathsf O(r\zeta)\\
&\quad{}-\bigl((r-1)\overline\zeta+u(s)^2(r\overline\zeta-\zeta)\bigr)\mathsf O(r\overline\zeta)\Bigr),
\end{aligned}
\]
because $r\zeta-\overline\zeta+(r-1)u(s)^2\zeta=A_r(s)$. Now $\mathsf D(\zeta)=\overline{u(s)}^{\,2}\,\overline{\mathsf D(\zeta)}$ and $\mathsf O(r\overline\zeta)=\overline{\mathsf O(r\zeta)}$, so $\mathsf D(\zeta)\mathsf O(r\overline\zeta)=\overline{u(s)}^{\,2}\,\overline{Y_r(s)}$, and $\overline{u(s)}^{\,2}\bigl((r-1)\overline\zeta+u(s)^2(r\overline\zeta-\zeta)\bigr)=\overline{A_r(s)}$. With $\zeta-\overline\zeta=2i\sin s$ we get
\[
\mathsf D(\zeta)\int_{-\pi}^\pi\chi_rc_1\overline{c_2}\,\mathsf O(\lambda)\dd t=\frac{2\pi r\operatorname{Im}\bigl(A_r(s)Y_r(s)\bigr)}{\varepsilon\sin s},
\]
and therefore, by Fubini's theorem,
\[
\begin{aligned}
\frac1{16\pi}\iint_{\mathbb T^2}\chi_r\mathfrak l\dd t\dd s&{}=-\frac1{4\pi}\int_{-\pi}^\pi|\sin s|\operatorname{Re}\Bigl(\mathsf D(\zeta)\int_{-\pi}^\pi\chi_rc_1\overline{c_2}\,\mathsf O(\lambda)\dd t\Bigr)\dd s\\
&{}=\Lambda_r[\phi].
\end{aligned}
\]
\end{proof}
\begin{lemma}[The limits]\label{lem:regularlimits}
\textup{(a)} $U(r)-\frac{4r}{1-r^2}\to-\cstar$ as $r\to1$. \textup{(b)} For every $\phi\in\mathfrak W$, $E_r[\phi]\to0$ and $\Lambda_r[\phi]+\frac{4r}{1-r^2}\to\mathcal S[\phi]$ as $r\to1$.
\end{lemma}
\begin{proof}
(b) With $c=\cos s$, $\int_0^{\pi/2}\sin s\,(\varepsilon^2+4r^2\sin^2s)^{-1}\dd s\le\int_0^1(\varepsilon^2+4r^2(1-c))^{-1}\dd c\le\frac1{4r^2}\log(1+4r^2\varepsilon^{-2})$; so $|E_r[\phi]|\le\frac{4r^2(1-r)^2}\varepsilon\cdot\frac1{4r^2}\log(1+4\varepsilon^{-2})\to0$. Next, $\operatorname{Im}(A_rY_r)=2\sin s\operatorname{Re}Y_r-(1-r)\operatorname{Im}\bigl(e^{is}(1+u^2)Y_r\bigr)$, so
\[
\begin{aligned}
\Lambda_r[\phi]&{}=-\frac r\varepsilon\int_{-\pi}^\pi|\sin s|\operatorname{Re}Y_r(s)\dd s\\
&\quad{}+\frac r{2(1+r)}\int_{-\pi}^\pi\operatorname{sgn}(s)\operatorname{Im}\bigl(e^{is}(1+u(s)^2)Y_r(s)\bigr)\dd s .
\end{aligned}
\]
Let $\widetilde Y_r(s):=\widetilde{\mathsf O}(re^{is})\widetilde{\mathsf D}(e^{is})$ and $\Pi_r(s):=P_m(e^{is})/P_m(re^{is})$, so that $Y_r=\widetilde Y_r\Pi_r$. Since $|1\mp r\zeta|^2=(1-r)^2+r|1\mp\zeta|^2$, $|\Pi_r|\le r^{-1}$, and $\Pi_r\to1$ almost everywhere. Since $\widetilde{\mathsf O}\widetilde{\mathsf D}=1$ on $\mathbb T$ and $\widetilde{\mathsf O}(r\,\cdot)\to\widetilde{\mathsf O}$ in $L^2(\mathbb T)$, $\|\widetilde Y_r-1\|_{L^1}\le\|\widetilde{\mathsf O}(r\,\cdot)-\widetilde{\mathsf O}\|_{L^2}\|\widetilde{\mathsf D}\|_{L^2}\to0$; with $Y_r-1=(\widetilde Y_r-1)\Pi_r+(\Pi_r-1)$ and dominated convergence, $Y_r\to1$ in $L^1(\mathbb T)$. So the second integral tends to $\frac14\int_{-\pi}^\pi\operatorname{sgn}(s)\operatorname{Im}(e^{is}+e^{is}u(s)^2)\dd s=1+\frac12\int_0^\pi\sin(s+2\phi(s))\dd s$.

For the first integral we use $\int_{-\pi}^\pi|\sin s|\,e^{iks}\dd s=4/(1-k^2)$ for even $k$ and $0$ for odd $k$. The functions $Y_r$ and $\widetilde Y_r$ belong to $H^2$ and have real Taylor coefficients, so $\int|\sin s|\operatorname{Im}Y_r=0$, and $\widetilde Y_r(0)=1$. Let $\tilde o_j$, $\tilde d_j$ be the Taylor coefficients of $\widetilde{\mathsf O}$ and $\widetilde{\mathsf D}$. Since $\sum_{j\le k}\tilde o_j\tilde d_{k-j}=0$ for $k\ge1$, the $k$-th coefficient of $\widetilde Y_r$ is $-\sum_{j=1}^k(1-r^j)\tilde o_j\tilde d_{k-j}$, and
\[
\frac1\varepsilon\int_{-\pi}^\pi|\sin s|\bigl(\widetilde Y_r(s)-1\bigr)\dd s=4\sum_{n\ge1}\frac1{4n^2-1}\sum_{j=1}^{2n}\frac{1-r^j}{1-r^2}\,\tilde o_j\tilde d_{2n-j}.
\]
Here $0\le(1-r^j)/(1-r^2)\le j$, with the limit $\frac j2$, and with $l=2n-j$ the double series of the moduli is at most $\frac{16}3\sum_{j\ge1,l\ge0}\frac{j\,|\tilde o_j||\tilde d_l|}{(j+l)^2}\le\frac{32}3\sum_{j,l\ge1}\frac{|\tilde o_j||\tilde d_{l-1}|}{j+l}\le\frac{32\pi}3\|\widetilde{\mathsf O}\|_{H^2}\|\widetilde{\mathsf D}\|_{H^2}$, by Hilbert's double series theorem~\cite[Ch.~IX]{HLP}. By dominated convergence the left side tends to $2\sum_n\frac1{4n^2-1}\sum_jj\,\tilde o_j\tilde d_{2n-j}$. Let $\log\widetilde{\mathsf O}=\sum_k\tilde\beta_kz^k$; since $z\widetilde{\mathsf O}'\widetilde{\mathsf D}=z(\log\widetilde{\mathsf O})'$, the inner sum is $2n\tilde\beta_{2n}$. On $\mathbb T$, $\log\widetilde{\mathsf O}=\log P_m+i\phi-\mathcal C\phi$, so $\tilde\beta_k$ are the sine coefficients of $\tilde\phi:=\phi+\arg P_m$, where $\arg P_m(e^{i\theta})=\frac{m_1}2(\theta-\pi)+\frac{m_2}2\theta$ for $0<\theta<\pi$; and $\int_0^\pi\cos\theta\sin k\theta\dd\theta=k(1+(-1)^k)/(k^2-1)$ for $k\ge2$, $=0$ for $k=1$. Hence the limit is $\sum_n\frac{4n\tilde\beta_{2n}}{4n^2-1}=\int_0^\pi\cos\theta\,\tilde\phi(\theta)\dd\theta=\int_0^\pi\cos\theta\,\phi(\theta)\dd\theta-m_1-m_2$. Further, $\frac1\varepsilon(Y_r-\widetilde Y_r)=(\widetilde Y_r-1)\frac{\Pi_r-1}\varepsilon+\frac{\Pi_r-1}\varepsilon$, where $|\sin s|\,|\Pi_r-1|/\varepsilon$ is bounded and tends to $|\sin s|\bigl(\frac{m_1\zeta}{2(\zeta-1)}+\frac{m_2\zeta}{2(1+\zeta)}\bigr)$, whose real part is $\frac{m_1+m_2}4|\sin s|$ on $\mathbb T$; for instance, for $m=(1,0)$, $(\Pi_r-1)/\varepsilon=-\zeta/((1+r)(1-r\zeta))$. So $\frac1\varepsilon\int|\sin s|\operatorname{Re}(Y_r-\widetilde Y_r)\to m_1+m_2$, and altogether $\frac1\varepsilon\int_{-\pi}^\pi|\sin s|\operatorname{Re}(Y_r-1)\dd s\to\int_0^\pi\cos\theta\,\phi(\theta)\dd\theta$. Since $\int|\sin s|\dd s=4$, the first term of $\Lambda_r[\phi]$ is $-\frac{4r}\varepsilon-\int_0^\pi\cos\theta\,\phi(\theta)\dd\theta+o(1)$, and $\Lambda_r[\phi]+\frac{4r}\varepsilon\to\mathcal S[\phi]$.

(a) The phase $\phi_0=0$ belongs to $\mathfrak W$, with $m=0$, $\mathsf O=\mathsf D=1$, $G_s=1$ and $w=1$. So $\mathcal Q_{\rm cl}[0]=1$, $\mathcal S[0]=2$, and $\mathcal D[\rho_0]=\cstar-1$ by Theorem~\ref{thm:Fbound}(b): the phase $0$ is of class $C^3$, and $F[0]=\mathcal S[0]-\mathcal Q[1]=1$. Hence $Q$ and $\mathfrak d$ are integrable for $\phi_0$, and by Lemma~\ref{lem:integrand}(c) and dominated convergence the left side of~\eqref{eq:Jsplit} tends to $1-(\cstar-1)$. Moreover $E_r[0]\to0$ by (b), and $Y_r=1$, so that $\Lambda_r[0]=-\frac r{2\varepsilon}\bigl(8-8(1-r)\bigr)=-\frac{4r^2}\varepsilon$. By~\eqref{eq:Jsplit}, $U(r)=2-\cstar+\frac{4r^2}\varepsilon+o(1)=\frac{4r}\varepsilon-\frac{4r}{1+r}+2-\cstar+o(1)$.
\end{proof}
\begin{theorem}[An exact formula for $F$ on $\mathfrak W$]\label{thm:exactF}
Let $\phi\in\mathfrak W$. Then, with values in $[0,\infty]$,
\begin{equation}\label{eq:exactF}
\mathcal Q_{\rm cl}[\phi]=\mathcal S[\phi]-\cstar+\mathcal D[\rho_\phi];
\end{equation}
so $\mathcal Q_{\rm cl}[\phi]<\infty$ if and only if $\mathcal D[\rho_\phi]<\infty$, and $F_{\rm cl}[\phi]:=\mathcal S[\phi]-\mathcal Q_{\rm cl}[\phi]=\cstar-\mathcal D[\rho_\phi]\le\cstar$, with $F_{\rm cl}[\phi]=\cstar$ if and only if $\phi=\Phi^*$ almost everywhere. If moreover $e^{i\phi}\in\mathcal U$ and~\eqref{eq:weightedv} holds, then $\mathcal Q_{\rm cl}[\phi]=\mathcal Q[e^{i\phi}]$, and the functional $F[\phi]$ of Theorem~\ref{thm:equalloss}\textup{(b)} is $\cstar-\mathcal D[\rho_\phi]$.
\end{theorem}
\begin{proof}
By Lemma~\ref{lem:regular}(a), $\chi_r$ increases to $1$ almost everywhere as $r\to1$, and $Q,\mathfrak d\ge0$; so by Lemma~\ref{lem:integrand}(c) and monotone convergence, $\mathcal Q_{\rm cl}[\phi]=\lim_r\frac1{16\pi}\iint\chi_rQ$ and $\mathcal D[\rho_\phi]=\lim_r\frac1{16\pi}\iint\chi_r\mathfrak d$. For each $r$, $\iint\chi_rQ=\iint\chi_r\mathfrak d+\iint\chi_r(Q-\mathfrak d)$, where the last integral converges absolutely, and by Lemmas~\ref{lem:regular}(b) and~\ref{lem:regularlimits} it is $16\pi\bigl(\mathcal S[\phi]-\cstar+o(1)\bigr)$. Letting $r\to1$ gives~\eqref{eq:exactF}. If $F_{\rm cl}[\phi]=\cstar$, then $\mathcal D[\rho_\phi]=0$, so $\rho_\phi$ is constant, and $\phi=\Phi^*$ as in the proof of Theorem~\ref{thm:nolossA2}(c); conversely $\mathcal D[\rho_{\Phi^*}]=0$. The last statement is Proposition~\ref{prop:columnsL1}(b).
\end{proof}
In the variable $L=\log\cot\frac\theta2$ of Proposition~\ref{prop:loglip}, $\sin\theta=1/\cosh L$, $\dd\theta=\dd L/\cosh L$ and $\cos t-\cos s=\sinh(L-M)/(\cosh L\cosh M)$, so~\eqref{eq:Dtheta} reads, with $\varrho$ regarded as a function of $L$,
\begin{equation}\label{eq:Dlog}
\begin{gathered}
\mathcal D[\rho_\phi]=\frac1\pi\iint_{\mathbb R^2}k(L,M)\sinh^2\frac{\varrho(L)-\varrho(M)}2\dd L\dd M,\\
k(L,M):=\frac{(\cosh L\cosh M)^{-1/2}}{\sinh^2(L-M)} .
\end{gathered}
\end{equation}

\begin{lemma}[An approximation with bounded energy]\label{lem:clamp}
Let $\phi\in\mathfrak W_1$ with $\mathcal D[\rho_\phi]<\infty$. Then there are $\phi_j\in\mathfrak A\cap\mathfrak W$ such that $\phi_j\to\phi$ in $L^2(0,\pi)$ and almost everywhere, $\mathcal C\phi_j\to\mathcal C\phi$ almost everywhere, and $\limsup_j\mathcal D[\rho_{\phi_j}]\le\mathcal D[\rho_\phi]$.
\end{lemma}
\begin{proof}
\emph{Choice of the clamping levels.} Let
\[
d(K):=\int_{\mathbb R}k(K,M)\sinh^2\frac{\varrho(K)-\varrho(M)}2\dd M ;
\]
by~\eqref{eq:Dlog}, $\int_{\mathbb R}d=\pi\,\mathcal D[\rho_\phi]<\infty$. The functions $\sin\theta\,w$ and $\sin^2\theta/w$ are integrable on $(0,\pi)$, and $\varrho\in L^2(0,\pi)$; in the variable $L$, with $w=e^{\varrho}(\cosh L)^{-1/2}$, this says that $e^{\varrho(L)}(\cosh L)^{-5/2}$, $e^{-\varrho(L)}(\cosh L)^{-5/2}$ and $\varrho(L)^2(\cosh L)^{-1}$ are integrable on $\mathbb R$. Hence the function
\[
\begin{aligned}
f(K)&{}:=\sum_\pm\Bigl(d(\pm K)+e^{\varrho(\pm K)}(\cosh K)^{-5/2}\\
&\quad{}+e^{-\varrho(\pm K)}(\cosh K)^{-5/2}+\varrho(\pm K)^2(\cosh K)^{-1}\Bigr)
\end{aligned}
\]
is integrable on $(0,\infty)$. On $[\eta,\pi-\eta]^2$ the integrand of~\eqref{eq:Dtheta} is at least $c_\eta|\varrho(t)-\varrho(s)|^2|t-s|^{-2}$, so by Fubini's theorem the set $\mathcal A$ of the points $a\in(0,\pi)$ with $\int_0^\pi|\varrho(a)-\varrho(\theta)|^2(a-\theta)^{-2}\dd\theta<\infty$ has full measure. Since $f$ is integrable, we can choose $K_j\to\infty$ with $f(K_j)\to0$, $f(K_j)\le1$, and with $\theta_j^\pm\in\mathcal A$, where $\theta_j^+<\theta_j^-$ are the angles with $L(\theta_j^\pm)=\pm K_j$. Then the four numbers $e^{\pm\varrho(K_j)}$, $e^{\pm\varrho(-K_j)}$ are at most $f(K_j)(\cosh K_j)^{5/2}$, so $e^{|\varrho(K_j)-\varrho(-K_j)|}\le f(K_j)^2(\cosh K_j)^5\le f(K_j)^2e^{5K_j}$.

\emph{Clamping in $L$.} Let $\varrho^{(K)}(L):=\varrho(\max(-K,\min(K,L)))$. In~\eqref{eq:Dlog} for $\varrho^{(K)}$ the pairs in $[-K,K]^2$ contribute at most $\pi\,\mathcal D[\rho_\phi]$, and the pairs with $L,M>K$ or $L,M<-K$ contribute nothing. For $L>K\ge|M|$ we have $\int_K^\infty k(L,M)\dd L\le(\cosh K\cosh M)^{-1/2}(\coth(K-M)-1)\le\frac12k(K,M)$, because $\coth x-1=e^{-x}/\sinh x$ and $2e^{-x}\sinh x\le1$; so the pairs with exactly one variable larger than $K$ contribute at most $d(K)$, and those with exactly one variable smaller than $-K$ at most $d(-K)$. For $L>K$ and $M<-K$ we have $k(L,M)\le32e^{-\frac52(L+|M|)}$ if $K\ge1$, and $\sinh^2\frac x2\le\frac14e^{|x|}$; so these pairs contribute at most $\frac{64}{25}f(K)^2e^{5K-5K}$ for $K=K_j$. Hence $\mathcal D[e^{\varrho^{(K_j)}}]\le\mathcal D[\rho_\phi]+\frac1\pi f(K_j)+f(K_j)^2$.

\emph{Clamping of the values.} Let $N_j\to\infty$ and let
\[
\varrho_j:=\max\bigl(-N_j,\min(N_j,\varrho^{(K_j)})\bigr),
\]
regarded as an even function of $\theta\in\mathbb T$. Clamping is $1$-Lipschitz and $\sinh^2$ is even and increasing on $[0,\infty)$, so $\mathcal D[e^{\varrho_j}]\le\mathcal D[e^{\varrho^{(K_j)}}]\le\mathcal D[\rho_\phi]+\frac1\pi f(K_j)+f(K_j)^2$. The function $\varrho_j$ is bounded, and it is constant on the arcs $|\theta|<\theta_j^+$ and $|\theta-\pi|<\pi-\theta_j^-$. It belongs to $H^{1/2}(\mathbb T)$. Indeed, on $[\theta_j^+,\theta_j^-]$ it is a clamping of $\varrho$, which is of class $H^{1/2}$ on the compact subsets of $(0,\pi)$ by the bound used for $\mathcal A$. If $t$ lies in the arc around $0$ and $\theta_j^+\le s\le\theta_j^-$, then $|\varrho_j(t)-\varrho_j(s)|\le|\varrho(\theta_j^+)-\varrho(s)|$, and the integral of $(s-t)^{-2}$ over the arc is at most $2(s-\theta_j^+)^{-1}$; and $\int_{\theta_j^+}^{\theta_j^-}|\varrho(a)-\varrho(s)|^2|s-a|^{-1}\dd s<\infty$ for $a=\theta_j^+\in\mathcal A$, near $a$ by the definition of $\mathcal A$ and away from $a$ because $\varrho\in L^2$. The arc around $\pi$ is treated in the same way, and the pairs of points in the two arcs contribute a bounded amount.

\emph{The phases.} Let $\psi_j:=-\frac12\mathcal C\varrho_j$ and $\phi_j:=\Phi^*+\psi_j$. The conjugate function preserves $H^{1/2}(\mathbb T)$, so the odd extension of $\psi_j$ belongs to $H^{1/2}(\mathbb T)$, hence it has bounded mean oscillation (Lemma~\ref{lem:hhalf}(a)), and $[\psi_j]_w^2\le2|\psi_j|_{1/2}^2<\infty$ because the weight in $[\cdot]_w$ is at most $2$ and $|t-s|\ge2|\sin\frac{t-s}2|$. Since $\Phi^*$ is Lipschitz and its odd extension is bounded, the odd extension of $\phi_j$ has bounded mean oscillation and $[\phi_j]_w<\infty$. From the series $-\log|2\sin\theta|=\sum_{k\ge1}\frac{\cos2k\theta}k$ and $\Phi^*=\frac14\sum_{k\ge1}\frac{\sin2k\theta}k$ on $(0,\pi)$ we get $\mathfrak g_{\Phi^*}=2\,\mathcal C\Phi^*=\frac12\log|2\sin\theta|$; and $\mathcal C\mathcal C g=-g+\bar g$ for every $g\in L^2(\mathbb T)$, $\bar g$ the mean of $g$. Hence $\mathfrak g_{\phi_j}=\frac12\log|2\sin\theta|+\varrho_j-\bar\varrho_j$, so $\rho_{\phi_j}=\sqrt2\,e^{\varrho_j-\bar\varrho_j}$ and $\mathcal D[\rho_{\phi_j}]=\mathcal D[e^{\varrho_j}]$, whose upper limit is at most $\mathcal D[\rho_\phi]$, because $f(K_j)\to0$. Moreover $v_{\phi_j}=\sqrt{1-x^2}/w_{\phi_j}$ lies between two constant multiples of $(1-x^2)^{1/4}$, which satisfies the Muckenhoupt condition; so $\phi_j\in\mathfrak A$, and $\phi_j\in\mathfrak W$ with $m=0$.

\emph{Convergence.} In the same way $\mathfrak g_\phi=\frac12\log|2\sin\theta|+\varrho-\frac12\log2$, so $\psi:=\phi-\Phi^*$ satisfies $2\,\mathcal C\psi=\varrho-\frac12\log2$ and $\psi=-\mathcal C\mathcal C\psi=-\frac12\mathcal C\varrho$. Now $\varrho_j\to\varrho$ in $L^2(\mathbb T)$: on $\{|L|\le K_j\}$, $|\varrho_j-\varrho|\le|\varrho|\mathbf 1_{|\varrho|>N_j}$, and on $\{|L|>K_j\}$, which has measure at most $4\theta_j^+\le8/\cosh K_j$, $|\varrho_j-\varrho|\le|\varrho(\pm K_j)|+|\varrho|$, with $\varrho(\pm K_j)^2/\cosh K_j\le f(K_j)\to0$. Since $\mathcal C$ is bounded on $L^2(\mathbb T)$, $\psi_j-\psi=-\frac12\mathcal C(\varrho_j-\varrho)\to0$ and $\mathcal C\phi_j-\mathcal C\phi=\frac12(\varrho_j-\bar\varrho_j-\varrho+\bar\varrho)\to0$ in $L^2(\mathbb T)$. Passing to a subsequence, both convergences hold almost everywhere.
\end{proof}
\subsection{The exact formula for all square integrable lifts, and the structure of the limit phases}\label{subsec:rangeT}
\emph{Notation.} We use the notation of Section~\ref{subsec:integrable}: the classes $\mathfrak W\subseteq\mathfrak W_1$, the outer functions $\mathsf D=\exp(\mathcal C\phi-i\phi)$ and $\mathsf O=1/\mathsf D$ of a lift $\phi$ with a square integrable odd extension, the columns $G_s$ of~\eqref{eq:GsEs}, the functionals $\mathcal Q_{\rm cl}$, $\mathcal S$ and $\mathcal D[\rho_\phi]$, and the numbers $U(r)$, $E_r[\phi]$, $\Lambda_r[\phi]$ of Lemma~\ref{lem:regular}. As in Section~\ref{subsec:muckenhoupt}, $H^2_{\rm r}$ is the real Hilbert space of the functions of $H^2$ with real Taylor coefficients, $\|G\|^2=\frac1\pi\int_0^\pi|G(e^{it})|^2\dd t$ for $G\in H^2_{\rm r}$, and we use the bound $|G(z)|\le\|G\|\,(1-|z|^2)^{-1/2}$ for $|z|<1$. The space $H=L^2((0,\pi),\nu)$ is taken with real scalars. For a measurable function $u$ on $(0,\pi)$ with $|u|=1$, the operator $T\colon H\to H^2_{\rm r}$, $Tf=P_+(uf)$, is that of Proposition~\ref{prop:winding}(b), so that $1+\mathcal K_u=2T^*T$ and $T^*G=\operatorname{Re}(\overline uG)$ on $(0,\pi)$ (Theorem~\ref{thm:twobounds}(c)), and $q(y)\in[0,\infty]$ denotes the left side of~\eqref{eq:toeplitzmin}, $q(y)=\sup_{f\in H}(2\langle f,y\rangle-2\|Tf\|^2)$, for $y\in H$.
\begin{lemma}[The weight $|\sin s|$ on the circle and on the diameter]\label{lem:diameter}
Let $g(z)=\sum_{k\ge1}g_kz^k$ be analytic in the open unit disc, with $g(0)=0$, such that $(1-z^2)g$ belongs to the Hardy space $H^1$. Then $|\sin s|\,g(e^{is})$ is integrable on $\mathbb T$, the function $(g(x)-g_1x)(1-x^2)x^{-2}$ is integrable on $(-1,1)$, and
\begin{equation}\label{eq:diameter}
\int_{-\pi}^\pi|\sin s|\,g(e^{is})\dd s=-\int_{-1}^1\bigl(g(x)-g_1x\bigr)\,\frac{1-x^2}{x^2}\dd x ;
\end{equation}
if $g\in H^1$, both sides are equal to $-4\sum_{m\ge1}g_{2m}/(4m^2-1)$.
\end{lemma}
\begin{proof}
\emph{The case $g\in H^1$.} The Taylor coefficients of $g$ are bounded, $|g_k|\le\frac1{2\pi}\int_{-\pi}^\pi|g(e^{is})|\dd s$. The series $|\sin s|=\frac2\pi-\frac4\pi\sum_{m\ge1}\frac{\cos2ms}{4m^2-1}$ converges uniformly, and $\int_{-\pi}^\pi e^{-iks}g(e^{is})\dd s=2\pi g_k$ for $k\ge0$, while $\int_{-\pi}^\pi e^{iks}g(e^{is})\dd s=0$ for $k\ge1$; so $\int_{-\pi}^\pi\cos(2ms)\,g(e^{is})\dd s=\pi g_{2m}$, and the left side of~\eqref{eq:diameter} is $-4\sum_mg_{2m}/(4m^2-1)$. For $-1<x<1$ we have $g(x)-g_1x=\sum_{k\ge2}g_kx^k$, and
\[
\sum_{k\ge2}|g_k|\int_{-1}^1|x|^{k-2}(1-x^2)\dd x=\sum_{k\ge2}\frac{4|g_k|}{k^2-1}<\infty .
\]
So the function on the right of~\eqref{eq:diameter} is integrable, the series can be integrated term by term, and $\int_{-1}^1x^{k-2}(1-x^2)\dd x$ is $\frac4{k^2-1}$ for even $k$ and $0$ for odd $k$.

\emph{The general case.} Let $f:=(1-z^2)g\in H^1$; on $\mathbb T$ we have $|1-e^{2is}|=2|\sin s|$, so $|\sin s|\,|g(e^{is})|=\frac12|f(e^{is})|$ is integrable. For $0<\varrho<1$ the function $g(\varrho z)$ belongs to $H^1$, and by the first case
\[
\int_{-\pi}^\pi\frac{|\sin s|}{1-\varrho^2e^{2is}}\,f(\varrho e^{is})\dd s=-\int_{-1}^1\Bigl(\frac{1-x^2}{1-\varrho^2x^2}\,f(\varrho x)-(1-x^2)\,\varrho g_1x\Bigr)\frac{\dd x}{x^2}.
\]
Let $\varrho\to1$. On the left, $|\sin s|/|1-\varrho^2e^{2is}|\le1/(2\varrho)$, because $|1-\varrho^2e^{2is}|^2=(1-\varrho^2)^2+4\varrho^2\sin^2s$; this factor converges to $|\sin s|/(1-e^{2is})$ for $s\notin\{0,\pm\pi\}$, and $f(\varrho\,\cdot)\to f$ in $L^1(\mathbb T)$; so the left side tends to the left side of~\eqref{eq:diameter}. On the right, by the inequality of Fej\'er and Riesz, $\int_{-1}^1|F(x)|\dd x\le\frac12\int_{-\pi}^\pi|F(e^{is})|\dd s$ for $F\in H^1$~\cite[Theorem~3.13]{Du70}; so $f$ is integrable on $(-1,1)$ and $\int_{-1}^1|f(\varrho x)-f(x)|\dd x\to0$. Since $0<(1-x^2)/(1-\varrho^2x^2)\le1$, with the limit $1$, the integrals over $\frac12\le|x|<1$ converge to those of $(f(x)-(1-x^2)g_1x)x^{-2}=(g(x)-g_1x)(1-x^2)x^{-2}$; and on $|x|\le\frac12$ the integrands are $(1-x^2)\sum_{k\ge2}g_k\varrho^kx^{k-2}$, which converge uniformly.
\end{proof}
\begin{lemma}[The linear term for a square integrable lift]\label{lem:linearterm}
Let $\phi$ be a real function on $(0,\pi)$ whose odd extension belongs to $L^2(\mathbb T)$, let $\phi=\sum_{k\ge1}\beta_k\sin k\theta$ be its sine series, $u=e^{i\phi}$, and for $0<r<1$ let $\varepsilon:=1-r^2$,
\[
Y_r(s):=\mathsf O(re^{is})\,\mathsf D(e^{is}),\qquad I_1(r):=\frac1\varepsilon\int_{-\pi}^\pi|\sin s|\operatorname{Re}\bigl(Y_r(s)-1\bigr)\dd s .
\]
\begin{enumerate}
\item[(a)] Suppose that $|\sin\theta|\,w_\phi^{1/2}$ is integrable on $\mathbb T$. Then the integral $I_1(r)$ converges absolutely for every $r\in(0,1)$, and
\begin{gather*}
I_1(r)\ \le\ 4\sum_{m\ge1}\frac{1-r^{2m}}{1-r^2}\,\frac{\beta_{2m}}{4m^2-1},\\
\text{and the right side tends to }\int_0^\pi\cos\theta\,\phi(\theta)\dd\theta\quad(r\to1).
\end{gather*}
\item[(b)] Suppose that $\mathcal Q_{\rm cl}[\phi]<\infty$. Then $G_s\in H^2_{\rm r}$ for almost every $s$, $\int_0^\pi\sin s\,\|G_s\|^2\dd s=2\,\mathcal Q_{\rm cl}[\phi]$, the function $(1-z^2)\mathsf O$ belongs to $H^2$, $\int_0^\pi\sin s\,w_\phi\dd s\le16+4\,\mathcal Q_{\rm cl}[\phi]$, so that $\phi\in\mathfrak W_1$, and for almost every $s\in(0,\pi)$, with $\zeta=e^{is}$,
\begin{equation}\label{eq:Ycolumn}
\begin{aligned}
Y_r(s)-1&{}=(1-r)\,\frac{\overline{u(s)}^{\,2}-r\zeta^2}{1-r^2\zeta^2}\\
&\quad{}-(1-r)\,\frac{1-r\zeta^2}{1-r^2\zeta^2}\;\overline{u(s)}\,G_s(r\zeta).
\end{aligned}
\end{equation}
Moreover
\[
\int_{-\pi}^\pi\operatorname{sgn}(s)\operatorname{Im}\Bigl(e^{is}\bigl(1+u(s)^2\bigr)\bigl(Y_r(s)-1\bigr)\Bigr)\dd s\ \longrightarrow\ 0\qquad(r\to1),
\]
and if $w_\phi$ is integrable on $\mathbb T$, then $\|Y_r-1\|_{L^1(\mathbb T)}\to0$.
\item[(c)] In the situation of \textup{(b)}, $\ \liminf_{r\to1}\bigl(\Lambda_r[\phi]+\frac{4r}{1-r^2}\bigr)\ge\mathcal S[\phi]$.
\end{enumerate}
\end{lemma}
\begin{proof}
(a) By the definition of the outer functions, $\mathsf D=\exp(-ih)$ with a function $h\in H^2$ whose boundary function has the real part $\phi$, and $h(0)=0$. Since $\operatorname{Re}(-i\beta_ke^{ik\theta})=\beta_k\sin k\theta$, we have $ih(z)=\sum_k\beta_kz^k=:\Omega(z)$, so $\mathsf O=e^{\Omega}$, and $\Omega$ is real on $(-1,1)$. The function $z\mapsto\mathsf O(rz)$ is bounded in the disc, and $(1-z^2)\mathsf D$ is an outer function with an integrable boundary function, so it belongs to $H^1$. Hence $g_r(z):=\mathsf O(rz)\mathsf D(z)-1=e^{\Omega(rz)-\Omega(z)}-1$ satisfies the hypotheses of Lemma~\ref{lem:diameter}, with $g_r(0)=0$ and $g_r'(0)=(r-1)\beta_1$, and its boundary function is $Y_r-1$. Let $d_r(x):=\Omega(rx)-\Omega(x)$ for $-1<x<1$. As $Y_r(-s)=\overline{Y_r(s)}$, Lemma~\ref{lem:diameter} gives
\[
\varepsilon\,I_1(r)=\int_{-\pi}^\pi|\sin s|\,g_r(e^{is})\dd s=-\int_{-1}^1\Bigl(e^{d_r(x)}-1-(r-1)\beta_1x\Bigr)\frac{1-x^2}{x^2}\dd x .
\]
Now $e^{d}-1\ge d$ for real $d$, and
\begin{gather*}
d_r(x)-(r-1)\beta_1x=\sum_{k\ge2}\beta_k(r^k-1)x^k,\\
\sum_{k\ge2}|\beta_k|\int_{-1}^1|x|^{k-2}(1-x^2)\dd x<\infty,
\end{gather*}
as in the proof of Lemma~\ref{lem:diameter}. Hence
\[
\varepsilon\,I_1(r)\ \le\ -\int_{-1}^1\sum_{k\ge2}\beta_k(r^k-1)x^{k-2}(1-x^2)\dd x=4\sum_{m\ge1}\frac{(1-r^{2m})\,\beta_{2m}}{4m^2-1}.
\]
Further $0\le(1-r^{2m})/(1-r^2)\le m$, with the limit $m$ as $r\to1$, and $\sum_mm|\beta_{2m}|/(4m^2-1)<\infty$ because $(\beta_k)\in\ell^2$; by dominated convergence the right side of (a) tends to $\sum_m\frac{4m\beta_{2m}}{4m^2-1}$, which is $\int_0^\pi\cos\theta\,\phi(\theta)\dd\theta$, because $\int_0^\pi\cos\theta\sin k\theta\dd\theta$ is $\frac{2k}{k^2-1}$ for even $k$ and $0$ for odd $k$.

(b) \emph{The columns.} Since $\mathcal Q_{\rm cl}[\phi]<\infty$, for almost every $s$ the boundary function of $G_s$ is square integrable, and $\mathsf D$ has a nontangential limit $\mathsf D(\zeta)\ne0$ at $\zeta=e^{is}$ that is equal to its boundary function there. For such $s$, by~\eqref{eq:GsEs} and the definition of $\Pi^0_s$,
\begin{equation}\label{eq:Aslift}
\begin{aligned}
(\zeta-z)(\overline\zeta-z)\,G_s(z)&{}=2\cos\phi(s)-2z\cos\bigl(s+\phi(s)\bigr)\\
&\quad{}-\frac{(1-z^2)\,\mathsf O(z)}{|\mathsf O(\zeta)|}\qquad(|z|<1).
\end{aligned}
\end{equation}
The function $\mathsf O=1/\mathsf D$ belongs to the Smirnov class, because $\mathsf D$ is outer, and $(\zeta-z)(\overline\zeta-z)$ is an outer polynomial; so $G_s$ belongs to the Smirnov class, and $G_s\in H^2$ by Smirnov's theorem~\cite[Chapter~2]{Du70}. Its Taylor coefficients are real, and $\|G_s\|^2=\frac1\pi\int_0^\pi|G_s(e^{it})|^2\dd t$, which gives the formula for $\mathcal Q_{\rm cl}[\phi]$. By~\eqref{eq:Aslift} for one such $s$, $(1-z^2)\mathsf O\in H^2$; its boundary function has the modulus $2|\sin\theta|\,w_\phi^{-1/2}$, so $\sin^2\theta/w_\phi$ is integrable. At $z=0$, \eqref{eq:Aslift} reads $G_s(0)=2\cos\phi(s)-w_\phi(s)^{1/2}$; so $w_\phi(s)^{1/2}\le2+\|G_s\|$ and $\int_0^\pi\sin s\,w_\phi\dd s\le2\int_0^\pi\sin s\,(4+\|G_s\|^2)\dd s=16+4\,\mathcal Q_{\rm cl}[\phi]$. Hence $\phi\in\mathfrak W_1$.

\emph{The identity.} Put $z=r\zeta$ in~\eqref{eq:Ghat}, so that $z-\zeta=-(1-r)\zeta$ and $\overline\zeta/(z-\overline\zeta)=-1/(1-r\zeta^2)$, and multiply by $\mathsf D(\zeta)$; as in the proof of Lemma~\ref{lem:integrand}(a), $\mathsf D(\zeta)\mathsf O(\zeta)=1$, $\mathsf D(\zeta)\mathsf O(\overline\zeta)=\overline{u(s)}^{\,2}$ and $\mathsf D(\zeta)|\mathsf O(\zeta)|=\overline{u(s)}$. This gives
\[
\overline{u(s)}\,G_s(r\zeta)=Y_r(s)\Bigl(1-\frac1{1-r}-\frac1{1-r\zeta^2}\Bigr)+\frac1{1-r}+\frac{\overline{u(s)}^{\,2}}{1-r\zeta^2},
\]
and the bracket is $-(1-r^2\zeta^2)/((1-r)(1-r\zeta^2))$. Solving for $Y_r(s)$ we get~\eqref{eq:Ycolumn}.

\emph{The convergence.} Let $\frac12\le r<1$. Since $|1-r\zeta^2|\le|1-r^2\zeta^2|+r(1-r)\le2|1-r^2\zeta^2|$, \eqref{eq:Ycolumn} gives
\begin{equation}\label{eq:Ybound}
\begin{aligned}
|Y_r(s)-1|&{}\le\ \frac{2(1-r)}{|1-r^2\zeta^2|}+2(1-r)\,|G_s(r\zeta)|\\
&{}\le\ \frac{2(1-r)}{|1-r^2\zeta^2|}+2(1-r)^{1/2}\,\|G_s\| .
\end{aligned}
\end{equation}
Here $(1-r)\int_0^\pi|1-r^2e^{2is}|^{-1}\dd s\to0$, because $|1-r^2e^{2is}|\ge\max(\varepsilon,r^2|\sin2s|)$. Let $0<\delta\le\frac12$, $\sigma_r:=\delta\,e^{-1/(1-r)}$, and $q(\delta):=\int_{(0,\delta)\cup(\pi-\delta,\pi)}\sin s\,\|G_s\|^2\dd s$, which tends to zero with $\delta$. By the Cauchy--Schwarz inequality,
\begin{align*}
(1-r)^{1/2}\int_\delta^{\pi-\delta}\|G_s\|\dd s&\le\Bigl(\frac{2\pi(1-r)\,\mathcal Q_{\rm cl}[\phi]}{\sin\delta}\Bigr)^{1/2},\\
(1-r)^{1/2}\int_{\sigma_r}^{\delta}\|G_s\|\dd s&\le\Bigl((1-r)\,q(\delta)\int_{\sigma_r}^\delta\frac{\dd s}{\sin s}\Bigr)^{1/2}\le\Bigl(\frac\pi2\,q(\delta)\Bigr)^{1/2},
\end{align*}
because $\sin s\ge\frac{2s}\pi$ on $(0,\frac\pi2)$ and $\log(\delta/\sigma_r)=1/(1-r)$; the interval $(\pi-\delta,\pi-\sigma_r)$ is treated in the same way. So by~\eqref{eq:Ybound}
\begin{equation}\label{eq:Ymiddle}
\limsup_{r\to1}\int_{\sigma_r\le|s|\le\pi-\sigma_r}|Y_r(s)-1|\dd s\ \le\ 8\,\Bigl(\frac\pi2\,q(\delta)\Bigr)^{1/2}.
\end{equation}
The function $W_r(s):=e^{is}(1+u(s)^2)(Y_r(s)-1)$ satisfies $W_r(-s)=\overline{W_r(s)}$ and $|W_r|\le2|Y_r-1|$, so $\operatorname{sgn}(s)\operatorname{Im}W_r(s)$ is even, and by~\eqref{eq:Ymiddle} it remains to consider $0<s<\sigma_r$ and $\pi-\sigma_r<s<\pi$. Since $(1+u^2)\overline u=2\cos\phi$, \eqref{eq:Ycolumn} gives
\[
W_r(s)=(1-r)\,\frac{e^{is}\bigl(1+u(s)^2\bigr)\bigl(\overline{u(s)}^{\,2}-r\zeta^2\bigr)}{1-r^2\zeta^2}-\frac{2(1-r)}r\,\cos\phi(s)\,\mathsf F_s(r\zeta)
\]
with the function $\mathsf F_s(z):=z\,(1-z^2/r)\,(1-z^2)^{-1}\,G_s(z)$.
The first term is at most $4(1-r)/|1-r^2\zeta^2|$ in modulus, and its integral tends to zero. The function $\mathsf F_s$ is analytic in the disc and has real Taylor coefficients, so $\operatorname{Im}\mathsf F_s(r)=0$ and $|\operatorname{Im}\mathsf F_s(re^{is})|\le rs\max_{|z|=r}|\mathsf F_s'(z)|$. For $|z|\le\frac{1+r}2$ we have $|z(1-z^2/r)|\le3$, $|1-z^2|\ge\frac{1-r}2$ and $|G_s(z)|\le\|G_s\|(\frac{1-r}2)^{-1/2}$, so $|\mathsf F_s(z)|\le9(1-r)^{-3/2}\|G_s\|$ there, and by Cauchy's estimate on the discs of radius $\frac{1-r}2$, $|\mathsf F_s'(z)|\le18(1-r)^{-5/2}\|G_s\|$ for $|z|=r$. Hence $|\operatorname{Im}(\frac{2(1-r)}r\cos\phi(s)\mathsf F_s(r\zeta))|\le36\,s\,(1-r)^{-3/2}\|G_s\|$, and
\[
\int_0^{\sigma_r}36\,s\,(1-r)^{-3/2}\|G_s\|\dd s\ \le\ 36\,(1-r)^{-3/2}\Bigl(\int_0^{\sigma_r}s\dd s\Bigr)^{1/2}\Bigl(\frac\pi2\,q(\delta)\Bigr)^{1/2},
\]
by the Cauchy--Schwarz inequality and $s\le\frac\pi2\sin s$; this is at most $36(1-r)^{-3/2}\sigma_r(\frac\pi2q(\delta))^{1/2}$, which tends to zero as $r\to1$, because $\sigma_r\le e^{-1/(1-r)}$. The interval $(\pi-\sigma_r,\pi)$ is treated in the same way, with $\operatorname{Im}\mathsf F_s(-r)=0$. Altogether the upper limit of $|\int_{-\pi}^\pi\operatorname{sgn}(s)\operatorname{Im}W_r(s)\dd s|$ is at most $16\,(\frac\pi2q(\delta))^{1/2}$ for every $\delta$, hence it is zero. Finally, if $w_\phi$ is integrable, then on $(0,\sigma_r)\cup(\pi-\sigma_r,\pi)$ we use $|Y_r-1|\le1+|Y_r|$ and $|\mathsf O(r\zeta)|\le\|(1-z^2)\mathsf O\|_{H^2}\,\varepsilon^{-3/2}$, so that
\[
\begin{aligned}
&\int_{(0,\sigma_r)\cup(\pi-\sigma_r,\pi)}|Y_r(s)-1|\dd s\\
&\qquad{}\le\ 2\sigma_r+\|(1-z^2)\mathsf O\|_{H^2}\,\varepsilon^{-3/2}\,(2\sigma_r)^{1/2}\Bigl(\int_0^\pi w_\phi\dd\theta\Bigr)^{1/2},
\end{aligned}
\]
which tends to zero as $r\to1$; with~\eqref{eq:Ymiddle} this gives $\|Y_r-1\|_{L^1(\mathbb T)}\to0$.

(c) By (b), $\phi\in\mathfrak W_1$, so $\Lambda_r[\phi]$ is defined (Lemma~\ref{lem:regular}(b)), and $|\sin\theta|\,w_\phi^{1/2}$ is integrable, so (a) applies. As in the proof of Lemma~\ref{lem:regularlimits}(b), $\operatorname{Im}(A_rY_r)=2\sin s\operatorname{Re}Y_r-(1-r)\operatorname{Im}(e^{is}(1+u^2)Y_r)$. Both terms are integrable against $\operatorname{sgn}(s)\dd s$: the first because $|\sin s|\,|\mathsf D(e^{is})|$ is integrable and $\mathsf O(r\,\cdot)$ is bounded, and the second because $(1+u(s)^2)\mathsf D(e^{is})=2\operatorname{Re}\mathsf D(e^{is})$ and $|\operatorname{Im}(e^{is}\mathsf O(re^{is}))|\le C_r|\sin s|$, the function $\mathsf O$ being real on $(-1,1)$. Since $\int_{-\pi}^\pi|\sin s|\dd s=4$, we get
\[
\Lambda_r[\phi]+\frac{4r}\varepsilon=-r\,I_1(r)+\frac r{2(1+r)}\int_{-\pi}^\pi\operatorname{sgn}(s)\operatorname{Im}\bigl(e^{is}(1+u(s)^2)\,Y_r(s)\bigr)\dd s .
\]
By (b) the last integral tends to $\int_{-\pi}^\pi\operatorname{sgn}(s)\operatorname{Im}(e^{is}+e^{is}u(s)^2)\dd s=4+2\int_0^\pi\sin(s+2\phi(s))\dd s$, and by (a), $\limsup_{r\to1}I_1(r)\le\int_0^\pi\cos\theta\,\phi\dd\theta$. Hence the lower limit of the left side is at least $-\int_0^\pi\cos\theta\,\phi\dd\theta+1+\frac12\int_0^\pi\sin(s+2\phi(s))\dd s=\mathcal S[\phi]$.
\end{proof}
\begin{theorem}[The exact formula for all square integrable lifts]\label{thm:exactFL1}
Let $\phi$ be a real function on $(0,\pi)$ whose odd extension belongs to $L^2(\mathbb T)$. Then, with values in $[0,\infty]$,
\begin{equation}\label{eq:exactFL1}
\mathcal Q_{\rm cl}[\phi]=\mathcal S[\phi]-\cstar+\mathcal D[\rho_\phi] ;
\end{equation}
and if these numbers are finite, then $\sin\theta\,w_\phi$ and $\sin^2\theta/w_\phi$ are integrable on $\mathbb T$, that is, $\phi\in\mathfrak W_1$. Consequently $F_{\rm cl}[\phi]:=\mathcal S[\phi]-\mathcal Q_{\rm cl}[\phi]=\cstar-\mathcal D[\rho_\phi]\le\cstar$, with equality if and only if $\phi=\Phi^*$ almost everywhere. If moreover $w_\phi$ is integrable on $\mathbb T$, $e^{i\phi}\in\mathcal U$ and~\eqref{eq:weightedv} holds, then $\mathcal Q_{\rm cl}[\phi]=\mathcal Q[e^{i\phi}]$.
\end{theorem}
\begin{proof}
\emph{Step 1: if $\mathcal D[\rho_\phi]<\infty$, then $\phi\in\mathfrak W_1$ and $\mathcal Q_{\rm cl}[\phi]\le\mathcal S[\phi]-\cstar+\mathcal D[\rho_\phi]$.} By~\eqref{eq:Dtheta} and Fubini's theorem there is $s_0\in(0,\pi)$ with $|\varrho(s_0)|<\infty$ such that $(\sin t)^{3/2}\sinh^2\frac{\varrho(t)-\varrho(s_0)}2\,(\cos t-\cos s_0)^{-2}$ is integrable on $(0,\pi)$. Since $(\cos t-\cos s_0)^2\le4$ and $4\sinh^2\frac x2\ge e^{|x|}-2$, the functions $(\sin t)^{3/2}e^{-\varrho(t)}=\sin^2t/w(t)$ and $(\sin t)^{3/2}e^{\varrho(t)}=\sin t\,w(t)$ are integrable; so $\phi\in\mathfrak W_1$. Let $\phi_j\in\mathfrak A\cap\mathfrak W$ be the functions of Lemma~\ref{lem:clamp}. By Theorem~\ref{thm:exactF}, $\mathcal Q_{\rm cl}[\phi_j]=\mathcal S[\phi_j]-\cstar+\mathcal D[\rho_{\phi_j}]$, where $\limsup_j\mathcal D[\rho_{\phi_j}]\le\mathcal D[\rho_\phi]$ and $\mathcal S[\phi_j]\to\mathcal S[\phi]$, because $\phi_j\to\phi$ in $L^1(0,\pi)$ and almost everywhere. By the formula for $G_s(e^{it})$ in the proof of Theorem~\ref{thm:equalloss}, which holds for every lift with a square integrable odd extension, the boundary values of the columns of $\phi_j$ converge to $G_s(e^{it})$ for almost every $(t,s)$, and Fatou's lemma gives $\mathcal Q_{\rm cl}[\phi]\le\liminf_j\mathcal Q_{\rm cl}[\phi_j]\le\mathcal S[\phi]-\cstar+\mathcal D[\rho_\phi]$.

\emph{Step 2: if $\mathcal Q_{\rm cl}[\phi]<\infty$, then $\mathcal Q_{\rm cl}[\phi]\ge\mathcal S[\phi]-\cstar+\mathcal D[\rho_\phi]$.} By Lemma~\ref{lem:linearterm}(b), $\phi\in\mathfrak W_1$, so Lemmas~\ref{lem:integrand} and~\ref{lem:regular} apply. For every $r\in(0,1)$ we have $\frac1{16\pi}\iint\chi_rQ\le\mathcal Q_{\rm cl}[\phi]<\infty$, hence $\iint\chi_r\mathfrak d<\infty$, and by~\eqref{eq:Jsplit}
\[
\begin{aligned}
\frac1{16\pi}\iint_{\mathbb T^2}\chi_r\,\mathfrak d\dd t\dd s&{}\le\ \mathcal Q_{\rm cl}[\phi]-\Bigl(U(r)-\frac{4r}{1-r^2}\Bigr)\\
&\quad{}-E_r[\phi]-\Bigl(\Lambda_r[\phi]+\frac{4r}{1-r^2}\Bigr).
\end{aligned}
\]
As $r\to1$ the left side increases to $\mathcal D[\rho_\phi]$, by Lemma~\ref{lem:integrand}(c) and monotone convergence; $U(r)-\frac{4r}{1-r^2}\to-\cstar$ by Lemma~\ref{lem:regularlimits}(a); $E_r[\phi]\to0$, because the bound for $E_r$ in the proof of Lemma~\ref{lem:regularlimits}(b) holds for every $\phi$; and the lower limit of the last bracket is at least $\mathcal S[\phi]$, by Lemma~\ref{lem:linearterm}(c). So $\mathcal D[\rho_\phi]\le\mathcal Q_{\rm cl}[\phi]+\cstar-\mathcal S[\phi]$.

\emph{Conclusion.} If $\mathcal D[\rho_\phi]<\infty$, then $\mathcal Q_{\rm cl}[\phi]<\infty$ by Step~1, and Steps~1 and~2 give~\eqref{eq:exactFL1}. If $\mathcal Q_{\rm cl}[\phi]<\infty$, then $\mathcal D[\rho_\phi]<\infty$ by Step~2, and we are in the first case. Otherwise both sides of~\eqref{eq:exactFL1} are infinite. If $F_{\rm cl}[\phi]=\cstar$, then $\mathcal D[\rho_\phi]=0$, and $\phi=\Phi^*$ as in the proof of Theorem~\ref{thm:exactF}. The last statement is Proposition~\ref{prop:columnsL1}(b).
\end{proof}
\begin{theorem}[The identity~\eqref{eq:noloss} for all lifts with an integrable weight]\label{thm:nolossL1}
Let $-1<\beta<-\frac12$, and let $\phi$ and $u=e^{i\phi}$ satisfy the hypotheses of Proposition~\ref{prop:columnsL1}: the odd extension of $\phi$ belongs to $L^2(\mathbb T)$, $w_\phi\in L^1(\mathbb T)$, $u\in\mathcal U$, and~\eqref{eq:weightedv} holds. Suppose that $\mathcal Q[u]<\infty$. Then $\sin^2\theta/w_\phi$ is integrable on $\mathbb T$, $\mathcal D[\rho_\phi]<\infty$, and
\begin{gather*}
\mathcal G_\beta[u]=\mathfrak L_\beta\bigl[u^2\bigr]+2\bigl(c(2+\beta)-F[\phi]\bigr),\\
F[\phi]=\mathcal S[\phi]-\mathcal Q[u]=\cstar-\mathcal D[\rho_\phi].
\end{gather*}
In particular $\mathcal G_{-3/4}[u]-\mathfrak L_{-3/4}[u^2]=2\,\mathcal D[\rho_\phi]\ge0$, with equality if and only if $\phi=\Phi^*$ almost everywhere. So the inequality~\eqref{eq:explicit} holds for every lift $\phi$ that satisfies the hypotheses of Proposition~\ref{prop:columnsL1}.
\end{theorem}
\begin{proof}
By Proposition~\ref{prop:columnsL1}(b), $\mathcal Q_{\rm cl}[\phi]=\mathcal Q[u]<\infty$, and by Theorem~\ref{thm:exactFL1}, $\phi\in\mathfrak W_1$ and $\mathcal D[\rho_\phi]=\mathcal Q[u]-\mathcal S[\phi]+\cstar<\infty$. Let $\phi_j\in\mathfrak A\cap\mathfrak W$ be the functions of Lemma~\ref{lem:clamp} and $u_j:=e^{i\phi_j}$. By Proposition~\ref{prop:columns} and Theorem~\ref{thm:exactF}, $\mathcal Q[u_j]=\mathcal Q_{\rm cl}[\phi_j]=\mathcal S[\phi_j]-\cstar+\mathcal D[\rho_{\phi_j}]$, which is bounded. So Theorem~\ref{thm:equalloss} applies; it gives the identity with $F[\phi]=\mathcal S[\phi]-\mathcal Q[u]$, and Theorem~\ref{thm:exactFL1} gives $F[\phi]=\cstar-\mathcal D[\rho_\phi]$. For $\beta=-\frac34$, $c(\frac54)=\cstar$. By Proposition~\ref{prop:columnsL1}(a),(b) the left side of~\eqref{eq:explicit} is $\mathcal G_{-3/4}[u]$; it is infinite if $\mathcal Q[u]=\infty$, and otherwise it exceeds the right side by $2\,\mathcal D[\rho_\phi]$.
\end{proof}
\begin{theorem}[The structure of the limit phases]\label{thm:structure}
Let $\mathbf y_n$, $\mathcal N'$, $v$ and $u$ be as in Theorem~\ref{thm:comparison}, and $\tau_*=\liminf_{n\in\mathcal N'}nR_n$.
\begin{enumerate}
\item[(b)] There is a function $N\in H^2_{\rm r}$ with
\begin{equation}\label{eq:Nprop}
\begin{gathered}
N(0)=1,\qquad\frac1{2\pi}\int_{-\pi}^\pi\frac{|N(e^{i\theta})|^2}{|\sin\theta|}\dd\theta\ \le\ \frac8{\pi\,\mathsf k(\tau_*)},\\
v=-z^2\,\frac{\overline N}N\quad\text{almost everywhere on }\mathbb T ;
\end{gathered}
\end{equation}
and $N=\overline u\,e\,(1-z^2)$ on the upper half of $\mathbb T$ with a real function $e$ such that $\int_0^\pi\sin\theta\,e^2\dd\nu\le2/(\pi\,\mathsf k(\tau_*))$.
\end{enumerate}
\end{theorem}
\begin{proof}
(b) Let $X$ be the space of the functions $G=(1-z^2)E$ with $E\in H^2_{\rm r}$, and $LG:=S^{-1/2}T^*G=\operatorname{Re}(\overline uG)/(\sin\theta)^{1/2}$ for $G\in X$. Then $LG\in H$, because $|G|^2/\sin\theta=4\sin\theta\,|E|^2$ on the upper half of $\mathbb T$, and by Theorem~\ref{thm:twobounds}(c), $\frac2\pi\|LG\|^2=\mathfrak Q_v(G)\ge\mathsf k(\tau_*)\|G\|^2$. So $LG\mapsto G(0)$ is a well defined linear functional on $L(X)$ with $|G(0)|\le\|G\|\le(\frac2{\pi\mathsf k(\tau_*)})^{1/2}\|LG\|$, and by the Riesz representation theorem there is $f\in H$ with $\|f\|^2\le2/(\pi\mathsf k(\tau_*))$ and $G(0)=\langle LG,f\rangle$ for all $G\in X$. Let $e:=f/(\sin\theta)^{1/2}$, extended to an even function on $\mathbb T$, and $N:=\overline u\,e\,(1-z^2)$ on $\mathbb T$. Then $N(e^{-i\theta})=\overline{N(e^{i\theta})}$, $|N|=2|\sin\theta|\,|e|$, and $\frac1{2\pi}\int_{-\pi}^\pi|N|^2/|\sin\theta|\dd\theta=4\int_0^\pi\sin\theta\,e^2\dd\nu=4\|f\|^2$; in particular $N\in L^2(\mathbb T)$. For every polynomial $E$ with real coefficients and $G=(1-z^2)E$,
\[
E(0)=G(0)=\int_0^\pi\operatorname{Re}\bigl(\overline u\,(1-z^2)E\bigr)\,e\dd\nu=\frac1{2\pi}\int_{-\pi}^\pi N(e^{i\theta})\,E(e^{i\theta})\dd\theta .
\]
For $E=z^k$ this says that the Fourier coefficients of $N$ with the indices $-k$, $k\ge1$, vanish, and that the coefficient with the index $0$ is $1$. So $N\in H^2$, $N(0)=1$, and the Taylor coefficients of $N$ are real. As $N$ is not the zero function, $e\ne0$ almost everywhere, and on the upper half of $\mathbb T$ we get $\overline N/N=u^2(1-\overline z^{\,2})/(1-z^2)=-\overline z^{\,2}v$.
\end{proof}

For a system $\mathbf y$ of $n$ nodes with the fundamental polynomials $\ell_k$, the node polynomial $\omega_{\mathbf y}$, the numbers $\lambda_k=\lambda_n(y_k)$ and the normalized kernel matrix $\mathsf C_{\mathbf y}$, let
\begin{equation}\label{eq:Cn}
C(\mathbf y):=\sum_{k=1}^n\frac{\langle\ell_k,\mathsf p_{n-1}\rangle^2}{\lambda_k}=\frac1{\gamma_{n-1}^2}\sum_{k=1}^n\frac1{\lambda_k\,\omega_{\mathbf y}'(y_k)^2},
\end{equation}
where $\mathsf p_{n-1}$ is the orthonormal Legendre polynomial of degree $n-1$, as in Section~\ref{subsec:winding}, and $\gamma_{n-1}$ is its leading coefficient; the two expressions agree because $\ell_k$ has the leading coefficient $1/\omega_{\mathbf y}'(y_k)$.

\subsection{The outer function of a sequence of node systems, and the proof of Theorem~\ref{conj:optimal}}\label{subsec:canonical}

In this section we prove Theorem~\ref{conj:optimal}. The proof works with the columns of the kernel matrices themselves. By Lemma~\ref{lem:remainders} and Proposition~\ref{prop:relenergy}(c),
\begin{gather*}
R(\mathbf y)=\sum_k\|r_k\|^2,\qquad D(\mathbf y;\mathbf z)=\sum_k\|\mathfrak d_k\|^2,\\
r_k=\ell_k-\lambda_kK_n(\cdot,y_k),\quad\mathfrak d_k=H_{\mathbf z}(\cdot,y_k)-\ell_k ,
\end{gather*}
are sums of squares of norms of polynomials of degree less than $n$, one for each node. Dropping the nodes outside the bulk only decreases these sums; the polynomials are not changed. For each node the two polynomials are explicit up to the node polynomial $\omega_{\mathbf y}$: by the Christoffel--Darboux formula and by~\eqref{eq:Hgegenbauer}, $(x-y_k)r_k$ and $(x-y_k)\mathfrak d_k$ are linear combinations of two fixed polynomials, with coefficients that are values at $y_k$, minus $\omega_{\mathbf y}/\omega_{\mathbf y}'(y_k)$. In terms of the Legendre coefficients read from the highest degree downwards, the multiplication by $x-y_k$ becomes, up to $O(n^{-2})$, the multiplication of the generating polynomial by $\frac12(\zeta-z)(\overline\zeta-z)$, $\zeta=e^{i\theta_k}$; so these identities are the closed forms~\eqref{eq:GsEs}, in which the function $(1-z^2)\mathsf O$ is replaced by the polynomial $\Omega_n$ formed with the Legendre coefficients of $\omega_{\mathbf y}$ (Lemma~\ref{lem:nodecolumns}). The polynomials $\Omega_n$ are bounded in $H^2$ and, up to errors that tend to zero in the disc, they are the quotients $\gamma_n\omega_{\mathbf y}(X)/\mathsf p_n(X)$ at the points $X=\frac12(z+z^{-1})$ outside $[-1,1]$, which have no zeros (Lemma~\ref{lem:reversal}). So along a subsequence they converge to a function $\Omega\in H^2$ without zeros in the disc, and with the function $N$ of Theorem~\ref{thm:structure} one sees that $\Omega$ is outer. Hence $\Omega=(1-z^2)\mathsf O$ for the outer function $\mathsf O$ of a lift $\phi$ of the limit phase, the scaled columns converge weakly to the closed forms~\eqref{eq:GsEs} of this lift, whether or not its weight is integrable, and $\liminf n(D+R)$ is at least the sum of the two double integrals~\eqref{eq:closedform} (Theorem~\ref{thm:canonical}). By Theorem~\ref{thm:exactFL1}, which holds for every lift with a square integrable odd extension, and by the approximation argument of Theorem~\ref{thm:equalloss}, this sum is $\mathfrak L_\beta[v]+2(c(2+\beta)-\cstar+\mathcal D[\rho_\phi])$ (Proposition~\ref{prop:closedsum}). With the deficit formula~\eqref{eq:deficitformula} this gives $\limsup n(2-I(\mathbf y_n))\le\cstar-\mathcal D[\rho_\phi]\le\cstar$ for every sequence of node systems with bounded $nR$, which is Theorem~\ref{conj:optimal} (Theorem~\ref{thm:optimal}).

\emph{Notation.} As in Section~\ref{subsec:winding}, $\mathsf p_j$ are the orthonormal Legendre polynomials, with the leading coefficients $\gamma_j$, and $\|\cdot\|$, $\langle\cdot,\cdot\rangle$ are the norm and the inner product of $L^2(-1,1)$ for polynomials. The recurrence is $x\,\mathsf p_j=a_{j+1}\mathsf p_{j+1}+a_j\mathsf p_{j-1}$ with $a_j:=j/\sqrt{4j^2-1}=\gamma_{j-1}/\gamma_j$ for $j\ge1$ and $a_0:=0$; so $\frac12<a_j\le3^{-1/2}$ for $j\ge1$, and $a_j\to\frac12$. For a polynomial $q$ of degree at most $m$ let
\begin{equation}\label{eq:rev}
\operatorname{Rev}_mq\,(z):=\sum_{a=0}^m\langle q,\mathsf p_{m-a}\rangle\,z^a ;
\end{equation}
this is a polynomial with real coefficients, and $\|\operatorname{Rev}_mq\|=\|q\|$, where on the left $\|\cdot\|$ is the norm of $H^2_{\rm r}$. For $z$ in the open unit disc, $z\ne0$, let $X=X(z):=\frac12(z+z^{-1})$; then $X\notin[-1,1]$. For a system $\mathbf y$ of $n$ nodes with the node polynomial $\omega_{\mathbf y}$ let
\begin{equation}\label{eq:Omegan}
\Omega_{\mathbf y}:=\gamma_n\operatorname{Rev}_n\omega_{\mathbf y},\qquad\text{so that}\quad\Omega_{\mathbf y}(0)=1,\quad\|\Omega_{\mathbf y}\|=\gamma_n\|\omega_{\mathbf y}\| .
\end{equation}
For $-1<\beta<-\frac12$ we use the notation of Sections~\ref{subsec:relenergy}--\ref{subsec:muckenhoupt}: $\mathbf z_n=Z_n(\beta,\beta)$, the orthonormal polynomials $p_n$ of the weight $W=(1-x^2)^\beta$, the polynomials $\mathfrak N_n$, the numbers $N_\beta$, $\mu_k$, $m_k$, $m_0$, $\sigma=\beta+1$, and the functions $\mathsf A=(1-z^2)^{-\sigma}$, $\mathsf b$, $\mathsf B=\mathsf A\mathsf b$, $\Pi_s$, $G_s$, $E_s$ and $N_s$ of~\eqref{eq:GsEs} and~\eqref{eq:Ns}. For a real function $\phi$ on $(0,\pi)$ whose odd extension belongs to $L^2(\mathbb T)$, $\mathsf O=\exp(i\phi-\mathcal C\phi)$ and $\mathsf D=1/\mathsf O$ are the outer functions of Section~\ref{subsec:integrable}, $\mathcal Q_{\rm cl}[\phi]$ is the first double integral in~\eqref{eq:closedform}, and
\begin{equation}\label{eq:Ecl}
\begin{aligned}
\mathcal E_{\rm cl}[\phi]&{}:=\frac1{2\pi}\int_0^\pi\!\!\int_0^\pi\bigl|E_s(e^{it})\bigr|^2\dd t\dd s\\
&{}=\frac1{2\pi}\int_0^\pi\!\!\int_0^\pi\sin s\,\bigl|G_s(e^{it})+N_s(e^{it})\bigr|^2\dd t\dd s\ \in[0,\infty]
\end{aligned}
\end{equation}
is the second one, formed with the boundary values.

\begin{lemma}[Legendre coefficients and exterior values]\label{lem:reversal}\hfill
\begin{enumerate}
\item[(a)] For $n\ge0$ and $0<|z|<1$,
\begin{gather*}
z^n\,\mathsf p_n(X)=\kappa_n\,\Xi_n(z),\qquad\kappa_n:=(n+\tfrac12)^{1/2}c_n,\\
c_k:=\binom{2k}k4^{-k},\quad\Xi_n(z):=\sum_{k=0}^nc_k\,\frac{c_{n-k}}{c_n}\,z^{2k}.
\end{gather*}
The polynomials $\Xi_n$ have no zeros in the open unit disc, $\Xi_n(0)=1$, $\Xi_n(z)\to(1-z^2)^{-1/2}$ uniformly on compact subsets of the disc, $\pi^{-1/2}\le\kappa_n\le1$, and $\kappa_n\to\pi^{-1/2}$.
\item[(b)] For every $\rho\in(0,1)$ there are numbers $\epsilon_n(\rho)\to0$ such that for all $n\ge1$ and all polynomials $q$ of degree at most $n$
\[
\sup_{|z|\le\rho}\Bigl|\operatorname{Rev}_nq\,(z)-\frac{q(X)}{\mathsf p_n(X)}\Bigr|\ \le\ \epsilon_n(\rho)\,\|q\| ;
\]
here $q(X)/\mathsf p_n(X)=z^nq(X)/(\kappa_n\Xi_n(z))$ is analytic in the open unit disc.
\item[(c)] For every system $\mathbf y$ of $n$ nodes in $[-1,1]$ the function $\gamma_n\,\omega_{\mathbf y}(X)/\mathsf p_n(X)$ is analytic and has no zeros in the open unit disc, and its value at $z=0$ is $1$.
\end{enumerate}
\end{lemma}
\begin{proof}
(a) By the generating function of the Legendre polynomials, $\sum_nP_n(x)w^n=(1-2xw+w^2)^{-1/2}$, and $1-2Xw+w^2=(1-wz)(1-w/z)$; with $(1-t)^{-1/2}=\sum_kc_kt^k$ the coefficient of $w^n$ is $P_n(X)=\sum_{j+k=n}c_jc_kz^{j-k}=z^{-n}\sum_{k=0}^nc_kc_{n-k}z^{2k}$, and $\mathsf p_n=(n+\frac12)^{1/2}P_n$. The zeros of $\mathsf p_n$ lie in $(-1,1)$, and $X(z)\in[-1,1]$ only for $|z|=1$; so $\Xi_n$ has no zeros in the disc. We have $1/(\pi(k+\frac12))\le c_k^2\le1/(\pi k)$ for $k\ge1$ and $c_0=1$, and $c_k$ decreases. Hence $\kappa_n^2\ge\frac1\pi$, $\kappa_n^2\le(n+\frac12)/(\pi n)\le1$ for $n\ge1$, $\kappa_0^2=\frac12$, and $1\le c_{n-k}/c_n\le(\pi(n+\frac12))^{1/2}c_{n-k}\le2(k+1)^{1/2}$ for $0\le k\le n$: for $k<n$ because $(n+\frac12)/(n-k)\le1+k+\frac12$, and for $k=n$ because $\pi(n+\frac12)\le4(n+1)$. So $|\Xi_n(z)|\le2\sum_k(k+1)^{1/2}|z|^{2k}$, each coefficient $c_kc_{n-k}/c_n$ tends to $c_k$, and by dominated convergence $\Xi_n\to\sum_kc_kz^{2k}=(1-z^2)^{-1/2}$ uniformly on $|z|\le\rho$, for every $\rho<1$.

(b) Let $\hat q_j:=\langle q,\mathsf p_j\rangle$, so that $q=\sum_{a=0}^n\hat q_{n-a}\mathsf p_{n-a}$. By (a), $z^nq(X)$ is the sum of the terms $\hat q_{n-a}z^a\cdot z^{n-a}\mathsf p_{n-a}(X)=\hat q_{n-a}z^a\,\kappa_{n-a}\Xi_{n-a}(z)$, so
\[
\frac{q(X)}{\mathsf p_n(X)}-\operatorname{Rev}_nq\,(z)=\sum_{a=0}^n\hat q_{n-a}\,z^a\Bigl(\frac{\kappa_{n-a}\,\Xi_{n-a}(z)}{\kappa_n\,\Xi_n(z)}-1\Bigr).
\]
Let $b_{n,a}$ be the supremum of the modulus of the bracket over $|z|\le\rho$, for $0\le a\le n$. By (a) the functions $\Xi_m$ are bounded on $|z|\le\rho$ uniformly in $m$; they are bounded away from zero there uniformly in $m$, because they have no zeros and converge uniformly to a function without zeros; and $\frac1{\sqrt\pi}\le\kappa_m\le1$. So $b_{n,a}\le M_\rho$ for all $n$ and $a$, and $b_{n,a}\to0$ as $n\to\infty$ for every fixed $a$. By the Cauchy--Schwarz inequality the left side is at most $\|q\|\,\epsilon_n(\rho)$ with $\epsilon_n(\rho)^2:=\sum_{a=0}^n\rho^{2a}b_{n,a}^2$, which tends to zero by dominated convergence.

(c) $z^n\omega_{\mathbf y}(X)=2^{-n}\prod_k(1-2y_kz+z^2)$ is a polynomial whose zeros $e^{\pm i\theta_k}$ lie on the unit circle, and $\kappa_n\Xi_n$ has no zeros in the disc, by (a). At $z=0$ the quotient is the quotient of the leading coefficients of $\gamma_n\omega_{\mathbf y}$ and $\mathsf p_n$.
\end{proof}
\begin{lemma}[The two polynomials of the reference system]\label{lem:refrev}
Let $-1<\beta<-\frac12$ and $K_n:=\gamma_n(W)/\gamma_n$, the quotient of the leading coefficients of $p_n$ and $\mathsf p_n$. Then $0<K_n\le1$, $\|p_n\|\le1$, $\sup_n\|\mathfrak N_n\|<\infty$, and
\[
\operatorname{Rev}_np_n-K_n\,(1-z^2)\mathsf A\ \longrightarrow\ 0,\qquad\operatorname{Rev}_n\mathfrak N_n-\frac{\pi K_n}{4^\sigma}\,(1-z^2)\mathsf B\ \longrightarrow\ 0
\]
uniformly on compact subsets of the open unit disc.
\end{lemma}
\begin{proof}
Since $W\ge1$ on $(-1,1)$, $\|p_n\|^2\le\int p_n^2W=1$, and $\gamma_n(W)^{-2}=\min\int q^2W\ge\min\int q^2=\gamma_n^{-2}$, the minima being taken over the monic polynomials of degree $n$. By the proof of Proposition~\ref{prop:relenergy}(d), $\mathfrak N_n=p_n\mathfrak M$ with $\mathfrak M(x)=\sum_j\mu_j(1-z_j^2)/(x-z_j)$; so $\mathfrak N_n$ is a polynomial of degree less than $n$ with $\mathfrak N_n(z_k)=\mu_k(1-z_k^2)p_n'(z_k)$. By Lemma~\ref{lem:opconc}, Lemma~\ref{lem:amplitude}(b),(d) and $\sum_k\mu_k=m_0$,
\[
\|\mathfrak N_n\|^2\le\sum_km_k\,\mathfrak N_n(z_k)^2=2N_\beta\sum_km_k\,\mu_k\,(1-z_k^2)\le2N_\beta\,m_0\Bigl(\frac\pi n+\frac C{n^2}\Bigr),
\]
which is bounded. The polynomial $p_n$ is a constant multiple of the ultraspherical polynomial $P_n^{(\lambda)}$ with $\lambda=\beta+\frac12\in(-\frac12,0)$, which is defined by $\sum_nP_n^{(\lambda)}(x)w^n=(1-2xw+w^2)^{-\lambda}$~\cite[(4.7.23)]{Sz}. As in the proof of Lemma~\ref{lem:reversal}(a), $z^nP_n^{(\lambda)}(X)=\sum_{k=0}^nc^\lambda_kc^\lambda_{n-k}z^{2k}$ with $(1-t)^{-\lambda}=\sum_kc^\lambda_kt^k$, where $c^\lambda_k=\lambda(\lambda+1)\cdots(\lambda+k-1)/k!\ne0$ and $|c^\lambda_{k-1}/c^\lambda_k|=k/(k-1+\lambda)$ for $k\ge2$; so $|c^\lambda_{n-k}/c^\lambda_n|\le C_\lambda(k+1)^{1-\lambda}$ for $0\le k\le n$, each of these quotients tends to $1$ as $n\to\infty$, and by dominated convergence $z^nP_n^{(\lambda)}(X)/c^\lambda_n\to(1-z^2)^{-\lambda}$ uniformly on compact subsets of the disc. The quotient $p_n(X)/\mathsf p_n(X)$ is analytic in the disc, with the value $K_n$ at $z=0$; hence, by Lemma~\ref{lem:reversal}(a),
\[
\begin{aligned}
\frac{p_n(X)}{\mathsf p_n(X)}&{}=K_n\,\frac{z^nP_n^{(\lambda)}(X)/c^\lambda_n}{\Xi_n(z)}=K_n\bigl((1-z^2)^{\frac12-\lambda}+o(1)\bigr)\\
&{}=K_n\bigl((1-z^2)\mathsf A+o(1)\bigr)
\end{aligned}
\]
uniformly on compact subsets, because $\frac12-\lambda=-\beta=1-\sigma$. With Lemma~\ref{lem:reversal}(b) for $q=p_n$ this is the first statement. For the second, $\mathfrak N_n(X)/\mathsf p_n(X)=\mathfrak M(X)\,p_n(X)/\mathsf p_n(X)$, and $\mathfrak M(X)=\sum_j\mu_jf_X(z_j)$ is the Gauss quadrature sum of the function $f_X(t):=(1-t^2)/(X-t)$ for the weight $W$. For $0<\rho_1\le|z|\le\rho<1$ these functions form a compact subset of $C[-1,1]$, and the quadrature sums converge for every continuous function and are bounded by $m_0$ times its maximum; so $\mathfrak M(X)\to\int_{-1}^1(1-t^2)^{\sigma}(X-t)^{-1}\dd t$ uniformly on this annulus. With $t=\cos\vartheta$ and $(X-\cos\vartheta)^{-1}=2z/(1-2z\cos\vartheta+z^2)=\frac2{\sin\vartheta}\sum_{k\ge1}z^k\sin k\vartheta$ the integral is $2\sum_kz^k\int_0^\pi\sin^{2\sigma}\vartheta\,\sin k\vartheta\dd\vartheta=\pi4^{-\sigma}\mathsf b(z)$. The functions $\mathfrak M(X(z))=\sum_j\mu_j(1-z_j^2)\,2z/(1-2z_jz+z^2)$ are analytic in the disc, so by the maximum principle the convergence is uniform on $|z|\le\rho$. Since $\|\mathfrak N_n\|$ is bounded, Lemma~\ref{lem:reversal}(b) for $q=\mathfrak N_n$ gives the second statement.
\end{proof}
\begin{lemma}[The columns of a node system]\label{lem:nodecolumns}
Let $\mathbf y$ be a system of $n$ nodes $y_k=\cos\theta_k$, $\lambda_k=\lambda_n(y_k)$, $w_k=n\lambda_k$, $r_k=\ell_k-\lambda_kK_n(\cdot,y_k)$, let $\sigma_k\in\{\pm1\}$, $u_k:=\sigma_ke^{i\chi(\theta_k)}$, and
\[
G^{(n)}_k:=-\sigma_k\Bigl(\frac{2n}{\lambda_k}\Bigr)^{1/2}\operatorname{Rev}_{n-1}r_k,\qquad d_k:=\sigma_k\Bigl(\frac{2n}{\lambda_k}\Bigr)^{1/2}\frac1{\gamma_{n-1}\,\omega_{\mathbf y}'(y_k)} .
\]
Let $g_{k,a}$ be the Taylor coefficients of $G^{(n)}_k$, with $g_{k,a}:=0$ for $a<0$ and for $a\ge n$, and $\Omega_{n,a}$ those of $\Omega_{\mathbf y}$.
\begin{enumerate}
\item[(a)] $nR(\mathbf y)=\frac1{2n}\sum_kw_k\|G^{(n)}_k\|^2$, and for $0\le a\le n$ and all $k$
\begin{equation}\label{eq:colR}
\begin{aligned}
&\frac{a_{n-a}}{a_n}\,g_{k,a}-\frac{y_k}{a_n}\,g_{k,a-1}+\frac{a_{n-a+1}}{a_n}\,g_{k,a-2}\\
&\qquad{}=2\bigl(1-\tfrac1{2n}\bigr)^{\frac12}\operatorname{Re}u_k\;\delta_{a0}\\
&\qquad{}-2\bigl(1+\tfrac1{2n}\bigr)^{\frac12}\operatorname{Re}\bigl(e^{i\theta_k}u_k\bigr)\,\delta_{a1}-d_k\,\Omega_{n,a} .
\end{aligned}
\end{equation}
Moreover $|d_k|\,\|\Omega_{\mathbf y}\|\le4+4\|G^{(n)}_k\|$ and $|d_k|\le2+\|G^{(n)}_k\|$.
\item[(b)] Let $-1<\beta<-\frac12$, $\mathbf z=Z_n(\beta,\beta)$, $\mathfrak d_k:=H_{\mathbf z}(\cdot,y_k)-\ell_k$, and
\begin{gather*}
F^{(n)}_k:=\sigma_k\Bigl(\frac{2n}{\lambda_k}\Bigr)^{1/2}\operatorname{Rev}_{n-1}\mathfrak d_k,\\
\alpha_k:=\sigma_k\Bigl(\frac{2n}{\lambda_k}\Bigr)^{1/2}\frac{\mathfrak N_n(y_k)}{2a_nN_\beta},\qquad\beta_k:=\sigma_k\Bigl(\frac{2n}{\lambda_k}\Bigr)^{1/2}\frac{p_n(y_k)}{2a_nN_\beta},
\end{gather*}
with the Taylor coefficients $f_{k,a}$ of $F^{(n)}_k$. Then $nD(\mathbf y;\mathbf z)=\frac1{2n}\sum_kw_k\|F^{(n)}_k\|^2$, and for $0\le a\le n$ and all $k$
\begin{equation}\label{eq:colD}
\begin{aligned}
&\frac{a_{n-a}}{a_n}\,f_{k,a}-\frac{y_k}{a_n}\,f_{k,a-1}+\frac{a_{n-a+1}}{a_n}\,f_{k,a-2}\\
&\qquad{}=\alpha_k\,\bigl[\operatorname{Rev}_np_n\bigr]_a-\beta_k\,\bigl[\operatorname{Rev}_n\mathfrak N_n\bigr]_a-d_k\,\Omega_{n,a},
\end{aligned}
\end{equation}
where $[\,\cdot\,]_a$ denotes the coefficient of $z^a$.
\end{enumerate}
\end{lemma}
\begin{proof}
\emph{The multiplication by $x-y$.} Let $q$ be a polynomial of degree less than $n$, $\hat q_j=\langle q,\mathsf p_j\rangle$, and $g_b:=\hat q_{n-1-b}$ the coefficients of $\operatorname{Rev}_{n-1}q$, with $g_b:=0$ for $b<0$ and $b\ge n$. By the recurrence, $\langle(x-y)q,\mathsf p_{n-a}\rangle=a_{n-a+1}\hat q_{n-a+1}+a_{n-a}\hat q_{n-a-1}-y\,\hat q_{n-a}$ for $0\le a\le n$, that is,
\begin{equation}\label{eq:revshift}
\begin{gathered}
\bigl[\operatorname{Rev}_n\bigl((x-y)q\bigr)\bigr]_a=a_{n-a}\,g_a-y\,g_{a-1}+a_{n-a+1}\,g_{a-2}\\
(0\le a\le n).
\end{gathered}
\end{equation}

(a) We have $R(\mathbf y)=\sum_k\|r_k\|^2$ by Lemma~\ref{lem:remainders}(a), and $\|G^{(n)}_k\|^2=2n\|r_k\|^2/\lambda_k$. So $nR(\mathbf y)=\sum_kw_k\|r_k\|^2/\lambda_k$ is the first formula. By the Christoffel--Darboux formula,
\[
(x-y)K_n(x,y)=a_n\bigl(\mathsf p_n(x)\mathsf p_{n-1}(y)-\mathsf p_{n-1}(x)\mathsf p_n(y)\bigr),
\]
and $(x-y_k)\ell_k=\omega_{\mathbf y}/\omega_{\mathbf y}'(y_k)$. Hence
\begin{equation}\label{eq:cdR}
\begin{aligned}
-\frac{\sigma_k}{a_n}\Bigl(\frac{2n}{\lambda_k}\Bigr)^{1/2}(x-y_k)\,r_k(x)&{}=\sigma_k(2w_k)^{1/2}\bigl(\mathsf p_{n-1}(y_k)\,\mathsf p_n(x)\\
&\quad{}-\mathsf p_n(y_k)\,\mathsf p_{n-1}(x)\bigr)-d_k\,\gamma_n\,\omega_{\mathbf y}(x),
\end{aligned}
\end{equation}
because $(2n\lambda_k)^{1/2}=(2w_k)^{1/2}$ and $a_n\gamma_n=\gamma_{n-1}$. We apply $\operatorname{Rev}_n$. On the left we get the left side of~\eqref{eq:colR}, by~\eqref{eq:revshift} for $q=r_k$. On the right, $\operatorname{Rev}_n\mathsf p_n=1$, $\operatorname{Rev}_n\mathsf p_{n-1}=z$ and $\gamma_n\operatorname{Rev}_n\omega_{\mathbf y}=\Omega_{\mathbf y}$. By Proposition~\ref{prop:prufer}, as in the proof of Lemma~\ref{lem:pruferhigh}, $(\frac{nw}2)^{1/2}P_{n-1}(\cos\theta)=\cos\chi(\theta)$ and $(\frac{nw}2)^{1/2}P_n(\cos\theta)=\cos(\chi(\theta)+\theta)$ for $0\le\theta\le\pi$, with $w=n\lambda_n(\cos\theta)$; so $(2w_k)^{1/2}\mathsf p_{n-1}(y_k)=2(1-\frac1{2n})^{1/2}\cos\chi(\theta_k)$ and $(2w_k)^{1/2}\mathsf p_n(y_k)=2(1+\frac1{2n})^{1/2}\cos(\chi(\theta_k)+\theta_k)$, and $\sigma_k\cos\chi(\theta_k)=\operatorname{Re}u_k$, $\sigma_k\cos(\chi(\theta_k)+\theta_k)=\operatorname{Re}(e^{i\theta_k}u_k)$. This gives~\eqref{eq:colR}. For $a=0$ it reads $g_{k,0}=2(1-\frac1{2n})^{1/2}\operatorname{Re}u_k-d_k$, so $|d_k|\le2+\|G^{(n)}_k\|$. In~\eqref{eq:cdR} the first term on the right has the norm $2((1-\frac1{2n})\cos^2\chi+(1+\frac1{2n})\cos^2(\chi+\theta_k))^{1/2}\le4$, and the left side has a norm of at most $\frac2{a_n}\|G^{(n)}_k\|\le4\|G^{(n)}_k\|$, because $|x-y_k|\le2$; with $\|\gamma_n\omega_{\mathbf y}\|=\|\Omega_{\mathbf y}\|$ this is the bound for $|d_k|\,\|\Omega_{\mathbf y}\|$.

(b) By~\eqref{eq:Dkernel}, $D(\mathbf y;\mathbf z)=\sum_k\|\mathfrak d_k\|^2$, which gives the first formula as in (a). By~\eqref{eq:Hgegenbauer}, $2N_\beta\,(x-t)\,H_{\mathbf z}(x,t)=\mathfrak N_n(t)\,p_n(x)-p_n(t)\,\mathfrak N_n(x)$; both sides are polynomials in $x$, so this holds for all real $x$ and $t$. With $t=y_k$,
\[
\frac{\sigma_k}{a_n}\Bigl(\frac{2n}{\lambda_k}\Bigr)^{1/2}(x-y_k)\,\mathfrak d_k(x)=\alpha_k\,p_n(x)-\beta_k\,\mathfrak N_n(x)-d_k\,\gamma_n\,\omega_{\mathbf y}(x),
\]
and~\eqref{eq:colD} follows from~\eqref{eq:revshift} for $q=\mathfrak d_k$.
\end{proof}

The identities~\eqref{eq:colR} and~\eqref{eq:colD} are the closed forms of Proposition~\ref{prop:columns} at the level of the nodes: if the recurrence coefficients are replaced by their limit $\frac12$, the left sides are the coefficients of $(\zeta-z)(\overline\zeta-z)G^{(n)}_k$ and of $(\zeta-z)(\overline\zeta-z)F^{(n)}_k$ with $\zeta=e^{i\theta_k}$, and by~\eqref{eq:Aslift} and~\eqref{eq:GsEs} the closed forms satisfy
\begin{equation}\label{eq:closedcolumns}
\begin{aligned}
(\zeta-z)(\overline\zeta-z)\,G_s(z)&=2\cos\phi(s)-2z\cos\bigl(s+\phi(s)\bigr)\\
&\quad-\frac{(1-z^2)\,\mathsf O(z)}{|\mathsf O(\zeta)|},\\
(\zeta-z)(\overline\zeta-z)\,\frac{E_s(z)}{(\sin s)^{1/2}}&=(1-z^2)\,\Pi_s(z)-\frac{(1-z^2)\,\mathsf O(z)}{|\mathsf O(\zeta)|}.
\end{aligned}
\end{equation}

\begin{proposition}[The closed forms for a square integrable lift]\label{prop:closedsum}
Let $-1<\beta<-\frac12$, and let $\phi$ be a real function on $(0,\pi)$ whose odd extension belongs to $L^2(\mathbb T)$, with $\mathcal Q_{\rm cl}[\phi]<\infty$. Then $\mathcal D[\rho_\phi]<\infty$, $\mathcal E_{\rm cl}[\phi]<\infty$, and
\begin{align*}
\mathcal E_{\rm cl}[\phi]-\mathcal Q_{\rm cl}[\phi]&=\mathfrak L_\beta\bigl[e^{2i\phi}\bigr]+2c(2+\beta)-2\,\mathcal S[\phi],\\
\mathcal E_{\rm cl}[\phi]+\mathcal Q_{\rm cl}[\phi]&=\mathfrak L_\beta\bigl[e^{2i\phi}\bigr]+2\bigl(c(2+\beta)-\cstar+\mathcal D[\rho_\phi]\bigr).
\end{align*}
\end{proposition}
\begin{proof}
By Theorem~\ref{thm:exactFL1}, $\mathcal D[\rho_\phi]=\mathcal Q_{\rm cl}[\phi]-\mathcal S[\phi]+\cstar<\infty$ and $\phi\in\mathfrak W_1$. Let $\phi_j\in\mathfrak A\cap\mathfrak W$ be the functions of Lemma~\ref{lem:clamp}, $u_j:=e^{i\phi_j}$, and let $G^j_s$, $N^j_s$ be the functions~\eqref{eq:GsEs} and~\eqref{eq:Ns} for $\phi_j$. We argue as in the proof of Theorem~\ref{thm:equalloss}, with the measure $\mu=\sin s\dd s\dd t$ on $(0,\pi)^2$. By Proposition~\ref{prop:columns} and Theorem~\ref{thm:exactF}, $\frac1{2\pi}\int|G^j|^2\dd\mu=\mathcal Q[u_j]=\mathcal S[\phi_j]-\cstar+\mathcal D[\rho_{\phi_j}]$, which is bounded, because $\phi_j\to\phi$ in $L^1(0,\pi)$ and $\limsup_j\mathcal D[\rho_{\phi_j}]\le\mathcal D[\rho_\phi]$. By the formula for the boundary values $G_s(e^{it})$ in the proof of Theorem~\ref{thm:equalloss}, which holds for every lift with a square integrable odd extension, $G^j_s(e^{it})\to G_s(e^{it})$ for almost every $(t,s)$, because $\phi_j\to\phi$ and $\mathcal C\phi_j\to\mathcal C\phi$ almost everywhere; so $G^j\to G$ weakly in $L^2(\mu)$. The functions $n_{\rm c}$, $n_{\rm s}$ of~\eqref{eq:Ns} belong to $L^2(\mu)$, by the proof of Theorem~\ref{thm:equalloss}, so $N\in L^2(\mu)$, $\mathcal E_{\rm cl}[\phi]=\frac1{2\pi}\int|G+N|^2\dd\mu<\infty$, and $N^j\to N$ in $L^2(\mu)$ by dominated convergence. Hence
\begin{align*}
\mathcal E_\beta[u_j]-\mathcal Q[u_j]&=\frac1{2\pi}\int\bigl(2\operatorname{Re}(G^j\,\overline{N^j})+|N^j|^2\bigr)\dd\mu\\
&\longrightarrow\ \frac1{2\pi}\int\bigl(2\operatorname{Re}(G\,\overline N)+|N|^2\bigr)\dd\mu=\mathcal E_{\rm cl}[\phi]-\mathcal Q_{\rm cl}[\phi] .
\end{align*}
By Theorem~\ref{thm:nolossA2}(b) and~\eqref{eq:Gfull}, as in that proof, the left side is $\mathfrak L_\beta[u_j^2]+2c(2+\beta)-2\,\mathcal S[\phi_j]$, which tends to $\mathfrak L_\beta[e^{2i\phi}]+2c(2+\beta)-2\,\mathcal S[\phi]$: the integrand of $\mathfrak L_\beta$ is affine in $v$ with bounded coefficients, $u_j^2\to e^{2i\phi}$ boundedly and almost everywhere, and $\mathcal S[\phi_j]\to\mathcal S[\phi]$. This is the first identity, and the second follows with $\mathcal Q_{\rm cl}[\phi]=\mathcal S[\phi]-\cstar+\mathcal D[\rho_\phi]$.
\end{proof}
\begin{theorem}[The outer function of a sequence of node systems]\label{thm:canonical}
Let $-1<\beta<-\frac12$ and $\mathbf z_n=Z_n(\beta,\beta)$. Let $\mathbf y_n$, $n\in\mathcal N$, be node systems with $\sup_nnR(\mathbf y_n)<\infty$, and let $v$ be the limit in $L^2(\nu)$ of the functions $v_n$ of Theorem~\ref{thm:comparison} along a subsequence $\mathcal N'$. Then every infinite subset of $\mathcal N'$ contains an infinite subset $\mathcal N''$ with the following properties.
\begin{enumerate}
\item[(a)] The polynomials $\Omega_n:=\Omega_{\mathbf y_n}$ of~\eqref{eq:Omegan} are bounded in $H^2$, and as $n\to\infty$ in $\mathcal N''$ they converge, weakly in $H^2$ and uniformly on compact subsets of the open unit disc, to an outer function $\Omega\in H^2_{\rm r}$ with $\Omega(0)=1$.
\item[(b)] There is a real function $\phi$ on $(0,\pi)$ whose odd extension belongs to $L^p(\mathbb T)$ for every $p<\infty$, such that
\begin{gather*}
e^{2i\phi}=v\quad\text{almost everywhere},\\
\Omega=(1-z^2)\,\mathsf O,\qquad\mathsf O=\exp(i\phi-\mathcal C\phi);
\end{gather*}
so $|\Omega(e^{i\theta})|^2=4\sin^2\theta/w_\phi(\theta)$, and $\sin\theta\,w_\phi$ and $\sin^2\theta/w_\phi$ are integrable on $\mathbb T$: $\phi\in\mathfrak W_1$.
\item[(c)] With the closed forms~\eqref{eq:closedform} and~\eqref{eq:Ecl} of this function $\phi$,
\begin{gather*}
\liminf_{n\in\mathcal N''}nR(\mathbf y_n)\ \ge\ \mathcal Q_{\rm cl}[\phi],\\
\liminf_{n\in\mathcal N''}n\bigl(D(\mathbf y_n;\mathbf z_n)+R(\mathbf y_n)\bigr)\ \ge\ \mathcal E_{\rm cl}[\phi]+\mathcal Q_{\rm cl}[\phi].
\end{gather*}
In particular $\mathcal Q_{\rm cl}[\phi]<\infty$ and $\mathcal D[\rho_\phi]<\infty$.
\end{enumerate}
\end{theorem}
\begin{proof}
Let $u$ be a measurable function with $u^2=v$, and let $\sigma_k=\sigma_{n,k}$ be the signs of Step~4 of the proof of Theorem~\ref{thm:comparison}, chosen for all $k$; so $u_k=\sigma_ke^{i\chi(\theta_k)}$, and for every $\varepsilon\in(0,\frac\pi2)$, with $B=B_\varepsilon(\mathbf y_n)$ and $T_n=T_n^\varepsilon=\bigcup_{k\in B}I^n_k$, the step functions $u_n=\sum_ku_k\mathbf 1_{I^n_k}$ satisfy $\|(u_n-u)\mathbf 1_{T_n}\|_{L^2(\nu)}\to0$ along $\mathcal N'$, and $\mathbf 1_{T_n}\to\mathbf 1_{[\varepsilon,\pi-\varepsilon]}$ in $L^2(\nu)$. We use the functions and numbers of Lemma~\ref{lem:nodecolumns} for $\mathbf y_n$, $\mathbf z_n$ and these signs. Passing to a subset of the given subset of $\mathcal N'$ we may assume that $n(D(\mathbf y_n;\mathbf z_n)+R(\mathbf y_n))$ converges in $[0,\infty]$; all further subsequences are taken inside this set.

\emph{Step 1: the columns as functions on the square.} For $s\in I^n_k$ let $\theta_n(s):=\theta_k$, $d_n(s):=d_k$, and $\mathfrak G_n(t,s):=G^{(n)}_k(e^{it})$ for $0<t<\pi$. Let $\varepsilon\in(0,\frac\pi2)$. For $k\in B_\varepsilon(\mathbf y_n)$ and $s\in I^n_k$ we have $|s-\theta_k|\le\eta_n+\frac\pi n$ with $\eta_n=\max_k|\theta_k-\frac{k\pi}n|\to0$ (Theorem~\ref{thm:comparison}(a)), $\sin\theta_k\ge\sin\varepsilon$, and $w_k=\pi\sin\theta_k(1+O_\varepsilon(\frac1n))$ (Theorem~\ref{thm:prufer-lambda}(c)); so $\int_{I^n_k}\sin s\dd s=\frac{w_k}n(1+o(1))$ uniformly in $k\in B_\varepsilon$. Since $\frac1\pi\int_0^\pi|G(e^{it})|^2\dd t=\|G\|^2$ for $G\in H^2_{\rm r}$, Lemma~\ref{lem:nodecolumns}(a) gives
\begin{equation}\label{eq:squareR}
\begin{aligned}
\frac1{2\pi}\int_{T^\varepsilon_n}\!\int_0^\pi\sin s\,|\mathfrak G_n(t,s)|^2\dd t\dd s&{}=\bigl(1+o(1)\bigr)\,\frac1{2n}\sum_{k\in B_\varepsilon}w_k\,\|G^{(n)}_k\|^2\\
&{}\le\ \bigl(1+o(1)\bigr)\,nR(\mathbf y_n).
\end{aligned}
\end{equation}
So the functions $\mathfrak G_n\mathbf 1_{T^\varepsilon_n}(s)$ are bounded in $L^2((0,\pi)\times(\varepsilon,\pi-\varepsilon))$. For each $s$ the function $\mathfrak G_n(\cdot,s)$ is the boundary function of a polynomial with real coefficients; the functions $\sum_{a\ge0}g_a(s)e^{iat}$ with real $g_a\in L^2(\varepsilon,\pi-\varepsilon)$ and $\sum_a\|g_a\|^2<\infty$ form a closed subspace of this real Hilbert space, on which the maps to the coefficients $g_a$ are continuous. By a diagonal argument over $\varepsilon=\frac1j$ there is a subsequence along which, for every $\varepsilon$, $\mathfrak G_n\mathbf 1_{T^\varepsilon_n}$ converges weakly, to a function $\mathfrak G(t,s)=\sum_ag_a(s)e^{iat}$ on $(0,\pi)^2$; so for almost every $s$, $\mathfrak G(\cdot,s)$ is the boundary function of a function $\widetilde G_s\in H^2_{\rm r}$ with the Taylor coefficients $g_a(s)$, the coefficient functions $g^{(n)}_a(s):=g_{k,a}$, $s\in I^n_k$, satisfy $g^{(n)}_a\mathbf 1_{T^\varepsilon_n}\rightharpoonup g_a$ weakly in $L^2(\varepsilon,\pi-\varepsilon)$ for every $a$ and $\varepsilon$, and by~\eqref{eq:squareR} and the weak lower semicontinuity of the norm
\begin{equation}\label{eq:lscR}
\begin{gathered}
\liminf_nnR(\mathbf y_n)\ \ge\ \frac1{2\pi}\int_\varepsilon^{\pi-\varepsilon}\!\int_0^\pi\sin s\,\bigl|\widetilde G_s(e^{it})\bigr|^2\dd t\dd s\\
\text{for every }\varepsilon .
\end{gathered}
\end{equation}

\emph{Step 2: the limit of~\eqref{eq:colR}.} Let $\vartheta_n:=\|\Omega_n\|\ge\Omega_n(0)=1$, $\Theta_n:=\Omega_n/\vartheta_n$, and $e_n(s):=\vartheta_n\,d_n(s)$. By Lemma~\ref{lem:nodecolumns}(a), $|e_n(s)|\le4+4\|\mathfrak G_n(\cdot,s)\|$, so $e_n\mathbf 1_{T^\varepsilon_n}$ is bounded in $L^2(\varepsilon,\pi-\varepsilon)$ for every $\varepsilon$. Passing to a further subsequence we may assume that $\Theta_n\to\Theta$ weakly in $H^2$, hence uniformly on compact subsets of the disc and coefficientwise, that $\vartheta_n^{-1}\to\vartheta\in[0,1]$, and that $e_n\mathbf 1_{T^\varepsilon_n}\rightharpoonup e$ weakly in $L^2(\varepsilon,\pi-\varepsilon)$ for every $\varepsilon$, with a real function $e$ on $(0,\pi)$. In~\eqref{eq:colR}, written for $s\in I^n_k$ as an identity between functions of $s$ on $T^\varepsilon_n$, the last term is $e_n(s)\,[\Theta_n]_a$. For fixed $a$ we have $a_{n-a}/a_n\to1$, $a_{n-a+1}/a_n\to1$, $1/a_n\to2$, $\cos\theta_n(s)\to\cos s$ uniformly, $u_n\mathbf 1_{T^\varepsilon_n}\to u\mathbf 1_{[\varepsilon,\pi-\varepsilon]}$ and $e^{i\theta_n}u_n\mathbf 1_{T^\varepsilon_n}\to e^{is}u\mathbf 1_{[\varepsilon,\pi-\varepsilon]}$ in $L^2$. Hence, for almost every $s\in(0,\pi)$ and all $a\ge0$,
\[
\begin{aligned}
g_a(s)-2\cos s\;g_{a-1}(s)+g_{a-2}(s)&{}=2\operatorname{Re}u(s)\,\delta_{a0}\\
&\quad{}-2\operatorname{Re}\bigl(e^{is}u(s)\bigr)\,\delta_{a1}-e(s)\,[\Theta]_a ,
\end{aligned}
\]
that is, with $\zeta=e^{is}$,
\begin{equation}\label{eq:limitcolumn}
\begin{gathered}
(\zeta-z)(\overline\zeta-z)\,\widetilde G_s(z)=2\operatorname{Re}u(s)-2z\operatorname{Re}\bigl(\zeta u(s)\bigr)-e(s)\,\Theta(z)\\
(|z|<1).
\end{gathered}
\end{equation}
Let $s$ be such that this holds, $\widetilde G_s\in H^2$, and $\Theta$ has a radial limit $\Theta(\zeta)$ at $\zeta$. At $z=r\zeta$ the left side is $(1-r)(1-r\zeta^2)\widetilde G_s(r\zeta)$, which tends to zero as $r\to1$, because $|\widetilde G_s(r\zeta)|\le\|\widetilde G_s\|(1-r^2)^{-1/2}$; and $2\operatorname{Re}u-2\zeta\operatorname{Re}(\zeta u)=u\,(1-\zeta^2)$. So
\begin{equation}\label{eq:eTheta}
e(s)\,\Theta(e^{is})=u(s)\,\bigl(1-e^{2is}\bigr)\qquad\text{for almost every }s\in(0,\pi).
\end{equation}
In particular $\Theta$ is not the zero function, and $e(s)\ne0$ almost everywhere.

\emph{Step 3: $\Omega_n$ is bounded, and the limit has no zeros.} By Lemma~\ref{lem:reversal}(b) for $q=\gamma_n\omega_{\mathbf y_n}$, whose norm is $\vartheta_n$, the functions $h_n(z):=\gamma_n\omega_{\mathbf y_n}(X)/(\vartheta_n\mathsf p_n(X))$ satisfy $\sup_{|z|\le\rho}|\Theta_n-h_n|\le\epsilon_n(\rho)\to0$ for every $\rho<1$; so $h_n\to\Theta$ uniformly on compact subsets of the disc. By Lemma~\ref{lem:reversal}(c) the functions $h_n$ have no zeros in the disc, and $\Theta\ne0$; by Hurwitz's theorem $\Theta$ has no zeros in the disc. Hence $\vartheta=\lim\vartheta_n^{-1}=\Theta(0)>0$: the norms $\|\Omega_n\|$ are bounded, $\Omega_n\to\Omega:=\Theta/\vartheta$ weakly in $H^2$ and uniformly on compact subsets, $\Omega(0)=1$, $\Omega$ has real Taylor coefficients and no zeros in the disc, and $d_n\mathbf 1_{T^\varepsilon_n}\rightharpoonup d:=\vartheta e$. Let $\tau:=\operatorname{sgn}d$, a measurable function with values $\pm1$. Replacing $u$ by $\tau u$, which is a measurable square root of $v$, and $\widetilde G_s$ by $\tau(s)\widetilde G_s$, which does not change~\eqref{eq:lscR}, we get from~\eqref{eq:limitcolumn} and~\eqref{eq:eTheta}, with $d(s)>0$ almost everywhere,
\begin{equation}\label{eq:dOmega}
\begin{gathered}
(\zeta-z)(\overline\zeta-z)\,\widetilde G_s(z)=2\operatorname{Re}u(s)-2z\operatorname{Re}\bigl(\zeta u(s)\bigr)-d(s)\,\Omega(z),\\
\Omega(e^{is})=\frac{u(s)\,(1-e^{2is})}{d(s)}.
\end{gathered}
\end{equation}
By~\eqref{eq:limitcolumn} for $a=0$, $d(s)=2\operatorname{Re}u(s)-\widetilde G_s(0)\le2+\|\widetilde G_s\|$, so by~\eqref{eq:lscR}, with $C_R=\sup_nnR(\mathbf y_n)$,
\begin{equation}\label{eq:dbound}
\begin{gathered}
\int_0^\pi\sin s\;d(s)^2\dd s\le2\int_0^\pi\sin s\,\bigl(4+\|\widetilde G_s\|^2\bigr)\dd s\le16+4C_R,\\
\frac1\pi\int_0^\pi\frac{4\sin^2s}{d(s)^2}\dd s=\|\Omega\|^2<\infty .
\end{gathered}
\end{equation}

\emph{Step 4: $\Omega$ is outer.} Let $N\in H^2_{\rm r}$ be the function of Theorem~\ref{thm:structure}(b), so that $N(0)=1$ and $N/\overline N=-z^2\,\overline v$ almost everywhere on $\mathbb T$. By~\eqref{eq:dOmega}, $\Omega/\overline\Omega=-z^2v$ on the upper half of $\mathbb T$, and on the lower half by conjugation. So $P:=\Omega N\in H^1$ satisfies $P=z^4\overline P$ on $\mathbb T$, and comparing Fourier coefficients we get $\hat P(k)=\overline{\hat P(4-k)}$ for all $k$, so $P$ is a polynomial of degree at most four. It is not the zero function, and by the uniqueness of the canonical factorization the inner factor of $\Omega$ divides that of $P$, which is the finite Blaschke product of its zeros in the disc. Since $\Omega$ has no zeros in the disc, its inner factor is constant: $\Omega$ is an outer function.

\emph{Step 5: the lift.} Extend $d$ to an even function on $\mathbb T$, and let $\ell:=\log d$. By~\eqref{eq:dbound} and H\"older's inequality with the exponents $\frac2\delta$ and $\frac2{2-\delta}$, the functions $d^{\delta}$ and $d^{-\delta}$ are integrable on $\mathbb T$ for $0<\delta<\frac23$:
\begin{align*}
\int_{-\pi}^\pi d^\delta\dd s&=\int_{-\pi}^\pi\bigl(d^2|\sin s|\bigr)^{\delta/2}|\sin s|^{-\delta/2}\dd s\\
&\le\Bigl(\int_{-\pi}^\pi d^2|\sin s|\dd s\Bigr)^{\delta/2}\Bigl(\int_{-\pi}^\pi|\sin s|^{-\frac\delta{2-\delta}}\dd s\Bigr)^{1-\frac\delta2},\\
\int_{-\pi}^\pi d^{-\delta}\dd s&=\int_{-\pi}^\pi\Bigl(\frac{\sin^2s}{d^2}\Bigr)^{\delta/2}|\sin s|^{-\delta}\dd s\\
&\le\Bigl(\int_{-\pi}^\pi\frac{\sin^2s}{d^2}\dd s\Bigr)^{\delta/2}\Bigl(\int_{-\pi}^\pi|\sin s|^{-\frac{2\delta}{2-\delta}}\dd s\Bigr)^{1-\frac\delta2}.
\end{align*}
Since $|\log d|^p\le C_{p,\delta}(d^\delta+d^{-\delta})$, we get $\ell\in L^p(\mathbb T)$ for every $p<\infty$. The functions $\Omega$ and $1-z^2$ are outer, with the moduli $2|\sin s|/d$ and $2|\sin s|$ on $\mathbb T$ and the value $1$ at $0$; so $\mathsf O:=\Omega/(1-z^2)$ is an outer function with $|\mathsf O|=1/d$ on $\mathbb T$ and $\mathsf O(0)=1$, that is, $\mathsf O=\exp(-h_\ell)$, where $h_\ell(z)=\frac1{2\pi}\int_{-\pi}^\pi\frac{e^{it}+z}{e^{it}-z}\,\ell(t)\dd t$, and $\ell$ has the mean $0$. The boundary function of $h_\ell\in H^2$ is $\ell+i\,\mathcal C\ell$. Let $\phi:=-\mathcal C\ell$ on $(0,\pi)$; its odd extension is $-\mathcal C\ell$, which belongs to $L^p(\mathbb T)$ for every $p<\infty$ by the theorem of M.~Riesz, and $\mathcal C\phi=-\mathcal C\mathcal C\ell=\ell$. So the boundary function of $\mathsf O$ is $\exp(-\ell+i\phi)=\exp(i\phi-\mathcal C\phi)$, the function $ih_\ell$ belongs to $H^2$, vanishes at $0$, and has the real part $\phi$ on $\mathbb T$; hence $\mathsf O$ and $\mathsf D=1/\mathsf O=\exp(h_\ell)$ are the outer functions of the lift $\phi$ (Section~\ref{subsec:integrable}), and $w_\phi=e^{2\mathcal C\phi}=d^2$. By~\eqref{eq:dOmega} and $1-e^{2is}=-2ie^{is}\sin s$ on the other hand, $\mathsf O(e^{is})=u(s)/d(s)$ for almost every $s\in(0,\pi)$; so $u=e^{i\phi}$ and $e^{2i\phi}=v$ almost everywhere. With~\eqref{eq:dbound} this proves (a) and (b). Moreover~\eqref{eq:dOmega} now reads $(\zeta-z)(\overline\zeta-z)\widetilde G_s=2\cos\phi(s)-2z\cos(s+\phi(s))-(1-z^2)\mathsf O(z)/|\mathsf O(\zeta)|$, which is the first line of~\eqref{eq:closedcolumns}: $\widetilde G_s=G_s$ is the column~\eqref{eq:GsEs} of $\phi$ for almost every $s$. Letting $\varepsilon\to0$ in~\eqref{eq:lscR} we obtain the first inequality in (c), and $\mathcal D[\rho_\phi]<\infty$ by Theorem~\ref{thm:exactFL1}.

\emph{Step 6: the columns of $D$.} If $n(D(\mathbf y_n;\mathbf z_n)+R(\mathbf y_n))\to\infty$, the second inequality in (c) is trivial. Otherwise $nD(\mathbf y_n;\mathbf z_n)$ is bounded, and we argue as in Steps~1 and~2 with the functions $\mathfrak F_n(t,s):=F^{(n)}_k(e^{it})$, $\alpha_n(s):=\alpha_k$ and $\beta_n(s):=\beta_k$ for $s\in I^n_k$, with the same signs. By Lemma~\ref{lem:nodecolumns}(b), $\frac1{2\pi}\int_{T^\varepsilon_n}\int_0^\pi\sin s\,|\mathfrak F_n|^2\dd t\dd s\le(1+o(1))\,nD(\mathbf y_n;\mathbf z_n)$. For $k\in B_\varepsilon$ we have $(2n/\lambda_k)^{1/2}=n(2/w_k)^{1/2}\le C_\varepsilon n$, and $|p_n(y_k)|+|\mathfrak N_n(y_k)|\le C_\varepsilon$ for large $n$, by~\eqref{eq:pnlimit}; so $\alpha_n$ and $\beta_n$ are bounded on $T^\varepsilon_n$, uniformly in $n$. By Lemma~\ref{lem:refrev} we may assume, after passing to a subsequence, that $K_n\to K\in[0,1]$, so that $\operatorname{Rev}_np_n\to K(1-z^2)\mathsf A$ and $\operatorname{Rev}_n\mathfrak N_n\to K'(1-z^2)\mathsf B$ coefficientwise, with $K'=\pi4^{-\sigma}K$; that $\mathfrak F_n\mathbf 1_{T^\varepsilon_n}$ converges weakly for every $\varepsilon$, to a function whose sections are the boundary functions of functions $\widetilde F_s\in H^2_{\rm r}$; and that $\alpha_n\mathbf 1_{T^\varepsilon_n}\rightharpoonup\alpha$ and $\beta_n\mathbf 1_{T^\varepsilon_n}\rightharpoonup\beta$ weakly in $L^2(\varepsilon,\pi-\varepsilon)$ for every $\varepsilon$, with real functions $\alpha$, $\beta$. The limit of~\eqref{eq:colD} is, as in Step~2 and after the multiplication by $\tau(s)$ of Step~3, with $\alpha$, $\beta$, $\widetilde F_s$ replaced by $\tau\alpha$, $\tau\beta$, $\tau(s)\widetilde F_s$,
\[
\begin{aligned}
(\zeta-z)(\overline\zeta-z)\,\widetilde F_s(z)&{}=K\alpha(s)\,(1-z^2)\mathsf A(z)-K'\beta(s)\,(1-z^2)\mathsf B(z)\\
&\quad{}-d(s)\,\Omega(z)\qquad(|z|<1)
\end{aligned}
\]
for almost every $s$, and
\[
\liminf_nnD(\mathbf y_n;\mathbf z_n)\ \ge\ \frac1{2\pi}\int_\varepsilon^{\pi-\varepsilon}\!\int_0^\pi\sin s\,\bigl|\widetilde F_s(e^{it})\bigr|^2\dd t\dd s\qquad\text{for every }\varepsilon .
\]
The functions $(1-z^2)\mathsf A$ and $(1-z^2)\mathsf B$ are continuous on the closed disc without the points $\pm1$ (Section~\ref{subsec:muckenhoupt}). As in Step~2, the right side of the first relation tends to zero along the radius to $\zeta=e^{is}$, for almost every $s$, and by~\eqref{eq:dOmega} this gives
\[
K\alpha(s)\,\mathsf A(\zeta)-K'\beta(s)\,\mathsf B(\zeta)=u(s) .
\]
By~\eqref{eq:ABboundary}, $\operatorname{Im}(\overline{\mathsf A(\zeta)}\,\mathsf B(\zeta))=1$; so the real numbers $x=K\alpha(s)$ and $y=K'\beta(s)$ are determined by this equation: multiplying by $\overline{\mathsf B(\zeta)}$ and by $\overline{\mathsf A(\zeta)}$ and taking imaginary parts we get $x=\operatorname{Im}(\overline{u(s)}\mathsf B(\zeta))$ and $y=\operatorname{Im}(\overline{u(s)}\mathsf A(\zeta))$. Hence $K\alpha(s)\mathsf A-K'\beta(s)\mathsf B=\Pi_s$, and by the second line of~\eqref{eq:closedcolumns}, $\widetilde F_s=E_s/(\sin s)^{1/2}$ for almost every $s$, with the function $E_s$ of~\eqref{eq:GsEs} for the lift $\phi$. So $\liminf_nnD(\mathbf y_n;\mathbf z_n)\ge\frac1{2\pi}\int_\varepsilon^{\pi-\varepsilon}\int_0^\pi|E_s(e^{it})|^2\dd t\dd s$ for every $\varepsilon$, hence $\liminf_nnD(\mathbf y_n;\mathbf z_n)\ge\mathcal E_{\rm cl}[\phi]$, and with the first inequality in (c) and the convergence of $n(D+R)$ this is the second one.
\end{proof}
\begin{theorem}[The optimal constant]\label{thm:optimal}
\begin{enumerate}
\item[(a)] Let $\mathbf y_n$, $n\in\mathcal N$, be node systems for an infinite set $\mathcal N$ of degrees, with bounded $nR(\mathbf y_n)$. Then
\[
\limsup_{n\in\mathcal N}\,n\bigl(2-I(\mathbf y_n)\bigr)\ \le\ \cstar .
\]
More precisely, every infinite subset of $\mathcal N$ contains an infinite subset $\mathcal N''$ along which the functions $v_n$ converge in $L^2(\nu)$, to a limit phase $v$, and the properties of Theorem~\ref{thm:canonical} hold with a lift $\phi\in\mathfrak W_1$ of $v$; and then
\[
\limsup_{n\in\mathcal N''}\,n\bigl(2-I(\mathbf y_n)\bigr)\ \le\ \mathcal S[\phi]-\mathcal Q_{\rm cl}[\phi]=\cstar-\mathcal D[\rho_\phi],
\]
which is less than $\cstar$ unless $\phi=\Phi^*$ almost everywhere. The bound $\limsup_nn(2-I(\mathbf y_n))\le\cstar$ holds for every sequence of node systems, whether or not $nR(\mathbf y_n)$ is bounded.
\item[(b)] $n\,(2-\min_{\mathbf x}I(\mathbf x))\to\cstar=\Gamma(\frac14)^4/(16\pi^2)$ as $n\to\infty$, and $I(X_n(\frac54))-\min I=o(\frac1n)$.
\item[(c)] Let $\mathbf y_n$ be node systems with $n(2-I(\mathbf y_n))\to\cstar$; for instance, global minimizers. Then $v_n\to e^{2i\Phi^*}$ in $L^2(\nu)$; the polynomials $\Omega_{\mathbf y_n}$ converge to $(1-z^2)^{3/4}$ weakly in $H^2$; and, with the reference systems $\mathbf z_n=Z_n(-\frac34,-\frac34)$,
\[
nR(\mathbf y_n)\ \longrightarrow\ \mathcal Q[\Phi^*]=\tfrac12+\sqrt2-\cstar,\qquad nD(\mathbf y_n;\mathbf z_n)\ \longrightarrow\ 0 .
\]
\end{enumerate}
\end{theorem}
\begin{proof}
(a) By Theorem~\ref{thm:comparison}(b) every infinite subset of $\mathcal N$ contains an infinite subset $\mathcal N'$ along which $v_n$ converges in $L^2(\nu)$. Let $\beta\in(-1,-\frac12)$ and $\mathbf z_n=Z_n(\beta,\beta)$, and let $\mathcal N''\subset\mathcal N'$ and $\phi$ be as in Theorem~\ref{thm:canonical}. By~\eqref{eq:deficitformula}, Theorem~\ref{thm:canonical}(c) and Proposition~\ref{prop:closedsum},
\begin{align*}
\limsup_{n\in\mathcal N''}n\bigl(2-I(\mathbf y_n)\bigr)&=c(2+\beta)+\tfrac12\,\mathfrak L_\beta[v]-\tfrac12\liminf_{n\in\mathcal N''}n\bigl(D(\mathbf y_n;\mathbf z_n)+R(\mathbf y_n)\bigr)\\
&\le c(2+\beta)+\tfrac12\,\mathfrak L_\beta[v]-\tfrac12\bigl(\mathcal E_{\rm cl}[\phi]+\mathcal Q_{\rm cl}[\phi]\bigr)\\
&=\cstar-\mathcal D[\rho_\phi] ,
\end{align*}
and $\cstar-\mathcal D[\rho_\phi]=\mathcal S[\phi]-\mathcal Q_{\rm cl}[\phi]$ by Theorem~\ref{thm:exactFL1}. Since $\mathcal D\ge0$, with equality only for $\phi=\Phi^*$ (Theorem~\ref{thm:exactFL1}), and since this holds for a subsequence of every subsequence, the first statement follows. For an arbitrary sequence of node systems let $\mathcal N_1$ be a subsequence along which $n(2-I(\mathbf y_n))$ tends to its upper limit. If this limit is $-\infty$, there is nothing to prove; otherwise $n(I(\mathbf y_n)-2)$ is bounded above along $\mathcal N_1$, so $nR(\mathbf y_n)$ is bounded there (Corollary~\ref{cor:remainder}(a)), and the bound follows from the first statement.

(b) For global minimizers $\mathbf y_n$ the numbers $nR(\mathbf y_n)$ are bounded by~\eqref{eq:Rbound}, so $\limsup_nn(2-\min I)\le\cstar$ by (a). On the other hand $\min I\le I(X_n(\frac54))$ and $n(2-I(X_n(\frac54)))\to c(\frac54)=\cstar$ (Theorem~\ref{thm:main}, Corollary~\ref{cor:answer}). Hence $n(2-\min I)\to\cstar$ and $n(I(X_n(\frac54))-\min I)\to0$.

(c) Since $n(I(\mathbf y_n)-2)$ is bounded, so is $nR(\mathbf y_n)$ (Corollary~\ref{cor:remainder}(a)). Let $\mathcal N''$ and $\phi$ be as in (a), for $\beta=-\frac34$. Then $\cstar\le\cstar-\mathcal D[\rho_\phi]$, so $\phi=\Phi^*$ and $v=e^{2i\Phi^*}$; as every subsequence has a subsequence with this limit, $v_n\to e^{2i\Phi^*}$ in $L^2(\nu)$, and likewise $\Omega_{\mathbf y_n}\to(1-z^2)\exp(i\Phi^*-\mathcal C\Phi^*)$, which is $(1-z^2)^{3/4}$, because $\Phi^*$ is the lift of the weight $w=|2\sin\theta|^{1/2}$ (proof of Lemma~\ref{lem:clamp}), whose outer function is $\mathsf D=(1-z^2)^{1/4}$. In the chain of inequalities in the proof of (a) all terms are now equal, so $n(D(\mathbf y_n;\mathbf z_n)+R(\mathbf y_n))\to\mathcal E_{\rm cl}[\Phi^*]+\mathcal Q_{\rm cl}[\Phi^*]$ along $\mathcal N''$, where $\mathcal E_{\rm cl}[\Phi^*]=0$ because $E_s=0$ for $\phi=\Phi_\beta$ (Proposition~\ref{prop:columns}). With $\liminf nR(\mathbf y_n)\ge\mathcal Q_{\rm cl}[\Phi^*]$ and $D\ge0$ this gives $nR(\mathbf y_n)\to\mathcal Q_{\rm cl}[\Phi^*]$ and $nD(\mathbf y_n;\mathbf z_n)\to0$ along $\mathcal N''$, hence along the whole sequence; and $\mathcal Q_{\rm cl}[\Phi^*]=\mathcal S[\Phi^*]-\cstar$ with $\mathcal S[\Phi^*]=1-\int_0^\pi\cos\theta\,\Phi^*(\theta)\dd\theta+\frac12\int_0^\pi\sin\bigl(\theta+2\Phi^*(\theta)\bigr)\dd\theta=1-\frac12+\sqrt2$.
\end{proof}
\subsection*{Acknowledgements}
The computations and drafts of this paper were prepared with the assistance of AI systems (Claude, Anthropic), which were also used to check earlier versions. The programs that reproduce all numerical claims are included as ancillary files.

\appendix

\section{A finite Hilbert transform}\label{app:hilbert}
\begin{lemma}\label{lem:hilbert}
Let $\nu>-1$ and $x\in(-1,1)$. Then
\[
\PV\int_{-1}^{1}\frac{(1-t^2)^{\nu}}{t-x}\dd t=B(-\tfrac12,\nu+1)\;x\;{}_2F_1\bigl(1,\tfrac12-\nu;\tfrac32;x^2\bigr).
\]
Equivalently, $\Hil[(1-t^2)^\nu](x)=-B(-\frac12,\nu+1)\,x\,{}_2F_1(1,\frac12-\nu;\frac32;x^2)$. When $\nu=-\frac12$ both sides vanish, because $1/\Gamma(0)=0$.
\end{lemma}
\begin{proof}
For $z\in\mathbb{C}\setminus[-1,1]$ let $\mathcal F(z)=\int_{-1}^1(1-t^2)^\nu(t-z)^{-1}\dd t$. Pairing $t$ with $-t$ and putting $s=t^2$ gives $\mathcal F(z)=z\,\Phi(z^2)$, where
\begin{gather*}
\Phi(\zeta)=\int_0^1\frac{s^{-1/2}(1-s)^{\nu}}{s-\zeta}\dd s=-\frac{B(\frac12,\nu+1)}{\zeta}\;{}_2F_1\bigl(1,\tfrac12;\nu+\tfrac32;\tfrac1\zeta\bigr)\\
(\zeta\in\mathbb{C}\setminus[0,1]),
\end{gather*}
by Euler's integral~\cite[15.6.1]{DLMF}. For $\operatorname{Im}\zeta>0$ we apply the connection formula~\cite[15.8.2]{DLMF}; it is valid here because $b-a=-\frac12\notin\mathbb{Z}$ and $|\operatorname{ph}(-1/\zeta)|<\pi$. This gives
\[
\Phi(\zeta)=B(-\tfrac12,\nu+1)\;{}_2F_1\bigl(1,\tfrac12-\nu;\tfrac32;\zeta\bigr)-\frac{\pi}{\zeta}\Bigl(-\frac1\zeta\Bigr)^{-1/2}(1-\zeta)^{\nu} .
\]
Let $\zeta\to u+i0$ with $u\in(0,1)$. The first term is analytic at $u$ and real there. The second tends to $i\pi u^{-1/2}(1-u)^{\nu}$, which is purely imaginary; this is consistent with the Plemelj jump $2\pi i\,u^{-1/2}(1-u)^\nu$. For $x\in(0,1)$ and $z\to x+i0$ we have $z^2\to x^2+i0$. By the Sokhotski--Plemelj formula~\cite{Mu}, the principal value equals $\operatorname{Re}\mathcal F(x+i0)=x\operatorname{Re}\Phi(x^2+i0)$, which is the stated expression. The case $x<0$ follows because both sides are odd, and the case $x=0$ is trivial.
\end{proof}

\end{document}